\documentclass[10pt,a4paper,reqno]{amsart}

\usepackage[british]{babel}
\usepackage[T1]{fontenc}
\usepackage{lmodern}
\ifdefined\pdfgentounicode
\input glyphtounicode
\fi

\usepackage{amssymb,mathtools,bm}
\usepackage{geometry}
\usepackage{graphicx,float}
\usepackage{booktabs,array,tabularx,longtable,multirow,makecell}
\usepackage{enumitem,microtype,placeins}
\usepackage{xcolor,tikz}

\usetikzlibrary{
	arrows,
	arrows.meta,
	positioning,
	calc,
	shapes.geometric,
	fit,
	matrix,
	decorations.pathreplacing,
	backgrounds,
	angles,
	quotes
}

\usepackage[unicode,hidelinks,hyperindex]{hyperref}
\usepackage{bookmark}

\newcommand{\thick}{\big|{}}

\makeatletter
\@ifundefined{subjclassname@2020}{\@namedef{subjclassname@2020}{\textup{2020} Mathematics Subject Classification}}{}
\makeatother

\title{Tilings of the Plane by Congruent Pentagons}

\author[Y. Liao]{Yixi Liao}
\address[Yixi Liao]{Zhejiang Normal University, Jinhua, China}
\email{\href{mailto:yixiliao@zjnu.edu.cn}{yixiliao@zjnu.edu.cn}}

\author[Z. Lin]{Zhicheng Lin}
\address[Zhicheng Lin]{Fujian University of Technology, Fuzhou, China}
\email{\href{mailto:zhichenglin@fjut.edu.cn}{zhichenglin@fjut.edu.cn}}

\author[Y. Sun]{Yixin Sun}
\address[Yixin Sun]{Zhejiang Normal University, Jinhua, China}
\email{\href{mailto:sunyixin@zjnu.edu.cn}{sunyixin@zjnu.edu.cn}}

\author[E. Wang]{Erxiao Wang}
\address[Erxiao Wang]{Zhejiang Normal University, Jinhua, China}
\email{\href{mailto:wang.eric@zjnu.edu.cn}{wang.eric@zjnu.edu.cn}}

\thanks{{Erxiao Wang is the corresponding author.}}
\thanks{Research was supported by National Natural Science Foundation of China NSFC-RGC 12361161603 and Key Projects of Zhejiang Natural Science Foundation No. LZ22A010003.}

\subjclass[2020]{52C20, 05B45}
\keywords{Pentagonal tilings of the plane, monohedral tilings, periodic tilings, supply--demand balance, moduli spaces}

\hypersetup{
	pdftitle={Tilings of the Plane by Congruent Pentagons},
	pdfauthor={Yixi Liao, Zhicheng Lin, Yixin Sun, Erxiao Wang},
	pdflang={en-GB}
}

\theoremstyle{plain}
\newtheorem{theorem}{Theorem}[section]
\newtheorem{mainthm}[theorem]{Main Theorem}
\newtheorem{lemma}[theorem]{Lemma}
\newtheorem{corollary}[theorem]{Corollary}
\newtheorem{prop}[theorem]{Proposition}

\newtheorem*{theorem*}{Theorem}

\theoremstyle{definition}

\newtheorem*{definition*}{Definition}
\newtheorem*{case*}{Case}
\newtheorem*{subcase*}{Subcase}

\theoremstyle{remark}

\numberwithin{equation}{section}

\newenvironment{familytable}[3]{\begin{table}[htbp]
		\centering
		\caption{#1}\label{#2}\fontsize{9.4pt}{11.2pt}\selectfont
		\setlength{\tabcolsep}{2pt}\renewcommand{\arraystretch}{1.12}\begin{tabular*}{\linewidth}{@{}c#3@{}}
			\toprule
		}{\bottomrule
		\end{tabular*}
\end{table}}

\newenvironment{dimensiontable}[3]{\begin{table}[!htbp]
		\centering
		\caption{#1}\label{#2}\fontsize{9pt}{10.25pt}\selectfont
		\setlength{\tabcolsep}{2pt}\renewcommand{\arraystretch}{1.06}\begin{tabular*}{\linewidth}{@{}c#3@{}}
			\toprule
		}{\bottomrule
		\end{tabular*}
\end{table}}

\makeatletter
\newcommand{\modfamily}[3]{
	\addvspace{.72\baselineskip}\noindent\phantomsection\label{sys:shape-#1}\bookmark[level=3,dest=\@currentHref]{#3}\makebox[3.4em][l]{$\boldsymbol{#2}$}\ignorespaces}
\makeatother

\begin{document}
	\renewcommand{\abstractname}{Abstract}
	\begin{abstract}
		We classify all tileable simple pentagons with no angle equal to $\pi$, allowing reflections and partial side contacts. Up to similarity and dihedral relabelling, we obtain twenty-five irredundant families, including two new one-parameter families of concave pentagons.
		
		Our supply--demand algorithm for monohedral tilings balances contact frequencies at both ends of shared segments to force side-length relations and exclude entire classes of polygons. The balance and rank tests apply to plane polygons and geodesic polygons on closed surfaces, regardless of the number of sides. In a separate paper, we refine our supply--demand algorithm to prove that every tileable simple $m$-gon with $6\leq m\leq12$ admits a periodic tiling. Thus the hat attains the minimum of thirteen sides.
		
		The number of tilings up to isometry is generically one in twenty families and $2^{\aleph_0}$ in the other five. Every tileable simple pentagon admits a periodic tiling with at most twelve tile orbits under a rank-two translation lattice. 
		We construct a tilewise continuous deformation linking the three regular plane tilings through periodic isohedral tilings by strictly convex pentagons and centrally symmetric hexagons.
		We parametrise the moduli spaces and determine the image and fibre dimensions of each period map. The two rigid pentagons yield non-isogenous complex tori with transcendental $j$-invariants.
	\end{abstract}
	\maketitle
	
	\section{Introduction}\label{sec:intro}
	
	Which pentagons tile the plane by congruent copies alone? Five centuries ago, in 1525, D\"urer combined pentagons with rhombi. Kepler published more elaborate patterns in 1619~\cite{cartwright-gonzalez}. The systematic study of pentagonal monotiles dates back to Reinhardt's 1918 dissertation on polygonal tilings~\cite{r6}. We complete the classification of simple pentagonal monotiles and identify two new families of concave pentagons.
	
	{
		\setlength{\intextsep}{6pt}
		\begin{table}[htbp]
			\centering
			\fontsize{8.6pt}{9.5pt}\selectfont
			\setlength{\tabcolsep}{3pt}
			\setlength{\aboverulesep}{1pt}
			\setlength{\belowrulesep}{1.5pt}
			\renewcommand{\arraystretch}{1.11}
			\begin{tabular*}{\linewidth}{@{\extracolsep{\fill}}llcl@{}}
				\toprule
				\textbf{Year} & \textbf{Contributors} & \textbf{Types} & \textbf{Families in Table~\ref{tab:systems}, in order}\\
				\midrule
				1918 & Reinhardt~\cite{r6} & 1--5 & $5_{1+0},\ 5_{1+1},\ 5_{3+2}^{10},\ 5_{2+2}^{2},\ 5_{2+2}^{5}$\\
				1963 & Heesch and Kienzle~\cite{heesch-kienzle} & \multicolumn{2}{l@{}}{Listed ten types, five exclusively concave.}\\
				1968 & Kershner~\cite{r7} & 6--8 & $5_{2+3}^{1},\ 5_{2+3}^{4},\ 5_{2+3}^{6}$\\
				1975 & Gardner~\cite{gardner-tilings} & \multicolumn{2}{l@{}}{His column inspired James and Rice to seek new types.}\\
				1975 & James~\cite{r3,r8} & 10 & $5_{3+2}^{2}$\\
				\href{https://archive.bridgesmathart.org/2018/bridges2018-1.pdf}{1976--77} & Rice~\cite{r3,r8} & 9, 11--13 & $5_{2+3}^{2},\ 5_{3+2}^{5},\ 5_{3+2}^{6},\ 5_{3+2}^{8}$\\
				1978 & Gr\"unbaum and Shephard~\cite{gs-isohedral} & \multicolumn{2}{l@{}}{Studied isohedral tilings by nonconvex pentagons.}\\
				1981 & Schattschneider~\cite{r4} & \multicolumn{2}{l@{}}{Reported concave realisations of nine of the thirteen types.}\\
				1985 & Stein~\cite{r2} & 14 & $5_{3+3}$\\
				1985 & Hirschhorn and Hunt~\cite{hirschhorn-hunt} & \multicolumn{2}{l@{}}{Classified the tileable equilateral convex pentagons.}\\
				2004 & Bagina~\cite{r10} & \multicolumn{2}{l@{}}{Gave a new proof of the equilateral convex case.}\\
				2011--16 & Bagina and Sugimoto~\cite{bagina2011,bagina2012,sugimoto-edge-iii} & \multicolumn{2}{l@{}}{Classified the convex edge-to-edge case independently.}\\
				2015 & Mann, McLoud-Mann \& Von Derau~\cite{r3} & 15 & $5_{4+3}$\\
				2017 & Rao~\cite{r1} & \multicolumn{2}{l@{}}{Proved completeness of the fifteen convex types.}\\
				2020 & Sugimoto~\cite{r12} & \multicolumn{2}{l@{}}{Built rotationally symmetric tilings with concave $5_{1+1}$ tiles.}\\
				\href{https://math.stackexchange.com/questions/4148735/if-a-possibly-nonconvex-pentagon-tiles-the-plane-can-it-do-so-periodically}{By 2021} & Jaap Scherphuis~\cite{jaap-nonconvex} & \multicolumn{2}{l@{}}{Catalogued 17 types of tileable concave pentagons.}\\
				2023 & Crans and Whitney~\cite{crans-whitney} & \multicolumn{2}{l@{}}{Only Types~14 and~15 lack integer-sided representatives.}\\
				\midrule
				\multicolumn{2}{@{}l}{This paper (Main Theorem~\ref{thm:main})} & \multicolumn{2}{l@{}}{25 families, including $5_{2+3}^{3}$ and $5_{3+2}^{1}$, both new and concave.}\\
				\bottomrule
			\end{tabular*}
		\end{table}
	}
	
	Five is the first number of sides for which tileability depends on the shape of a simple polygon. Every triangle and every simple quadrilateral tiles periodically by half-turns about side midpoints~\cite{r9}. A regular pentagon cannot tile, since no positive integer multiple of its angle $3\pi/5$ equals $\pi$ or $2\pi$. Yet even a concave pentagon can tile.
	
	A \emph{monohedral tiling} of the Euclidean plane is a covering by congruent copies of one closed region with pairwise disjoint interiors. The region is its \emph{prototile} (see~\cite[Chapter~1]{r9} and~\cite[Definition~1.3]{adams}). We allow reflections and allow the corner of a tile to lie in the interior of a side of another tile~\cite[Section~2.3]{adams}. A tiling is \emph{periodic} if it has two linearly independent translation periods.
	
	A pentagon with a $\pi$-angle also tiles periodically. Removing all vertices with angle $\pi$ leaves a triangle or a simple quadrilateral with the same boundary. We therefore restrict our classification and tiling counts to pentagons with no $\pi$-angle.
	
	A strictly convex polygonal monotile has at most six sides~\cite{r9}. Zhu, Wang and Yan~\cite{r5} proved that a hexagon tiling the plane with at least three tiles at each vertex belongs to one of Reinhardt's three families~\cite{r6}. They also found seven types whose non-Reinhardt members admit exactly one layer under the edge-to-edge and degree-three restrictions, making them candidates for Heesch number~$1$.
	
	The hat and the Spectre tile the plane only nonperiodically~\cite{r14,r15}. Smith et al.~\cite[p.~48]{r14} observed that the minimum number of sides of an aperiodic polygonal monotile lies between five and thirteen. Can a pentagon force nonperiodicity? We prove that every tileable simple pentagon admits a periodic tiling, raising the lower bound to six.
	
	We use the type numbers in Rao's Table~2~\cite{r1} for the classical convex families and the notation of Table~\ref{tab:systems} for our families. The correspondence below concerns their convex members. Reinhardt~\cite[Part~II, \S2, pp.~77--79]{r6} listed five pentagon types in 1918 in his study of edge-to-edge tilings. The five families traditionally attributed to Reinhardt (Types~1--5) correspond in order to $5_{1+0}$, $5_{1+1}$, $5_{3+2}^{10}$, $5_{2+2}^{2}$ and $5_{2+2}^{5}$. In 1968 Kershner~\cite{r7} added three (Types~6--8), namely $5_{2+3}^{1}$, $5_{2+3}^{4}$ and $5_{2+3}^{6}$, and declared the list complete.
	
	After Gardner's 1975 article~\cite{gardner-tilings}, James discovered \hyperref[sys:shape-3-2-2]{$5_{3+2}^{2}$} (Type~10)~\cite{r3,r8}. Rice found four families, \hyperref[sys:shape-2-3-2]{$5_{2+3}^{2}$}, \hyperref[sys:shape-3-2-5]{$5_{3+2}^{5}$}, \hyperref[sys:shape-3-2-6]{$5_{3+2}^{6}$} and \hyperref[sys:shape-3-2-8]{$5_{3+2}^{8}$} (Types~9, 11, 12 and~13, respectively)~\cite{r3,r8}. Stein discovered \hyperref[sys:shape-3-3]{$5_{3+3}$} (Type~14) in 1985~\cite{r2}. In 2015 Mann, McLoud-Mann and Von Derau~\cite{r3} found \hyperref[sys:shape-4-3]{$5_{4+3}$} (Type~15) in a tiling by congruent three-tile clusters.
	
	Hirschhorn and Hunt~\cite{hirschhorn-hunt} and later Bagina~\cite{r10} classified the equilateral convex pentagons that tile the plane. Each belongs to at least one of Types~1, 2 and~7. Bagina~\cite{bagina2011,bagina2012} and Sugimoto~\cite{sugimoto-edge-iii} independently showed that every convex pentagon admitting an edge-to-edge tiling belongs to at least one of Types~1, 2 and~4--9 (see also~\cite[Theorem~1 and footnote~5]{sugimoto-fifteen}). In 2017 Rao~\cite{r1} reduced the general convex case to $371$ classes of vertex angle equations and proved that the fifteen families exhaust the list.
	
	Heesch and Kienzle~\cite[\S5.3, Table~12 on p.~85 and Table~13 on p.~91]{heesch-kienzle} tabulated ten types of pentagonal monotiles in 1963. The convex members of their types P5-1, P5-3, P5-8, P5-9 and P5-10 correspond to Types 1, 2, 5, 4 and 3, respectively. The remaining five types are necessarily concave. After relabelling, P5-2 and P5-4 correspond to the $2\pi$ branches of $5_{1+0}$ and $5_{1+1}$, respectively, while P5-5, P5-6 and P5-7 correspond to $5_{2+2}^{4}$, $5_{2+2}^{1}$ and $5_{2+2}^{3}$ in Table~\ref{tab:systems}, with $\alpha_4=60^\circ,90^\circ,120^\circ$, respectively.
	
	In 1978 Gr\"unbaum and Shephard~\cite[p.~543 and Theorem~3]{gs-isohedral} distinguished $48$ refined types of isohedral tilings by nonconvex pentagons under the condition that the intersection of any two tiles is contained in a side of each. In 1981 Schattschneider~\cite{r4} distinguished tilings with and without vertices at which two corners fill a full turn. She reported that nine of the thirteen convex types then known also admit concave realisations. In the numbering used here these are Types~1, 2, 4--9 and~13.
	
	Scherphuis studied the symmetries of pentagon tilings~\cite{r16} and listed seventeen nonconvex types in his \href{https://www.jaapsch.net/tilings/nonconvex.htm\#ncpentagon}{online catalogue}~\cite{jaap-nonconvex}. His \href{https://www.jaapsch.net/tilings/applet.htm}{\emph{Tiling Viewer}} illustrates these types. Several entries belong to the same family in Table~\ref{tab:systems} (Section~\ref{sec:family-membership}).
	
	Sugimoto~\cite[Table~3 and Figures~23--28]{r12} used rhombus tilings to construct rotationally symmetric tilings by concave members of \hyperref[sys:shape-1-1]{$5_{1+1}$} with $\alpha_3+\alpha_5=\pi$. He also studied tilings obtained from several kinds of rhombi~\cite{r13}.
	
	Nineteen of our twenty-five families admit concave pentagons. Nine also have convex members. Of the ten exclusively concave families, eight occur in Scherphuis's catalogue. The other two, \hyperref[sys:shape-2-3-3]{$5_{2+3}^{3}$} and \hyperref[sys:shape-3-2-1]{$5_{3+2}^{1}$}, are, to our knowledge, new. Each depends on one shape parameter. The decisive side relations were
	\[
	5_{2+3}^{3}:\quad l_2=l_4+l_5,\qquad\qquad
	5_{3+2}^{1}:\quad l_3=l_1+l_5 .
	\]
	Using these relations, we constructed periodic tilings with eight and six tiles per fundamental domain, respectively (Figure~\ref{fig:tilings} and Section~\ref{sec:family-membership}).
	
	How can a tiling force an equality of lengths before we know the shape of the tile? Our supply--demand algorithm starts with an arbitrary tiling. We adapt Rao's enumeration to the angle equations generated by vertex types of positive frequency in expanding disks (Section~\ref{sec:angles}). Each tile supplies one occurrence of each labelled corner and one of each labelled side endpoint.
	
	Suppose two sides start together and one is shorter. Its far end requires a corner on the longer side. Several contacts that are possible separately may require more such corners than the tiles supply. Counting both ends of every shared segment gives linear constraints on the contact frequencies. To test whether a length relation is forced, we forbid the contacts that require it. If the remaining contacts cannot balance, the relation holds in every tiling of the branch (Section~\ref{sec:supply}).
	
	A feasible balance may still force some frequencies to vanish. If the surviving vertex types fail to generate the prescribed angle equations, a rank test eliminates the branch. Sections~\ref{sec:classification} and~\ref{sec:worked-avc164} combine these tests with closure and simplicity and illustrate the algorithm on one system of vertex angle equations.
	
	The balance and rank tests do not depend on the number of sides. They apply to monohedral tilings by simple geodesic polygons with no $\pi$-angle in the Euclidean plane and on closed surfaces, and more generally under the frequency hypotheses of Proposition~\ref{prop:polygon-method}. The geometric tests must be adapted to the surface.
	
	For a fixed tileable pentagon, a further question is how many distinct tilings of the plane it admits up to isometry. Sugimoto and Ogawa~\cite[p.~78, Figure~3]{sugimoto-ogawa-2000} used reflections to obtain infinitely many tiling patterns from a single Type~6 convex pentagon. Sugimoto~\cite[Figures~7(c) and~8]{sugimoto-fifteen} illustrates how an additional side-length equality can allow different strip arrangements and how a single convex pentagon can admit nonperiodic tilings. We prove that, without assuming periodicity, a generic tileable pentagon admits a unique tiling up to isometry in twenty families and $2^{\aleph_0}$ pairwise noncongruent tilings in the other five.
	
	We construct a tilewise continuous deformation from the regular triangular tiling to the square tiling through strictly convex pentagons belonging to both $5_{1+0}$ and $5_{1+1}$ (Corollary~\ref{cor:regular-path}). The deformation continues to the regular hexagonal tiling through centrally symmetric hexagons. Figure~\ref{fig:regular-limits} illustrates another transition from triangles to squares in $5_{2+3}^{2}$, in which the tiles pass from concave pentagons through quadrilaterals to convex pentagons.
	
	Can the pentagon deform while its period lattice remains fixed? Of the twenty-five families, nine have a constant marked period ratio in our constructions, yet seven of them admit continuous deformations of the pentagon. For example, in $5_{3+2}^{8}$ the period ratio remains $3\mathrm i$ as the pentagon varies. In the two rigid families $5_{3+3}$ and $5_{4+3}$ (Types~14 and~15), both the pentagon and the marked fundamental domain are fixed up to similarity. The three corresponding complex tori are pairwise non-isogenous. The first is a three-sheeted cover of the square torus, while the other two have transcendental $j$-invariants. For $5_{3+3}$, the discriminant $768153$ of a binary quadratic form is also the least degree of an isogeny to the complex conjugate torus (Sections~\ref{sec:attainable-domains} and~\ref{sec:period-arithmetic}).
	
	Section~\ref{sec:tiling-counts} proves Theorem~\ref{thm:tiling-counts} on the number of tilings (see Appendix~\ref{app:uniqueness} for the individual cases) and Theorem~\ref{thm:periodicity} on periodicity. Section~\ref{sec:tiling-moduli} describes the shapes in all twenty-five families, determines the attainable shapes of their marked fundamental parallelograms and studies their deformations with a fixed fundamental domain. Section~\ref{sec:open-problems} discusses the extension to polygons with more sides.

	\subsection{The prototile and the main results}
	Identify the Euclidean plane with $\mathbb C$. Throughout this paper, by a \emph{simple pentagon} we mean a pentagon in which nonadjacent sides are disjoint, adjacent sides meet only at their common endpoint, and no interior angle equals $\pi$. Let $T_\ast=S_1S_2S_3S_4S_5$ be a simple pentagon with vertices $S_1,\ldots,S_5\in\mathbb C$ listed counterclockwise. Denote its interior angles by $\alpha_i$ and side lengths by $l_i=|S_iS_{i+1}|$, with indices taken modulo five. We normalise the perimeter to one, so that
	
	\begin{equation}\label{eq:normalize}
		0<\alpha_i<2\pi,\quad \alpha_i\ne\pi,\quad \sum_{i=1}^5\alpha_i=3\pi,
		\qquad l_i>0,\qquad \sum_{i=1}^5l_i=1 .
	\end{equation}
	\begin{figure}[htbp]\centering
		\begin{tikzpicture}[scale=.93, every node/.style={font=\small,inner sep=1.3pt},line join=round,
			interior/.style={draw=teal!70!black,line width=.45pt,angle radius=3.8mm,angle eccentricity=1.6}]
			\foreach \dx/\yy/\xx in {0/2.9/1.8,6.4/1.14/1.9}{
				\begin{scope}[xshift=\dx cm]
					\coordinate (a) at (0,0); \coordinate (b) at (3.5,0); \coordinate (c) at (4.12,2.05);
					\coordinate (d) at (\xx,\yy); \coordinate (e) at (-.40,2.15);
					\filldraw[fill=teal!6,draw=black!75,thick] (a)--(b)--(c)--(d)--(e)--cycle;
					\foreach \pt/\lab/\pos in {a/1/below left,b/2/below right,c/3/right,e/5/left}
					{\node[\pos] at (\pt) {$S_{\lab}$};}
					\node[above,yshift=2.5pt] at (d) {$S_4$};
					\path (a)--node[below] {$l_1$} (b)--node[right] {$l_2$} (c)
					--node[above,yshift=1.5pt] {$l_3$} (d)--node[above,yshift=1.5pt] {$l_4$} (e)--node[left] {$l_5$} (a);
					\pic[interior,"$\alpha_1$"] {angle=b--a--e};
					\pic[interior,"$\alpha_2$"] {angle=c--b--a};
					\pic[interior,"$\alpha_3$"] {angle=d--c--b};
					\pic[interior,"$\alpha_4$"] {angle=e--d--c};
					\pic[interior,"$\alpha_5$"] {angle=a--e--d};
			\end{scope}}
		\end{tikzpicture}
		\caption{Labels for convex and concave pentagons.}\label{fig:labels}
	\end{figure}
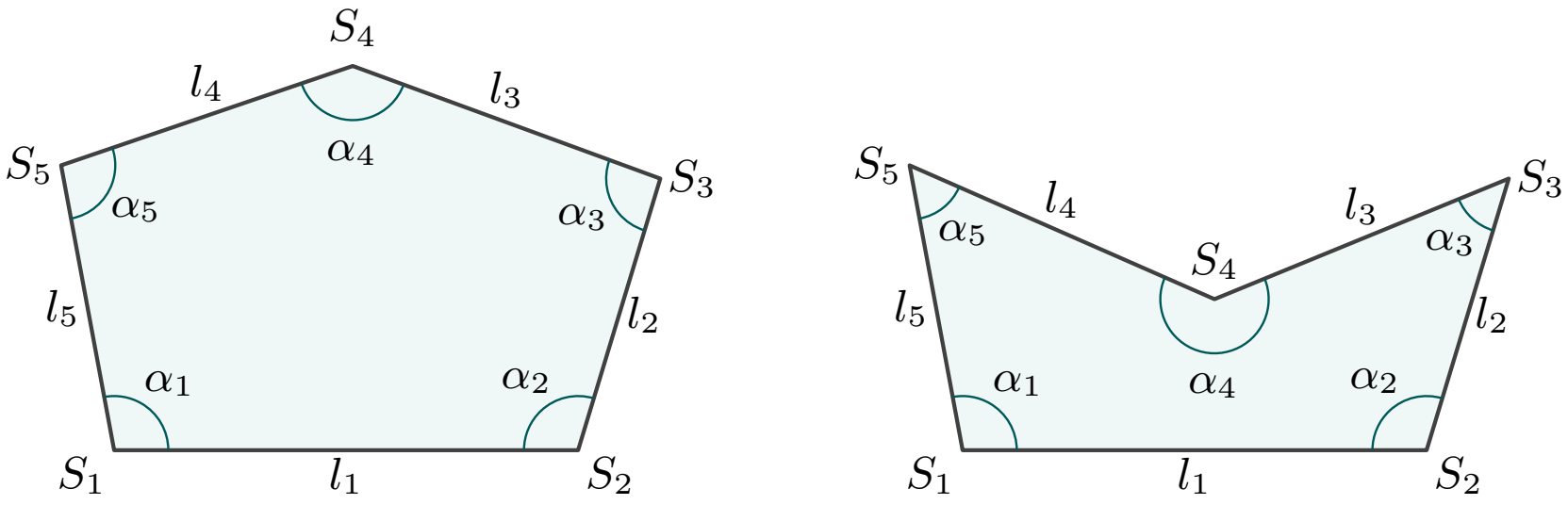
	\begin{mainthm}[Classification]\label{thm:main}
		A simple pentagon $P$ tiles the plane, with reflections allowed, if and only if it belongs, up to similarity and dihedral relabelling, to one of the twenty-five families in Table~\ref{tab:systems}. Each family contains a pentagon that belongs to no other family on the list under any dihedral relabelling.
	\end{mainthm}
	
	Figure~\ref{fig:tilings} illustrates periodic tilings and their fundamental domains for all twenty-five families in Table~\ref{tab:systems}.
	
	For a fixed pentagon $P$, let $\mathcal T(P)$ denote the set of all tilings of the plane by congruent copies of $P$, periodic or not, up to isometry. In each branch, \emph{generic} means outside a set of Lebesgue measure zero in the shape parameters of Table~\ref{tab:dimensions} (Appendix~\ref{app:moduli}). For a rigid family, we take its unique shape.
	
	\begin{theorem}[Number of tilings]\label{thm:tiling-counts}
		For a generic tileable pentagon $P$ in each family,
		\[
		\#\mathcal T(P)=
		\begin{cases}
			1 & \text{in twenty families},\\[2pt]
			2^{\aleph_0} & \text{in the other five families}.
		\end{cases}
		\]
		The five families in the second case are $5_{2+2}^{1}$, $5_{2+2}^{3}$, $5_{2+2}^{4}$, $5_{2+3}^{1}$ and $5_{3+2}^{10}$.
	\end{theorem}
	
	\noindent\textit{Remark.}
	In the constructions of Section~\ref{sec:tiling-counts}, the first two of these five families yield squares and equilateral triangles, respectively. Their subdivisions can be chosen independently, and adjacent strips can slide continuously along their straight boundaries. In the other three cases, zigzag boundaries prevent continuous sliding. The independent choices concern the subdivision of each regular hexagon in $5_{2+2}^{4}$ and $5_{3+2}^{10}$, and the order of the two strips in each pair in $5_{2+3}^{1}$.

	\newtheorem*{edgecorollary}{Corollary to Theorem~\ref{thm:tiling-counts}}
	\begin{edgecorollary}[Edge-to-edge tilings]
		In exactly ten of the twenty-five families, a generic member admits an edge-to-edge tiling, in which no corner of a tile lies in the relative interior of a side of another tile. In each case the tiling can be chosen periodic.
		
		Six of these families contain both convex and concave pentagons, namely
		\[
		5_{2+2}^{j}\quad(j=2,5),\qquad
		5_{2+3}^{j}\quad(j=1,2,4,6).
		\]
		The other four contain only concave pentagons, namely
		\[
		5_{2+2}^{j}\quad(j=1,3,4),\qquad
		5_{2+3}^{5}.
		\]
	\end{edgecorollary}
	
	\noindent\textit{Remark.}
	The convex members of the first six families in the corollary correspond precisely to Types~4--9. Types~1 and~2 admit edge-to-edge tilings only for special parameter values and hence are excluded from the generic count above (see~\cite[Theorem~1 and Figure~2]{sugimoto-fifteen}).
	
	For example, the pentagons $P_r$ in Corollary~\ref{cor:regular-path} satisfy
	\[
	P_r\in 5_{1+0}\cap 5_{1+1},\qquad 0<r<1.
	\]
	All five tilings in the lower row of Figure~\ref{fig:regular-limits} are edge-to-edge. The three middle panels illustrate strictly convex pentagons belonging to both Types~1 and~2, while the first and last panels show the regular triangular and square tilings, respectively.
	
	A tiling is \emph{isohedral} if its full symmetry group acts transitively on the tiles. We record without proof that a generic tileable pentagon admits an isohedral tiling in exactly eight of the twenty-five families, namely $5_{1+0}$, $5_{1+1}$, $5_{2+2}^{j}$ ($1\leq j\leq 5$) and $5_{3+2}^{10}$.
	
	These eight families correspond precisely to the ten pentagon types of Heesch and Kienzle~\cite[\S5.3, Table~12]{heesch-kienzle}, with P5-1 and P5-2 combined into one family and P5-3 and P5-4 into another.
	
	\begin{theorem}[Periodicity]\label{thm:periodicity}
		Every simple pentagon that tiles the plane admits a periodic tiling with $N\leq 12$ tile orbits under a suitable rank-two lattice of translations. In the constructions of Figure~\ref{fig:tilings}, $N=12$ only for $5_{4+3}$ and $N\leq 8$ for all other families.
	\end{theorem}
	
	\begin{corollary}\label{cor:pentagon-periodicity}
		No simple pentagon is an aperiodic monotile.
	\end{corollary}
	
	Of the twenty-five families in Table~\ref{tab:systems}, six have only convex members, nine have both convex and concave members, and ten have only concave members. The convex members of the first two groups form the fifteen families in Rao's classification~\cite[Section~4 and Table~2]{r1}.
	
	\subsection{Pentagon families and their fundamental domains}
	\label{sec:overview}
	
	\leavevmode
	In the notation $5_{a+b}^{j}$ of Table~\ref{tab:systems}, $a$ and $b$ are the ranks of the angle and side-length equations, respectively. The superscript $j$ numbers the families with the same pair $(a,b)$ in the order listed. We order the families by increasing $a+b$, then by increasing $a$, and then by the shape of the chosen fundamental domain (general parallelogram, rectangle, square, $60^\circ$ rhombus). Within each group we compare the sums of the coefficients of $\alpha_1,\ldots,\alpha_5,l_1,\ldots,l_5$ in that order, counting both sides as printed and putting larger sums first. To break ties we compare terms in the order displayed, giving priority to smaller indices and, for the same symbol, to larger coefficients, including those of $\pi$. Interestingly, apart from Types~3 and~9, the classical convex families appear in Table~\ref{tab:systems} in the same order
	as in Rao's Table~2~\cite{r1}.
	
	The column $\dim$ gives the dimension $d$ of the shape space of each family (Proposition~\ref{prop:marked-charts}). The column \emph{Domain} indicates the shape of the fundamental parallelogram spanned by the chosen ordered basis of periods, and $N$ is the number of tile orbits under the corresponding translation lattice. The last column, $\dim'$, gives the number of free shape parameters remaining when the marked fundamental parallelogram is fixed up to orientation-preserving similarity.
	
	\newcommand{\atlasdomain}[1]{\tikz[x=1em,y=1em,baseline=.1em,line width=.53pt]{\path[use as bounding box] (0,0) rectangle (1.34,.72);
			\if P#1\draw (.024,.048)--(.996,.048)--(1.315,.669)--(.343,.669)--cycle;\fi
			\if R#1\draw (.048,.048) rectangle (1.29,.669);\fi
			\if S#1\draw (.335,.024) rectangle (1.004,.693);\fi
			\if H#1\draw (.048,.358)--(.669,.717)--(1.29,.358)--(.669,0)--cycle;\fi}}
	
	\begin{familytable}
		{{Defining equations and fundamental domains. The two new families are in bold.}}
		{tab:systems}{@{\extracolsep{\fill}\hspace{.95em}}llcccc}
		Family & Angle equations & Side-length equations & $\dim$ & Domain & $N$ & $\dim'$\\
		\midrule
		\hyperref[sys:shape-1-0]{$5_{1+0}$} & $\alpha_4+\alpha_5\in\{\pi,2\pi\}$ & --- & 5 & \atlasdomain{P} & $2$ & 3\\
		\addlinespace[3.4pt]
		\hyperref[sys:shape-1-1]{$5_{1+1}$} & $\alpha_3+\alpha_5\in\{\pi,2\pi\}$ & $l_3=l_5$ & 4 & \atlasdomain{R} & $4$ & 3\\
		\addlinespace[3.4pt]
		\hyperref[sys:shape-2-2-1]{$5_{2+2}^{1}$} & $\alpha_3+\alpha_5=2\pi,\;\alpha_4=\pi/2$ & $l_2=l_5,\;l_3=l_4$ & 2 & \atlasdomain{S} & $4$ & 2\\
		\hyperref[sys:shape-2-2-2]{$5_{2+2}^{2}$} & $\alpha_3=\alpha_5=\pi/2$ & $l_2=l_3,\;l_4=l_5$ & 2 & \atlasdomain{S} & $4$ & 2\\
		\hyperref[sys:shape-2-2-3]{$5_{2+2}^{3}$} & $\alpha_3+\alpha_5=2\pi,\;\alpha_4=2\pi/3$ & $l_2=l_5,\;l_3=l_4$ & 2 & \atlasdomain{H} & $6$ & 2\\
		\hyperref[sys:shape-2-2-4]{$5_{2+2}^{4}$} & $\alpha_3+\alpha_5=2\pi,\;\alpha_4=\pi/3$ & $l_2=l_5,\;l_3=l_4$ & 2 & \atlasdomain{H} & $6$ & 2\\
		\hyperref[sys:shape-2-2-5]{$5_{2+2}^{5}$} & $\alpha_3=\pi/3,\;\alpha_5=2\pi/3$ & $l_2=l_3,\;l_4=l_5$ & 2 & \atlasdomain{H} & $6$ & 2\\
		\addlinespace[3.4pt]
		\hyperref[sys:shape-2-3-1]{$5_{2+3}^{1}$} & $2\alpha_2=\alpha_4,\;\alpha_2+\alpha_5=\pi$ & $l_1=l_2,\;l_3=l_4=l_5$ & 1 & \atlasdomain{P} & $4$ & 0\\
		\hyperref[sys:shape-2-3-2]{$5_{2+3}^{2}$} & $2\alpha_1+\alpha_3=2\pi,\;\alpha_4+2\alpha_5=2\pi$ & $l_1=l_2=l_3=l_4$ & 1 & \atlasdomain{R} & $8$ & 0\\
		\hyperref[sys:shape-2-3-3]{$\bm{5_{2+3}^{3}}$} & $\alpha_1+\alpha_3=2\pi,\;\alpha_2=\alpha_5$ & $l_1=l_2,\;l_2=l_4+l_5,\;l_3=l_5$ & 1 & \atlasdomain{R} & $8$ & 0\\
		\hyperref[sys:shape-2-3-4]{$5_{2+3}^{4}$} & $\alpha_1+2\alpha_3=2\pi,\;\alpha_4+2\alpha_5=2\pi$ & $l_1=l_3=l_4=l_5$ & 1 & \atlasdomain{R} & $8$ & 0\\
		\hyperref[sys:shape-2-3-5]{$5_{2+3}^{5}$} & $\alpha_2+\alpha_3+2\alpha_4=2\pi,\;\alpha_2+\alpha_5=2\pi$ & $l_1=l_3=l_5,\;l_2=l_4$ & 1 & \atlasdomain{R} & $8$ & 0\\
		\hyperref[sys:shape-2-3-6]{$5_{2+3}^{6}$} & $2\alpha_2+\alpha_3=2\pi,\;\alpha_4+2\alpha_5=2\pi$ & $l_1=l_2=l_3=l_4$ & 1 & \atlasdomain{R} & $8$ & 0\\
		\addlinespace[3.4pt]
		\hyperref[sys:shape-3-2-1]{$\bm{5_{3+2}^{1}}$} & $\alpha_1+2\alpha_2=\pi,\;\alpha_2+\alpha_3=\pi/2,\;\alpha_5=\pi/2$ & $l_1+l_5=l_3,\;l_4=l_5$ & 1 & \atlasdomain{P} & $6$ & 0\\
		\hyperref[sys:shape-3-2-2]{$5_{3+2}^{2}$} & $\alpha_1+2\alpha_2=2\pi,\;2\alpha_3+\alpha_4=2\pi,\;\alpha_5=\pi/2$ & $l_1+l_3=l_4=l_5$ & 1 & \atlasdomain{P} & $6$ & 0\\
		\hyperref[sys:shape-3-2-3]{$5_{3+2}^{3}$} & $\alpha_1=2\alpha_2,\;\alpha_1+\alpha_4=2\pi,\;\alpha_3=\pi/2$ & $l_1=2l_3,\;l_4=l_5$ & 1 & \atlasdomain{R} & $8$ & 0\\
		\hyperref[sys:shape-3-2-4]{$5_{3+2}^{4}$} & $\alpha_1+\alpha_4=2\pi,\;\alpha_1=2\alpha_5,\;\alpha_3=\pi/2$ & $l_1+l_5=2l_3,\;l_4=l_5$ & 1 & \atlasdomain{R} & $8$ & 0\\
		\hyperref[sys:shape-3-2-5]{$5_{3+2}^{5}$} & $\alpha_1+2\alpha_2=2\pi,\;\alpha_3+2\alpha_4=2\pi,\;\alpha_5=\pi/2$ & $l_1=l_2=l_3+2l_5$ & 1 & \atlasdomain{R} & $8$ & 0\\
		\hyperref[sys:shape-3-2-6]{$5_{3+2}^{6}$} & $\alpha_1+2\alpha_2=2\pi,\;\alpha_3+2\alpha_4=2\pi,\;\alpha_5=\pi/2$ & $l_1+l_3=l_2=2l_5$ & 1 & \atlasdomain{R} & $8$ & 0\\
		\hyperref[sys:shape-3-2-7]{$5_{3+2}^{7}$} & $\alpha_1=\pi/2,\;\alpha_3+\alpha_5=2\pi,\;2\alpha_4=\alpha_5$ & $l_2=2l_5,\;l_3=l_4$ & 1 & \atlasdomain{R} & $8$ & 0\\
		\hyperref[sys:shape-3-2-8]{$5_{3+2}^{8}$} & $\alpha_1=\alpha_4,\;\alpha_3=\alpha_5=\pi/2$ & $l_1=2l_2=2l_3$ & 1 & \atlasdomain{R} & $8$ & 1\\
		\hyperref[sys:shape-3-2-9]{$5_{3+2}^{9}$} & $2\alpha_2=\alpha_5,\;\alpha_3+\alpha_5=2\pi,\;\alpha_4=\pi/2$ & $l_2=2l_3+l_5,\;l_3=l_4$ & 1 & \atlasdomain{R} & $8$ & 0\\
		\hyperref[sys:shape-3-2-10]{$5_{3+2}^{10}$} & $\alpha_2=\alpha_4=\alpha_5=2\pi/3$ & $l_1=l_2,\;l_3+l_5=l_4$ & 1 & \atlasdomain{H} & $3$ & 1\\
		\addlinespace[3.4pt]
		\hyperref[sys:shape-3-3]{$5_{3+3}$} & $\alpha_1+2\alpha_2=2\pi,\;\alpha_3+2\alpha_4=2\pi,\;\alpha_5=\pi/2$ & $l_1=l_2=2l_3=2l_5$ & 0 & \atlasdomain{P} & $6$ & 0\\
		\addlinespace[3.4pt]
		\hyperref[sys:shape-4-3]{$5_{4+3}$} & \begin{tabular}{@{}l@{}}$2\alpha_1+\alpha_4=2\pi,\;2\alpha_2+\alpha_5=2\pi,$\\
			$\alpha_3+2\alpha_4=2\pi,\;\alpha_5=\pi/2$\end{tabular} & $2l_2=l_3,\;l_2=l_4=l_5$ & 0 & \atlasdomain{R} & $12$ & 0\\
	\end{familytable}
	
	\noindent\textit{Remark.}
	The two branches of $5_{1+0}$ have distinct sets of candidate full vertex types (Table~\ref{tab:avc-index}) and are traditionally treated as separate families (P5-1 and P5-2 in Heesch and Kienzle~\cite[\S5.3, Table~12]{heesch-kienzle}). The same holds for $5_{1+1}$ (P5-3 and P5-4). We count each pair as one family because Appendix~\ref{sec:mod-high} gives a continuous deformation of both the pentagon and its tiling from one branch to the other with the periods fixed. At the transition, side~3 collapses in $5_{1+0}$ and side~2 collapses in $5_{1+1}$, leaving a quadrilateral. On each branch the tiling is unique up to isometry for a generic pentagon (Section~\ref{sec:count-strip} and Appendices~\ref{app:count-10} and~\ref{app:count-11}).
	\par
	
	{
		\makeatletter
		\let\atlas@makecaption\@makecaption
		\def\@makecaption{\@tempcnta=64\relax\atlas@makecaption}
		\newcommand{\continuedtilings}{
			\@makecaption{\fnum@figure}{Periodic tilings and fundamental domains in the order of Table~\ref{tab:systems} \textit{(continued)}.}}
		\makeatother
		\newcommand{\tilingpanel}[2]{\vbox{\hsize=.32\linewidth\offinterlineskip
				\hbox{#1}\kern3.5pt
				\hbox to \hsize{\hfil\normalsize\strut #2\hfil}}}
		\newcommand{\tilingrow}[3]{\hbox to \linewidth{#1\hfil#2\hfil#3}}
		\begin{figure}[htbp]
			\centering
			\caption{{Periodic tilings and fundamental domains in the order of Table~\ref{tab:systems}.}}
			\label{fig:tilings}
			\bookmark[level=3,dest=figure.\theHfigure]{Figure \thefigure. Periodic tilings (1 of 2)}
			
			\kern4pt
			\vbox{\offinterlineskip
				\tilingrow{\tilingpanel{\includegraphics[width=\hsize]{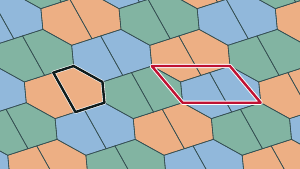}}{\hyperref[sys:shape-1-0]{$5_{1+0}$}\enspace$\alpha_4+\alpha_5=\pi$\enspace\textit{convex}}}{\tilingpanel{\includegraphics[width=\hsize]{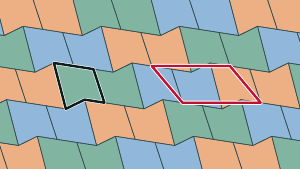}}{\hyperref[sys:shape-1-0]{$5_{1+0}$}\enspace$\alpha_4+\alpha_5=\pi$\enspace\textit{concave}}}{\tilingpanel{\includegraphics[width=\hsize]{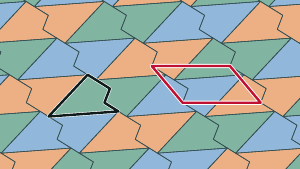}}{\hyperref[sys:shape-1-0]{$5_{1+0}$}\enspace$\alpha_4+\alpha_5=2\pi$\enspace\textit{concave}}}
				\kern13pt
				\tilingrow{\tilingpanel{\includegraphics[width=\hsize]{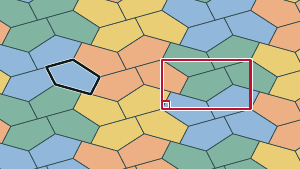}}{\hyperref[sys:shape-1-1]{$5_{1+1}$}\enspace$\alpha_3+\alpha_5=\pi$\enspace\textit{convex}}}{\tilingpanel{\includegraphics[width=\hsize]{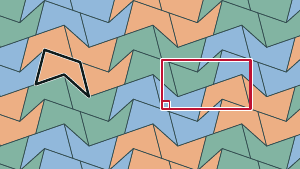}}{\hyperref[sys:shape-1-1]{$5_{1+1}$}\enspace$\alpha_3+\alpha_5=\pi$\enspace\textit{concave}}}{\tilingpanel{\includegraphics[width=\hsize]{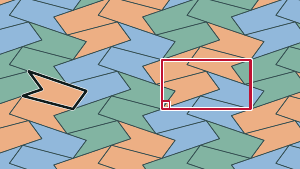}}{\hyperref[sys:shape-1-1]{$5_{1+1}$}\enspace$\alpha_3+\alpha_5=2\pi$\enspace\textit{concave}}}
				\kern13pt
				\tilingrow{\tilingpanel{\includegraphics[width=\hsize]{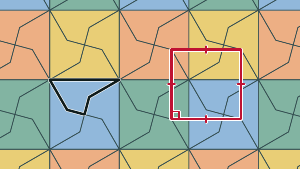}}{\hyperref[sys:shape-2-2-1]{$5_{2+2}^{1}$}}}{\tilingpanel{\includegraphics[width=\hsize]{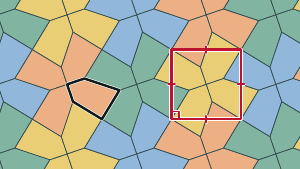}}{\hyperref[sys:shape-2-2-2]{$5_{2+2}^{2}$}\enspace\textit{convex}}}{\tilingpanel{\includegraphics[width=\hsize]{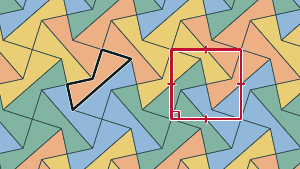}}{\hyperref[sys:shape-2-2-2]{$5_{2+2}^{2}$}\enspace\textit{concave}}}
				\kern13pt
				\tilingrow{\tilingpanel{\includegraphics[width=\hsize]{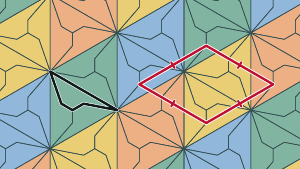}}{\hyperref[sys:shape-2-2-3]{$5_{2+2}^{3}$}}}{\tilingpanel{\includegraphics[width=\hsize]{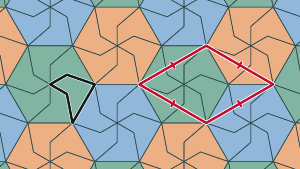}}{\hyperref[sys:shape-2-2-4]{$5_{2+2}^{4}$}}}{\tilingpanel{\includegraphics[width=\hsize]{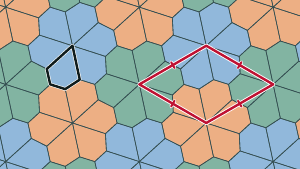}}{\hyperref[sys:shape-2-2-5]{$5_{2+2}^{5}$}\enspace\textit{convex}}}
				\kern13pt
				\tilingrow{\tilingpanel{\includegraphics[width=\hsize]{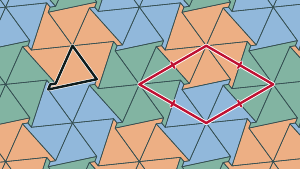}}{\hyperref[sys:shape-2-2-5]{$5_{2+2}^{5}$}\enspace\textit{concave}}}{\tilingpanel{\includegraphics[width=\hsize]{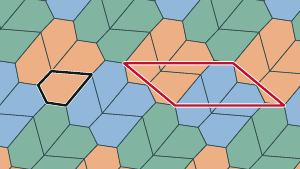}}{\hyperref[sys:shape-2-3-1]{$5_{2+3}^{1}$}\enspace\textit{convex}}}{\tilingpanel{\includegraphics[width=\hsize]{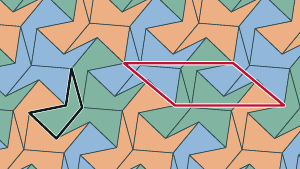}}{\hyperref[sys:shape-2-3-1]{$5_{2+3}^{1}$}\enspace\textit{concave}}}
				\kern13pt
				\tilingrow{\tilingpanel{\includegraphics[width=\hsize]{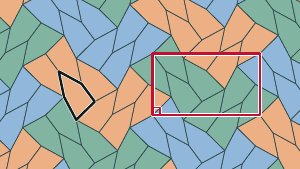}}{\hyperref[sys:shape-2-3-2]{$5_{2+3}^{2}$}\enspace\textit{convex}}}{\tilingpanel{\includegraphics[width=\hsize]{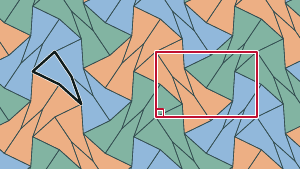}}{\hyperref[sys:shape-2-3-2]{$5_{2+3}^{2}$}\enspace\textit{concave}}}{\tilingpanel{\includegraphics[width=\hsize]{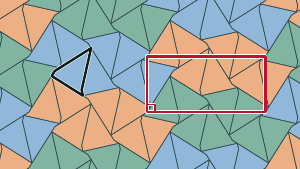}}{\hyperref[sys:shape-2-3-3]{$5_{2+3}^{3}$}}}
			}
		\end{figure}
		\begin{figure}[htbp]
			\centering
			\hypertarget{atlas-continued}{}
			\bookmark[level=3,dest=atlas-continued]{Figure \thefigure. Periodic tilings (2 of 2)}
			\continuedtilings
			
			\kern4pt
			\vbox{\offinterlineskip
				\tilingrow{\tilingpanel{\includegraphics[width=\hsize]{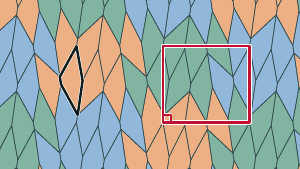}}{\hyperref[sys:shape-2-3-4]{$5_{2+3}^{4}$}\enspace\textit{convex}}}{\tilingpanel{\includegraphics[width=\hsize]{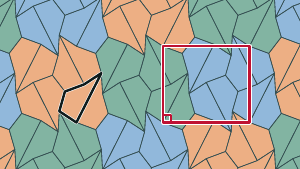}}{\hyperref[sys:shape-2-3-4]{$5_{2+3}^{4}$}\enspace\textit{concave}}}{\tilingpanel{\includegraphics[width=\hsize]{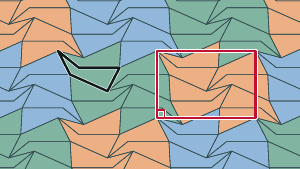}}{\hyperref[sys:shape-2-3-5]{$5_{2+3}^{5}$}}}
				\kern13pt
				\tilingrow{\tilingpanel{\includegraphics[width=\hsize]{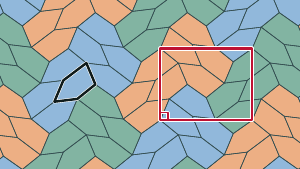}}{\hyperref[sys:shape-2-3-6]{$5_{2+3}^{6}$}\enspace\textit{convex}}}{\tilingpanel{\includegraphics[width=\hsize]{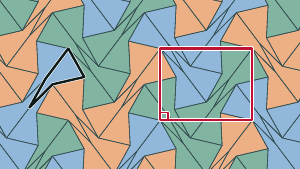}}{\hyperref[sys:shape-2-3-6]{$5_{2+3}^{6}$}\enspace\textit{concave}}}{\tilingpanel{\includegraphics[width=\hsize]{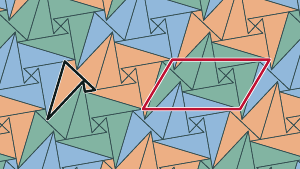}}{\hyperref[sys:shape-3-2-1]{$5_{3+2}^{1}$}}}
				\kern13pt
				\tilingrow{\tilingpanel{\includegraphics[width=\hsize]{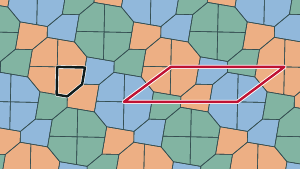}}{\hyperref[sys:shape-3-2-2]{$5_{3+2}^{2}$}}}{\tilingpanel{\includegraphics[width=\hsize]{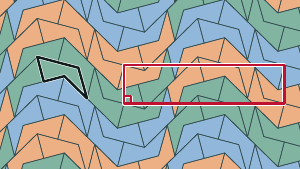}}{\hyperref[sys:shape-3-2-3]{$5_{3+2}^{3}$}}}{\tilingpanel{\includegraphics[width=\hsize]{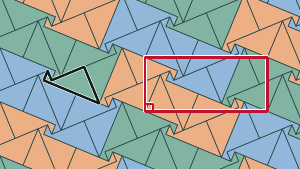}}{\hyperref[sys:shape-3-2-4]{$5_{3+2}^{4}$}}}
				\kern13pt
				\tilingrow{\tilingpanel{\includegraphics[width=\hsize]{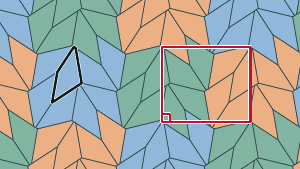}}{\hyperref[sys:shape-3-2-5]{$5_{3+2}^{5}$}}}{\tilingpanel{\includegraphics[width=\hsize]{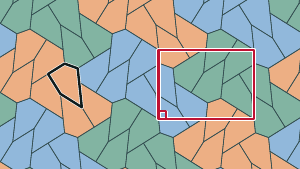}}{\hyperref[sys:shape-3-2-6]{$5_{3+2}^{6}$}}}{\tilingpanel{\includegraphics[width=\hsize]{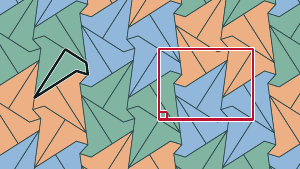}}{\hyperref[sys:shape-3-2-7]{$5_{3+2}^{7}$}}}
				\kern13pt
				\tilingrow{\tilingpanel{\includegraphics[width=\hsize]{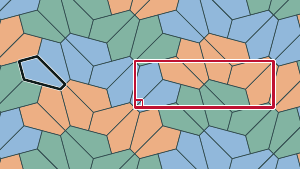}}{\hyperref[sys:shape-3-2-8]{$5_{3+2}^{8}$}\enspace\textit{convex}}}{\tilingpanel{\includegraphics[width=\hsize]{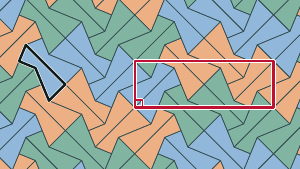}}{\hyperref[sys:shape-3-2-8]{$5_{3+2}^{8}$}\enspace\textit{concave}}}{\tilingpanel{\includegraphics[width=\hsize]{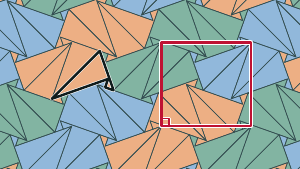}}{\hyperref[sys:shape-3-2-9]{$5_{3+2}^{9}$}}}
				\kern13pt
				\tilingrow{\tilingpanel{\includegraphics[width=\hsize]{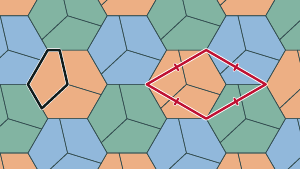}}{\hyperref[sys:shape-3-2-10]{$5_{3+2}^{10}$}}}{\tilingpanel{\includegraphics[width=\hsize]{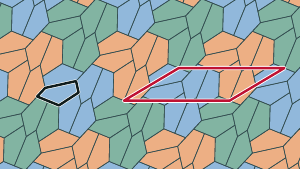}}{\hyperref[sys:shape-3-3]{$5_{3+3}$}}}{\tilingpanel{\includegraphics[width=\hsize]{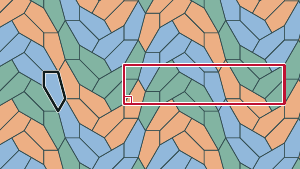}}{\hyperref[sys:shape-4-3]{$5_{4+3}$}}}
			}
		\end{figure}
	}
	
	In Figure~\ref{fig:tilings}, we choose congruent fundamental domains for the convex and concave examples of each family whenever possible. The only exception is $5_{2+3}^{2}$, for which the attainable aspect ratios of the fundamental rectangles in the convex and concave cases lie in disjoint intervals (Appendix~\ref{sec:mod-23}).
	
	For $5_{1+0}$ and $5_{1+1}$, the angle sums distinguish the two branches of each family. For $5_{1+0}$, the condition $S_3S_4\parallel S_5S_1$ is equivalent to $\alpha_4+\alpha_5\in\{\pi,2\pi\}$. For $5_{1+1}$, the conditions $l_3=l_5$ and $\alpha_3+\alpha_5\in\{\pi,2\pi\}$ hold under the same labelling of the vertices.
	
	The two concave examples of $5_{1+0}$ in Figure~\ref{fig:tilings} use the same tiling pattern. In each case, a tile and its image under the half-turn about the midpoint of $S_4S_5$ form a pair whose translates tile the plane.
	
	The six exclusively convex families are $5_{3+2}^{2}$, $5_{3+2}^{5}$, $5_{3+2}^{6}$, $5_{3+2}^{10}$, $5_{3+3}$ and $5_{4+3}$. In each case, the defining angle equations force all five interior angles to be less than $\pi$.
	
	A pentagon may satisfy the defining equations of more than one family. For each family, Table~\ref{tab:exclusive-pentagons} in Appendix~\ref{app:representatives} gives a representative that belongs to no other family under any of the ten dihedral relabellings described in Section~\ref{sec:family-membership}. Throughout this paper, decimal approximations are obtained by truncation.
	
	Which families admit a regular tiling as a limit? In taking a limit, delete zero-length sides, remove $\pi$-angles and cancel retraced segments within each limiting tile. Under this convention the regular triangular tiling arises in exactly eight families, namely $5_{1+0}$, $5_{1+1}$, $5_{2+2}^{4}$, $5_{2+2}^{5}$, $5_{2+3}^{2}$, $5_{2+3}^{3}$, $5_{2+3}^{5}$ and $5_{2+3}^{6}$. Exactly five families admit the square tiling as a limit, namely $5_{1+0}$, $5_{1+1}$, $5_{2+2}^{1}$, $5_{2+2}^{2}$ and $5_{2+3}^{2}$. These limits can be checked directly from the parameter ranges and vertex coordinates in Appendix~\ref{app:moduli} and illustrated using the interactive atlas (see~\cite{pentagon-data}).
	
	Among the one-dimensional families, only $5_{2+3}^{2}$ (Rice's Type~9) admits both limits. Its triangular limit requires the cancellation of a retraced segment. Can we join the two regular tilings through pentagons without any retracing?
	
	Kaplan~\cite[Figure~6]{kaplan-isohedral} illustrated continuous transitions between the three regular tilings of the plane, passing through trapezoids from triangles to squares. To the best of our knowledge, the following is the first example of a continuous deformation of monohedral tilings between two regular ones through strictly convex pentagons.
	
	We call a deformation \emph{tilewise continuous} if the tiles can be indexed by a fixed set so that each closed tile varies continuously in the Hausdorff metric.
	
	\begin{corollary}[From triangles to squares]\label{cor:regular-path}
		There is a tilewise continuous deformation from the regular triangular tiling to the square tiling through periodic monohedral tilings. Every intermediate prototile is a strictly convex pentagon in both $5_{1+0}$ and $5_{1+1}$.
	\end{corollary}
	\begin{proof}
		Figure~\ref{fig:regular-limits} compares two paths from the regular triangular tiling to the square tiling. The upper row follows $5_{2+3}^{2}$ as $\alpha_1$ increases from $60^\circ$ to $135^\circ$ (Appendix~\ref{sec:mod-23}). At $60^\circ$ the boundary runs from $S_3$ to $S_4$ and back to $S_5=S_3$. Cancelling this retraced segment leaves the triangle outlined in black. The pentagons pass from concave to convex through a quadrilateral at $90^\circ$, when $S_3$ is the midpoint of $S_2S_4$.
		
		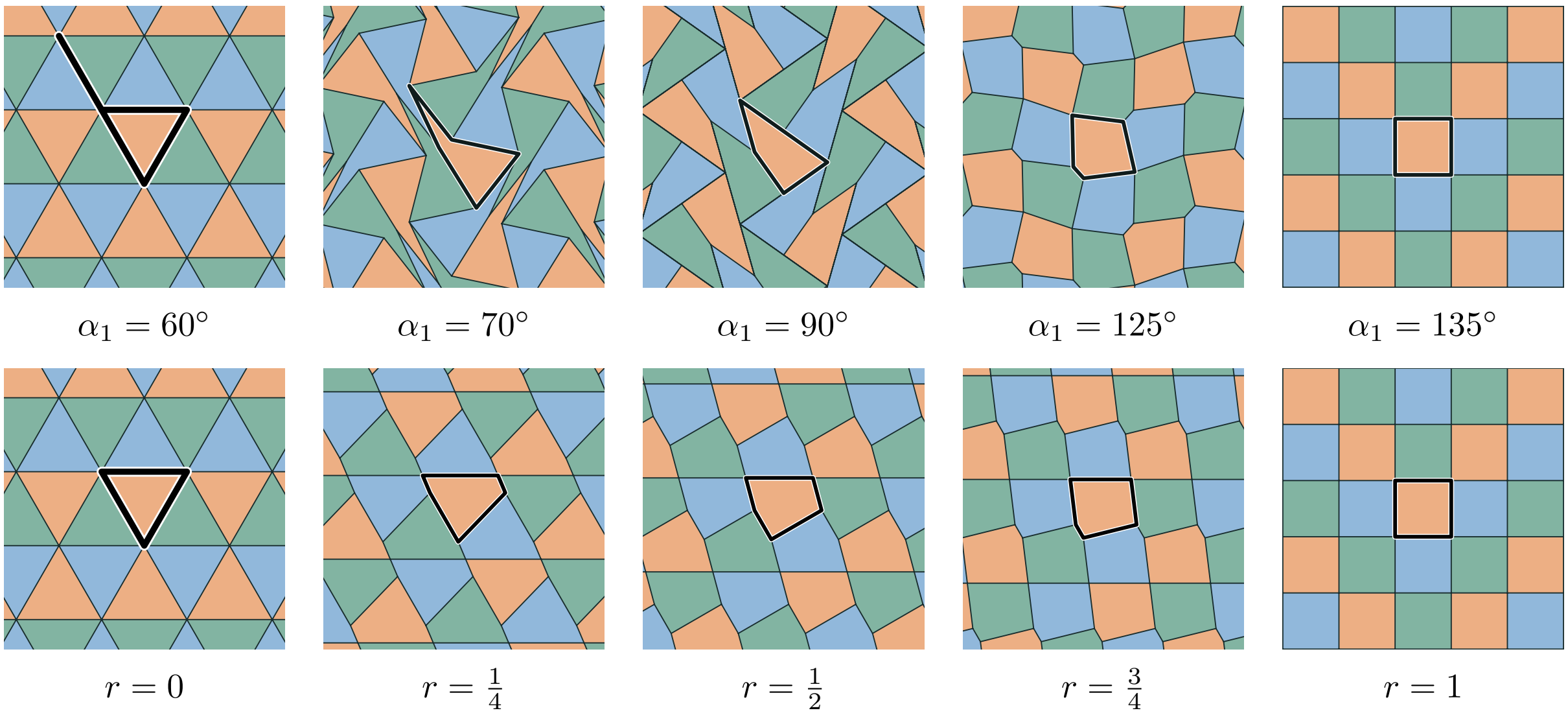
\begin{figure}[htbp]
			\centering
			\begin{tikzpicture}[x=.18\linewidth,y=.18\linewidth,line join=round,line cap=round]
				\node[anchor=south west,inner sep=0pt,outer sep=0pt] at (0,0) {\includegraphics[width=\linewidth]{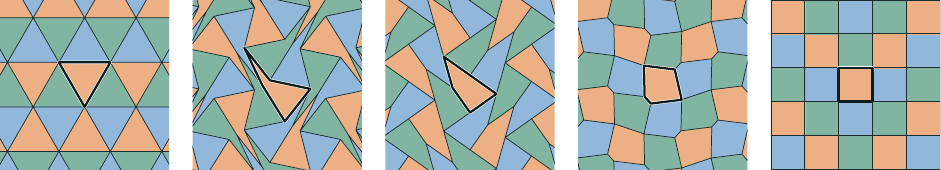}};
				\coordinate (S1) at (.5,.3683926);
				\coordinate (S2) at (.6519671,.6316074);
				\coordinate (S3) at (.3480329,.6316074);
				\coordinate (S4) at ($(S1)!2!(S3)$);
				\draw[white,line width=2.9pt] (S1)--(S2)--(S3)--cycle;
				\draw[white,line width=2.9pt] (S3)--(S4);
				\draw[black,line width=1.8pt] (S1)--(S2)--(S3)--cycle;
				\draw[black,line width=1.8pt] (S3)--(S4);
			\end{tikzpicture}\par
			\vspace{2pt}
			\newcommand{\limitangle}[1]{\makebox[.18\linewidth]{$\alpha_1=#1^\circ$}}
			\noindent\hbox to \linewidth{\limitangle{60}\hfil\limitangle{70}\hfil\limitangle{90}\hfil\limitangle{125}\hfil\limitangle{135}}
			\par\vspace{7pt}
			\includegraphics[width=\linewidth]{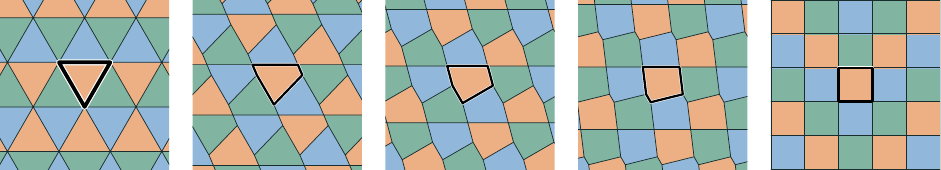}\par
			\vspace{2pt}
			\newcommand{\limitr}[1]{\makebox[.18\linewidth]{$r=#1$}}
			\noindent\hbox to \linewidth{\limitr{0}\hfil\limitr{\tfrac14}\hfil\limitr{\tfrac12}\hfil\limitr{\tfrac34}\hfil\limitr{1}}
			\caption{Two paths from the regular triangular tiling to the square tiling. The upper path requires cancellation of a retraced segment at the triangular limit. The lower path is tilewise continuous.}
			\label{fig:regular-limits}
		\end{figure}
		
		We construct the path in the lower row. Allow the scale to vary. Put $\zeta=e^{\mathrm i\pi/3}$ and, for $0\le r\le1$, take
		\[
		a=(1-r)\bar\zeta,\qquad
		\phi=\arg(1-a),\qquad
		w=\mathrm i r e^{\mathrm i\phi/2},\qquad
		P_r=(0,a,1,1+w,w).
		\]
		For $0<r<1$ we have $0<\phi<\pi/3$. The successive side directions are
		\[
		-\pi/3,\quad \phi,\quad \pi/2+\phi/2,\quad
		\pi,\quad 3\pi/2+\phi/2.
		\]
		All five exterior turns lie in $(0,\pi)$ and sum to $2\pi$. Moreover,
		\[
		l_3=l_5=r,\qquad
		\alpha_3+\alpha_5=\alpha_4+\alpha_5=\pi.
		\]
		Thus for $0<r<1$ the tile $P_r$ is strictly convex and belongs to $5_{1+0}\cap 5_{1+1}$ by Table~\ref{tab:systems}.
		
		As in Section~\ref{sec:period-maps}, take $P_r$ and its half-turn image under $z\mapsto1+2w-z$, and translate the pair by the lattice with basis $1,2w-a$. At the two endpoints only zero-length sides disappear. At $r=0$ the pair consists of two unit equilateral triangles sharing $[0,1]$. At $r=1$ it consists of two unit squares stacked vertically. The second period has positive imaginary part throughout. The half-turn interchanges the two translation orbits, so the tiling is isohedral. Keeping the two integer translation indices and the choice of tile fixed gives the claimed continuity.
	\end{proof}
	
	The deformation continues from squares to regular hexagons through centrally symmetric hexagons, as illustrated in Kaplan's supplementary animation \texttt{hex\_square.gif}~\cite{kaplan-isohedral}. The vertices and translation generators vary continuously, so each tile with fixed translation indices varies continuously in the Hausdorff metric. Identifying coincident squares at the join gives a tilewise continuous deformation linking all three regular tilings of the plane.
	
	\subsection{Shape parameters and period lattices}\label{sec:moduli}
	
	For each family in Table~\ref{tab:systems}, the shape space is the space of simple pentagons satisfying its defining conditions, labelled counterclockwise, modulo orientation-preserving similarities that respect the labels. Normalising the perimeter to one and taking $S_1=0$ and $S_2=l_1>0$ selects a unique representative of each class. This normalisation is continuous, so the quotient is homeomorphic to the space of normalised tuples in $\mathbb C^5$.
	
	Let $\varphi_j$ be the direction of side~$j$. Summing the exterior turns and then the side vectors gives
	\begin{equation}\label{eq:mod-reconstruct}
		\varphi_1=0,\qquad
		\varphi_j=\sum_{k=2}^j(\pi-\alpha_k)\quad(2\le j\le5),\qquad
		S_{i+1}=S_i+l_i e^{\mathrm i\varphi_i}\quad(1\le i\le5),\qquad S_6=S_1.
	\end{equation}
	
	\begin{prop}[Shape spaces of labelled pentagons]\label{prop:marked-charts}
		The shape space of each family in Table~\ref{tab:systems} is homeomorphic to a nonempty open subset of $\mathbb R^d$, where $d$ is given in the column labelled $\dim$ in Table~\ref{tab:systems}.
	\end{prop}
	\begin{proof}
		Appendices~\ref{sec:mod-high}--\ref{sec:mod-rigid} give $d$ independent parameters on each branch and determine their ranges. The parameters in Table~\ref{tab:dimensions} depend continuously on the labelled vertices. Conversely, the reconstruction formulas there and~\eqref{eq:mod-reconstruct} recover the normalised vertices continuously. The parameter domains are open, since their defining inequalities are strict and all required denominators are nonzero.
		
		For \hyperref[sys:shape-1-0]{$5_{1+0}$} and \hyperref[sys:shape-1-1]{$5_{1+1}$}, respectively, the continuous functions $\alpha_4+\alpha_5$ and $\alpha_3+\alpha_5$ take only the values $\pi$ and $2\pi$. The two branches are therefore both open and closed in the family. Map their parameter domains into the open unit ball by $\bm x\mapsto\bm x/(1+\|\bm x\|)$ and translate the two images into disjoint balls. The inverse on the unit ball before translation is $\bm y\mapsto\bm y/(1-\|\bm y\|)$. This identifies their union with an open subset of $\mathbb R^d$. Each rigid family, $5_{3+3}$ or ${5_{4+3}}$, consists of a single point in $\mathbb R^0$. Table~\ref{tab:exclusive-pentagons} supplies a point in every family.
	\end{proof}
	
	For complex coordinates put $\det(z,w)=\operatorname{Im}(\overline z\,w)$ and write $D_{ijk}=\det(S_j-S_i,S_k-S_i)$. Two nonadjacent sides $S_aS_b$ and $S_cS_d$ cross transversely if and only if
	\begin{equation}\label{eq:mod-cross}
		D_{abc}D_{abd}<0,\qquad D_{cda}D_{cdb}<0.
	\end{equation}
	When $D_{abc}=0$, the endpoint $S_c$ lies on $S_aS_b$ exactly when $(S_c-S_a)\cdot(S_c-S_b)\le0$. Testing all four endpoints also detects collinear overlap.
	
	For a periodic tiling, choose a rank-two lattice $\Lambda$ of translations preserving it and a positively oriented basis $\widehat{\mathbf U},\widehat{\mathbf V}$ of $\Lambda$. The quotient tiling lies on the flat torus $\mathbb C/\Lambda$. Its period ratio and the real lattice coordinates $(u,v)$ of a corner $W$ relative to $O_{\rm lat}$ are given by
	\begin{equation}\label{eq:mod-lattice}
		\tau=\frac{\widehat{\mathbf V}}{\widehat{\mathbf U}}=X+\mathrm i Y\in\mathbb H,
		\qquad
		\frac{W-O_{\rm lat}}{\widehat{\mathbf U}}=u+v\tau .
	\end{equation}
	Here $\mathbb H=\{X+\mathrm i Y:X,Y\in\mathbb R,\ Y>0\}$ denotes the upper half-plane. Write $A_T$ for the prototile area. If the tiling has $N$ tile orbits under $\Lambda$, then
	\begin{equation}\label{eq:mod-area}
		\det(\widehat{\mathbf U},\widehat{\mathbf V})=N A_T,
		\qquad
		2A_T=\sum_{j=1}^5\det(S_j,S_{j+1}).
	\end{equation}
	
\begin{figure}[htp]
		\centering
		\resizebox{.63\linewidth}{!}{\begin{tikzpicture}[font=\small]
				\def\periodgrid{\foreach \j in {-1,0,1,2,3}
					\draw[black!28,thin] (-1.25,\j)--(2.65,\j);
					\foreach \i in {-1,0,1,2}
					\draw[black!28,thin] (\i,-1.3)--(\i,3.15);}
				\def\periodpoints{\foreach \i in {-1,0,1,2}
					\foreach \j in {-1,0,1,2,3}
					\fill (\i,\j) circle[radius=.85pt];}
				
				\begin{scope}[x={(.87cm,0cm)},y={(.27cm,.64cm)}]
					\fill[black!14] (0,0)--(1,0)--(1,1)--(0,1)--cycle;
					\periodgrid
					\draw[black!70,thin] (1,0)--(1,1)--(0,1);
					\periodpoints
					\draw[->,thick] (0,0)--(1,0) node[midway,below] {$\widehat{\mathbf U}$};
					\draw[->,thick] (0,0)--(0,1) node[midway,left] {$\widehat{\mathbf V}$};
					\node[below left,inner sep=1pt] at (0,0) {$0$};
				\end{scope}
				
				\begin{scope}[xshift=5.55cm,x={(.87cm,0cm)},y={(.27cm,.64cm)}]
					\fill[black!14] (0,0)--(1,0)--(1,1)--(0,1)--cycle;
					\periodgrid
					\periodpoints
					\draw[red!72!black,line width=1pt] (0,0)--(2,0)--(2,2)--(0,2)--cycle;
					\foreach \i in {0,2}
					\foreach \j in {0,2}
					\fill[red!72!black] (\i,\j) circle[radius=1.65pt];
					\node[below left,inner sep=2pt] at (0,0) {$0$};
					\node[below right,inner sep=2pt] at (2,0) {$2\widehat{\mathbf U}$};
					\node[above left,inner sep=2pt] at (0,2) {$2\widehat{\mathbf V}$};
				\end{scope}
				
				\node at (.98,-1.23) {(a) $\Lambda$};
				\node at (6.53,-1.23) {(b) $\Lambda'=2\Lambda$};
		\end{tikzpicture}}
		\caption{(a) A fundamental domain for the lattice $\Lambda$. (b) The fundamental domain for $2\Lambda$ (red outline) contains four copies of the domain in (a).}
		\label{fig:period-lattice}
	\end{figure}
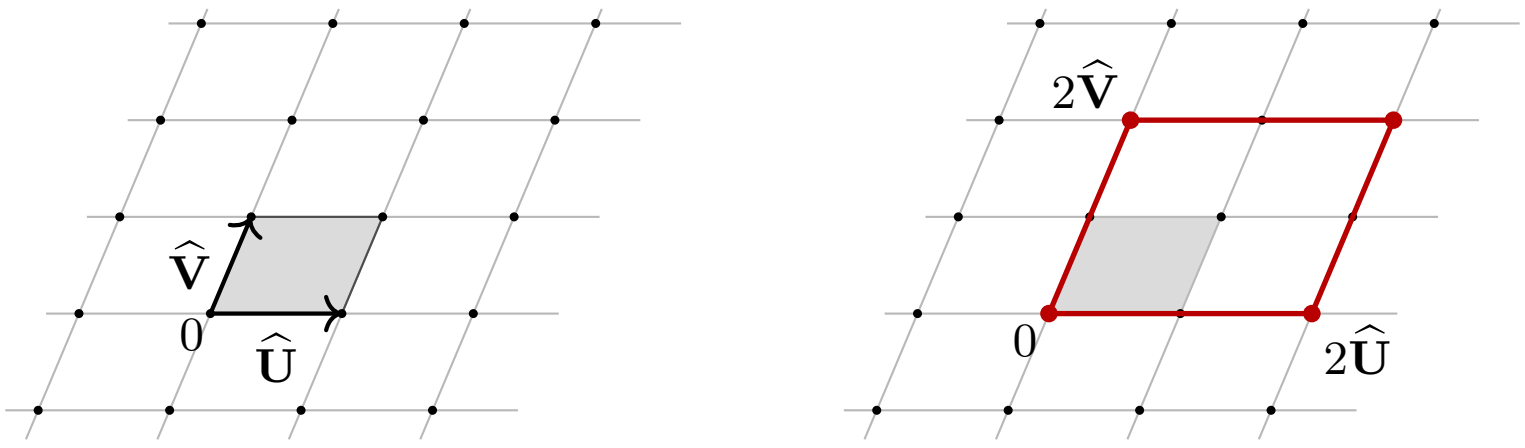

	A sublattice of index $h$ gives an $h$-sheeted torus cover and lifts the tiling to one with $hN$ tile orbits (Figure~\ref{fig:period-lattice}). 
	
	A fixed torus need not determine the pentagon. Nine families in Table~\ref{tab:dimensions} have constant marked period ratio, yet the pentagon varies in seven of them. These nine constructions give five tori up to orientation-preserving similarity and four isogeny classes. For $5_{3+2}^{8}$, the pentagon varies while the marked period ratio remains $3\mathrm i$. The corresponding torus is a three-sheeted cover of the square torus. For $5_{4+3}$, the period rectangle has aspect ratio $\tfrac32(1+\sqrt3)$. For $5_{3+3}$, the period ratio $\tau_*=X_*+\mathrm iY_*$ satisfies
	\[
	407|\tau_*|^2+617X_*-238=0,\qquad
	617^2+4\cdot407\cdot238=768153.
	\]
	The irrationality of $X_*$ and the nonsquare discriminant rule out a rectangular or rhombic period basis even on a finite cover (Section~\ref{sec:attainable-domains}). In each of fourteen families, every imaginary quadratic field occurs as a field of complex multiplication on a dense subset of the period locus (Proposition~\ref{prop:period-cm}).
	
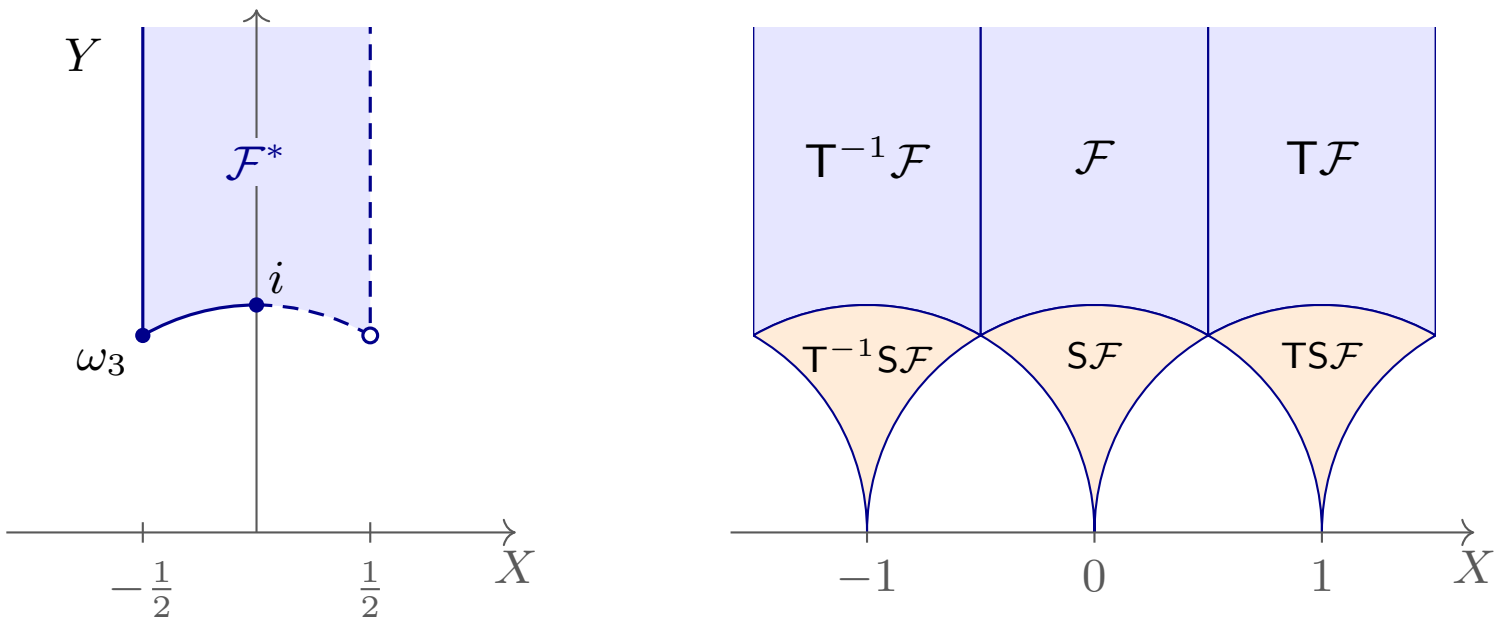
\begin{figure}[htp]
		\centering
		\resizebox{.63\linewidth}{!}{\begin{tikzpicture}[
				x=1.52cm,y=1.52cm,font=\small,
				mod-axis/.style={->,black!65,thin},
				mod-edge/.style={blue!54!black,semithick},
				mod-excluded/.style={blue!54!black,semithick,densely dashed},
				mod-cell/.style={blue!54!black,thin},
				mod-point/.style={draw=blue!54!black,fill=blue!54!black}
				]
				\begin{scope}
					\node at (0,2.56) {(a) Representatives};
					\begin{scope}
						\clip (-1.14,0) rectangle (1.14,2.22);
						\fill[blue!10] (-.5,2.3) -- (-.5,{sqrt(3)/2})
						arc[start angle=120,end angle=60,radius=1] -- (.5,2.3) -- cycle;
						\draw[mod-edge] (-.5,2.3) -- (-.5,{sqrt(3)/2})
						arc[start angle=120,end angle=90,radius=1];
						\draw[mod-excluded] (0,1) arc[start angle=90,end angle=60,radius=1]
						-- (.5,2.3);
					\end{scope}
					\draw[mod-axis] (-1.1,0) -- (1.14,0) node[below] {$X$};
					\draw[mod-axis] (0,0) -- (0,2.3); \node at (-.76,2.10) {$Y$};
					\foreach \k/\numbertext in {-.5/{-\frac12},.5/{\frac12}}{
						\draw[black!65] (\k,.045) -- (\k,-.045) node[below] {$\numbertext$};
					}
					\node[text=blue!54!black,fill=blue!10,inner sep=1.2pt] at (0,1.63)
					{$\mathcal F^*$};
					\filldraw[mod-point] (-.5,{sqrt(3)/2}) circle[radius=1.25pt]
					node[below left,inner sep=2.5pt] {$\omega_3$};
					\filldraw[mod-point] (0,1) circle[radius=1.25pt]
					node[above right,inner sep=2pt] {$i$};
					\draw[mod-edge,fill=white] (.5,{sqrt(3)/2}) circle[radius=1.4pt];
				\end{scope}
				\begin{scope}[xshift=5.6cm]
					\node at (0,2.56) {(b) Changes of basis};
					\begin{scope}
						\clip (-1.5,0) rectangle (1.5,2.22);
						\foreach \k/\uppername/\lowername in {
							-1/{\mathsf T^{-1}\mathcal F}/{\mathsf T^{-1}\mathsf S\mathcal F},
							0/{\mathcal F}/{\mathsf S\mathcal F},
							1/{\mathsf T\mathcal F}/{\mathsf T\mathsf S\mathcal F}}{
							\begin{scope}[shift={(\k,0)}]
								\filldraw[mod-cell,fill=blue!10] (-.5,2.3) -- (-.5,{sqrt(3)/2})
								arc[start angle=120,end angle=60,radius=1] -- (.5,2.3);
								\filldraw[mod-cell,fill=orange!15] (0,0)
								arc[start angle=0,end angle=60,radius=1]
								arc[start angle=120,end angle=60,radius=1]
								arc[start angle=120,end angle=180,radius=1] -- cycle;
								\node at (0,1.65) {$\uppername$};
								\node[font=\scriptsize] at (0,.78) {$\lowername$};
							\end{scope}
						}
					\end{scope}
					\draw[mod-axis] (-1.6,0) -- (1.67,0) node[below] {$X$};
					\foreach \k in {-1,0,1}
					\draw[black!65] (\k,0) -- (\k,-.045) node[below] {$\k$};
				\end{scope}
		\end{tikzpicture}}
		\caption{The modular fundamental domain. (a) Solid boundary portions and filled endpoints select the representative set $\mathcal F^*$; $\omega_3=e^{2\pi\mathrm i/3}$. (b) Neighbouring images under changes of basis.}
		\label{fig:modular-fundamental-domain}
	\end{figure}

	Changing the positive basis preserves $[\tau]\in\mathbb H/\mathrm{PSL}_2(\mathbb Z)$. In the domain $\mathcal F$ given by $|X|\le\tfrac12$, $|\tau|\ge1$, the maps $\mathsf T(\tau)=\tau+1$ and $\mathsf S(\tau)=-1/\tau$ pair the vertical sides and the two halves of the circular arc, respectively. Each class has a unique representative $\tau_{\mathcal F}$ in $\mathcal F^*$ (Figure~\ref{fig:modular-fundamental-domain}(a)).
	
\begin{figure}[htbp]
		\centering
		\includegraphics[width=\linewidth]{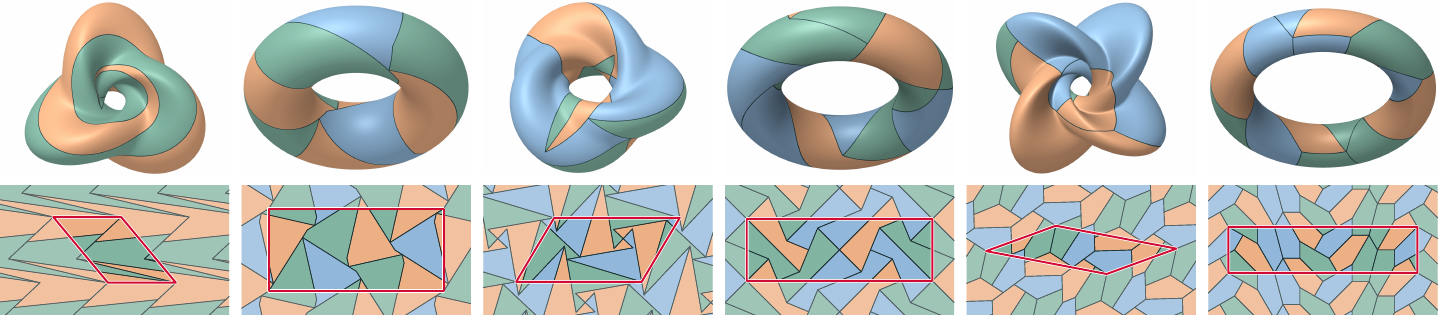}\par
		\vspace{2pt}
		\newcommand{\toruslabel}[3]{\makebox[.15942\linewidth]{\shortstack{\footnotesize $\vphantom{5_{1+0}^{8}}#1\enspace N=#2$\\[2pt]\scriptsize\thickmuskip=2mu\medmuskip=2mu $\vphantom{\tfrac32(1+\sqrt3)}\tau #3$}}}
		\noindent\hbox to \linewidth{\toruslabel{5_{1+0}}{2}{=-0.805+0.967\,\mathrm i}\hfil\toruslabel{5_{2+3}^{3}}{8}{=3\mathrm i/\sqrt2}\hfil\toruslabel{5_{3+2}^{1}}{6}{=(66+111\mathrm i)/218}\hfil\toruslabel{5_{3+2}^{8}}{8}{=3\mathrm i}\hfil\toruslabel{5_{3+3}}{6}{=\tau_*}\hfil\toruslabel{5_{4+3}}{12}{=\tfrac32(1+\sqrt3)\mathrm i}}
		\caption{Conformally embedded tori (top) and the corresponding planar tilings (bottom). The red outlines mark fundamental parallelograms.}
		\label{fig:conformal-tori}
	\end{figure}

	Identifying opposite sides of each marked parallelogram in Figure~\ref{fig:conformal-tori} gives a flat torus tiled by $N$ pentagons. We embed each torus conformally in $\mathbb R^3$ by stereographic projection of a Hopf torus in $S^3$~\cite{pinkall-hopf}.
	
	In the first column, fixing $\tau$ leaves three of the five shape parameters of $5_{1+0}$ free. In the last three columns, $\tau$ is constant throughout each family, so $\dim'=\dim$ (Table~\ref{tab:dimensions}).
	
	The second and third columns show the two new families. In $5_{2+3}^{3}$, taking $l_4/l_3=2+3\sqrt2$ gives a rectangular torus tiled by eight pentagons. In $5_{3+2}^{1}$, taking $l_1/l_5=4$ gives an oblique torus tiled by six pentagons. As the pentagon varies, the marked ratio $\tau$ traces a segment of the imaginary axis in the first of these families and a cubic arc in the second. In both cases $\tau$ determines the pentagon up to similarity (Appendices~\ref{sec:mod-23} and~\ref{sec:mod-32}). Figure~\ref{fig:period-cubic-321} shows the image of the cubic arc in $\mathcal F^*$.
	
	For more details about various lattices, tilings, and conformal embeddings of flat tori, please refer to Yu, Wang~and~Yan~\cite{yu-wang-yan-tori}.
	
	\section{Vertex counts and anglewise vertex combinations}\label{sec:angles}
	\subsection{Full and half vertices}
\begin{figure}[htp]
		\centering
		\begin{tikzpicture}[x=.04233\linewidth,y=.04233\linewidth,
			line cap=round,line join=round,font=\footnotesize,inner sep=0pt]
			\clip (-2.4,-1.1) rectangle (5.75,4.25);
			\def\pentagonpath{(0,0)--(1,1)--(3,0)--(3,3)--(0,2)--cycle}
			\foreach \i in {-2,...,2}{
				\foreach \j in {-1,0,1}{
					\begin{scope}[shift={({3*\i-\j},{4*\j})},
						draw=black!72,line width=.415pt]
						\draw \pentagonpath;
						\filldraw[shift={(1,1)},rotate=180,fill=black!4]
						\pentagonpath;
					\end{scope}
				}
			}
			\filldraw[fill=blue!10,line width=.674pt] \pentagonpath;
			\fill (1,1) circle[radius=1.73pt];
			\filldraw[fill=white,line width=.674pt]
			(3,2.135)--(3.135,2)--(3,1.865)--(2.865,2)--cycle;
			\node at (.99,1.452) {$S_1$};
			\node at (2.612,.473) {$S_2$};
			\node at (2.612,2.613) {$S_3$};
			\node at (.306,1.778) {$S_4$};
			\node at (.257,.623) {$S_5$};
		\end{tikzpicture}
		\caption{Full and half vertices in a pentagonal tiling.}
		\label{fig:vertex-types}
	\end{figure}
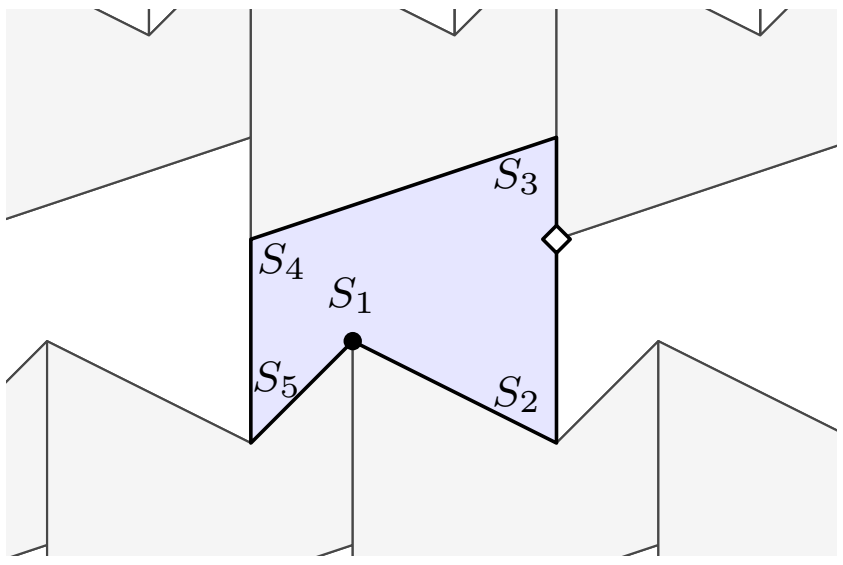

	We count every tile corner as a vertex of the tiling, even when only two tiles meet there. A vertex is called a \emph{full vertex} if every incident tile has a corner there. A vertex is called a \emph{half vertex} if exactly one tile has the vertex in the interior of a side, while all other incident tiles have corners there~\cite{r1,r5}. The corner angles sum to $2\pi$ at a full vertex and to $\pi$ at a half vertex. In Figure~\ref{fig:vertex-types}, full vertices are marked by filled circles and half vertices by open diamonds.
	
	\subsection{Balance at vertices}\label{sec:vertex-counts}
	
	For each tiling vertex $x$, the $i$th coordinate of its \emph{vector type} $V(x)\in\mathbb Z_{\ge0}^{5}$ counts the tile corners labelled $i$ at $x$~\cite[Section~2]{r1}. Put $a_i=\alpha_i/\pi$ and $\bm a=(a_1,\ldots,a_5)$. The vector types $\bm v$ and $\bm h$ of full and half vertices satisfy $\bm v\cdot\bm a=2$ and $\bm h\cdot\bm a=1$, respectively. For a fixed prototile, only finitely many such vectors occur. The \emph{anglewise vertex combination} (AVC) of a tiling is the set of all vertex types occurring in it~\cite[Section~2.4]{wang-yan-pent}.
	
	Let $D_R$ be the closed disk of radius $R$ centred at the origin, and let $N_R$ be the number of tiles meeting $D_R$. We count the vertices of each type in $D_R$ and divide by $N_R$. As $R\to\infty$, these bounded normalised counts converge along a common subsequence. \textbf{We call the resulting limits the frequencies $n_F(\bm v)$ and $n_H(\bm h)$ per tile of full- and half-vertex types, respectively.} These limits may depend on the chosen subsequence. For each tiling, we fix one such subsequence throughout. Passing to any further subsequence preserves these limits. The boundary estimate in Rao's counting argument~\cite[Section~2, Proposition~1]{r1} uses only the positive area and bounded diameter of the prototile, so it also applies to concave tiles.
	
	For a tileable convex pentagon, Rao chooses a tiling of \emph{positive density}, in which the normalised count of every vertex type that occurs has a positive lower limit as $R\to\infty$~\cite[Section~2, Lemma~1]{r1}. In our setting, a vertex type may have \emph{positive frequency} along the chosen subsequence even when this lower limit is zero. A type of frequency zero contributes nothing to the balance equations even if it occurs in the tiling.
	
	Following Rao, we use the \emph{corrected vector type} $\bm w=\bm v$ at a full vertex and $\bm w=2\bm h$ at a half vertex. In both cases $\bm w\cdot\bm a=2$. The corrected vector types of positive frequency form the support
	\[
	\mathcal S
	=\{\bm v:n_F(\bm v)>0\}\cup\{2\bm h:n_H(\bm h)>0\}.
	\]
	For $\bm w\in\mathcal S$, let $\nu(\bm w)=n_F(\bm w)+\tfrac12 n_H(\bm w/2)$, with each frequency taken to be zero outside its corresponding vertex types. Each tile supplies one corner of each label. Counting these corners at full and half vertices and grouping equal vectors gives
	\begin{equation}\label{eq:vertex-balance}
		\sum_{\bm v}n_F(\bm v)\bm v+\sum_{\bm h}n_H(\bm h)\bm h
		=\sum_{\bm w\in\mathcal S}\nu(\bm w)\bm w
		=\mathbf1,\qquad \mathbf1=(1,1,1,1,1).
	\end{equation}
	
	\subsection{The angle equations}
	For enumeration (see~\cite[Sections~2 and~3]{r1}), we represent a candidate AVC by a finite nonempty set $\mathcal Y\subseteq\mathbb Z_{\ge0}^{5}\setminus\{\mathbf0\}$ of corrected vector types. The angle equations of $\mathcal Y$ are $\mathbf1\cdot\bm a=3$ and $\bm w'\cdot\bm a=2$ for $\bm w'\in\mathcal Y$. When these equations are consistent, the vectors compatible with $\mathcal Y$ are the nonnegative integer vectors whose angle equations follow from them. Thus
	\[
	\operatorname{Compat}(\mathcal Y)
	=
	\bigl\{\bm w\in\mathbb Z_{\ge0}^{5}:
	(\bm w,2)\in\operatorname{span}\bigl(
	\{(\mathbf1,3)\}\cup
	\{(\bm w',2):\bm w'\in\mathcal Y\}\bigr)\bigr\}.
	\]
	If the equations admit a solution with all $a_i>0$, $\operatorname{Compat}(\mathcal Y)$ is finite since $w_i\leq 2/a_i$.
	
	An AVC $\mathcal Y$ is \emph{maximal} if $\mathcal Y=\operatorname{Compat}(\mathcal Y)$. It is \emph{good} if a strictly positive linear combination of its vectors equals $\mathbf1$. Equivalently, for every $\bm u_{\mathrm{bal}}\perp\mathbf1$, the products $\bm u_{\mathrm{bal}}\cdot\bm w'$ with $\bm w'\in\mathcal Y$ either all vanish or take both signs.
	
	We denote a \emph{maximal good AVC} by $\mathcal X$. For the tiling and disk subsequence of Section~\ref{sec:vertex-counts}, the support $\mathcal S$ is a good AVC by~\eqref{eq:vertex-balance}. The set $\mathcal X=\operatorname{Compat}(\mathcal S)$ is maximal by construction. Since every vector orthogonal to $\mathbf1$ and all vectors in $\mathcal S$ is also orthogonal to every vector in $\mathcal X$, the sign criterion above shows that $\mathcal X$ remains good. Thus there are strictly positive weights $\omega_{\bm w}$ on all of $\mathcal X$, with $\sum_{\bm w\in\mathcal X}\omega_{\bm w}\bm w=\mathbf1$. The coefficients $\nu(\bm w)$ obtained from the tiling are positive exactly on $\mathcal S$ and vanish on $\mathcal X\setminus\mathcal S$.
	
	\subsection{Maximal good AVCs with one concave angle}
	\begin{prop}[Number of concave angles]\label{prop:one-reflex}
		A simple concave pentagon that tiles the plane by congruent copies has exactly one concave angle.
	\end{prop}
	\begin{proof}
		Let $n_{\mathrm{conc}}\ge1$ be the number of concave angles of the prototile. No concave corner occurs at a half vertex, and at most one occurs at a full vertex. The balance identity~\eqref{eq:vertex-balance} and $\mathbf1\cdot\bm a=3$ give
		\[
		n_{\mathrm{conc}}\le\sum_{\bm v}n_F(\bm v)
		\le\frac12\left(
		2\sum_{\bm v}n_F(\bm v)+\sum_{\bm h}n_H(\bm h)
		\right)=\frac32.
		\]
		Since $n_{\mathrm{conc}}$ is an integer, $n_{\mathrm{conc}}=1$.
	\end{proof}
	
	\begin{lemma}[Positive frequency at a concave corner]\label{lem:reflex-start}
		Fix a monohedral tiling by a simple concave pentagon and the disk subsequence of Section~\ref{sec:vertex-counts}. Among the vertices containing a concave corner, the limiting proportion with one or two convex corners is at least $1/4$. Consequently, some full vertex type $\bm v$ of this form has $n_F(\bm v)>0$ and belongs to $\mathcal S$.
	\end{lemma}
	\begin{proof}
		By Proposition~\ref{prop:one-reflex}, each tile supplies one concave corner. This corner lies at a full vertex, and such a vertex contains at most one concave corner. Hence the frequency per tile of vertices containing a concave corner is $1$. Let $n_{F,0}$ and $n_{H,0}$ be the frequencies per tile of full and half vertices with only convex corners. Counting angles in units of $\pi$ gives $2(1+n_{F,0})+n_{H,0}=3$. Each of these full vertices uses at least three convex corners and each of these half vertices at least two. Of the four convex corners supplied per tile, at most
		\[
		4-3n_{F,0}-2n_{H,0}=(5-n_{H,0})/2
		\]
		are therefore available, on average, at a vertex with a concave corner. Write $p_{\le 2}$ for the proportion of these vertices with one or two convex corners. Their overall average number of convex corners is at least $p_{\le 2}+3(1-p_{\le 2})$. Comparing the two bounds gives $p_{\le 2}\ge(1+n_{H,0})/4\ge1/4$. Only finitely many full vertex types contribute to this proportion, so at least one has positive frequency.
	\end{proof}
	
	For enumeration, choose a permutation $\sigma$ such that $a_{\sigma(1)}\ge\cdots\ge a_{\sigma(5)}$, and write $a_{(i)}=a_{\sigma(i)}$ and $w_{(i)}=w_{\sigma(i)}$. Equal angles retain distinct labels. After enumeration, we consider all cyclic orders of the five labels.
	
	The ordered angle vectors with one concave angle and four convex angles satisfy
	\[
	2>a_{(1)}>1>a_{(2)}\ge\cdots\ge a_{(5)}>0,
	\qquad \sum_{i=1}^{5}a_{(i)}=3.
	\]
	For enumeration, we use the closure of this region in place of Rao's ordered convex region~\cite[Section~3]{r1}.
	
	\begin{theorem}[Enumeration]\label{thm:angles}
		Under cyclic relabelling and reversal, the maximal good AVCs on the five cyclic positions that admit an angle vector with one concave angle and four convex angles form exactly $6481$ equivalence classes (see~\cite{pentagon-data}). For any tiling by a simple concave pentagon and any subsequence as in Section~\ref{sec:vertex-counts}, $\mathcal X=\operatorname{Compat}(\mathcal S)$ belongs to one of these classes.
	\end{theorem}
	\begin{proof}
		Let $\mathcal X$ be as in the theorem, with positive balancing weights $\omega_{\bm w}$. The angle equations and the balancing identity give
		\[
		\sum_{\bm w\in\mathcal X}\omega_{\bm w}=\tfrac32,\qquad
		\sum_{\bm w\in\mathcal X}\omega_{\bm w}\sum_i w_{(i)}=5,\qquad
		\sum_{\substack{\bm w\in\mathcal X\\w_{(1)}=1}}\omega_{\bm w}=1.
		\]
		A vector without the concave label contains at least three angles. Hence some vector containing that label has two or three angles; otherwise the weighted corner count would be at least $4+3/2>5$. Thus one of the following fourteen equations is represented in $\mathcal X$:
		\[
		a_{(1)}+a_{(i)}=2\quad(2\le i\le5),\qquad
		a_{(1)}+a_{(i)}+a_{(j)}=2\quad(2\le i\le j\le5).
		\]
		The equation $a_{(1)}+2a_{(5)}=2$ cannot be the only one of these represented in $\mathcal X$. Otherwise, minimality of $a_{(5)}$ would force $(1,0,0,0,2)$ to be the sole vector containing the concave label. Its weight would be $1$, contradicting the balance of the fifth coordinate. Thus the other thirteen equations suffice as starting equations.
		
		Starting from these equations, we apply Rao's recursive enumeration~\cite[Section~3, Algorithm~1]{r1} in the ordered region above, discarding branches with no admissible point. In each remaining solution polytope, the coordinates with zero minimum form a final block. Subtracting an admissible point from a point where this block vanishes gives a vector $\bm u_{\mathrm{AVC}}$ that is negative on the entire block, as in~\cite[Proposition~3]{r1}. Since $\bm u_{\mathrm{AVC}}$ is orthogonal to $\mathbf1$ and to every vector in the compatibility closure of the current set, positive balance implies that any maximal good AVC strictly containing this closure has a vector $\bm w$ outside it with $\bm u_{\mathrm{AVC}}\cdot\bm w\ge0$. Let $\mathcal J=\{i:\min a_{(i)}=0\}$, where the minima are taken over the current solution polytope. Write $u_{(i)}$ for the component of $\bm u_{\mathrm{AVC}}$ corresponding to $a_{(i)}$. For $i\notin\mathcal J$, the equation $\bm w\cdot\bm a=2$ gives
		\[
		w_{(i)}\le U_i
		:=\left\lfloor\frac{2}{\min a_{(i)}}\right\rfloor.
		\]
		Since $\bm u_{\mathrm{AVC}}\cdot\bm w\ge0$ and $u_{(j)}<0$ for every $j\in\mathcal J$, we have
		\[
		(-u_{(j)})w_{(j)}
		\le\sum_{i\notin\mathcal J}u_{(i)}w_{(i)}
		\le\sum_{i\notin\mathcal J}\max\{0,u_{(i)}\}U_i
		\qquad(j\in\mathcal J).
		\]
		Thus only finitely many candidate vectors need to be considered.
		
		At each step, with $\mathcal Y$ the current set of vectors, we record $\operatorname{Compat}(\mathcal Y)$ if it is a good AVC. We then consider in turn the candidate equations that are linearly independent of the current system. Each branch adds one such equation and excludes the preceding candidates at that step. Each addition increases the rank by one. Since a consistent system of angle equations has rank at most five, the recursion terminates.
		
		The enumeration gives $1148$ maximal good AVCs in sorted order and $64\,315$ after restoring the five labels. Cyclic relabelling and reversal give $99$ orbits of size five and $6382$ of size ten, hence $6481$ classes.
		
		Since every tileable simple concave pentagon has exactly one concave angle by Proposition~\ref{prop:one-reflex}, $\mathcal X=\operatorname{Compat}(\mathcal S)$ belongs to one of these orbits.
	\end{proof}
	
	Among these $6481$ classes, $913$ force three consecutive angles to sum to $2\pi$ and $3490$ force two consecutive angles to sum to $2\pi$. Since $299$ classes satisfy both conditions, ${5_{1+0}}$ accounts for $913+3490-299=4104$ classes. This leaves $6481-4104=2377$ classes (see~\cite{pentagon-data}). Section~\ref{sec:avc-rank} gives a rank criterion for deciding whether the surviving vectors still generate $\mathcal X$. We derive the supply and demand balances in Section~\ref{sec:supply-layers} and use them in Section~\ref{sec:forced-lengths} to restrict the side lengths.
	
	\subsection[The rank test]{The rank test}\label{sec:avc-rank}
	
	Fix $\mathcal X$ as in Theorem~\ref{thm:angles}. A tiling realises $\mathcal X$ if $\operatorname{Compat}(\mathcal S)=\mathcal X$ for the chosen subsequence. A vector in $\mathcal X$ may be absent from $\mathcal S$. Its angle equation then follows from the angle equations of $\mathcal S$.
	
	Let $\mathcal Y\subseteq\mathcal X$ consist of the vectors that remain after any of the tests in Sections~\ref{sec:supply} and~\ref{sec:classification}. We retain $\bm w$ as long as either the full type $\bm w$ or the half type $\bm w/2$ can still have positive frequency. If a tiling realises $\mathcal X$ under the conditions being tested, its support satisfies $\mathcal S\subseteq\mathcal Y\subseteq\mathcal X$. Applying $\operatorname{Compat}$ and using Theorem~\ref{thm:angles} gives
	\[
	\mathcal X=\operatorname{Compat}(\mathcal S)
	\subseteq\operatorname{Compat}(\mathcal Y)
	\subseteq\operatorname{Compat}(\mathcal X)=\mathcal X.
	\]
	
	To check whether $\operatorname{Compat}(\mathcal Y)=\mathcal X$, we form the augmented matrix $M(\mathcal Y)$ of the angle equations. Its first row is $(\mathbf1,3)$ and its other rows are $(\bm w,2)$ for $\bm w\in\mathcal Y$. All ranks are computed over $\mathbb Q$.
	
	\begin{prop}[Rank criterion]\label{prop:avc-rank}
		For any subset $\mathcal Y$ of a maximal good AVC $\mathcal X$,
		\begin{equation}\label{eq:avc-rank}
			\operatorname{Compat}(\mathcal Y)=\mathcal X
			\quad\Longleftrightarrow\quad
			\operatorname{rank}M(\mathcal Y)=\operatorname{rank}M(\mathcal X).
		\end{equation}
	\end{prop}
	\begin{proof}
		Since $\mathcal Y\subseteq\mathcal X$, the two matrices have equal rank precisely when every omitted row of $M(\mathcal X)$ is a linear combination of the rows of $M(\mathcal Y)$. Equivalently, $\operatorname{Compat}(\mathcal Y)$ contains $\mathcal X$. The reverse inclusion holds because $\mathcal X$ is maximal.
	\end{proof}
	
	Thus, for any tiling realising $\mathcal X$ under the conditions being tested,
	\[
	\operatorname{rank}M(\mathcal S)
	=\operatorname{rank}M(\mathcal Y)
	=\operatorname{rank}M(\mathcal X).
	\]
	
	A drop in rank rules out a tiling realising $\mathcal X$ under the conditions tested. The same pentagon may still admit a tiling realising a different maximal good AVC. Equality of ranks alone does not establish the existence of a tiling.
	
	We first apply~\eqref{eq:avc-rank} after the local contact tests of Section~\ref{sec:cyclic-arrangements}. If the rank is unchanged, we next test whether $\mathcal Y$ is a good AVC. If this test fails, there is a vector $\bm u_{\mathrm{bal}}$ such that $\bm u_{\mathrm{bal}}\cdot\mathbf1=0$ and $\bm u_{\mathrm{bal}}\cdot\bm w\ge0$ for every $\bm w\in\mathcal Y$, with strict inequality for at least one vector. Taking the scalar product of the corner balance~\eqref{eq:vertex-balance} with $\bm u_{\mathrm{bal}}$ gives
	\[
	0=\sum_{\bm w\in\mathcal S}\nu(\bm w)
	(\bm u_{\mathrm{bal}}\cdot\bm w).
	\]
	Each summand is nonnegative and $\nu(\bm w)>0$ on $\mathcal S$. Hence no vector with $\bm u_{\mathrm{bal}}\cdot\bm w>0$ can belong to $\mathcal S$. We delete all such vectors from $\mathcal Y$. The remaining rows, including $(\mathbf1,3)$, are orthogonal to $(\bm u_{\mathrm{bal}},0)$, whereas each deleted row has positive scalar product with it. The rank therefore drops, excluding this case.
	
	\section{Side-length conditions from local supply and demand}\label{sec:supply}
	For two consecutive angles at a tiling vertex, we compare the two sides along their common ray. Either the sides coincide or the shorter side ends at a half vertex on the longer side. The order of the side lengths therefore restricts the possible local contacts. These contacts must also satisfy the incidence balance imposed by the five labelled corners supplied by each tile. Combining the contact constraints with this balance, we derive necessary relations among the side lengths, such as $l_i=l_j$, $l_i=2l_j$, or $l_i=l_j+l_k$.
	
	\subsection{Weak orders of the side lengths}\label{sec:weak-orders}
	The side lengths $l_1,\ldots,l_5$ induce a \emph{weak order} on the five side labels: labels with equal lengths form a block, and the blocks are ordered from shortest to longest. For $1\le q\le5$, there are $\genfrac{\{}{\}}{0pt}{}{5}{q}$ ways to partition the five labels into $q$ blocks and $q!$ ways to order these blocks, where $\genfrac{\{}{\}}{0pt}{}{5}{q}$ is a Stirling number of the second kind. Thus, for each of the $2377$ remaining classes in Section~\ref{sec:angles}, we consider
	\[
	\sum_{q=1}^5 q!\genfrac{\{}{\}}{0pt}{}{5}{q}=1+30+150+240+120=541
	\]
	candidate weak orders.
	
	\subsection{Local configuration frequencies}
	\label{sec:frequency-limit}
	
	We use vertex frequencies to count the demands created by side contacts. If the contacts between unequal sides described above occur with positive frequency, then $n_H(\bm h)>0$ for some compatible half-vertex type $\bm h$, since each half vertex can receive only boundedly many such contacts. The following lemma justifies these comparisons for arbitrary tilings using Rao's boundary estimate~\cite[Section~2, Proposition~1]{r1}.
	
	\begin{lemma}\label{lem:window}
		Fix a tiling and finitely many local configuration types. Choose a reference point for each occurrence, and count the occurrence in $D_R$ when this point lies in $D_R$. Assume that each occurrence is determined within a fixed radius of its reference point, and that the number of reference points in any unit disk, counted with multiplicity, is uniformly bounded.
		
		After passing to a further subsequence of the disks in Section~\ref{sec:vertex-counts}, the counts of these types, divided by $N_R$, converge. Moving the reference points by uniformly bounded distances preserves these frequencies. Moreover, for any fixed radius, every positive-frequency type has an occurrence whose neighbourhood contains no reference point of a zero-frequency type from the chosen collection.
	\end{lemma}
	\begin{proof}
		The normalised counts are bounded, so a common convergent subsequence exists. Moving reference points changes only $O(R)$ counts near the boundary of $D_R$, whereas $N_R$ is of order $R^2$.
		
		The zero-frequency types together have $o(N_R)$ occurrences. Each lies within the specified radius of only boundedly many other reference points. Allowing for the same boundary estimate, only $o(N_R)$ occurrences are affected, so these cannot exhaust a type of positive frequency.
	\end{proof}
	
	\subsection{Incidences at vertices and along sides}\label{sec:supply-layers}
	The vector type of a vertex does not determine how the incident sides meet. For the supply and demand balances, we therefore distinguish the possible configurations $C$ of each vertex type.
	
	For each configuration $C$, we list the tile corners in counterclockwise order and record their labels and tile orientations. At a corner labelled $\alpha_i$, the incident sides are $i-1$ and $i$, with indices taken modulo five. For each incident side, we record whether it is entirely covered by a single side of a neighbouring tile.
	
	At a half vertex, the corners form a chain between the two rays of the side containing the vertex in its interior, called the \emph{host side}. Although the position of the half vertex along the host side varies continuously, only finitely many relative positions of the side endpoints need to be distinguished.
	
	Let $h$ be the label of the host side and $i,j$ the labels of the outer sides on the first and last rays of the chain. We also record the orientation of the host tile. The first ray points towards $S_h$ for an orientation-preserving host and towards $S_{h+1}$ for a reflected host. Let $s$ be the distance from the half vertex to this endpoint. The distance to the other endpoint is $l_h-s$.
	
	For $0<s<l_h$, we record the sign pair
	\[
	\bigl(\operatorname{sgn}(s-l_i),
	\operatorname{sgn}(l_h-s-l_j)\bigr).
	\]
	A negative, zero or positive sign means that the corresponding outer side extends beyond, ends at or stops short of the host endpoint, respectively. All possible sign pairs are obtained by testing the breakpoints $l_i$ and $l_h-l_j$ lying in $(0,l_h)$ and one point in each intervening open interval. Both signs are evaluated at the same $s$. In particular, the sign pair $(0,0)$ implies $l_h=l_i+l_j$, as discussed in Section~\ref{sec:forced-lengths}.
	
	Let $n(C)$ denote the limiting number of occurrences of $C$ per tile along the common disk subsequence of Lemma~\ref{lem:window}, and let $V(C)=(v_1(C),\ldots,v_5(C))$ be its vector type. Since the configurations of each vertex type partition its occurrences, we have
	\[
	n_F(\bm v)=
	\sum_{\substack{C\ \mathrm{full}\\V(C)=\bm v}}n(C),
	\qquad
	n_H(\bm h)=
	\sum_{\substack{C\ \mathrm{half}\\V(C)=\bm h}}n(C).
	\]
	Thus every vertex type of positive frequency has at least one configuration of positive frequency. If $n(C)>0$, then $V(C)\in\mathcal S$ for a full vertex and $2V(C)\in\mathcal S$ for a half vertex. Hence $\mathcal X=\operatorname{Compat}(\mathcal S)$ provides the candidate vertex types.
	
	\subsubsection{Counting corners and side endpoints}
	
	Let $v_i(C)$ denote the number of tile corners labelled $\alpha_i$ in the vertex configuration $C$. Since each tile supplies exactly one corner of each label, counting these corners by their vertex configurations gives
	\begin{equation}\label{eq:angle-demand}
		\sum_C v_i(C)n(C)=1
		\qquad(i=1,\ldots,5).
	\end{equation}
	
	For each whole-side match, choose one of the two tiles as the reference tile. If its $i$th side is $S_i^{(r)}S_{i+1}^{(r)}$, direct the common side from $S_i^{(r)}$ to $S_{i+1}^{(r)}$, according to the boundary order of the reference tile. The match type records the labels of the two matching sides and the correspondence of their endpoints. The two endpoints are thus distinguished as the initial and terminal endpoints. By Lemma~\ref{lem:window}, counting the matches at either endpoint gives the same limiting frequency:
	\[
	\text{initial-endpoint frequency}
	=
	\text{terminal-endpoint frequency}.
	\]
	
	This balance also holds for partial overlaps. We distinguish contact types by the side labels, the tile orientations and which sides end at each endpoint of the shared segment. For each contact type $r$ with distinguishable endpoints, choose one as initial and the other as terminal. Let $E_r(C)$ denote the number of initial endpoints minus the number of terminal endpoints of type $r$ in $C$. Then
	\begin{equation}\label{eq:paired-ends}
		\sum_C E_r(C)n(C)=0.
	\end{equation}
	
	The same balance applies when a single side $j$ covers the whole of side $i$, even if both endpoints of side $i$ lie in the interior of side $j$. For each pair of side labels and tile orientations, we count the coverage with sign $+1$ at $S_i$ and $-1$ at $S_{i+1}$.
	
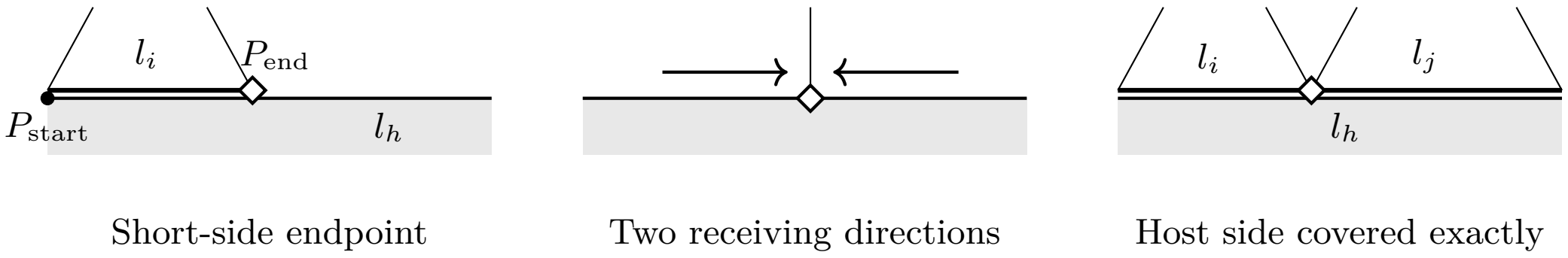
\begin{figure}[!htb]
		\centering
		\begin{tikzpicture}[
			x=1mm,y=1mm,
			font=\small,
			halfvertex/.style={
				diamond,
				aspect=1,
				draw,
				fill=white,
				thick,
				inner sep=0pt,
				minimum size=2.4mm
			}
			]
			
			\foreach \d in {0,47,94}{
				\fill[black!9] (\d,0) rectangle ++(39,-5);
				\draw[thick] (\d,0)--(\d+39,0);
			}
			
			\draw[very thick] (0,.7)--(18,.7);
			\draw (0,.7)--(4,8);
			\draw (18,.7)--(14,8);
			\fill (0,0) circle(.62);
			\node[halfvertex] at (18,.7) {};
			
			\node[above] at (8.7,1.4) {$l_i$};
			\node[below] at (30,0) {$l_h$};
			\node[above] at (20,1.3) {$P_{\mathrm{end}}$};
			\node[below] at (0,0) {$P_{\mathrm{start}}$};
			
			\draw[->,thick] (54,2.3)--(65,2.3);
			\draw[->,thick] (80,2.3)--(69,2.3);
			\draw (67,0)--(67,8);
			\node[halfvertex] at (67,0) {};
			
			\draw[very thick] (94,.7)--(133,.7);
			\draw (94,.7)--(98,8);
			\draw (111,.7)--(107,8);
			\draw (111,.7)--(115,8);
			\draw (133,.7)--(129,8);
			\node[halfvertex] at (111,.7) {};
			
			\node[above] at (102,1.0) {$l_i$};
			\node[above] at (121,1.0) {$l_j$};
			\node[below] at (114,0) {$l_h$};
			
			\node at (19.5,-12) {Short-side endpoint};
			\node at (66.5,-12) {Two receiving directions};
			\node at (113.5,-12) {Host side covered exactly};
			
		\end{tikzpicture}
		\caption{Short-side contacts on a host side.}
		\label{fig:host-demand}
	\end{figure}

	Consider two consecutive angles. If the two sides differ in length, the shorter side ends at a half vertex in the interior of the longer side. At this half vertex, each of the two opposite rays of the host side can receive at most one short-side endpoint. Thus a half vertex can receive at most two such endpoints (Figure~\ref{fig:host-demand}).
	
	We use adjacent angle deduction (AAD), introduced by Wang and Yan~\cite[Section~2.5]{wang-yan-pent}. For an application to unequal sides in non-side-to-side tilings of the sphere by congruent triangles, see Liang, Chen and Wang~\cite[Section~2, p.~594]{liang-chen-wang}. Only configurations of positive frequency contribute to the supply--demand balances, so we combine AAD with Lemma~\ref{lem:window} to test these configurations.
	
	\begin{lemma}[AAD for configurations of positive frequency]
		\label{lem:far-end-compatibility}
		Fix a tiling realising the given weak order and a catalogue containing all its positive-frequency vertex types. Let $C$ be a vertex configuration with $n(C)>0$, and consider two consecutive angles in $C$. If the corresponding sides have equal length, some vertex type in the catalogue contains both far-end corner labels, counted with multiplicity. If the lengths differ, some half-vertex type in the catalogue contains the far-end corner label of the shorter side.
	\end{lemma}
	
	\begin{proof}
		Since $n(C)>0$, Lemma~\ref{lem:window} gives an occurrence of $C$ at which every vertex type within one tile diameter has positive frequency and hence belongs to the catalogue. If the two sides have equal length, they end at the same vertex, where both tiles contribute a corner. Otherwise, the shorter side ends in the interior of the longer side, so its far-end corner lies at a half vertex.
	\end{proof}
	
	Two consecutive angles give rise to one demand when the two sides differ in length. The far corner of the shorter side is the first or last corner of the half-vertex chain according as the shorter side belongs to the first or second corner in counterclockwise order. The demand type $d$ records this chain end, the far corner label, the host side label and both tile orientations.
	
	A receiving position is a chain end for which the corresponding sign above is zero. Its type $p$ specifies the chain and the chosen end. The two ends are counted separately, even if their labels coincide. A position can meet a demand only if the chain end, labels and orientations agree.
	
	Let $D_d(C)$ and $R_p(C)$ denote the numbers of demands of type $d$ and receiving positions of type $p$ in $C$, respectively. At full vertices, $R_p(C)=0$. Thus
	\[
	\operatorname{demand}(d)=\sum_C D_d(C)n(C),\qquad
	\operatorname{capacity}(p)=\sum_C R_p(C)n(C).
	\]
	For each compatible pair $(d,p)$, let $f(d,p)$ denote the limiting frequency per tile of demands of type $d$ met at positions of type $p$.
	
	By Lemma~\ref{lem:window}, counting these matches at their starting vertices or at their receiving half vertices gives the same limit. Hence
	\begin{equation}\label{eq:demand-matching}
		\sum_p f(d,p)=\operatorname{demand}(d).
	\end{equation}
	Since each directed receiving position can be occupied by at most one short-side endpoint,
	\begin{equation}\label{eq:receiving-capacity}
		\sum_d f(d,p)\leq\operatorname{capacity}(p).
	\end{equation}
	For any set $\mathcal D_0$ of demand types, sum \eqref{eq:demand-matching} over $d\in\mathcal D_0$ and group the nonnegative terms $f(d,p)$ by receiving-position type $p$. By~\eqref{eq:receiving-capacity}, each group has sum at most $\operatorname{capacity}(p)$. Counting each compatible position type once gives the aggregate bound
	\begin{equation}\label{eq:host-capacity}
		\sum_{d\in \mathcal D_0}\operatorname{demand}(d)
		\leq
		\sum_{\substack{p\text{ compatible with}\\
				\text{some }d\in \mathcal D_0}}
		\operatorname{capacity}(p).
	\end{equation}
	
	\subsubsection{Agreement around a vertex and around a tile}\label{sec:cyclic-arrangements}
	
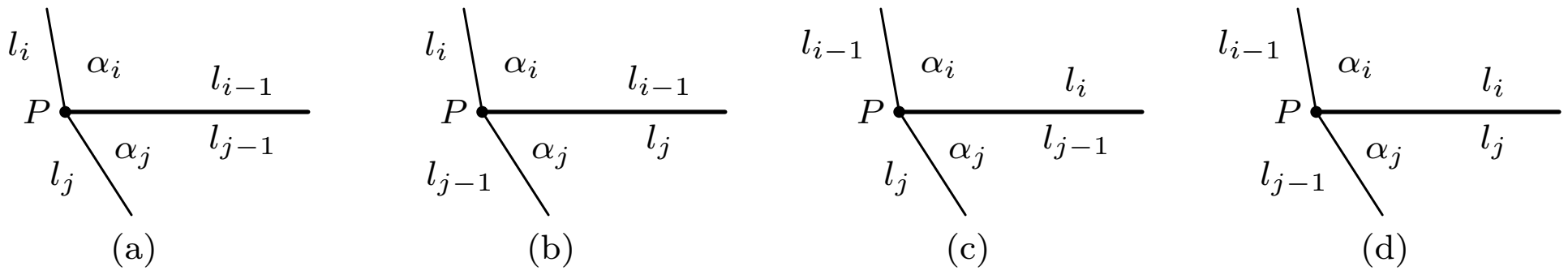
\begin{figure}[!htb]
		\centering
		\begin{tikzpicture}[
			x=1mm,y=1mm,color=black,font=\footnotesize,inner sep=.6pt,
			line cap=round,line join=round]
			\foreach \dx/\partname/\topside/\bottomside/\topouter/\bottomouter in
			{0/a/i-1/j-1/i/j,34/b/i-1/j/i/j-1,
				68/c/i/j-1/i-1/j,102/d/i/j/i-1/j-1}{
				\begin{scope}[shift={(\dx,0)}]
					\draw[line width=.55pt] (-1.5,8.4)--(0,0)--(5.4,-8.4);
					\draw[line width=1pt] (0,0)--(19.8,0);
					\fill (0,0) circle (.48) node[left=.9mm] {$P$};
					\node at (3.25,3.6) {$\alpha_i$};
					\node at (5.65,-3.6) {$\alpha_j$};
					\node at (14.5,2.45) {$l_{\topside}$};
					\node at (14.5,-2.45) {$l_{\bottomside}$};
					\node[anchor=east] at (-2.4,5.4) {$l_{\topouter}$};
					\node[anchor=east] at (1.3,-5.4) {$l_{\bottomouter}$};
					\node at (5.6,-11.25) {(\partname)};
				\end{scope}
			}
		\end{tikzpicture}
		\caption{The four possible side pairings at $P$ (thick line). Sides of equal length are distinguished by their labels.}
		\label{fig:side-pairings}
	\end{figure}

	For each candidate vertex type, we enumerate all cyclic orders of the corners at a full vertex and all linear orders at a half vertex, allowing both orientations of each incident tile. We test every consecutive pair, including the last and first corners of a full cycle. For two consecutive angles $\alpha_i,\alpha_j$ at $P$, we pair side $i-1$ or $i$ at $\alpha_i$ with side $j-1$ or $j$ at $\alpha_j$. These choices give the four pairings in Figure~\ref{fig:side-pairings}. At each corner the choice also fixes the side on the other ray. Even when $l_{i-1}=l_i$, the far-end labels $\alpha_{i-1}$ and $\alpha_{i+1}$ are distinct.
	
\begin{figure}[!htb]
		\centering
		\begin{tikzpicture}[
			x=.73mm,y=.70mm,color=black,font=\footnotesize,inner sep=.8pt,
			line cap=round,line join=round,
			edge/.style={line width=.55pt},
			shared/.style={line width=.95pt},
			half/.style={diamond,aspect=1,fill=white,draw=black,
				line width=.62pt,inner sep=0pt,minimum size=2.3mm}]
			\foreach \dx/\hostlen in {0/39,70/60}{
				\begin{scope}[shift={(\dx,0)}]
					\coordinate (P) at (0,0);
					\coordinate (Q) at (39,0);
					\coordinate (R) at (\hostlen,0);
					\ifnum\hostlen=60
					\draw[edge] (Q)--(50,14) (R)--(64,14) (Q)--(R);
					\node at (39,-5.8) {$\pi$};
					\fi
					\draw[edge] (-2.4,14)--(P)--(8.63,-14) (33,14)--(Q) (R)--(\hostlen+5,-14);
					\draw[shared] (P)--(Q);
					\node[font=\small] at (17,8.2) {$A$};
					\node[font=\small] at (21.5,-8.2) {$B$};
					\node at (4.2,6.0) {$\alpha_i$};
					\node at (30.8,4.8) {$\alpha_{i+1}$};
					\node at (6.9,-4.8) {$\alpha_j$};
					\node at (\hostlen-5.9,-5.9) {$\alpha_{j+1}$};
					\fill (P) circle (.67) node[left=.8mm] {$P$};
					\ifnum\hostlen=39
					\fill (Q) circle (.67) node[right=.8mm] {$Q$};
					\node at (19.5,-20) {(a) Equal lengths \quad $l_i=l_j$};
					\else
					\node[half] at (Q) {};
					\node at (45.3,3.2) {$Q$};
					\fill (R) circle (.67) node[right=.8mm] {$R$};
					\node at (30,-20) {(b) Unequal lengths \quad $l_i<l_j$};
					\fi
				\end{scope}
			}
		\end{tikzpicture}
		\caption{AAD for the pairing in Figure~\ref{fig:side-pairings}(d). (a) The two sides end at the same vertex~$Q$. (b) The shorter side ends at a half vertex $Q$ on the longer side.}
		\label{fig:far-end-contact}
	\end{figure}
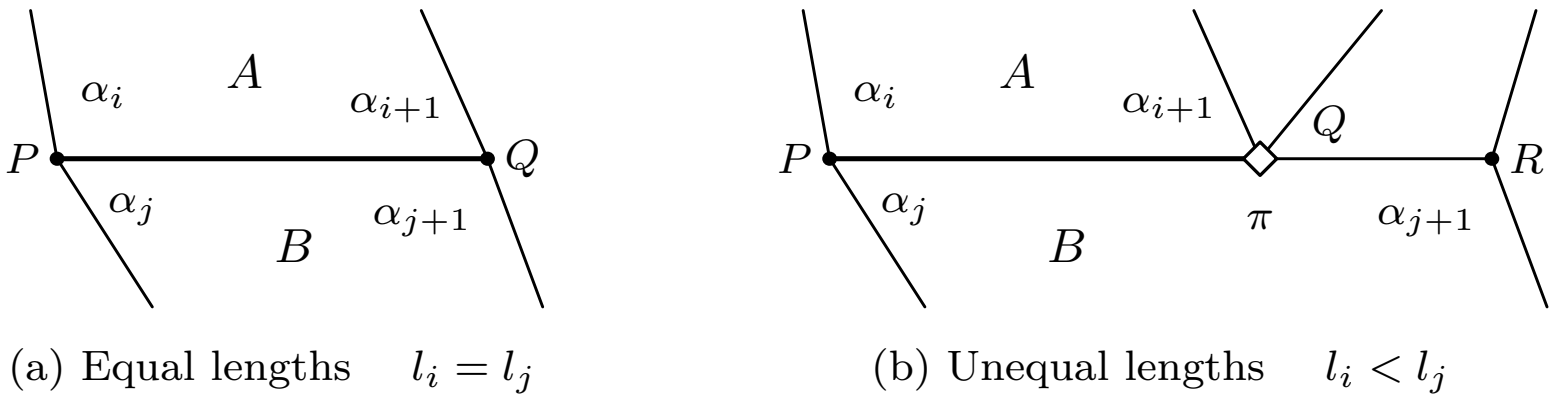

	We apply AAD as in Lemma~\ref{lem:far-end-compatibility} to each pairing. In Figure~\ref{fig:side-pairings}(d), for example, side $i$ of tile $A$ meets side $j$ of tile $B$. If $l_i=l_j$, the two sides coincide. Their far-end corners $\alpha_{i+1}$ and $\alpha_{j+1}$ must occur consecutively in an admissible vertex configuration at $Q$ (Figure~\ref{fig:far-end-contact}(a)). If $l_i<l_j$, side $PQ$ of $A$ ends at a half vertex on side $PR$ of $B$. At $Q$ the corner $\alpha_{i+1}$ must adjoin the straight sector of $B$ along $QP$ (Figure~\ref{fig:far-end-contact}(b)). For $l_i>l_j$ the roles of the two tiles are reversed.
	
	We delete pairs with no such partner and pairs that occur in no remaining cycle or chain. We repeat these deletions until the list stabilises. Lemmas~\ref{lem:window} and~\ref{lem:far-end-compatibility} ensure at each step that every positive-frequency configuration survives. A type with no remaining arrangement has frequency zero. We apply~\eqref{eq:avc-rank} to the surviving vectors and then use the corner balance~\eqref{eq:vertex-balance} as in Section~\ref{sec:avc-rank}.
	
	Although contact positions along the sides of a tile may vary continuously, we use only finitely many tile states for counting. Write $\varepsilon\in\{+1,-1\}$ to distinguish orientation-preserving and orientation-reversing placements of the tile, and let $\eta_i\in\{0,1\}$ indicate whether the whole of side $i$ is covered by a single side of a neighbouring tile. The state $(\varepsilon,\boldsymbol{\eta})$ has at most $64$ possible values. Let $p_{\mathrm{tile}}(\varepsilon,\boldsymbol{\eta})$ denote the limiting proportion of tiles in this state. Then
	\begin{equation}\label{eq:tile-state-normalisation}
		\sum_{\varepsilon,\boldsymbol{\eta}}p_{\mathrm{tile}}(\varepsilon,\boldsymbol{\eta})=1.
	\end{equation}
	To check that the contacts at the two ends of each side are compatible, we define the refined tile state
	\[
	b=\bigl(\varepsilon,\boldsymbol{\eta},(q_{i,0},q_{i,1})_{i=1}^{5}\bigr).
	\]
	Here $q_{i,0}$ and $q_{i,1}$ record the contacts along side $i$ at $S_i$ and $S_{i+1}$, respectively. For each endpoint, consider the neighbour sharing a segment of side $i$ starting at that endpoint. We record the orientation of this neighbour and the label of its opposing side. If the endpoint is a corner of the neighbour, we also record the corner label. If it lies in the interior of the host side, we record which host endpoint lies on the ray from that point along side $i$ and whether the contact receives a demand.
	
	For two coincident sides, the records at both ends must agree with the prescribed endpoint correspondence. If a shorter side starts at an endpoint of a longer side, its other end must be received on the same oriented host side. A side meeting several neighbours may have different partners at its two ends, with no restriction on the number of intervening contacts.
	
	Let $p_b$ denote the limiting proportion of tiles in state $b$. Each term in~\eqref{eq:tile-state-normalisation} is the sum of the frequencies of its refinements.
	
	In a vertex configuration $C$ recording these states, let $m_{i,b}(C)$ count the corners labelled $\alpha_i$ contributed by tiles of state $b$. Each such tile contributes exactly one corner of each label, so counting at vertices gives
	\begin{equation}\label{eq:tile-five}
		\sum_C m_{i,b}(C)n(C)=p_b\qquad(i=1,\ldots,5).
	\end{equation}
	For the initial count at corner $i$, sum~\eqref{eq:tile-five} over all states $b$ with the same orientation $\varepsilon$ and incident side marks $(\eta_{i-1},\eta_i)=(\eta_-,\eta_+)$, with indices taken cyclically. Write $m_{i,\varepsilon,\eta_-,\eta_+}(C)$ for the resulting corner count in $C$. The endpoint and capacity balances can likewise be taken with the incident tile states specified.
	
	The supply and demand argument also applies to lengths. Each side is partitioned into segments shared with neighbouring tiles. For each side type, the total length supplied by the tiles must therefore equal the total length of these segments, counted with multiplicity.
	
	Normalise the perimeter to one. For a tile state $b$, write $I=(b,i)$ for the type of side $i$ and $L_{bi}=p_b l_i$ for the total length of sides of type $I$ per tile. For each unordered pair of types $I,J$, where $J=(b',j)$, let $L_{IJ}$ be the total length of their shared segments per tile, counting each segment once even when $I=J$. Let $e_{IJ}(C)$ count the endpoints of these segments at $C$ without signs. With $k_i=\max\{2,\#\{u:l_u\ge l_i\}\}$, we obtain
	\begin{equation}\label{eq:length-balance}
		\sum_i L_{bi}=p_b,\qquad
		\sum_{J\ne I}L_{IJ}+2L_{II}=L_{bi},\qquad
		2\max\{k_i,k_j\}L_{IJ}\le\sum_C e_{IJ}(C)n(C).
	\end{equation}
	The first equality follows from the unit perimeter. In the second equality, a segment shared by two sides of type $I$ contributes its length to both sides. For the last inequality, the polygon inequality gives $2l_i\le1$, and the sides of length at least $l_i$ have total length at most one. Hence $k_i l_i\le1$. Each shared segment of types $I,J$ has length at most
	\[
	\min\{l_i,l_j\}\le\frac{1}{\max\{k_i,k_j\}}.
	\]
	Counting both endpoints of each segment gives the stated bound. As in Lemma~\ref{lem:window}, we pass to a common further subsequence along which all these bounded length counts converge.
	
	\begin{theorem}[Necessity of local supply and demand balance]
		\label{thm:supply}
		Let a tiling realise the prescribed angle conditions and weak order of the side lengths. For any vertex catalogue containing all its positive-frequency vertex configurations, the limiting frequencies of the tiling satisfy the supply, demand, endpoint and tile-state relations simultaneously.
	\end{theorem}
	
	\begin{proof}
		Count along the common disk subsequence of Lemma~\ref{lem:window}. Since the catalogue contains every vertex configuration of positive frequency, summing over it accounts for the full limiting counts. Counting corners, whole-side matches and short-side contacts gives \eqref{eq:angle-demand}, \eqref{eq:paired-ends} and \eqref{eq:demand-matching}, respectively. Counting the same corners by vertex configuration and by tile state gives \eqref{eq:tile-five}. The endpoint and capacity constraints follow from the corresponding geometric restrictions.
	\end{proof}
	\subsection{Side-length equalities forced by the contacts}\label{sec:forced-lengths}
	A weak order compares individual side lengths. Along a line of contact, two chains of complete sides spanning the same segment have the same total length. In Figure~\ref{fig:host-demand} (right), two shorter sides of lengths $l_i$ and $l_j$ extend from opposite ends of a host side of length $l_h$. Measured from the same end, their inner endpoints have coordinates $l_i$ and $l_h-l_j$. Their signed gap is $l_h-l_i-l_j$, so the two sides meet end to end precisely when $l_h=l_i+l_j$.
	
	If $k$ distinct lengths are less than $l_h$, there are $k$ equal pairs and $\binom{k}{2}$ unequal unordered pairs, giving $k(k+1)/2$ candidates. Tied lengths count only once. For $a<b<c<d<e$, the shortest length $a$ cannot be a sum of two shorter lengths. The other four give $1+3+6+10=20$ candidates:
	\[
	\begin{gathered}
		b=2a,\quad c=2a,\; c=a+b,\; c=2b,\quad d=2a,\; d=a+b,\; d=a+c,\; d=2b,\; d=b+c,\; d=2c,\\
		e=2a,\; e=a+b,\; e=a+c,\; e=a+d,\; e=2b,\; e=b+c,\; e=b+d,\; e=2c,\; e=c+d,\; e=2d.
	\end{gathered}
	\]
	
	To test whether a tiling must satisfy at least one of the candidates $E_1,\ldots,E_m$, remove every contact that requires one of these equalities. If the remaining contacts cannot satisfy the balances of Theorem~\ref{thm:supply}, then
	\begin{equation}\label{eq:forced-union}
		T_\ast\text{ admits a tiling realising the given branch}
		\quad\Longrightarrow\quad
		E_1(T_\ast)\lor\cdots\lor E_m(T_\ast).
	\end{equation}
	
	When $m=1$, every tiling on the branch satisfies $E_1$. For $m>1$, we partition the alternatives into disjoint cases
	\[
	E_j\land\bigwedge_{i<j}\neg E_i,
	\qquad 1\leq j\leq m.
	\]
	
	Each branch retains all previous conditions and adds the corresponding equality and the failure of all preceding equalities. We then repeat the supply--demand test on each branch to derive further side-length equalities.
	
	We extend the parity argument of Liao, Qian, Wang and Xu~\cite[Lemma~2.6]{liao-qian-wang-xu} from edge-to-edge tilings of the sphere by quadrilaterals to planar tilings in which every half-vertex type has frequency zero. Under this assumption, each full vertex type $\bm v$ of positive frequency satisfies
	\[
	\sum_{i:\,l_i=L}(v_i+v_{i+1})\equiv 0\pmod 2
	\qquad\text{for every side length }L,\qquad v_6=v_1.
	\]
	Indeed, by Lemma~\ref{lem:window}, we may choose an occurrence of $\bm v$ with no half vertex within one tile diameter. On each ray from this vertex the two sides have equal length, since otherwise the shorter side would end at a half vertex. Each ray therefore contributes either zero or two side ends of length $L$.
	
	If exactly two of the five counts $v_i+v_{i+1}$ are odd, they must belong to the same length class, since the sum in each length class is even. Hence the corresponding sides have equal length.
	
	\subsection{Closure under the derived side-length relations}\label{sec:closure-relations}
	For a fixed weak order, number the blocks $0,\ldots,q-1$ in increasing order of length, and let $r_i$ be the index of the block containing side $i$. Let $\delta_0$ be the shortest side length and, for $1\le j<q$, let $\delta_j$ be the difference between the lengths of blocks $j$ and $j-1$. Then
	\[
	l_i=\sum_{j=0}^{r_i}\delta_j,
	\qquad \delta_j>0\quad(0\le j<q).
	\]
	
	Let $\bm e_i=(\cos\varphi_i,\sin\varphi_i)$ be the unit vector along side $i$, with $\varphi_i$ given by~\eqref{eq:mod-reconstruct}. The pentagon closes precisely when its five side vectors sum to zero. For fixed angles, setting the horizontal and vertical components of this sum to zero gives two homogeneous linear equations in the side lengths. The two forms below express the same vector equation. The second follows from the first by substituting $l_i=\sum_{j=0}^{r_i}\delta_j$ and collecting terms.
	\begin{equation}\label{eq:prototype-closure}
		\sum_{i=1}^5 l_i \bm e_i=0,\qquad
		\sum_{j=0}^{q-1}\delta_j\!\sum_{i:r_i\ge j}\bm e_i=0.
	\end{equation}
	
	\begin{prop}[Separation criterion for closure]
		\label{pr:closure-separator}
		Fix a weak order and an angle domain. Write the closure equations and any additional homogeneous linear length relations as
		\[
		\sum_{j=0}^{q-1}\delta_j \bm g_j(\bm a)=0,
		\qquad \delta_j>0,
		\]
		where $\bm g_j(\bm a)$ is the coefficient vector of $\delta_j$. Without additional length relations, $\bm g_j(\bm a)=\sum_{i:r_i\ge j}\bm e_i\in\mathbb R^2$. Suppose a fixed vector $\bm z_{\mathrm{sep}}$ and a fixed index $j_0$ satisfy
		\begin{equation}\label{eq:closure-separation}
			\bm z_{\mathrm{sep}}\cdot\bm g_j(\bm a)\ge0\quad(0\le j<q),
			\qquad \bm z_{\mathrm{sep}}\cdot\bm g_{j_0}(\bm a)>0
		\end{equation}
		throughout the domain. Then the system has no solution in the domain.
	\end{prop}
	\begin{proof}
		A solution would give
		\[
		0=\sum_j\delta_j\,\bm z_{\mathrm{sep}}\cdot\bm g_j(\bm a)>0,
		\]
		a contradiction.
	\end{proof}
	
	\section{Classification by maximal good AVCs and weak orders of the side lengths}
	\label{sec:classification}
	
	\subsection{Construction of the list and the family membership test}\label{sec:family-membership}
	
	We first explain how we obtained the nineteen families in Table~\ref{tab:systems} that contain concave pentagons. Schattschneider~\cite{r4} observed that nine of the thirteen convex types then known also admit concave realisations. In the numbering of Rao's Table~2~\cite{r1}, these are Types~1, 2, 4--9 and~13. In the same order, the corresponding families in our notation are
	\[
	\hyperref[sys:shape-1-0]{5_{1+0}},\quad
	\hyperref[sys:shape-1-1]{5_{1+1}},\quad
	\hyperref[sys:shape-2-2-2]{5_{2+2}^{2}},\quad
	\hyperref[sys:shape-2-2-5]{5_{2+2}^{5}},\quad
	\hyperref[sys:shape-2-3-1]{5_{2+3}^{1}},\quad
	\hyperref[sys:shape-2-3-4]{5_{2+3}^{4}},\quad
	\hyperref[sys:shape-2-3-6]{5_{2+3}^{6}},\quad
	\hyperref[sys:shape-2-3-2]{5_{2+3}^{2}},\quad
	\hyperref[sys:shape-3-2-8]{5_{3+2}^{8}}.
	\]
	
	Of the seventeen entries in Scherphuis's catalogue~\cite{jaap-nonconvex}, nine fall within these families. Entries~1 and~11 belong to \hyperref[sys:shape-1-0]{$5_{1+0}$}, and entries~2, 6 and~13--16 belong to \hyperref[sys:shape-1-1]{$5_{1+1}$}. For entry~6, the closure condition~\eqref{eq:prototype-closure} gives $B=C$ in the notation of the catalogue, so that $C+E=B+E=2\pi$. Entry~8 belongs to both \hyperref[sys:shape-2-2-5]{$5_{2+2}^{5}$} and \hyperref[sys:shape-2-3-1]{$5_{2+3}^{1}$}.
	
	The remaining eight entries give eight exclusively concave families. After dihedral relabelling, the defining equations of entries~3, 4, 5, 7, 9, 10, 12 and~17 agree, respectively, with those of
	\[
	\hyperref[sys:shape-2-2-3]{5_{2+2}^{3}},\quad
	\hyperref[sys:shape-2-2-1]{5_{2+2}^{1}},\quad
	\hyperref[sys:shape-2-2-4]{5_{2+2}^{4}},\quad
	\hyperref[sys:shape-2-3-5]{5_{2+3}^{5}},\quad
	\hyperref[sys:shape-3-2-3]{5_{3+2}^{3}},\quad
	\hyperref[sys:shape-3-2-7]{5_{3+2}^{7}},\quad
	\hyperref[sys:shape-3-2-4]{5_{3+2}^{4}},\quad
	\hyperref[sys:shape-3-2-9]{5_{3+2}^{9}}.
	\]
	
	The nine families admitting both convex and concave members, together with these eight exclusively concave families, formed the initial list of seventeen known families in our program. We then examined the branches that the program could neither exclude nor assign to any of these families. Applying the supply and demand argument of Section~\ref{sec:forced-lengths} to these branches gave additional side-length relations. Guided by these relations and the angle equations of the corresponding maximal good AVCs, we constructed periodic tilings by hand and thereby discovered two previously unknown families of concave pentagons, \hyperref[sys:shape-2-3-3]{$5_{2+3}^{3}$} and \hyperref[sys:shape-3-2-1]{$5_{3+2}^{1}$}. The key side-length relations were $l_2=l_4+l_5$ and $l_1+l_5=l_3$, respectively. Figure~\ref{fig:tilings} illustrates the tilings, and Appendices~\ref{sec:mod-23} and~\ref{sec:mod-32} give the constructions for all admissible parameter values.
	
	With these two additions, we used all nineteen families in the membership test below for the classification reported in Section~\ref{sec:root-results}.
	
	Fix a maximal good AVC $\mathcal X$ and a weak order of the side lengths. Together they define an \emph{initial branch}.
	We test whether all tileable pentagons in this branch
	belong to a single family in Table~\ref{tab:systems}.
	For each of the ten dihedral relabellings (five starting vertices
	and two directions), we use~\eqref{eq:family-angle-test} and~\eqref{eq:family-length-test} to check the defining
	angle and side-length equations of the family, respectively. 
	
	Write the normalised angles $a_i=\alpha_i/\pi$ as
	\[
	\bm a=\bm a^{(0)}+\sum_{j=1}^{d_{\mathrm{ang}}}\xi_j\bm b^{\mathrm{ang}}_j,
	\]
	where $\bm a^{(0)}$ is a rational solution of the angle equations of $\mathcal X$, the vectors $\bm b^{\mathrm{ang}}_j$ form a rational basis of the homogeneous solution space, $d_{\mathrm{ang}}$ is its dimension, and $\xi_j$ are real coordinates. A family equation $\bm c_{\mathrm{ang}}\cdot\bm a=e_{\mathrm{ang}}$, with coefficient vector $\bm c_{\mathrm{ang}}$ and right-hand side $e_{\mathrm{ang}}$, holds throughout this affine space precisely when
	\begin{equation}\label{eq:family-angle-test}
		\bm c_{\mathrm{ang}}\cdot\bm a^{(0)}=e_{\mathrm{ang}},\qquad
		\bm c_{\mathrm{ang}}\cdot\bm b^{\mathrm{ang}}_j=0
		\quad(1\le j\le d_{\mathrm{ang}}).
	\end{equation}
	
	For a weak order with $q$ distinct lengths, the increments $\boldsymbol{\delta}=(\delta_0,\ldots,\delta_{q-1})^{\mathsf T}$ of Section~\ref{sec:closure-relations} already encode the equalities in the order. Write the additional homogeneous length relations established on this branch, including those obtained by the contact test in Section~\ref{sec:forced-lengths}, as $M_{\mathrm{len}}\boldsymbol{\delta}=0$, with one row per equation. A family equation $\bm b_{\mathrm{rel}}^{\mathsf T}\boldsymbol{\delta}=0$ is a linear consequence of $M_{\mathrm{len}}\boldsymbol{\delta}=0$ precisely when appending its coefficient row leaves the rank unchanged,
	\begin{equation}\label{eq:family-length-test}
		\operatorname{rank}
		\begin{pmatrix}M_{\mathrm{len}}\\ \bm b_{\mathrm{rel}}^{\mathsf T}\end{pmatrix}
		=\operatorname{rank}M_{\mathrm{len}}.
	\end{equation}
	
	If both tests hold for the same relabelling, every simple pentagon realising the branch belongs to the corresponding family. All cases for which family membership has not been established are retained for further tests.
	
	\subsection[Local balance and geometric tests]{Local balance and geometric tests}\label{sec:branch-domain}
	
	\subsubsection[Using supply and demand to restrict vertex configurations and side lengths]{Using supply and demand to restrict vertex configurations and side lengths}\label{sec:supply-cert}
	
	For each unresolved branch, we apply the supply and demand balances of Section~\ref{sec:supply-layers} to the vertex configurations that survive the preceding tests. As in Section~\ref{sec:avc-rank}, let $\mathcal Y\subseteq\mathcal X$ denote the set of their corrected vector types. We determine which of these configurations must have zero
	frequency and derive additional side-length relations.
	
	Let $\bm x_{\rm bal}$ collect the frequencies per tile $n(C)$, $p_b$ and $f(d,p)$ of vertex configurations, tile states and contact matches, respectively. We write the balance equations~\eqref{eq:angle-demand}, \eqref{eq:paired-ends}, \eqref{eq:demand-matching}, \eqref{eq:tile-state-normalisation} and~\eqref{eq:tile-five}, together with the capacity inequalities~\eqref{eq:receiving-capacity}, as the rational linear system
	\begin{equation}\label{eq:ch4-primal}
		A\bm x_{\rm bal}=\bm r_{\rm bal},\qquad
		B\bm x_{\rm bal}\leq0,\qquad
		\bm x_{\rm bal}\geq0.
	\end{equation}
	Here $A$ and $B$ are the coefficient matrices of the equalities and inequalities, respectively. The aggregate bound~\eqref{eq:host-capacity} follows from~\eqref{eq:demand-matching} and~\eqref{eq:receiving-capacity}. Combining rows or omitting constraints gives a weaker test.
	
	Since both $p_b$ and $l_i$ are unknown, the relation $L_{bi}=p_b l_i$ is nonlinear. When using the length balances~\eqref{eq:length-balance}, we therefore include $L_{bi}$ and $L_{IJ}$ in $\bm x_{\rm bal}$ as independent nonnegative variables and retain the following linear consequences. Since the perimeter is one, the polygon inequality gives $l_i\leq1-l_i$. Multiplying by $p_b$ gives $2L_{bi}\leq p_b$. Similarly, multiplying the established homogeneous side-length equations and the prescribed weak order by $p_b$ gives the corresponding constraints on $(L_{bi})_{i=1}^5$. We replace strict inequalities by non-strict ones since all $L_{bi}$ vanish when $p_b=0$.

	By Theorem~\ref{thm:supply} and the length balances~\eqref{eq:length-balance}, every tiling on this branch yields a feasible solution of~\eqref{eq:ch4-primal}.
	
	If the system is infeasible, we discard the entire branch. Otherwise, let $x_C$ be the coordinate corresponding to the vertex configuration $C$. If $x_C=0$ in every feasible solution, then $n(C)=0$ in every tiling on this branch, so we discard $C$ from the positive-frequency candidates. If $x_C>0$ in some feasible solution, $C$ remains a candidate.
	
	We remove a vector $\bm w$ from $\mathcal Y$ only when all full configurations with $V(C)=\bm w$ and all half configurations with $2V(C)=\bm w$ have been eliminated. We then repeat the rank test~\eqref{eq:avc-rank}. A drop in rank excludes the branch even if
	\eqref{eq:ch4-primal} is feasible.
	
	Removing zero-frequency configurations or imposing additional side-length relations may leave a previously admissible contact without a compatible far end. We therefore reapply AAD to the remaining configurations as in Section~\ref{sec:cyclic-arrangements}. Both ends of each shared segment must give the same overlap and residual lengths for a common choice of side lengths and contact positions. By Lemma~\ref{lem:window}, a positive-frequency configuration must admit a positive-frequency configuration at the other end of each such segment. We therefore remove any configuration with an end that has no compatible partner and repeat the balance tests, AAD and the rank test until the list stabilises or the branch is excluded. 
	
	Following Section~\ref{sec:forced-lengths}, we test the candidate side-length equalities $E_1,\ldots,E_m$ by temporarily setting to zero in~\eqref{eq:ch4-primal} the frequencies of all contacts that require any of these equalities. If the resulting system is infeasible, then by~\eqref{eq:forced-union} every tiling on the current branch satisfies at least one $E_j$. We therefore subdivide the branch according to the first equality that holds, obtaining an additional side-length equation on each resulting branch. When splitting a condition $L\ne0$ by sign, we retain both $L<0$ and $L>0$. We add the new equation to $M_{\mathrm{len}}$ and repeat the family membership test of Section~\ref{sec:family-membership}.
	
	We use weighted sums of the constraints in~\eqref{eq:ch4-primal} to show that a branch is infeasible or that a configuration has frequency zero. Give each equality row of $A$ a rational weight, recorded in $\bm y_{\rm bal}$, and each inequality row of $B$ a nonnegative rational weight, recorded in $\bm z_{\rm bal}$. The equality weights may have either sign. After weighting the rows of $A$ by $\bm y_{\rm bal}$ and those of $B$ by $\bm z_{\rm bal}$, the coefficient vector on the left is
	\[
	\bm c=A^{\mathsf T}\bm y_{\rm bal}+B^{\mathsf T}\bm z_{\rm bal}.
	\]
	Thus $c_j$ is the coefficient of $(\bm x_{\rm bal})_j$ in the weighted sum. Every feasible $\bm x_{\rm bal}$ therefore satisfies
	\[
	\bm c^{\mathsf T}\bm x_{\rm bal}
	= \bm r_{\rm bal}^{\mathsf T}\bm y_{\rm bal}
	+ (B\bm x_{\rm bal})^{\mathsf T}\bm z_{\rm bal}
	\leq \bm r_{\rm bal}^{\mathsf T}\bm y_{\rm bal}.
	\]
	
	By Farkas' lemma, the branch system is infeasible if and only if the weights can be chosen so that
	\begin{equation}\label{eq:ch4-dual}
		\bm z_{\rm bal}\geq0,\qquad \bm c\geq0,\qquad
		\bm r_{\rm bal}^{\mathsf T}\bm y_{\rm bal}=-1.
	\end{equation}
	Indeed, a feasible solution would then satisfy $0\leq\bm c^{\mathsf T}\bm x_{\rm bal}\leq-1$. The value $-1$ fixes the scale of the weights.
	
	To find frequencies forced to vanish, choose weights with $\bm c\geq0$ and $\bm r_{\rm bal}^{\mathsf T}\bm y_{\rm bal}=0$. Then every feasible solution satisfies
	\[
	0=\bm c^{\mathsf T}\bm x_{\rm bal}
	=\sum_j c_j(\bm x_{\rm bal})_j.
	\]
	Each term is nonnegative. Hence, if $c_j>0$ for the coordinate corresponding to a configuration $C$, that coordinate vanishes in every feasible solution, and $C$ has frequency zero in every tiling on the branch. For weights found numerically, we check the sign of each inequality weight, the weighted right-hand side and the coefficients $c_j$ of all admissible columns in exact arithmetic.
	
	\subsubsection[Geometric tests]{Geometric tests}\label{sec:angle-domain-simplicity}
	
	Given $\mathcal X$, a weak order of the side lengths and the additional side-length relations established on the current branch, we test whether there exists a simple pentagon satisfying these conditions. We first determine the admissible angle domain and then test closure and simplicity.
	
	By Proposition~\ref{prop:one-reflex}, exactly one of the normalised angles $a_1,\ldots,a_5$ lies in $(1,2)$ and the other four lie in $(0,1)$.
	When subdividing the angle domain, we also consider all admissible points on the resulting boundaries.
	
	For fixed angles, take $S_1=0$ and let $S_1S_2$ lie along the positive real axis. By~\eqref{eq:mod-reconstruct}, the vertex coordinates are linear in the positive length increments of Section~\ref{sec:closure-relations}.
	
	In a closed pentagon, the two boundary paths $S_1S_2S_3S_4$ and $S_1S_5S_4$ must give the same length for the diagonal $S_1S_4$. Summing the three side vectors along the first path and applying the cosine rule at $S_5$ along the second gives
	\[
	|S_4-S_1|^2
	=\bigl\|l_1\bm e_1+l_2\bm e_2+l_3\bm e_3\bigr\|^2
	=l_4^2+l_5^2-2l_4l_5\cos\alpha_5.
	\]
	After cyclic relabelling or reversal if needed, we use $l_2^2$ as an intermediate bound and test whether the angle conditions and the weak order imply
	\begin{equation}\label{eq:diagonal-bounds}
		\bigl\|l_1\bm e_1+l_2\bm e_2+l_3\bm e_3\bigr\|^2
		\leq l_2^2\leq l_4^2+l_5^2-2l_4l_5\cos\alpha_5.
	\end{equation}
	Closure would force equality throughout~\eqref{eq:diagonal-bounds}. We therefore exclude the branch if these bounds hold throughout it and at least one inequality is strict at each admissible point.
	
	For a closed candidate, we require distinct vertices and positive signed area. We test simplicity by checking that
	\begin{equation}\label{eq:closed-side-test}
		[S_i,S_{i+1}]\cap[S_j,S_{j+1}]=\varnothing
		\qquad\text{for every pair of nonadjacent sides }i,j.
	\end{equation}
	The segments are closed, so a vertex on a nonadjacent side also violates~\eqref{eq:closed-side-test}. We use the crossing and endpoint tests of Section~\ref{sec:moduli}.
	
	In many initial branches, the angle and length conditions on three consecutive sides alone force the two outer sides to meet, without requiring closure. More precisely,
	\begin{equation}\label{eq:forced-side-meeting}
		\left.
		\begin{gathered}
			2\alpha_2+\alpha_3\leq\pi,\quad
			\alpha_2+2\alpha_3\leq\pi,\\
			l_2\leq\min(l_1,l_3)
		\end{gathered}\right\}
		\ \Longrightarrow\
		[S_1,S_2]\cap[S_3,S_4]\ne\varnothing.
	\end{equation}
	The angles at $S_2$ and $S_3$ are convex and sum to less than $\pi$, so the rays $S_2S_1$ and $S_3S_4$ meet at a point $T$. In the triangle $S_2TS_3$, the angle at $T$ is
	\[
	\pi-\alpha_2-\alpha_3\geq\max(\alpha_2,\alpha_3),
	\]
	so the base $S_2S_3$ is a longest side of the triangle. Hence $|S_2T|,|S_3T|\leq l_2$. Since $l_1,l_3\geq l_2$, both closed segments contain $T$, contrary to~\eqref{eq:closed-side-test}.
	
	When an angle parameter varies over an interval, we impose the side-length relations of the branch in~\eqref{eq:prototype-closure}. We can exclude an open interval if no angle in it admits a solution with positive side lengths in the prescribed weak order. We check admissible interval endpoints separately, as well as boundaries within the same weak order where contact points coincide or sides become collinear. If two strictly ordered side lengths become equal, the equality case belongs to a different weak order.
	
	A pentagon satisfying the geometric conditions must also satisfy the supply and demand balances of Section~\ref{sec:supply-cert} to admit a tiling. Since different choices of angles and side lengths may allow different contact configurations, we must check whether the geometric and balance conditions can hold simultaneously for the same parameter values.
	
	For a parameter subdomain $D$, let $\mathcal G(D)$ consist of the angle and length parameters in $D$ satisfying closure, positive side lengths, the prescribed weak order and simplicity. At each point $q\in\mathcal G(D)$, we form the balance system using the contact types permitted by its metric constraints. A necessary condition for a tiling on $D$ is
	\begin{equation}\label{eq:conditional-feasibility}
		\exists\,q\in\mathcal G(D),\quad
		\exists\,\bm x_{\rm bal}\geq0:\quad
		A(q)\bm x_{\rm bal}=\bm r_{\rm bal},\qquad
		B(q)\bm x_{\rm bal}\leq0.
	\end{equation}
	If $\mathcal G(D)$ is empty, we exclude $D$. Otherwise, to test the entire subdomain at once, we form a common balance system by retaining every configuration and match allowed at some point of $\mathcal G(D)$ and imposing only constraints valid throughout $\mathcal G(D)$.
	
	Any solution of~\eqref{eq:conditional-feasibility} at a fixed parameter point satisfies this common system after setting the unused variables to zero. Hence we exclude $D$ if the common system is infeasible or if the surviving vectors fail the rank test~\eqref{eq:avc-rank}.
	
	Let $\mathcal P(B)$ denote the set of prototiles admitting a tiling on branch $B$. For any exhaustive subdivision $B_1,\ldots,B_k$ of $B$, including admissible boundary cases,
	\begin{equation}\label{eq:branch-subdivision}
		\mathcal P(B)=\bigcup_{j=1}^k\mathcal P(B_j).
	\end{equation}
	
	A branch is \emph{excluded} if it admits no tiling and \emph{covered} if every tileable pentagon in it belongs to at least one of the listed families. This coverage condition also holds for an empty branch.
	
	By~\eqref{eq:branch-subdivision}, a branch is excluded if all its subdomains are excluded, and covered if every remaining subdomain is covered. Different subdomains may be covered by different families.

	In summary, for each initial branch, we apply the rank, balance and geometric tests together with the family membership test of Section~\ref{sec:family-membership}, subdividing the branch whenever necessary. If every initial branch is excluded or covered, the list of families is exhaustive.
	
	\subsection{Scope of the classification method}\label{sec:polygon-tests}
	
	The rank criterion and the supply and demand argument extend to other polygons and geometries. Let $T_\ast$ be a simple geodesic $m$-gon with no $\pi$-angle. We consider locally finite monohedral tilings of smooth surfaces without boundary by polygonal discs. We record cyclic orders on an oriented surface, passing to the orientation double cover if necessary. Write $a_i=\alpha_i/\pi$, $\bm a=(a_1,\ldots,a_m)$ and $\mathbf1=(1,\ldots,1)$.
	
	We assume that the local configurations and incidences used in the tests, including their finite refinements by neighbouring configurations, have consistent nonnegative frequencies per tile. We count incidences with multiplicity and normalise the total tile frequency to one. Frequencies are additive under finite refinements and unchanged when the reference point of each occurrence is moved a uniformly bounded distance. For the length balances in~\eqref{eq:length-balance}, we require the same counting rules with each shared segment weighted by its length.
	
	In the Euclidean plane these conditions follow from Lemma~\ref{lem:window} and the argument for~\eqref{eq:length-balance} along a common subsequence of disks. For a finite tiling of the sphere or any other closed surface, we count all occurrences and divide by the number of tiles. For a tiling of the hyperbolic plane with a compact surface quotient, we may choose the labels and reference points on the quotient and compute the frequencies there.
	
	We use only metric bounds valid in the given geometry. We divide lengths by the perimeter for the homogeneous length balances, retaining the actual scale for geometric tests. Bounds based on $2l_i\leq\sum_j l_j$ require the polygon inequality, which holds for shortest geodesic segments but need not hold for a spherical side longer than a semicircle. The intersection test~\eqref{eq:forced-side-meeting} is Euclidean. In the regular hyperbolic tiling $\{5,6\}$, the angles are $\pi/3$ and the sides are equal, so the hypotheses of~\eqref{eq:forced-side-meeting} hold although the nonadjacent sides are disjoint.
	
	\begin{prop}[Validity of the classification tests]\label{prop:polygon-method}
		Fix a tiling satisfying the frequency conditions above. If all compatible maximal good AVCs and weak orders of the side lengths are considered, at least one branch representing this tiling survives the rank and balance tests and the closure and simplicity tests appropriate to the geometry.
	\end{prop}
	\begin{proof}
		Each tile supplies one corner of each label. Thus~\eqref{eq:angle-demand} gives $\sum_C v_i(C)n(C)=1$ for $1\leq i\leq m$. Grouping by vertex type as in~\eqref{eq:vertex-balance}, we obtain
		\[
		\sum_{\bm v}n_F(\bm v)\bm v+\sum_{\bm h}n_H(\bm h)\bm h
		=\sum_{\bm w\in\mathcal S}\nu(\bm w)\bm w=\mathbf1,
		\]
		where $\mathcal S=\{\bm v:n_F(\bm v)>0\}\cup\{2\bm h:n_H(\bm h)>0\}$ and $\nu$ is as in Section~\ref{sec:vertex-counts}. Thus $\mathcal S$ is a good AVC. Put $\sigma=\mathbf1\cdot\bm a$. The system $\sum_{\bm w\in\mathcal S}q_{\bm w}\bm w=\mathbf1$ has integer coefficients and a real solution. Gaussian elimination therefore gives a rational solution. Taking the scalar product with $\bm a$ and using $\bm w\cdot\bm a=2$ yields
		\[
		\sigma=2\sum_{\bm w\in\mathcal S}q_{\bm w}\in\mathbb Q.
		\]
		
		Use $(\mathbf1,\sigma)$ as the first row of the augmented angle matrix and put $\mathcal X=\operatorname{Compat}(\mathcal S)$. Since $a_i>0$, only finitely many nonnegative integer vectors satisfy $\bm w\cdot\bm a=2$. Each vector in $\mathcal X\setminus\mathcal S$ lies in the span of $\mathcal S$. We can therefore give all these additional vectors sufficiently small positive weights and adjust the positive weights on $\mathcal S$ to preserve the corner balance. Thus $\mathcal X$ is a maximal good AVC. As in Proposition~\ref{prop:avc-rank}, whenever $\mathcal S\subseteq\mathcal Y\subseteq\mathcal X$ we have
		\[
		\operatorname{rank}M(\mathcal S)
		=\operatorname{rank}M(\mathcal Y)
		=\operatorname{rank}M(\mathcal X).
		\]
		
		Consider the branch given by $\mathcal X$ and the actual weak order of the side lengths. For a configuration of positive frequency, refine its occurrences by the configurations at the opposite ends of all its incident shared segments. At least one of the finitely many refinements has positive frequency. For each such segment, moving the reference point to the opposite end preserves this frequency. Since each vertex receives only boundedly many such incidences, the corresponding far-end configuration also has positive frequency. Thus AAD as in Lemma~\ref{lem:far-end-compatibility} preserves all positive-frequency configurations.
		
		By the counting argument of Theorem~\ref{thm:supply}, the actual frequencies give a feasible solution of~\eqref{eq:ch4-primal} with $m$ corner rows. Deleting configurations forced to have zero frequency therefore preserves $\mathcal S$. Inductively, AAD and the balance and rank tests preserve the branch at each stage. If removing all contacts that require one of a given list of side-length equalities makes the system infeasible, the tiling satisfies at least one of these equalities, as in~\eqref{eq:forced-union}.
		
		The sides of $T_\ast$ form a closed polygon in the given geometry, and nonadjacent sides are disjoint. Its angles, side lengths and contact positions belong to at least one case of each exhaustive subdivision. Hence the tests preserve a branch representing the tiling. By~\eqref{eq:branch-subdivision}, if every case is excluded or covered, every prototile admitting such a tiling belongs to a listed family.
	\end{proof}
	
	This establishes the validity of the tests. It does not imply that the enumeration is finite or that the tests settle every branch in each geometry.
	
	Now suppose that $f$ congruent $m$-gons tile a closed surface of Euler characteristic $\chi$. Let $V_F$ and $V_H$ denote the numbers of full and half vertices. Subdividing the host sides at all half vertices gives a cell decomposition with
	\[
	V=V_F+V_H,\qquad 2E=mf+V_H.
	\]
	Euler's formula $V-E+f=\chi$ gives $2V_F+V_H=(m-2)f+2\chi$. Counting angles in units of $\pi$ and dividing by $f$, we obtain
	\begin{equation}\label{eq:surface-angle-sum}
		\sum_{i=1}^{m}a_i
		=2\sum_{\bm v}n_F(\bm v)+\sum_{\bm h}n_H(\bm h)
		=m-2+\frac{2\chi}{f}.
	\end{equation}
	In particular,
	\[
	\sum_{i=1}^{m}a_i=
	\begin{cases}
		\displaystyle m-2+\frac{4}{f} & \text{on the sphere},\\[6pt]
		m-2 & \text{on a flat torus},\\[6pt]
		\displaystyle m-2-\frac{4(g-1)}{f} & \text{on a closed orientable hyperbolic surface of genus }g\geq2.
	\end{cases}
	\]
	
	\begin{corollary}\label{cor:small-full-vertex}
		In any tiling satisfying the hypotheses of Proposition~\ref{prop:polygon-method}, if
		\[
		2\sum_{i=1}^{m}a_i>m,
		\]
		then some full vertex type with two or three corners has positive frequency. In particular, this holds for $m\geq5$ in the Euclidean plane and on the sphere.
	\end{corollary}
	\begin{proof}
		A full vertex uses at least two corners since each angle is less than $2\pi$. A half vertex also uses at least two since no angle equals $\pi$. If every full vertex type of positive frequency used at least four, counting corners and then angles would give
		\[
		m\geq4\sum_{\bm v}n_F(\bm v)+2\sum_{\bm h}n_H(\bm h)
		=2\sum_{i=1}^{m}a_i>m,
		\]
		a contradiction. In the Euclidean plane the normalised angle sum is $m-2$, and on the sphere it is $m-2+4/f$ by~\eqref{eq:surface-angle-sum}. In both cases $2\sum_{i=1}^{m}a_i\geq2(m-2)>m$ for $m\geq5$.
	\end{proof}
	
	The strict inequality in Corollary~\ref{cor:small-full-vertex} is sharp. Take regular right-angled hyperbolic pentagons $P_x$ indexed by $x\in(\mathbb Z/2\mathbb Z)^5$. Glue side $i$ of $P_x$ to side $i$ of $P_{x+e_i}$ by matching like-labelled endpoints, where $e_i$ is the $i$th coordinate vector. At each corner the two incident sides correspond to distinct coordinate changes, so the vertex link is a cycle of four right angles. This yields a closed hyperbolic surface whose universal cover carries the regular tiling $\{5,4\}$. Here $2\sum_i a_i=5$, and all vertices have four corners.
	
	For arbitrary tilings of the hyperbolic plane, the boundary estimate in Lemma~\ref{lem:window} does not establish the frequency conditions, since the circumference and area of a hyperbolic disk have the same order of growth.
	
	\subsection{Classification results}\label{sec:root-results}
	
	Of the $6{,}481$ equivalence classes in Theorem~\ref{thm:angles}, $4{,}104$ satisfy an adjacent-angle condition for ${5_{1+0}}$. For each of the remaining $2{,}377$ classes, we consider all $541$ weak orders of the five side lengths (Section~\ref{sec:weak-orders}). An initial branch fixes one representative of such a class and one weak order, giving $2{,}377\times541=1{,}285{,}957$ initial branches.
	
	For the accompanying materials on GitHub, see~\cite{pentagon-data}.
	The classification data give the complete AVC catalogue and the results of the successive tests.
	The offline browser allows readers to inspect individual branches and provides the exact parameters of the representatives in Table~\ref{tab:exclusive-pentagons}.
	The AVC workbench contains the source code, proof records and verification tools.
	The interactive atlas illustrates the deformations of the pentagons, their fundamental domains and the corresponding flat tori studied in Section~\ref{sec:tiling-moduli}.
	
	Tables~\ref{tab:root-results} and~\ref{tab:subdomain-tests} count each resolved case once under the test that settles it. The last column gives the number of cases still unresolved after each row.
	
	\begin{table}[!htb]
		\centering
		\caption{Tests on $1{,}285{,}957$ initial branches.}
		\label{tab:root-results}
		\small\renewcommand{\arraystretch}{1.06}
		\begin{tabular*}{\linewidth}{@{\extracolsep{\fill}}llrrr@{}}
			\toprule
			Deciding test & Reference & Excluded & Covered & Remaining\\
			\midrule
			AAD and rank & Lemma~\ref{lem:far-end-compatibility}, \eqref{eq:avc-rank} &
			$627{,}848$ & 0 & $658{,}109$\\
			Corner balance and rank & \eqref{eq:vertex-balance}, \eqref{eq:avc-rank} &
			$414{,}837$ & 0 & $243{,}272$\\
			Family membership & \eqref{eq:family-angle-test}, \eqref{eq:family-length-test} & 0 &
			$82{,}507$ & $160{,}765$\\
			Nonadjacent sides meet & \eqref{eq:forced-side-meeting} &
			$63{,}829$ & 0 & $96{,}936$\\
			Incompatible diagonal bounds & \eqref{eq:diagonal-bounds} &
			$11{,}018$ & 0 & $85{,}918$\\
			Side-vector closure & \eqref{eq:prototype-closure}, \eqref{eq:closure-separation} &
			$64{,}563$ & 0 & $21{,}355$\\
			Contact and tile balances & \eqref{eq:ch4-primal}, \eqref{eq:ch4-dual} &
			$9{,}785$ & 0 & $11{,}570$\\
			Rank after contact balance & \eqref{eq:avc-rank}, \eqref{eq:ch4-primal} &
			$191$ & 0 & $11{,}379$\\
			Further side relations and balance &
			\eqref{eq:forced-union}, \eqref{eq:ch4-primal}, \eqref{eq:branch-subdivision} &
			$10{,}943$ & $98$ & $338$\\
			\midrule
			Total & & $1{,}203{,}014$ & $82{,}605$ & $338$\\
			\bottomrule
		\end{tabular*}
	\end{table}
	
	Table~\ref{tab:root-results} gives the results in the order in which we apply the tests. AAD and the corner-balance test, each followed by a rank test, together exclude more than $81\%$ of the initial branches. After all the tests in the table, only $338$ branches remain unresolved.
	
	For $127$ of these branches, the balance tests force additional side-length relations as in~\eqref{eq:forced-union}. We subdivide them accordingly and treat each of the other $211$ branches as a single parameter subdomain. This gives $2{,}150$ parameter subdomains, of which $968$ are excluded and $111$ are covered at this stage. Table~\ref{tab:subdomain-tests} gives the results for the remaining $1{,}071$ parameter subdomains.
	
	\begin{table}[!htb]
		\centering
		\caption{Tests on $1{,}071$ parameter subdomains of the $338$ remaining branches.}
		\label{tab:subdomain-tests}
		\small\renewcommand{\arraystretch}{1.06}
		\begin{tabular*}{\linewidth}{@{\extracolsep{\fill}}llrrr@{}}
			\toprule
			Deciding test & Reference & Excluded & Covered & Remaining\\
			\midrule
			Geometry and family equations & \eqref{eq:prototype-closure}, \eqref{eq:family-angle-test}, \eqref{eq:family-length-test}, \eqref{eq:closed-side-test} &
			$779$ & $11$ & $281$\\
			Joint supply and forced relations & \eqref{eq:forced-union}, \eqref{eq:ch4-dual} &
			$95$ & $1$ & $185$\\
			Supply on geometric subdomains & \eqref{eq:avc-rank}, \eqref{eq:conditional-feasibility}, \eqref{eq:branch-subdivision} &
			$173$ & $11$ & $1$\\
			Variable-angle closure and simplicity & \eqref{eq:worked164-side-contact}, \eqref{eq:worked164-final-gap} &
			$1$ & 0 & $0$\\
			\midrule
			Total & & $1{,}048$ & $23$ & $0$\\
			\bottomrule
		\end{tabular*}
	\end{table}
	
	The last subdomain has one free angle $0<\alpha_4<\pi/2$ and the weak order~\eqref{eq:worked164-order} given by $l_1=l_2<l_5<l_4<l_3$. As shown in Section~\ref{sec:worked164-subdivision}, it remains to exclude the case~\eqref{eq:worked164-length-domain}, in which $l_3>2l_5$. If $0<\alpha_4\leq\pi/6$, then by~\eqref{eq:worked164-side-contact} the nonadjacent sides~2 and~5 meet, contrary to~\eqref{eq:closed-side-test}. If $\pi/6<\alpha_4<\pi/2$, then by~\eqref{eq:worked164-final-gap} closure gives $l_3<2l_5$, a contradiction. This excludes the entire subdomain.
	
	Applying~\eqref{eq:branch-subdivision} recursively from the terminal cases back to their parent branches, including the cases settled before Table~\ref{tab:subdomain-tests}, we exclude $260$ of the $338$ remaining branches and cover the other $78$. Thus, of the $1{,}285{,}957$ initial branches, $1{,}203{,}274$ are excluded and $82{,}683$ are covered by the families in Table~\ref{tab:systems}. Hence every simple concave pentagon that tiles the plane belongs to one of the nineteen families in Table~\ref{tab:systems} that admit concave members.
	
	\begin{proof}[Proof of Theorem~\ref{thm:main}]
		Necessity follows in the convex case from Rao's classification~\cite[Section~4 and Table~2]{r1} and in the concave case from Theorem~\ref{thm:angles} and the classification above.
		
		Conversely, for every admissible choice of parameters in each family, the \hyperref[sec:representative-tilings]{constructions} in Section~\ref{sec:period-maps} and Appendix~\ref{app:moduli} give a periodic tiling of the plane, as illustrated in Figure~\ref{fig:tilings}.
		
		Using the exact parameters of the representatives in Table~\ref{tab:exclusive-pentagons}, we verify under all ten dihedral relabellings that each representative belongs to exactly one family in Table~\ref{tab:systems}. Hence no family can be omitted.
	\end{proof}
	
	For each family or branch in Table~\ref{tab:systems},
	Table~\ref{tab:avc-index} lists all candidate full vertex types
	whose angle equations hold identically on the corresponding
	affine angle space. Together with the angle sum, these equations
	define that same space. Special parameter values may admit
	additional types. The column $A$ gives the index in the full
	AVC catalogue up to dihedral relabelling (see~\cite{pentagon-data}). A dash marks an exclusively convex
	family.
	
	\begin{table}[htbp]
		\centering
		\caption{Candidate full vertex types for the twenty-five families in Table~\ref{tab:systems}.}
		\label{tab:avc-index}
		\bookmark[level=3,dest=table.\theHtable]{Table \thetable. Candidate full vertex types}
		\fontsize{9.5pt}{11.5pt}\selectfont
		\renewcommand{\arraystretch}{1.085}
		\begin{tabular}{@{}>{\centering\arraybackslash}p{3.2em}@{\hspace{1.1em}}p{\dimexpr\linewidth-7.2em\relax}@{\hspace{.8em}}>{\centering\arraybackslash}p{2.1em}@{}}
			\toprule
			Family & Candidate full vertex types & $A$\\
			\midrule
			\multirow{2}{*}{\hyperref[sys:shape-1-0]{$5_{1+0}$}} & $\alpha_1\alpha_2\alpha_3,\; \alpha_4^2\alpha_5^2$\hfill$(\alpha_4+\alpha_5=\pi)$ & $2$\\
			& $\alpha_4\alpha_5,\; \alpha_1^2\alpha_2^2\alpha_3^2$\hfill$(\alpha_4+\alpha_5=2\pi)$ & $1$\\
			\addlinespace[3pt]
			\multirow{2}{*}{\hyperref[sys:shape-1-1]{$5_{1+1}$}} & $\alpha_1\alpha_2\alpha_4,\; \alpha_3^2\alpha_5^2$\hfill$(\alpha_3+\alpha_5=\pi)$ & $4$\\
			& $\alpha_3\alpha_5,\; \alpha_1^2\alpha_2^2\alpha_4^2$\hfill$(\alpha_3+\alpha_5=2\pi)$ & $3$\\
			\addlinespace[3pt]
			\hyperref[sys:shape-2-2-1]{$5_{2+2}^{1}$} & $\alpha_3\alpha_5,\; \alpha_4^4,\; \alpha_1\alpha_2\alpha_4^3,\; \alpha_1^2\alpha_2^2\alpha_4^2,\; \alpha_1^3\alpha_2^3\alpha_4,\; \alpha_1^4\alpha_2^4$ & $16$\\
			\hyperref[sys:shape-2-2-2]{$5_{2+2}^{2}$} & $\alpha_1\alpha_2\alpha_4,\; \alpha_3^4,\; \alpha_3^3\alpha_5,\; \alpha_3^2\alpha_5^2,\; \alpha_3\alpha_5^3,\; \alpha_5^4$ & $12$\\
			\hyperref[sys:shape-2-2-3]{$5_{2+2}^{3}$} & $\alpha_3\alpha_5,\; \alpha_4^3,\; \alpha_1^2\alpha_2^2\alpha_4^2,\; \alpha_1^4\alpha_2^4\alpha_4,\; \alpha_1^6\alpha_2^6$ & $10$\\
			\hyperref[sys:shape-2-2-4]{$5_{2+2}^{4}$} & $\alpha_3\alpha_5,\; \alpha_1^3\alpha_2^3,\; \alpha_1^2\alpha_2^2\alpha_4^2,\; \alpha_1\alpha_2\alpha_4^4,\; \alpha_4^6$ & $20$\\
			\hyperref[sys:shape-2-2-5]{$5_{2+2}^{5}$} & $\alpha_1\alpha_2\alpha_4,\; \alpha_5^3,\; \alpha_3^2\alpha_5^2,\; \alpha_3^4\alpha_5,\; \alpha_3^6$ & $7$\\
			\addlinespace[3pt]
			\hyperref[sys:shape-2-3-1]{$5_{2+3}^{1}$} & $\alpha_1\alpha_3\alpha_4,\; \alpha_4\alpha_5^2,\; \alpha_1\alpha_2^2\alpha_3,\; \alpha_2^2\alpha_5^2$ & $52$\\
			\hyperref[sys:shape-2-3-2]{$5_{2+3}^{2}$} & $\alpha_1^2\alpha_3,\; \alpha_4\alpha_5^2,\; \alpha_2^2\alpha_3\alpha_4$ & $54$\\
			\hyperref[sys:shape-2-3-3]{$5_{2+3}^{3}$} & $\alpha_1\alpha_3,\; \alpha_2^4\alpha_4^2,\; \alpha_2^3\alpha_4^2\alpha_5,\; \alpha_2^2\alpha_4^2\alpha_5^2,\; \alpha_2\alpha_4^2\alpha_5^3,\; \alpha_4^2\alpha_5^4$ & $68$\\
			\hyperref[sys:shape-2-3-4]{$5_{2+3}^{4}$} & $\alpha_1\alpha_3^2,\; \alpha_4\alpha_5^2,\; \alpha_1\alpha_2^2\alpha_4$ & $57$\\
			\hyperref[sys:shape-2-3-5]{$5_{2+3}^{5}$} & $\alpha_2\alpha_5,\; \alpha_1^2\alpha_3\alpha_5,\; \alpha_2\alpha_3\alpha_4^2,\; \alpha_1^2\alpha_3^2\alpha_4^2$ & $74$\\
			\hyperref[sys:shape-2-3-6]{$5_{2+3}^{6}$} & $\alpha_2^2\alpha_3,\; \alpha_4\alpha_5^2,\; \alpha_1^2\alpha_3\alpha_4$ & $53$\\
			\addlinespace[3pt]
			\hyperref[sys:shape-3-2-1]{$5_{3+2}^{1}$} & $\alpha_1\alpha_4,\; \alpha_3^2\alpha_4,\; \alpha_5^4,\; \alpha_1\alpha_2^2\alpha_5^2,\; \alpha_2\alpha_3\alpha_5^3,\; \alpha_1^2\alpha_2^4,\; \alpha_1\alpha_2^3\alpha_3\alpha_5,\; \alpha_2^2\alpha_3^2\alpha_5^2,\; \alpha_1\alpha_2^4\alpha_3^2,\; \alpha_2^3\alpha_3^3\alpha_5,\; \alpha_2^4\alpha_3^4$ & $394$\\
			\hyperref[sys:shape-3-2-2]{$5_{3+2}^{2}$} & $\alpha_1\alpha_2^2,\; \alpha_2\alpha_3\alpha_5,\; \alpha_3^2\alpha_4,\; \alpha_1^2\alpha_4^2,\; \alpha_1\alpha_4\alpha_5^2,\; \alpha_5^4$ & ---\\
			\hyperref[sys:shape-3-2-3]{$5_{3+2}^{3}$} & $\alpha_1\alpha_4,\; \alpha_2^2\alpha_4,\; \alpha_3^4,\; \alpha_1\alpha_3^2\alpha_5^2,\; \alpha_2\alpha_3^3\alpha_5,\; \alpha_1^2\alpha_5^4,\; \alpha_1\alpha_2\alpha_3\alpha_5^3,\; \alpha_2^2\alpha_3^2\alpha_5^2,\; \alpha_1\alpha_2^2\alpha_5^4,\; \alpha_2^3\alpha_3\alpha_5^3,\; \alpha_2^4\alpha_5^4$ & $409$\\
			\hyperref[sys:shape-3-2-4]{$5_{3+2}^{4}$} & $\alpha_1\alpha_4,\; \alpha_4\alpha_5^2,\; \alpha_3^4,\; \alpha_1\alpha_2^2\alpha_3^2,\; \alpha_2\alpha_3^3\alpha_5,\; \alpha_1^2\alpha_2^4,\; \alpha_1\alpha_2^3\alpha_3\alpha_5,\; \alpha_2^2\alpha_3^2\alpha_5^2,\; \alpha_1\alpha_2^4\alpha_5^2,\; \alpha_2^3\alpha_3\alpha_5^3,\; \alpha_2^4\alpha_5^4$ & $387$\\
			\hyperref[sys:shape-3-2-5]{$5_{3+2}^{5}$} & $\alpha_1\alpha_2^2,\; \alpha_2\alpha_4\alpha_5,\; \alpha_3\alpha_4^2,\; \alpha_1^2\alpha_3^2,\; \alpha_1\alpha_3\alpha_5^2,\; \alpha_5^4$ & ---\\
			\hyperref[sys:shape-3-2-6]{$5_{3+2}^{6}$} & $\alpha_1\alpha_2^2,\; \alpha_2\alpha_4\alpha_5,\; \alpha_3\alpha_4^2,\; \alpha_1^2\alpha_3^2,\; \alpha_1\alpha_3\alpha_5^2,\; \alpha_5^4$ & ---\\
			\hyperref[sys:shape-3-2-7]{$5_{3+2}^{7}$} & $\alpha_3\alpha_5,\; \alpha_3\alpha_4^2,\; \alpha_1^4,\; \alpha_1^3\alpha_2\alpha_4,\; \alpha_1^2\alpha_2^2\alpha_5,\; \alpha_1^2\alpha_2^2\alpha_4^2,\; \alpha_1\alpha_2^3\alpha_4\alpha_5,\; \alpha_2^4\alpha_5^2,\; \alpha_1\alpha_2^3\alpha_4^3,\; \alpha_2^4\alpha_4^2\alpha_5,\; \alpha_2^4\alpha_4^4$ & $407$\\
			\hyperref[sys:shape-3-2-8]{$5_{3+2}^{8}$} & $\alpha_1^2\alpha_2,\; \alpha_1\alpha_2\alpha_4,\; \alpha_2\alpha_4^2,\; \alpha_3^4,\; \alpha_3^3\alpha_5,\; \alpha_3^2\alpha_5^2,\; \alpha_3\alpha_5^3,\; \alpha_5^4$ & $357$\\
			\hyperref[sys:shape-3-2-9]{$5_{3+2}^{9}$} & $\alpha_3\alpha_5,\; \alpha_2^2\alpha_3,\; \alpha_4^4,\; \alpha_1^2\alpha_4^2\alpha_5,\; \alpha_1\alpha_2\alpha_4^3,\; \alpha_1^4\alpha_5^2,\; \alpha_1^3\alpha_2\alpha_4\alpha_5,\; \alpha_1^2\alpha_2^2\alpha_4^2,\; \alpha_1^4\alpha_2^2\alpha_5,\; \alpha_1^3\alpha_2^3\alpha_4,\; \alpha_1^4\alpha_2^4$ & $394$\\
			\hyperref[sys:shape-3-2-10]{$5_{3+2}^{10}$} & $\alpha_2^3,\; \alpha_2^2\alpha_4,\; \alpha_2^2\alpha_5,\; \alpha_2\alpha_4^2,\; \alpha_2\alpha_4\alpha_5,\; \alpha_2\alpha_5^2,\; \alpha_4^3,\; \alpha_4^2\alpha_5,\; \alpha_4\alpha_5^2,\; \alpha_5^3,\; \alpha_1^2\alpha_3^2$ & ---\\
			\addlinespace[3pt]
			\hyperref[sys:shape-3-3]{$5_{3+3}$} & $\alpha_1\alpha_2^2,\; \alpha_2\alpha_4\alpha_5,\; \alpha_3\alpha_4^2,\; \alpha_1^2\alpha_3^2,\; \alpha_1\alpha_3\alpha_5^2,\; \alpha_5^4$ & ---\\
			\addlinespace[3pt]
			\hyperref[sys:shape-4-3]{$5_{4+3}$} & $\alpha_1^2\alpha_4,\; \alpha_2^2\alpha_5,\; \alpha_3\alpha_4^2,\; \alpha_1^2\alpha_3\alpha_5,\; \alpha_1\alpha_2\alpha_3^2,\; \alpha_3^2\alpha_4\alpha_5,\; \alpha_5^4,\; \alpha_3^3\alpha_5^2,\; \alpha_3^6$ & ---\\
			\bottomrule
		\end{tabular}
	\end{table}
	
	\section{A worked example}\label{sec:worked-avc164}
	
	Consider the following maximal good AVC from Section~\ref{sec:angles}.
	\[
	\begin{aligned}
		\mathcal X=\{\,&(0,0,0,0,4),\ (0,0,1,2,0),\ (0,1,0,1,3),
		(0,2,0,2,2),\ (0,3,0,3,1),\ (0,4,0,4,0),\\
		&(1,0,1,0,0),\ (1,2,0,0,2),\ (1,3,0,1,1),
		(1,4,0,2,0),\ (2,4,0,0,0)\,\}.
	\end{aligned}
	\]
	The five coordinates correspond to the corner labels $\alpha_1,\ldots,\alpha_5$. We consider tilings with $\operatorname{Compat}(\mathcal S)=\mathcal X$ as in Theorem~\ref{thm:angles}. Substituting $(1,0,1,0,0)$, $(0,0,1,2,0)$, $(0,0,0,0,4)$ and $(0,2,0,2,2)$ into the vertex angle equation $\sum_i w_i\alpha_i=2\pi$ of Section~\ref{sec:vertex-counts} gives
	\[
	\alpha_1+\alpha_3=\alpha_3+2\alpha_4=2\pi,\qquad
	2\alpha_5=\pi,\qquad \alpha_2+\alpha_4+\alpha_5=\pi.
	\]
	Solving these equations for the other four angles and using $\alpha_4>0$ and $\alpha_2>0$ from~\eqref{eq:normalize} gives
	\[
	(\alpha_1,\ldots,\alpha_5)
	=\bigl(2\alpha_4,\tfrac{\pi}{2}-\alpha_4,2\pi-2\alpha_4,
	\alpha_4,\tfrac{\pi}{2}\bigr),\qquad 0<\alpha_4<\tfrac{\pi}{2}.
	\]
	The eleven vectors in $\mathcal X$ are the candidate full types. By the half-vertex convention in Section~\ref{sec:vertex-counts}, halving the four vectors whose entries are all even gives the candidates
	\[
	\bm h\in\{(0,0,0,0,2),\ (0,1,0,1,1),\ (0,2,0,2,0),\ (1,2,0,0,0)\}.
	\]
	
	To identify a full vertex type of positive frequency as in Lemma~\ref{lem:reflex-start}, use the rows $i=3,4$ of the corner balance~\eqref{eq:angle-demand}. Only the full types $(1,0,1,0,0)$ and $(0,0,1,2,0)$ contain the concave corner $\alpha_3$, once each. The latter type also contains two $\alpha_4$ corners. These counts give
	\[
	n_F(1,0,1,0,0)+n_F(0,0,1,2,0)=1,\qquad
	2n_F(0,0,1,2,0)\le1.
	\]
	Hence $n_F(1,0,1,0,0)\ge\tfrac12$ for every tiling realising $\mathcal X$, independently of its weak order.
	
	As an example, we consider one of the $541$ weak orders of Section~\ref{sec:weak-orders}, namely
	\begin{equation}\label{eq:worked164-order}
		l_1=l_2<l_5<l_4<l_3 .
	\end{equation}
	
	\subsection[From fifteen candidate vertex types to four]{From fifteen candidate vertex types to four}\label{sec:worked164-configurations}
	
\begin{figure}[!htb]
		\centering
		\begin{tikzpicture}[x=1cm,y=1cm,every node/.style={font=\small}]
			\draw[thick] (0,0)--(6,0);
			\fill (0,0) circle (1.3pt) node[left] {$S_2$};
			\fill (3.2,0) circle (1.3pt) node[above right] {$S_3$};
			\fill (6,0) circle (1.3pt);
			\draw[<->] (0,.55)--node[above] {$l_2$} (3.2,.55);
			\draw[<->] (0,-.42)--node[below] {$l_j,\quad j\in\{3,4,5\}$} (6,-.42);
		\end{tikzpicture}
		\caption{The shorter side $S_2S_3$ would end in the interior of the longer side.}
		\label{fig:worked164-contact}
	\end{figure}
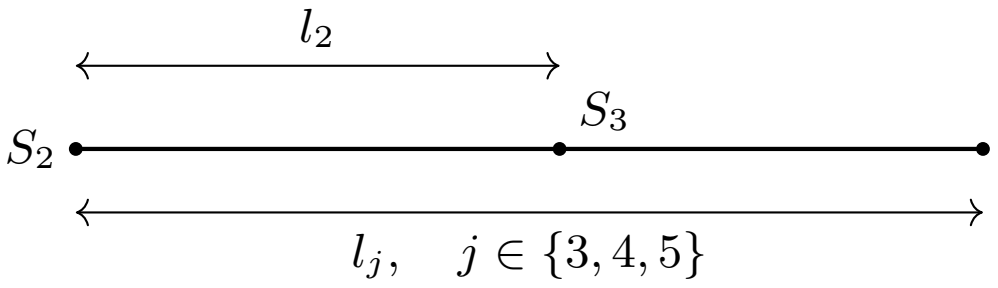

	We first test which full types can have positive frequency on this order. By Lemma~\ref{lem:far-end-compatibility}, every ray in a positive-frequency configuration must have an admissible far end. Consider $\bm v=(0,1,0,1,3)$. Follow side~2 from the unique $\alpha_2$ corner. The corner on the other side of this ray is labelled $\alpha_4$ or $\alpha_5$, so its side has length $l_3$, $l_4$ or $l_5$. All three exceed $l_2$ by~\eqref{eq:worked164-order}. The far end $S_3$ would therefore lie inside the longer side (Figure~\ref{fig:worked164-contact}), but no half vertex can contain the concave corner $\alpha_3$. Let $\mathcal D_3$ be the set of demand types for which side~2 is the shorter side and its far endpoint is $S_3$. Each occurrence of $\bm v$ contributes one such demand. Since no type in $\mathcal D_3$ has a compatible receiving position, summing \eqref{eq:demand-matching} over $d\in\mathcal D_3$ gives
	\[
	0\le n_F(\bm v)\le\sum_{d\in\mathcal D_3}\operatorname{demand}(d)
	=\sum_{d\in\mathcal D_3}\ \sum_{p\ {\rm compatible\ with}\ d}f(d,p)=0.
	\]
	
	Apply the cyclic-order test of Section~\ref{sec:cyclic-arrangements} to a candidate full type $\bm v$ with $v_2>0$. At each $\alpha_2$ corner, AAD rules out a partner longer than $l_2$ along $S_2S_3$, since $S_3$ would then lie at a half vertex. Since $l_2$ is a shortest length, the partner must be side~1 or~2. Its far end is then $S_1$, $S_2$ or $S_3$. The only candidate types containing $\alpha_3$ are $(1,0,1,0,0)$ and $(0,0,1,2,0)$. Neither contains $\alpha_2$ or a second $\alpha_3$, so only $S_1$ can share the far end with $S_3$. Thus each $S_2S_3$ ray must pair with an $S_2S_1$ ray of another $\alpha_2$ corner. Each $\alpha_2$ corner supplies one ray of each kind, and each ray can be used only once. Both neighbours of every $\alpha_2$ corner would therefore also be $\alpha_2$ corners. This would force the whole cyclic arrangement to consist of $\alpha_2$ corners.
	
	Each of the following eight full types also contains a corner with a different label. Hence none admits a compatible cyclic arrangement, and $n_F(\bm v)=0$ for each.
	\[
	(0,1,0,1,3),\,(0,2,0,2,2),\,(0,3,0,3,1),\,(0,4,0,4,0),\,(1,2,0,0,2),\,(1,3,0,1,1),\,(1,4,0,2,0),\,(2,4,0,0,0).
	\]
	The three remaining full vertex candidates are $(0,0,0,0,4)$, $(1,0,1,0,0)$ and $(0,0,1,2,0)$. The preceding cyclic-order argument does not apply to half vertices, whose corners form an open chain. All four half types remain candidates.
	
	As in Section~\ref{sec:supply-layers}, we sum the configuration frequencies by vertex type. The five corner balances~\eqref{eq:angle-demand} in~\eqref{eq:ch4-primal} then take the following matrix form. The rows correspond to $\alpha_1,\ldots,\alpha_5$ and the columns to the seven remaining vertex types, numbered $1,\ldots,7$ in the order shown.
	\begin{equation}\label{eq:worked-corner-matrix}
		K\bm n\mathrel{=}\begin{pmatrix}
			0&0&0&1&0&0&1\\
			0&1&2&0&0&0&2\\
			0&0&0&1&1&0&0\\
			0&1&2&0&2&0&0\\
			4&1&0&0&0&2&0
		\end{pmatrix}
		\begin{pmatrix}
			n_F(0,0,0,0,4)\\ n_H(0,1,0,1,1)\\ n_H(0,2,0,2,0)\\
			n_F(1,0,1,0,0)\\ n_F(0,0,1,2,0)\\ n_H(0,0,0,0,2)\\ n_H(1,2,0,0,0)
		\end{pmatrix}
		=\begin{pmatrix}1\\1\\1\\1\\1\end{pmatrix}\mathrel{=}\mathbf 1.
	\end{equation}
	
	Write $n_j$ for the $j$th entry of $\bm n$. The corner balances alone do not force any of these seven frequencies to vanish. Indeed, taking $n_1=n_3=1/8$ and $n_2=1/4$ in~\eqref{eq:worked-corner-matrix} gives the strictly positive solution
	\[
	\bm n=\tfrac18(1,2,1,6,2,1,2)^{\mathsf T}.
	\]
	
	To use the contact balances as well, we distinguish the configurations of each vertex type. For $1\leq j\leq7$, let $\mathcal C_j$ be the set of candidate configurations of the $j$th vertex type for the weak order~\eqref{eq:worked164-order}.
	
	As in Section~\ref{sec:cyclic-arrangements}, we enumerate cyclic orders at full vertices, up to cyclic shift, and linear orders at half vertices. For each corner $\alpha_i$, we consider both orders of its incident sides, denoted by $\alpha_i^+$ and $\alpha_i^-$ for an orientation-preserving and a reflected tile, respectively. We apply AAD to each consecutive pair as in Lemma~\ref{lem:far-end-compatibility}, using the original fifteen types.
	
	For a half vertex, we also consider each of the ten oriented host sides and the sign pairs of Section~\ref{sec:supply-layers} allowed by the weak order. For a nonzero sign, the side that ends first must end at a corner whose label is allowed at a half vertex. For a zero sign on an outer ray, we count the receiving position without testing the far-end corner pair. This relaxation retains every configuration of positive frequency. We obtain
	\[
	\begin{array}{@{}lrrrrrrr@{}}
		j&1&2&3&4&5&6&7\\ \hline
		\text{Oriented arrangements}&6&16&9&4&6&4&6\\
		\#\mathcal C_j&6&280&144&4&6&96&160
	\end{array}
	\]
	and hence $696$ columns, one for each configuration $C$.
	
	We seek a weighted sum of the balances with zero right-hand side and nonnegative coefficients. A positive coefficient of $n(C)$ then forces $n(C)=0$. 
	
	As in Section~\ref{sec:supply-cert}, we assign unknown weights $\bm u=(u_1,\ldots,u_5)^{\mathsf T}$ to the five corner equations, $y_r$ to the endpoint balances and $z_p\geq0$ to the aggregate bounds. The equality weights may have either sign. We retain the signed endpoint count $E_r(C)$ from~\eqref{eq:paired-ends} and write $B_{pC}$ for the number of demands minus the number of eligible receiving positions in the corresponding bound~\eqref{eq:host-capacity}. The coefficient of $n(C)$ is
	\begin{equation}\label{eq:worked-config-coefficient}
		c_C=\bm u^{\mathsf T}V(C)+\sum_r y_r E_r(C)+\sum_p z_p B_{pC}.
	\end{equation}
	The contact rows have right-hand side zero, so the weighted sum has right-hand side $\bm u^{\mathsf T}\mathbf1$.
	
	To eliminate the $j$th vertex type, we need $c_C>0$ for every $C\in\mathcal C_j$, while keeping all other coefficients nonnegative. We therefore introduce a common lower bound $t_j\geq0$ for these coefficients, so that $c_C\geq t_j$ for every $C\in\mathcal C_j$. When $\bm u^{\mathsf T}\mathbf1=0$, $t_j>0$ forces $n_j=0$.
	
	We use the equal-side endpoint balances~\eqref{eq:paired-ends} and the aggregate bounds derived from~\eqref{eq:demand-matching}--\eqref{eq:host-capacity}. We group the latter by the chain position (first or last), the far corner of the shorter side and the oriented host side. Here $p$ indexes these groups. The five corner balances, four nonzero endpoint balances and fifty nonzero aggregate bounds give a $59\times696$ coefficient matrix.
	
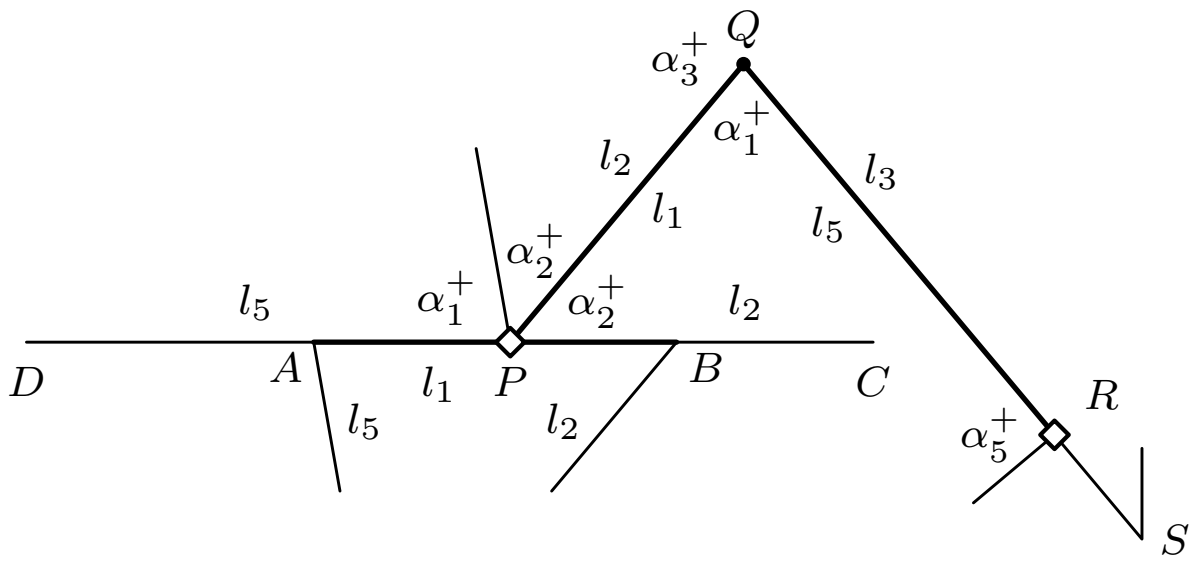
\begin{figure}[!htb]
		\centering
		\begin{tikzpicture}[
			x=1mm,y=1mm,font=\footnotesize,inner sep=.6pt,
			line cap=round,line join=round,
			half/.style={diamond,draw,fill=white,thick,
				inner sep=0pt,minimum size=2mm}]
			\coordinate (P) at (0,0);
			\coordinate (Q) at (50:24);
			\coordinate (R) at ($(Q)+(-50:32)$);
			\coordinate (S) at ($(Q)+(-50:41)$);
			\draw[line width=.55pt] (-32,0)--(24,0) (P)--++(100:13)
			(R)--++(220:7) (R)--(S)--++(90:6);
			\draw[line width=1pt] (P)--(Q)--(R);
			\draw[line width=1pt] (-13,0)--(11,0);
			\draw[line width=.55pt] (-13,0)--++(-80:10) (11,0)--++(230:{10*sin(80)/sin(50)});
			\foreach \x/\name in {-32/D,24/C}
			\node[below=1.35mm] at (\x,0) {$\name$};
			\node[below left=.65mm] at (-13,0) {$A$};
			\node[below right=.65mm] at (11,0) {$B$};
			\node[below=1.35mm] at (-4.7,0) {$l_1$};
			\node at (-9.6,-5.2) {$l_5$};
			\node at (3.55,-5.2) {$l_2$};
			\node[half] at (P) {};
			\node[below=1.35mm] at (P) {$P$};
			\fill (Q) circle (.48) node[above=.8mm] {$Q$};
			\node[half] at (R) {};
			\node at ($(R)+(3.1,2.7)$) {$R$};
			\node[right=.9mm] at (S) {$S$};
			\node at (145:5.1) {$\alpha_1^+$};
			\node at (74:6.3) {$\alpha_2^+$};
			\node at (25:6.4) {$\alpha_2^+$};
			\node at ($(Q)+(0,-4.2)$) {$\alpha_1^+$};
			\node at ($(Q)+(-4.1,.4)$) {$\alpha_3^+$};
			\node at ($(R)+(-4.2,0)$) {$\alpha_5^+$};
			\node at (-16.8,2.65) {$l_5$};
			\node at (15.6,2.65) {$l_2$};
			\path (P)--node[pos=.57,above left=.4mm] {$l_2$}
			node[pos=.57,below right=.4mm] {$l_1$} (Q);
			\path (Q)--node[pos=.36,below left=.4mm] {$l_5$}
			node[pos=.36,above right=.4mm] {$l_3$} (R);
		\end{tikzpicture}
		\caption{The half vertex $P$ on host $1^-$ and the full vertex $Q$.}
		\label{fig:worked164-pairings}
	\end{figure}

	Figure~\ref{fig:worked164-pairings} illustrates two columns of this matrix. At $P$, take the half-vertex chain $(\alpha_2^+,\alpha_2^+,\alpha_1^+)$ on the reflected host side $1^-$ with $A=S_1$ and $B=S_2$. The first ray points towards $B$ and the last towards $A$. Since $l_1=l_2<l_5$ by~\eqref{eq:worked164-order}, putting $s=PB$ gives
	\[
	PB=s<l_2=PC,\qquad PA=l_1-s<l_5=PD.
	\]
	Both outer sides extend beyond the corresponding host endpoints, so the sign pair is $(-,-)$ and neither end of the chain provides a receiving position (Section~\ref{sec:supply-layers}).
	
	Along $PQ$, the pair $(\alpha_2^+,\alpha_2^+)$ at $P$ corresponds to $(\alpha_3^+,\alpha_1^+)$ at $Q$. Let $y_{22}$ be the weight of the endpoint balance equating their frequencies, counting the pair at $P$ positively and that at $Q$ negatively. The other internal pair at $P$, $(\alpha_2^+,\alpha_1^+)$, is the same at both ends and contributes zero.
	
	Along $QR$, the ordered pair at $Q$ is $(\alpha_1^+,\alpha_3^+)$. Since $QR=l_5<l_3=QS$, the shorter side belongs to the first corner of the pair. Thus the full cycle at $Q$ requires $\alpha_5^+$ in the first position of the chain at $R$ on host $3^+$. Denote the weight of this aggregate bound by $z_{\rm first}(\alpha_5^+,3^+)$.
	
	The configurations at $P$ and $Q$ belong to $\mathcal C_7$ and $\mathcal C_4$, respectively. By~\eqref{eq:worked-config-coefficient}, their columns give
	\[
	u_1+2u_2+y_{22}\geq t_7,\qquad
	u_1+u_3-y_{22}+z_{\rm first}(\alpha_5^+,3^+)\geq t_4.
	\]
	The remaining inequalities follow in the same way.
	
	To eliminate as many vertex types as possible, we determine the corner and contact weights simultaneously by solving the linear programme
	\[
	\max \sum_{j=1}^{7}t_j
	\quad\text{s.t.}\quad
	\bm u^{\mathsf T}\mathbf1=0,\quad z_p\geq0,\quad
	0\leq t_j\leq1,\quad c_C\geq t_j
	\quad(C\in\mathcal C_j,\ 1\leq j\leq7).
	\]
	Indeed, since $n_j=\sum_{C\in\mathcal C_j}n(C)$, every nonnegative solution of the above balance system satisfies
	\[
	0\leq\sum_{j=1}^7 t_j n_j\leq\sum_C c_C n(C)\leq0.
	\]
	The upper bounds $t_j\leq1$ cap the contribution of each type to the objective. Since valid weighted sums can be added and rescaled by positive factors, all types that can be eliminated in this way can attain $t_j=1$ simultaneously.
	
	The optimum is $3$, attained at $\bm t=(1,1,1,0,0,0,0)^{\mathsf T}$. Indeed, the feasible balance in Section~\ref{sec:worked164-subdivision} has $n_4,n_5,n_6,n_7>0$, so $t_4=t_5=t_6=t_7=0$. The weights below give the matching lower bound.
	
	The weights need not be unique. We give a small integer solution that can be checked directly. The corner weights and their contributions to the seven types are
	\[
	\bm u=(-3,3,-1,0,1)^{\mathsf T},\qquad
	\bm u^{\mathsf T}K=(4,4,6,-4,-1,2,3).
	\]
	For instance, the contact weights $y_{22}=-3$ and $z_{\rm first}(\alpha_5^+,3^+)=1$ give $-3+6-3=0$ and $-3-1+3+1=0$ in the two columns above.
	
	In this solution, all four equal-side endpoint balances and twelve of the fifty aggregate bounds have nonzero weights. For two sides of equal length, the ordered pair $(\alpha_i^\varepsilon,\alpha_j^\delta)$ at one end corresponds to $(\alpha_{j+\delta}^\delta,\alpha_{i-\varepsilon}^\varepsilon)$ at the other, with indices taken modulo five.
	\[
	\begin{array}{@{}ccr@{}}
		\text{Pair counted positively}&\text{Pair counted negatively}&y_r\\ \hline
		(\alpha_1^-,\alpha_3^-)&(\alpha_2^-,\alpha_2^-)&3\\
		(\alpha_1^+,\alpha_1^-)&(\alpha_5^-,\alpha_5^+)&-1\\
		(\alpha_2^+,\alpha_2^+)&(\alpha_3^+,\alpha_1^+)&-3\\
		(\alpha_4^-,\alpha_4^+)&(\alpha_5^+,\alpha_5^-)&1
	\end{array}
	\]
	
	Each row below gives two separate aggregate bounds with the same weight, one for the first position and one for the last. The other $38$ weights for the aggregate bounds are zero.
	\[
	\begin{array}{@{}ccr@{}}
		\text{First position}&\text{Last position}&\text{Weight of each}\\ \hline
		(\alpha_1^+,3^-)&(\alpha_1^-,3^+)&1\\
		(\alpha_1^+,4^+)&(\alpha_1^-,4^-)&1\\
		(\alpha_1^+,5^-)&(\alpha_1^-,5^+)&1\\
		(\alpha_5^-,3^-)&(\alpha_5^+,3^+)&1\\
		(\alpha_5^+,3^+)&(\alpha_5^-,3^-)&1\\
		(\alpha_2^-,3^+)&(\alpha_2^+,3^-)&4
	\end{array}
	\]
	Substitution into~\eqref{eq:worked-config-coefficient} gives
	\[
	\begin{array}{@{}lrrrrrrr@{}}
		j&1&2&3&4&5&6&7\\ \hline
		\{c_C:C\in\mathcal C_j\}&\{4\}&\{4,5\}&\{5,9\}&\{0\}&\{0\}&\{0,1,2,3\}&\{0,1,4\}\\
		\text{Number attaining the minimum}&6&124&78&4&6&8&60\\
		\min_{C\in\mathcal C_j}c_C&4&4&5&0&0&0&0
	\end{array}
	\]
	
	For example, consider the chain $(\alpha_2^+,\alpha_2^+,\alpha_4^-,\alpha_4^-)$ on host $1^-$ with sign pair $(-,-)$. Its three internal rays pair sides $(1,2)$, $(1,3)$ and $(4,3)$, respectively. The first ray gives the same pair $(\alpha_2^+,\alpha_2^+)$ as at $P$ in Figure~\ref{fig:worked164-pairings}, contributing $y_{22}=-3$. On the other two rays, sides~1 and~4 are shorter than side~3 by~\eqref{eq:worked164-order}. Each shorter side belongs to the first corner of its pair. Their far corners $\alpha_1^+$ and $\alpha_5^-$ therefore give first-position demands on hosts of type $3^-$. Neither outer ray provides a receiving position. By~\eqref{eq:worked-config-coefficient},
	\[
	\begin{aligned}
		c_C&=2u_2+2u_4+y_{22}+z_{\rm first}(\alpha_1^+,3^-)+z_{\rm first}(\alpha_5^-,3^-)\\
		&=6-3+1+1=5,
	\end{aligned}
	\]
	attaining the minimum for the third type.
	
	Since the first three minima are at least one, these weights attain $t_1=t_2=t_3=1$. Multiplying each minimum by the corresponding frequency in~\eqref{eq:worked-corner-matrix} and using the weighted balance inequality of Section~\ref{sec:supply-cert} for~\eqref{eq:ch4-primal} gives
	\[
	0\leq 4n_1+4n_2+5n_3\leq\sum_C c_C n(C)\leq0.
	\]
	Hence $n_1=n_2=n_3=0$. Rows $2$, $4$ and $5$ of~\eqref{eq:worked-corner-matrix} then give
	\[
	2n_H(1,2,0,0,0)=1,\qquad
	2n_F(0,0,1,2,0)=1,\qquad
	2n_H(0,0,0,0,2)=1.
	\]
	The two full types containing $\alpha_3$ have total frequency $n_F(1,0,1,0,0)+n_F(0,0,1,2,0)=1$ by row~$3$. Hence $n_F(1,0,1,0,0)=\tfrac12$ as well. Thus each of the four remaining vertex types has frequency $\tfrac12$. In the grouped balance~\eqref{eq:vertex-balance}, each of the two half types $\bm h$ contributes its corrected vector type $2\bm h$ with coefficient $n_H(\bm h)/2=\tfrac14$. Substitution gives
	\[
	\begin{gathered}
		\mathcal S=\{(1,0,1,0,0),(0,0,1,2,0),(0,0,0,0,4),(2,4,0,0,0)\},\\
		\tfrac12(1,0,1,0,0)+\tfrac12(0,0,1,2,0)
		+\tfrac14(0,0,0,0,4)+\tfrac14(2,4,0,0,0)=\mathbf 1.
	\end{gathered}
	\]
	In particular, $(0,0,0,0,4)$ belongs to $\mathcal S$ through the half type $(0,0,0,0,2)$ alone.
	
	We check the rank condition~\eqref{eq:avc-rank} using the four vectors of $\mathcal S$ in the displayed order. The minor in columns $1,2,3,5$ of their four rows in $M(\mathcal S)$ gives
	\[
	\det\begin{pmatrix}
		1&0&1&0\\
		0&0&1&0\\
		0&0&0&4\\
		2&4&0&0
	\end{pmatrix}=16.
	\]
	The angle equations of $\mathcal X$ leave one free parameter, so $\operatorname{rank}M(\mathcal X)=4$. Since $\mathcal S\subseteq\mathcal X$, the minor gives $\operatorname{rank}M(\mathcal S)=4$ as well. Thus the four surviving types still determine $\mathcal X$.
	
	For $\bm v=(1,0,1,0,0)$, the number of side ends of length $l_3$ is $v_3+v_4=1$ by~\eqref{eq:worked164-order}. Since $n_F(\bm v)>0$, the parity test of Section~\ref{sec:forced-lengths} implies that some half-vertex type has positive frequency.
	
	\subsection[From local balance to a geometric obstruction]{From local balance to a geometric obstruction}\label{sec:worked164-subdivision}
	
	We now consider the frequencies of the two side pairings at the full vertex type $(1,0,1,0,0)$, whose frequency is $\tfrac12$. Its $\alpha_1$ corner has sides~1 and~5, and its $\alpha_3$ corner has sides~2 and~3. Let $\rho$ be the sum of $n(C)$ over configurations pairing side~1 with side~2 and side~5 with side~3. Let $\sigma$ be the corresponding sum for the other pairing, in which side~1 meets side~3 and side~5 meets side~2. Each occurrence counted by $\sigma$ sends two short sides ending at $S_2$ to half vertices, one on host side~3 and one on host side~5. Of the two remaining half-vertex types, only $(1,2,0,0,0)$ contains a corner labelled $\alpha_2$. On host side~3 the demand must be received on the ray towards $S_3$, and on host side~5 on the ray towards $S_1$. A half vertex has just one host and hence at most one such position. Apply~\eqref{eq:host-capacity} to these two demands, counting each eligible receiving position once. Substituting the frequencies found from~\eqref{eq:worked-corner-matrix} gives
	\[
	\begin{aligned}
		(1,1)\binom{\rho}{\sigma}&=n_F(1,0,1,0,0)=\tfrac12,&
		(0,2)\binom{\rho}{\sigma}&\le n_H(1,2,0,0,0)=\tfrac12 .
	\end{aligned}
	\]
	Thus $\sigma\le\tfrac14$ and $\rho=\tfrac12-\sigma\ge\tfrac14$, so the first pairing has positive frequency in every tiling on this branch.
	
	The local balance system~\eqref{eq:ch4-primal}, with the tile-state rows grouped as in Section~\ref{sec:cyclic-arrangements}, admits the following solution. Each configuration has frequency $\tfrac12$, all orientations are $+$, and both half vertices have sign pair $(0,0)$. Here $(i,h)$ means that side~$i$ ends on host side~$h$.
	\[
	\begin{array}{@{}cccc@{}}
		\text{Corners in order} & \text{Host}
		& \text{Demands sent} & \text{Demands received}\\ \hline
		\alpha_1,\alpha_3 & - & (5,3) & -\\
		\alpha_3,\alpha_4,\alpha_4 & - & (2,4),\ (4,3) & -\\
		\alpha_5,\alpha_5 & 3 & (5,4) & (5,3),\ (4,3)\\
		\alpha_2,\alpha_2,\alpha_1 & 4 & - & (2,4),\ (5,4)
	\end{array}
	\]
	Each demand is matched with its corresponding receiving position with frequency $\tfrac12$. The endpoint counts agree, and the grouped form of~\eqref{eq:tile-five} is satisfied by
	\[
	p_{\mathrm{tile}}(+,11001)
	=p_{\mathrm{tile}}(+,11111)=\tfrac12.
	\]
	All remaining frequencies are zero. Thus $\rho=\tfrac12$ and $\sigma=0$. The two sign pairs require
	\[
	l_3=l_4+l_5,\qquad l_4=l_2+l_5,
	\]
	which are consistent with the weak order~\eqref{eq:worked164-order}, for instance at length ratios $(1,1,5,3,2)$.
	
	For the weak order $l_1=l_2<l_5<l_4<l_3$ in~\eqref{eq:worked164-order}, Section~\ref{sec:forced-lengths} gives ten expressions for the signed gap between two shorter sides measured from opposite ends of a host side. Grouped by host length, they are
	\[
	\begin{array}{@{}c@{\qquad}l@{}}
		\text{Host length}&\text{Signed gaps }l_h-l_i-l_j\\ \hline
		l_5 & l_5-2l_1\\
		l_4 & l_4-2l_1,\quad l_4-l_1-l_5,\quad l_4-2l_5\\
		l_3 & l_3-2l_1,\quad l_3-l_1-l_5,\quad l_3-l_1-l_4,\quad
		l_3-2l_5,\quad l_3-l_4-l_5,\quad l_3-2l_4
	\end{array}
	\]
	
	Consider $g=l_3-2l_5$ on the branch where $l_5>2l_1$, $l_4<2l_5$ and $l_3<2l_4$. Two sides of length $l_5$ measured from opposite ends of side~3 overlap if $g<0$, meet end to end if $g=0$, and leave a gap if $g>0$. Keeping the weak order~\eqref{eq:worked164-order} and the three preceding inequalities fixed, we partition the current parameter domain into these three subdomains according to the sign of $g$, as in~\eqref{eq:branch-subdivision}. To test the first two, use the four types that remain after the zero-frequency test. By Lemmas~\ref{lem:window} and~\ref{lem:far-end-compatibility}, each pair of consecutive angles in a positive-frequency configuration must admit compatible far ends among these four types. For the outer rays of a half-vertex chain, we use the same relaxed test as in Section~\ref{sec:worked164-configurations}.
	
	We apply the endpoint balance~\eqref{eq:paired-ends} of Section~\ref{sec:supply-layers} to six types of shared segments. In $(i^\varepsilon,j^\delta;s,t)$, the first two entries specify the oriented sides, and $s,t$ record which sides end at the near and far endpoints, respectively. We write $L$ for the first side only, $R$ for the second side only and $B$ for both. To read the segment from the opposite end, reverse both ordered pairs and interchange $L$ and $R$. For example, $(1^-,3^+;B,L)$ becomes $(3^+,1^-;R,B)$. We use the following six ends.
	\[
	\begin{array}{c|ccc}
		\text{row}&1&2&3\\
		& (1^-,3^+;B,L)&(3^-,5^-;B,R)&(3^-,5^+;R,B)\\[2pt]
		\text{row}&4&5&6\\
		& (1^+,3^-;L,B)&(3^+,5^-;B,R)&(3^+,5^+;R,B)
	\end{array}
	\]
	Let $E_C$ be the six-entry column for $n(C)$. In each row count the listed end positively and the opposite end negatively. Thus $\sum_C E_C n(C)=\bm 0$. Writing $\bm q_j$ for the $j$th unit column of $\mathbb R^6$, enumeration of the allowed cyclic orders and half-vertex chains gives the following columns. In both cases the prescribed inequalities give $l_3,l_4>2l_1$ and $l_3\le 2l_5<l_4+l_5$. When $g=0$, we also have $l_3>l_1+l_5$. For every remaining undetermined gap, we retain all three possible signs. The two counts in each row correspond to $g<0$ and $g=0$, respectively.
	\[
	\begin{array}{c|rr|l|l}
		&\multicolumn{2}{c|}{\#\,C}&
		\multicolumn{2}{c}{\text{distinct columns }E_C}\\
		\text{type}&g<0&g=0&g<0&g=0\\ \hline
		(1,0,1,0,0)&4&4&\bm q_1,\bm q_2,-\bm q_4,-\bm q_6&
		\bm q_1,\bm q_2,-\bm q_4,-\bm q_6\\
		(0,0,1,2,0)&6&6&\bm0&\bm0\\
		(0,0,0,0,2)&20&22&\bm0&\bm0,\ -\bm q_2+\bm q_3,\ -\bm q_5+\bm q_6\\
		(1,2,0,0,0)&60&56&\bm0&\bm0
	\end{array}
	\]
	For instance, $(\alpha_3^+,\alpha_1^-)$ at $(1,0,1,0,0)$ contributes $\bm q_1$. When $g=0$, two sides of length $l_5$ can fill host side~3 exactly. The chain $(\alpha_5^+,\alpha_5^-)$ on host $3^-$ then contributes $-\bm q_2+\bm q_3$. Use the column calculation of~\eqref{eq:worked-config-coefficient} with the six endpoint rows weighted by $\bm y^{\mathsf T}=(1,1,1,-1,-1,-1)$ and all other weights zero. Multiplying the columns above gives
	\[
	\begin{gathered}
		\bm y^{\mathsf T}E_C=
		\begin{cases}1,&C\text{ of full type }(1,0,1,0,0),\\
			0,&C\text{ of any of the other three types},
		\end{cases}\\[3pt]
		0=\bm y^{\mathsf T}\sum_C E_C n(C)
		=n_F(1,0,1,0,0)=\tfrac12.
	\end{gathered}
	\]
	For the normalisation in~\eqref{eq:ch4-dual}, subtract the corner balance consequence $n_F(1,0,1,0,0)=\tfrac12$ from the weighted endpoint equation $n_F(1,0,1,0,0)=0$ and multiply by two. For either nonpositive sign the result is
	\[
	0=2\bigl(n_F(1,0,1,0,0)-n_F(1,0,1,0,0)\bigr)
	=2(0-\tfrac12)=-1.
	\]
	Thus the endpoint balance forces $g>0$, or $l_3>2l_5$, on this branch. Since $2l_1<l_5<l_4<l_3$, the gaps $l_4-2l_1$ and $l_3-2l_1$ are positive. The gap $l_3-l_1-l_5$ is also positive because $l_1+l_5<2l_5<l_3$.
	
	The weak order~\eqref{eq:worked164-order} contributes a single subdomain to Table~\ref{tab:subdomain-tests}. Within this subdomain we make eight successive splits, each replacing one case by the three signs of a length difference. This gives $1+2\cdot8=17$ cases, of which the joint supply and geometric tests exclude sixteen. Seven comparisons occur along the surviving path. In addition to the four signs above, the last three give $l_4>l_1+l_5$, $l_3>l_1+l_4$ and $l_3<l_4+l_5$. The remaining subdomain is given by
	\begin{equation}\label{eq:worked164-length-domain}
		2l_1<l_5,\qquad l_1+l_5<l_4<2l_5,\qquad
		\max\{l_1+l_4,2l_5\}<l_3<\min\{l_4+l_5,2l_4\}.
	\end{equation}
	
	We can check all seventeen cases at once by deriving a bound that uses only the weak order~\eqref{eq:worked164-order}, simplicity and closure. Put $s=\sin\alpha_4$ and $k=\cos\alpha_4$. Take $S_1=0$, $S_5=l_5$ and traverse the boundary counterclockwise. In~\eqref{eq:mod-reconstruct}, $\varphi_1=0$. In the present frame the first side has argument $-2\alpha_4$. Substituting the angle vector at the start of the example and rotating all directions by $-2\alpha_4$ gives
	\[
	(\bm e_1,\ldots,\bm e_5)=
	(e^{-2\mathrm i\alpha_4},\ s+\mathrm i k,\ s-\mathrm i k,\ \mathrm i,\ -1).
	\]
	For the weak order~\eqref{eq:worked164-order}, the length increments of Section~\ref{sec:closure-relations} are $\boldsymbol\delta=(l_1,l_5-l_1,l_4-l_5,l_3-l_4)^{\mathsf T}>0$. Expressing $\bm l=(l_1,\ldots,l_5)^{\mathsf T}$ in these increments and normalising the perimeter by~\eqref{eq:normalize} gives
	\[
	\bm l=R\boldsymbol\delta,\quad
	R=\begin{pmatrix}1&0&0&0\\1&0&0&0\\1&1&1&1\\1&1&1&0\\1&1&0&0\end{pmatrix},
	\qquad \mathbf1^{\mathsf T}R\boldsymbol\delta=(5,3,2,1)\boldsymbol\delta=1.
	\]
	Substituting the side directions and lengths into the closure equation~\eqref{eq:prototype-closure} gives $(\bm e_1,\ldots,\bm e_5)R\boldsymbol\delta=0$. With $l_2=l_1$ its real and imaginary parts read
	\[
	\begin{pmatrix}
		\cos(2\alpha_4)+s&s&0&-1\\
		k-\sin(2\alpha_4)&-k&1&0
	\end{pmatrix}
	\begin{pmatrix}l_1\\l_3\\l_4\\l_5\end{pmatrix}=\binom00.
	\]
	Solving these two rows for $l_5$ and $l_4$ gives
	\begin{equation}\label{eq:worked164-closure-components}
		l_5=l_1\cos(2\alpha_4)+(l_1+l_3)s,\qquad
		l_4=l_1\sin(2\alpha_4)+(l_3-l_1)k.
	\end{equation}
	For sides~2 and~5, simplicity~\eqref{eq:closed-side-test} requires that $S_2+u(S_3-S_2)=S_1+v(S_5-S_1)$ have no solution with $u,v\in[0,1]$. Substituting $S_2=l_1e^{-2\mathrm i\alpha_4}$, $S_3-S_2=l_1(s+\mathrm i k)$, $S_1=0$ and $S_5=l_5$ gives
	\[
	\begin{pmatrix}l_1s&-l_5\\l_1k&0\end{pmatrix}
	\binom uv=l_1\binom{-\cos(2\alpha_4)}{\sin(2\alpha_4)}.
	\]
	Since $k>0$, the second row gives $u=2s$. In the first row $\cos(2\alpha_4)+2s^2=1$, so $v=l_1/l_5$. The intersection of the supporting lines is therefore
	\begin{equation}\label{eq:worked164-side-contact}
		S_2+u(S_3-S_2)=l_1=S_1+v(S_5-S_1),\qquad
		u=2s,\quad v=l_1/l_5.
	\end{equation}
	If $0<\alpha_4\le\pi/6$, then $0<u\le1$ and $0<v<1$ in~\eqref{eq:worked164-side-contact}. The two closed sides meet, including at $S_3$ when $\alpha_4=\pi/6$. This violates simplicity. If $\pi/6<\alpha_4<\pi/2$, then $\tfrac12<s<1$. Substituting the first equation of~\eqref{eq:worked164-closure-components} into $g$ gives
	\begin{equation}\label{eq:worked164-final-gap}
		\begin{aligned}
			g=l_3-2l_5
			&=(1-2s)l_3-2l_1\bigl(\cos(2\alpha_4)+s\bigr)\\
			&=(1-2s)l_3-2l_1(1-s)(1+2s)<0 .
		\end{aligned}
	\end{equation}
	In particular, this excludes~\eqref{eq:worked164-length-domain}. To see that the other cases are also impossible, subtract $l_5$ from $l_3$ using~\eqref{eq:worked164-closure-components}. We obtain
	\[
	0<l_3-l_5=(1-s)\bigl(l_3-(1+2s)l_1\bigr).
	\]
	Hence $l_3>(1+2s)l_1$. Substituting this strict bound back into~\eqref{eq:worked164-closure-components} gives $l_5>(1+2s)l_1>2l_1$. Together with~\eqref{eq:worked164-final-gap} and the weak order, this yields
	\[
	2l_1<l_5<l_4<l_3<2l_5<2l_4.
	\]
	Every simple closed candidate therefore lies in the case $g<0$ of the endpoint test above. That test excludes this case, so the whole weak order~\eqref{eq:worked164-order} is excluded for $\mathcal X$.
	
	\subsection{Accounting for all 541 weak orders}
	
	Keeping $\mathcal X$ fixed, we now pass from the weak order~\eqref{eq:worked164-order} to all $541$ weak orders of the five side lengths. Table~\ref{tab:worked164-orders} summarises the initial tests, counting each weak order once.
	
	\begin{table}[!htb]
		\centering
		\caption{Tests on the $541$ weak orders for $\mathcal X$.}
		\label{tab:worked164-orders}
		\small\renewcommand{\arraystretch}{1.07}
		\begin{tabular*}{\linewidth}{@{\extracolsep{\fill}}llrrr@{}}
			\toprule
			Deciding test & Reference & Excluded & Covered & Remaining\\
			\midrule
			AAD and rank & Lemma~\ref{lem:far-end-compatibility}, \eqref{eq:avc-rank} & 140 & 0 & 401\\
			Corner balance and rank & \eqref{eq:vertex-balance}, \eqref{eq:avc-rank} & 164 & 0 & 237\\
			$5_{1+1}$ after dihedral relabelling ($\alpha_1+\alpha_3=2\pi$ here) & \eqref{eq:family-angle-test}, \eqref{eq:family-length-test} & 0 & 67 & 170\\
			Contact and tile balances & \eqref{eq:ch4-primal}, \eqref{eq:ch4-dual} & 104 & 0 & 66\\
			Rank after contact balance & \eqref{eq:avc-rank}, \eqref{eq:ch4-primal} & 6 & 0 & 60\\
			Further side relations and balance & \eqref{eq:forced-union}, \eqref{eq:ch4-primal}, \eqref{eq:branch-subdivision} & 44 & 0 & 16\\
			\midrule
			Total & & 458 & 67 & 16\\
			\bottomrule
		\end{tabular*}
	\end{table}
	
	The $16$ remaining weak orders yield $158$ subdomains (Table~\ref{tab:worked164-subdomains}). The $17$ cases considered in Section~\ref{sec:worked164-subdivision} arise from a further subdivision of one of these subdomains.
	
	\begin{table}[!htb]
		\centering
		\caption{Tests on the $158$ subdomains of the $16$ remaining weak orders.}
		\label{tab:worked164-subdomains}
		\small\renewcommand{\arraystretch}{1.07}
		\begin{tabular*}{\linewidth}{@{\extracolsep{\fill}}llrrr@{}}
			\toprule
			Deciding test & Reference & Excluded & Covered & Remaining\\
			\midrule
			Closure and simplicity & \eqref{eq:prototype-closure}, \eqref{eq:closed-side-test} & 103 & 0 & 55\\
			Weighted balances & \eqref{eq:ch4-dual} & 41 & 0 & 14\\
			Joint supply and geometry & \eqref{eq:conditional-feasibility} & 11 & 0 & 3\\
			Family membership & \eqref{eq:family-angle-test}, \eqref{eq:family-length-test} & 0 & 2 & 1\\
			Variable-angle closure and simplicity & Section~\ref{sec:worked164-subdivision}, \eqref{eq:worked164-side-contact}--\eqref{eq:worked164-final-gap} & 1 & 0 & 0\\
			\midrule
			Total & & 156 & 2 & 0\\
			\bottomrule
		\end{tabular*}
	\end{table}
	
	Both covered subdomains satisfy $l_3=2l_5$ and either $l_3=l_2+l_5$ or $l_3=2l_2$. Thus $l_2=l_5$ gives $5_{1+1}$. Both subdomains are in fact empty since their weak order requires $l_5<l_2$. This completes the classification of all $541$ weak orders for $\mathcal X$.
	
	\section{How many tilings does a fixed pentagon admit?}\label{sec:tiling-counts}
	For Theorem~\ref{thm:tiling-counts}, fix a generic tileable pentagon $P$ and consider an arbitrary tiling by $P$, without assuming periodicity.  On tile $T_j$, the side $l_{i,j}$ of length $l_i$ joins the corners $\alpha_{i,j}$ and $\alpha_{i+1,j}$. We use the AAD notation of Wang and Yan~\cite[Section~2.5 and Lemma~10]{wang-yan-pent}. Bars denote rays, and superscripts give the corner labels at the far ends of the sides. A product of angles with single subscripts specifies a vertex type irrespective of order.
	
	For two consecutive angles, if the corresponding sides differ in length, the shorter side ends at a half vertex.
	
	\subsection{Uniqueness in \texorpdfstring{$5_{1+0}$}{5(1+0)}}\label{sec:count-strip}
	In the parametrisation of Appendix~\ref{sec:mod-high}, $\alpha_3$ and $\alpha_4$ are free, and varying $l_2$ alone changes $\alpha_1$. Thus $\alpha_1,\alpha_3,\alpha_4$ vary independently on either branch. The lengths are generically linearly independent over $\mathbb Q$. Indeed, in the scale $l_3+l_5=1$, changing $\alpha_3$ affects only $l_1$ among the lengths, and $l_2,l_3,l_4$ are free. Reversing the labelling to $(3,2,1,5,4)$ if necessary, we may assume $l_3>l_5$.
	
	The case $\alpha_4+\alpha_5=2\pi$ is treated in Appendix~\ref{app:count-10}. Suppose $\alpha_4+\alpha_5=\pi$. Since $\alpha_1+\alpha_2+\alpha_3=2\pi$, the candidate AVC for a generic $P$ is
	\[
	\mathrm{AVC}=\{\,(1,1,1,0,0),\ (0,0,0,2,2)\,\}.
	\]
	Hence $\alpha_1,\alpha_2,\alpha_3$ occur only at full vertices of type $\alpha_1\alpha_2\alpha_3$. The chains opposite $l_1$ and $l_2$ consist of whole sides. By independence each is a single side of the same length, with endpoints interchanged since no corner repeats. Thus $l_5$ at $\alpha_1$ and $l_3$ at $\alpha_3$ lie on the same ray. Since $l_5<l_3$, every $\alpha_5$ occurs at a half vertex $\alpha_4\alpha_5$. Both $\alpha_1\alpha_2\alpha_3$ and $\alpha_4\alpha_5$ have frequency one by~\eqref{eq:vertex-balance}.
	
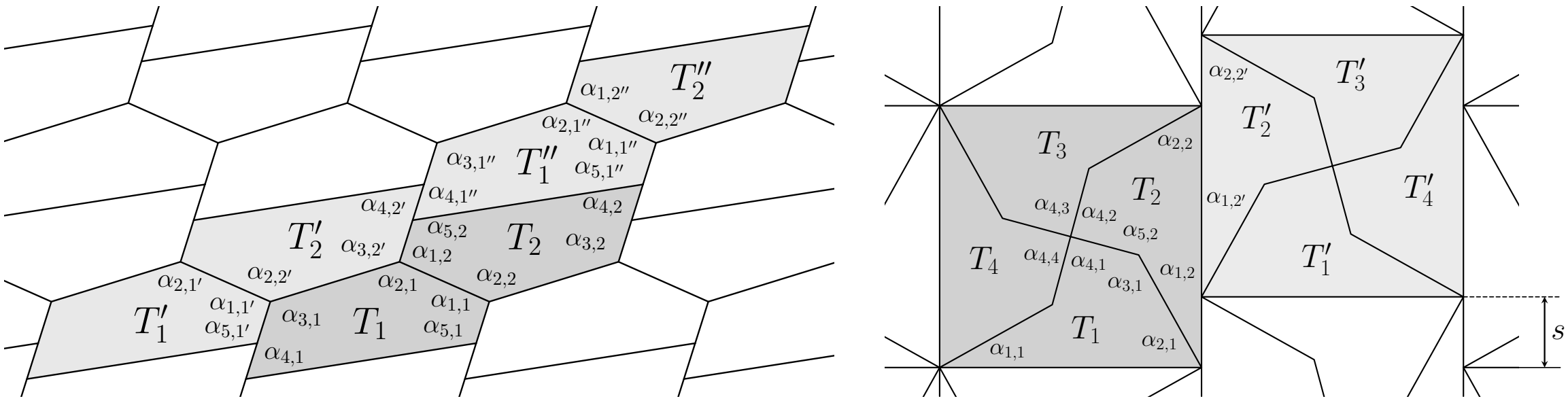
\begin{figure}[htbp]
		\centering
		\resizebox{!}{108pt}{\begin{tikzpicture}[x=2pt,y=2pt,line join=round,line cap=round,
				every node/.style={inner sep=0pt,outer sep=0pt},
				tile/.style={font=\fontsize{20}{21}\selectfont},
				corner/.style={font=\fontsize{14}{15}\selectfont}]
				\def\lo{(0,0)--(-23.700,10.521)--(-57.806,0)--
					(-64.257,-20.428)--(-3.468,-10.983)--cycle}
				\def\hi{(-23.700,10.521)--(0,0)--(34.106,10.521)--
					(40.557,30.949)--(-20.232,21.504)--cycle}
				\clip (-128,-25) rectangle (91,78);
				\foreach \dx/\dy/\tone in {
					0/0/18,-57.806/0/9,44.025/41.932/9}{
					\begin{scope}[shift={(\dx,\dy)}]
						\fill[black!\tone] \lo;
						\fill[black!\tone] \hi;
					\end{scope}
				}
				\foreach \s in {-1,...,3}{
					\foreach \k in {-3,...,3}{
						\begin{scope}[shift={({57.806*\k-13.781*\s},{41.932*\s})}]
							\draw[line width=.85pt]
							(-57.806,0)--(-23.700,10.521)--(0,0)--(-9.919,-31.411)
							(-64.257,-20.428)--(-3.468,-10.983);
						\end{scope}
					}
				}
				\foreach \dx/\dy/\pr in {
					0/0/{},-57.806/0/{'},44.025/41.932/{''}}{
					\begin{scope}[shift={(\dx,\dy)}]
						\node[tile] at (-31.4,-5.8) {$T_1\pr$};
						\node[tile] at (9.3,16.5) {$T_2\pr$};
					\end{scope}
				}
				\foreach \x/\y/\i/\j in {
					-10/-.8/1/1,-24/4.4/2/1,-49.4/-4.8/3/1,
					-54/-14.6/4/1,-12/-7.6/5/1,
					-15/12.2/1/2,2/6.1/2/2,25.5/15.4/3/2,
					30/25.1/4/2,-11/18.6/5/2,
					-67.7/-1.5/1/1',-81.5/4.4/2/1',-69/-7.8/5/1',
					-57.8/6.5/2/2',-33.1/13.7/3/2',-27.8/24.6/4/2',
					32.8/40.7/1/1'',20.5/46.4/2/1'',-4.6/36.7/3/1'',
					-9.4/27.7/4/1'',29.2/34.4/5/1'',
					30.7/55/1/2'',46/48/2/2''}{
					\node[corner] at (\x,\y) {$\alpha_{\i,\j}$};
				}
		\end{tikzpicture}}\hspace{1.4em}\resizebox{!}{108pt}{\begin{tikzpicture}[x=2pt,y=2pt,line join=round,line cap=round,
				every node/.style={inner sep=0pt,outer sep=0pt},
				tile/.style={font=\fontsize{25}{26}\selectfont},
				corner/.style={font=\fontsize{18}{19}\selectfont}]
				\def\seams{(0,0)--(43,24)--(50,50)--(57,76)--(100,100)
					(100,0)--(76,43)--(50,50)--(24,57)--(0,100)}
				\def\slide{27}
				\begin{scope}
					\clip (-21,-11) rectangle (221,138);
					\fill[black!18] (0,0) rectangle (100,100);
					\fill[black!8] (100,\slide) rectangle (200,{100+\slide});
					\foreach \x in {0,100,200}{
						\draw[line width=1.1pt] (\x,-11)--(\x,138);
					}
					\foreach \x/\y/\sign in {
						0/0/-1,0/0/1,200/\slide/-1,200/0/1}{
						\begin{scope}[shift={(\x,\y)},xscale=\sign]
							\foreach \h in {-100,0,100}{
								\begin{scope}[shift={(0,\h)}]
									\draw[line width=1.1pt] (0,0)--(100,0) \seams;
								\end{scope}
							}
						\end{scope}
					}
				\end{scope}
				\foreach \offset/\rise/\sign/\pr in {
					0/0/1/{},200/\slide/-1/{'}}{
					\begin{scope}[shift={(\offset,\rise)},xscale=\sign]
						\foreach \x/\y/\j in {
							56/14.4/1,79/67.5/2,43/85/3,17/41/4}{
							\node[tile] at (\x,\y) {$T_{\j}\pr$};
						}
					\end{scope}
				}
				\foreach \x/\y/\i/\j in {
					26/5.8/1/1,84/9/2/1,71/31.2/3/1,57/39.4/4/1,
					90.9/36.2/1/2,90/85.6/2/2,61/58/4/2,76.8/51/5/2,
					43/61/4/3,39/42/4/4,109.5/63.8/1/2',110.4/111.9/2/2'}{
					\node[corner] at (\x,\y) {$\alpha_{\i,\j}$};
				}
				\draw[densely dashed,line width=.85pt] (200,\slide)--(237,\slide);
				\draw[line width=.85pt] (221,0)--(237,0);
				\draw[<->,>=stealth,line width=1.2pt] (231,0)--(231,\slide)
				node[midway,right=5pt,font=\fontsize{24}{25}\selectfont] {$s$};
		\end{tikzpicture}}
		\caption{Forced strips in $5_{1+0}$ (left) and a column shifted by $s$ in $5_{2+2}^{1}$ (right).}
		\label{fig:counts-strip}\label{fig:counts-square}
	\end{figure}

	In Figure~\ref{fig:counts-strip} (left), take any tile $T_1$. At $\alpha_{1,1}$, matching $l_{1,1}$ with $l_{1,2}$ determines $T_2$. We have
	\[
	\begin{aligned}
		\alpha_{1,2}\alpha_{2,1}\cdots
		&=\alpha_1\alpha_2\alpha_3
		=\thick^{\alpha_5}\alpha_{1,2}^{\alpha_2}
		\thick^{\alpha_1}\alpha_{2,1}^{\alpha_3}
		\thick^{\alpha_2}\alpha_{3,2'}^{\alpha_4}\thick,\\
		\alpha_{2,2'}\alpha_{3,1}\cdots
		&=\alpha_1\alpha_2\alpha_3
		=\thick^{\alpha_1}\alpha_{2,2'}^{\alpha_3}
		\thick^{\alpha_2}\alpha_{3,1}^{\alpha_4}
		\thick^{\alpha_5}\alpha_{1,1'}^{\alpha_2}\thick.
	\end{aligned}
	\]
	The first AAD determines $T'_2$ along $l_{2,1}$, and the second determines $T'_1$ along $l_{1,2'}$. Repeating at $\alpha_{1,1'}$ extends the strip to the left. Matching $l_{2,2}$ at $\alpha_{2,2}$ extends it to the right. In the first AAD, $\alpha_{5,2}$ lies in the interior of $l_{3,2'}$. Let $T''_1$ supply the corner $\alpha_{4,1''}$ at $\alpha_{5,2}$. If $l_{3,1''}$ met $l_{4,2}$ along the internal ray, the chain opposite $l_{3,1''}$ would start with $l_{4,2}$ and end at the full vertex $\alpha_{3,1''}$. It would consist of whole sides, giving
	\[
	l_3=l_4+\sum_{i=1}^5 m_i l_i,\qquad m_i\in\mathbb Z_{\geq0},
	\]
	contrary to linear independence. Hence $l_{4,2}$ matches $l_{4,1''}$ and
	\[
	\alpha_{5,2}\cdots=\alpha_4\alpha_5
	=\thick^{\alpha_1}\alpha_{5,2}^{\alpha_4}
	\thick^{\alpha_5}\alpha_{4,1''}^{\alpha_3}\thick.
	\]
	This determines $T''_1$, and matching $l_{1,1''}$ with $l_{1,2''}$ determines $T''_2$. The argument at $\alpha_{1,1}$ can now be repeated at $\alpha_{1,1''}$ to determine the strip above. The same argument at $\alpha_{5,1}$ determines the strip below. The translations from $T_1$ to $T'_1$ and $T''_1$ are independent by Appendix~\ref{sec:mod-high}. Repetition in both directions gives the periodic tiling in Figure~\ref{fig:tilings} with $N=2$. Hence $\#\mathcal T(P)=1$ on this branch.
	
	\subsection{Square subdivisions in \texorpdfstring{$5_{2+2}^{1}$}{5(2+2), case 1}}\label{sec:count-square}
	By Table~\ref{tab:systems}, $\alpha_3+\alpha_5=2\pi$, $\alpha_1+\alpha_2=\alpha_4=\pi/2$, $l_2=l_5$ and $l_3=l_4$. In Figure~\ref{fig:counts-square} (right), start at $\alpha_{3,1}$ and match $l_{3,1},l_{2,1}$ with $l_{4,2},l_{5,2}$, respectively. Then
	\[
	\alpha_{3,1}\alpha_{5,2}=\alpha_3\alpha_5
	=\thick^{\alpha_2}\alpha_{3,1}^{\alpha_4}
	\thick^{\alpha_4}\alpha_{5,2}^{\alpha_1}\thick.
	\]
	This determines $T_2$. Repeating this AAD along $l_{3,2}$ and then $l_{3,3}$ gives $T_3,T_4$ and completes $\alpha_4^4$. The internal sides cancel in pairs, leaving the four $l_{1,j}$ bounding a square. Its winding number is one inside and zero outside, so the tiles fill it exactly once. Reflection gives a distinct subdivision since all four tiles are rotations of $T_1$ and a generic $P$ has no reflection symmetry.
	
	Two nonparallel contacts prevent adjacent tiles from sliding within a square. Whole columns can slide independently. Shifting the column of $T'_1,T'_2,T'_3,T'_4$ up by $0<s<l_1$ leaves $l_{1,2}$ and $l_{1,2'}$ overlapping by $l_1-s$. Even for $s=0$, independent choices in the squares give $\#\mathcal T(P)=2^{\aleph_0}$ by the following lemma.
	
	\begin{lemma}\label{lem:independent-choices}
		For any fixed $P$, $\#\mathcal T(P)\leq 2^{\aleph_0}$. Equality holds if a tiling contains infinitely many regions with disjoint interiors, each independently admitting two distinct subdivisions by copies of $P$.
	\end{lemma}
	\begin{proof}
		A countable sequence of isometries specifies each tiling, giving the upper bound. Fix one subdivision and a tile in it. The other choices give $2^{\aleph_0}$ tilings, at most countably many per isometry class, since each tile can be mapped to the fixed tile in only finitely many ways.
	\end{proof}
	
	\subsection{The remaining families}\label{sec:count-rest}
	In nineteen of the remaining twenty-three families, the AADs in Appendix~\ref{app:uniqueness} force one period and its translates in two independent directions. Repetition determines the entire tiling. Together with the two branches of $5_{1+0}$ in Section~\ref{sec:count-strip} and Appendix~\ref{app:count-10}, this gives uniqueness in twenty families.
	
\begin{figure}[htbp]
		\centering
		\resizebox{.97\linewidth}{!}{\begin{tikzpicture}[x=1pt,y=1pt,line width=.45pt,line join=round,line cap=round,
				every node/.style={inner sep=0pt,outer sep=0pt,font=\small}]
				\foreach \dx/\sg in {-23/1,23/-1}{
					\begin{scope}[shift={({47+\dx},12.12436)},xscale=\sg,x=42pt,y=42pt]
						\fill[black!20] (-.5,-.288675)--(.5,-.288675)
						--(.255048,-.014406)--(0,0)--(-.14,-.213675)--cycle;
						\foreach \ang in {0,120,240}{
							\begin{scope}[rotate=\ang]
								\draw (.5,-.288675)--(-.5,-.288675)--(-.14,-.213675)--(0,0);
							\end{scope}
						}
					\end{scope}
					\begin{scope}[shift={({145+\dx},18.18653)},xscale=\sg,x=21pt,y=21pt]
						\fill[black!20] (-.5,-.866025)--(.5,-.866025)
						--(.544833,-.268372)--(0,0)--(.04,-.606025)--cycle;
						\foreach \ang in {0,60,120,180,240,300}{
							\begin{scope}[rotate=\ang]
								\draw (.5,-.866025)--(-.5,-.866025)--(.04,-.606025)--(0,0);
							\end{scope}
						}
					\end{scope}
					\begin{scope}[shift={({243+\dx},18.18653)},xscale=\sg,x=21pt,y=21pt]
						\fill[black!20] (.625,.649519)--(0,0)--(.25,-.866025)
						--(.5,-.866025)--(1,0)--cycle;
						\draw (0:1)--(60:1)--(120:1)--(180:1)--(240:1)--(300:1)--cycle;
						\foreach \ang in {0,120,240}{
							\begin{scope}[rotate=\ang]
								\draw (0,0)--(.25,-.866025);
							\end{scope}
						}
					\end{scope}
				}
				\foreach \cx/\dir/\upper/\lower in {334/1/20/0,413/-1/0/20}{
					\begin{scope}[shift={(\cx,30.65)},xscale=\dir,x=.020pt,y=.020pt]
						\clip (-1600,-1600) rectangle (1600,335);
						\foreach \xx/\yy/\sg/\tone in {0/0/1/\upper,-200/-765/-1/\lower}{
							\begin{scope}[shift={(\xx,\yy)},xscale=\sg]
								\ifnum\tone>0
								\fill[black!\tone] (-2136,0)
								\foreach \ii in {-3,...,2}{
									--({712*\ii+356},267)--({712*\ii+712},0)}
								--(1936,-765)
								\foreach \ii in {2,...,-3}{
									--({712*\ii+156},-498)--({712*\ii-200},-765)}
								--cycle;
								\fi
								\foreach \ii in {-2,...,3}{
									\begin{scope}[shift={({712*\ii},0)}]
										\draw (0,0)--(-356,267)--(-712,0);
										\draw (-732,-210)--(-536,-288)--(-356,-178)
										--(-200,-320)--(-20,-210)--(0,0);
										\draw (-356,267)--(-356,-178)
										(-556,-498)--(-536,-288)
										(-200,-765)--(-200,-320);
										\ifnum\sg=-1
										\draw (-200,-765)--(-556,-498)--(-912,-765);
										\fi
									\end{scope}
								}
							\end{scope}
						}
					\end{scope}
				}
				\node at (47,-10)  {$5_{2+2}^{3}$};
				\node at (145,-10) {$5_{2+2}^{4}$};
				\node at (243,-10) {$5_{3+2}^{10}$};
				\node at (373.5,-10) {$5_{2+3}^{1}$};
		\end{tikzpicture}}
		\caption{Reflecting a subdivision (first three pairs) or interchanging two strips (last pair).}
		\label{fig:counts-choices}
	\end{figure}
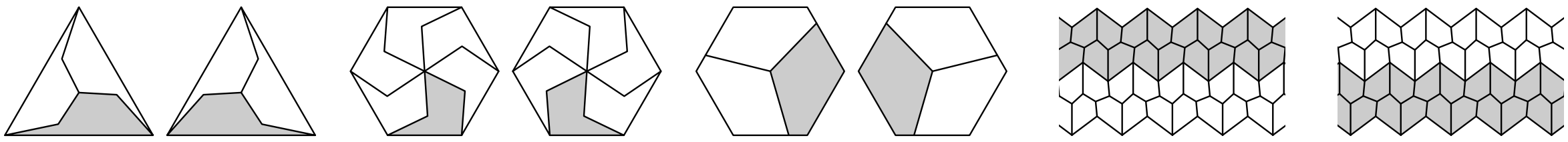

	Figure~\ref{fig:counts-choices} shows the independent choices in the other four families. We may reflect the subdivision of each equilateral triangle in \hyperref[app:count-223]{$5_{2+2}^{3}$} or of each regular hexagon in \hyperref[app:count-224]{$5_{2+2}^{4}$} and \hyperref[app:count-3210]{$5_{3+2}^{10}$}. In \hyperref[app:count-231]{$5_{2+3}^{1}$} we may interchange a strip and its reflection without changing the outer boundaries.
	
	Lemma~\ref{lem:independent-choices} gives $2^{\aleph_0}$ tilings in all four cases. Together with Section~\ref{sec:count-square}, this proves Theorem~\ref{thm:tiling-counts}.\hfill$\square$
	
	For the ten families listed in the corollary to Theorem~\ref{thm:tiling-counts}, the periodic tilings in Figure~\ref{fig:tilings} are edge-to-edge. In fourteen other families the unique tiling has a half vertex. In the remaining family $5_{3+2}^{10}$, the AAD at $\alpha_4$ rules out any edge-to-edge tiling (Appendix~\ref{app:count-3210}).
	
	\begin{proof}[Proof of Theorem~\ref{thm:periodicity}]
		By Theorem~\ref{thm:main}, every tileable simple pentagon belongs to a family in Table~\ref{tab:systems}. For every admissible choice of parameters, the corresponding pattern in Figure~\ref{fig:tilings} gives a flat torus tiled by $N$ copies of the pentagon, as shown in Section~\ref{sec:period-maps} and Appendix~\ref{app:moduli}. Lifting to the plane gives a periodic tiling with one orbit per face under the rank-two lattice of covering translations. By Table~\ref{tab:systems}, $N\in\{2,3,4,6,8,12\}$, with $N=12$ only for $5_{4+3}$ and $N\leq 8$ otherwise.
	\end{proof}
	
	\section{Shape parameters and moduli spaces of pentagonal tilings}\label{sec:tiling-moduli}
	
	What shapes can the marked fundamental parallelogram in Figure~\ref{fig:tilings} take as the pentagon varies within its family? For each such shape, how many degrees of freedom does the pentagon retain? We answer both questions by explicit geometric calculations for the twenty-five families in Table~\ref{tab:systems}.
	
	On the sphere, Wang and Yan~\cite{wang-yan-pent} obtained three families of tilings by congruent pentagons from subdivisions of the Platonic solids. Liang, Wang and Yan~\cite{liang-wang-yan-moduli} described the two-dimensional moduli space of each family. In the plane, identifying opposite sides of a fundamental parallelogram turns a periodic tiling into a tiling of a flat torus. Yu, Wang and Yan~\cite{yu-wang-yan-tori} studied the moduli spaces of tilings of a given flat torus by congruent hexagons.
	
	We illustrate the calculation for $5_{1+0}$. Table~\ref{tab:dimensions} summarises the results and Appendix~\ref{app:moduli} gives the calculations in the order of Table~\ref{tab:systems}.
	
	\subsection{Shape parameters and period maps}\label{sec:period-maps}
	
	For each construction we fix the ordered basis $(\widehat{\mathbf U},\widehat{\mathbf V})$ of periods. The period map sends a labelled shape to $\tau=\widehat{\mathbf V}/\widehat{\mathbf U}=X+\mathrm i Y$ with $Y>0$ as in~\eqref{eq:mod-lattice}. Fixing the marked fundamental parallelogram up to orientation-preserving similarity amounts to fixing an attainable value of $\tau$. The resulting moduli space is the fibre over $\tau$. The lattice class $[\tau]$ alone forgets the choice of basis. We write $d$ for the number of real shape parameters and $r$ for the real dimension of the image of the period map.
	
	Normalising the first period to $1$ gives the vertices $0,1,1+\tau,\tau$. Thus $|\tau|$ is the ratio of the second side length to the first and $\arg\tau$ is the angle at $0$. The shape of the marked fundamental parallelogram is independent of the pentagon precisely when $\tau$ is constant throughout the family. For a rectangle, $X=0$ and $Y=|\tau|$. The marking distinguishes $Y$ from $1/Y$ unless $Y=1$.
	
	\paragraph{Periodic tilings for all admissible parameters.}
	\phantomsection\label{sec:representative-tilings}
	
	For each pattern in Figure~\ref{fig:tilings}, orient the $N$ copies counterclockwise and pair the straight chains of whole sides indicated by the pattern. The equations in Table~\ref{tab:systems} and $\sum_j\alpha_j=3\pi$ give equal total lengths on paired chains, angle sum $\pi$ at each internal joint on either side and $2\pi$ around each endpoint. Glue by arclength with opposite boundary orientations. Subdividing at the joints of both chains keeps the total angle $2\pi$ even when opposite joints coincide or change order. The resulting connected closed oriented flat surface is a torus. Its universal cover is the Euclidean plane. Each nonidentity deck transformation preserves orientation and has no fixed point, so it is a translation. For a positive basis of this lattice, the area of the $N$ faces gives
	\[
	\det(\widehat{\mathbf U},\widehat{\mathbf V})=NA_T.
	\]
	For an explicit construction, cancellation of the directed boundaries modulo the proposed periods makes the covering multiplicity constant off the edges. The area identity makes it one. This test applies in particular to the representatives in Table~\ref{tab:exclusive-pentagons}.
	
	\paragraph{The family \texorpdfstring{$5_{1+0}$}{5(1+0)}.}
	The parallel sides give $S_4-S_3=t(S_5-S_1)$ for some real $t\ne0$. Pairing the pentagon with its half-turn about the midpoint of $S_4S_5$ gives the periods
	\[
	\widehat{\mathbf U}=S_3-S_1,\qquad
	\widehat{\mathbf V}=S_4+S_5-S_1-S_2.
	\]
	Normalise $S_1=0$ and $S_3=1$. Writing $S_5=W=u+v\tau$, we obtain
	\[
	(S_1,S_2,S_3,S_4,S_5)
	=\bigl(0,\,1+(1+t)W-\tau,\,1,\,1+tW,\,W\bigr).
	\]
	Conversely, $\tau=S_4+S_5-S_2$, $t=(S_4-1)/W$, $v=\operatorname{Im}W/Y$ and $u=\operatorname{Re}W-vX$. These formulas give continuous inverse coordinates on the open set of admissible shapes.
	
	In the real basis $1,\tau$ the coordinates of the vertices depend only on $t,u,v$. Replacing $\tau$ by any other point of $\mathbb H$ applies an orientation-preserving real linear map to the whole tiling. It preserves simplicity, the signs of the turns and the parallel sides. Thus each branch realises all of $\mathbb H$. Fixing $\tau$ leaves an open set of triples $(t,u,v)$, so $d=5$, $r=2$ and $\dim'=3$.
	
	\subsection{Attainable fundamental domains}\label{sec:attainable-domains}
	
	Table~\ref{tab:dimensions} gives both the marked ratio $\tau$ and its reduced representative $\tau_{\mathcal F}$ in $\mathcal F^*$ (Figure~\ref{fig:modular-fundamental-domain}(a)). We fix the marking when computing the fibre dimension.
	
	\begin{prop}[Images and fibres of the period maps]\label{prop:period-fibres}
		For the tilings in Figure~\ref{fig:tilings}, we use the ordered
		period bases specified in Appendix~\ref{app:moduli}. The marked period loci are as follows.
		\begin{enumerate}[label=\textup{(\roman*)},leftmargin=*,itemsep=1pt]
			\item Only $5_{1+0}$ has a two-dimensional period locus, namely $\mathbb H$.
			\item Fifteen families have one-dimensional period loci. The loci of the twelve families
			\[
			5_{1+1},\qquad
			5_{2+3}^{j}\ (2\leq j\leq 6),\qquad
			5_{3+2}^{j}\ (j=3,4,5,6,7,9)
			\]
			lie on the imaginary axis. The loci of $5_{2+3}^{1}$ and $5_{3+2}^{1}$ lie on cubic curves, and that of $5_{3+2}^{2}$ lies on a quartic curve.
			\item Nine families have constant marked period ratio. In seven of them,
			\[
			5_{2+2}^{j}\ (1\leq j\leq 5),\qquad
			5_{3+2}^{8},\qquad 5_{3+2}^{10},
			\]
			the pentagon admits continuous deformations. The other two families, $5_{3+3}$ and $5_{4+3}$, are rigid.
		\end{enumerate}
		For each family and every attainable $\tau$, the fibre has real dimension $\dim'=d-r$. Fixing $\tau$ leaves three free parameters in two families, two in five families and one in two families.
		
		In twelve of the remaining sixteen families, each attainable $\tau$ determines a unique labelled pentagon up to similarity. In each of the other four families,
		\[
		5_{2+3}^{1},\qquad 5_{2+3}^{4},\qquad
		5_{2+3}^{6},\qquad 5_{3+2}^{6},
		\]
		the fibre contains at most two shapes, and this bound is attained in each family.
	\end{prop}
	\begin{proof}
		By Section~\ref{sec:period-maps} and Appendix~\ref{sec:mod-high}, the period maps for $5_{1+0}$ and $5_{1+1}$ have images $\mathbb H$ and $\{\mathrm iY:Y>0\}$, respectively. In both cases, fixing $\tau$ leaves a nonempty open set of triples $(t,u,v)$, so the fibre has dimension three.
		
		By Appendices~\ref{sec:mod-22}, \ref{sec:mod-32} and~\ref{sec:mod-rigid}, the nine period maps in \textup{(iii)} are constant. The first five families have two shape parameters each, the next two have one each and the last two are rigid. In each case the unique nonempty fibre is the entire shape space.
		
		The fourteen families in \textup{(ii)} other than $5_{1+1}$ each have one shape parameter. By Appendices~\ref{sec:mod-23} and~\ref{sec:mod-32}, eleven of their period loci are one-dimensional subsets of the imaginary axis. The other three are the arcs described by~\eqref{eq:period-cubic-231}, \eqref{eq:period-cubic-321} and~\eqref{eq:period-quartic-322}, respectively, in the order listed in \textup{(ii)}.
		
		For
		\[
		5_{2+3}^{j}\ (j=2,3,5),\qquad
		5_{3+2}^{j}\ (j=3,4,5,7,9),
		\]
		the strict monotonicity established in Appendices~\ref{sec:mod-23} and~\ref{sec:mod-32} shows that $Y$ uniquely determines the shape parameter. For $5_{3+2}^{1}$ and $5_{3+2}^{2}$, the derivations of~\eqref{eq:period-cubic-321} and~\eqref{eq:period-quartic-322} recover the shape parameter uniquely from $\tau$. Thus all ten period maps are injective.
		
		For $5_{2+3}^{1}$ and $5_{2+3}^{6}$, put $s=\sin\alpha_2$. The respective period ratios satisfy
		\[
		5_{2+3}^{1}:\quad X=1+\frac{1}{1+4s^2},\quad Y=\frac{3-X}{2s},
		\qquad
		5_{2+3}^{6}:\quad X=0,\quad Y=\frac{4s}{3}.
		\]
		In each case $\tau$ and $s$ determine each other, so at most two values of $\alpha_2$ are possible. For all sufficiently small $\varepsilon>0$, both $\pi/2-\varepsilon$ and $\pi/2+\varepsilon$ are admissible and give distinct shapes with the same $\tau$.
		
		For $5_{2+3}^{4}$, put $s=\sin\alpha_5$. Then $Y=4s(1-s^2)$ increases strictly up to $s=1/\sqrt3$ and decreases strictly thereafter. For $5_{3+2}^{6}$, put $s=\sin\alpha_4$. By the derivation of~\eqref{eq:lambda-max}, $Y=G(s)$ increases strictly up to $s=\sigma$ and decreases strictly thereafter. In both cases $s$ uniquely determines the shape, and the maximiser lies in the interior of the admissible range. Hence each fibre contains at most two shapes, with exactly two for $Y$ sufficiently close to the maximum from below.
		
		Thus all fourteen families have zero-dimensional fibres. Together with the two rigid families, this gives the asserted fibre cardinalities and completes the proof of $\dim'=d-r$ for all twenty-five families.
	\end{proof}
	
	\begin{dimensiontable}
		{Marked period ratios, reduced loci and dimensions of the shape spaces.}
		{tab:dimensions}{@{\extracolsep{\fill}\hspace{.55em}}lccccc>{\thickmuskip=2mu\relax\medmuskip=2mu\relax\thinmuskip=2mu\relax}c>{\thickmuskip=2mu\relax\medmuskip=2mu\relax\thinmuskip=2mu\relax}c}
		Family & Parameters & $r$ & $\dim$ & Domain & $N$ & $\dim'$ & Marked $\tau=X+\mathrm i Y$ & Reduced locus in $\mathcal F^*$\\
		\midrule
		\hyperref[sys:shape-1-0]{$5_{1+0}$} & $X,Y,t,u,v$ & 2 & 5 & \atlasdomain{P} & $2$ & 3 & \makecell{{\fontsize{8.2pt}{10.25pt}\selectfont\textit{Half-plane}}\\[-0.4pt]$\mathbb H$} & $\mathcal F^*$\\
		\addlinespace[3.4pt]
		\hyperref[sys:shape-1-1]{$5_{1+1}$} & $Y,t,u,v$ & 1 & 4 & \atlasdomain{R} & $4$ & 3 & \makecell{{\fontsize{8.2pt}{10.25pt}\selectfont\textit{Ray}}\\[-0.4pt]$X=0,\;Y>0$} & $\mathrm i[1,\infty)$\\
		\addlinespace[3.4pt]
		\hyperref[sys:shape-2-2-1]{$5_{2+2}^{1}$} & $\alpha_1,l_2/|S_4-S_1|$ & 0 & 2 & \atlasdomain{S} & $4$ & 2 & \makecell{{\fontsize{8.2pt}{10.25pt}\selectfont\textit{Point}}\\[-0.4pt]$\tau=\mathrm i$} & $\mathrm i$\\
		\hyperref[sys:shape-2-2-2]{$5_{2+2}^{2}$} & $\alpha_4,l_4/l_2$ & 0 & 2 & \atlasdomain{S} & $4$ & 2 & \makecell{{\fontsize{8.2pt}{10.25pt}\selectfont\textit{Point}}\\[-0.4pt]$\tau=\mathrm i$} & $\mathrm i$\\
		\hyperref[sys:shape-2-2-3]{$5_{2+2}^{3}$} & $\alpha_1,l_2/|S_4-S_1|$ & 0 & 2 & \atlasdomain{H} & $6$ & 2 & \makecell{{\fontsize{8.2pt}{10.25pt}\selectfont\textit{Point}}\\[-0.4pt]$\tau=e^{2\pi\mathrm i/3}$} & $\omega_3$\\
		\hyperref[sys:shape-2-2-4]{$5_{2+2}^{4}$} & $\alpha_1,l_2/|S_4-S_1|$ & 0 & 2 & \atlasdomain{H} & $6$ & 2 & \makecell{{\fontsize{8.2pt}{10.25pt}\selectfont\textit{Point}}\\[-0.4pt]$\tau=e^{2\pi\mathrm i/3}$} & $\omega_3$\\
		\hyperref[sys:shape-2-2-5]{$5_{2+2}^{5}$} & $\alpha_2,l_1/l_2$ & 0 & 2 & \atlasdomain{H} & $6$ & 2 & \makecell{{\fontsize{8.2pt}{10.25pt}\selectfont\textit{Point}}\\[-0.4pt]$\tau=e^{\pi\mathrm i/3}$} & $\omega_3$\\
		\addlinespace[3.4pt]
		\hyperref[sys:shape-2-3-1]{$5_{2+3}^{1}$} & $\alpha_2$ & 1 & 1 & \atlasdomain{P} & $4$ & 0 & \makecell{{\fontsize{8.2pt}{10.25pt}\selectfont\textit{Two cubic arcs}~\eqref{eq:period-cubic-231}}\\[.4pt]\hyperref[eq:period-cubic-231]{$(X-1)|\tau-3|^2=Y^2$}\\[1pt]$6/5<X<2,\;X\ne3/2$} & $\left\{\begin{array}{@{}l@{\enspace}l@{}}-\tfrac{1}{\tau-1},&X\le X_0\\\tau-1,&X_0<X<\tfrac32\\\tau-2,&X>\tfrac32\end{array}\right.$\\
		\addlinespace[2.5pt]
		\hyperref[sys:shape-2-3-2]{$5_{2+3}^{2}$} & $\alpha_1$ & 1 & 1 & \atlasdomain{R} & $8$ & 0 & \makecell{{\fontsize{8.2pt}{10.25pt}\selectfont\textit{Two segments}}\\[-0.4pt]$X=0,\;2/\sqrt3<Y<2$\\[1pt]$Y\ne7\sqrt2/6$} & $\mathrm i(2/\sqrt3,2)\setminus\{\tfrac{7\sqrt2}{6}\mathrm i\}$\\
		\hyperref[sys:shape-2-3-3]{$5_{2+3}^{3}$} & $l_4/l_3$ & 1 & 1 & \atlasdomain{R} & $8$ & 0 & \makecell{{\fontsize{8.2pt}{10.25pt}\selectfont\textit{Segment}}\\[-0.4pt]$X=0,\;\hyperref[eq:lambda-star]{\lambda_*}<Y<2\sqrt3$} & $\mathrm i[1,2\sqrt3)$\\
		\hyperref[sys:shape-2-3-4]{$5_{2+3}^{4}$} & $\alpha_5$ & 1 & 1 & \atlasdomain{R} & $8$ & 0 & \makecell{{\fontsize{8.2pt}{10.25pt}\selectfont\textit{Segment}}\\[-0.4pt]$X=0,\;0<Y\le8/(3\sqrt3)$} & $\mathrm i[1,\infty)$\\
		\hyperref[sys:shape-2-3-5]{$5_{2+3}^{5}$} & $\alpha_1$ & 1 & 1 & \atlasdomain{R} & $8$ & 0 & \makecell{{\fontsize{8.2pt}{10.25pt}\selectfont\textit{Ray}}\\[-0.4pt]$X=0,\;Y>1/(2\sqrt3)$} & $\mathrm i[1,\infty)$\\
		\hyperref[sys:shape-2-3-6]{$5_{2+3}^{6}$} & $\alpha_2$ & 1 & 1 & \atlasdomain{R} & $8$ & 0 & \makecell{{\fontsize{8.2pt}{10.25pt}\selectfont\textit{Segment}}\\[-0.4pt]$X=0,\;0<Y<4/3$} & $\mathrm i[1,\infty)$\\
		\addlinespace[3.4pt]
		\hyperref[sys:shape-3-2-1]{$5_{3+2}^{1}$} & $l_1/l_5$ & 1 & 1 & \atlasdomain{P} & $6$ & 0 & \makecell{{\fontsize{8.2pt}{10.25pt}\selectfont\textit{Cubic arc}~\eqref{eq:period-cubic-321}}\\[.4pt]\hyperref[eq:period-cubic-321]{$(3X+8Y-3)|\tau-2|^2=24Y^2$}\\[1pt]$Y<6-3X-8Y<(1+\sqrt2)Y$} & \hyperlink{cubic-321-plot}{$1-1/\tau$}\\
		\addlinespace[2.5pt]
		\hyperref[sys:shape-3-2-2]{$5_{3+2}^{2}$} & $l_1/l_4$ & 1 & 1 & \atlasdomain{P} & $6$ & 0 & \makecell{{\fontsize{8.2pt}{10.25pt}\selectfont\textit{Quartic arc}~\eqref{eq:period-quartic-322}}\\[.4pt]\hyperref[eq:period-quartic-322]{$\bigl(3+32Y-12|\tau+\tfrac32|^2\bigr)|\tau+\tfrac32|^2=24Y^2$}\\[1pt]$3|X+\tfrac32|<3Y-2|\tau+\tfrac32|^2$} & $\left\{\begin{array}{@{}l@{\enspace}l@{}}\tau+2,&X<-\tfrac32\\\tau+1,&X\ge-\tfrac32\end{array}\right.$\\
		\addlinespace[2.5pt]
		\hyperref[sys:shape-3-2-3]{$5_{3+2}^{3}$} & $\alpha_5$ & 1 & 1 & \atlasdomain{R} & $8$ & 0 & \makecell{{\fontsize{8.2pt}{10.25pt}\selectfont\textit{Ray}}\\[-0.4pt]$X=0,\;Y>\sqrt3$} & $\mathrm i(\sqrt3,\infty)$\\
		\hyperref[sys:shape-3-2-4]{$5_{3+2}^{4}$} & $\alpha_5$ & 1 & 1 & \atlasdomain{R} & $8$ & 0 & \makecell{{\fontsize{8.2pt}{10.25pt}\selectfont\textit{Segment}}\\[-0.4pt]$X=0,\;\sqrt3<Y<\sqrt{5+2\sqrt5}$} & $\mathrm i(\sqrt3,\sqrt{5+2\sqrt5})$\\
		\hyperref[sys:shape-3-2-5]{$5_{3+2}^{5}$} & $l_5/l_1$ & 1 & 1 & \atlasdomain{R} & $8$ & 0 & \makecell{{\fontsize{8.2pt}{10.25pt}\selectfont\textit{Segment}}\\[-0.4pt]$X=0,\;\hyperref[eq:lambda-zero]{\lambda_0}<Y<\sqrt{8\sqrt3}/3$} & $\mathrm i[1,\sqrt{8\sqrt3}/3)$\\
		\hyperref[sys:shape-3-2-6]{$5_{3+2}^{6}$} & $l_1/l_2$ & 1 & 1 & \atlasdomain{R} & $8$ & 0 & \makecell{{\fontsize{8.2pt}{10.25pt}\selectfont\textit{Segment}}\\[-0.4pt]$X=0,\;\hyperref[eq:lambda-zero]{\lambda_0}<Y\le\hyperref[eq:lambda-max]{\lambda_{\max}}$} & $\mathrm i[1,\hyperref[eq:lambda-max]{\lambda_{\max}}]$\\
		\hyperref[sys:shape-3-2-7]{$5_{3+2}^{7}$} & $\alpha_4$ & 1 & 1 & \atlasdomain{R} & $8$ & 0 & \makecell{{\fontsize{8.2pt}{10.25pt}\selectfont\textit{Segment}}\\[-0.4pt]$X=0,\;\csc(2\pi/5)<Y<\sqrt3$} & $\mathrm i(\csc(2\pi/5),\sqrt3)$\\
		\hyperref[sys:shape-3-2-8]{$5_{3+2}^{8}$} & $\alpha_1$ & 0 & 1 & \atlasdomain{R} & $8$ & 1 & \makecell{{\fontsize{8.2pt}{10.25pt}\selectfont\textit{Point}}\\[-0.4pt]$\tau=3\mathrm i$} & $3\mathrm i$\\
		\hyperref[sys:shape-3-2-9]{$5_{3+2}^{9}$} & $l_3/l_2$ & 1 & 1 & \atlasdomain{R} & $8$ & 0 & \makecell{{\fontsize{8.2pt}{10.25pt}\selectfont\textit{Segment}}\\[-0.4pt]$X=0,\;1<Y<(3+\sqrt2)/4$} & $\mathrm i(1,(3+\sqrt2)/4)$\\
		\hyperref[sys:shape-3-2-10]{$5_{3+2}^{10}$} & $l_3/l_4$ & 0 & 1 & \atlasdomain{H} & $3$ & 1 & \makecell{{\fontsize{8.2pt}{10.25pt}\selectfont\textit{Point}}\\[-0.4pt]$\tau=e^{2\pi\mathrm i/3}$} & $\omega_3$\\
		\addlinespace[3.4pt]
		\hyperref[sys:shape-3-3]{$5_{3+3}$} & --- & 0 & 0 & \atlasdomain{P} & $6$ & 0 & \makecell{{\fontsize{8.2pt}{10.25pt}\selectfont\textit{Point}}\\[-0.4pt]$\tau=\hyperref[eq:tau-star]{\tau_*}$} & $-1/(1+\tau_*)$\\
		\addlinespace[3.4pt]
		\hyperref[sys:shape-4-3]{$5_{4+3}$} & --- & 0 & 0 & \atlasdomain{R} & $12$ & 0 & \makecell{{\fontsize{8.2pt}{10.25pt}\selectfont\textit{Point}}\\[-0.4pt]$\tau=\tfrac32(1+\sqrt3)\mathrm i$} & $\tfrac32(1+\sqrt3)\mathrm i$\\
		\midrule
		\multicolumn{9}{@{}l@{}}{$Y>0$ throughout. The marked locus has dimension $r=\dim-\dim'$. We use $\mathcal F^*$ from Figure~\ref{fig:modular-fundamental-domain}(a).}\\
		\multicolumn{9}{@{}l@{}}{For rectangles, $\tau=\mathrm iY$ and $\tau_{\mathcal F}=\mathrm i\rho$ with $\rho=\max\{Y,1/Y\}$. Write $\mathrm i I=\{\mathrm i\rho:\rho\in I\}$.}\\
		\multicolumn{9}{@{}l@{}}{$X_0=(11-\sqrt{13})/6$ (see the calculation following~\eqref{eq:period-cubic-231}),\quad $\omega_3=e^{2\pi\mathrm i/3}$,\quad $\tau_*\approx-1.423333+0.846533\,\mathrm i$ by~\eqref{eq:tau-star}.}\\
		\multicolumn{9}{@{}l@{}}{$\lambda_*\approx0.423421$ by~\eqref{eq:lambda-star},\quad $\lambda_0\approx0.858506$ by~\eqref{eq:lambda-zero},\quad $\lambda_{\max}\approx1.407565$ by~\eqref{eq:lambda-max}.}\\
	\end{dimensiontable}
	
	\begin{figure}[htbp]
		\centering
		\hypertarget{cubic-321-plot}{}\par
		\begin{minipage}[c]{.413\linewidth}
			\centering
			\begin{tikzpicture}[
				font=\footnotesize,line cap=round,line join=round,
				axis/.style={-{Latex[length=3.6pt,width=3pt]},black!70,line width=.45pt},
				included/.style={draw=blue!54!black,line width=.66pt},
				excluded/.style={included,dash pattern=on 2.4pt off 1.9pt},
				locus/.style={draw=red!72!black,line width=1.65pt},
				limit/.style={draw=red!72!black,fill=white,line width=.92pt},
				declare function={
					rx(\q)=(18-(8+1/\q)*(\q-1/\q))/(36+(\q-1/\q)^2);
					ry(\q)=3*(\q+16+1/\q)/(36+(\q-1/\q)^2);
				}]
				\pgfmathsetmacro{\qmax}{1+sqrt(2)}
				\begin{scope}[x=3cm,y=3cm]
					\fill[blue!10] (-.5,1.84)--(-.5,{sqrt(3)/2})
					arc[start angle=120,end angle=60,radius=1]--(.5,1.84)--cycle;
					\draw[included] (-.5,1.84)--(-.5,{sqrt(3)/2})
					arc[start angle=120,end angle=90,radius=1];
					\draw[excluded] (0,1) arc[start angle=90,end angle=60,radius=1]--(.5,1.84);
					\draw[axis] (-.95,0)--(.96,0) node[right] {$x$};
					\draw[axis] (0,-.045)--(0,1.92) node[left] {$y$};
					\node[below left,inner sep=2pt] at (0,0) {$0$};
					\foreach \k/\lab in {-.5/{-\frac12},.5/{\frac12}}
					\draw[black!65] (\k,.021)--(\k,-.021) node[below,text=black] {$\lab$};
					\fill[blue!54!black] (-.5,{sqrt(3)/2}) circle[radius=1.45pt]
					node[below left,inner sep=2.5pt,text=black] {$\omega_3$};
					\fill[blue!54!black] (0,1) circle[radius=1.45pt]
					node[above right,inner sep=2pt,text=black] {$\mathrm i$};
					\draw[included,fill=white] (.5,{sqrt(3)/2}) circle[radius=1.55pt];
					\node[text=blue!54!black] at (-.25,1.46) {$\mathcal F^*$};
					\draw[locus] plot[variable=\q,domain=1:\qmax,samples=41] ({rx(\q)},{ry(\q)});
					\foreach \t in {1,\qmax}
					\draw[limit] ({rx(\t)},{ry(\t)}) circle[radius=1.5pt];
					\fill[red!72!black] ({7/51},{74/51}) circle[radius=1.65pt]
					node[above=1.8pt,xshift=2pt,text=black] {$q=2$};
					\node[right=2pt] at (.5,1.5) {$q=1$};
					\node[below right,inner sep=1.5pt,yshift=-1pt,font=\scriptsize] at ({rx(\qmax)},{ry(\qmax)}) {\thickmuskip=2mu\medmuskip=2mu\relax $q=1+\sqrt2$};
				\end{scope}
			\end{tikzpicture}
		\end{minipage}\hfill
		\begin{minipage}[c]{.566\linewidth}
			\small
			For $5_{3+2}^{1}$, put $q=\tan\alpha_2$. The change of basis in Table~\ref{tab:dimensions} gives
			\[
			\tau_{\mathcal F}=1-\frac{1}{\tau}
			=\frac{-8-q^{-1}+3\mathrm i}{q-q^{-1}+6\mathrm i},
			\qquad 1<q<1+\sqrt2.
			\]
			As $q$ increases, $\tau_{\mathcal F}$ traces the red arc from right to left. Both endpoints are excluded. As $q\to1$, $l_1/l_5=(q+2)/(q-1)$ tends to infinity. At $q=1+\sqrt2$, $S_4$ lies in the interior of $S_1S_2$ (Appendix~\ref{sec:mod-32}).
			
			The solid red dot represents the torus in the third column of Figure~\ref{fig:conformal-tori}, where $q=2$ and $\tau_{\mathcal F}=(7+74\mathrm i)/51$.
		\end{minipage}
		\caption{The image of the cubic arc~\eqref{eq:period-cubic-321} for $5_{3+2}^{1}$ in the modular fundamental domain $\mathcal F^*$, with $\tau_{\mathcal F}=x+\mathrm i y$.}
		\label{fig:period-cubic-321}
	\end{figure}
	
	Among the rectangular constructions in Table~\ref{tab:systems}, only $5_{1+1}$ realises every marked rectangle. Interchanging the sides gives $\tau_{\mathcal F}=\mathrm i\max\{Y,1/Y\}$, so $5_{1+1}$, $5_{2+3}^{4}$, $5_{2+3}^{5}$ and $5_{2+3}^{6}$ each realise the full ray $\mathrm i[1,\infty)$. For $5_{2+3}^{3}$, $5_{3+2}^{5}$ and $5_{3+2}^{6}$, the upper bounds are unchanged since $1/\lambda_*<2\sqrt3$ and $1/\lambda_0<\sqrt{8\sqrt3}/3<\lambda_{\max}$.
	
	\paragraph{The fixed tori.}
	The nine constant period maps give six marked ratios and five tori up to orientation-preserving similarity, since $e^{\pi\mathrm i/3}=1+\omega_3$ reduces to $\omega_3$. Besides the square and hexagonal tori, two are nonsquare rectangular tori, with ratios $3\mathrm i$ and $\tfrac32(1+\sqrt3)\mathrm i$. The first is a three-sheeted cover of the square torus because $\mathbb Z+3\mathrm i\mathbb Z$ has index three in $\mathbb Z+\mathrm i\mathbb Z$. In $5_{3+2}^{8}$ the common factor $\sin\alpha_1$ cancels in the period ratio, so the pentagon can vary on this fixed torus. In $5_{3+3}$ and $5_{4+3}$ closure fixes the pentagon itself.
	
	For $5_{3+3}$, write $\tau_*=X_*+\mathrm iY_*$ as in~\eqref{eq:tau-star}. Put $s=(\sqrt{57}-3)/8$ and $w=-1/(1+\tau_*)$. Since $4s^2+3s=3$,
	\[
	\operatorname{Re}w=\frac{29-7s}{41+21s},\qquad |w|^2=\frac{50+16s}{41+21s}.
	\]
	Since $1/2<s<1$, we have $0<\operatorname{Re}w<1/2$ and $|w|>1$. Thus $w=\tau_{\mathcal F}$ lies in the interior of $\mathcal F$, as does the distinct point $-\bar w$. The torus therefore admits no orientation-reversing isometry and hence no rectangular or rhombic period basis. All three of these tori have only the identity and the half-turn as rotations fixing the origin.
	
	In fact, the flat torus for $5_{3+3}$ has no finite cover admitting a rectangular or rhombic period basis for the induced flat metric. In the terminology of Fukshansky, Guerzhoy and K\"uhnlein~\cite{fgk-sparse}, its period lattice is not \emph{virtually rectangular}. Indeed, by~\eqref{eq:tau-star},
	\[
	X_*=\frac{-12797+407\sqrt{57}}{6832}\notin\mathbb Q,\qquad
	407|\tau_*|^2+617X_*-238=0.
	\]
	For integers $m,n,p,q$, suppose that $m+n\tau_*$ and $p+q\tau_*$ are two nonzero orthogonal vectors in $\mathbb Z+\tau_*\mathbb Z$. Since $X_*$ is irrational, $nq\ne0$. Put $u=-m/n$ and $v=-p/q$. Orthogonality gives
	\[
	|\tau_*|^2-(u+v)X_*+uv=0.
	\]
	Comparing the rational coefficients of $1$ and $X_*$ gives $u+v=-617/407$ and $uv=-238/407$. Thus $u,v$ are rational roots of $407t^2+617t-238=0$, whose discriminant $768153$ lies strictly between $876^2$ and $877^2$. This contradiction rules out a rectangular sublattice of any finite index. A rhombic sublattice is also impossible, since the two diagonals of a rhombus are perpendicular lattice vectors.
	
	The three complex tori with ratios $3\mathrm i$, $\tau_*$ and $\tfrac32(1+\sqrt3)\mathrm i$ are pairwise non-isogenous. An isogeny lifts to multiplication by a nonzero complex number taking the source lattice onto a finite-index sublattice of the target. Thus isogenous lattices span the same rational vector space up to a similarity. Clearing denominators would then give an orthogonal pair in the oblique lattice if it were isogenous to a rectangular lattice. An isogeny between the two rectangular tori would relate their ratios by a fractional linear transformation over $\mathbb Q$, which is impossible since $3\mathrm i\in\mathbb Q(\mathrm i)$ but $\tfrac32(1+\sqrt3)\mathrm i\notin\mathbb Q(\mathrm i)$.
	
	\subsection{Vertex loci and deformations}\label{sec:mod-loci}
	
	A common choice of coordinates for all twenty-five families is obtained by placing $S_1$ at $0$ and $S_2$ at $1$. In this frame \eqref{eq:mod-reconstruct} gives the three remaining vertices as
	\[
	Z_j=\frac{S_j-S_1}{S_2-S_1}
	=\sum_{k=1}^{j-1}\frac{l_k}{l_1}e^{\mathrm i\varphi_k},
	\qquad j=3,4,5.
	\]
	
	As the parameters vary over the domains derived in Appendices~\ref{sec:mod-high}--\ref{sec:mod-rigid}, the triples $(Z_3,Z_4,Z_5)$ give the entire labelled shape space of each system. The angles and length ratios of $(0,1,Z_3,Z_4,Z_5)$ recover the shape parameters, using the period formulas for ${5_{1+0}}$ and $5_{1+1}$. For a prescribed period ratio, we restrict the parameters to the corresponding level set.
	
	The locus of a vertex depends on the choice of frame. To see how a pentagon can vary on a fixed marked torus, consider the two one-dimensional families with constant period ratio. In each case translate a vertex to $0$ and divide by the first period. The calculations in Appendix~\ref{app:vertex-loci} give
	\[
	\begin{array}{ccl}
		5_{3+2}^{8} & \tau=3\mathrm i &
		\displaystyle\frac{S_2-S_1}{\widehat{\mathbf U}}=
		x+\mathrm i(x-1),\qquad 0<x<1,\quad x\ne\tfrac12,\\[5pt]
		5_{3+2}^{10} & \tau=e^{2\pi\mathrm i/3} &
		\displaystyle\frac{S_3-S_2}{\widehat{\mathbf U}}=
		x+\mathrm i\frac{1-x}{\sqrt3},\qquad 0<x<\tfrac12.
	\end{array}
	\]
	In the first family $x=(1+\cot\alpha_1)/2$. The missing point corresponds to $\alpha_2=\pi$ and separates the convex and concave branches. In the second family $x=l_3/(2l_4)$. In both families every vertex is an affine function of $x$ in the chosen frame, so all moving vertices trace straight segments.
	
	For comparison, $5_{2+3}^{5}$ also has a single shape parameter $\alpha_1$, but its period ratio varies. Fixing $\tau$ leaves only isolated shapes. Appendix~\ref{app:vertex-loci} gives the vertex loci for all twenty-five families.
	
	The interactive atlas (see~\cite{pentagon-data}) shows how the vertices and the period ratio vary with the shape parameters.
	
	\subsection{Arithmetic of the period lattices}\label{sec:period-arithmetic}
	
	When do the lattices in Table~\ref{tab:dimensions} contain square or hexagonal sublattices? An index-$m$ sublattice gives $mN$ tile orbits. Write $\Lambda_\tau=\mathbb Z+\tau\mathbb Z$ and $E_\tau=\mathbb C/\Lambda_\tau$. The torus $E_\tau$ has \emph{complex multiplication} (CM) if $\xi\Lambda_\tau\subseteq\Lambda_\tau$ for some $\xi\in\mathbb C\setminus\mathbb Z$. Writing $\xi=a+b\tau$ and $\xi\tau=c+d\tau$ with integer coefficients gives a quadratic equation for $\tau$ since $b\ne0$. Conversely, if $A\tau^2+B\tau+C=0$ with integer coefficients and $A\ne0$, take $\xi=A\tau$. Thus CM holds precisely when $X,Y^2\in\mathbb Q$. The imaginary quadratic field $\mathbb Q(\tau)$ is then the \emph{CM field}.
	
	\begin{prop}[Complex multiplication]\label{prop:period-cm}
		The marked period loci in Table~\ref{tab:dimensions} fall into four classes.
		\begin{enumerate}[label=\textup{(\roman*)},leftmargin=*,itemsep=1pt]
			\item Only $\mathbb Q(\mathrm i)$ occurs in $5_{2+2}^{1}$, $5_{2+2}^{2}$, $5_{3+2}^{1}$, $5_{3+2}^{2}$ and $5_{3+2}^{8}$.
			\item Only $\mathbb Q(\sqrt{-3})$ occurs in $5_{2+2}^{3}$, $5_{2+2}^{4}$, $5_{2+2}^{5}$ and $5_{3+2}^{10}$.
			\item No CM field occurs in $5_{3+3}$ or $5_{4+3}$.
			\item Every imaginary quadratic field occurs as a CM field in each of the remaining fourteen families.
		\end{enumerate}
		Each attainable CM field occurs on a dense subset of the corresponding period locus.
	\end{prop}
	
	\begin{proof}
		For \textup{(i)}--\textup{(iii)}, of the nine families with constant marked period ratio, three give $\mathrm i$ or $3\mathrm i$ and four give $e^{\pi\mathrm i/3}$ or $e^{2\pi\mathrm i/3}$. The remaining two fail the CM criterion since $X_*$ and $\bigl(\tfrac32(1+\sqrt3)\bigr)^2$ are irrational.
		
		At a CM point, $|\tau-c|^2=(X-c)^2+Y^2$ is positive and rational for every $c\in\mathbb Q$. Dividing~\eqref{eq:period-cubic-321} by $|\tau-2|^2$ and~\eqref{eq:period-quartic-322} by $|\tau+\tfrac32|^2$ shows in each case that $Y$ is rational. Thus $\tau\in\mathbb Q(\mathrm i)$. In the parametrisations of Appendix~\ref{sec:mod-32}, rational values of $q$ and $u$ give dense sets of such points on the respective arcs.
		
		For \textup{(iv)}, let $K=\mathbb Q(\mathrm i\sqrt D)$ with $D$ a positive square-free integer. Since $K$ is dense in $\mathbb C$ and $\mathrm i\sqrt D\,\mathbb Q$ is dense on the imaginary axis, the claim holds for $5_{1+0}$ and the twelve families with variable rectangular domains. For $5_{2+3}^{1}$ take $x=Dt^2/(1+Dt^2)$ with $t\in\mathbb Q_{>0}$. Subject to $1/5<x<1$ and $x\ne1/2$, the points $\tau=1+x+\mathrm i(2-x)t\sqrt D$ are dense on both arcs of~\eqref{eq:period-cubic-231}.
	\end{proof}
	
	\begin{corollary}\label{cor:period-sublattices}
		Among the constructions in Table~\ref{tab:dimensions}, nineteen families admit square period sublattices and eighteen admit hexagonal ones. Fourteen admit both types at different ratios.
	\end{corollary}
	
	\begin{proof}
		Let $\omega=\mathrm i$ or $e^{\pi\mathrm i/3}$. If $v,\omega v\in\Lambda_\tau$ with $v\ne0$, then $\omega$ is a ratio of two integral combinations of $1,\tau$, so solving for $\tau$ gives $\tau\in\mathbb Q(\omega)$. Conversely, writing $M\tau=A+B\omega$ with $M,A,B\in\mathbb Z$ and $MB\ne0$ gives the periods $B,B\omega$. Proposition~\ref{prop:period-cm} now gives $14+5=19$ and $14+4=18$.
	\end{proof}
	
	For instance, in $5_{2+3}^{1}$ the choices $x=4/5$ and $x=1/4$ give $5\tau-9=12\mathrm i$ and $12\tau-8=14e^{\pi\mathrm i/3}$, respectively.

	In the new family $5_{2+3}^{3}$ every imaginary quadratic field occurs as a CM field, whereas in $5_{3+2}^{1}$ only $\mathbb Q(\mathrm i)$ occurs (Proposition~\ref{prop:period-cm}). The examples in the second and third columns of Figure~\ref{fig:conformal-tori} have CM fields $\mathbb Q(\sqrt{-2})$ and $\mathbb Q(\mathrm i)$, respectively.
	
	For $5_{3+2}^{1}$ we can detect CM directly from the side lengths. Put $t=l_1/l_5$ and $q=\tan\alpha_2$. By Appendix~\ref{sec:mod-32},
	\[
	q=\frac{t+2}{t-1},\qquad
	\tau=\frac{q-q^{-1}+6\mathrm i}{q+8+3\mathrm i},\qquad
	q=\frac{6-3X-8Y}{Y}.
	\]
	Thus $E_\tau$ has CM precisely when $q$ is rational, or equivalently when $l_1/l_5$ is rational. For rational $t$, $j(\tau)$ is algebraic by the theory of complex multiplication. For irrational algebraic $t$, $\tau$ is algebraic but not imaginary quadratic, so $j(\tau)$ is transcendental by Schneider's theorem~\cite{schneider}. Both types of points are dense on the arc in Figure~\ref{fig:period-cubic-321}.
	\paragraph{Isogenies.}
	Isogenous period ratios differ by a rational fractional linear transformation and hence generate the same field. Together with Section~\ref{sec:attainable-domains}, this gives four isogeny classes among the five fixed tori. Only $E_{\mathrm i}$ and $E_{3\mathrm i}$ belong to the same class.
	
	For $\beta=\tfrac32(1+\sqrt3)\mathrm i$, the identity $\beta^2=-9-\tfrac92\sqrt3$ gives $\mathbb Q(\beta)=\mathbb Q(\mathrm i,\sqrt3)$. This is the ring class field of $\mathbb Z[3\mathrm i]$, generated over $\mathbb Q(\mathrm i)$ by the modular invariant $j(3\mathrm i)=76771008+44330496\sqrt3$~\cite[Example~A.1]{devadas-lieblich}. Since $\beta$ and $\tau_*$ are algebraic of degree greater than two, Schneider's theorem~\cite{schneider} gives the transcendence of $j(\beta)$ and $j(\tau_*)$.
	
	For $\tau=\tau_*$, the relation $407|\tau|^2+617X-238=0$ places $\tau$ on the geodesic of the quadratic form $[407,617,-238]$. Its discriminant $617^2+4\cdot407\cdot238=768153$ is positive and nonsquare, so the geodesic projects to a closed geodesic on the modular surface~\cite[p.~253]{elmv}. This discriminant is also the least degree of an isogeny from $\overline{E_\tau}$ to $E_\tau$. Indeed, such a map lifts to multiplication by $a+b\tau$ with $(a+b\tau)\bar\tau=c+d\tau$ for integers $a,b,c,d$. Comparing imaginary and real parts gives $d=-a$ and $2aX+b|\tau|^2=c$. Since $X$ is irrational, the possible lattice matrices are exactly
	\[
	\begin{pmatrix}a&c\\b&d\end{pmatrix}
	=k\begin{pmatrix}617&476\\814&-617\end{pmatrix},
	\qquad k\in\mathbb Z\setminus\{0\}.
	\]
	The absolute determinant gives degree $768153k^2$. For $k=1$ the entries are coprime, so the kernel is cyclic. Hence the classical modular polynomial satisfies $\Phi_{768153}(j(\tau_*),\overline{j(\tau_*)})=0$, as in the general construction of Tamiozzo~\cite{tamiozzo}.
	
	\section{Concluding remarks and open problems}
	\label{sec:open-problems}
	
	Theorem~\ref{thm:main} reduces the pentagon problem to twenty-five families and shows that none can be omitted. In the concave case, AAD and the corner-balance test, combined with the rank criterion, exclude more than $81\%$ of the initial branches (Table~\ref{tab:root-results}).
	
	Theorem~\ref{thm:tiling-counts} shows that a generic tileable pentagon admits, up to isometry, a unique tiling in twenty families and a continuum of tilings in the other five. Klaassen~\cite[Figure~8]{klaassen-rotations} constructed a tiling with fivefold rotational symmetry using a pentagon in $5_{1+0}$. By the crystallographic restriction theorem this tiling is nonperiodic, yet the same pentagon tiles periodically. For which exceptional parameter values does $\#\mathcal T(P)$ differ from its generic value?
	
	By Theorem~\ref{thm:periodicity}, every tileable simple pentagon admits a periodic tiling with at most twelve tile orbits under a suitable rank-two lattice of translations. Consequently, no simple pentagon is an aperiodic monotile (Corollary~\ref{cor:pentagon-periodicity}). How few sides can a simple polygon have if it is an aperiodic monotile (\emph{einstein}) with reflections allowed? Since the elementary cases discussed in the introduction also exclude triangles and quadrilaterals, the minimum is at least six. 
	
	\textbf{Using a refinement of our algorithm, we have shown that every tileable simple polygon with six to twelve sides admits a periodic tiling. The hat~\cite{r14} therefore attains the minimum of thirteen sides. Our implementation completed the computations for all seven cases within a week. We will give the proof and computational details in a separate paper.}
	
	Can we classify, up to similarity, all simple $13$-gons that tile the plane and determine which of them, like the hat, admit no periodic tiling? Proposition~\ref{prop:polygon-method} establishes the validity of the tests but does not guarantee the computational feasibility of an exhaustive search. The number of weak orders of the labelled side lengths alone grows from $541$ for five sides to $545{,}835$ for eight and over $5\times10^{11}$ for thirteen (Section~\ref{sec:weak-orders}). Our refined algorithm compares side lengths only as needed, so a single branch can represent many weak orders. Whether this suffices for a complete classification of $13$-gons remains open.
	
	Section~\ref{sec:period-arithmetic} relates the period lattices of pentagonal tilings to complex multiplication and isogenies of elliptic curves. What further connections are there between pentagonal tilings and number theory, particularly the theory of modular curves and binary quadratic forms?
	
	\section*{Acknowledgements}
	The authors thank Zhejiang Normal University for funding the ZJNU Tiling Studio and the more than thirty undergraduate and graduate students whose sustained participation has supported the group's research on tilings of the sphere, the plane, tori, hyperbolic surfaces and the integers. They are particularly grateful to Micha\"el Rao for making the source code for his exhaustive search~\cite{r1} publicly available. Their study of his programs over many years inspired the present work.
	
	The authors used SageMath, Maple and language models including DeepSeek, Doubao and ChatGPT~6 for symbolic and numerical computations, literature searches and experimental checks. The authors developed the mathematical approach and specified the algorithmic steps. OpenAI's Codex wrote the programs following these instructions. The authors take full responsibility for the mathematical content of this paper.

	\appendix
	\numberwithin{table}{section}
	\section[Representatives of the twenty-five families]{Representatives of the twenty-five families}\label{app:representatives}
	
	Each pentagon in Table~\ref{tab:exclusive-pentagons} belongs to exactly one family in Table~\ref{tab:systems} under the ten dihedral relabellings of Section~\ref{sec:family-membership}. Each has unit perimeter. The normalised angles $a_j=\alpha_j/\pi$ and side lengths $l_j$ are truncated to four decimal places. Appendix~\ref{app:moduli} gives the reconstruction formulas. The parameter values may differ from those used in Figure~\ref{fig:tilings}.
	
	\begin{familytable}
		{{One pentagon unique to each family, with $a_j=\alpha_j/\pi$ and unit perimeter.}}
		{tab:exclusive-pentagons}{@{\extracolsep{\fill}\hspace{1em}}*{10}{c}}
		Family & $a_1$ & $a_2$ & $a_3$ & $a_4$ & $a_5$
		& $l_1$ & $l_2$ & $l_3$ & $l_4$ & $l_5$\\
		\midrule
		\hyperref[sys:shape-1-0]{$5_{1+0}$} & $0.3928$ & $0.3119$ & $1.2951$ & $0.2951$ & $0.7048$ & $0.3201$ & $0.1510$ & $0.1208$ & $0.2266$ & $0.1812$\\
		\addlinespace[3.4pt]
		\hyperref[sys:shape-1-1]{$5_{1+1}$} & $0.2697$ & $0.4350$ & $0.2048$ & $1.2951$ & $0.7951$ & $0.3499$ & $0.2363$ & $0.1181$ & $0.1772$ & $0.1181$\\
		\addlinespace[3.4pt]
		\hyperref[sys:shape-2-2-1]{$5_{2+2}^{1}$} & $0.1559$ & $0.3440$ & $0.7493$ & $0.5000$ & $1.2506$ & $0.3961$ & $0.1867$ & $0.1151$ & $0.1151$ & $0.1867$\\
		\hyperref[sys:shape-2-2-2]{$5_{2+2}^{2}$} & $0.3876$ & $0.3171$ & $0.5000$ & $1.2951$ & $0.5000$ & $0.4029$ & $0.1990$ & $0.1990$ & $0.0995$ & $0.0995$\\
		\hyperref[sys:shape-2-2-3]{$5_{2+2}^{3}$} & $0.1559$ & $0.1773$ & $0.9679$ & $0.6666$ & $1.0320$ & $0.4638$ & $0.1785$ & $0.0895$ & $0.0895$ & $0.1785$\\
		\hyperref[sys:shape-2-2-4]{$5_{2+2}^{4}$} & $0.1559$ & $0.5107$ & $0.6055$ & $0.3333$ & $1.3944$ & $0.2896$ & $0.1931$ & $0.1620$ & $0.1620$ & $0.1931$\\
		\hyperref[sys:shape-2-2-5]{$5_{2+2}^{5}$} & $0.1819$ & $1.2951$ & $0.3333$ & $0.5229$ & $0.6666$ & $0.2350$ & $0.1566$ & $0.1566$ & $0.2257$ & $0.2257$\\
		\addlinespace[3.4pt]
		\hyperref[sys:shape-2-3-1]{$5_{2+3}^{1}$} & $0.6060$ & $0.0791$ & $1.2356$ & $0.1583$ & $0.9208$ & $0.3748$ & $0.3748$ & $0.0834$ & $0.0834$ & $0.0834$\\
		\hyperref[sys:shape-2-3-2]{$5_{2+3}^{2}$} & $0.3743$ & $0.3489$ & $1.2513$ & $0.0507$ & $0.9746$ & $0.1988$ & $0.1988$ & $0.1988$ & $0.1988$ & $0.2047$\\
		\hyperref[sys:shape-2-3-3]{$5_{2+3}^{3}$} & $1.3591$ & $0.1574$ & $0.6408$ & $0.6851$ & $0.1574$ & $0.2941$ & $0.2941$ & $0.1176$ & $0.1764$ & $0.1176$\\
		\hyperref[sys:shape-2-3-4]{$5_{2+3}^{4}$} & $1.0529$ & $0.1783$ & $0.4735$ & $0.5903$ & $0.7048$ & $0.1502$ & $0.3991$ & $0.1502$ & $0.1502$ & $0.1502$\\
		\hyperref[sys:shape-2-3-5]{$5_{2+3}^{5}$} & $0.1559$ & $0.8183$ & $0.5064$ & $0.3376$ & $1.1816$ & $0.1888$ & $0.2167$ & $0.1888$ & $0.2167$ & $0.1888$\\
		\hyperref[sys:shape-2-3-6]{$5_{2+3}^{6}$} & $0.3668$ & $0.4096$ & $1.1806$ & $0.0855$ & $0.9572$ & $0.1934$ & $0.1934$ & $0.1934$ & $0.1934$ & $0.2262$\\
		\addlinespace[3.4pt]
		\hyperref[sys:shape-3-2-1]{$5_{3+2}^{1}$} & $0.2951$ & $0.3524$ & $0.1475$ & $1.7048$ & $0.5000$ & $0.2379$ & $0.3457$ & $0.2973$ & $0.0594$ & $0.0594$\\
		\hyperref[sys:shape-3-2-2]{$5_{3+2}^{2}$} & $0.5903$ & $0.7048$ & $0.7951$ & $0.4096$ & $0.5000$ & $0.0781$ & $0.1796$ & $0.1953$ & $0.2734$ & $0.2734$\\
		\hyperref[sys:shape-3-2-3]{$5_{3+2}^{3}$} & $0.5903$ & $0.2951$ & $0.5000$ & $1.4096$ & $0.2048$ & $0.3291$ & $0.1937$ & $0.1645$ & $0.1562$ & $0.1562$\\
		\hyperref[sys:shape-3-2-4]{$5_{3+2}^{4}$} & $0.4844$ & $0.2577$ & $0.5000$ & $1.5155$ & $0.2422$ & $0.3835$ & $0.2418$ & $0.2283$ & $0.0731$ & $0.0731$\\
		\hyperref[sys:shape-3-2-5]{$5_{3+2}^{5}$} & $0.5903$ & $0.7048$ & $0.4096$ & $0.7951$ & $0.5000$ & $0.2374$ & $0.2374$ & $0.0388$ & $0.3868$ & $0.0993$\\
		\hyperref[sys:shape-3-2-6]{$5_{3+2}^{6}$} & $0.5903$ & $0.7048$ & $0.4096$ & $0.7951$ & $0.5000$ & $0.2039$ & $0.2564$ & $0.0524$ & $0.3589$ & $0.1282$\\
		\hyperref[sys:shape-3-2-7]{$5_{3+2}^{7}$} & $0.5000$ & $0.1256$ & $1.2513$ & $0.3743$ & $0.7486$ & $0.3694$ & $0.2483$ & $0.1290$ & $0.1290$ & $0.1241$\\
		\hyperref[sys:shape-3-2-8]{$5_{3+2}^{8}$} & $0.3743$ & $1.2513$ & $0.5000$ & $0.3743$ & $0.5000$ & $0.2363$ & $0.1181$ & $0.1181$ & $0.3727$ & $0.1545$\\
		\hyperref[sys:shape-3-2-9]{$5_{3+2}^{9}$} & $0.3196$ & $0.1803$ & $1.6392$ & $0.5000$ & $0.3607$ & $0.3831$ & $0.3084$ & $0.0308$ & $0.0308$ & $0.2467$\\
		\hyperref[sys:shape-3-2-10]{$5_{3+2}^{10}$} & $0.5000$ & $0.6666$ & $0.5000$ & $0.6666$ & $0.6666$ & $0.2320$ & $0.2320$ & $0.1339$ & $0.2679$ & $0.1339$\\
		\addlinespace[3.4pt]
		\hyperref[sys:shape-3-3]{$5_{3+3}$} & $0.6148$ & $0.6925$ & $0.3851$ & $0.8074$ & $0.5000$ & $0.2300$ & $0.2300$ & $0.1150$ & $0.3098$ & $0.1150$\\
		\addlinespace[3.4pt]
		\hyperref[sys:shape-4-3]{$5_{4+3}$} & $0.5833$ & $0.7500$ & $0.3333$ & $0.8333$ & $0.5000$ & $0.2786$ & $0.1442$ & $0.2885$ & $0.1442$ & $0.1442$\\
	\end{familytable}
	
	\section{Detailed calculations of the moduli spaces}\label{app:moduli}
	
	We give the parameter domains, reconstruction formulas and periods used in Section~\ref{sec:tiling-moduli}. For each tiling in Figure~\ref{fig:tilings}, we specify the ordered period basis below. The family labels in Table~\ref{tab:dimensions} link to the corresponding calculations.
	
	\paragraph{Reconstruction.}
	In each calculation we specify a length unit and a frame. Dividing all lengths by the perimeter restores~\eqref{eq:normalize}. A change of frame $z\mapsto(z-O)/P$ puts the origin at $O$ and sends the nonzero vector $P$ to $1$. We retain the labels $S_j$ and take indices modulo five. Equation~\eqref{eq:mod-reconstruct} recovers the vertices from the angles and lengths. Conversely,
	\[
	l_j=|S_{j+1}-S_j|,\qquad
	\alpha_j=\arg_{(0,2\pi)}\frac{S_{j-1}-S_j}{S_{j+1}-S_j}.
	\]
	To find a period, we subtract the positions of a vertex in two translates of the pattern, both expressed in the original frame. Compositions of maps act from right to left.
	
	\paragraph{Admissibility.}
	Let $\mathcal A$ be the set of simple counterclockwise vertex tuples with no degenerate corners. To test membership, require positive signed area and put $C_j=D_{j-1,j,j+1}$ and $F_j=D_{j,j+2,j+3}$, using the determinants of Section~\ref{sec:moduli}. The remaining conditions are
	\[
	C_j\ne0,\qquad
	\bigl(C_{j+1}F_{j+3}>0\quad\text{or}\quad C_{j+2}F_j>0\bigr)
	\qquad (1\le j\le5).
	\]
	The alternatives say that the endpoints of one of sides $j,j+2$ lie strictly on the same side of the line through the other. Since $C_j\ne0$ for every $j$, the two lines cannot coincide. The segment test in Section~\ref{sec:moduli} therefore gives exactly these conditions. In particular, $\mathcal A$ is open. A negative $C_j$ identifies a concave corner.
	
	For a reconstruction from positive lengths and angles satisfying \eqref{eq:normalize} up to scale, closure gives a chain of total turn $2\pi$. If every turn is positive, the chain is strictly convex. Indeed, along the complementary chain the signed distance from each directed side first increases and then decreases to zero, so the other vertices lie strictly to its left.
	
	If exactly one angle exceeds $\pi$, say at $S_k$, the chain is simple if and only if
	\begin{equation}\label{eq:shape-fan}
		D_{k,k+2,k+3}
		=\det(S_{k+2}-S_k,S_{k+3}-S_k)>0.
	\end{equation}
	To see sufficiency, join $S_k$ to $S_{k+2}$ and $S_{k+3}$. The turns at $S_{k+1}$ and $S_{k+4}$ orient the two outer triangles positively, and \eqref{eq:shape-fan} does the same for the middle triangle. Their three angles at $S_k$ sum to a number in $(0,3\pi)$ congruent to $\alpha_k$ modulo $2\pi$. Since $\pi<\alpha_k<2\pi$, their sum equals $\alpha_k$, so the three triangles have disjoint interiors and form the required pentagon.
	
	Conversely, in a simple polygon a shortest path within the polygon can bend only at a reflex vertex, since the polygon is locally convex elsewhere. A shortest path starting at the only reflex vertex therefore reaches every point by a straight segment. In particular, $S_k$ lies in the closed left half-plane of the directed side $S_{k+2}S_{k+3}$. Equality would put $S_k$ on that side or on its extension. The former violates simplicity. In the latter case the segment to the farther endpoint would pass straight through the nearer endpoint, which is a strictly convex corner. This proves~\eqref{eq:shape-fan}.
	
	\paragraph{Periods of rectangular domains.}
	Throughout the following calculations, $s=\sin\theta$ and $c=\cos\theta$ for the angle $\theta$ specified in each case. We write $H_{P,Q}(w)=P+Q-w$ for the half-turn interchanging $P,Q$ and $F_{jk}$ for reflection in the line through $S_j,S_k$. For a rectangular fundamental domain, $X=0$, $Y>0$ and $\widehat{\mathbf V}=\mathrm i Y\widehat{\mathbf U}$. By~\eqref{eq:mod-area},
	\begin{equation}\label{eq:rect-ratio}
		Y=\frac{|\widehat{\mathbf V}|}{|\widehat{\mathbf U}|}
		=\frac{NA_T}{|\widehat{\mathbf U}|^2}.
	\end{equation}
	
	For the nine cases listed below we compute $U=\widehat{\mathbf U}$ in the individual families and verify the second period here. Let $F$ reflect in side $p$, put $S'_j=F(S_j)$ and let $J$ be the half-turn about the midpoint of $LM$. Set $G(w)=B+(U/\bar U)\overline{(w-A)}$ and $K=G^{-1}J$. In the indicated order of $j$, the data $(p,LM,A\mapsto B)$ are
	\[
	\begin{array}{@{}l@{\quad}ccc@{}}
		5_{2+3}^{j},\ j=2,4,6 &(5,S'_4S'_5,S_1\mapsto S_3)&(2,S_4S_5,S'_1\mapsto S_3)&(5,S_2S_3,S_1\mapsto S'_3)\\
		5_{3+2}^{j},\ j=3,4,5 &(2,S_5S_1,S'_4\mapsto S_2)&(2,S'_4S'_5,S'_1\mapsto S_4)&(4,S_1S_2,S_1\mapsto S'_2)\\
		5_{3+2}^{j},\ j=6,7,9 &(4,S'_3S'_4,S_1\mapsto S_3)&(1,S'_3S'_4,S_5\mapsto S_2)&(1,S_5S_1,S_3\mapsto S'_5).
	\end{array}
	\]
	Substitution of the vertices below gives $G^2(w)=w+U$ and $K^2(w)=w\pm V$, where $V=8\mathrm i A_T/\bar U$. Modulo $U,V$, the boundaries of the eight copies given by $\mathrm{id},F,J,JF,G,GF,K,KF$ cancel after subdivision. Since $\det(U,V)=8A_T$, we may take $\widehat{\mathbf V}=V$ in~\eqref{eq:rect-ratio}.
	
	\subsection{\texorpdfstring{The families $5_{1+0}$ and $5_{1+1}$}{The families 5(1+0) and 5(1+1)}}\label{sec:mod-high}
	
	The chosen fundamental domains are a parallelogram for $5_{1+0}$ and a rectangle for $5_{1+1}$.
	
	\modfamily{1-0}{5_{1+0}}{5\unichar{8321}\unichar{8330}\unichar{8320}}
	Take $l_3+l_5=1$ and use $\alpha_3,\alpha_4,l_2,l_3,l_4$ as parameters, with $\alpha_3,\alpha_4\in(0,2\pi)\setminus\{\pi\}$, $l_2,l_4>0$ and $0<l_3<1$. Put $S_3=0$ and $S_4=l_3$. The turns at $S_3,S_4,S_5$ give
	\[
	S_2=l_2e^{\mathrm i\alpha_3},\qquad
	S_5=l_3-l_4e^{-\mathrm i\alpha_4},\qquad
	S_1=S_5+l_5\cos(\alpha_4+\alpha_5).
	\]
	For $\alpha_4+\alpha_5=\pi$ we require $\alpha_4<\pi$. For $\alpha_4+\alpha_5=2\pi$ we require $\alpha_3<\pi$ since $\alpha_1+\alpha_2+\alpha_3=\pi$. In either case $\alpha_5$ is determined by the sum, and
	\[
	l_1=|S_2-S_1|,\qquad
	\alpha_1=\arg_{(0,2\pi)}\frac{S_5-S_1}{S_2-S_1},\qquad
	\alpha_2=3\pi-\alpha_1-\alpha_3-\alpha_4-\alpha_5.
	\]
	Retain precisely the tuples in $\mathcal A$. The first branch has both convex and concave members. In the second, one of $S_4,S_5$ is reflex.
	
	In both branches $S_4-S_3=t(S_5-S_1)$, where $t=-(l_3/l_5)\cos(\alpha_4+\alpha_5)$. Rotation about the midpoint of $S_4S_5$ through $\pi$ gives
	\[
	\widehat{\mathbf U}=S_3-S_1,\qquad
	\widehat{\mathbf V}=S_4+S_5-S_1-S_2.
	\]
	Now replace $z$ by $(z-S_1)/\widehat{\mathbf U}$, so $S_1=0$ and $\widehat{\mathbf U}=1$. Writing $W=S_5=u+v\tau$ as in~\eqref{eq:mod-lattice}, we obtain
	\[
	(S_1,S_2,S_3,S_4,S_5)
	=\bigl(0,\,1+(1+t)W-\tau,\,1,\,1+tW,\,W\bigr).
	\]
	The two angle sums describe two branches of one family $5_{1+0}$. The signed ratio of the parallel sides is
	\[
	t=\frac{S_4-S_3}{S_5-S_1}
	=\begin{cases}
		-l_3/l_5 & \text{if }\alpha_4+\alpha_5=2\pi,\\
		\phantom{-}l_3/l_5 & \text{if }\alpha_4+\alpha_5=\pi.
	\end{cases}
	\]
	For example, fix $\tau$ and take $W=(1+\tau)/4$. The only reflex vertex is $S_4$ for $-1<t<0$ and $S_3$ for $0<t<1$. Both branches satisfy~\eqref{eq:shape-fan} since $D_{412}=(3+t)Y/4$ and $D_{351}=Y/4$. As $t$ increases from negative to positive values, the vertices move continuously. At $t=0$, $S_4=S_3$ and $l_3=0$, so the transition passes through a quadrilateral outside $\mathcal A$.
	
	Conversely, take $\tau\in\mathbb H$, $t\in\mathbb R\setminus\{0\}$ and $u,v\in\mathbb R$, retaining precisely the tuples in $\mathcal A$. The identity $S_4-S_3=t(S_5-S_1)$ gives the required parallel sides. The displayed periods recover $\tau$, and in the new frame
	\[
	t=(S_4-S_3)/W,\qquad v=\operatorname{Im} W/Y,\qquad
	u=\operatorname{Re} W-vX.
	\]
	These continuous inverse formulas give an open domain in the five real coordinates $X,Y,t,u,v$. Fixing $\tau$ leaves an open set of triples $(t,u,v)$, of dimension three.
	
	To verify the periods, work modulo $1,\tau$. Pair the tile with its half-turn about the midpoint of $S_4S_5$. Sides~1, 2 and~4 cancel with their images. The other sides form the collinear chain $0\to tW\to(1+t)W\to W\to0$, which cancels after subdivision. Thus the covering multiplicity is constant off the edges. By the area formula in~\eqref{eq:mod-area}, $2A_T=Y$, so this multiplicity is one.
	
	\modfamily{1-1}{5_{1+1}}{5\unichar{8321}\unichar{8330}\unichar{8321}}
	Take $l_3=l_5=1$, $S_2=0$ and $S_3=l_2$. Choose $l_2,l_4>0$ and $\alpha_3,\alpha_4\in(0,2\pi)\setminus\{\pi\}$. Write $\eta=\alpha_3+\alpha_5\in\{\pi,2\pi\}$ and $\sigma=\cos\eta$. For $\eta=\pi$ we need $\alpha_3<\pi$, and for $\eta=2\pi$ we need $\alpha_4<\pi$ since $\alpha_1+\alpha_2+\alpha_4=\pi$. The successive turns give
	\[
	S_4=l_2-e^{-\mathrm i\alpha_3},\qquad
	S_5=S_4+l_4e^{-\mathrm i(\alpha_3+\alpha_4)},\qquad
	S_1=S_5-\sigma e^{-\mathrm i\alpha_4}.
	\]
	Retain precisely the tuples in $\mathcal A$. Then $l_1=|S_1|$, $\alpha_2=\arg_{(0,2\pi)}S_1$, $\alpha_1=3\pi-\eta-\alpha_2-\alpha_4$ and $\alpha_5=\eta-\alpha_3$. Both convex and concave shapes occur for $\eta=\pi$. For $\eta=2\pi$ exactly one of $\alpha_3,\alpha_5$ is concave.
	
	The orientation-reversing isometry $M(z)=S_3+\sigma e^{-\mathrm i(\alpha_3+\alpha_4)}\overline{(z-S_5)}$ takes $S_5,S_1$ to $S_3,S_4$, respectively, and $M(S_4)-S_3=-\sigma l_4$. If $M^2$ were the identity, then $S_1=M(S_4)$ would be collinear with $S_2,S_3$. Hence $M$ is a glide reflection. Take
	\[
	\widehat{\mathbf U}=M^2(S_1)-S_1,\qquad
	\widehat{\mathbf V}=M(S_1)+M(S_2)-S_1-S_2-\widehat{\mathbf U}.
	\]
	Replacing $z$ by $(z-S_3)/\widehat{\mathbf U}$ gives $S_3=0$, $\widehat{\mathbf U}=1$ and $M(z)=\bar z+1/2+\mathrm i h$ for some $h\in\mathbb R$. Put $W=S_1=u+v\tau$ and $t=-\sigma l_2/l_4$. Since $M(S_4)=1+S_1$, the ratio of the two collinear vectors and the second period give
	\[
	\frac{S_2}{1+S_1}=-t,\qquad
	2\mathrm i h=\tau+2\mathrm i\operatorname{Im}(S_1+S_2).
	\]
	Thus
	\[
	S_2=-t(1+W),\quad S_4=u+\tfrac12+(\tfrac12-tv)\tau,\quad
	S_5=-\tfrac12+\bigl[\tfrac12+(1-t)v\bigr]\tau.
	\]
	
	Conversely, choose $\tau$ with $X=0$ and $Y>0$, $t\in\mathbb R\setminus\{0\}$ and $u,v\in\mathbb R$ subject to $(S_1,\ldots,S_5)\in\mathcal A$. Writing $d_j=S_{j+1}-S_j$ gives
	\[
	d_5=\overline{d_3},\qquad d_2=-t\overline{d_4},\qquad
	\frac{d_3d_5}{d_2d_4}=-\frac{|d_3|^2}{t|d_4|^2}.
	\]
	Hence $l_3=l_5$. As in $5_{1+0}$, the two angle sums describe two branches of one family. The signed ratio is
	\[
	t=\frac{S_3-S_2}{\overline{S_4-S_5}}=-\frac{S_2}{1+W}
	=\begin{cases}
		-l_2/l_4 & \text{if }\alpha_3+\alpha_5=2\pi,\\
		\phantom{-}l_2/l_4 & \text{if }\alpha_3+\alpha_5=\pi.
	\end{cases}
	\]
	For example, fix $\tau=\mathrm iY$ and take $W=-1/2-\tau/4$. The only reflex vertex is $S_3$ for $-1<t<0$ and $S_2$ for $0<t<1$. Both branches satisfy~\eqref{eq:shape-fan} since $D_{351}=(2+t)Y/8$ and $D_{245}=(2-t)Y/8$. As $t$ increases through zero, $S_2$ passes continuously through $S_3$. At $t=0$ the second side collapses and the remaining four vertices form a parallelogram outside $\mathcal A$.
	
	The periods recover $Y$, and in this frame $u=\operatorname{Re}W$ and $v=\operatorname{Im}W/Y$. These continuous inverse formulas give an open domain of dimension $4$. Fixing $Y$ leaves dimension $3$.
	
	Put $H(z)=S_1+S_2-z$ and $Q=1+S_1$. Since $M^2(z)=z+1$ and $MH(z)=HM(z)+1+\tau$, the maps $H,M$ permute the four copies given by the identity, $H,M,HM$ modulo the periods. Orient each boundary counterclockwise. Side~1 pairs under $H$, and side~3 pairs with the image of side~5 under $M$. Side~2, the image of side~4 under $M$ and their half-turns form the collinear chain $-tQ\to0\to Q\to(1-t)Q\to-tQ$. Its image under $M$ accounts for the remaining edges. The boundaries therefore cancel after subdivision. The signed area formula gives $4A_T=Y$, so the covering multiplicity is one.
	
	The period map for $5_{1+0}$ has image $\mathbb H$, and that for $5_{1+1}$ has image $\{\mathrm i Y:Y>0\}$. Indeed, in both normalisations the vertex coordinates in the real basis $1,\tau$ depend only on $t,u,v$. Replacing $\tau$ by any other value in the indicated set applies an orientation-preserving real linear map to the five vertices. This preserves simplicity and the signs of the turns, so each branch separately realises the whole range. If we forget the order of the sides of the rectangle, its aspect ratio $\rho=\max\{Y,1/Y\}$ runs through $[1,\infty)$.
	
	\subsection{\texorpdfstring{The five families $5_{2+2}^{j}$}{The five families 5(2+2)}}\label{sec:mod-22}
	
	The first two families have square fundamental domains and the other three have $60^\circ$ rhombi.
	
	\modfamily{2-2-1}{5_{2+2}^{1}}{5\unichar{8322}\unichar{8330}\unichar{8322}\unichar{185}}
	We give a common calculation for this system and the two rhombic systems \hyperref[sys:shape-2-2-3]{$5_{2+2}^{3}$} and \hyperref[sys:shape-2-2-4]{$5_{2+2}^{4}$}. Put $\beta=(\pi-\alpha_4)/2$ and $\theta=\alpha_1$. In each case $\alpha_3+\alpha_5=2\pi$, so $\alpha_2=2\beta-\theta$ and $0<\theta<2\beta$. Take $S_1=0$ and $S_2=l_1$. The directions of $S_1S_5$ and $S_2S_3$ differ by $\pi-\alpha_2-\theta=\alpha_4$. Since $l_2=l_5$ and $l_3=l_4$,
	\[
	S_3-S_2=e^{\mathrm i\alpha_4}S_5,\qquad
	S_3-S_4=e^{\mathrm i\alpha_4}(S_5-S_4).
	\]
	Subtracting gives $(1-e^{\mathrm i\alpha_4})S_4=l_1$, whence $|S_4-S_1|=|S_4-S_2|$. Use this length as unit and put $t=l_2=l_5$. Then
	\begin{equation}\label{eq:square-rhombus-coordinates}
		\begin{gathered}
			S_2=2\cos\beta,\qquad S_4=e^{\mathrm i\beta},\qquad
			S_5=te^{\mathrm i\theta},\qquad S_3=S_2+te^{\mathrm i(\alpha_4+\theta)},\\
			l_3^2=l_4^2=1+t^2-2t\cos(\beta-\theta),\qquad
			l_4e^{\mathrm i\alpha_5}=t-e^{\mathrm i(\beta-\theta)}.
		\end{gathered}
	\end{equation}
	The argument of the last expression determines $\alpha_5$ and hence $\alpha_3=2\pi-\alpha_5$. Its imaginary part is $\sin(\theta-\beta)$, so $\theta=\beta$ is degenerate. The reflex vertex is $S_5$ if $\theta<\beta$ and $S_3$ if $\theta>\beta$. In these two cases~\eqref{eq:shape-fan} gives, respectively,
	\[
	2t\cos\beta\,[\sin(2\beta-\theta)-t\sin\beta]>0,\qquad
	2t\cos\beta\,(\sin\theta-t\sin\beta)>0.
	\]
	Since $\sin(2\beta-\theta)-\sin\theta=2\cos\beta\sin(\beta-\theta)$, we obtain the full parameter domain
	\begin{equation}\label{eq:square-rhombus-range}
		0<\theta<2\beta,\qquad \theta\ne\beta,\qquad
		0<t<\frac{\max\{\sin\theta,\sin(2\beta-\theta)\}}{\sin\beta}.
	\end{equation}
	Rotation about $S_4$ through $\alpha_4$ takes $S_1,S_5$ to $S_2,S_3$, respectively. The rotated copies therefore join along these two sides, leaving the rotated images of side~1 as the boundary. For $\alpha_4=\pi/2$ the four copies form a square. Here $\beta=\pi/4$, $\alpha_2=\pi/2-\theta$, $\widehat{\mathbf U}=S_2-S_1=\sqrt2$ and $\widehat{\mathbf V}=\mathrm i\widehat{\mathbf U}$. With the square fixed, $\theta,t$ vary independently. The dimension is~$2$.
	
	\modfamily{2-2-2}{5_{2+2}^{2}}{5\unichar{8322}\unichar{8330}\unichar{8322}\unichar{178}}
	Set $l_2=l_3=1$, $l_4=l_5=t>0$ and $\theta=\alpha_4\in(0,2\pi)\setminus\{\pi\}$. Take $S_2=0$ and $S_3=1$. Since $\alpha_3=\alpha_5=\pi/2$, we have
	\[
	S_4=1+\mathrm i,\quad S_5=1+\mathrm i-\mathrm i t e^{-\mathrm i\theta},
	\quad S_1=1+\mathrm i+(1-\mathrm i)t e^{-\mathrm i\theta}.
	\]
	Hence $l_1^2=2(1+t^2-2t\sin\theta)$, $\alpha_2=\arg_{(0,2\pi)} S_1$ and $\alpha_1=2\pi-\theta-\alpha_2$. The length $l_1$ vanishes precisely at $(\theta,t)=(\pi/2,1)$. Retain the pairs for which the vertex tuple belongs to $\mathcal A$. The shape is convex exactly when $\alpha_1,\alpha_2,\theta<\pi$. Appendix~\ref{app:vertex-loci} expresses this domain in terms of the single complex coordinate $S_1$.
	
	Let $R_j(w)=S_j+e^{\mathrm i\alpha_j}(w-S_j)$ for $j=3,5$. These rotations pair the two sides at their respective centres, and $R_3R_5(w)=S_1+S_2-w$ pairs side~1. The translation $R_5R_3^{-1}$ and its conjugate by $R_3$ have vectors
	\[
	\widehat{\mathbf U}=(1-\mathrm i)(S_5-S_3),\qquad
	\widehat{\mathbf V}=\mathrm i\widehat{\mathbf U}.
	\]
	The four copies about $S_3$ have cancelling boundaries modulo these periods. Since $2A_T=|S_5-S_3|^2$, the square has area $4A_T$ and the copies cover it once. Thus $\tau=\mathrm i$, and $\alpha_4,l_4/l_2$ remain free.
	
	\modfamily{2-2-3}{5_{2+2}^{3}}{5\unichar{8322}\unichar{8330}\unichar{8322}\unichar{179}}
	In~\eqref{eq:square-rhombus-coordinates} take $\alpha_4=2\pi/3$, so $\beta=\pi/6$. Three copies about $S_4$ form an equilateral triangle. Pairing it with its half-turn about the midpoint of $S_1S_2$ gives a rhombus. The periods and the range~\eqref{eq:square-rhombus-range} are
	\[
	\begin{gathered}
		\widehat{\mathbf U}=S_2-S_1=\sqrt3,\qquad
		\widehat{\mathbf V}=e^{2\pi\mathrm i/3}\widehat{\mathbf U},\\
		0<\theta<\pi/3,\qquad \theta\ne\pi/6,\qquad
		0<t<2\max\{\sin\theta,\sin(\pi/3-\theta)\}.
	\end{gathered}
	\]
	
	\modfamily{2-2-4}{5_{2+2}^{4}}{5\unichar{8322}\unichar{8330}\unichar{8322}\unichar{8308}}
	Take $\alpha_4=\pi/3$, so $\beta=\pi/3$. Then $l_1=1$, and six copies about $S_4$ form a regular hexagon. The displacement between the midpoints of opposite sides gives the first period. We obtain
	\[
	\begin{gathered}
		\widehat{\mathbf U}=S_1+S_2-2S_4=-\sqrt3\,\mathrm i,\qquad
		\widehat{\mathbf V}=e^{2\pi\mathrm i/3}\widehat{\mathbf U},\\
		0<\theta<2\pi/3,\qquad \theta\ne\pi/3,\qquad
		0<t<\frac{2}{\sqrt3}\max\{\sin\theta,\sin(2\pi/3-\theta)\}.
	\end{gathered}
	\]
	Both families have period ratio $e^{2\pi\mathrm i/3}$. With the rhombus fixed, $\theta,t$ vary independently. Both families have dimension~$2$.
	
	\modfamily{2-2-5}{5_{2+2}^{5}}{5\unichar{8322}\unichar{8330}\unichar{8322}\unichar{8309}}
	Set $l_2=l_3=1$, $S_1=0$, $S_2=t=l_1$ and $\theta=\alpha_2$. Put $z=e^{\mathrm i\pi/3}$. From $\alpha_3=\pi/3$ and $\alpha_5=2\pi/3$ we get
	\[
	S_3=t-e^{-\mathrm i\theta},\qquad S_4=t-ze^{-\mathrm i\theta},\qquad
	S_1-S_5=z(S_5-S_4).
	\]
	Hence
	\[
	S_5=\frac{z S_4}{1+z},\qquad
	l_4^2=l_5^2=\frac{1+t^2-2t\cos(\theta-\pi/3)}{3},\qquad
	\alpha_1=\arg_{(0,2\pi)} S_5.
	\]
	Here $\alpha_4=2\pi-\theta-\alpha_1$. Take $t>0$ and $\theta\in(0,2\pi)\setminus\{\pi\}$. The common length $l_4=l_5$ vanishes only at $(\theta,t)=(\pi/3,1)$. As for \hyperref[sys:shape-2-2-2]{$5_{2+2}^{2}$}, retain the tuples in $\mathcal A$. The shape is convex exactly when $\alpha_1,\theta,\alpha_4<\pi$.
	
	With the rotations $R_3,R_5$ defined for \hyperref[sys:shape-2-2-2]{$5_{2+2}^{2}$} we again have $R_3R_5(w)=S_1+S_2-w$. This time $R_5R_3^{-2}$ is a translation. Its vector and that of its conjugate by $R_3$ are
	\[
	\widehat{\mathbf U}=(1-z^2)(S_5-S_3),\qquad
	\widehat{\mathbf V}=z\widehat{\mathbf U}.
	\]
	The six copies about $S_3$ have cancelling boundaries modulo these periods. Since $4A_T=\sqrt3\,|S_5-S_3|^2$, the fundamental domain has area $6A_T$ and the covering multiplicity is one. Thus $\tau=e^{\pi\mathrm i/3}$, and $\alpha_2,l_1/l_2$ remain free.
	
	The marked period ratio is constant in each of the five families. In order of increasing $j$, the ratios are
	\[
	\mathrm i,\qquad \mathrm i,\qquad e^{2\pi\mathrm i/3},\qquad e^{2\pi\mathrm i/3},\qquad e^{\pi\mathrm i/3}.
	\]
	The last three give the same rhombus when the marking is forgotten. The corresponding points $(X,Y)$ are $(0,1)$ for $j=1,2$, $(-1/2,\sqrt3/2)$ for $j=3,4$ and $(1/2,\sqrt3/2)$ for $j=5$.
	
	\subsection{\texorpdfstring{The six families $5_{2+3}^{j}$}{The six families 5(2+3)}}\label{sec:mod-23}
	
	The first family has a parallelogram with $N=4$. The other five have rectangles with $N=8$. For $j=2,4,6$ take $S_1=0$ and $S_2=1$.
	
	\modfamily{2-3-1}{5_{2+3}^{1}}{5\unichar{8322}\unichar{8330}\unichar{8323}\unichar{185}}
	Take $l_3=l_4=l_5=1$ and $\theta=\alpha_2$. The angle equations give $\alpha_4=2\theta$, $\alpha_5=\pi-\theta$ and $\alpha_1+\alpha_3=2\pi-2\theta$, where $0<\theta<\pi$. With $S_1=0$ and $S_2=l_1$, the two paths to $S_3$ give $l_1(1-e^{-\mathrm i\theta})=e^{\mathrm i\alpha_1}(1-2\mathrm i s)$. Taking the modulus and argument gives
	\[
	l_1=l_2=\frac{\sqrt{1+4s^2}}{2\sin(\theta/2)},\qquad
	\alpha_1=\frac{\pi-\theta}{2}+\arctan(2s),\qquad
	\alpha_3=\frac{3(\pi-\theta)}2-\arctan(2s).
	\]
	The admissible intervals are
	\[
	\begin{aligned}
		\text{convex}\quad &\pi/6<\theta<\pi/2,\\
		\text{concave}\quad &0<\theta<\pi/6
		\quad\text{or}\quad \pi/2<\theta<\arccos\!\bigl((1-\sqrt{17})/4\bigr).
	\end{aligned}
	\]
	Indeed, $\alpha_1$ lies in $(0,\pi)$ and $\alpha_3$ decreases on $(0,\pi/2)$, reaching $\pi$ at $\theta=\pi/6$. When $S_3$ is reflex, the determinant in~\eqref{eq:shape-fan} is $2s>0$. At $\theta=\pi/2$, $\alpha_4=\pi$. For $\theta>\pi/2$ the reflex vertex is $S_4$ and $S_4=2\cos(\theta/2)e^{\mathrm i(\alpha_1-\theta/2)}$. Thus $D_{412}=l_1\operatorname{Im} S_4$ has the sign of $c+2s^2$, giving the stated upper bound. This bound is less than $5\pi/6$. To see that $\alpha_3>0$ on the last interval, put $u=\pi-\theta$. For $u\ge\pi/3$ this follows directly. On $(\pi/6,\pi/3)$ the function $3u/2-\arctan(2\sin u)$ is increasing from zero.
	
	For the periods, change the frame to $S_1=0$, $S_5=1$. Then $S_3=1-2\mathrm{i}s$, $S_4=1+e^{-\mathrm{i}\theta}$ and $S_2=S_3/(1-e^{-\mathrm{i}\theta})$. Let $H_{jk}(w)=S_j+S_k-w$ and $R(w)=S_2+e^{-\mathrm i\theta}(w-S_2)$. The four copies in {Figure~\ref{fig:tilings}} are given by the identity, $H_{12},R,RH_{23}$. The corresponding displacements are
	\[
	\widehat{\mathbf U}=S_1-R(S_3)=-S_3S_4,\qquad
	\widehat{\mathbf V}=\widehat{\mathbf U}+H_{12}(S_4)-S_3=\widehat{\mathbf U}+S_2-S_4-S_3.
	\]
	Thus
	\[
	\tau=1+\frac{S_2-S_3-S_4}{-S_3S_4}
	=1+\frac{1-4\mathrm{i}s}{-2\mathrm{i}s(1-2\mathrm{i}s)}
	=1+\frac{1}{1+4s^2}+\mathrm{i}\,\frac{1+8s^2}{2s(1+4s^2)}.
	\]
	It follows that $4s^2=1/(X-1)-1$. At most two admissible values of $\theta$ give the prescribed ratio, so the dimension drops from $1$ to $0$.
	
	Since $\theta=\pi/6$ and $\pi/2$ are excluded and the upper bound is below $5\pi/6$, the range of $s$ is $(0,1)\setminus\{1/2\}$. With $x=X-1$ the precise locus is
	\[
	\tau=1+x+\mathrm i(2-x)\sqrt{\frac{x}{1-x}},\qquad
	\frac15<x<1,\qquad x\ne\frac12.
	\]
	Here $X=1+x$ and $Y=(2-x)\sqrt{x/(1-x)}$, with $x=(1+4\sin^2\alpha_2)^{-1}$. Eliminating $x$ gives two arcs of the cubic
	\begin{equation}\label{eq:period-cubic-231}
		(X-1)|\tau-3|^2=Y^2,\qquad \tfrac65<X<2,\quad X\ne\tfrac32.
	\end{equation}
	
	In~\eqref{eq:period-cubic-231}, put $x=X-1$. For $x>1/2$ we have $Y>1$. For $x<1/2$, $|\tau-1|^2=x(4-3x)/(1-x)$ is at most one precisely for $X\le X_0=(11-\sqrt{13})/6$. Then $-1/(\tau-1)$ has real part $-(1-x)/(4-3x)\in(-1/2,0)$, selecting the left arc at equality.
	
	\modfamily{2-3-2}{5_{2+3}^{2}}{5\unichar{8322}\unichar{8330}\unichar{8323}\unichar{178}}
	Take $l_1=l_2=l_3=l_4=1$. Put $\theta=\alpha_1$ and $\beta=\alpha_5$. Then $\alpha_3=2\pi-2\theta$, $\alpha_4=2\pi-2\beta$ and $\alpha_2=\theta+\beta-\pi$. Thus $0<\theta,\beta<\pi$ and $\theta+\beta>\pi$. Multiplying the sum of the first four side vectors by $e^{-\mathrm i\theta}$ gives $l_5=e^{-\mathrm i\theta}+e^{-\mathrm i(2\theta+\beta)}+2\mathrm i\sin\beta$, whence
	\[
	(2-\cos 2\theta)\sin\beta-\sin 2\theta\cos\beta=s,\qquad
	l_5=c+\cos(2\theta+\beta).
	\]
	Put $\phi=\arctan(\sin 2\theta/(2-\cos 2\theta))$ and $\delta=\arcsin(s/\sqrt{1+8s^2})$ using principal values. Then $\sin(\beta-\phi)=\sin\delta$, with $|\phi|\le\pi/6$ and $0<\delta<\pi/6$. The root $\phi+\delta$ is less than $\pi-\theta$. Indeed, for $\theta\le\pi/2$ it is less than $\pi/2$, and otherwise $\phi<0$ and $\delta<\pi-\theta$. Thus
	\[
	\beta=\pi+\phi-\delta.
	\]
	This angle is obtuse and below $\pi$ precisely when $\sin 2\theta<\sin\theta$, or $\theta>\pi/3$. On this range $\theta+\beta>\pi$ since $\beta>\pi/2$ and, for $\theta\le\pi/2$, $\phi\ge0$ and $\delta<\theta$.
	
	Now $l_5=2\cos((3\theta+\beta)/2)\cos((\theta+\beta)/2)$ can vanish only at $3\theta+\beta=3\pi$. Substitution in the angle equation gives $4s\cos 2\theta=0$, hence $\theta=3\pi/4$. At this value $\beta=3\pi/4$. The expression for $l_5$ is positive at $\theta=\pi/2$ and tends to $-2$ as $\theta\to\pi$. The convex interval is therefore $\pi/2<\theta<3\pi/4$, and the concave interval is $\pi/3<\theta<\pi/2$. In the latter only $S_3$ is reflex, with $D_{351}=2l_5\sin\beta>0$. Using $S_4=1-2\mathrm i s e^{-\mathrm i\beta}$ and $\widehat{\mathbf U}=S_4-F_{15}(S_2)$ gives
	\[
	\begin{aligned}
		|\widehat{\mathbf U}|^2&=|S_4-e^{2\mathrm i\theta}|^2
		=8s^2[1+\cos(\theta+\beta)],\\
		X=0,\qquad Y&=\frac{3(8s^2-1)\sqrt{1+7s^2}-c(1+24s^2)}{4s(1+8s^2)}.
	\end{aligned}
	\]
	To compare the two rectangles in Figure~\ref{fig:tilings}, put $x=c/\sqrt{1+7s^2}$. As $\theta$ increases from $\pi/3$ to $3\pi/4$, $x$ decreases from $1/5$ to $-1/3$. We have
	\[
	Y=\frac{7-6x-17x^2}{\sqrt2\,(3+x)\sqrt{1-x^2}},\qquad
	\frac{dY}{dx}=\frac{(3x+1)(15x^2-6x-25)}{\sqrt2\,(3+x)^2(1-x^2)^{3/2}}<0.
	\]
	Thus $Y$ increases from $2/\sqrt3$ to $2$, with limiting value $7\sqrt2/6$ at the excluded angle $\theta=\pi/2$. The exact range is $(2/\sqrt3,2)\setminus\{7\sqrt2/6\}$, with the concave branch below the omitted value and the convex branch above it. Figure~\ref{fig:tilings} uses $\theta=98^\circ$ for the convex example and $\theta=82^\circ$ for the concave one. The omitted value splits the locus into two open segments on the imaginary axis.
	
	\modfamily{2-3-3}{5_{2+3}^{3}}{5\unichar{8322}\unichar{8330}\unichar{8323}\unichar{179}}
	Take $l_3=l_5=1$, $l_4=t>0$ and $l_1=l_2=1+t$. Set $S_1=0$, $S_2=l_1$, $\theta=\alpha_2=\alpha_5$ and $z=e^{\mathrm i\theta}$. Since $\alpha_3=2\pi-\alpha_1$, we have $\alpha_4=\pi-2\theta$ and $0<\theta<\pi/2$. Writing $w=e^{\mathrm i\alpha_1}$ gives
	\[
	S_3=(1+t)(1-\bar z),\qquad S_4=S_3+w\bar z,\qquad S_5=S_4+twz=w.
	\]
	Thus $wD=-S_3$ with $D=\bar z+tz-1$. Taking squared moduli and cancelling $t$ gives
	\[
	Q_t(c)=4c^2+2(1+t)c-t-6=0.
	\]
	Since $Q_t$ increases on the positive axis, $Q_t(1/2)=-4$ and $Q_t(1)=t>0$, its unique positive root gives
	\[
	c=\frac{\sqrt{t^2+6t+25}-1-t}{4},\qquad
	\theta=\arccos c,\qquad w=-S_3/D.
	\]
	Here $|D|=|S_3|>0$ and $\operatorname{Im} w=(1+t)ts(1-2c)/|D|^2<0$. Thus $\alpha_1=\arg_{(0,2\pi)}w\in(\pi,2\pi)$, and~\eqref{eq:shape-fan} reads
	\[
	\det(S_3,S_4)=\frac{|S_3|^2s}{|D|^2}(2tc-1)>0.
	\]
	Equivalently $Q_t(1/(2t))<0$, or $t^3+5t^2-t-1>0$. The cubic has one sign change and opposite signs at $1/2$ and $1$. The range is therefore $t>t_*$, where $t_*\in(1/2,1)$ is its unique positive root. At $t=t_*$, $D=(1-t)\bar z$, so $S_1=S_3+(1-t)(S_4-S_3)$ lies inside $S_3S_4$.
	
	The pattern uses the glide reflection $G$ and half-turn $H$ given by
	\[
	G(x)=l_1(1-z)(1-w)+w\bar x,\qquad H(x)=2l_1-tz-x.
	\]
	The squares of $HG$ and $G$ are translations. Substituting for $w$ gives the ordered periods
	\[
	\widehat{\mathbf U}=(HG)^2(S_1)-S_1
	=\frac{tz(t+2+2\mathrm i s)}{D},\qquad
	\widehat{\mathbf V}=S_1-G^2(S_1).
	\]
	Using $Q_t(c)=0$ to simplify the squared modulus and applying~\eqref{eq:rect-ratio} gives
	\[
	A_T=\frac{t^2}{4\tan(\theta/2)},\qquad
	|\widehat{\mathbf U}|^2=\frac{t^2}{\sin^2(\theta/2)(1+4s^2)},
	\qquad X=0,\quad Y=s(1+4s^2).
	\]
	Here $Q_t(c)=0$ gives $t=(6-4c^2-2c)/(2c-1)$. Since $Y$ is a nonconstant rational function of $\tan(\theta/2)$, each attainable $Y$ leaves only finitely many shapes. Thus the dimension drops from $1$ to $0$.
	
	Differentiating $Q_t(c)=0$ gives $dc/dt=-(2c-1)/(8c+2+2t)<0$. As $t$ increases from $t_*$ to infinity, $c$ decreases from $1/(2t_*)$ to $1/2$. Since $s(1+4s^2)$ increases strictly with $s$, the range is
	\begin{equation}\label{eq:lambda-star}
		\lambda_*<Y<2\sqrt3,\qquad
		\lambda_*=\left(5-\frac{1}{t_*^2}\right)\sqrt{1-\frac{1}{4t_*^2}}\approx0.423421.
	\end{equation}
	
	\modfamily{2-3-4}{5_{2+3}^{4}}{5\unichar{8322}\unichar{8330}\unichar{8323}\unichar{8308}}
	Take $l_1=l_3=l_4=l_5=1$, $\theta=\alpha_5$ and $\gamma=\alpha_3$. Then $\alpha_1=2\pi-2\gamma$, $\alpha_4=2\pi-2\theta$ and $\alpha_2=\gamma+\theta-\pi$, so $0<\gamma,\theta<\pi$. Put $z=e^{\mathrm i\theta}$, $w=e^{\mathrm i\gamma}$ and $K=1+z-z^2$. Closure gives $l_2w=K-zw^2$. Equating $l_2=K\bar w-zw$ to its conjugate yields $w^2=(K+\bar z)/(\bar K+z)$, whence
	\[
	L=l_2w=\frac{4s^2}{1+2c-e^{-2\mathrm i\theta}},\qquad
	l_2=|L|,\qquad \gamma=\arg L\in(0,\pi).
	\]
	The imaginary part of $L$ has the sign of $-sc$, so $c<0$. Since $\cot\gamma=-(1+c-c^2)/(sc)$, the condition $\cot\gamma<-\cot\theta$ for $\alpha_2>0$ reduces to $(1-c)(1+2c)<0$, or $c<-1/2$. Put $\theta_0=\arccos((1-\sqrt5)/2)$. The sign of $1+c-c^2$ shows that the pentagon is convex for $\theta_0<\theta<\pi$ and has a concave angle at $S_1$ for $2\pi/3<\theta<\theta_0$. At $\theta=\theta_0$ we have $\alpha_1=\pi$. On the concave interval $D_{134}=\sin\alpha_4-\sin(\alpha_4+\theta)=s(1-2c)>0$, so~\eqref{eq:shape-fan} gives simplicity. The half-turn about the midpoint of $S_4S_5$ gives $\widehat{\mathbf U}=H_{S_4,S_5}(S_2)-S_1$. By~\eqref{eq:rect-ratio},
	\[
	|\widehat{\mathbf U}|^2=|S_4+S_5-1|^2=\frac{2(1-c)}{1+2cs^2},
	\qquad X=0,\quad Y=4sc^2.
	\]
	Here $Y=4s(1-s^2)$ attains its maximum at $s=1/\sqrt3$. The convex branch alone contains $0<s\leq1/\sqrt3$, so the full range is $(0,8/(3\sqrt3)]$. In particular, removing $\theta_0$ leaves no gap in the range.
	
	\modfamily{2-3-5}{5_{2+3}^{5}}{5\unichar{8322}\unichar{8330}\unichar{8323}\unichar{8309}}
	Take $l_1=l_3=l_5=1$, $l_2=l_4$, $\theta=\alpha_1$ and $\phi=\alpha_4$. The angle equations give
	\[
	\alpha_2=\pi+\theta-\phi,\qquad \alpha_3=\pi-\theta-\phi,\qquad
	\alpha_5=\pi-\theta+\phi.
	\]
	With $S_1=0$, $S_2=1$, $z=e^{\mathrm i\theta}$ and $w=e^{\mathrm i\phi}$, we have $S_5=z$, $S_4=z+l_2w$ and $S_3=1+l_2w\bar z$. Dividing $S_4-S_3=w^2$ by $w$ and taking imaginary parts gives
	\[
	l_2(1-\bar z)=2\cos\phi-z\bar w,\qquad
	l_2\sin\theta=\sin(\phi-\theta).
	\]
	Since $\theta+\phi<\pi$ and $l_2>0$, we have $\phi>\theta$ and $0<\theta<\pi/2$. Put $t=\tan(\theta/2)$. Eliminating $l_2$ gives $(1+5t^2)\cos\phi=t(3-t^2)\sin\phi$. As $0<t<1$ and $0<\phi<\pi$, this selects the unique acute angle
	\[
	\phi=\arctan\frac{1+5t^2}{t(3-t^2)},\qquad
	l_2=\frac{(1-3t^2)\sin\phi}{(1+5t^2)\sin\theta}.
	\]
	Thus $l_2>0$ precisely for $0<\theta<\pi/3$. Only $\alpha_5$ exceeds $\pi$, and $0<\theta<\phi<\pi/2$ gives
	\[
	\det(S_2-S_5,S_3-S_5)=2l_2\sin(\theta/2)\cos(\phi-3\theta/2)>0.
	\]
	By~\eqref{eq:shape-fan} the pentagon is simple throughout this interval.
	
	In {Figure~\ref{fig:tilings}} the copies determining the two displacements have maps $R(x)=zx$, $M(x)=S_3+w^2\bar x$ and $x\mapsto M(z^2-x)$. The construction applies throughout the rectangular family. Writing $s=\sin\theta$, $c=\cos\theta$, we obtain
	\[
	\begin{aligned}
		\widehat{\mathbf U}&=M(z^2-S_2)-R(S_4)
		=-2\mathrm i ws\,[2\cos(\phi-\theta)+l_2],\\
		\widehat{\mathbf V}&=M(S_3)-S_1=2w(\cos\phi+l_2c).
	\end{aligned}
	\]
	Closure gives $2\cos(\phi-\theta)+l_2=(1+4s^2)(\cos\phi+l_2c)$. Hence
	\[
	X=0,\qquad Y=\frac{1}{\sin\alpha_1(1+4\sin^2\alpha_1)},\qquad
	\frac{dY}{d\theta}=-\frac{c(1+12s^2)}{s^2(1+4s^2)^2}<0.
	\]
	Thus $\tau(\alpha_1)=\mathrm i/[\sin\alpha_1(1+4\sin^2\alpha_1)]$ maps $(0,\pi/3)$ bijectively onto the open ray $X=0$, $Y>1/(2\sqrt3)$. The marked aspect ratio determines $\alpha_1$. For the pentagon of family $5_{2+3}^{5}$ illustrated in Figure~\ref{fig:tilings}, we have $\alpha_1=2\pi/15$. The domain is a square precisely when $Y=1$, or equivalently when
	\[
	4s^3+s-1=(2s-1)(2s^2+s+1)=0.
	\]
	It follows that $\alpha_1=\pi/6$, $\alpha_4=\pi/3$ and $l_2=1$. For the representative in Table~\ref{tab:exclusive-pentagons}, $\tan(\alpha_1/2)=1/4$, so $s=8/17$ and $Y=4913/4360$. The same construction therefore gives a nonsquare rectangle. Fixing the fundamental domain reduces the dimension from $1$ to $0$.
	
	\modfamily{2-3-6}{5_{2+3}^{6}}{5\unichar{8322}\unichar{8330}\unichar{8323}\unichar{8310}}
	Take $l_1=l_2=l_3=l_4=1$, $\theta=\alpha_2$ and $\beta=\alpha_5$. Then $\alpha_3=2\pi-2\theta$, $\alpha_4=2\pi-2\beta$ and $\alpha_1=\theta+\beta-\pi$, with $0<\theta,\beta<\pi$. Put $z=e^{\mathrm i\theta}$ and $w=e^{\mathrm i\beta}$. The first four sides give $1-\bar z+z-zw^2=-l_5zw$. Writing $K=1+\bar z-\bar z^2$ and equating $l_5=w-K\bar w$ to its conjugate yields $w^2=(1+K)/(1+\bar K)$. Thus
	\[
	L=l_5w=\frac{4s^2}{e^{2\mathrm i\theta}-e^{\mathrm i\theta}-2},\qquad
	l_5=|L|,\qquad \beta=\arg L\in(0,\pi).
	\]
	The conjugate denominator has real part $(1+c)(2c-3)<0$ and imaginary part $s(1-2c)$. Hence $\beta$ is obtuse and $\theta>\pi/3$. Moreover $\cot\beta+\cot\theta=-3/[s(1-2c)]<0$, so $\theta+\beta>\pi$. Thus the pentagon is convex for $\pi/2<\theta<\pi$ and concave for $\pi/3<\theta<\pi/2$. The excluded value $\pi/2$ gives $\alpha_3=\pi$. In the concave case only $S_3$ is reflex and $D_{351}=l_5[\sin\beta-\sin(\alpha_4+\beta)]=2l_5\sin\beta>0$. Since $F_{15}(S_4)=S_5+S_4-S_3$ and $S_4-S_3=1-\overline{S_3}$, the displacement $\widehat{\mathbf U}=H_{S_5,F_{15}(S_4)}(S_3)-S_2$ gives
	\[
	|\widehat{\mathbf U}|^2=|2S_5-S_3-\overline{S_3}|^2
	=\frac{36(1-c)^2}{5-4c},\qquad X=0,\quad Y=\frac{4s}{3}.
	\]
	The convex branch has $0<s<1$ and gives every $Y\in(0,4/3)$. The upper endpoint would require the excluded angle $\theta=\pi/2$.
	
	In \hyperref[sys:shape-2-3-2]{$5_{2+3}^{2}$}, \hyperref[sys:shape-2-3-4]{$5_{2+3}^{4}$} and \hyperref[sys:shape-2-3-6]{$5_{2+3}^{6}$}, $Y$ is nonconstant and real analytic across the excluded angle, so its level sets are discrete and the dimension drops from $1$ to $0$. For $j=3,4,6$ the loci are segments of the imaginary axis, while for $j=5$ the locus is an open ray.
	
	\subsection{\texorpdfstring{The ten families $5_{3+2}^{j}$}{The ten families 5(3+2)}}\label{sec:mod-32}
	
	The first two families have parallelograms with $N=6$. For $3\leq j\leq9$ we use rectangles with $N=8$, and for $j=10$ a $60^\circ$ rhombus with $N=3$.
	
	\modfamily{3-2-1}{5_{3+2}^{1}}{5\unichar{8323}\unichar{8330}\unichar{8322}\unichar{185}}
	Use $l_4=l_5=1$ and take $t=l_1>0$, so $l_3=t+1$. For $\theta=\alpha_2$ the defining relations and the angle sum give
	\[
	(\alpha_1,\alpha_2,\alpha_3,\alpha_4,\alpha_5)
	=(\pi-2\theta,\theta,\pi/2-\theta,\pi+2\theta,\pi/2),
	\qquad 0<\theta<\pi/2 .
	\]
	With $S_1=0$, $S_2=t$ and $z=e^{\mathrm i\theta}$, the side vectors are $t,-l_2\bar z,-\mathrm i(t+1),-\mathrm i\bar z^2,\bar z^2$. Multiply their sum by $z$. Its imaginary and real parts give
	\[
	(t-1)\sin\theta=(t+2)\cos\theta,\qquad
	l_2=(t+1)\cos\theta+t\sin\theta .
	\]
	Thus $t>1$ and
	\[
	q=\tan\theta=\frac{t+2}{t-1},\qquad
	l_2=\frac{2t^2+2t-1}{\sqrt{2t^2+2t+5}}.
	\]
	The only reflex vertex is $S_4=(1-\mathrm i)e^{\mathrm i\alpha_1}$. By~\eqref{eq:shape-fan}, simplicity is equivalent to $D_{412}=\sqrt2\,t\sin(\alpha_1-\pi/4)>0$. Since $\pi/4<\theta<\pi/2$, this requires $\alpha_1>\pi/4$, or $\theta<3\pi/8$. At equality $S_4=\sqrt2$ lies inside side~1. The exact bounds are therefore
	\[
	1<q<1+\sqrt2,\qquad t=\frac{q+2}{q-1}>1+\frac{3}{\sqrt2}.
	\]
	
	In this frame $S_5=(q+\mathrm i)/(q-\mathrm i)$, $S_4=(1-\mathrm i)S_5$ and $S_3=S_4+\mathrm i(t+1)$. In coordinates $x+\mathrm i y$, reflect the tile in $q(x-t)+y=0$ and let $O$ be the image of $S_5$. The reflected tile and its quarter-turns about $O$ complete the pair formed by the tile and its half-turn about $S_2/2$. Composing this half-turn with those about $O$ and $(S_3+S_4)/2$ gives the displacements $2O-S_2$ and $S_3+S_4-S_2$. Hence
	\[
	\widehat{\mathbf V}=S_3+S_4-S_2
	=\frac{q^2-1+6\mathrm{i}q}{(q-\mathrm{i})(q-1)},\qquad
	\widehat{\mathbf U}=2O-S_2=\frac{q(q+8+3\mathrm{i})}{(q-\mathrm{i})(q-1)}.
	\]
	Hence $(\tau-1)q^2+[(8+3\mathrm{i})\tau-6\mathrm{i}]q+1=0$. The attainable ratios form the curve
	\[
	\tau=\frac{q-q^{-1}+6\mathrm i}{q+8+3\mathrm i},\qquad 1<q<1+\sqrt2.
	\]
	Writing $h=q-q^{-1}$ and $k=q+8$, we obtain
	\[
	X=\frac{hk+18}{k^2+9},\qquad Y=\frac{6k-3h}{k^2+9}.
	\]
	The imaginary part of the quadratic gives $q=(6-3X-8Y)/Y$. Substitution in the real part gives the cubic arc
	\begin{equation}\label{eq:period-cubic-321}
		(3X+8Y-3)|\tau-2|^2=24Y^2,\qquad Y<6-3X-8Y<(1+\sqrt2)Y.
	\end{equation}
	The quadratic cannot have two real roots because their product $1/(\tau-1)$ is nonreal. Hence $\tau$ determines $q$ uniquely. Fixing $\tau$ reduces the dimension from $1$ to $0$.
	
	In~\eqref{eq:period-cubic-321}, $h=q-q^{-1}$ and $k=q+8$ satisfy $0<h<2$ and $8<k-h<9$. Thus $1-1/\tau$ has real part $(18-h(k-h))/(h^2+36)\in(0,1/2)$ and squared modulus $((k-h)^2+9)/(h^2+36)>1$.
	
	\modfamily{3-2-2}{5_{3+2}^{2}}{5\unichar{8323}\unichar{8330}\unichar{8322}\unichar{178}}
	Take $l_4=l_5=1$, $l_1=t$ and $l_3=1-t$, where $0<t<1$. With $h=\alpha_4/2$, the angle equations give
	\[
	(\alpha_1,\ldots,\alpha_5)=(\pi-2h,\ \pi/2+h,\ \pi-h,\ 2h,\ \pi/2),
	\qquad 0<h<\pi/2.
	\]
	Starting with side~1 horizontal and rotating all five side vectors through $h$, we obtain from the two components of closure
	\[
	(2-t)\sin h=(1+t)\cos h,\qquad l_2=(1-t)\sin h+t\cos h.
	\]
	Hence $h=\arctan((1+t)/(2-t))$ and $l_2=(1+2t-2t^2)/\sqrt{5-2t+2t^2}$. All lengths are positive and all angles convex throughout $0<t<1$.
	
	Take $S_5=0$, $S_1=1$ and $S_4=\mathrm{i}$. Let $z=e^{2\mathrm{i}h}$. Then $S_2=1+tz$ and $S_3=\mathrm{i}-\mathrm{i}(1-t)z$. Let $F$ be reflection in the line through $\mathrm iS_2$ and $\mathrm iS_3$. The four quarter-turn copies about $S_5$ are joined by the two copies $\pm F(\mathrm i T_\ast)$. Since $F(\mathrm i S_1)=\mathrm i(S_2+t)$, the vertex differences give
	\[
	\widehat{\mathbf U}=S_2-(-S_3)=S_2+S_3,\qquad
	\widehat{\mathbf V}=F(\mathrm i S_1)+\mathrm iS_2-2\widehat{\mathbf U}
	=\mathrm i(2+t+2tz)-2\widehat{\mathbf U}.
	\]
	Consequently
	\[
	(2+\tau)\bigl[1+\mathrm{i}+(t-\mathrm{i}(1-t))z\bigr]=\mathrm{i}(2+t+2tz),
	\qquad z=\frac{2-t+\mathrm{i}(1+t)}{2-t-\mathrm{i}(1+t)}.
	\]
	Eliminating $z$ and putting $u=2t-1$ gives the exact locus
	\[
	\tau=-\frac32+\frac{3\mathrm i(7-u^2)}{2(9-u^2+2\mathrm i u)},\qquad -1<u<1.
	\]
	With $h=9-u^2$ the coordinates are
	\[
	X=-\frac32+\frac{3u(7-u^2)}{h^2+4u^2},\qquad
	Y=\frac{3h(7-u^2)}{2(h^2+4u^2)}.
	\]
	Separating real and imaginary parts gives
	\[
	u\bigl(3Y-2|\tau+\tfrac32|^2\bigr)=3(X+\tfrac32),\qquad
	(7-u^2)\bigl(3Y-2|\tau+\tfrac32|^2\bigr)=4|\tau+\tfrac32|^2.
	\]
	Since $|u|<1$, the second identity gives $3Y-2|\tau+\tfrac32|^2>0$. Eliminating $u$ gives the quartic arc
	\begin{equation}\label{eq:period-quartic-322}
		\bigl(3+32Y-12|\tau+\tfrac32|^2\bigr)|\tau+\tfrac32|^2=24Y^2,\qquad 3|X+\tfrac32|<3Y-2|\tau+\tfrac32|^2.
	\end{equation}
	Since $\operatorname{Re}(1/(\tau+3/2))=4u/[3(7-u^2)]$ is strictly increasing, each ratio determines a unique $t$. Hence the dimension drops from $1$ to $0$.
	
	In~\eqref{eq:period-quartic-322}, $|X+3/2|<21/64$ and $2(h^2+4u^2)(Y-1)=27-20u^2+u^4>0$ with $h=9-u^2$, so a translation suffices.
	
	For $j=3,4,7,9$ we take $S_1=0$, $S_2=l_1$ and $z=e^{\mathrm i\theta}$. In these four cases $\Phi$ places a neighbouring tile in Figure~\ref{fig:tilings}, and reflection in side~1 is $F(w)=\bar w$. For $j=3,4$ side~2 has direction $\mathrm i z$, so reflection in its line is $R(w)=S_2-z^2\overline{(w-S_2)}$.
	
	\modfamily{3-2-3}{5_{3+2}^{3}}{5\unichar{8323}\unichar{8330}\unichar{8322}\unichar{179}}
	Take $l_4=l_5=1$, $l_3=t$, $l_1=2t$ and $\theta=\alpha_5$. The angle equations give
	\[
	(\alpha_1,\ldots,\alpha_5)
	=(\pi-2\theta,\ \pi/2-\theta,\ \pi/2,\ \pi+2\theta,\ \theta),
	\qquad 0<\theta<\pi/2.
	\]
	The real part of $2t+\mathrm i l_2z-tz-\bar z+\bar z^2=0$ after division by $z$, and its imaginary part before division, give
	\[
	(2c-1)t=\cos 2\theta-\cos 3\theta,\qquad
	l_2=(t+2c-1)\tan\theta.
	\]
	At the reflex vertex $S_4=\bar z-\bar z^2$, \eqref{eq:shape-fan} requires $l_1\operatorname{Im} S_4=l_1s(2c-1)>0$. Thus $0<\theta<\pi/3$. Throughout this interval $\cos 2\theta-\cos 3\theta=2\sin(5\theta/2)\sin(\theta/2)>0$, so both $t$ and $l_2$ are positive and the pentagon is simple. As $\theta\to0$, $l_1,l_2,l_3\to0$. As $\theta\to\pi/3$, $t\to\infty$.
	
	With $\Phi(w)=S_4+\bar z(w-S_2)$, translation by $\widehat{\mathbf U}$ takes $(R\Phi R)(S_4)$ to $S_2$. Hence
	\[
	\widehat{\mathbf U}=S_2-(R\Phi R)(S_4)
	=2z(1-z)(\cos 2\theta+t)=\frac{2cz(1-z)}{2c-1}.
	\]
	By~\eqref{eq:rect-ratio},
	\[
	|\widehat{\mathbf U}|=\frac{4c\sin(\theta/2)}{2c-1},\qquad
	X=0,\quad Y=\frac{1+2c-\cos 5\theta}{\sin 2\theta}.
	\]
	
	\modfamily{3-2-4}{5_{3+2}^{4}}{5\unichar{8323}\unichar{8330}\unichar{8322}\unichar{8308}}
	Take $l_3=1$, $l_4=l_5=t$, $l_1=2-t$ and $\theta=\alpha_5$. Then
	\[
	(\alpha_1,\ldots,\alpha_5)
	=(2\theta,\ \pi/2-\theta,\ \pi/2,\ 2\pi-2\theta,\ \theta),
	\qquad 0<\theta<\pi/2.
	\]
	Dividing $2-t+\mathrm i l_2z-z+tz^3-tz^2=0$ by $z$ gives
	\[
	t=\frac{2c-1}{1+2c-2c^2},\qquad l_2=2s(1-tc).
	\]
	The denominator is positive and exceeds the numerator by $2s^2$. Thus all lengths are positive precisely for $0<\theta<\pi/3$. At the reflex vertex $S_4=tz^2(1-z)$, \eqref{eq:shape-fan} requires
	\[
	l_1\operatorname{Im} S_4=-2l_1t\sin(\theta/2)\cos(5\theta/2)>0.
	\]
	This leaves $\pi/5<\theta<\pi/3$. At $\theta=\pi/5$, $S_4=2t\sin(\pi/10)$ lies inside $S_1S_2$, and at $\theta=\pi/3$, $t=0$. Taking $\Phi(w)=\bar z(w-S_4)$ gives
	\[
	\widehat{\mathbf U}=S_4-(R\Phi R)(S_1)
	=2(1-t)(z-1)(1+z^2)=4c(1-t)z(z-1).
	\]
	By~\eqref{eq:mod-area} and~\eqref{eq:rect-ratio},
	\[
	|\widehat{\mathbf U}|=8c(1-t)\sin(\theta/2),\qquad
	A_T=\frac{2cs^3[1+8c(1-c)]}{(1+2c-2c^2)^2},\qquad
	X=0,\quad Y=\frac{1+8c(1-c)}{8c(1-c)s}.
	\]
	As $\theta$ increases from $\pi/5$ to $\pi/3$, both $s$ and $c(1-c)$ increase strictly. Thus $Y=(1+1/[8c(1-c)])/s$ decreases strictly. Substitution at the two excluded endpoints gives
	\[
	\sqrt3<Y<\sqrt{5+2\sqrt5}.
	\]
	
	\modfamily{3-2-5}{5_{3+2}^{5}}{5\unichar{8323}\unichar{8330}\unichar{8322}\unichar{8309}}
	This family, \hyperref[sys:shape-3-2-6]{$5_{3+2}^{6}$} and \hyperref[sys:shape-3-3]{$5_{3+3}$} have the same angle equations. In all three cases put $\theta=\alpha_4$. The angle sum gives
	\begin{equation}\label{eq:shape-common-angles}
		(\alpha_1,\ldots,\alpha_5)=(2\theta-\pi,\ 3\pi/2-\theta,\ 2\pi-2\theta,\
		\theta,\ \pi/2),\qquad \pi/2<\theta<\pi.
	\end{equation}
	All five angles are convex and $c=-\sqrt{1-s^2}$. With $S_5=0$ and $S_1=l_5$, the unit side vectors are $e^{-2\mathrm i\theta}$, $-\mathrm i e^{-\mathrm i\theta}$, $\mathrm i e^{\mathrm i\theta}$, $-\mathrm i$ and $1$. The closure equations are
	\begin{equation}\label{eq:rigid-closure}
		l_1(1-2s^2)-(l_2+l_3)s+l_5=0,\qquad l_4=c(l_3-l_2-2l_1s).
	\end{equation}
	For the two rectangular families \hyperref[sys:shape-3-2-5]{$5_{3+2}^{5}$} and \hyperref[sys:shape-3-2-6]{$5_{3+2}^{6}$}, write $\theta=\pi-\arcsin s$ with $0<s<1$. Then
	\[
	S_2=l_5+l_1e^{-2\mathrm i\theta},\qquad
	S_3=S_2-\mathrm i l_2e^{-\mathrm i\theta},\qquad S_4=\mathrm i l_4.
	\]
	For both systems put $F=F_{45}$ and $H=H_{S_4,F(S_3)}$, so $F(w)=-\bar w$.
	
	Here $l_1=l_2=1$, $l_5=t$ and $l_3=1-2t$, with $0<t<1/2$. Substituting in~\eqref{eq:rigid-closure} gives
	\[
	2s^2+2(1-t)s-1-t=0,\qquad s=\frac{t-1+\sqrt{t^2+3}}2,\qquad
	l_4=-2c(t+s).
	\]
	The first period $\widehat{\mathbf U}=H(S_2)-S_1$ gives
	\[
	|\widehat{\mathbf U}|^2=|S_4-S_1-S_2-\overline{S_3}|^2
	=\frac{2(1-s)(8s^2+8s-1)^2}{(1+2s)^2},\qquad
	X=0,\quad Y=\frac{8sc(1+s)}{1-8s-8s^2}.
	\]
	
	\modfamily{3-2-6}{5_{3+2}^{6}}{5\unichar{8323}\unichar{8330}\unichar{8322}\unichar{8310}}
	Take $l_2=1$, $l_1=t$, $l_3=1-t$ and $l_5=1/2$, with $0<t<1$. By~\eqref{eq:rigid-closure},
	\[
	2ts^2+(2-t)s-t-\tfrac12=0,\qquad s=\frac{1+2t}{\sqrt{4+9t^2}+2-t},
	\qquad l_4=-tc(1+2s).
	\]
	In each system the quadratic increases strictly from a negative to a positive value on $[0,1]$. Thus the displayed root is unique in $(0,1)$, $l_4>0$, and all angles in~\eqref{eq:shape-common-angles} are convex throughout the indicated range of $t$. Here $(HF)(S_2)=S_4+\overline{S_2-S_3}$, so the displacement $\widehat{\mathbf U}=(HF)(S_2)-F(S_1)$ gives
	\[
	|\widehat{\mathbf U}|^2=|S_1+\overline{S_2}-\overline{S_3}+S_4|^2
	=\frac{(1+2s)^2}{2(1-s)},\qquad
	X=0,\quad Y=-\frac{2s(1+s)(5-8s^2)}{c(1+2s)^2}.
	\]
	In both cases $Y^2$ is a nonconstant rational function of $s$. Each quadratic is linear in $t$ for fixed $s\in(0,1)$. Thus fixing $Y$ leaves finitely many pairs $(s,t)$ and reduces the dimension from $1$ to $0$.
	
	To find the two ranges, put
	\begin{equation}\label{eq:lambda-zero}
		a=\frac{\sqrt3-1}{2},\qquad b=\frac{\sqrt{13}-1}{4},\qquad
		\lambda_0=\sqrt{\frac{2\sqrt{13}-5}{3}}\approx0.858506.
	\end{equation}
	In both quadratics the left side increases with $s$ and decreases with $t$ for $0<s<1$. Evaluating at the endpoints of the two $t$-intervals gives $a<s<b$ for $5_{3+2}^{5}$ and $1/4<s<b$ for $5_{3+2}^{6}$. In the first case
	\[
	Y=\sqrt{1-s^2}\left(1+\frac{1}{8s(1+s)-1}\right)
	\]
	decreases strictly from $\sqrt{8\sqrt3}/3$ to $\lambda_0$. In the second case write
	\[
	G(s)=\frac{2s(1+s)(5-8s^2)}{(1+2s)^2\sqrt{1-s^2}},\qquad
	p(s)=16s^5+8s^4-14s^3-19s^2-5s+5.
	\]
	Then $Y=G(s)$ and $G'(s)$ has the sign of $p(s)$. By Descartes' rule of signs, $p$ has at most two positive roots. Since $p(1/4)>0$, $p(1/2)<0$, $p(1)<0$ and $p(s)\to\infty$ as $s\to\infty$, it has exactly one root $\sigma$ in $(1/4,1/2)$ and one above $1$. Since $G(1/4)=\sqrt{5/3}>G(b)=\lambda_0$, the exact range is $(\lambda_0,\lambda_{\max}]$, where
	\begin{equation}\label{eq:lambda-max}
		\lambda_{\max}=G(\sigma)=\frac{2\sigma(1+\sigma)(5-8\sigma^2)}{(1+2\sigma)^2\sqrt{1-\sigma^2}}\approx1.407565.
	\end{equation}
	
	\modfamily{3-2-7}{5_{3+2}^{7}}{5\unichar{8323}\unichar{8330}\unichar{8322}\unichar{8311}}
	Take $l_5=1$, $l_2=2$, $l_3=l_4=t$ and $\theta=\alpha_4$. Then
	\[
	(\alpha_1,\ldots,\alpha_5)
	=(\pi/2,\ \pi/2-\theta,\ 2\pi-2\theta,\ \theta,\ 2\theta),
	\qquad 0<\theta<\pi/2.
	\]
	The closure equation $l_1+2\mathrm i z+\mathrm i t(z^2-z^3)-\mathrm i=0$ has components
	\[
	2t\sin(\theta/2)\sin(5\theta/2)=1-2c,\qquad
	l_1=2s-2t\sin(\theta/2)\cos(5\theta/2).
	\]
	The two sides of the first equation have the same sign for $t>0$ precisely when $\pi/3<\theta<2\pi/5$. There $\cos(5\theta/2)<0$, so $l_1>0$. Since the reflex vertex is $S_3=l_1+2\mathrm i z$ and $S_5=\mathrm i$, the determinant in~\eqref{eq:shape-fan} is $\operatorname{Re} S_3=-2t\sin(\theta/2)\cos(5\theta/2)>0$. At the lower endpoint $t=0$, and $t\to\infty$ at the upper endpoint.
	
	For $\Phi(w)=S_4+\bar z(w-S_4)$, substitution of $S_4=\mathrm i-\mathrm i t z^2$ gives
	\[
	\widehat{\mathbf U}=S_2-(F\Phi)(S_5)
	=2\mathrm i\bar z-2ts\bar z^2
	=\frac{2c\,e^{\mathrm i\theta/2}}{\sin(5\theta/2)}.
	\]
	Thus $|\widehat{\mathbf U}|=2c/\sin(5\theta/2)$. By~\eqref{eq:rect-ratio}, $X=0$ and $Y=(1+2c-\cos 5\theta)/\sin 2\theta$ with $\theta=\alpha_4$, the same function as in \hyperref[sys:shape-3-2-3]{$5_{3+2}^{3}$} on the adjacent interval.
	
	For both $5_{3+2}^{3}$ and $5_{3+2}^{7}$, put $y=\sec\theta-1$. The two intervals become $(0,1)$ and $(1,\sqrt5)$, respectively. Differentiation gives
	\[
	\frac{dY}{dy}=
	\frac{y^{3/2}}{2(1+y)^4\sqrt{y+2}}
	\left(y^3+5y^2+9y-30-\frac{73}{y}+\frac{9}{y^2}-\frac{1}{y^3}\right).
	\]
	The expression in parentheses increases strictly for $y>0$, since $73y^2-18y+3>0$. At $y=\sqrt5$ it equals $-16(5+\sqrt5)/25$. Thus $Y$ decreases strictly on both intervals. Its limits at $\theta=0,\pi/3,2\pi/5$ are $\infty,\sqrt3,\csc(2\pi/5)$, respectively. The two loci are respectively an open ray and an open segment on the imaginary axis.
	
	\modfamily{3-2-8}{5_{3+2}^{8}}{5\unichar{8323}\unichar{8330}\unichar{8322}\unichar{8312}}
	Take $l_1=2$, $l_2=l_3=1$ and $\theta=\alpha_1=\alpha_4\in(0,\pi)$. Since $\alpha_2=2\pi-2\theta$ and $\alpha_3=\alpha_5=\pi/2$, setting $S_1=0$ and $S_5=l_5$ gives
	\[
	S_2=2(c-\mathrm i s),\quad S_3=c-3\mathrm i s,\quad
	S_4=c+s-\mathrm i(c+3s),\quad S_5=c+s.
	\]
	The lengths $l_4=c+3s$ and $l_5=c+s$ are both positive precisely for $0<\theta<3\pi/4$. The pentagon is convex for $\pi/2<\theta<3\pi/4$. At $\theta=\pi/2$ we have $\alpha_2=\pi$. For $0<\theta<\pi/2$ only $S_2$ is reflex, and~\eqref{eq:shape-fan} becomes $D_{245}=(s-c)(c+3s)>0$. Thus the concave range is $\pi/4<\theta<\pi/2$.
	
	Reflection in $S_4S_5$ gives $F(z)=2S_5-\bar z$. Put $A(z)=S_2-z$ and $R(z)=S_3+\mathrm i(z-S_3)$. Corresponding vertices in {Figure~\ref{fig:tilings}} give
	\[
	\begin{aligned}
		\widehat{\mathbf U}&=F(S_2)-S_1=2S_5-\overline{S_2}=2s(1-\mathrm i),\\
		\widehat{\mathbf V}&=(FAF)(S_3)-(RA)(S_3)-\widehat{\mathbf U}
		=2S_5-2(1-\mathrm i)S_3-\mathrm i S_2=6s(1+\mathrm i).
	\end{aligned}
	\]
	Now $\det(\widehat{\mathbf U},\widehat{\mathbf V})=24s^2=8A_T$ and $\tau=3\mathrm i$. The period locus is the point $(X,Y)=(0,3)$. Thus $\alpha_1$ remains free and the dimension is $1$.
	
	\modfamily{3-2-9}{5_{3+2}^{9}}{5\unichar{8323}\unichar{8330}\unichar{8322}\unichar{8313}}
	Take $l_2=1$, $l_3=l_4=t$, $l_5=1-2t$ and $\theta=\alpha_2$. Then
	\[
	(\alpha_1,\ldots,\alpha_5)
	=(\pi/2-\theta,\ \theta,\ 2\pi-2\theta,\ \pi/2,\ 2\theta),
	\qquad 0<\theta<\pi/2.
	\]
	From $S_3=l_1-\bar z$ and $S_5=S_3+t(1+\mathrm i)z =\mathrm i(1-2t)\bar z$ we obtain
	\[
	\tan\theta=\frac{1-3t}{1+t},\qquad
	l_1=(1-t)(c+s)=\frac{\sqrt2(1-t)^2}{\sqrt{1-2t+5t^2}}.
	\]
	The first equation gives a unique $\theta\in(0,\pi/4)$ for $0<t<1/3$, the full range compatible with positive angles and lengths. The reflex vertex is $S_3$, so~\eqref{eq:shape-fan} requires
	\[
	\det(S_5-S_3,S_1-S_3)=\sqrt2\,t(1-2t)\sin(2\theta-\pi/4)>0.
	\]
	Since $\tan\theta$ decreases with $t$, the exact range is $\pi/8<\theta<\pi/4$, or $0<t<3-2\sqrt2$. At $\theta=\pi/8$, $S_5-S_3$ points along $S_5$ and $0<\sqrt2\,t<1-2t$, so $S_3$ lies inside $S_1S_5$. The quarter-turn $\Phi(w)=S_5-\mathrm i(w-S_3)$ gives
	\[
	\widehat{\mathbf U}=(F\Phi F)(S_5)-S_3
	=(1+\mathrm i)\bigl[2t(c-s)-l_1\bigr]
	=-\frac{4(1+\mathrm i)\sin 2\theta}{3c+s}.
	\]
	Hence
	\[
	|\widehat{\mathbf U}|=\frac{4\sqrt2\sin 2\theta}{3c+s},\qquad
	X=0,\quad Y=\frac34+\frac{1}{4\sin 2\theta}=\frac{1-2t-t^2}{1-2t-3t^2}.
	\]
	Since $\pi/8<\theta<\pi/4$, the exact range is $1<Y<(3+\sqrt2)/4$. For $j=4,5,6,9$ the loci are segments on the imaginary axis. Only the segment for $j=6$ contains its upper endpoint.
	
	In \hyperref[sys:shape-3-2-3]{$5_{3+2}^{3}$}, \hyperref[sys:shape-3-2-4]{$5_{3+2}^{4}$}, \hyperref[sys:shape-3-2-7]{$5_{3+2}^{7}$} and \hyperref[sys:shape-3-2-9]{$5_{3+2}^{9}$}, $Y$ is a nonconstant rational function of $\tan(\theta/2)$. Each attainable $Y$ therefore leaves only finitely many shapes, and the dimension drops from $1$ to $0$.
	
	\modfamily{3-2-10}{5_{3+2}^{10}}{5\unichar{8323}\unichar{8330}\unichar{8322}\unichar{185}\unichar{8304}}
	Set $l_4=1$, $l_3=t$ and $l_5=1-t$, where $0<t<1$. Put $z=e^{\mathrm i\pi/3}$ and take $S_2=0$ and $S_4-S_3=t$. Since $\alpha_2=\alpha_4=\alpha_5=2\pi/3$, we have
	\[
	S_1=z^2S_3,\qquad S_1-S_3=t+z+(1-t)z^2.
	\]
	Eliminating $S_1$ gives
	\[
	S_3=\bar z-t,\qquad S_4=\bar z,\qquad S_5=1,\qquad
	l_1=l_2=\sqrt{1-t+t^2}.
	\]
	The ray $S_3S_2$ has direction $t-\bar z$, so $\alpha_3=\arg_{(0,2\pi)}(t-\bar z)$ and $\alpha_1=\pi-\alpha_3$. As $0<t<1$, the argument lies in $(\pi/3,2\pi/3)$. All five angles are convex, and every such $t$ is admissible. Successive rotations about $S_2$ through $2\pi/3$ give three copies forming a regular hexagon. The vectors joining the midpoints of opposite sides give
	\[
	\widehat{\mathbf U}=(z^4-z^2)S_4=-(1+z),\qquad
	\widehat{\mathbf V}=z^2\widehat{\mathbf U}.
	\]
	Thus $\tau=e^{2\pi\mathrm i/3}$ is independent of $t$, and the dimension remains~$1$. The period locus is the point $(X,Y)=(-1/2,\sqrt3/2)$.
	
	\subsection{\texorpdfstring{The rigid families $5_{3+3}$ and $5_{4+3}$}{The rigid families 5(3+3) and 5(4+3)}}\label{sec:mod-rigid}
	
	Each of these two systems determines a single shape up to similarity. Crans and Whitney~\cite{crans-whitney} showed that, among the fifteen convex types, only Types~14 and~15 admit no representative with integer side lengths.
	
	\modfamily{3-3}{5_{3+3}}{5\unichar{8323}\unichar{8330}\unichar{8323}}
	Put $\theta=\alpha_4$, $S_5=0$ and $S_1=l_5$ as in \hyperref[sys:shape-3-2-5]{$5_{3+2}^{5}$}. The angles satisfy~\eqref{eq:shape-common-angles}. Substituting $l_1=l_2=2$ and $l_3=l_5=1$ in~\eqref{eq:rigid-closure} gives
	\[
	4s^2+3s-3=0,\qquad s=\frac{\sqrt{57}-3}{8},\qquad l_4=-(1+4s)c.
	\]
	The displayed root is the unique positive one and lies in $(0,1)$. Thus $\theta=\pi-\arcsin s$ and $l_4>0$, giving one convex shape. To read off its periods, put $S_2=1+2e^{-2\mathrm i\theta}$, $S_4=\mathrm i l_4$ and $S_3=S_4-\mathrm i e^{\mathrm i\theta}$. Define
	\[
	F(w)=-\bar w,\quad H(w)=F(S_3+S_4)-w,\quad
	G(w)=S_3+(S_4-S_3)(w-1),\quad J(w)=S_4-w.
	\]
	The identity, $F,HF,H,G,GJ$ give six copies. Their period differences are $P=S_1-H(S_2)$ and $Q=S_1-GJ(S_2)$. For the reflected pattern in {Figure~\ref{fig:tilings}} we take $\widehat{\mathbf U}=F(P)$ and $\widehat{\mathbf V}=F(Q-2P)$.
	
	Using $4s^2+3s=3$ and $c=-\sqrt{1-s^2}$, we obtain
	\[
	P=1+4s+\mathrm i c(3+4s),\qquad
	Q=-\frac{s+3}{2}+3\mathrm i c(1+2s).
	\]
	As $|P|^2=25+8s$, the constant period ratio is
	\begin{equation}\label{eq:tau-star}
		\tau_*=\overline{Q/P}-2
		=-\frac{79+9s+6\mathrm i c(9+2s)}{2(25+8s)}
		\approx -1.423333+0.846533\,\mathrm i.
	\end{equation}
	
	Writing $\tau_*=X_*+\mathrm i Y_*$, we obtain
	$X_*=-(79+9s)/[2(25+8s)]$ and $Y_*=-3c(9+2s)/(25+8s)$.
	Thus $5_{3+3}$ has dimension zero both before and after fixing the fundamental domain.
	
	\modfamily{4-3}{5_{4+3}}{5\unichar{8324}\unichar{8330}\unichar{8323}}
	From $2\alpha_2+\alpha_5=2\pi$ and $\alpha_5=\pi/2$, we get $\alpha_2=3\pi/4$. Substituting $\alpha_1=\pi-\alpha_4/2$ and $\alpha_3=2\pi-2\alpha_4$ into the angle sum gives
	\[
	(\alpha_1,\ldots,\alpha_5)=(7\pi/12,\ 3\pi/4,\ \pi/3,\ 5\pi/6,\ \pi/2).
	\]
	Use $l_2=l_4=l_5=1$ and $l_3=2$. With side~1 directed horizontally to the right, sides~2--5 have directions $\pi/4,11\pi/12,13\pi/12$ and $19\pi/12$, respectively. The unit vectors in the first and last of these directions sum to $e^{-\mathrm i\pi/12}$, so closure gives
	\[
	l_1=e^{-\mathrm i\pi/12}+e^{\mathrm i\pi/12}
	=2\cos(\pi/12)=\sqrt{2+\sqrt3}.
	\]
	This determines a unique convex shape. Put $a=1+\sqrt3$, $S_5=0$, $S_1=1$ and $S_4=\mathrm i$. Then $S_2=3/2+\mathrm i(1+\sqrt3/2)$ and $S_3=1+\mathrm i a$. The two six-tile strips are interchanged by $H(w)=S_2+S_3-w$. Matching the ends of a strip gives the glide reflection $G(w)=-\bar w-(1+3\sqrt3)/2-\mathrm i a/2$. We take the translation vectors of $G^2$ and $(HG)^2$ as our ordered basis. This gives
	\[
	\widehat{\mathbf U}=-\mathrm i a,\qquad
	\widehat{\mathbf V}=6+3\sqrt3,\qquad
	\tau=\frac{\widehat{\mathbf V}}{\widehat{\mathbf U}}=\tfrac32\mathrm i a.
	\]
	The two periods are perpendicular, so the fundamental domain shown in Figure~\ref{fig:tilings} is a rectangle. Its period locus is the point $(X,Y)=(0,\tfrac32(1+\sqrt3))$. Since $\det(\widehat{\mathbf U},\widehat{\mathbf V})=a(6+3\sqrt3)=12A_T$, we have $N=12$. The dimension is zero both before and after fixing the fundamental domain.
	
	\subsection{Vertex loci for the twenty-five families}\label{app:vertex-loci}
	
	Section~\ref{sec:mod-loci} gives common coordinates for all families. Here we choose a frame for each family in which the locus of an individual vertex has a simple description. The same parameters determine all five vertices simultaneously.
	
	\paragraph{The two families of dimensions five and four.}
	For ${5_{1+0}}$ take $S_1=0$ and $W=S_5$. For $5_{1+1}$ take $S_3=0$ and $W=S_1$. In both cases $\widehat{\mathbf U}=1$ and $W=u+v\tau$. For fixed $t\ne0$ and $\tau$, the exact regions of $W$ are
	\[
	\begin{aligned}
		{5_{1+0}}\quad&
		\bigl(0,\,1+(1+t)W-\tau,\,1,\,1+tW,\,W\bigr)\in\mathcal A,\\
		5_{1+1}\quad&
		\bigl(W,\,-t(1+W),\,0,\,u+\tfrac12+(\tfrac12-tv)\tau,\,
		-\tfrac12+[\tfrac12+(1-t)v]\tau\bigr)\in\mathcal A .
	\end{aligned}
	\]
	In the first line $\tau\in\mathbb H$, and in the second $X=0$ and $Y>0$. In the real basis $1,\tau$ all five coordinate pairs depend only on $t,u,v$. The real linear map sending $1,\mathrm i$ to $1,\tau$ multiplies every determinant by $Y>0$. Thus one can use $\tau=\mathrm i$ to find the admissible triples in either family and then send $u+\mathrm i v$ to $u+v\tau$.
	
	Each nonzero $t$ occurs in both systems. For example, in the first take $v=1/(2+2|t|)$ and set $u=-v/2$ for $t>0$ and $u=v$ for $t<0$. In the second take $(u,v)=(-1/2,1/(4t))$ for $t\ne1$ and $(-3/4,1/8)$ for $t=1$. Substitution verifies the strict inequalities defining $\mathcal A$. Thus the first parameter space is the product of $\mathbb H$ with its open set of admissible triples $(t,u,v)$. In the second the factor $\mathbb H$ is replaced by $(0,\infty)$ and the triples satisfy the second condition above.
	
	For fixed $t$, each vertex is a real affine function of $u,v$. In the first family $S_4$ and $S_5$ range over open planar sets. So does $S_2$ unless $t=-1$, when $S_2=1-\tau$. In the second, $S_1,S_2,S_4$ range over open planar sets, whereas $S_5$ lies on $\operatorname{Re} S_5=-1/2$ and is fixed at $(\tau-1)/2$ when $t=1$. Allowing all nonzero $t$ gives the full loci for the prescribed period ratio.
	
	\paragraph{The five two-dimensional families.}
	In these families the period ratio is constant, and a single complex vertex coordinate $W$ determines the shape. The following choices of $W$ and the constants $\beta=(\pi-\alpha_4)/2$ or $a=e^{\mathrm i\alpha_3}$ give two descriptions of the parameter regions.
	\[
	\begin{array}{c|ccccc}
		\text{Family} & 5_{2+2}^{1} & 5_{2+2}^{2} & 5_{2+2}^{3} & 5_{2+2}^{4} & 5_{2+2}^{5}\\ \hline
		W & S_5 & S_1 & S_5 & S_5 & S_1\\
		\text{Constant} & \beta=\pi/4 & a=\mathrm i & \beta=\pi/6 & \beta=\pi/3 & a=e^{\mathrm i\pi/3}
	\end{array}
	\]
	For $W=S_5$ we use the frame of~\eqref{eq:square-rhombus-coordinates}. The vertex $W=te^{\mathrm i\theta}$ fills the region
	\[
	0<\arg W<2\beta,\qquad \arg W\ne\beta,\qquad
	|W|^2\sin\beta<
	\max\{\operatorname{Im} W,\operatorname{Im}(e^{2\mathrm i\beta}\bar W)\}.
	\]
	This is~\eqref{eq:square-rhombus-range} multiplied by $t\sin\beta$. The other moving vertex is $S_3=2\cos\beta-e^{-2\mathrm i\beta}W$.
	
	For $W=S_1$ put $S_2=0$, $S_3=1$ and $p=1-\bar a$. Then $S_4=p$ and $S_1-S_5=a(S_5-S_4)$. Thus the exact region is
	\[
	\left\{W\in\mathbb C:
	\left(W,0,1,p,p+\frac{W-p}{1+a}\right)\in\mathcal A\right\}.
	\]
	Indeed, the formula gives $l_2=l_3=1$, $l_4=l_5$ and $\alpha_5=\pi-\alpha_3$. In the square case the free parameters are $t=|S_5-p|$ and $\theta=\arg_{(0,2\pi)}(-\mathrm i/(S_5-p))$. In the rhombic case they are $t=|W|$ and $\theta=\arg_{(0,2\pi)}W$.
	
	The boundary tests can also be written directly in $W=x+\mathrm i y$. Put $b=\tan(\alpha_3/2)$, $c_3=\cos\alpha_3$ and $s_3=\sin\alpha_3$. Since $S_5=(1-\mathrm i b)W/2+\mathrm i b$, the three variable turn determinants are
	\[
	C_1=\tfrac b2(x^2+y^2-2x),\qquad C_2=y,\qquad
	C_4=\tfrac b2(2-x-y/b).
	\]
	The other two are positive for $W\ne p$. In both families $\alpha_3+\alpha_5=\pi$. Thus for a simple counterclockwise pentagon in either family, $\alpha_1+\alpha_2+\alpha_4=2\pi$, so at most one of these three turns is negative. Retain $W\ne p$ when all three turns are positive, or when exactly one is negative, the others are positive and the corresponding inequality below holds.
	\[
	\begin{array}{c|ccc}
		\text{Negative turn}& C_1 & C_2 & C_4\\ \hline
		\text{Additional condition}& s_3(1-x)-c_3y>0& 1-c_3-x>0& by-x>0
	\end{array}
	\]
	Conversely, in either sign pattern the two fixed exterior turns sum to $\pi$ and the total turn lies strictly between $0$ and $4\pi$. It is therefore $2\pi$. In the all-positive case the chain is convex. In the remaining cases the three inequalities are $D_{134}>0$, $D_{245}>0$ and $D_{412}>0$, respectively, so \eqref{eq:shape-fan} gives simplicity.
	
	\paragraph{The sixteen one-dimensional families.}
	We give the loci before fixing $\tau$. For $5_{3+2}^{8}$ and $5_{3+2}^{10}$ the dimension remains one at fixed $\tau$, whereas in the other fourteen families fixing $\tau$ leaves isolated shapes. We use two conventions. If $l_k=l_{k+1}$, the frame $S_k=0$, $S_{k+1}=1$ gives the circular locus
	\[
	S_{k+2}=1-e^{-\mathrm i\phi},\qquad \phi=\alpha_{k+1},\qquad (x-1)^2+y^2=1.
	\]
	For a straight segment on the real axis we place the initial vertex of the indicated side at $0$ and direct the side along the positive real axis.
	
	\smallskip\noindent\textit{The six families $5_{2+3}^{j}$.}
	The ranges in Appendix~\ref{sec:mod-23} give the following loci. For $j=3$ take $l_1$ as unit and set $t=l_4/l_3$. For $j=5$ take $S_1=0$ and $S_2=1$.
	\[
	\begin{array}{@{}ccll@{}}
		\text{Family}&\text{Vertex}&\text{Coordinate}&\text{Parameter range}\\ \hline
		5_{2+3}^{1}&S_3&1-e^{-\mathrm i\alpha_2}&
		\alpha_2\in(0,\arccos((1-\sqrt{17})/4))\setminus\{\pi/6,\pi/2\}\\
		5_{2+3}^{2}&S_4&1-e^{-\mathrm i\alpha_3}&
		\alpha_3=2\pi-2\alpha_1\in(\pi/2,4\pi/3)\setminus\{\pi\}\\
		5_{2+3}^{3}&S_5&l_4/l_1=t/(1+t)&t>0,\quad t^3+5t^2-t-1>0\\
		5_{2+3}^{4}&S_1&1-e^{-\mathrm i\alpha_5}&
		\alpha_5\in(2\pi/3,\pi)\setminus\{\arccos((1-\sqrt5)/2)\}\\
		5_{2+3}^{5}&S_5&e^{\mathrm i\alpha_1}&\alpha_1\in(0,\pi/3)\\
		5_{2+3}^{6}&S_3&1-e^{-\mathrm i\alpha_2}&\alpha_2\in(\pi/3,\pi)\setminus\{\pi/2\}
	\end{array}
	\]
	For $j=3$ the side is $S_4S_5$ and $y=0$. For $j=5$ the circle is $x^2+y^2=1$. The rectangle in Figure~\ref{fig:tilings} gives the point $(\cos(2\pi/15),\sin(2\pi/15))$. For a square the point is $(\sqrt3/2,1/2)$.
	
	\smallskip\noindent\textit{The ten families $5_{3+2}^{j}$.}
	For $5_{3+2}^{1}$ place $S_1S_2$ on the real axis with $l_3$ as unit. Setting $t=l_1/l_5$ gives $S_2=x=l_1/l_3=t/(1+t)$ for $t>1+3/\sqrt2$.
	
	For ${5_{3+2}^{2}}$, take $S_4=0$ and $S_5=1$. With $0<t=l_1/l_4<1$ and $q=\tan(\alpha_4/2)=(1+t)/(2-t)$, we have
	\[
	S_3=(1-t)e^{\mathrm i\alpha_4},\qquad
	x=(1-t)\frac{1-q^2}{1+q^2},\qquad y=(1-t)\frac{2q}{1+q^2}.
	\]
	
	For $5_{3+2}^{3}$ and $5_{3+2}^{4}$ the point $S_1=1-e^{-\mathrm i\alpha_5}$ traces the arcs given by $0<\alpha_5<\pi/3$ and $\pi/5<\alpha_5<\pi/3$, respectively.
	
	For ${5_{3+2}^{5}}$ and ${5_{3+2}^{6}}$, take $S_5=0$ and $S_1=l_5$. Put $\theta=\alpha_4\in(\pi/2,\pi)$. From $S_2=l_5+l_1e^{-2\mathrm i\theta}$ and~\eqref{eq:rigid-closure} we obtain
	\[
	x=l_5+l_1(1-2s^2),\qquad y=-2l_1sc,\qquad
	(l_1,l_5)=
	\begin{cases}
		(1,\frac{2s^2+2s-1}{1+2s}), & {5_{3+2}^{5}},\\
		(\frac{4s-1}{2(1+s-2s^2)},\frac12), & {5_{3+2}^{6}}.
	\end{cases}
	\]
	With $l_1=1$ in the first system and $l_2=1$ in the second, the respective ranges are
	\[
	\frac{\sqrt3-1}{2}<s<\frac{\sqrt{13}-1}{4},\qquad
	\frac14<s<\frac{\sqrt{13}-1}{4}.
	\]
	Putting $q=\tan(\alpha_4/2)$ gives $s=2q/(1+q^2)$ and $c=(1-q^2)/(1+q^2)$, so both curves are rationally parametrised.
	
	For $5_{3+2}^{7}$ we have $S_5=1-e^{-\mathrm i\alpha_4}$ with $\pi/3<\alpha_4<2\pi/5$.
	
	For $5_{3+2}^{8}$ take $S_1=0$ and put $\theta=\alpha_1$. Dividing $S_2$ by the first period $2s(1-\mathrm i)$ gives
	\[
	x+\mathrm i y=\frac{c-\mathrm i s}{s(1-\mathrm i)}
	=\frac{1+\cot\alpha_1}{2}+\mathrm i\,\frac{\cot\alpha_1-1}{2}.
	\]
	Eliminating $\cot\alpha_1$ gives
	\begin{equation}\label{eq:locus-rectangle}
		y=x-1,\qquad 0<x<1,\quad x\ne\tfrac12.
	\end{equation}
	The vertex coordinates are affine functions of $\cot\alpha_1=2x-1$, so each moving vertex traces part of a line.
	
	For $5_{3+2}^{9}$ place $S_3S_4$ on the real axis with $l_2$ as unit. Then $S_4=x=l_3/l_2=t$ with $0<t<3-2\sqrt2$.
	
	For $5_{3+2}^{10}$ take $S_2=0$. Dividing $S_3=\bar z-t$ by the first period, with $t=l_3/l_4$, gives
	\[
	x+\mathrm i y=\frac{\bar z-t}{-(1+z)}
	=\frac{t}{2}+\mathrm i\,\frac{2-t}{2\sqrt3},\qquad z=e^{\mathrm i\pi/3}.
	\]
	Eliminating $t$ gives
	\begin{equation}\label{eq:locus-rhombus}
		x+\sqrt3\,y=1,\qquad 0<x<\tfrac12.
	\end{equation}
	The vertex coordinates are affine functions of $l_3/l_4=2x$, so each moving vertex again traces part of a line.
	
	\paragraph{The two rigid families.}
	With $S_2=0$ and $S_3=1$, we have $S_1=(l_1/l_2)e^{\mathrm i\alpha_2}$. The two loci are given by
	\[
	\begin{array}{lll}
		5_{3+3} & S_1=-s+\mathrm i\sqrt{1-s^2},
		& s=(\sqrt{57}-3)/8,\\[2pt]
		{5_{4+3}} & S_1=(1+\sqrt3)(-1+\mathrm i)/2 .
	\end{array}
	\]
	The remaining vertices follow from the reconstructions in Appendix~\ref{sec:mod-rigid}.
	
	\section{Details of the proof of Theorem~\ref{thm:tiling-counts}}\label{app:uniqueness}
	
	We follow Section~\ref{sec:tiling-counts} and give the AADs in the order of Table~\ref{tab:systems}. For uniqueness we start with an arbitrary tiling by a generic $P$. We use~\eqref{eq:vertex-balance} when needed to find a starting vertex. Zero frequency alone does not exclude a vertex. In the uniqueness proofs, $T_1,\ldots,T_N$ form one period, and $T'_i,T''_i$ denote their translates in two independent directions. If the same initial AAD applies to a half-turn image of $T_1$ in this period, repeating the argument from that tile gives the translates in the opposite directions. In the other five cases we first construct a periodic tiling and then apply Lemma~\ref{lem:independent-choices}.
	
	\subsection{Uniqueness in \texorpdfstring{$5_{1+0}$ with $\alpha_4+\alpha_5=2\pi$}{5(1+0), second branch}}\label{app:count-10}
	
	As in Section~\ref{sec:count-strip}, $\alpha_1,\alpha_3,\alpha_4$ vary independently and $l_1,\ldots,l_5$ are generically linearly independent over $\mathbb Q$. Take $l_3>l_5$. Since $\alpha_1+\alpha_2+\alpha_3=\pi$, generically
	\[
	\mathrm{AVC}=\{\,(0,0,0,1,1),\ (2,2,2,0,0)\,\}.
	\]
	Both ends of $l_4$ are full vertices $\alpha_4\alpha_5$. The opposite chain consists of whole sides, so independence forces another $l_4$ with endpoints interchanged. This pairs each tile with its half-turn about the midpoint of $l_4$. Since $l_3>l_5$, the corner $\alpha_1$ of each tile lies in the interior of $l_3$ of its partner. This excludes the full vertex $\alpha_1^2\alpha_2^2\alpha_3^2$. Thus the full vertex $\alpha_4\alpha_5$ and the half vertex $\alpha_1\alpha_2\alpha_3$ each have frequency one by~\eqref{eq:vertex-balance}.
	
	Every half vertex therefore lies in the interior of $l_3$, so $l_1$ and $l_2$ are uncut. At $\alpha_1$, $l_5$ is outer. If $l_3$ at $\alpha_3$ were internal, the opposite chain would consist of whole sides up to the full vertex at $\alpha_4$ and would include $l_5$ of the partner, contrary to independence. Hence $l_3$ is outer, $\alpha_2$ is the middle corner and $l_1$ and $l_2$ each match in reverse.
	
\begin{figure}[htbp]
		\centering
		\begin{tikzpicture}[x=8.55pt,y=8.55pt,line width=.39pt,line join=round,line cap=round,every node/.style={inner sep=0pt,outer sep=0pt}]
			\def\lowerpent{(5.43,1.91)--(2.38,5.28)--(0.00,0.00)--(5.00,0.00)--(3.31,1.91)--cycle}
			\def\upperpent{(2.88,0.00)--(5.93,-3.37)--(8.31,1.91)--(3.31,1.91)--(5.00,0.00)--cycle}
			\clip (-13.75,-9.8) rectangle (17.65,6.45);
			\foreach \dx/\dy in {16.29/5.73,16.79/0.45,17.29/-4.83,10.36/9.10,10.86/3.82,11.36/-1.46,11.86/-6.74,12.36/-12.02,4.93/7.19,5.43/1.91,5.93/-3.37,6.43/-8.65,6.93/-13.93,-0.50/5.28,1.00/-10.56,-6.43/8.65,-5.93/3.37,-4.93/-7.19,-4.43/-12.47,-11.86/6.74,-11.36/1.46,-10.86/-3.82,-10.36/-9.10,-9.86/-14.38,-17.29/4.83,-16.79/-0.45,-16.29/-5.73,-15.79/-11.01,-21.72/-7.64}{
				\begin{scope}[shift={(\dx,\dy)}]
					\draw \lowerpent \upperpent;
			\end{scope}}
			\foreach \dx/\dy/\tone in {0/0/22,-5.43/-1.91/14,0.50/-5.28/7}{
				\begin{scope}[shift={(\dx,\dy)}]
					\filldraw[fill=black!\tone] \lowerpent \upperpent;
			\end{scope}}
			\node at (2.08,1.34) {\scalebox{0.820}{$T_{1}$}};
			\node at (3.68,0.35) {\scalebox{0.685}{$\alpha_{4,1}$}};
			\node at (4.07,2.25) {\scalebox{0.685}{$\alpha_{1,1}$}};
			\node at (6.08,0.65) {\scalebox{0.820}{$T_{2}$}};
			\node at (5.87,-0.17) {\scalebox{0.685}{$\alpha_{5,2}$}};
			\node at (4.22,-0.34) {\scalebox{0.685}{$\alpha_{1,2}$}};
			\node at (-3.35,-0.57) {\scalebox{0.820}{$T'_{1}$}};
			\node at (0.78,-1.43) {\scalebox{0.820}{$T'_{2}$}};
			\node at (1.56,-0.48) {\scalebox{0.685}{$\alpha_{3,2'}$}};
			\node at (2.58,-3.94) {\scalebox{0.820}{$T''_{1}$}};
			\node at (3.18,-1.82) {\scalebox{0.685}{$\alpha_{2,1''}$}};
			\node at (6.71,-4.71) {\scalebox{0.820}{$T''_{2}$}};
		\end{tikzpicture}
		\caption{The pair $T_1,T_2$ and its two translates in $5_{1+0}$ with $\alpha_4+\alpha_5=2\pi$.}
		\label{fig:unique-10}
	\end{figure}
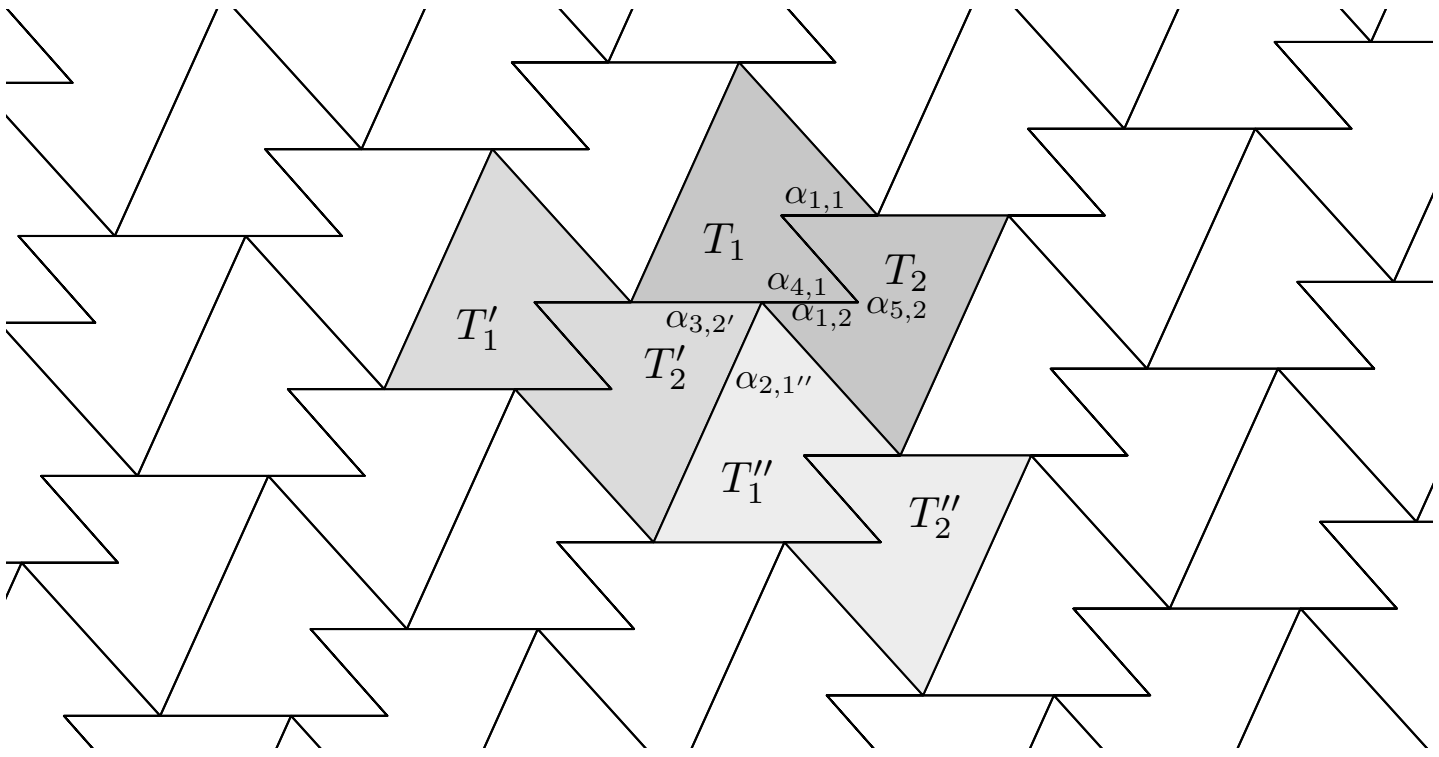

	In Figure~\ref{fig:unique-10}, take any tile $T_1$. Matching $l_{4,1}$ with $l_{4,2}$ gives
	\[
	\alpha_{4,1}\cdots=\alpha_4\alpha_5
	=\thick^{\alpha_3}\alpha_{4,1}^{\alpha_5}
	\thick^{\alpha_4}\alpha_{5,2}^{\alpha_1}\thick.
	\]
	This determines $T_2$. At $\alpha_{1,2}$ in the interior of $l_{3,1}$ we have
	\[
	\alpha_{1,2}\cdots=\alpha_1\alpha_2\alpha_3
	=\thick^{\alpha_5}\alpha_{1,2}^{\alpha_2}
	\thick^{\alpha_1}\alpha_{2,1''}^{\alpha_3}
	\thick^{\alpha_2}\alpha_{3,2'}^{\alpha_4}\thick.
	\]
	Matching $l_{1,2}$ with $l_{1,1''}$ gives $T''_1$, and matching $l_{2,1''}$ with $l_{2,2'}$ gives $T'_2$. Half-turns about the midpoints of $l_{4,1''}$ and $l_{4,2'}$ give $T''_2$ and $T'_1$, respectively. As in Appendix~\ref{sec:mod-high}, composing half-turns about side midpoints gives two independent translations. For $i=1,2$, the first takes $T_i$ to $T'_i$ and the second takes $T_i$ to $T''_i$. The same AAD at $\alpha_{1,1}$ gives the opposite translations. Repetition in both directions gives the periodic tiling in Figure~\ref{fig:tilings} with $N=2$. Hence $\#\mathcal T(P)=1$.
	
	\subsection{Uniqueness in \texorpdfstring{$5_{1+1}$}{5(1+1)}}\label{app:count-11}
	
	In the parametrisation of Appendix~\ref{sec:mod-high}, $\alpha_3$ and $\alpha_4$ are free, and varying $l_2$ alone changes $\alpha_2$. Thus $\alpha_2,\alpha_3,\alpha_4$ vary independently on either branch. The lengths $l_1,l_2,l_3,l_4$ are generically linearly independent over $\mathbb Q$. Indeed, in the scale $l_3=l_5=1$, $l_2,l_4$ are free and $l_1=|l_2+C|$ is strictly convex in $l_2$, where $C$ is independent of $l_2$ and $\operatorname{Im}C\ne0$.
	
	Since $\alpha_1+\alpha_2+\alpha_4=3\pi-(\alpha_3+\alpha_5)$, generically
	\[
	\mathrm{AVC}=
	\begin{cases}
		\{\,(1,1,0,1,0),\ (0,0,2,0,2)\,\},&\alpha_3+\alpha_5=\pi,\\
		\{\,(0,0,1,0,1),\ (2,2,0,2,0)\,\},&\alpha_3+\alpha_5=2\pi.
	\end{cases}
	\]
	First suppose $\alpha_3+\alpha_5=\pi$. At a full vertex $\alpha_3^2\alpha_5^2$, both sides of length $l_2$ would end at full vertices of type $\alpha_1\alpha_2\alpha_4$. The opposite chains would consist of whole sides, so independence would force the two sides to match. This would give two copies of $\alpha_2$ at the same vertex, a contradiction.
	
	Now suppose $\alpha_3+\alpha_5=2\pi$. At a full vertex $\alpha_1^2\alpha_2^2\alpha_4^2$, both sides of length $l_2$ would end at full vertices of type $\alpha_3\alpha_5$. Again the two sides would match, giving two copies of $\alpha_3$ at the same vertex, a contradiction.
	
	Thus the only vertex types are $\alpha_1\alpha_2\alpha_4$ and $\alpha_3\alpha_5$, each of frequency one by~\eqref{eq:vertex-balance}. The full vertex is $\alpha_1\alpha_2\alpha_4$ in the first branch and $\alpha_3\alpha_5$ in the second.
	
	At the half vertex, $l_2$ and $l_4$ end at full vertices. Neither can lie on an internal ray, since independence would force a second copy of the same side there. Hence they are the two outer sides. $l_3$ also ends at a full vertex and so matches $l_5$. In the first branch both ends of $l_1$ are full, so independence forces a match with endpoints interchanged. In the second branch the two copies of $l_1$ match along the remaining internal ray.
	
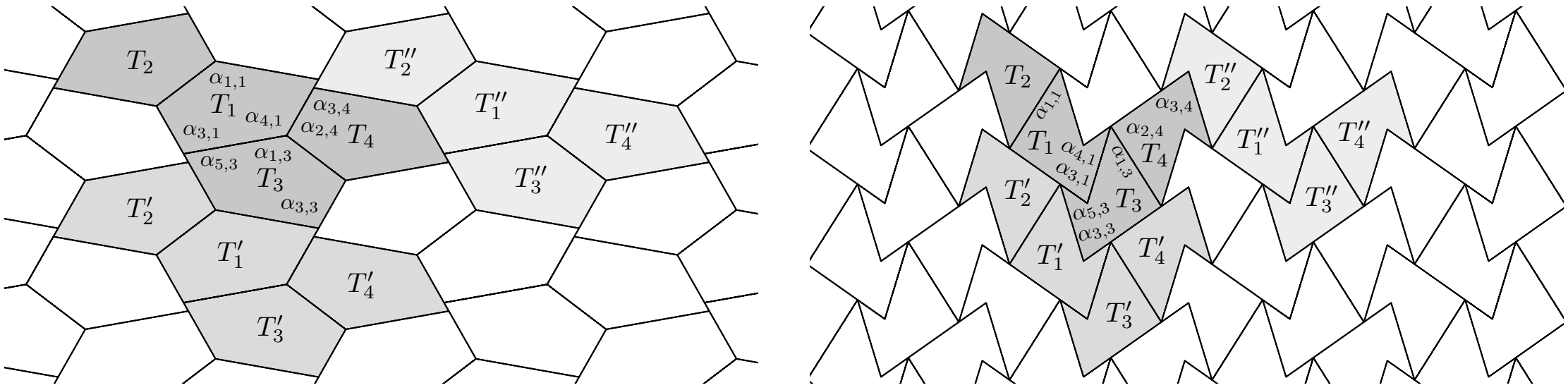
\begin{figure}[htbp]
		\centering
		\tikzset{
			patch/.style={x=1pt,y=1pt,line width=.41pt,line cap=round,
				line join=round,every node/.style={inner sep=0pt,outer sep=0pt}}
		}
		\newcommand{\drawpentpatch}[2]{
			\clip (0,0) rectangle (216,108);
			\foreach \dx/\dy/\tone in {0/0/22,0/-#2/14,#1/0/7}{
				\fill[shift={(\dx,\dy)},black!\tone] \pentpatch;
			}
			\foreach \m in {-2,...,3}{
				\foreach \n in {-3,...,2}{
					\draw[shift={({\m*#1},{\n*#2})}] \pentpatch;
				}
			}
		}
		\resizebox{!}{100.44pt}{\begin{tikzpicture}[patch]
				\def\pentpatch{
					(60.432,92.469)--(43.481,79.581)--(51.269,65.884)--(80.843,71.119)--(90.006,87.234)--cycle
					(43.481,79.581)--(60.432,92.469)--(52.643,106.166)--(23.069,100.931)--(13.907,84.816)--cycle
					(80.843,71.119)--(97.794,58.231)--(90.006,44.534)--(60.432,49.769)--(51.269,65.884)--cycle
					(97.794,58.231)--(80.843,71.119)--(88.632,84.816)--(118.206,79.581)--(127.368,63.466)--cycle
				}
				\drawpentpatch{74.725}{42.7}
				\node at (62.98,79.81) {\scalebox{0.785}{$T_{1}$}};
				\node at (64.17,86.57) {\scalebox{0.645}{$\alpha_{1,1}$}};
				\node at (56.61,71.85) {\scalebox{0.645}{$\alpha_{3,1}$}};
				\node at (74.51,75.43) {\scalebox{0.645}{$\alpha_{4,1}$}};
				\node at (38.97,92.31) {\scalebox{0.785}{$T_{2}$}};
				\node at (76.33,58.46) {\scalebox{0.785}{$T_{3}$}};
				\node at (77.13,65.22) {\scalebox{0.645}{$\alpha_{1,3}$}};
				\node at (84.69,50.50) {\scalebox{0.645}{$\alpha_{3,3}$}};
				\node at (61.61,62.84) {\scalebox{0.645}{$\alpha_{5,3}$}};
				\node at (102.33,70.96) {\scalebox{0.785}{$T_{4}$}};
				\node at (90.39,72.55) {\scalebox{0.645}{$\alpha_{2,4}$}};
				\node at (93.97,78.92) {\scalebox{0.645}{$\alpha_{3,4}$}};
				\node at (64.96,37.11) {\scalebox{0.785}{$T'_{1}$}};
				\node at (38.97,49.61) {\scalebox{0.785}{$T'_{2}$}};
				\node at (76.33,15.76) {\scalebox{0.785}{$T'_{3}$}};
				\node at (102.33,28.26) {\scalebox{0.785}{$T'_{4}$}};
				\node at (139.69,79.81) {\scalebox{0.785}{$T''_{1}$}};
				\node at (113.70,92.31) {\scalebox{0.785}{$T''_{2}$}};
				\node at (151.06,58.46) {\scalebox{0.785}{$T''_{3}$}};
				\node at (177.05,70.96) {\scalebox{0.785}{$T''_{4}$}};
		\end{tikzpicture}}\hspace{1.4em}\resizebox{!}{100.44pt}{\begin{tikzpicture}[patch]
				\def\pentpatch{
					(71.683,90.386)--(57.167,67.414)--(79.499,51.678)--(86.217,73.786)--(78.401,68.278)--cycle
					(57.167,67.414)--(71.683,90.386)--(49.351,106.122)--(42.633,84.014)--(50.449,89.522)--cycle
					(86.217,73.786)--(100.733,50.814)--(78.401,35.078)--(71.683,57.186)--(79.499,51.678)--cycle
					(100.733,50.814)--(86.217,73.786)--(108.549,89.522)--(115.267,67.414)--(107.451,72.922)--cycle
				}
				\drawpentpatch{58.1}{33.2}
				\node at (66.32,69.18) {\scalebox{0.785}{$T_{1}$}};
				\node[rotate=60] at (68.70,79.93) {\scalebox{0.587}{$\alpha_{1,1}$}};
				\node[rotate=-20] at (75.47,59.63) {\scalebox{0.645}{$\alpha_{3,1}$}};
				\node[rotate=-20] at (77.06,65.60) {\scalebox{0.645}{$\alpha_{4,1}$}};
				\node at (59.74,88.10) {\scalebox{0.785}{$T_{2}$}};
				\node at (91.58,52.58) {\scalebox{0.785}{$T_{3}$}};
				\node[rotate=-60] at (89.19,63.33) {\scalebox{0.587}{$\alpha_{1,3}$}};
				\node[rotate=20] at (82.42,43.03) {\scalebox{0.645}{$\alpha_{3,3}$}};
				\node[rotate=20] at (80.83,49.00) {\scalebox{0.645}{$\alpha_{5,3}$}};
				\node at (98.95,65.53) {\scalebox{0.785}{$T_{4}$}};
				\node at (96.16,72.30) {\scalebox{0.645}{$\alpha_{2,4}$}};
				\node at (104.52,79.46) {\scalebox{0.645}{$\alpha_{3,4}$}};
				\node at (69.10,36.38) {\scalebox{0.785}{$T'_{1}$}};
				\node at (59.74,54.90) {\scalebox{0.785}{$T'_{2}$}};
				\node at (88.79,19.78) {\scalebox{0.785}{$T'_{3}$}};
				\node at (98.15,38.30) {\scalebox{0.785}{$T'_{4}$}};
				\node at (127.20,69.58) {\scalebox{0.785}{$T''_{1}$}};
				\node at (117.84,88.10) {\scalebox{0.785}{$T''_{2}$}};
				\node at (146.89,52.98) {\scalebox{0.785}{$T''_{3}$}};
				\node at (156.25,71.50) {\scalebox{0.785}{$T''_{4}$}};
		\end{tikzpicture}}
		\caption{Three copies of a four-tile patch in $5_{1+1}$ for $\alpha_3+\alpha_5=\pi$ (left) and $2\pi$ (right).}
		\label{fig:unique-11}
	\end{figure}

	In Figure~\ref{fig:unique-11}, take any tile $T_1$. At $\alpha_{1,1}$, matching $l_{1,1}$ gives $T_2$. The matches along $l_{3,1}$ and $l_{1,3}$ then determine $T_3$ and $T_4$, respectively, by the two AADs
	\[
	\alpha_{3,1}\cdots =\alpha_3\alpha_5 =\thick^{\alpha_2}\alpha_{3,1}^{\alpha_4} \thick^{\alpha_1}\alpha_{5,3}^{\alpha_4}\thick,\qquad \cdots\alpha_{1,3}\alpha_{4,1} =\alpha_1\alpha_2\alpha_4 =\thick^{\alpha_3}\alpha_{2,4}^{\alpha_1} \thick^{\alpha_2}\alpha_{1,3}^{\alpha_5} \thick^{\alpha_3}\alpha_{4,1}^{\alpha_5}\thick.
	\]
	At $\alpha_{3,3}$, the first AAD gives a match between $l_{3,3}$ and $l_{5,1'}$. This determines $T'_1$, and matching $l_{1,1'}$ gives $T'_2$. The two AADs then give $T'_3,T'_4$. Similarly, at $\alpha_{3,4}$, $l_{3,4}$ matches $l_{5,2''}$. This determines $T''_2$, and matching $l_{1,2''}$ gives $T''_1$. Repeating from $T''_1$ gives $T''_3,T''_4$.
	
	The translations from $T_1$ to $T'_1$ and $T''_1$ are independent by Appendix~\ref{sec:mod-high}. Repetition in both directions gives the periodic tiling in Figure~\ref{fig:tilings} with $N=4$. Hence $\#\mathcal T(P)=1$ in both branches.
	
	\subsection{Square subdivisions in \texorpdfstring{$5_{2+2}^{1}$}{5(2+2), case 1}}\label{app:count-221}
	
	In~\eqref{eq:square-rhombus-coordinates}, $\alpha_4=\alpha_1+\alpha_2=\pi/2$, $\alpha_3+\alpha_5=2\pi$, $l_2=l_5=t$ and $l_3=l_4$. Varying $t$ at fixed $\alpha_1$ changes $\alpha_5$, and varying $\alpha_1$ at fixed $t$ changes $l_3$ while $l_1$ is constant. Thus generically $l_1,l_2,l_3$ are linearly independent over $\mathbb Q$ and
	\[
	\mathrm{AVC}=\{\,(0,0,1,0,1),\ (0,0,0,4,0),\ (1,1,0,3,0),\ (2,2,0,2,0),\ (3,3,0,1,0),\ (4,4,0,0,0)\,\}.
	\]
	No half vertex contains $\alpha_3$, and the only full vertex containing it is $\alpha_3\alpha_5$. Its frequency is one by~\eqref{eq:vertex-balance}. For a complete match on both rays, independence forces $l_3$ to meet $l_4$ and $l_2$ to meet $l_5$.
	
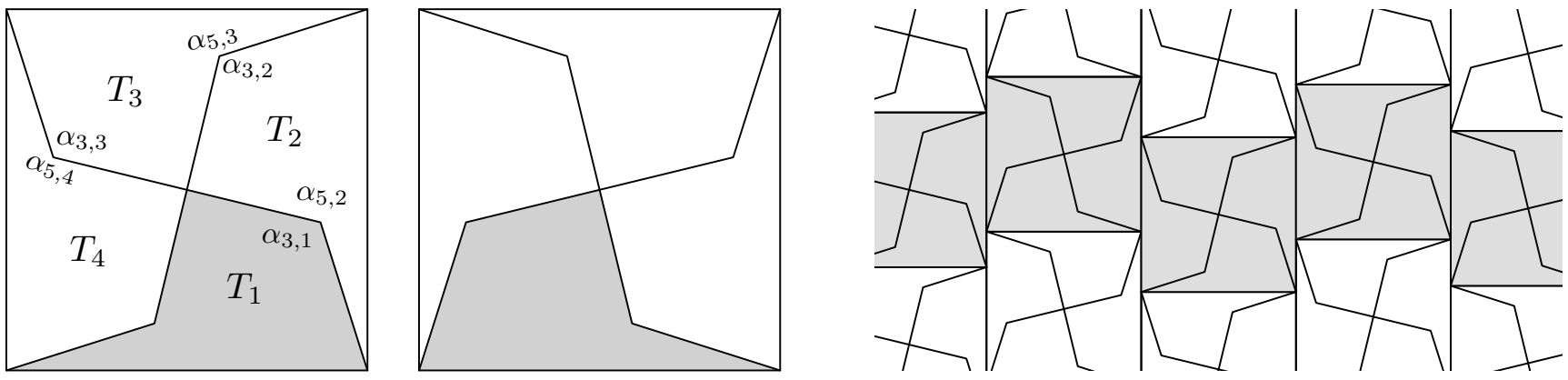
\begin{figure}[htbp]
		\centering
		\scalebox{0.89}{\begin{tikzpicture}[x=1pt,y=1pt,line width=.41pt,line join=round,line cap=round,
				every node/.style={inner sep=0pt,outer sep=0pt}]
				\def\region{
					\draw (-0.5,-0.5)--(0.5,-0.5)--(0.5,0.5)--(-0.5,0.5)--cycle;
					\foreach \ang in {0,90,180,270}{
						\begin{scope}[rotate=\ang]
							\draw (0,0)--(-0.09,-0.37)--(-0.5,-0.5);
						\end{scope}
					}
				}
				\foreach \dx/\sg in {0/1,96/-1}{
					\begin{scope}[shift={(\dx,0)},xscale=\sg,x=84pt,y=84pt]
						\fill[black!18] (-0.5,-0.5)--(0.5,-0.5)--(0.37,-0.09)--(0,0)--(-0.09,-0.37)--cycle;
						\region
					\end{scope}
				}
				\node at (13.62,-22.84) {\scalebox{0.848}{$T_{1}$}};
				\node at (23.51,-11.72) {\scalebox{0.708}{$\alpha_{3,1}$}};
				\node at (22.87,13.62) {\scalebox{0.848}{$T_{2}$}};
				\node at (31.52,-1.83) {\scalebox{0.708}{$\alpha_{5,2}$}};
				\node at (14.32,27.76) {\scalebox{0.708}{$\alpha_{3,2}$}};
				\node at (-14.19,22.87) {\scalebox{0.848}{$T_{3}$}};
				\node at (-24.32,10.96) {\scalebox{0.708}{$\alpha_{3,3}$}};
				\node[rotate=15] at (6.16,34.48) {\scalebox{0.708}{$\alpha_{5,3}$}};
				\node at (-22.84,-14.19) {\scalebox{0.848}{$T_{4}$}};
				\node[rotate=-15] at (-31.76,4.24) {\scalebox{0.708}{$\alpha_{5,4}$}};
				\begin{scope}[shift={(240,0)}]
					\clip (-80,-42) rectangle (80,42);
					\foreach \dx/\dy/\sg in {-2/0/1,-1/.23/-1,0/-.16/1,1/.18/1,2/-.12/-1}{
						\foreach \j in {-2,-1,0,1}{
							\begin{scope}[shift={({36*\dx},{36*(\j+\dy)})},x=36pt,y=36pt]
								\ifnum\j=0\fill[black!13] (-.5,-.5) rectangle (.5,.5);\fi
								\begin{scope}[xscale=\sg]
									\region
								\end{scope}
							\end{scope}
						}
					}
				\end{scope}
		\end{tikzpicture}}
		\caption{Two subdivisions of a square and shifted columns in $5_{2+2}^{1}$.}
		\label{fig:unique-221}
	\end{figure}

	In Figure~\ref{fig:unique-221}, start at $\alpha_{3,1}$ of $T_1$ and match $l_{3,1},l_{2,1}$ with $l_{4,2},l_{5,2}$, respectively. Then
	\[
	\alpha_{3,1}\alpha_{5,2}=\alpha_3\alpha_5 =\thick^{\alpha_2}\alpha_{3,1}^{\alpha_4} \thick^{\alpha_4}\alpha_{5,2}^{\alpha_1}\thick.
	\]
	This determines $T_2$. Repeating this AAD along $l_{3,2}$ and then $l_{3,3}$ gives $T_3,T_4$ and completes $\alpha_4^4$. Only $l_{1,1},\ldots,l_{1,4}$ remain on the boundary, so the tiles fill a square as in Section~\ref{sec:count-square}. Translating the square across two adjacent sides gives $T'_1,\ldots,T'_4$ and $T''_1,\ldots,T''_4$. Repetition in both directions gives the periodic tiling in Figure~\ref{fig:tilings} with $N=4$.
	
	Any reflection preserving $P$ would interchange $S_1,S_2$ and $S_3,S_5$, since $l_1$ differs in length from every other side. This would force $\alpha_3=\alpha_5=\pi$. Thus reflecting the four rotations of $P$ gives a second subdivision of the same square. The straight boundaries allow adjacent columns to slide. Even with the squares fixed, the two subdivisions can be chosen independently in each square. Hence $\#\mathcal T(P)=2^{\aleph_0}$ by Lemma~\ref{lem:independent-choices}.
	
	\subsection{Uniqueness in \texorpdfstring{$5_{2+2}^{2}$}{5(2+2), case 2}}\label{app:count-222}
	
	In Appendix~\ref{sec:mod-22}, $l_2=l_3=1$, $l_4=l_5$ and $\alpha_4,l_4$ are free. At fixed $\alpha_4$, varying $l_4$ changes $\alpha_2$ generically. Since $l_1^2=2(1+l_4^2-2l_4\sin\alpha_4)$, $l_1,l_2,l_4$ are generically linearly independent over $\mathbb Q$. From $\alpha_3=\alpha_5=\pi/2$ we get
	\[
	\mathrm{AVC}=\{\,(1,1,0,1,0),\ (0,0,4,0,0),\ (0,0,3,0,1),\ (0,0,2,0,2),\ (0,0,1,0,3),\ (0,0,0,0,4)\,\}.
	\]
	Only $\alpha_1\alpha_2\alpha_4$ contains $\alpha_1,\alpha_2$ or $\alpha_4$. Consecutive $\alpha_3,\alpha_5$ would put unequal sides on the same ray with both far ends full, which is impossible. At a half vertex $\alpha_3^2$ the outer sides would both have length $l_2$ and end at full vertices. Independence forces the opposite chain to consist of two sides of length $l_2$, making the half vertex a corner on both sides. Similarly $\alpha_5^2$ is impossible. Thus $\alpha_1\alpha_2\alpha_4,\alpha_3^4,\alpha_5^4$ have frequencies $1,\tfrac14,\tfrac14$ by~\eqref{eq:vertex-balance}.
	
\begin{figure}[htbp]
		\centering
		\resizebox{!}{97.2pt}{\begin{tikzpicture}[x=1pt,y=1pt,line width=.41pt,line join=round,line cap=round,every node/.style={inner sep=0pt,outer sep=0pt}]
				\clip (0,0) rectangle (216,108);
				\def\pentpatch{
					(117.336,74.473)--(98.664,83.527)--(83.000,79.000)--(87.527,63.336)--(108.000,54.000)--cycle
					(87.527,113.336)--(78.473,94.664)--(83.000,79.000)--(98.664,83.527)--(108.000,104.000)--cycle
					(48.664,83.527)--(67.336,74.473)--(83.000,79.000)--(78.473,94.664)--(58.000,104.000)--cycle
					(78.473,44.664)--(87.527,63.336)--(83.000,79.000)--(67.336,74.473)--(58.000,54.000)--cycle
				}
				\fill[black!22] \pentpatch;
				\fill[black!14,shift={(0.000,-50.000)}] \pentpatch;
				\fill[black!7,shift={(50.000,0.000)}] \pentpatch;
				\foreach \dx/\dy in {-100.000/50.000, -50.000/50.000, -0.000/50.000, 50.000/50.000, 100.000/50.000, 150.000/50.000, -100.000/0.000, -50.000/0.000, 0.000/0.000, 50.000/0.000, 100.000/0.000, 150.000/0.000, -100.000/-50.000, -50.000/-50.000, 0.000/-50.000, 50.000/-50.000, 100.000/-50.000, 150.000/-50.000, -100.000/-100.000, -50.000/-100.000, 0.000/-100.000, 50.000/-100.000, 100.000/-100.000, 150.000/-100.000}{\draw[shift={(\dx,\dy)}] \pentpatch;}
				\node at (105.61,69.89) {\scalebox{0.811}{$T_{1}$}};
				\node at (97.06,77.22) {\scalebox{0.667}{$\alpha_{2,1}$}};
				\node at (94.00,69.89) {\scalebox{0.667}{$\alpha_{3,1}$}};
				\node at (101.94,62.56) {\scalebox{0.667}{$\alpha_{4,1}$}};
				\node at (91.31,94.89) {\scalebox{0.811}{$T_{2}$}};
				\node at (91.92,87.56) {\scalebox{0.667}{$\alpha_{4,2}$}};
				\node at (67.00,87.31) {\scalebox{0.811}{$T_{3}$}};
				\node at (72.06,59.33) {\scalebox{0.811}{$T_{4}$}};
				\node at (78.78,66.05) {\scalebox{0.667}{$\alpha_{2,4}$}};
				\node at (98.89,20.50) {\scalebox{0.811}{$T'_{1}$}};
				\node at (92.53,45.50) {\scalebox{0.811}{$T'_{2}$}};
				\node at (92.53,53.44) {\scalebox{0.667}{$\alpha_{1,2'}$}};
				\node at (90.08,37.56) {\scalebox{0.667}{$\alpha_{3,2'}$}};
				\node at (67.00,37.31) {\scalebox{0.811}{$T'_{3}$}};
				\node at (74.50,12.83) {\scalebox{0.811}{$T'_{4}$}};
				\node at (148.89,70.50) {\scalebox{0.811}{$T''_{1}$}};
				\node at (141.31,94.89) {\scalebox{0.811}{$T''_{2}$}};
				\node at (120.05,90.36) {\scalebox{0.811}{$T''_{3}$}};
				\node[rotate=56] at (107.22,89.14) {\scalebox{0.667}{$\alpha_{1,3''}$}};
				\node at (122.50,82.42) {\scalebox{0.667}{$\alpha_{3,3''}$}};
				\node at (124.50,63.00) {\scalebox{0.811}{$T''_{4}$}};
		\end{tikzpicture}}\hspace{1.4em}\resizebox{!}{97.2pt}{\begin{tikzpicture}[x=1pt,y=1pt,line width=.41pt,line join=round,line cap=round,every node/.style={inner sep=0pt,outer sep=0pt}]
				\clip (0,0) rectangle (216,108);
				\def\pentpatch{
					(116.878,80.793)--(99.122,77.207)--(83.000,79.000)--(81.207,62.878)--(108.000,54.000)--cycle
					(81.207,112.878)--(84.793,95.122)--(83.000,79.000)--(99.122,77.207)--(108.000,104.000)--cycle
					(49.122,77.207)--(66.878,80.793)--(83.000,79.000)--(84.793,95.122)--(58.000,104.000)--cycle
					(84.793,45.122)--(81.207,62.878)--(83.000,79.000)--(66.878,80.793)--(58.000,54.000)--cycle
				}
				\fill[black!22] \pentpatch;
				\fill[black!14,shift={(0.000,-50.000)}] \pentpatch;
				\fill[black!7,shift={(50.000,0.000)}] \pentpatch;
				\foreach \dx/\dy in {-100.000/50.000, -50.000/50.000, -0.000/50.000, 50.000/50.000, 100.000/50.000, 150.000/50.000, -100.000/0.000, -50.000/0.000, 0.000/0.000, 50.000/0.000, 100.000/0.000, 150.000/0.000, -100.000/-50.000, -50.000/-50.000, 0.000/-50.000, 50.000/-50.000, 100.000/-50.000, 150.000/-50.000, -100.000/-100.000, -50.000/-100.000, 0.000/-100.000, 50.000/-100.000, 100.000/-100.000, 150.000/-100.000}{\draw[shift={(\dx,\dy)}] \pentpatch;}
				\node at (101.37,66.22) {\scalebox{0.811}{$T_{1}$}};
				\node at (102.60,72.94) {\scalebox{0.667}{$\alpha_{2,1}$}};
				\node at (89.15,74.17) {\scalebox{0.667}{$\alpha_{3,1}$}};
				\node at (89.15,66.22) {\scalebox{0.667}{$\alpha_{4,1}$}};
				\node at (94.65,94.93) {\scalebox{0.811}{$T_{2}$}};
				\node at (92.82,83.32) {\scalebox{0.667}{$\alpha_{4,2}$}};
				\node at (66.84,90.65) {\scalebox{0.811}{$T_{3}$}};
				\node at (72.67,68.96) {\scalebox{0.811}{$T_{4}$}};
				\node at (73.89,61.62) {\scalebox{0.667}{$\alpha_{2,4}$}};
				\node at (98.32,17.44) {\scalebox{0.811}{$T'_{1}$}};
				\node at (94.65,44.93) {\scalebox{0.811}{$T'_{2}$}};
				\node at (90.98,53.48) {\scalebox{0.667}{$\alpha_{1,2'}$}};
				\node at (92.21,34.54) {\scalebox{0.667}{$\alpha_{3,2'}$}};
				\node at (66.84,40.65) {\scalebox{0.811}{$T'_{3}$}};
				\node at (71.44,13.44) {\scalebox{0.811}{$T'_{4}$}};
				\node at (148.32,67.44) {\scalebox{0.811}{$T''_{1}$}};
				\node at (144.65,94.93) {\scalebox{0.811}{$T''_{2}$}};
				\node at (113.18,93.71) {\scalebox{0.811}{$T''_{3}$}};
				\node at (109.51,83.93) {\scalebox{0.607}{$\alpha_{1,3''}$}};
				\node at (124.79,85.15) {\scalebox{0.667}{$\alpha_{3,3''}$}};
				\node at (121.44,63.46) {\scalebox{0.811}{$T''_{4}$}};
		\end{tikzpicture}}
		\caption{Four-tile patches in $5_{2+2}^{2}$ with convex (left) and concave (right) tiles.}
		\label{fig:unique-222}
	\end{figure}
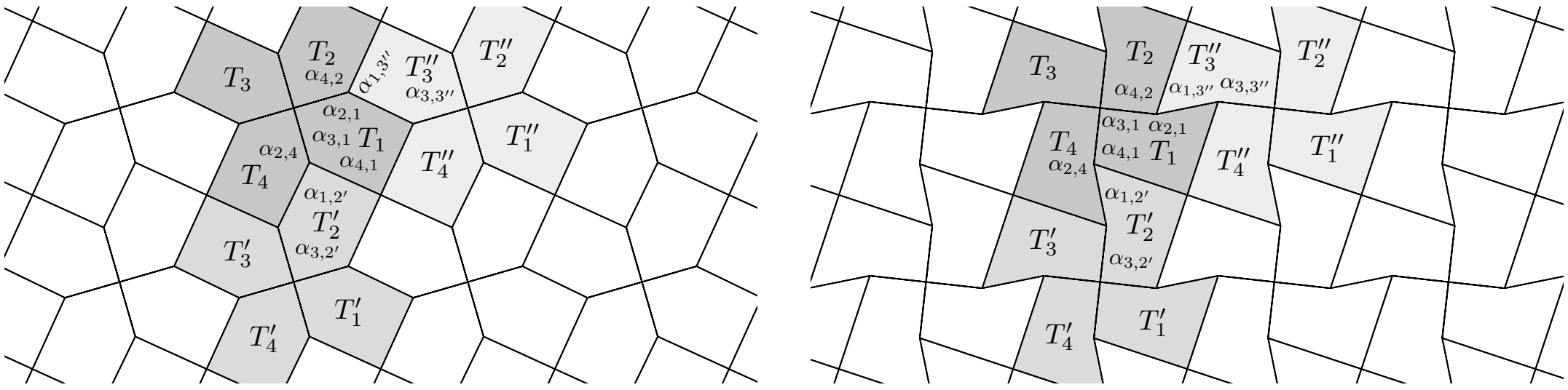

	At $\alpha_1\alpha_2\alpha_4$, $l_1$ matches itself with endpoints reversed, $l_2$ matches $l_3$ and $l_4$ matches $l_5$. In Figure~\ref{fig:unique-222}, start at $\alpha_{2,1}$ of any $T_1$. Matching $l_{2,1}$ with $l_{3,2}$ gives $T_2$. Repeating this match about $\alpha_{3,1}$ determines $T_3,T_4$ and completes $\alpha_3^4$. Now
	\[
	\alpha_{2,4}\alpha_{4,1}\cdots =\alpha_1\alpha_2\alpha_4 =\thick^{\alpha_1}\alpha_{2,4}^{\alpha_3} \thick^{\alpha_3}\alpha_{4,1}^{\alpha_5} \thick^{\alpha_5}\alpha_{1,2'}^{\alpha_2}\thick,\qquad \alpha_{2,1}\alpha_{4,2}\cdots =\alpha_1\alpha_2\alpha_4 =\thick^{\alpha_1}\alpha_{2,1}^{\alpha_3} \thick^{\alpha_3}\alpha_{4,2}^{\alpha_5} \thick^{\alpha_5}\alpha_{1,3''}^{\alpha_2}\thick.
	\]
	Matching $l_{4,1}$ with $l_{5,2'}$ determines $T'_2$, and matching $l_{1,1}$ with $l_{1,3''}$ determines $T''_3$. The argument at $\alpha_{3,1}$ can be repeated at $\alpha_{3,2'}$ and $\alpha_{3,3''}$, giving $T'_1,\ldots,T'_4$ and $T''_1,\ldots,T''_4$, respectively. By Appendix~\ref{sec:mod-22}, the translations from $T_2$ to $T'_2$ and from $T_3$ to $T''_3$ are perpendicular. Repetition in both directions gives the periodic tiling in Figure~\ref{fig:tilings} with $N=4$. Hence $\#\mathcal T(P)=1$.
	
	\subsection{Triangular subdivisions in \texorpdfstring{$5_{2+2}^{3}$}{5(2+2), case 3}}\label{app:count-223}
	
	Here $\alpha_4=2\pi/3$, $\alpha_1+\alpha_2=\pi/3$, $\alpha_3+\alpha_5=2\pi$, $l_2=l_5$ and $l_3=l_4$. As in Appendix~\ref{app:count-221}, $\alpha_1,\alpha_5$ vary independently and $l_1,l_2,l_3$ are generically linearly independent over $\mathbb Q$. Thus
	\[
	\mathrm{AVC}=\{\,(0,0,1,0,1),\ (0,0,0,3,0),\ (2,2,0,2,0),\ (4,4,0,1,0),\ (6,6,0,0,0)\,\}.
	\]
	As in Appendix~\ref{app:count-221}, only $\alpha_3\alpha_5$ contains $\alpha_3$. This full vertex has frequency one, and a complete match on its two rays pairs $l_3$ with $l_4$ and $l_2$ with $l_5$.
	
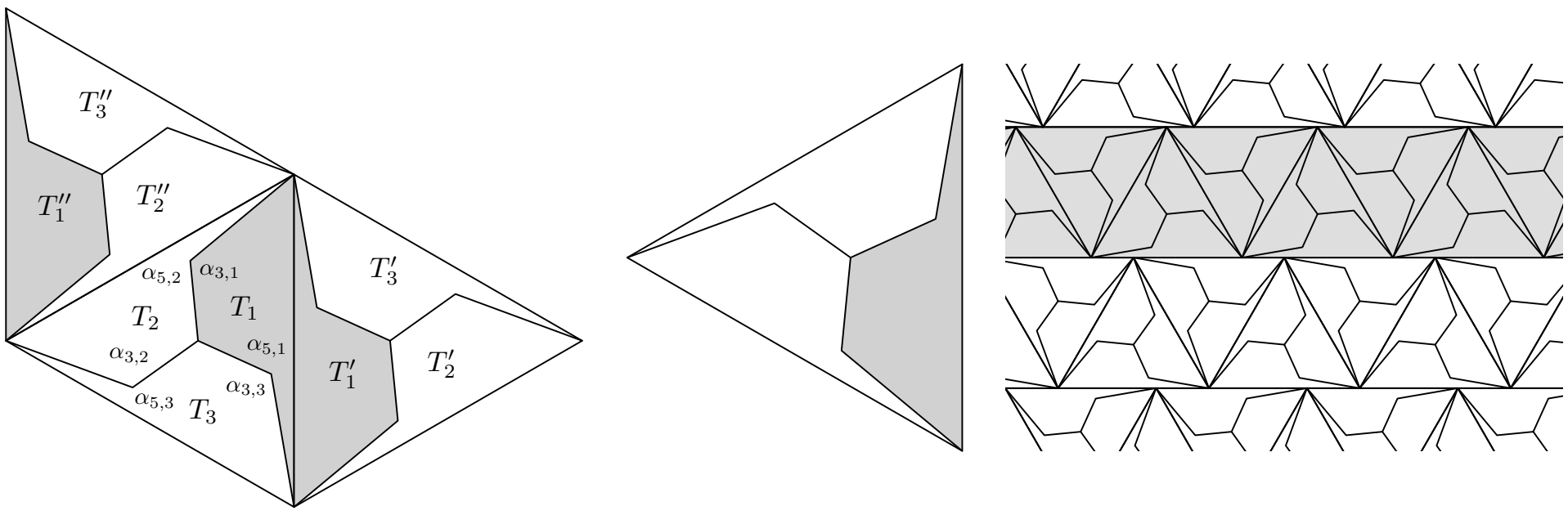
\begin{figure}[htbp]
		\centering
		\scalebox{0.89}{\begin{tikzpicture}[x=1pt,y=1pt,line width=.41pt,line join=round,line cap=round,
				every node/.style={inner sep=0pt,outer sep=0pt}]
				\def\region{
					\draw (-0.5,-0.288675)--(0.5,-0.288675)--(0,0.57735)--cycle;
					\foreach \ang in {0,120,240}{
						\begin{scope}[rotate=\ang]
							\draw (0,0)--(-0.1,-0.22)--(-0.5,-0.288675);
						\end{scope}
					}
				}
				\def\trianglepatch{
					\fill[black!18] (-0.5,-0.288675)--(0.5,-0.288675)--(0.240526,0.023397)--(0,0)--(-0.1,-0.22)--cycle;
					\region
				}
				\begin{scope}[shift={(4,-21.5)},scale=.86,transform shape]
					\foreach \dx/\ang in {-28.86751/90,28.86751/-90}{
						\begin{scope}[shift={(\dx,0)},rotate=\ang,x=100pt,y=100pt]
							\trianglepatch
						\end{scope}
					}
					\begin{scope}[shift={(-57.73503,50)},rotate=-90,x=100pt,y=100pt]
						\trianglepatch
					\end{scope}
					\node at (-14.83,9.94) {\scalebox{0.848}{$T_{1}$}};
					\node at (-22.30,20.50) {\scalebox{0.708}{$\alpha_{3,1}$}};
					\node at (-8.10,-2.30) {\scalebox{0.708}{$\alpha_{5,1}$}};
					\node at (-44.49,6.96) {\scalebox{0.848}{$T_{2}$}};
					\node at (-49.44,-4.78) {\scalebox{0.708}{$\alpha_{3,2}$}};
					\node at (-39.70,19.10) {\scalebox{0.708}{$\alpha_{5,2}$}};
					\node at (-27.19,-21.25) {\scalebox{0.848}{$T_{3}$}};
					\node at (-14.35,-14.70) {\scalebox{0.708}{$\alpha_{3,3}$}};
					\node at (-41.85,-18.55) {\scalebox{0.708}{$\alpha_{5,3}$}};
					\node at (14.83,-9.94) {\scalebox{0.848}{$T'_{1}$}};
					\node at (44.49,-6.96) {\scalebox{0.848}{$T'_{2}$}};
					\node at (27.19,21.25) {\scalebox{0.848}{$T'_{3}$}};
					\node at (-71.77,40.06) {\scalebox{0.848}{$T''_{1}$}};
					\node at (-42.11,43.04) {\scalebox{0.848}{$T''_{2}$}};
					\node at (-59.41,71.25) {\scalebox{0.848}{$T''_{3}$}};
				\end{scope}
				\begin{scope}[shift={(147.86751,0)},rotate=90,xscale=-1,x=100pt,y=100pt]
					\trianglepatch
				\end{scope}
				\begin{scope}[shift={(260,0)}]
					\clip (-72,-50) rectangle (72,50);
					\foreach \dx/\j/\sg in {.15/-2/1,0/-1/-1,.22/0/1,-.1/1/-1}{
						\foreach \i in {-3,...,3}{
							\foreach \d/\h/\r in {0/.288675/0,.5/.577350/180}{
								\begin{scope}[shift={({39*(\i+\dx+\d)},{39*(.866025*\j+\h)})},rotate=\r,xscale=\sg,x=39pt,y=39pt]
									\ifnum\j=0\fill[black!13] (-.5,-.288675)--(.5,-.288675)--(0,.577350)--cycle;\fi
									\region
								\end{scope}
							}
						}
					}
				\end{scope}
		\end{tikzpicture}}
		\caption{Half-turns, a reflected subdivision and shifted rows in $5_{2+2}^{3}$.}
		\label{fig:unique-223}
	\end{figure}

	In Figure~\ref{fig:unique-223}, start at $\alpha_{3,1}$ of $T_1$ and match $l_{3,1},l_{2,1}$ with $l_{4,2},l_{5,2}$, respectively. Then
	\[
	\alpha_{3,1}\alpha_{5,2}=\alpha_3\alpha_5 =\thick^{\alpha_2}\alpha_{3,1}^{\alpha_4} \thick^{\alpha_4}\alpha_{5,2}^{\alpha_1}\thick.
	\]
	Rotation about $S_4$ through $2\pi/3$ gives $T_2$. Repeating at $\alpha_{3,2}$ and $\alpha_{3,3}$ gives $T_3$ and returns to $T_1$. $l_{1,1},l_{1,2},l_{1,3}$ bound an equilateral triangle filled once, as in Section~\ref{sec:count-square}.
	
	The half-turn about the midpoint of $l_{1,1}$ gives $T'_1,T'_2,T'_3$, completing a six-tile rhombus. The half-turn about the midpoint of $l_{1,2}$ gives $T''_1,T''_2,T''_3$. Composing the first half-turn with those about the midpoints of $l_{1,2}$ and $l_{1,3}$ gives two independent translations, the first taking $T'_i$ to $T''_i$. Repetition in both directions gives the periodic tiling in Figure~\ref{fig:tilings} with $N=6$.
	
	As in Appendix~\ref{app:count-221}, reflection in a median gives a second subdivision of the same triangle. Adjacent rows can slide along their straight boundaries. Even with the triangles fixed, the choices are independent in each triangle. Hence $\#\mathcal T(P)=2^{\aleph_0}$ by Lemma~\ref{lem:independent-choices}.
	
	\subsection{Six tiles in a regular hexagon in \texorpdfstring{$5_{2+2}^{4}$}{5(2+2), case 4}}\label{app:count-224}
	
	Here $\alpha_4=\pi/3$, $\alpha_1+\alpha_2=2\pi/3$, $\alpha_3+\alpha_5=2\pi$, $l_2=l_5$ and $l_3=l_4$. As in Appendix~\ref{app:count-221}, $\alpha_1,\alpha_5$ vary independently and $l_1,l_2,l_3$ are generically linearly independent over $\mathbb Q$. Thus
	\[
	\mathrm{AVC}=\{\,(0,0,1,0,1),\ (0,0,0,6,0),\ (1,1,0,4,0),\ (2,2,0,2,0),\ (3,3,0,0,0)\,\}.
	\]
	As in Appendix~\ref{app:count-221}, only $\alpha_3\alpha_5$ contains $\alpha_3$. This full vertex has frequency one, and a complete match on its two rays pairs $l_3$ with $l_4$ and $l_2$ with $l_5$.
	
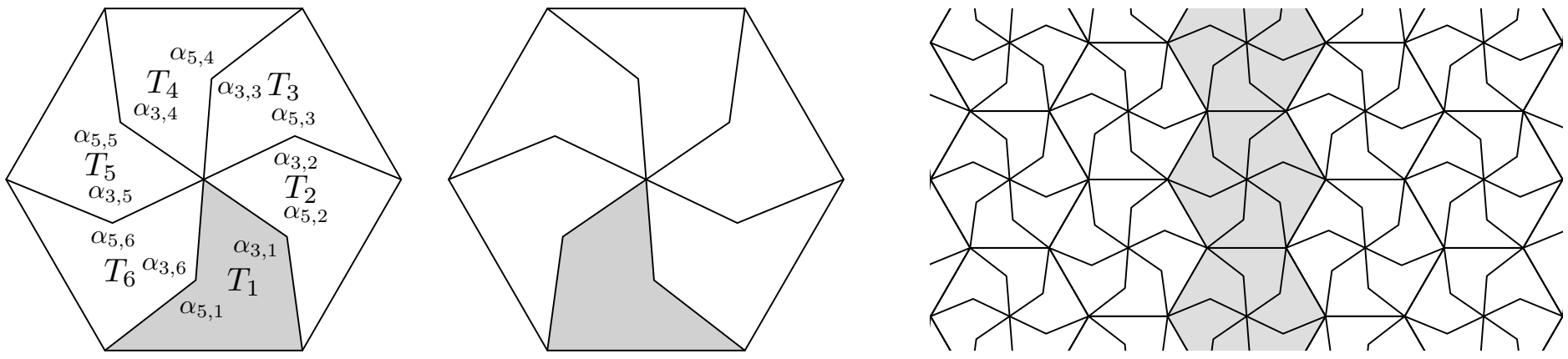
\begin{figure}[htbp]
		\centering
		\scalebox{0.89}{\begin{tikzpicture}[x=1pt,y=1pt,line width=.41pt,line join=round,line cap=round,
				every node/.style={inner sep=0pt,outer sep=0pt}]
				\def\region{
					\draw (0:1)--(60:1)--(120:1)--(180:1)--(240:1)--(300:1)--cycle;
					\foreach \ang in {0,60,120,180,240,300}{
						\begin{scope}[rotate=\ang]
							\draw (0,0)--(-0.04,-0.51)--(-0.5,-0.866025);
						\end{scope}
					}
				}
				\foreach \dx/\sg in {0/1,112/-1}{
					\begin{scope}[shift={(\dx,0)},xscale=\sg,x=50pt,y=50pt]
						\fill[black!18] (-0.5,-0.866025)--(0.5,-0.866025)--(0.421673,-0.289641)--(0,0)--(-0.04,-0.51)--cycle;
						\region
					\end{scope}
				}
				\node at (10.22,-26.00) {\scalebox{0.831}{$T_{1}$}};
				\node at (13.31,-17.96) {\scalebox{0.674}{$\alpha_{3,1}$}};
				\node at (-0.28,-33.41) {\scalebox{0.674}{$\alpha_{5,1}$}};
				\node at (24.72,-2.51) {\scalebox{0.831}{$T_{2}$}};
				\node at (23.48,4.28) {\scalebox{0.674}{$\alpha_{3,2}$}};
				\node at (25.96,-9.31) {\scalebox{0.674}{$\alpha_{5,2}$}};
				\node at (20.39,23.48) {\scalebox{0.831}{$T_{3}$}};
				\node at (9.27,22.25) {\scalebox{0.674}{$\alpha_{3,3}$}};
				\node at (22.87,15.45) {\scalebox{0.674}{$\alpha_{5,3}$}};
				\node at (-10.17,24.10) {\scalebox{0.831}{$T_{4}$}};
				\node at (-12.02,16.69) {\scalebox{0.674}{$\alpha_{3,4}$}};
				\node at (-2.75,30.90) {\scalebox{0.674}{$\alpha_{5,4}$}};
				\node at (-25.90,3.20) {\scalebox{0.831}{$T_{5}$}};
				\node at (-23.43,-4.22) {\scalebox{0.674}{$\alpha_{3,5}$}};
				\node at (-27.13,9.99) {\scalebox{0.674}{$\alpha_{5,5}$}};
				\node at (-20.96,-23.53) {\scalebox{0.831}{$T_{6}$}};
				\node at (-9.83,-22.29) {\scalebox{0.674}{$\alpha_{3,6}$}};
				\node at (-22.81,-15.49) {\scalebox{0.674}{$\alpha_{5,6}$}};
				\begin{scope}[shift={(264,0)}]
					\clip (-80,-43.3) rectangle (80,43.3);
					\foreach \i in {-3,...,3}{
						\foreach \j in {-2,-1,0,1}{
							\pgfmathtruncatemacro{\sg}{mod(abs(\i+2*\j),3)==0?1:-1}
							\begin{scope}[shift={({30*\i},{34.641*(\j+.5*mod(abs(\i),2))})},xscale=\sg,x=20pt,y=20pt]
								\ifnum\i=0\fill[black!13] (0:1)--(60:1)--(120:1)--(180:1)--(240:1)--(300:1)--cycle;\fi
								\region
							\end{scope}
						}
					}
				\end{scope}
		\end{tikzpicture}}
		\caption{Two six-tile subdivisions of a regular hexagon and a tiling in $5_{2+2}^{4}$.}
		\label{fig:unique-224}
	\end{figure}

	In Figure~\ref{fig:unique-224}, start at $\alpha_{3,1}$ of $T_1$ and match $l_{3,1},l_{2,1}$ with $l_{4,2},l_{5,2}$, respectively. For $j$ modulo six the AAD is
	\[
	\alpha_{3,j}\alpha_{5,j+1}=\alpha_3\alpha_5 =\thick^{\alpha_2}\alpha_{3,j}^{\alpha_4} \thick^{\alpha_4}\alpha_{5,j+1}^{\alpha_1}\thick.
	\]
	This determines $T_2$. Repeating the AAD at $\alpha_{3,2},\ldots,\alpha_{3,6}$ gives $T_3,\ldots,T_6$ and returns to $T_1$. Only $l_{1,1},\ldots,l_{1,6}$ remain on the boundary. They form a regular hexagon filled once by the same winding number argument. Translating the hexagon across two adjacent sides gives $T'_1,\ldots,T'_6$ and $T''_1,\ldots,T''_6$. Repetition in both directions gives the periodic tiling in Figure~\ref{fig:tilings} with $N=6$.
	
	The zigzag boundary between adjacent rows of hexagons prevents continuous sliding. As in Appendix~\ref{app:count-221}, reflection gives a second subdivision of the same hexagon. The choices are independent in each hexagon, so $\#\mathcal T(P)=2^{\aleph_0}$ by Lemma~\ref{lem:independent-choices}.
	
	\subsection{Uniqueness in \texorpdfstring{$5_{2+2}^{5}$}{5(2+2), case 5}}\label{app:count-225}
	
	In Appendix~\ref{sec:mod-22}, $l_2=l_3=1$, $l_4=l_5$ and $\alpha_2,l_1$ are free. At fixed $\alpha_2$, varying $l_1$ changes $\alpha_1$ generically. Since $3l_4^2=1+l_1^2-2l_1\cos(\alpha_2-\pi/3)$, $l_1,l_2,l_4$ are generically linearly independent over $\mathbb Q$. From $\alpha_3=\pi/3$ and $\alpha_5=2\pi/3$ we get
	\[
	\mathrm{AVC}=\{\,(1,1,0,1,0),\ (0,0,6,0,0),\ (0,0,4,0,1),\ (0,0,2,0,2),\ (0,0,0,0,3)\,\}.
	\]
	As in Appendix~\ref{app:count-222}, $l_2\ne l_4$ excludes consecutive $\alpha_3,\alpha_5$, and the two outer sides of length $l_2$ exclude a half vertex $\alpha_3^3$. Thus $\alpha_1\alpha_2\alpha_4,\alpha_3^6,\alpha_5^3$ have frequencies $1,\tfrac16,\tfrac13$ by~\eqref{eq:vertex-balance}.
	
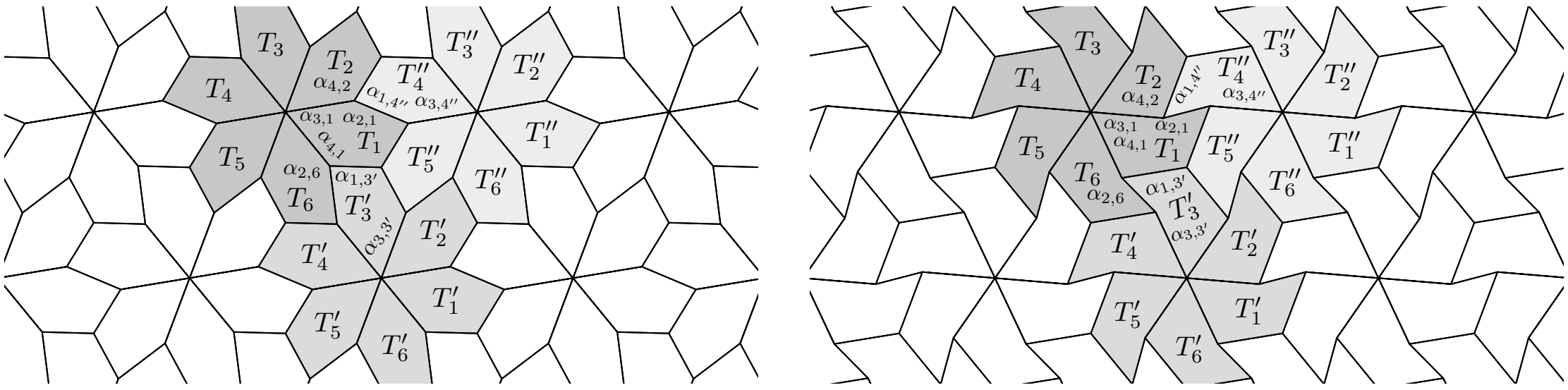
\begin{figure}[htbp]
		\centering
		\resizebox{!}{100.44pt}{\begin{tikzpicture}[x=1pt,y=1pt,line width=.41pt,line join=round,line cap=round,every node/.style={inner sep=0pt,outer sep=0pt}]
				\clip (0,0) rectangle (216,108);
				\def\pentpatch{
					(115.750,74.557)--(100.250,81.075)--(80.500,77.816)--(93.197,62.341)--(108.000,61.939)--cycle
					(100.947,106.714)--(87.553,96.549)--(80.500,77.816)--(100.250,81.075)--(108.000,93.693)--cycle
					(65.697,109.972)--(67.803,93.290)--(80.500,77.816)--(87.553,96.549)--(80.500,109.570)--cycle
					(45.250,81.075)--(60.750,74.557)--(80.500,77.816)--(67.803,93.290)--(53.000,93.693)--cycle
					(60.053,48.918)--(73.447,59.082)--(80.500,77.816)--(60.750,74.557)--(53.000,61.939)--cycle
					(95.303,45.659)--(93.197,62.341)--(80.500,77.816)--(73.447,59.082)--(80.500,46.061)--cycle
				}
				\fill[black!22] \pentpatch;
				\fill[black!14,shift={(27.500,-47.631)}] \pentpatch;
				\fill[black!7,shift={(55.000,0.000)}] \pentpatch;
				\foreach \dx/\dy in {-82.500/47.631, -27.500/47.631, 27.500/47.631, 82.500/47.631, 137.500/47.631, -110.000/-0.000, -55.000/-0.000, 0.000/0.000, 55.000/0.000, 110.000/0.000, 165.000/0.000, -82.500/-47.631, -27.500/-47.631, 27.500/-47.631, 82.500/-47.631, 137.500/-47.631, -110.000/-95.263, -55.000/-95.263, 0.000/-95.263, 55.000/-95.263, 110.000/-95.263, 165.000/-95.263}{\draw[shift={(\dx,\dy)}] \pentpatch;}
				\node at (104.77,69.10) {\scalebox{0.714}{$T_{1}$}};
				\node at (101.98,75.47) {\scalebox{0.587}{$\alpha_{2,1}$}};
				\node at (89.65,75.86) {\scalebox{0.587}{$\alpha_{3,1}$}};
				\node[rotate=-40] at (93.63,67.91) {\scalebox{0.587}{$\alpha_{4,1}$}};
				\node at (96.41,92.14) {\scalebox{0.785}{$T_{2}$}};
				\node at (94.03,85.38) {\scalebox{0.645}{$\alpha_{4,2}$}};
				\node at (76.44,97.31) {\scalebox{0.785}{$T_{3}$}};
				\node at (61.56,84.11) {\scalebox{0.785}{$T_{4}$}};
				\node at (65.33,64.43) {\scalebox{0.785}{$T_{5}$}};
				\node at (84.98,52.82) {\scalebox{0.785}{$T_{6}$}};
				\node at (85.38,60.38) {\scalebox{0.645}{$\alpha_{2,6}$}};
				\node at (126.70,23.86) {\scalebox{0.785}{$T'_{1}$}};
				\node at (123.12,43.31) {\scalebox{0.785}{$T'_{2}$}};
				\node at (101.55,50.48) {\scalebox{0.785}{$T'_{3}$}};
				\node at (101.15,58.43) {\scalebox{0.645}{$\alpha_{1,3'}$}};
				\node[rotate=60] at (107.92,42.12) {\scalebox{0.645}{$\alpha_{3,3'}$}};
				\node at (89.06,36.47) {\scalebox{0.785}{$T'_{4}$}};
				\node at (92.83,16.80) {\scalebox{0.785}{$T'_{5}$}};
				\node at (112.09,10.34) {\scalebox{0.785}{$T'_{6}$}};
				\node at (154.20,71.49) {\scalebox{0.785}{$T''_{1}$}};
				\node at (150.62,90.95) {\scalebox{0.785}{$T''_{2}$}};
				\node at (131.44,97.31) {\scalebox{0.785}{$T''_{3}$}};
				\node at (117.36,88.08) {\scalebox{0.785}{$T''_{4}$}};
				\node[rotate=-20] at (109.80,81.32) {\scalebox{0.587}{$\alpha_{1,4''}$}};
				\node at (124.12,80.13) {\scalebox{0.587}{$\alpha_{3,4''}$}};
				\node at (120.33,64.43) {\scalebox{0.785}{$T''_{5}$}};
				\node at (139.59,57.99) {\scalebox{0.785}{$T''_{6}$}};
		\end{tikzpicture}}\hspace{1.4em}\resizebox{!}{100.44pt}{\begin{tikzpicture}[x=1pt,y=1pt,line width=.41pt,line join=round,line cap=round,every node/.style={inner sep=0pt,outer sep=0pt}]
				\clip (0,0) rectangle (216,108);
				\def\pentpatch{
					(114.674,79.556)--(101.326,76.076)--(80.500,77.816)--(89.406,58.909)--(108.000,61.939)--cycle
					(96.080,108.281)--(92.420,94.982)--(80.500,77.816)--(101.326,76.076)--(108.000,93.693)--cycle
					(61.906,106.541)--(71.594,96.722)--(80.500,77.816)--(92.420,94.982)--(80.500,109.570)--cycle
					(46.326,76.076)--(59.674,79.556)--(80.500,77.816)--(71.594,96.722)--(53.000,93.693)--cycle
					(64.920,47.351)--(68.580,60.649)--(80.500,77.816)--(59.674,79.556)--(53.000,61.939)--cycle
					(99.094,49.091)--(89.406,58.909)--(80.500,77.816)--(68.580,60.649)--(80.500,46.061)--cycle
				}
				\fill[black!22] \pentpatch;
				\fill[black!14,shift={(27.500,-47.631)}] \pentpatch;
				\fill[black!7,shift={(55.000,0.000)}] \pentpatch;
				\foreach \dx/\dy in {-82.500/47.631, -27.500/47.631, 27.500/47.631, 82.500/47.631, 137.500/47.631, -110.000/-0.000, -55.000/-0.000, 0.000/0.000, 55.000/0.000, 110.000/0.000, 165.000/0.000, -82.500/-47.631, -27.500/-47.631, 27.500/-47.631, 82.500/-47.631, 137.500/-47.631, -110.000/-95.263, -55.000/-95.263, 0.000/-95.263, 55.000/-95.263, 110.000/-95.263, 165.000/-95.263}{\draw[shift={(\dx,\dy)}] \pentpatch;}
				\node at (102.78,66.87) {\scalebox{0.785}{$T_{1}$}};
				\node at (103.97,73.23) {\scalebox{0.587}{$\alpha_{2,1}$}};
				\node at (89.25,73.63) {\scalebox{0.587}{$\alpha_{3,1}$}};
				\node at (92.04,68.46) {\scalebox{0.587}{$\alpha_{4,1}$}};
				\node at (97.21,88.01) {\scalebox{0.785}{$T_{2}$}};
				\node at (94.82,81.25) {\scalebox{0.645}{$\alpha_{4,2}$}};
				\node at (79.81,97.71) {\scalebox{0.785}{$T_{3}$}};
				\node at (62.64,87.22) {\scalebox{0.785}{$T_{4}$}};
				\node at (63.74,67.64) {\scalebox{0.785}{$T_{5}$}};
				\node at (79.72,59.99) {\scalebox{0.785}{$T_{6}$}};
				\node at (84.89,53.22) {\scalebox{0.645}{$\alpha_{2,6}$}};
				\node at (125.90,20.83) {\scalebox{0.785}{$T'_{1}$}};
				\node at (124.71,40.38) {\scalebox{0.785}{$T'_{2}$}};
				\node[rotate=20] at (107.31,50.08) {\scalebox{0.785}{$T'_{3}$}};
				\node[rotate=20] at (102.54,56.44) {\scalebox{0.645}{$\alpha_{1,3'}$}};
				\node[rotate=20] at (109.30,42.92) {\scalebox{0.587}{$\alpha_{3,3'}$}};
				\node at (90.14,39.58) {\scalebox{0.785}{$T'_{4}$}};
				\node at (91.24,19.89) {\scalebox{0.785}{$T'_{5}$}};
				\node at (108.81,9.95) {\scalebox{0.785}{$T'_{6}$}};
				\node at (153.40,68.46) {\scalebox{0.785}{$T''_{1}$}};
				\node at (152.21,88.01) {\scalebox{0.785}{$T''_{2}$}};
				\node at (134.81,97.71) {\scalebox{0.785}{$T''_{3}$}};
				\node at (121.62,90.00) {\scalebox{0.785}{$T''_{4}$}};
				\node[rotate=60] at (109.28,85.62) {\scalebox{0.587}{$\alpha_{1,4''}$}};
				\node at (124.80,82.44) {\scalebox{0.587}{$\alpha_{3,4''}$}};
				\node at (118.74,67.64) {\scalebox{0.785}{$T''_{5}$}};
				\node at (136.31,57.60) {\scalebox{0.785}{$T''_{6}$}};
		\end{tikzpicture}}
		\caption{Six-tile patches in $5_{2+2}^{5}$ with convex (left) and concave (right) tiles.}
		\label{fig:unique-225}
	\end{figure}

	In Figure~\ref{fig:unique-225}, start at $\alpha_{2,1}$ and match $l_{2,1}$ with $l_{3,2}$ to obtain $T_2$. Repeating this match about $\alpha_{3,1}$ determines $T_3,\ldots,T_6$ and completes $\alpha_3^6$. Now
	\[
	\alpha_{2,6}\alpha_{4,1}\cdots =\alpha_1\alpha_2\alpha_4 =\thick^{\alpha_1}\alpha_{2,6}^{\alpha_3} \thick^{\alpha_3}\alpha_{4,1}^{\alpha_5} \thick^{\alpha_5}\alpha_{1,3'}^{\alpha_2}\thick,\qquad \alpha_{2,1}\alpha_{4,2}\cdots =\alpha_1\alpha_2\alpha_4 =\thick^{\alpha_1}\alpha_{2,1}^{\alpha_3} \thick^{\alpha_3}\alpha_{4,2}^{\alpha_5} \thick^{\alpha_5}\alpha_{1,4''}^{\alpha_2}\thick.
	\]
	Matching $l_{4,1}$ with $l_{5,3'}$ determines $T'_3$, and matching $l_{1,1}$ with $l_{1,4''}$ determines $T''_4$. The argument at $\alpha_{3,1}$ can be repeated at $\alpha_{3,3'}$ and $\alpha_{3,4''}$, giving $T'_1,\ldots,T'_6$ and $T''_1,\ldots,T''_6$, respectively. By Appendix~\ref{sec:mod-22}, the translations from $T_3$ to $T'_3$ and from $T_4$ to $T''_4$ make an angle of $\pi/3$ and hence are independent. Repetition in both directions gives the periodic tiling in Figure~\ref{fig:tilings} with $N=6$. Hence $\#\mathcal T(P)=1$.
	
	\subsection{Interchanging strips in \texorpdfstring{$5_{2+3}^{1}$}{5(2+3), case 1}}\label{app:count-231}
	
	Put $\theta=\alpha_2$. Then $\alpha_4=2\theta$, $\alpha_5=\pi-\theta$, $\alpha_1+\alpha_3=2\pi-2\theta$, $l_1=l_2$ and $l_3=l_4=l_5$. By Appendix~\ref{sec:mod-23}, $\alpha_1=(\pi-\theta)/2+\arctan(2\sin\theta)$ is not affine on any admissible interval. In the scale $l_5=1$, $l_1=\sqrt{1+4\sin^2\theta}/(2\sin(\theta/2))$ is nonconstant. Hence $l_1,l_5$ are generically linearly independent over $\mathbb Q$. Thus
	\[
	\mathrm{AVC}=\{\,(1,0,1,1,0),\ (0,0,0,1,2),\ (1,2,1,0,0),\ (0,2,0,0,2)\,\}.
	\]
	The only possible half vertex is $\alpha_2\alpha_5$. Since $\alpha_2$ occurs twice at $\alpha_1\alpha_2^2\alpha_3$, this full vertex has frequency at most $\tfrac12$ by~\eqref{eq:vertex-balance}. Counting $\alpha_1$, we see that $\alpha_1\alpha_3\alpha_4$ has frequency at least $\tfrac12$.
	
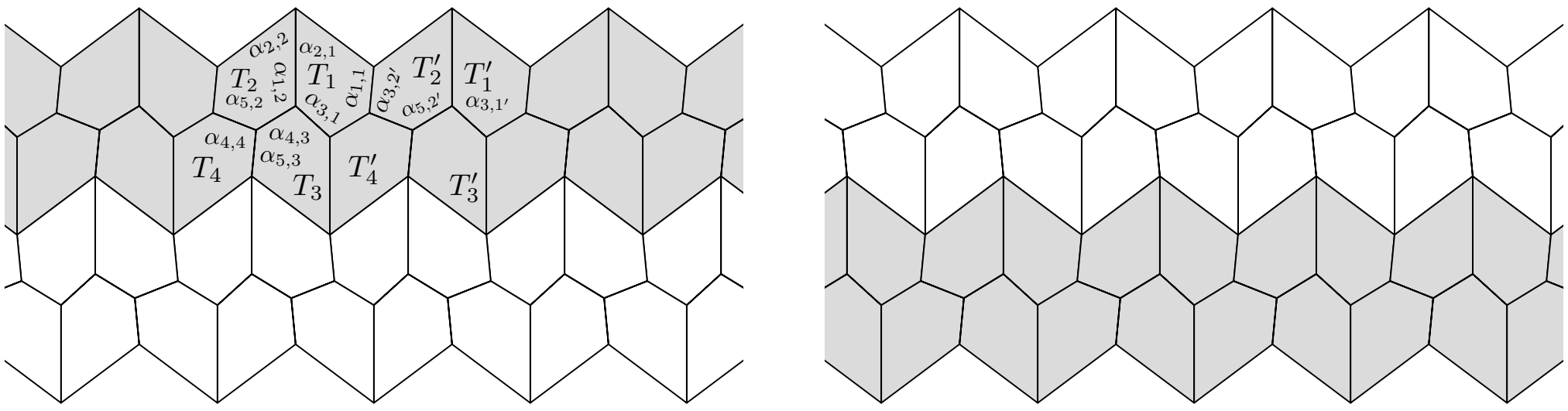
\begin{figure}[htbp]
		\centering
		\scalebox{0.89}{\begin{tikzpicture}[x=1pt,y=1pt,line width=.41pt,line join=round,line cap=round,
				every node/.style={inner sep=0pt,outer sep=0pt}]
				\foreach \dx/\dir/\upper/\lower in {0/1/14/0,224/-1/0/14}{
					\begin{scope}[shift={(\dx,0)},xscale=\dir,x=.06pt,y=.06pt]
						\clip (-1680,-1550) rectangle (1680,292);
						\foreach \xx/\yy/\sg/\tone in {0/0/1/\upper,-200/-765/-1/\lower}{
							\begin{scope}[shift={(\xx,\yy)},xscale=\sg]
								\foreach \j in {-3,...,4}{
									\begin{scope}[shift={({712*\j},0)}]
										\draw[fill=black!\tone] (0,0)--(-356,267)--(-356,-178)--(-200,-320)--(-20,-210)--cycle
										(-356,-178)--(-356,267)--(-712,0)--(-732,-210)--(-536,-288)--cycle
										(-556,-498)--(-200,-765)--(-200,-320)--(-356,-178)--(-536,-288)--cycle
										(-912,-320)--(-912,-765)--(-556,-498)--(-536,-288)--(-732,-210)--cycle;
									\end{scope}
								}
							\end{scope}
						}
					\end{scope}
				}
				\node at (-13.94,-2.51) {\scalebox{0.820}{$T_{1}$}};
				\node[rotate=83] at (-4.67,-5.60) {\scalebox{0.674}{$\alpha_{1,1}$}};
				\node at (-15.18,4.28) {\scalebox{0.613}{$\alpha_{2,1}$}};
				\node[rotate=-30] at (-13.94,-11.78) {\scalebox{0.674}{$\alpha_{3,1}$}};
				\node at (-35.27,-3.68) {\scalebox{0.746}{$T_{2}$}};
				\node[rotate=-83] at (-26.00,-4.30) {\scalebox{0.674}{$\alpha_{1,2}$}};
				\node[rotate=30] at (-28.47,5.59) {\scalebox{0.674}{$\alpha_{2,2}$}};
				\node at (-35.27,-9.86) {\scalebox{0.613}{$\alpha_{5,2}$}};
				\node at (-17.91,-32.92) {\scalebox{0.820}{$T_{3}$}};
				\node at (-22.85,-19.33) {\scalebox{0.674}{$\alpha_{4,3}$}};
				\node at (-25.33,-25.51) {\scalebox{0.674}{$\alpha_{5,3}$}};
				\node at (-45.45,-27.98) {\scalebox{0.820}{$T_{4}$}};
				\node at (-40.51,-20.56) {\scalebox{0.674}{$\alpha_{4,4}$}};
				\node at (28.78,-2.51) {\scalebox{0.820}{$T'_{1}$}};
				\node at (31.24,-10.40) {\scalebox{0.620}[0.647]{$\alpha_{3,1'}$}};
				\node at (14.64,-0.72) {\scalebox{0.820}{$T'_{2}$}};
				\node[rotate=75] at (4.56,-6.12) {\scalebox{0.674}{$\alpha_{3,2'}$}};
				\node[rotate=27] at (13.56,-10.80) {\scalebox{0.613}{$\alpha_{5,2'}$}};
				\node at (24.81,-32.92) {\scalebox{0.820}{$T'_{3}$}};
				\node at (-2.73,-27.98) {\scalebox{0.820}{$T'_{4}$}};
		\end{tikzpicture}}
		\caption{The two orders of a strip and its reflection in $5_{2+3}^{1}$ with the same outer zigzags.}
		\label{fig:unique-231}
	\end{figure}

	In Figure~\ref{fig:unique-231}, start at $\alpha_{3,1}$ of $T_1$ and match $l_{2,1}$ with $l_{1,2}$, placing $\alpha_{1,2}$ at $\alpha_{3,1}$. This gives $T_2$. At this vertex and at $\alpha_{5,2}$ take
	\[
	\alpha_{3,1}\cdots =\alpha_1\alpha_3\alpha_4 =\thick^{\alpha_2}\alpha_{3,1}^{\alpha_4} \thick^{\alpha_3}\alpha_{4,3}^{\alpha_5} \thick^{\alpha_5}\alpha_{1,2}^{\alpha_2}\thick,\qquad \cdots\alpha_{5,2} =\alpha_4\alpha_5^2 =\thick^{\alpha_4}\alpha_{5,3}^{\alpha_1} \thick^{\alpha_3}\alpha_{4,4}^{\alpha_5} \thick^{\alpha_4}\alpha_{5,2}^{\alpha_1}\thick.
	\]
	Matching $l_{3,1}$ with $l_{3,3}$ and then $l_{5,3}$ with $l_{3,4}$ gives $T_3,T_4$. Match $l_{5,1}$ with $l_{3,2'}$ so that $\alpha_{3,2'}$ meets $\alpha_{1,1}$. This gives $T'_2$. Matching $l_{1,2'}$ with $l_{2,1'}$ gives $T'_1$. Repeating the two AADs at $\alpha_{3,1'}$ and $\alpha_{5,2'}$ gives $T'_3,T'_4$. Then $l_{4,1}$ matches $l_{5,4'}$ and $l_{2,3}$ matches $l_{1,4'}$.
	
	Normalise the translation from $T_2$ to $T'_2$ to be $1$. Repeating these four tiles in both directions along this period leaves only two zigzags on the boundary. The translates of $l_{1,1},l_{2,2}$ form the upper zigzag, and those of $l_{1,3},l_{2,4}$ trace its translate by $-\tau$ in reverse. The two equal sides of each zigzag span one period, so its height is $\tfrac12|\cot\alpha_2|<\operatorname{Im}\tau$ by Appendix~\ref{sec:mod-23}. Thus the zigzags are disjoint. All other sides cancel in pairs, so the covering multiplicity increases from zero to one across the upper zigzag and returns to zero across the lower one. This gives a strip filled exactly once. Translating it by $-\tau$ gives $T''_1,\ldots,T''_4$. Repetition gives the periodic edge-to-edge tiling in Figure~\ref{fig:tilings} with $N=4$.
	
	Reflection in the vertical line through $\alpha_{2,1}$ preserves the upper zigzag and reverses the horizontal displacement of the lower one. Thus stacking a strip and its reflection in either order gives the same outer boundaries. Along $l_{1,1}$ the reflection replaces $\alpha_1$ by $\alpha_3$ at one end, so the two fillings are distinct for a generic $P$. Since $\alpha_2\ne\pi/2$, the zigzags prevent continuous sliding. The order in each pair can be chosen independently. Hence $\#\mathcal T(P)=2^{\aleph_0}$ by Lemma~\ref{lem:independent-choices}.
	
	\subsection{Uniqueness in \texorpdfstring{$5_{2+3}^{2}$}{5(2+3), case 2}}\label{app:count-232}
	
	In Appendix~\ref{sec:mod-23}, $l_1=l_2=l_3=l_4=1$, $\theta=\alpha_1$ and $\beta=\alpha_5$. The formulas extend analytically across $\theta=\pi/2$, where $\beta''=\sqrt2/36$ and $l_5=\sqrt8/3$. Thus generically $1,l_5$ are linearly independent over $\mathbb Q$ and $\beta$ is not affine in $\theta$. By Table~\ref{tab:avc-index},
	\[
	\mathrm{AVC}=\{\,(2,0,1,0,0),\ (0,0,0,1,2),\ (0,2,1,1,0)\,\}.
	\]
	There are no half vertices. Each full type has frequency $\tfrac12$ by~\eqref{eq:vertex-balance}. $l_5$ matches itself by reflection, since $\alpha_1,\alpha_5$ cannot meet. At $\alpha_4\alpha_5^2$, the two copies of $l_4$ in this mirror pair meet $l_3$ and $l_4$ of the tile supplying $\alpha_4$. We call the one whose $l_4$ meets $l_3$ the first tile of the pair.
	
	On the first tile, $\alpha_4$ therefore meets $\alpha_3$ at $S_4$, leaving two $\alpha_2$. Following $l_3$ gives $\alpha_1$ at $S_3$, since two $\alpha_3$ cannot meet. Thus $S_3$ has type $\alpha_1^2\alpha_3$ and $l_2$ meets $l_1$. With two $\alpha_2$ now at $S_2$, $l_1$ must meet $l_3$, giving $\alpha_3$ at $S_1$ and $\alpha_4$ at $S_2$.
	
	This leaves $l_2$ opposite $l_1$ of the other tile. Its $l_4$ meets $l_4$ in reverse, giving $\alpha_4\alpha_5^2$ at $S_4$. $l_3$ therefore meets $l_4$, giving $\alpha_4$ at $S_3$. Across $l_2$ we need $\alpha_2$ at $S_3$ and $\alpha_3$ at $S_2$, since $\alpha_1,\alpha_2$ cannot meet. Thus $l_2$ matches itself in reverse. The match on each unit side distinguishes the two tiles.
	
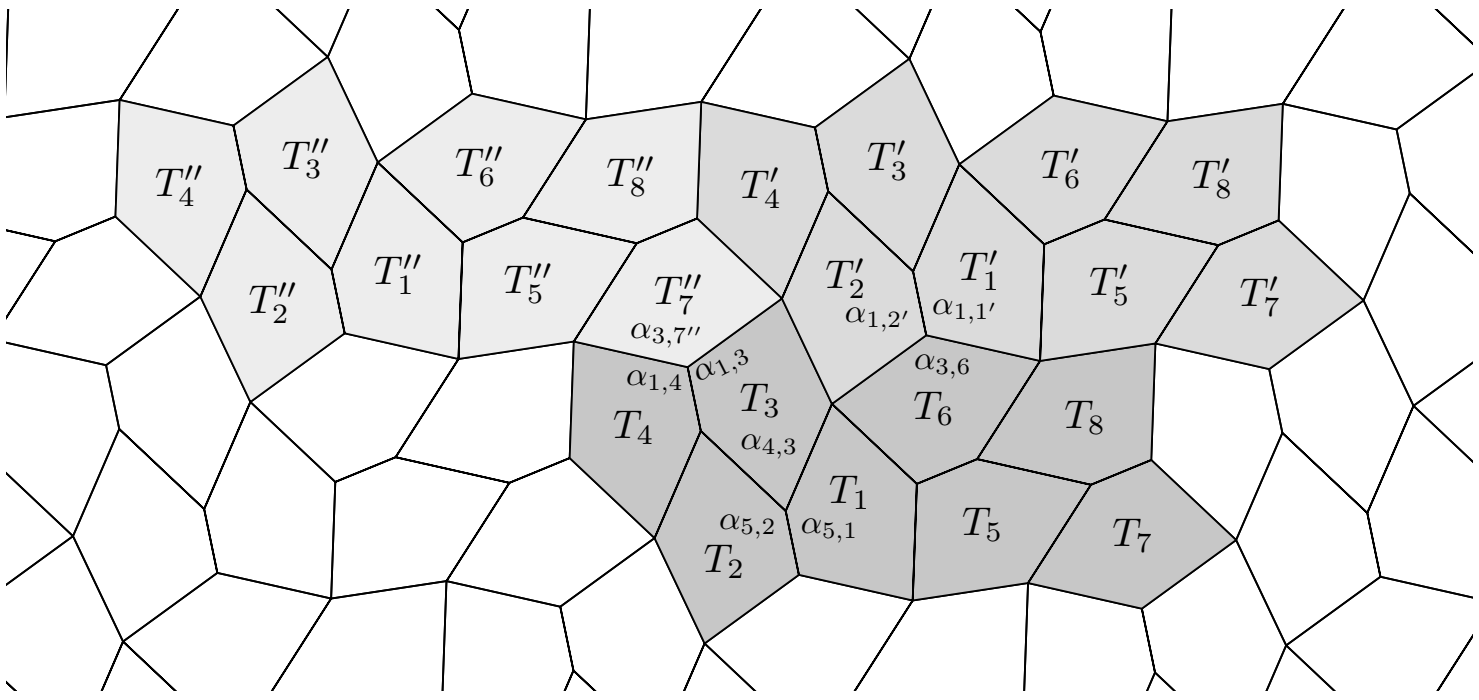
\begin{figure}[htbp]
		\centering
		\scalebox{0.89}{\begin{tikzpicture}[x=1pt,y=1pt,line width=.39pt,line join=round,line cap=round,every node/.style={inner sep=0pt,outer sep=0pt}]
				\clip (0,0) rectangle (310.00,144.00);
				\draw (17.66,-25.73)--(41.72,-31.15)--(42.60,-6.51)--(24.65,10.41)--(14.87,-12.23)--cycle
				(17.66,-25.73)--(-2.28,-40.24)--(-12.86,-17.96)--(-3.08,4.68)--(14.87,-12.23)--cycle
				(-5.87,18.18)--(14.07,32.69)--(24.65,10.41)--(14.87,-12.23)--(-3.08,4.68)--cycle
				(42.60,-6.51)--(24.65,10.41)--(44.59,24.92)--(68.65,19.50)--(55.35,-1.27)--cycle
				(92.16,-1.46)--(93.04,23.19)--(68.65,19.50)--(55.35,-1.27)--(79.41,-6.69)--cycle;
				\draw (-3.88,49.61)--(14.07,32.69)--(-5.87,18.18)--(-29.93,23.60)--(-16.63,44.37)--cycle
				(140.63,-26.14)--(164.69,-31.56)--(165.57,-6.91)--(147.62,10.00)--(137.84,-12.64)--cycle
				(140.63,-26.14)--(120.69,-40.65)--(110.11,-18.37)--(119.89,4.27)--(137.84,-12.64)--cycle
				(117.10,17.77)--(137.04,32.28)--(147.62,10.00)--(137.84,-12.64)--(119.89,4.27)--cycle
				(117.10,17.77)--(93.04,23.19)--(92.16,-1.46)--(110.11,-18.37)--(119.89,4.27)--cycle;
				\draw (165.57,-6.91)--(147.62,10.00)--(167.56,24.51)--(191.62,19.09)--(178.32,-1.68)--cycle
				(215.13,-1.87)--(216.01,22.78)--(191.62,19.09)--(178.32,-1.68)--(202.38,-7.10)--cycle
				(44.59,24.92)--(68.65,19.50)--(69.53,44.15)--(51.58,61.06)--(41.80,38.42)--cycle
				(44.59,24.92)--(24.65,10.41)--(14.07,32.69)--(23.85,55.34)--(41.80,38.42)--cycle
				(21.06,68.83)--(41.01,83.35)--(51.58,61.06)--(41.80,38.42)--(23.85,55.34)--cycle;
				\draw (21.06,68.83)--(-3.00,74.26)--(-3.88,49.61)--(14.07,32.69)--(23.85,55.34)--cycle
				(69.53,44.15)--(68.65,19.50)--(93.04,23.19)--(106.34,43.96)--(82.28,49.38)--cycle
				(69.53,44.15)--(51.58,61.06)--(71.52,75.58)--(95.59,70.15)--(82.28,49.38)--cycle
				(119.09,49.20)--(137.04,32.28)--(117.10,17.77)--(93.04,23.19)--(106.34,43.96)--cycle
				(119.09,49.20)--(119.97,73.85)--(95.59,70.15)--(82.28,49.38)--(106.34,43.96)--cycle;
				\draw (-26.50,95.21)--(-27.38,70.56)--(-3.00,74.26)--(10.31,95.02)--(-13.76,100.45)--cycle
				(23.05,100.26)--(41.01,83.35)--(21.06,68.83)--(-3.00,74.26)--(10.31,95.02)--cycle
				(23.05,100.26)--(23.94,124.91)--(-0.45,121.22)--(-13.76,100.45)--(10.31,95.02)--cycle
				(263.60,-26.55)--(287.66,-31.97)--(288.54,-7.32)--(270.59,9.59)--(260.81,-13.05)--cycle
				(263.60,-26.55)--(243.66,-41.06)--(233.08,-18.78)--(242.86,3.86)--(260.81,-13.05)--cycle;
				\draw (240.07,17.36)--(260.01,31.87)--(270.59,9.59)--(260.81,-13.05)--(242.86,3.86)--cycle
				(240.07,17.36)--(216.01,22.78)--(215.13,-1.87)--(233.08,-18.78)--(242.86,3.86)--cycle
				(288.54,-7.32)--(270.59,9.59)--(290.53,24.10)--(314.59,18.68)--(301.29,-2.09)--cycle
				(338.10,-2.28)--(338.98,22.37)--(314.59,18.68)--(301.29,-2.09)--(325.35,-7.51)--cycle
				(-24.51,126.64)--(-0.45,121.22)--(0.43,145.87)--(-17.52,162.78)--(-27.30,140.14)--cycle;
				\draw (0.43,145.87)--(-0.45,121.22)--(23.94,124.91)--(37.24,145.68)--(13.18,151.10)--cycle
				(49.99,150.91)--(67.94,134.00)--(48.00,119.49)--(23.94,124.91)--(37.24,145.68)--cycle
				(290.53,24.10)--(314.59,18.68)--(315.47,43.33)--(297.52,60.24)--(287.74,37.60)--cycle
				(290.53,24.10)--(270.59,9.59)--(260.01,31.87)--(269.79,54.52)--(287.74,37.60)--cycle
				(267.00,68.01)--(286.95,82.53)--(297.52,60.24)--(287.74,37.60)--(269.79,54.52)--cycle;
				\draw (267.00,68.01)--(242.94,73.44)--(242.06,48.79)--(260.01,31.87)--(269.79,54.52)--cycle
				(315.47,43.33)--(297.52,60.24)--(317.46,74.76)--(341.53,69.34)--(328.22,48.57)--cycle
				(98.46,126.23)--(122.52,120.81)--(123.40,145.46)--(105.45,162.37)--(95.67,139.73)--cycle
				(98.46,126.23)--(78.52,111.72)--(67.94,134.00)--(77.72,156.64)--(95.67,139.73)--cycle
				(74.93,170.14)--(94.87,184.65)--(105.45,162.37)--(95.67,139.73)--(77.72,156.64)--cycle;
				\draw (74.93,170.14)--(50.87,175.56)--(49.99,150.91)--(67.94,134.00)--(77.72,156.64)--cycle
				(123.40,145.46)--(122.52,120.81)--(146.91,124.50)--(160.21,145.27)--(136.15,150.69)--cycle
				(172.96,150.51)--(190.91,133.59)--(170.97,119.08)--(146.91,124.50)--(160.21,145.27)--cycle
				(317.46,74.76)--(297.52,60.24)--(286.95,82.53)--(296.72,105.17)--(314.68,88.26)--cycle
				(293.94,118.67)--(313.88,133.18)--(324.46,110.90)--(314.68,88.26)--(296.72,105.17)--cycle;
				\draw (293.94,118.67)--(269.88,124.09)--(268.99,99.44)--(286.95,82.53)--(296.72,105.17)--cycle
				(221.43,125.82)--(245.49,120.40)--(246.37,145.05)--(228.42,161.96)--(218.64,139.32)--cycle
				(221.43,125.82)--(201.49,111.31)--(190.91,133.59)--(200.69,156.23)--(218.64,139.32)--cycle
				(197.90,169.73)--(217.84,184.24)--(228.42,161.96)--(218.64,139.32)--(200.69,156.23)--cycle
				(197.90,169.73)--(173.84,175.15)--(172.96,150.51)--(190.91,133.59)--(200.69,156.23)--cycle;
				\draw (246.37,145.05)--(245.49,120.40)--(269.88,124.09)--(283.18,144.86)--(259.12,150.28)--cycle
				(295.93,150.10)--(313.88,133.18)--(293.94,118.67)--(269.88,124.09)--(283.18,144.86)--cycle
				(320.87,169.32)--(296.81,174.74)--(295.93,150.10)--(313.88,133.18)--(323.66,155.82)--cycle;
				\begin{scope}[shift={(0.00,0.00)}]
					\filldraw[fill=black!22] (167.56,24.51)--(191.62,19.09)--(192.50,43.74)--(174.55,60.65)--(164.77,38.01)--cycle
					(167.56,24.51)--(147.62,10.00)--(137.04,32.28)--(146.82,54.93)--(164.77,38.01)--cycle
					(144.03,68.42)--(163.98,82.94)--(174.55,60.65)--(164.77,38.01)--(146.82,54.93)--cycle
					(144.03,68.42)--(119.97,73.85)--(119.09,49.20)--(137.04,32.28)--(146.82,54.93)--cycle
					(192.50,43.74)--(191.62,19.09)--(216.01,22.78)--(229.31,43.55)--(205.25,48.98)--cycle
					(192.50,43.74)--(174.55,60.65)--(194.49,75.17)--(218.56,69.74)--(205.25,48.98)--cycle
					(242.06,48.79)--(260.01,31.87)--(240.07,17.36)--(216.01,22.78)--(229.31,43.55)--cycle
					(242.06,48.79)--(242.94,73.44)--(218.56,69.74)--(205.25,48.98)--(229.31,43.55)--cycle;
				\end{scope}
				\begin{scope}[shift={(26.93,50.65)}]
					\filldraw[fill=black!14] (167.56,24.51)--(191.62,19.09)--(192.50,43.74)--(174.55,60.65)--(164.77,38.01)--cycle
					(167.56,24.51)--(147.62,10.00)--(137.04,32.28)--(146.82,54.93)--(164.77,38.01)--cycle
					(144.03,68.42)--(163.98,82.94)--(174.55,60.65)--(164.77,38.01)--(146.82,54.93)--cycle
					(144.03,68.42)--(119.97,73.85)--(119.09,49.20)--(137.04,32.28)--(146.82,54.93)--cycle
					(192.50,43.74)--(191.62,19.09)--(216.01,22.78)--(229.31,43.55)--(205.25,48.98)--cycle
					(192.50,43.74)--(174.55,60.65)--(194.49,75.17)--(218.56,69.74)--(205.25,48.98)--cycle
					(242.06,48.79)--(260.01,31.87)--(240.07,17.36)--(216.01,22.78)--(229.31,43.55)--cycle
					(242.06,48.79)--(242.94,73.44)--(218.56,69.74)--(205.25,48.98)--(229.31,43.55)--cycle;
				\end{scope}
				\begin{scope}[shift={(-96.04,51.06)}]
					\filldraw[fill=black!7] (167.56,24.51)--(191.62,19.09)--(192.50,43.74)--(174.55,60.65)--(164.77,38.01)--cycle
					(167.56,24.51)--(147.62,10.00)--(137.04,32.28)--(146.82,54.93)--(164.77,38.01)--cycle
					(144.03,68.42)--(163.98,82.94)--(174.55,60.65)--(164.77,38.01)--(146.82,54.93)--cycle
					(144.03,68.42)--(119.97,73.85)--(119.09,49.20)--(137.04,32.28)--(146.82,54.93)--cycle
					(192.50,43.74)--(191.62,19.09)--(216.01,22.78)--(229.31,43.55)--(205.25,48.98)--cycle
					(192.50,43.74)--(174.55,60.65)--(194.49,75.17)--(218.56,69.74)--(205.25,48.98)--cycle
					(242.06,48.79)--(260.01,31.87)--(240.07,17.36)--(216.01,22.78)--(229.31,43.55)--cycle
					(242.06,48.79)--(242.94,73.44)--(218.56,69.74)--(205.25,48.98)--(229.31,43.55)--cycle;
				\end{scope}
				\node at (178.37,41.96) {\scalebox{0.848}{$T_{1}$}};
				\node at (174.04,33.92) {\scalebox{0.708}{$\alpha_{5,1}$}};
				\node at (151.87,27.30) {\scalebox{0.848}{$T_{2}$}};
				\node at (156.82,34.72) {\scalebox{0.708}{$\alpha_{5,2}$}};
				\node at (159.48,61.49) {\scalebox{0.848}{$T_{3}$}};
				\node at (161.33,51.61) {\scalebox{0.708}{$\alpha_{4,3}$}};
				\node[rotate=27] at (151.51,68.46) {\scalebox{0.708}{$\alpha_{1,3}$}};
				\node at (132.69,55.76) {\scalebox{0.848}{$T_{4}$}};
				\node at (137.11,65.10) {\scalebox{0.708}{$\alpha_{1,4}$}};
				\node at (206.45,35.16) {\scalebox{0.848}{$T_{5}$}};
				\node at (196.18,59.81) {\scalebox{0.848}{$T_{6}$}};
				\node at (198.03,68.46) {\scalebox{0.708}{$\alpha_{3,6}$}};
				\node at (238.26,32.81) {\scalebox{0.848}{$T_{7}$}};
				\node at (228.12,57.76) {\scalebox{0.848}{$T_{8}$}};
				\node at (205.91,88.90) {\scalebox{0.848}{$T'_{1}$}};
				\node at (202.82,80.25) {\scalebox{0.708}{$\alpha_{1,1'}$}};
				\node at (177.57,87.22) {\scalebox{0.848}{$T'_{2}$}};
				\node at (184.36,78.57) {\scalebox{0.708}{$\alpha_{1,2'}$}};
				\node at (186.41,112.14) {\scalebox{0.848}{$T'_{3}$}};
				\node at (159.62,106.41) {\scalebox{0.848}{$T'_{4}$}};
				\node at (233.38,85.81) {\scalebox{0.848}{$T'_{5}$}};
				\node at (223.11,110.46) {\scalebox{0.848}{$T'_{6}$}};
				\node at (265.19,83.46) {\scalebox{0.848}{$T'_{7}$}};
				\node at (255.05,108.41) {\scalebox{0.848}{$T'_{8}$}};
				\node at (82.94,88.07) {\scalebox{0.848}{$T''_{1}$}};
				\node at (56.45,82.07) {\scalebox{0.848}{$T''_{2}$}};
				\node at (63.44,112.55) {\scalebox{0.848}{$T''_{3}$}};
				\node at (36.65,106.82) {\scalebox{0.848}{$T''_{4}$}};
				\node at (110.41,86.22) {\scalebox{0.848}{$T''_{5}$}};
				\node at (100.14,110.87) {\scalebox{0.848}{$T''_{6}$}};
				\node at (142.22,83.87) {\scalebox{0.848}{$T''_{7}$}};
				\node at (139.75,75.18) {\scalebox{0.708}{$\alpha_{3,7''}$}};
				\node at (132.08,108.82) {\scalebox{0.848}{$T''_{8}$}};
		\end{tikzpicture}}
		\caption{A period of $8$ tiles and its two translates in $5_{2+3}^{2}$.}
		\label{fig:unique-232}
	\end{figure}

	In Figure~\ref{fig:unique-232}, take the first tile of any such pair as $T_1$. Matching $l_{5,1}$ with $l_{5,2}$ gives $T_2$. At $\alpha_{5,1}$ we have
	\[
	\alpha_{5,1}\cdots=\alpha_4\alpha_5^2 = \thick^{\alpha_4}\alpha_{5,1}^{\alpha_1} \thick^{\alpha_1}\alpha_{5,2}^{\alpha_4} \thick^{\alpha_5}\alpha_{4,3}^{\alpha_3}\thick.
	\]
	This determines $T_3$, and matching $l_{5,3}$ gives $T_4$. Matching $l_{2,1}$ with $l_{1,5}$ gives $T_5$, and matching $l_{5,5}$ gives $T_6$. Similarly, $l_{3,5}$ matches $l_{4,7}$, giving $T_7$, and matching $l_{5,7}$ gives $T_8$. At $\alpha_{3,6}$ we obtain
	\[
	\alpha_{3,6}\cdots=\alpha_1^2\alpha_3 =\thick^{\alpha_4}\alpha_{3,6}^{\alpha_2} \thick^{\alpha_2}\alpha_{1,2'}^{\alpha_5} \thick^{\alpha_5}\alpha_{1,1'}^{\alpha_2}\thick.
	\]
	Matching $l_{3,6}$ with $l_{1,1'}$ gives $T'_1$. Now $\alpha_{1,3}\alpha_{1,4}\cdots=\alpha_1^2\alpha_3$, so the remaining corner is $\alpha_{3,7''}$. Since $l_{4,3}$ meets $l_{4,2}$, $l_{1,3}$ must meet $l_{2,7''}$, giving $T''_7$. The same matches complete both translates along the independent periods of Appendix~\ref{sec:mod-23}. Repetition in both directions gives the periodic tiling in Figure~\ref{fig:tilings} with $N=8$. Hence $\#\mathcal T(P)=1$.
	
	\subsection{Uniqueness in \texorpdfstring{$5_{2+3}^{3}$}{5(2+3), case 3}}\label{app:count-233}
	
	In Appendix~\ref{sec:mod-23}, $(l_1,\ldots,l_5)=(1+t,1+t,1,t,1)$ with $t>t_*>1/2$. Thus $t$ is generically irrational. Eliminating $t$ gives
	\[
	\alpha_1=2\pi-\theta-2\arctan(2\sin\theta),\qquad \theta=\alpha_2=\alpha_5.
	\]
	Since $\alpha_1''(\pi/6)=4$, no further linear angle equation holds generically. By Table~\ref{tab:avc-index},
	\[
	\mathrm{AVC}=\{\,(1,0,1,0,0),\ (0,4,0,2,0),\ (0,3,0,2,1),\ (0,2,0,2,2),\ (0,1,0,2,3),\ (0,0,0,2,4)\,\}.
	\]
	
	At $\alpha_1\alpha_3$, the unit segments from each corner match those from the other. Mark the points at unit distance from $S_1$ on $l_1$ and from $S_3$ on $l_2$. Each mark faces a corner or a mark. At any other vertex an internal unit side at $\alpha_4$ or $\alpha_5$ ends at a full vertex. Since $t$ is irrational, the opposite chain consists of a single unit side. Thus $l_3$ at $\alpha_4$ matches $l_5$ at $\alpha_5$, and conversely, since equal labels would give two $\alpha_3$ or two $\alpha_1$ at the far end.
	
	At a cut away from the marks neither outer side is a unit side. Thus $\alpha_4,\alpha_5$ meet along their unit sides, leaving outer segments of length $t$ at $\alpha_2$ and on $l_4$. A cut on $l_1$ or $l_2$ puts its mark inside an outer segment, contradicting the unit matches. A cut on $l_4$ puts an endpoint inside the segment at $\alpha_2$, already excluded.
	
	At the mark on $l_1$ or $l_2$ the outer unit side ends at $\alpha_4$ or $\alpha_5$, respectively. Pairing the remaining unit sides forces $\alpha_2^2\alpha_4$ or $\alpha_4\alpha_5^2$, respectively. A cut $l_1$ therefore overlaps another $l_1$ for length $t$, since its $\alpha_2$ end faces a mark and only $l_1$ admits $\alpha_2$ at its mark. An uncut $l_1$ matches $l_2$ in reverse.
	
	At a full vertex other than $\alpha_1\alpha_3$, the two $\alpha_4$ require two $\alpha_5$, leaving two $\alpha_2$. At each $\alpha_2$, $l_1$ would have to match $l_2$ of the other $\alpha_2$, so the two corners would share both rays. Hence every $\alpha_2$ occurs at $\alpha_2^2\alpha_4$. At one $\alpha_2$, $l_1$ is outer and $l_2$ matches $l_1$ of the other $\alpha_2$, whose $l_2$ faces $l_4$. Thus exactly one of $l_1,l_2$ is cut on each tile. At $\alpha_4\alpha_5^2$ both internal rays join $\alpha_4$ to $\alpha_5$, since two $\alpha_5$ sharing $l_4$ would give two $\alpha_4$ together. Thus $\alpha_1\alpha_3$ and the half vertex $\alpha_2^2\alpha_4$ have frequencies $1$ and $\tfrac12$, respectively, by~\eqref{eq:vertex-balance}.
	
\begin{figure}[htbp]
		\centering
		\scalebox{0.89}{\begin{tikzpicture}[x=1pt,y=1pt,line width=.39pt,line join=round,line cap=round,every node/.style={inner sep=0pt,outer sep=0pt}]
				\clip (0,0) rectangle (351.81,153.00);
				\draw (10.11,-26.94)--(46.40,0.05)--(1.17,0.24)--(-7.03,-7.27)--(8.06,-37.87)--cycle
				(33.57,-43.32)--(46.40,0.05)--(10.11,-26.94)--(8.06,-37.87)--(38.48,-53.30)--cycle
				(1.17,0.24)--(-32.18,-30.32)--(-23.83,14.14)--(-14.91,20.77)--(12.29,0.19)--cycle
				(49.56,10.71)--(36.72,-32.66)--(73.02,-5.67)--(75.07,5.26)--(44.65,20.68)--cycle
				(73.02,-5.67)--(36.72,-32.66)--(81.95,-32.85)--(90.15,-25.34)--(75.07,5.26)--cycle;
				\draw (-12.72,47.91)--(-49.02,20.92)--(-3.79,20.73)--(4.41,28.24)--(-10.67,58.83)--cycle
				(-3.79,20.73)--(29.56,51.28)--(21.22,6.83)--(12.29,0.19)--(-14.91,20.77)--cycle
				(21.22,6.83)--(29.56,51.28)--(49.56,10.71)--(46.40,0.05)--(12.29,0.19)--cycle
				(132.44,-21.97)--(168.74,5.02)--(123.50,5.21)--(115.31,-2.30)--(130.39,-32.89)--cycle
				(155.90,-38.35)--(168.74,5.02)--(132.44,-21.97)--(130.39,-32.89)--(160.81,-48.32)--cycle;
				\draw (123.50,5.21)--(90.15,-25.34)--(98.50,19.12)--(107.42,25.75)--(134.62,5.17)--cycle
				(171.89,15.69)--(159.05,-27.68)--(195.35,-0.69)--(197.40,10.23)--(166.98,25.66)--cycle
				(98.50,19.12)--(90.15,-25.34)--(70.15,15.23)--(73.31,25.89)--(107.42,25.75)--cycle
				(195.35,-0.69)--(159.05,-27.68)--(204.28,-27.87)--(212.48,-20.36)--(197.40,10.23)--cycle
				(204.28,-27.87)--(237.64,2.68)--(229.29,-41.78)--(220.37,-48.41)--(193.16,-27.83)--cycle;
				\draw (229.29,-41.78)--(237.64,2.68)--(257.63,-37.89)--(254.48,-48.55)--(220.37,-48.41)--cycle
				(46.70,31.61)--(82.99,58.60)--(37.76,58.79)--(29.56,51.28)--(44.65,20.68)--cycle
				(70.15,15.23)--(82.99,58.60)--(46.70,31.61)--(44.65,20.68)--(75.07,5.26)--cycle
				(37.76,58.79)--(4.41,28.24)--(12.76,72.69)--(21.68,79.33)--(48.88,58.74)--cycle
				(86.15,69.26)--(73.31,25.89)--(109.61,52.88)--(111.66,63.81)--(81.23,79.24)--cycle;
				\draw (12.76,72.69)--(4.41,28.24)--(-15.59,68.81)--(-12.43,79.47)--(21.68,79.33)--cycle
				(109.61,52.88)--(73.31,25.89)--(118.54,25.70)--(126.74,33.21)--(111.66,63.81)--cycle
				(118.54,25.70)--(151.89,56.26)--(143.55,11.80)--(134.62,5.17)--(107.42,25.75)--cycle
				(143.55,11.80)--(151.89,56.26)--(171.89,15.69)--(168.74,5.02)--(134.62,5.17)--cycle
				(0.41,122.84)--(-12.43,79.47)--(23.86,106.46)--(25.92,117.39)--(-4.51,132.81)--cycle;
				\draw (23.86,106.46)--(-12.43,79.47)--(32.80,79.28)--(41.00,86.79)--(25.92,117.39)--cycle
				(32.80,79.28)--(66.15,109.83)--(57.80,65.38)--(48.88,58.74)--(21.68,79.33)--cycle
				(57.80,65.38)--(66.15,109.83)--(86.15,69.26)--(82.99,58.60)--(48.88,58.74)--cycle
				(-27.94,118.96)--(-19.59,163.41)--(0.41,122.84)--(-2.75,112.18)--(-36.86,112.32)--cycle
				(254.77,-16.99)--(291.07,10.00)--(245.83,10.19)--(237.64,2.68)--(252.72,-27.92)--cycle;
				\draw (278.23,-33.37)--(291.07,10.00)--(254.77,-16.99)--(252.72,-27.92)--(283.14,-43.34)--cycle
				(245.83,10.19)--(212.48,-20.36)--(220.83,24.09)--(229.75,30.73)--(256.95,10.14)--cycle
				(294.22,20.66)--(281.38,-22.71)--(317.68,4.28)--(319.73,15.21)--(289.31,30.64)--cycle
				(220.83,24.09)--(212.48,-20.36)--(192.48,20.21)--(195.64,30.87)--(229.75,30.73)--cycle
				(317.68,4.28)--(281.38,-22.71)--(326.61,-22.90)--(334.81,-15.39)--(319.73,15.21)--cycle;
				\draw (326.61,-22.90)--(359.97,7.65)--(351.62,-36.80)--(342.70,-43.43)--(315.49,-22.85)--cycle
				(-2.46,143.74)--(33.84,170.73)--(-11.39,170.92)--(-19.59,163.41)--(-4.51,132.81)--cycle
				(21.00,127.36)--(33.84,170.73)--(-2.46,143.74)--(-4.51,132.81)--(25.92,117.39)--cycle
				(37.00,181.39)--(24.16,138.02)--(60.45,165.01)--(62.50,175.94)--(32.08,191.37)--cycle
				(60.45,165.01)--(24.16,138.02)--(69.39,137.83)--(77.59,145.35)--(62.50,175.94)--cycle;
				\draw (69.39,137.83)--(102.74,168.39)--(94.39,123.93)--(85.47,117.30)--(58.27,137.88)--cycle
				(94.39,123.93)--(102.74,168.39)--(122.74,127.82)--(119.58,117.16)--(85.47,117.30)--cycle
				(368.17,15.17)--(334.81,-15.39)--(343.16,29.07)--(352.08,35.70)--(379.28,15.12)--cycle
				(343.16,29.07)--(334.81,-15.39)--(314.81,25.18)--(317.97,35.84)--(352.08,35.70)--cycle
				(291.36,41.56)--(327.65,68.55)--(282.42,68.74)--(274.22,61.23)--(289.31,30.64)--cycle;
				\draw (314.81,25.18)--(327.65,68.55)--(291.36,41.56)--(289.31,30.64)--(319.73,15.21)--cycle
				(282.42,68.74)--(249.07,38.19)--(257.42,82.64)--(266.34,89.28)--(293.54,68.70)--cycle
				(330.81,79.22)--(317.97,35.84)--(354.27,62.83)--(356.32,73.76)--(325.89,89.19)--cycle
				(257.42,82.64)--(249.07,38.19)--(229.07,78.76)--(232.23,89.42)--(266.34,89.28)--cycle
				(354.27,62.83)--(317.97,35.84)--(363.20,35.66)--(371.40,43.17)--(356.32,73.76)--cycle;
				\draw (119.87,148.72)--(156.17,175.71)--(110.94,175.90)--(102.74,168.39)--(117.82,137.79)--cycle
				(143.33,132.34)--(156.17,175.71)--(119.87,148.72)--(117.82,137.79)--(148.25,122.36)--cycle
				(110.94,175.90)--(77.59,145.35)--(85.93,189.80)--(94.86,196.43)--(122.06,175.85)--cycle
				(159.33,186.37)--(146.49,143.00)--(182.78,169.99)--(184.83,180.92)--(154.41,196.34)--cycle
				(85.93,189.80)--(77.59,145.35)--(57.59,185.92)--(60.74,196.58)--(94.86,196.43)--cycle;
				\draw (182.78,169.99)--(146.49,143.00)--(191.72,142.81)--(199.92,150.32)--(184.83,180.92)--cycle
				(191.72,142.81)--(225.07,173.36)--(216.72,128.91)--(207.80,122.27)--(180.60,142.86)--cycle
				(216.72,128.91)--(225.07,173.36)--(245.07,132.79)--(241.91,122.13)--(207.80,122.27)--cycle
				(379.75,87.62)--(371.40,43.17)--(351.40,83.74)--(354.56,94.40)--(388.67,94.26)--cycle
				(327.95,100.12)--(364.24,127.11)--(319.01,127.30)--(310.81,119.79)--(325.89,89.19)--cycle;
				\draw (351.40,83.74)--(364.24,127.11)--(327.95,100.12)--(325.89,89.19)--(356.32,73.76)--cycle
				(319.01,127.30)--(285.66,96.74)--(294.01,141.20)--(302.93,147.83)--(330.13,127.25)--cycle
				(294.01,141.20)--(285.66,96.74)--(265.66,137.31)--(268.82,147.98)--(302.93,147.83)--cycle
				(242.20,153.69)--(278.50,180.68)--(233.27,180.87)--(225.07,173.36)--(240.15,142.77)--cycle
				(265.66,137.31)--(278.50,180.68)--(242.20,153.69)--(240.15,142.77)--(270.58,127.34)--cycle;
				\draw (233.27,180.87)--(199.92,150.32)--(208.26,194.78)--(217.19,201.41)--(244.39,180.83)--cycle
				(281.66,191.35)--(268.82,147.98)--(305.11,174.97)--(307.17,185.89)--(276.74,201.32)--cycle
				(208.26,194.78)--(199.92,150.32)--(179.92,190.89)--(183.08,201.55)--(217.19,201.41)--cycle
				(305.11,174.97)--(268.82,147.98)--(314.05,147.79)--(322.25,155.30)--(307.17,185.89)--cycle
				(314.05,147.79)--(347.40,178.34)--(339.05,133.88)--(330.13,127.25)--(302.93,147.83)--cycle;
				\draw (339.05,133.88)--(347.40,178.34)--(367.40,137.77)--(364.24,127.11)--(330.13,127.25)--cycle;
				\begin{scope}[shift={(0.00,0.00)}]
					\filldraw[fill=black!22] (169.03,36.59)--(205.32,63.58)--(160.09,63.77)--(151.89,56.26)--(166.98,25.66)--cycle
					(192.48,20.21)--(205.32,63.58)--(169.03,36.59)--(166.98,25.66)--(197.40,10.23)--cycle
					(160.09,63.77)--(126.74,33.21)--(135.09,77.67)--(144.01,84.30)--(171.21,63.72)--cycle
					(208.48,74.24)--(195.64,30.87)--(231.94,57.86)--(233.99,68.79)--(203.56,84.21)--cycle
					(135.09,77.67)--(126.74,33.21)--(106.74,73.78)--(109.90,84.45)--(144.01,84.30)--cycle
					(231.94,57.86)--(195.64,30.87)--(240.87,30.68)--(249.07,38.19)--(233.99,68.79)--cycle
					(240.87,30.68)--(274.22,61.23)--(265.88,16.78)--(256.95,10.14)--(229.75,30.73)--cycle
					(265.88,16.78)--(274.22,61.23)--(294.22,20.66)--(291.07,10.00)--(256.95,10.14)--cycle;
				\end{scope}
				\begin{scope}[shift={(36.59,58.55)}]
					\filldraw[fill=black!14] (169.03,36.59)--(205.32,63.58)--(160.09,63.77)--(151.89,56.26)--(166.98,25.66)--cycle
					(192.48,20.21)--(205.32,63.58)--(169.03,36.59)--(166.98,25.66)--(197.40,10.23)--cycle
					(160.09,63.77)--(126.74,33.21)--(135.09,77.67)--(144.01,84.30)--(171.21,63.72)--cycle
					(208.48,74.24)--(195.64,30.87)--(231.94,57.86)--(233.99,68.79)--(203.56,84.21)--cycle
					(135.09,77.67)--(126.74,33.21)--(106.74,73.78)--(109.90,84.45)--(144.01,84.30)--cycle
					(231.94,57.86)--(195.64,30.87)--(240.87,30.68)--(249.07,38.19)--(233.99,68.79)--cycle
					(240.87,30.68)--(274.22,61.23)--(265.88,16.78)--(256.95,10.14)--(229.75,30.73)--cycle
					(265.88,16.78)--(274.22,61.23)--(294.22,20.66)--(291.07,10.00)--(256.95,10.14)--cycle;
				\end{scope}
				\begin{scope}[shift={(-85.74,53.58)}]
					\filldraw[fill=black!7] (169.03,36.59)--(205.32,63.58)--(160.09,63.77)--(151.89,56.26)--(166.98,25.66)--cycle
					(192.48,20.21)--(205.32,63.58)--(169.03,36.59)--(166.98,25.66)--(197.40,10.23)--cycle
					(160.09,63.77)--(126.74,33.21)--(135.09,77.67)--(144.01,84.30)--(171.21,63.72)--cycle
					(208.48,74.24)--(195.64,30.87)--(231.94,57.86)--(233.99,68.79)--(203.56,84.21)--cycle
					(135.09,77.67)--(126.74,33.21)--(106.74,73.78)--(109.90,84.45)--(144.01,84.30)--cycle
					(231.94,57.86)--(195.64,30.87)--(240.87,30.68)--(249.07,38.19)--(233.99,68.79)--cycle
					(240.87,30.68)--(274.22,61.23)--(265.88,16.78)--(256.95,10.14)--(229.75,30.73)--cycle
					(265.88,16.78)--(274.22,61.23)--(294.22,20.66)--(291.07,10.00)--(256.95,10.14)--cycle;
				\end{scope}
				\node at (168.58,51.62) {\scalebox{0.848}{$T_{1}$}};
				\node at (167.34,44.20) {\scalebox{0.708}{$\alpha_{1,1}$}};
				\node at (190.20,60.27) {\scalebox{0.708}{$\alpha_{2,1}$}};
				\node at (166.72,59.03) {\scalebox{0.708}{$\alpha_{3,1}$}};
				\node at (188.61,39.89) {\scalebox{0.848}{$T_{2}$}};
				\node[rotate=56] at (196.02,50.40) {\scalebox{0.708}{$\alpha_{2,2}$}};
				\node at (176.87,33.10) {\scalebox{0.708}{$\alpha_{3,2}$}};
				\node at (145.90,67.20) {\scalebox{0.848}{$T_{3}$}};
				\node at (144.05,75.94) {\scalebox{0.708}{$\alpha_{4,3}$}};
				\node at (217.89,63.00) {\scalebox{0.848}{$T_{4}$}};
				\node[rotate=-27] at (226.35,68.83) {\scalebox{0.708}{$\alpha_{4,4}$}};
				\node at (121.50,72.09) {\scalebox{0.820}{$T_{5}$}};
				\node[rotate=18.2] at (131.18,80.09) {\scalebox{0.617}{$\alpha_{5,5}$}};
				\node at (232.72,43.28) {\scalebox{0.820}{$T_{6}$}};
				\node[rotate=-82.2] at (235.82,55.42) {\scalebox{0.617}{$\alpha_{5,6}$}};
				\node at (255.09,27.44) {\scalebox{0.848}{$T_{7}$}};
				\node at (279.20,22.36) {\scalebox{0.848}{$T_{8}$}};
				\node at (205.17,110.17) {\scalebox{0.848}{$T'_{1}$}};
				\node at (218.69,91.27) {\scalebox{0.820}{$T'_{2}$}};
				\node[rotate=-45.3] at (222.95,79.94) {\scalebox{0.617}{$\alpha_{5,2'}$}};
				\node at (182.49,125.75) {\scalebox{0.848}{$T'_{3}$}};
				\node at (254.48,121.55) {\scalebox{0.848}{$T'_{4}$}};
				\node at (158.16,130.69) {\scalebox{0.848}{$T'_{5}$}};
				\node at (269.31,101.59) {\scalebox{0.848}{$T'_{6}$}};
				\node at (291.68,85.99) {\scalebox{0.848}{$T'_{7}$}};
				\node at (315.79,80.91) {\scalebox{0.848}{$T'_{8}$}};
				\node at (82.84,105.20) {\scalebox{0.848}{$T''_{1}$}};
				\node at (97.31,84.82) {\scalebox{0.848}{$T''_{2}$}};
				\node at (60.16,120.78) {\scalebox{0.848}{$T''_{3}$}};
				\node at (132.15,116.58) {\scalebox{0.848}{$T''_{4}$}};
				\node at (35.83,125.72) {\scalebox{0.848}{$T''_{5}$}};
				\node at (146.98,96.62) {\scalebox{0.848}{$T''_{6}$}};
				\node at (171.04,84.80) {\scalebox{0.820}{$T''_{7}$}};
				\node[rotate=-18.7] at (159.55,79.05) {\scalebox{0.617}{$\alpha_{5,7''}$}};
				\node at (193.46,78.41) {\scalebox{0.848}{$T''_{8}$}};
				\node at (196.55,69.14) {\scalebox{0.708}{$\alpha_{4,8''}$}};
		\end{tikzpicture}}
		\caption{A period of $8$ tiles and its two translates in $5_{2+3}^{3}$.}
		\label{fig:unique-233}
	\end{figure}
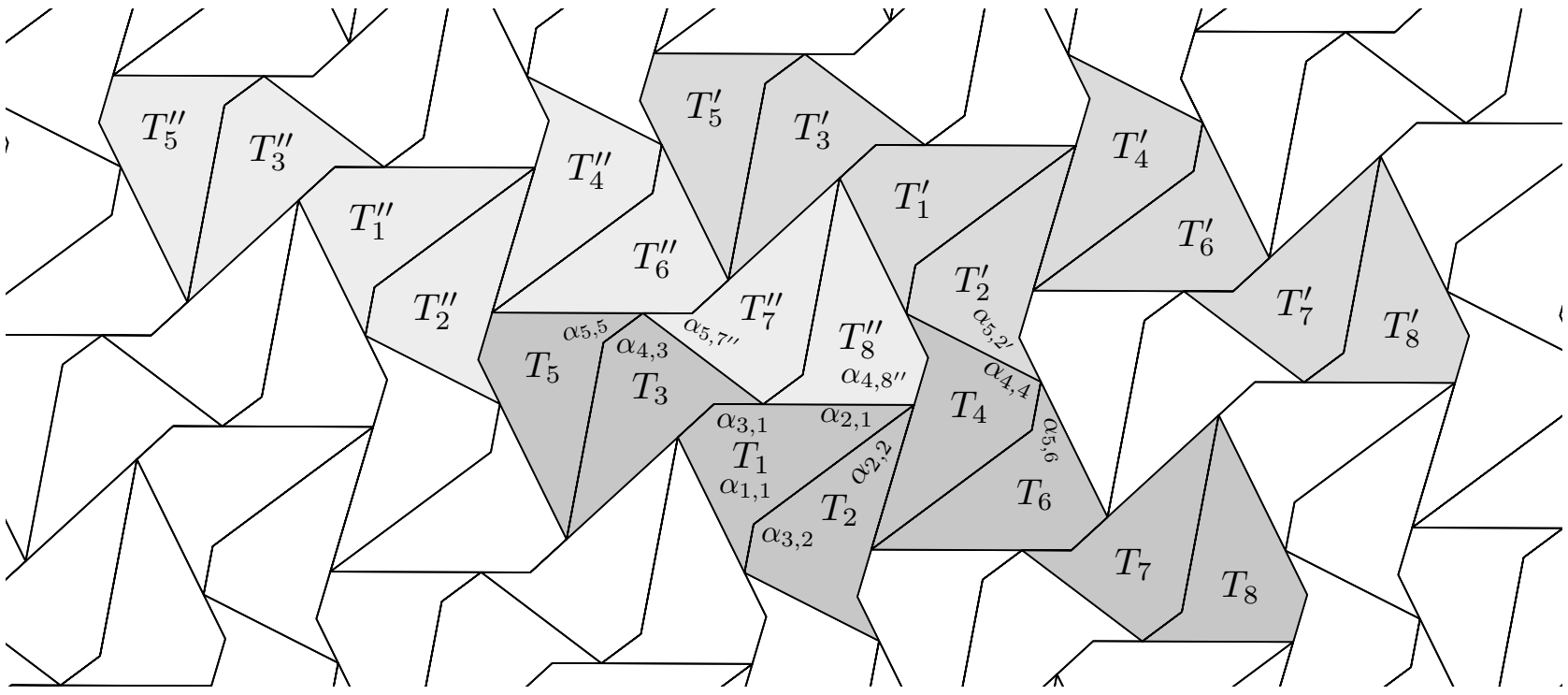

	In Figure~\ref{fig:unique-233}, at a half vertex $\alpha_2^2\alpha_4$ choose $T_1$ so that it supplies $\alpha_2$ and $l_{1,1}$ is uncut. Matching $l_{1,1}$ with $l_{2,2}$ gives $T_2$. At the other end we have
	\[
	\alpha_{1,1}\cdots=\alpha_1\alpha_3 = \thick^{\alpha_5}\alpha_{1,1}^{\alpha_2} \thick^{\alpha_2}\alpha_{3,2}^{\alpha_4}\thick.
	\]
	Since $l_{2,1}$ is cut, $l_{3,1}$ matches the unit segment of $l_{1,3}$, giving $T_3$. At $\alpha_{2,2}$ the outer side $l_{1,2}$ overlaps $l_{1,4}$ for length $t$, each ending at the mark of the other. This gives $T_4$. Matching the uncut $l_{2,3},l_{2,4}$ with $l_{1,5},l_{1,6}$ gives $T_5,T_6$. As before, $l_{3,6}$ lies along $l_{1,7}$, giving $T_7$, and matching $l_{2,7}$ with $l_{1,8}$ gives $T_8$.
	
	As $l_{3,4}$ matches $l_{5,6}$ and $l_{3,3}$ matches $l_{5,5}$, we obtain
	\[
	\begin{aligned}
		\alpha_{5,6}\alpha_{4,4}\cdots&=\alpha_4\alpha_5^2
		=\thick^{\alpha_4}\alpha_{5,6}^{\alpha_1}
		\thick^{\alpha_3}\alpha_{4,4}^{\alpha_5}
		\thick^{\alpha_4}\alpha_{5,2'}^{\alpha_1}\thick,\\
		\cdots\alpha_{4,3}\alpha_{5,5}&=\alpha_4\alpha_5^2
		=\thick^{\alpha_1}\alpha_{5,7''}^{\alpha_4}
		\thick^{\alpha_5}\alpha_{4,3}^{\alpha_3}
		\thick^{\alpha_1}\alpha_{5,5}^{\alpha_4}\thick.
	\end{aligned}
	\]
	Thus $l_{4,4}$ matches $l_{4,2'}$ and $l_{4,3}$ matches $l_{4,7''}$, giving $T'_2$ and $T''_7$. Matching $l_{2,7''}$ with $l_{1,8''}$ gives $T''_8$, completing the initial half vertex
	\[
	\alpha_{2,2}\alpha_{2,1}\cdots=\alpha_2^2\alpha_4
	=\thick^{\alpha_1}\alpha_{2,2}^{\alpha_3}
	\thick^{\alpha_1}\alpha_{2,1}^{\alpha_3}
	\thick^{\alpha_5}\alpha_{4,8''}^{\alpha_3}\thick.
	\]
	The same AADs determine the remaining tiles in each translate. The translations from $T_2$ to $T'_2$ and from $T_7$ to $T''_7$ are independent by Appendix~\ref{sec:mod-23}. Repetition in both directions gives the periodic tiling in Figure~\ref{fig:tilings} with $N=8$. Hence $\#\mathcal T(P)=1$.
	
	\subsection{Uniqueness in \texorpdfstring{$5_{2+3}^{4}$}{5(2+3), case 4}}\label{app:count-234}
	
	In Appendix~\ref{sec:mod-23}, $l_1=l_3=l_4=l_5=1$, $\theta=\alpha_5$ and $\gamma=\alpha_3$. At $\theta=3\pi/4$ we have $\gamma''=-4-2\sqrt2$ and $l_2=2/\sqrt{4-2\sqrt2}$. The formulas are analytic across the excluded angle. Thus generically $1,l_2$ are linearly independent over $\mathbb Q$ and $\gamma$ is not affine in $\theta$. By Table~\ref{tab:avc-index},
	\[
	\mathrm{AVC}=\{\,(1,0,2,0,0),\ (0,0,0,1,2),\ (1,2,0,1,0)\,\}.
	\]
	There are no half vertices. Each full type has frequency $\tfrac12$ by~\eqref{eq:vertex-balance}. $l_2$ matches itself by reflection, since $\alpha_2,\alpha_3$ cannot meet. At $\alpha_1\alpha_3^2$, the two copies of $l_3$ in this mirror pair meet $l_5$ and $l_1$ of the tile supplying $\alpha_1$. We call the one whose $l_3$ meets $l_5$ the first tile of the pair.
	
	For the first tile, $\alpha_4\alpha_5^2$ at $S_4$ forces $l_4$ to match itself in reverse. This leaves $\alpha_5$ at $S_5$, so $l_5$ meets $l_4$, since $\alpha_5,\alpha_1$ cannot meet at $S_1$. Thus $S_1$ has type $\alpha_1\alpha_2^2\alpha_4$. As $l_2$ is paired, across $l_1$ we get $\alpha_2$ at $S_1$ and $\alpha_1$ at $S_2$.
	
	For the other tile, $l_3$ meets $l_1$, giving $\alpha_2$ at $S_4$. Across $l_4$, another $\alpha_2$ would put $\alpha_1$ at $S_5$. Hence $\alpha_1$ occurs at $S_4$ and $l_4$ meets $l_5$. Across $l_5$ we now get $\alpha_4$ at $S_5$ and $\alpha_3$ at $S_1$. Thus $S_1$ has type $\alpha_1\alpha_3^2$ and $l_1$ meets $l_3$. The match on each unit side distinguishes the two tiles.
	
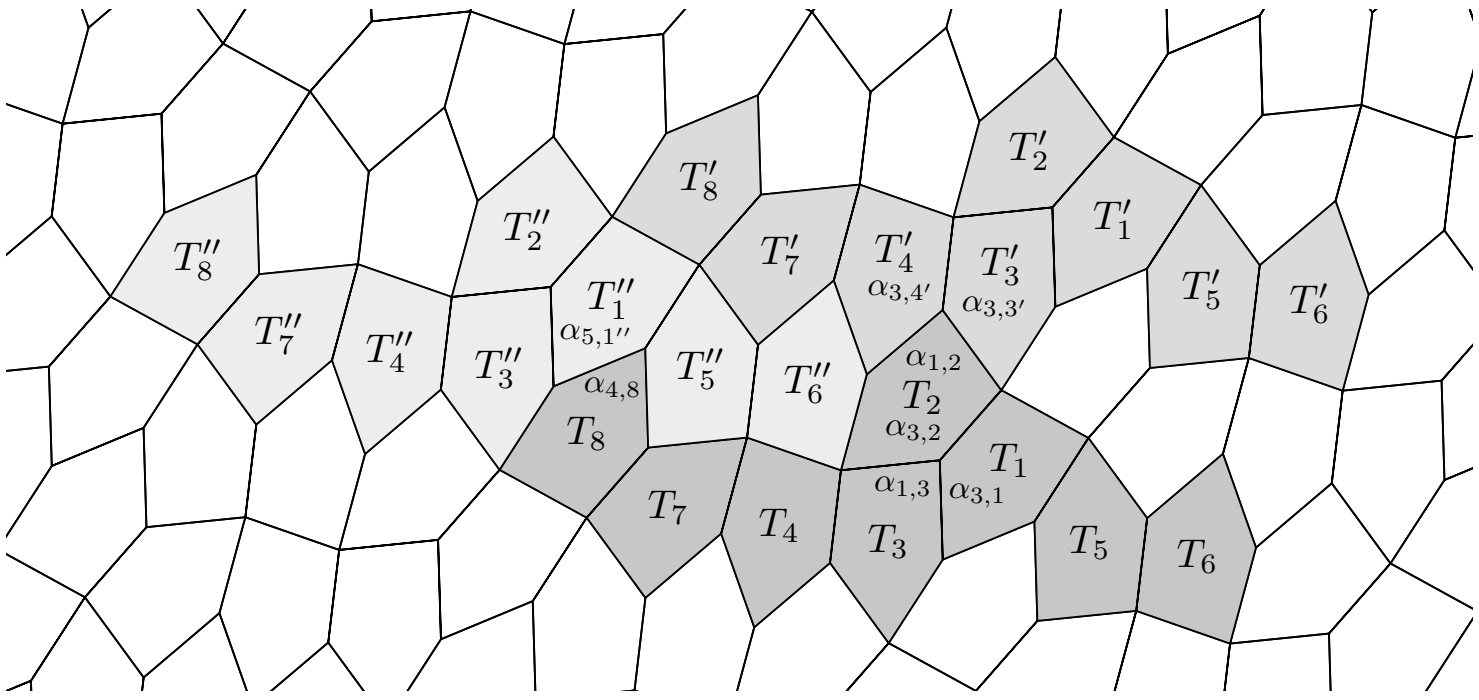
\begin{figure}[htbp]
		\centering
		\scalebox{0.89}{\begin{tikzpicture}[x=1pt,y=1pt,line width=.39pt,line join=round,line cap=round,every node/.style={inner sep=0pt,outer sep=0pt}]
				\clip (0,0) rectangle (310.00,144.00);
				\draw (68.04,10.22)--(80.46,-6.74)--(67.45,-21.55)--(46.54,-23.67)--(52.02,-3.38)--cycle
				(-25.64,-23.57)--(-7.21,-33.68)--(5.79,-18.87)--(5.18,2.14)--(-14.22,-5.92)--cycle
				(16.59,19.79)--(-1.83,29.90)--(-14.83,15.08)--(-14.22,-5.92)--(5.18,2.14)--cycle
				(5.79,-18.87)--(26.70,-16.75)--(29.01,2.83)--(16.59,19.79)--(5.18,2.14)--cycle
				(46.54,-23.67)--(26.70,-16.75)--(29.01,2.83)--(45.03,16.44)--(52.02,-3.38)--cycle;
				\draw (204.98,-0.01)--(186.55,10.10)--(173.55,-4.72)--(174.16,-25.72)--(193.57,-17.66)--cycle
				(174.14,27.06)--(186.55,10.10)--(173.55,-4.72)--(152.64,-6.84)--(158.12,13.45)--cycle
				(132.80,0.09)--(152.64,-6.84)--(150.33,-26.42)--(134.31,-40.02)--(127.32,-20.20)--cycle
				(111.30,-33.80)--(98.88,-16.85)--(111.89,-2.03)--(132.80,0.09)--(127.32,-20.20)--cycle
				(80.46,-6.74)--(98.88,-16.85)--(111.89,-2.03)--(111.28,18.98)--(91.87,10.91)--cycle;
				\draw (122.69,36.62)--(104.27,46.74)--(91.26,31.92)--(91.87,10.91)--(111.28,18.98)--cycle
				(91.85,63.69)--(104.27,46.74)--(91.26,31.92)--(70.35,29.80)--(75.83,50.09)--cycle
				(91.26,31.92)--(70.35,29.80)--(68.04,10.22)--(80.46,-6.74)--(91.87,10.91)--cycle
				(50.51,36.72)--(70.35,29.80)--(68.04,10.22)--(52.02,-3.38)--(45.03,16.44)--cycle
				(111.89,-2.03)--(132.80,0.09)--(135.11,19.67)--(122.69,36.62)--(111.28,18.98)--cycle;
				\draw (152.64,-6.84)--(132.80,0.09)--(135.11,19.67)--(151.12,33.27)--(158.12,13.45)--cycle
				(29.01,2.83)--(16.59,19.79)--(29.60,34.61)--(50.51,36.72)--(45.03,16.44)--cycle
				(-1.83,29.90)--(16.59,19.79)--(29.60,34.61)--(28.99,55.61)--(9.58,47.55)--cycle
				(40.40,73.26)--(21.98,83.37)--(8.97,68.56)--(9.58,47.55)--(28.99,55.61)--cycle
				(9.56,100.33)--(21.98,83.37)--(8.97,68.56)--(-11.94,66.44)--(-6.46,86.73)--cycle;
				\draw (8.97,68.56)--(-11.94,66.44)--(-14.24,46.86)--(-1.83,29.90)--(9.58,47.55)--cycle
				(29.60,34.61)--(50.51,36.72)--(52.82,56.30)--(40.40,73.26)--(28.99,55.61)--cycle
				(70.35,29.80)--(50.51,36.72)--(52.82,56.30)--(68.84,69.91)--(75.83,50.09)--cycle
				(311.07,16.82)--(292.65,26.94)--(279.64,12.12)--(280.25,-8.89)--(299.66,-0.83)--cycle
				(280.23,43.89)--(292.65,26.94)--(279.64,12.12)--(258.73,10.00)--(264.21,30.29)--cycle;
				\draw (279.64,12.12)--(258.73,10.00)--(256.43,-9.58)--(268.84,-26.54)--(280.25,-8.89)--cycle
				(238.89,16.92)--(258.73,10.00)--(256.43,-9.58)--(240.41,-23.18)--(233.41,-3.37)--cycle
				(300.27,-21.83)--(321.18,-19.71)--(323.49,-0.13)--(311.07,16.82)--(299.66,-0.83)--cycle
				(217.39,-16.97)--(204.98,-0.01)--(217.98,14.80)--(238.89,16.92)--(233.41,-3.37)--cycle
				(186.55,10.10)--(204.98,-0.01)--(217.98,14.80)--(217.37,35.81)--(197.97,27.75)--cycle;
				\draw (64.21,126.73)--(45.79,136.85)--(32.78,122.03)--(33.39,101.02)--(52.80,109.08)--cycle
				(33.37,153.80)--(45.79,136.85)--(32.78,122.03)--(11.87,119.91)--(17.35,140.20)--cycle
				(32.78,122.03)--(11.87,119.91)--(9.56,100.33)--(21.98,83.37)--(33.39,101.02)--cycle
				(-7.97,126.83)--(11.87,119.91)--(9.56,100.33)--(-6.46,86.73)--(-13.45,106.54)--cycle
				(53.41,88.08)--(74.32,90.20)--(76.62,109.78)--(64.21,126.73)--(52.80,109.08)--cycle;
				\draw (94.16,83.27)--(74.32,90.20)--(76.62,109.78)--(92.64,123.38)--(99.64,103.56)--cycle
				(11.87,119.91)--(-7.97,126.83)--(-5.66,146.41)--(10.36,160.02)--(17.35,140.20)--cycle
				(292.65,26.94)--(311.07,16.82)--(324.08,31.64)--(323.47,52.65)--(304.06,44.58)--cycle
				(334.88,70.29)--(316.46,80.41)--(303.45,65.59)--(304.06,44.58)--(323.47,52.65)--cycle
				(304.04,97.36)--(316.46,80.41)--(303.45,65.59)--(282.54,63.47)--(288.02,83.76)--cycle;
				\draw (303.45,65.59)--(282.54,63.47)--(280.23,43.89)--(292.65,26.94)--(304.06,44.58)--cycle
				(262.70,70.39)--(282.54,63.47)--(280.23,43.89)--(264.21,30.29)--(257.22,50.11)--cycle
				(241.20,36.50)--(228.78,53.46)--(241.79,68.28)--(262.70,70.39)--(257.22,50.11)--cycle
				(210.36,63.57)--(228.78,53.46)--(241.79,68.28)--(241.18,89.28)--(221.77,81.22)--cycle
				(170.30,143.57)--(151.88,153.68)--(138.87,138.86)--(139.49,117.86)--(158.89,125.92)--cycle;
				\draw (139.46,170.64)--(151.88,153.68)--(138.87,138.86)--(117.97,136.75)--(123.45,157.03)--cycle
				(138.87,138.86)--(117.97,136.75)--(115.66,117.16)--(128.07,100.21)--(139.49,117.86)--cycle
				(98.12,143.67)--(117.97,136.75)--(115.66,117.16)--(99.64,103.56)--(92.64,123.38)--cycle
				(159.50,104.91)--(180.41,107.03)--(182.72,126.61)--(170.30,143.57)--(158.89,125.92)--cycle
				(200.25,100.11)--(180.41,107.03)--(182.72,126.61)--(198.74,140.22)--(205.73,120.40)--cycle;
				\draw (76.62,109.78)--(64.21,126.73)--(77.22,141.55)--(98.12,143.67)--(92.64,123.38)--cycle
				(45.79,136.85)--(64.21,126.73)--(77.22,141.55)--(76.60,162.56)--(57.20,154.49)--cycle
				(56.59,175.50)--(35.68,173.38)--(33.37,153.80)--(45.79,136.85)--(57.20,154.49)--cycle
				(15.84,180.30)--(35.68,173.38)--(33.37,153.80)--(17.35,140.20)--(10.36,160.02)--cycle
				(77.22,141.55)--(98.12,143.67)--(100.43,163.25)--(88.02,180.20)--(76.60,162.56)--cycle;
				\draw (117.97,136.75)--(98.12,143.67)--(100.43,163.25)--(116.45,176.85)--(123.45,157.03)--cycle
				(327.85,150.84)--(340.26,133.88)--(327.26,119.06)--(306.35,116.94)--(311.83,137.23)--cycle
				(327.26,119.06)--(306.35,116.94)--(304.04,97.36)--(316.46,80.41)--(327.87,98.06)--cycle
				(286.51,123.87)--(306.35,116.94)--(304.04,97.36)--(288.02,83.76)--(281.03,103.58)--cycle
				(265.01,89.98)--(252.59,106.93)--(265.60,121.75)--(286.51,123.87)--(281.03,103.58)--cycle;
				\draw (234.17,117.04)--(252.59,106.93)--(265.60,121.75)--(264.99,142.76)--(245.58,134.69)--cycle
				(276.40,160.40)--(257.98,170.52)--(244.97,155.70)--(245.58,134.69)--(264.99,142.76)--cycle
				(244.97,155.70)--(224.06,153.58)--(221.75,134.00)--(234.17,117.04)--(245.58,134.69)--cycle
				(204.22,160.50)--(224.06,153.58)--(221.75,134.00)--(205.73,120.40)--(198.74,140.22)--cycle
				(265.60,121.75)--(286.51,123.87)--(288.81,143.45)--(276.40,160.40)--(264.99,142.76)--cycle;
				\draw (306.35,116.94)--(286.51,123.87)--(288.81,143.45)--(304.83,157.05)--(311.83,137.23)--cycle
				(182.72,126.61)--(170.30,143.57)--(183.31,158.39)--(204.22,160.50)--(198.74,140.22)--cycle
				(151.88,153.68)--(170.30,143.57)--(183.31,158.39)--(182.70,179.39)--(163.29,171.33)--cycle
				(310.31,177.34)--(330.16,170.42)--(327.85,150.84)--(311.83,137.23)--(304.83,157.05)--cycle
				(288.81,143.45)--(276.40,160.40)--(289.41,175.22)--(310.31,177.34)--(304.83,157.05)--cycle;
				\begin{scope}[shift={(0.00,0.00)}]
					\filldraw[fill=black!22] (228.78,53.46)--(210.36,63.57)--(197.35,48.75)--(197.97,27.75)--(217.37,35.81)--cycle
					(197.95,80.53)--(210.36,63.57)--(197.35,48.75)--(176.45,46.64)--(181.93,66.93)--cycle
					(197.35,48.75)--(176.45,46.64)--(174.14,27.06)--(186.55,10.10)--(197.97,27.75)--cycle
					(156.60,53.56)--(176.45,46.64)--(174.14,27.06)--(158.12,13.45)--(151.12,33.27)--cycle
					(217.98,14.80)--(238.89,16.92)--(241.20,36.50)--(228.78,53.46)--(217.37,35.81)--cycle
					(258.73,10.00)--(238.89,16.92)--(241.20,36.50)--(257.22,50.11)--(264.21,30.29)--cycle
					(135.11,19.67)--(122.69,36.62)--(135.70,51.44)--(156.60,53.56)--(151.12,33.27)--cycle
					(104.27,46.74)--(122.69,36.62)--(135.70,51.44)--(135.08,72.45)--(115.68,64.38)--cycle;
				\end{scope}
				\begin{scope}[shift={(23.81,53.47)}]
					\filldraw[fill=black!14] (228.78,53.46)--(210.36,63.57)--(197.35,48.75)--(197.97,27.75)--(217.37,35.81)--cycle
					(197.95,80.53)--(210.36,63.57)--(197.35,48.75)--(176.45,46.64)--(181.93,66.93)--cycle
					(197.35,48.75)--(176.45,46.64)--(174.14,27.06)--(186.55,10.10)--(197.97,27.75)--cycle
					(156.60,53.56)--(176.45,46.64)--(174.14,27.06)--(158.12,13.45)--(151.12,33.27)--cycle
					(217.98,14.80)--(238.89,16.92)--(241.20,36.50)--(228.78,53.46)--(217.37,35.81)--cycle
					(258.73,10.00)--(238.89,16.92)--(241.20,36.50)--(257.22,50.11)--(264.21,30.29)--cycle
					(135.11,19.67)--(122.69,36.62)--(135.70,51.44)--(156.60,53.56)--(151.12,33.27)--cycle
					(104.27,46.74)--(122.69,36.62)--(135.70,51.44)--(135.08,72.45)--(115.68,64.38)--cycle;
				\end{scope}
				\begin{scope}[shift={(-82.29,36.64)}]
					\filldraw[fill=black!7] (228.78,53.46)--(210.36,63.57)--(197.35,48.75)--(197.97,27.75)--(217.37,35.81)--cycle
					(197.95,80.53)--(210.36,63.57)--(197.35,48.75)--(176.45,46.64)--(181.93,66.93)--cycle
					(197.35,48.75)--(176.45,46.64)--(174.14,27.06)--(186.55,10.10)--(197.97,27.75)--cycle
					(156.60,53.56)--(176.45,46.64)--(174.14,27.06)--(158.12,13.45)--(151.12,33.27)--cycle
					(217.98,14.80)--(238.89,16.92)--(241.20,36.50)--(228.78,53.46)--(217.37,35.81)--cycle
					(258.73,10.00)--(238.89,16.92)--(241.20,36.50)--(257.22,50.11)--(264.21,30.29)--cycle
					(135.11,19.67)--(122.69,36.62)--(135.70,51.44)--(156.60,53.56)--(151.12,33.27)--cycle
					(104.27,46.74)--(122.69,36.62)--(135.70,51.44)--(135.08,72.45)--(115.68,64.38)--cycle;
				\end{scope}
				\node at (212.18,48.76) {\scalebox{0.848}{$T_{1}$}};
				\node at (205.38,41.35) {\scalebox{0.708}{$\alpha_{3,1}$}};
				\node at (193.75,62.09) {\scalebox{0.848}{$T_{2}$}};
				\node at (196.23,69.51) {\scalebox{0.708}{$\alpha_{1,2}$}};
				\node at (191.90,54.67) {\scalebox{0.708}{$\alpha_{3,2}$}};
				\node at (186.50,31.73) {\scalebox{0.848}{$T_{3}$}};
				\node at (189.59,42.85) {\scalebox{0.708}{$\alpha_{1,3}$}};
				\node at (163.48,35.08) {\scalebox{0.848}{$T_{4}$}};
				\node at (229.11,31.49) {\scalebox{0.848}{$T_{5}$}};
				\node at (251.87,28.54) {\scalebox{0.848}{$T_{6}$}};
				\node at (139.99,38.83) {\scalebox{0.848}{$T_{7}$}};
				\node at (122.81,54.54) {\scalebox{0.848}{$T_{8}$}};
				\node at (128.16,63.61) {\scalebox{0.708}{$\alpha_{4,8}$}};
				\node at (234.14,99.76) {\scalebox{0.848}{$T'_{1}$}};
				\node at (216.33,114.32) {\scalebox{0.848}{$T'_{2}$}};
				\node at (210.31,90.14) {\scalebox{0.848}{$T'_{3}$}};
				\node at (209.07,80.87) {\scalebox{0.708}{$\alpha_{3,3'}$}};
				\node at (187.91,92.88) {\scalebox{0.848}{$T'_{4}$}};
				\node at (189.14,84.22) {\scalebox{0.708}{$\alpha_{3,4'}$}};
				\node at (252.92,84.96) {\scalebox{0.848}{$T'_{5}$}};
				\node at (275.68,82.01) {\scalebox{0.848}{$T'_{6}$}};
				\node at (163.80,92.30) {\scalebox{0.848}{$T'_{7}$}};
				\node at (146.62,108.01) {\scalebox{0.848}{$T'_{8}$}};
				\node at (128.04,82.93) {\scalebox{0.848}{$T''_{1}$}};
				\node at (124.80,74.89) {\scalebox{0.708}{$\alpha_{5,1''}$}};
				\node at (110.23,97.49) {\scalebox{0.848}{$T''_{2}$}};
				\node at (104.21,68.37) {\scalebox{0.848}{$T''_{3}$}};
				\node at (81.19,71.72) {\scalebox{0.848}{$T''_{4}$}};
				\node at (146.82,68.13) {\scalebox{0.848}{$T''_{5}$}};
				\node at (169.58,65.18) {\scalebox{0.848}{$T''_{6}$}};
				\node at (57.70,75.47) {\scalebox{0.848}{$T''_{7}$}};
				\node at (40.52,91.18) {\scalebox{0.848}{$T''_{8}$}};
		\end{tikzpicture}}
		\caption{A period of $8$ tiles and its two translates in $5_{2+3}^{4}$.}
		\label{fig:unique-234}
	\end{figure}

	In Figure~\ref{fig:unique-234}, take the first tile of any such pair as $T_1$. Matching $l_{2,1}$ with $l_{2,2}$ gives $T_2$. At $\alpha_{3,1}$ we have
	\[
	\alpha_{3,1}\cdots=\alpha_1\alpha_3^2 = \thick^{\alpha_2}\alpha_{3,1}^{\alpha_4} \thick^{\alpha_5}\alpha_{1,3}^{\alpha_2} \thick^{\alpha_4}\alpha_{3,2}^{\alpha_2}\thick.
	\]
	This gives $T_3$, and matching $l_{2,3}$ gives $T_4$. Matching $l_{5,1}$ with $l_{4,5}$ and $l_{5,4}$ with $l_{4,7}$ gives $T_5$ and $T_7$, respectively. Matching $l_{2,5}$ and $l_{2,7}$ gives $T_6$ and $T_8$, respectively. At $\alpha_{1,2}$ we have
	\[
	\alpha_{1,2}\cdots=\alpha_1\alpha_3^2 =\thick^{\alpha_2}\alpha_{1,2}^{\alpha_5} \thick^{\alpha_4}\alpha_{3,4'}^{\alpha_2} \thick^{\alpha_2}\alpha_{3,3'}^{\alpha_4}\thick.
	\]
	Matching $l_{1,2}$ with $l_{3,3'}$ gives $T'_3$. Since $l_{4,7}$ meets $l_{5,4}$, $l_{3,7}$ meets $l_1$ and $l_{3,8}$ meets $l_5$. Thus $\alpha_{4,8}\cdots=\alpha_4\alpha_5^2$. Across $l_{4,8}$ we need $\alpha_{5,1''}$, and $\alpha_5$ cannot meet $\alpha_1$ at the far end. Hence $l_{4,8}$ matches $l_{4,1''}$ in reverse, giving $T''_1$. The same matches complete both translates along the independent periods of Appendix~\ref{sec:mod-23}. Repetition in both directions gives the periodic tiling in Figure~\ref{fig:tilings} with $N=8$. Hence $\#\mathcal T(P)=1$.
	
	\subsection{Uniqueness in \texorpdfstring{$5_{2+3}^{5}$}{5(2+3), case 5}}\label{app:count-235}
	
	In Appendix~\ref{sec:mod-23}, $l_1=l_3=l_5=1$ and $l_2=l_4$ has endpoint limits $\infty,0$ for $0<\theta=\alpha_1<\pi/3$, so $l_2$ is generically irrational. Since $\phi=\alpha_4$ satisfies $\phi''(\pi/6)=2$, Table~\ref{tab:avc-index} gives generically
	\[
	\mathrm{AVC}=\{\,(0,1,0,0,1),\ (2,0,1,0,1),\ (0,1,1,2,0),\ (2,0,2,2,0)\,\}.
	\]
	
	At the only candidate half vertex $\alpha_1\alpha_3\alpha_4$, an internal side at $\alpha_1$ meets $l_3$, since its far end and those of sides of length $l_2$ are full. If $\alpha_1$ were central, the outer sides would have length $l_2$ and full endpoints. Independence forces two sides of length $l_2$ on the opposite chain, with a joint at the proposed cut, a contradiction.
	
	Thus $\alpha_1$ is outer. Its unit side ends at a full vertex. The other outer side also ends at a full vertex unless it is $l_3$, which can continue only by another unit side at $\alpha_1$. Between successive common endpoints the chains with joints therefore have lengths $(1,1),(1,1,1)$ or $(1,l_2)$ up to reversal. By independence only $(1,l_2)$ opposite $(l_2,1)$ avoids coincident joints. The middle corner meets $\alpha_1$ along $l_3$, so its side of length $l_2$ faces the remaining $l_3$. If $l_2<1$, this cuts $l_3$ at a full corner. If $l_2>1$, the opposite orders require every cut one unit from the $\alpha_2$ or $\alpha_5$ end, whereas this match cuts one unit from the other end, forcing $l_2=2$. Hence no cuts occur.
	
	Two copies of $l_4$ cannot match since $\alpha_5$ meets neither $\alpha_5$ nor $\alpha_4$. Matching two copies of $l_2$ would force precisely this at $\alpha_2\alpha_3\alpha_4^2$. Thus $l_2$ matches $l_4$. At $\alpha_2\alpha_5$, $l_5$ matches $l_1$. At $\alpha_1^2\alpha_3\alpha_5$, $l_5$ at $\alpha_5$ matches $l_5$ at $\alpha_1$, since matching $l_1$ would put $\alpha_1$ with $\alpha_2$. The two $\alpha_1$ then meet along $l_1$ and $l_5$, leaving $l_1$ against $l_3$.
	
	At $\alpha_1^2\alpha_3^2\alpha_4^2$ each $\alpha_1$ would therefore meet the other along $l_5$ against $l_1$, impossible on both rays. At $\alpha_2\alpha_3\alpha_4^2$, $l_1$ meets $l_3$ at $\alpha_4$, since meeting it at $\alpha_3$ would put $\alpha_1$ with $\alpha_4$. The other two copies of $l_3$ match in reverse. At the $\alpha_1$ end of $l_5$, a match with $l_1$ or $l_5$ forces $l_1$ against $l_3$ or $l_5$, respectively. Thus exactly one of $\alpha_2,\alpha_5$ per tile occurs at $\alpha_2\alpha_5$, of frequency $\tfrac12$. The far end of $l_2$ now determines the match of $l_3$ as well.
	
\begin{figure}[htbp]
		\centering
		\scalebox{0.93}{\begin{tikzpicture}[x=1pt,y=1pt,line width=.39pt,line join=round,line cap=round,every node/.style={inner sep=0pt,outer sep=0pt}]
				\clip (0,0) rectangle (310.00,144.00);
				\draw (45.716,-44.875)--(48.335,-19.954)--(32.836,8.115)--(10.498,-3.239)--(36.914,-21.414)--cycle
				(10.349,19.173)--(35.407,19.339)--(61.823,1.165)--(48.335,-19.954)--(32.836,8.115)--cycle
				(99.810,-37.962)--(74.752,-38.128)--(48.335,-19.954)--(61.823,1.165)--(77.323,-26.904)--cycle
				(32.836,8.115)--(10.498,-3.239)--(-21.258,1.203)--(-18.638,26.124)--(7.778,7.949)--cycle
				(32.836,8.115)--(7.778,7.949)--(-18.638,26.124)--(-5.151,47.242)--(10.349,19.173)--cycle;
				\draw (149.782,-37.040)--(152.401,-12.119)--(136.901,15.951)--(114.563,4.596)--(140.979,-13.578)--cycle
				(149.782,-37.040)--(140.979,-13.578)--(114.563,4.596)--(99.661,-15.550)--(131.416,-19.992)--cycle
				(114.415,27.008)--(139.473,27.174)--(165.889,9.000)--(152.401,-12.119)--(136.901,15.951)--cycle
				(64.443,26.086)--(73.245,2.624)--(99.661,-15.550)--(114.563,4.596)--(82.808,9.038)--cycle
				(203.875,-30.127)--(178.817,-30.293)--(152.401,-12.119)--(165.889,9.000)--(181.389,-19.069)--cycle;
				\draw (64.443,26.086)--(61.823,1.165)--(77.323,-26.904)--(99.661,-15.550)--(73.245,2.624)--cycle
				(82.808,9.038)--(85.427,33.959)--(69.928,62.028)--(47.589,50.674)--(74.006,32.499)--cycle
				(82.808,9.038)--(74.006,32.499)--(47.589,50.674)--(32.687,30.528)--(64.443,26.086)--cycle
				(136.901,15.951)--(114.563,4.596)--(82.808,9.038)--(85.427,33.959)--(111.843,15.785)--cycle
				(47.441,73.086)--(72.499,73.252)--(98.915,55.078)--(85.427,33.959)--(69.928,62.028)--cycle;
				\draw (-2.531,72.164)--(6.271,48.702)--(32.687,30.528)--(47.589,50.674)--(15.834,55.115)--cycle
				(10.349,19.173)--(32.687,30.528)--(64.443,26.086)--(61.823,1.165)--(35.407,19.339)--cycle
				(136.901,15.951)--(111.843,15.785)--(85.427,33.959)--(98.915,55.078)--(114.415,27.008)--cycle
				(-2.531,72.164)--(-5.151,47.242)--(10.349,19.173)--(32.687,30.528)--(6.271,48.702)--cycle
				(15.834,55.115)--(18.453,80.037)--(2.954,108.106)--(-19.384,96.751)--(7.032,78.577)--cycle;
				\draw (15.834,55.115)--(7.032,78.577)--(-19.384,96.751)--(-34.286,76.605)--(-2.531,72.164)--cycle
				(69.928,62.028)--(47.589,50.674)--(15.834,55.115)--(18.453,80.037)--(44.870,61.862)--cycle
				(-19.533,119.164)--(5.525,119.330)--(31.941,101.155)--(18.453,80.037)--(2.954,108.106)--cycle
				(69.928,62.028)--(44.870,61.862)--(18.453,80.037)--(31.941,101.155)--(47.441,73.086)--cycle
				(2.954,108.106)--(-19.384,96.751)--(-51.140,101.193)--(-48.520,126.114)--(-22.104,107.940)--cycle;
				\draw (2.954,108.106)--(-22.104,107.940)--(-48.520,126.114)--(-35.033,147.233)--(-19.533,119.164)--cycle
				(253.847,-29.205)--(256.467,-4.284)--(240.967,23.786)--(218.629,12.431)--(245.045,-5.743)--cycle
				(253.847,-29.205)--(245.045,-5.743)--(218.629,12.431)--(203.727,-7.715)--(235.482,-12.157)--cycle
				(218.480,34.844)--(243.538,35.009)--(269.954,16.835)--(256.467,-4.284)--(240.967,23.786)--cycle
				(168.508,33.921)--(177.310,10.460)--(203.727,-7.715)--(218.629,12.431)--(186.873,16.873)--cycle;
				\draw (307.941,-22.292)--(282.883,-22.458)--(256.467,-4.284)--(269.954,16.835)--(285.454,-11.234)--cycle
				(168.508,33.921)--(165.889,9.000)--(181.389,-19.069)--(203.727,-7.715)--(177.310,10.460)--cycle
				(52.926,109.028)--(55.545,133.949)--(40.046,162.019)--(17.707,150.664)--(44.124,132.490)--cycle
				(52.926,109.028)--(44.124,132.490)--(17.707,150.664)--(2.805,130.518)--(34.561,126.076)--cycle
				(107.019,115.941)--(84.681,104.586)--(52.926,109.028)--(55.545,133.949)--(81.962,115.775)--cycle;
				\draw (17.559,173.077)--(42.617,173.242)--(69.033,155.068)--(55.545,133.949)--(40.046,162.019)--cycle
				(-32.413,172.154)--(-23.611,148.693)--(2.805,130.518)--(17.707,150.664)--(-14.048,155.106)--cycle
				(-19.533,119.164)--(2.805,130.518)--(34.561,126.076)--(31.941,101.155)--(5.525,119.330)--cycle
				(107.019,115.941)--(81.962,115.775)--(55.545,133.949)--(69.033,155.068)--(84.533,126.999)--cycle
				(-32.413,172.154)--(-35.033,147.233)--(-19.533,119.164)--(2.805,130.518)--(-23.611,148.693)--cycle;
				\draw (357.913,-21.369)--(349.111,2.092)--(322.694,20.266)--(307.792,0.121)--(339.548,-4.321)--cycle
				(272.574,41.756)--(281.376,18.295)--(307.792,0.121)--(322.694,20.266)--(290.939,24.708)--cycle
				(285.454,-11.234)--(307.792,0.121)--(339.548,-4.321)--(336.928,-29.242)--(310.512,-11.068)--cycle
				(272.574,41.756)--(269.954,16.835)--(285.454,-11.234)--(307.792,0.121)--(281.376,18.295)--cycle
				(290.939,24.708)--(293.558,49.629)--(278.059,77.699)--(255.721,66.344)--(282.137,48.170)--cycle;
				\draw (290.939,24.708)--(282.137,48.170)--(255.721,66.344)--(240.819,46.198)--(272.574,41.756)--cycle
				(345.033,31.621)--(322.694,20.266)--(290.939,24.708)--(293.558,49.629)--(319.975,31.455)--cycle
				(255.572,88.756)--(280.630,88.922)--(307.046,70.748)--(293.558,49.629)--(278.059,77.699)--cycle
				(205.600,87.834)--(214.402,64.372)--(240.819,46.198)--(255.721,66.344)--(223.965,70.786)--cycle
				(218.480,34.844)--(240.819,46.198)--(272.574,41.756)--(269.954,16.835)--(243.538,35.009)--cycle;
				\draw (345.033,31.621)--(319.975,31.455)--(293.558,49.629)--(307.046,70.748)--(322.546,42.679)--cycle
				(205.600,87.834)--(202.981,62.913)--(218.480,34.844)--(240.819,46.198)--(214.402,64.372)--cycle
				(156.991,116.864)--(159.611,141.785)--(144.111,169.854)--(121.773,158.499)--(148.189,140.325)--cycle
				(156.991,116.864)--(148.189,140.325)--(121.773,158.499)--(106.871,138.353)--(138.626,133.912)--cycle
				(211.085,123.776)--(188.747,112.422)--(156.991,116.864)--(159.611,141.785)--(186.027,123.610)--cycle;
				\draw (121.625,180.912)--(146.682,181.078)--(173.099,162.903)--(159.611,141.785)--(144.111,169.854)--cycle
				(71.652,179.989)--(80.455,156.528)--(106.871,138.353)--(121.773,158.499)--(90.018,162.941)--cycle
				(84.533,126.999)--(106.871,138.353)--(138.626,133.912)--(136.007,108.991)--(109.591,127.165)--cycle
				(211.085,123.776)--(186.027,123.610)--(159.611,141.785)--(173.099,162.903)--(188.598,134.834)--cycle
				(71.652,179.989)--(69.033,155.068)--(84.533,126.999)--(106.871,138.353)--(80.455,156.528)--cycle;
				\draw (309.666,95.669)--(318.468,72.208)--(344.884,54.033)--(359.786,74.179)--(328.031,78.621)--cycle
				(309.666,95.669)--(307.046,70.748)--(322.546,42.679)--(344.884,54.033)--(318.468,72.208)--cycle
				(328.031,78.621)--(330.650,103.542)--(315.151,131.611)--(292.812,120.257)--(319.229,102.083)--cycle
				(328.031,78.621)--(319.229,102.083)--(292.812,120.257)--(277.910,100.111)--(309.666,95.669)--cycle
				(292.664,142.669)--(317.722,142.835)--(344.138,124.661)--(330.650,103.542)--(315.151,131.611)--cycle;
				\draw (242.692,141.747)--(251.494,118.285)--(277.910,100.111)--(292.812,120.257)--(261.057,124.699)--cycle
				(255.572,88.756)--(277.910,100.111)--(309.666,95.669)--(307.046,70.748)--(280.630,88.922)--cycle
				(242.692,141.747)--(240.072,116.826)--(255.572,88.756)--(277.910,100.111)--(251.494,118.285)--cycle
				(261.057,124.699)--(263.676,149.620)--(248.177,177.689)--(225.839,166.335)--(252.255,148.160)--cycle
				(261.057,124.699)--(252.255,148.160)--(225.839,166.335)--(210.937,146.189)--(242.692,141.747)--cycle;
				\draw (315.151,131.611)--(292.812,120.257)--(261.057,124.699)--(263.676,149.620)--(290.093,131.446)--cycle
				(188.598,134.834)--(210.937,146.189)--(242.692,141.747)--(240.072,116.826)--(213.656,135.000)--cycle
				(315.151,131.611)--(290.093,131.446)--(263.676,149.620)--(277.164,170.739)--(292.664,142.669)--cycle
				(175.718,187.824)--(173.099,162.903)--(188.598,134.834)--(210.937,146.189)--(184.520,164.363)--cycle
				(292.664,142.669)--(315.002,154.024)--(346.757,149.582)--(344.138,124.661)--(317.722,142.835)--cycle;
				\draw (279.784,195.660)--(277.164,170.739)--(292.664,142.669)--(315.002,154.024)--(288.586,172.198)--cycle;
				\begin{scope}[shift={(0.000,0.000)}]
					\filldraw[fill=black!22] (186.873,16.873)--(189.493,41.794)--(173.993,69.863)--(151.655,58.509)--(178.071,40.335)--cycle
					(186.873,16.873)--(178.071,40.335)--(151.655,58.509)--(136.753,38.363)--(168.508,33.921)--cycle
					(240.967,23.786)--(218.629,12.431)--(186.873,16.873)--(189.493,41.794)--(215.909,23.620)--cycle
					(151.507,80.921)--(176.564,81.087)--(202.981,62.913)--(189.493,41.794)--(173.993,69.863)--cycle
					(101.534,79.999)--(110.337,56.537)--(136.753,38.363)--(151.655,58.509)--(119.900,62.951)--cycle
					(114.415,27.008)--(136.753,38.363)--(168.508,33.921)--(165.889,9.000)--(139.473,27.174)--cycle
					(240.967,23.786)--(215.909,23.620)--(189.493,41.794)--(202.981,62.913)--(218.480,34.844)--cycle
					(101.534,79.999)--(98.915,55.078)--(114.415,27.008)--(136.753,38.363)--(110.337,56.537)--cycle;
				\end{scope}
				\begin{scope}[shift={(37.092,53.913)}]
					\filldraw[fill=black!14] (186.873,16.873)--(189.493,41.794)--(173.993,69.863)--(151.655,58.509)--(178.071,40.335)--cycle
					(186.873,16.873)--(178.071,40.335)--(151.655,58.509)--(136.753,38.363)--(168.508,33.921)--cycle
					(240.967,23.786)--(218.629,12.431)--(186.873,16.873)--(189.493,41.794)--(215.909,23.620)--cycle
					(151.507,80.921)--(176.564,81.087)--(202.981,62.913)--(189.493,41.794)--(173.993,69.863)--cycle
					(101.534,79.999)--(110.337,56.537)--(136.753,38.363)--(151.655,58.509)--(119.900,62.951)--cycle
					(114.415,27.008)--(136.753,38.363)--(168.508,33.921)--(165.889,9.000)--(139.473,27.174)--cycle
					(240.967,23.786)--(215.909,23.620)--(189.493,41.794)--(202.981,62.913)--(218.480,34.844)--cycle
					(101.534,79.999)--(98.915,55.078)--(114.415,27.008)--(136.753,38.363)--(110.337,56.537)--cycle;
				\end{scope}
				\begin{scope}[shift={(-66.974,46.078)}]
					\filldraw[fill=black!7] (186.873,16.873)--(189.493,41.794)--(173.993,69.863)--(151.655,58.509)--(178.071,40.335)--cycle
					(186.873,16.873)--(178.071,40.335)--(151.655,58.509)--(136.753,38.363)--(168.508,33.921)--cycle
					(240.967,23.786)--(218.629,12.431)--(186.873,16.873)--(189.493,41.794)--(215.909,23.620)--cycle
					(151.507,80.921)--(176.564,81.087)--(202.981,62.913)--(189.493,41.794)--(173.993,69.863)--cycle
					(101.534,79.999)--(110.337,56.537)--(136.753,38.363)--(151.655,58.509)--(119.900,62.951)--cycle
					(114.415,27.008)--(136.753,38.363)--(168.508,33.921)--(165.889,9.000)--(139.473,27.174)--cycle
					(240.967,23.786)--(215.909,23.620)--(189.493,41.794)--(202.981,62.913)--(218.480,34.844)--cycle
					(101.534,79.999)--(98.915,55.078)--(114.415,27.008)--(136.753,38.363)--(110.337,56.537)--cycle;
				\end{scope}
				\node at (171.76,55.31) {\scalebox{0.812}{$T_{1}$}};
				\node at (177.68,48.22) {\scalebox{0.677}{$\alpha_{5,1}$}};
				\node at (159.23,43.49) {\scalebox{0.812}{$T_{2}$}};
				\node at (171.65,37.57) {\scalebox{0.677}{$\alpha_{2,2}$}};
				\node at (206.98,21.30) {\scalebox{0.812}{$T_{3}$}};
				\node at (182.85,68.41) {\scalebox{0.812}{$T_{4}$}};
				\node at (171.61,77.28) {\scalebox{0.677}{$\alpha_{2,4}$}};
				\node at (132.88,51.97) {\scalebox{0.812}{$T_{5}$}};
				\node at (121.05,57.88) {\scalebox{0.677}{$\alpha_{5,5}$}};
				\node at (148.12,29.70) {\scalebox{0.812}{$T_{6}$}};
				\node at (209.01,37.22) {\scalebox{0.812}{$T_{7}$}};
				\node at (112.52,45.93) {\scalebox{0.812}{$T_{8}$}};
				\node at (212.99,104.50) {\scalebox{0.812}{$T'_{1}$}};
				\node at (199.27,96.22) {\scalebox{0.812}{$T'_{2}$}};
				\node at (242.30,75.81) {\scalebox{0.812}{$T'_{3}$}};
				\node at (221.13,120.55) {\scalebox{0.812}{$T'_{4}$}};
				\node at (164.06,108.24) {\scalebox{0.812}{$T'_{5}$}};
				\node at (188.17,82.43) {\scalebox{0.812}{$T'_{6}$}};
				\node at (176.35,85.39) {\scalebox{0.677}{$\alpha_{5,6'}$}};
				\node at (246.10,91.13) {\scalebox{0.812}{$T'_{7}$}};
				\node at (149.61,99.85) {\scalebox{0.812}{$T'_{8}$}};
				\node at (107.75,98.43) {\scalebox{0.812}{$T''_{1}$}};
				\node at (94.62,88.38) {\scalebox{0.812}{$T''_{2}$}};
				\node at (137.05,68.56) {\scalebox{0.812}{$T''_{3}$}};
				\node at (118.83,110.94) {\scalebox{0.812}{$T''_{4}$}};
				\node at (59.40,101.00) {\scalebox{0.812}{$T''_{5}$}};
				\node at (84.11,74.59) {\scalebox{0.812}{$T''_{6}$}};
				\node at (140.26,85.07) {\scalebox{0.812}{$T''_{7}$}};
				\node at (46.73,90.83) {\scalebox{0.812}{$T''_{8}$}};
		\end{tikzpicture}}
		\caption{A period of $8$ tiles and its two translates in $5_{2+3}^{5}$.}
		\label{fig:unique-235}
	\end{figure}
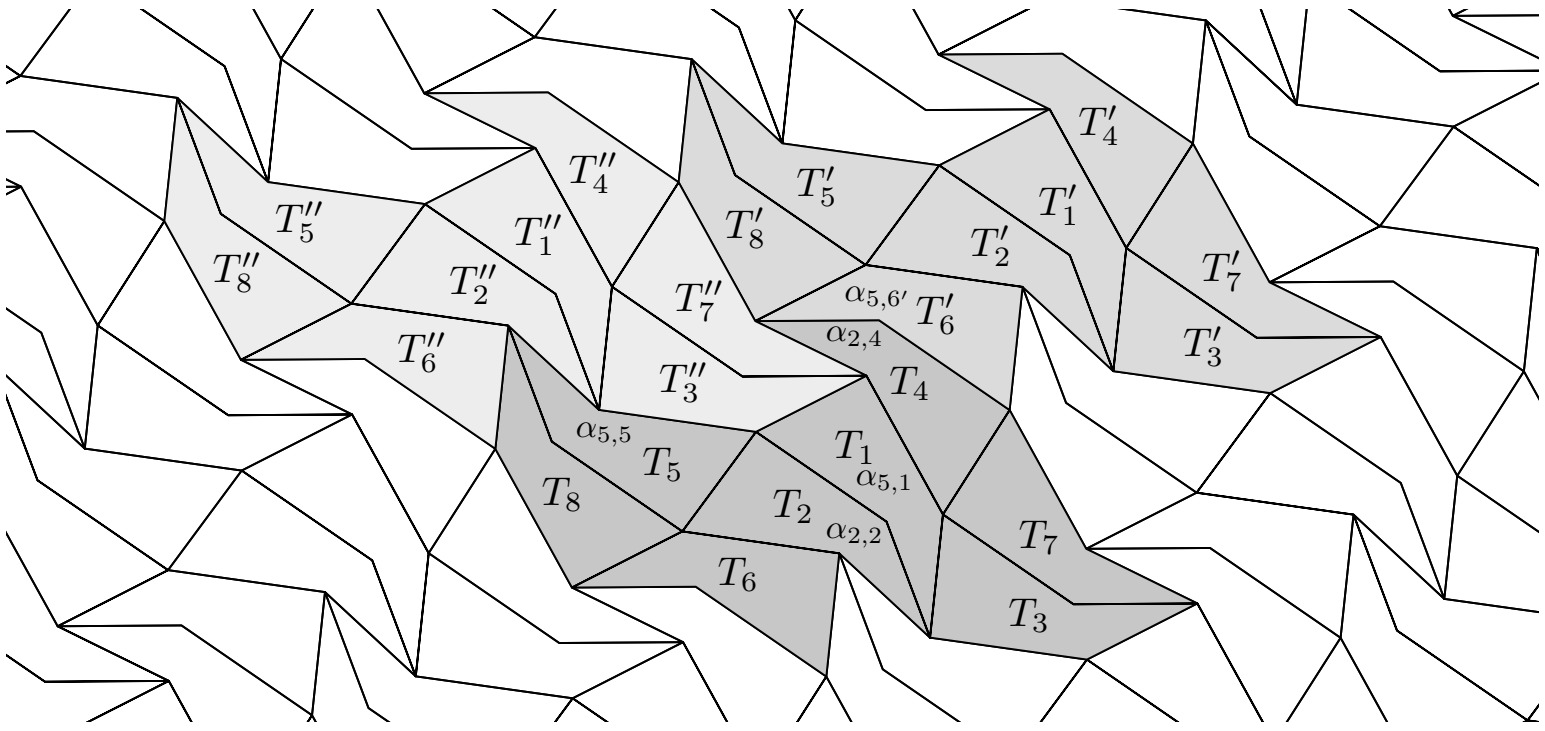

	In Figure~\ref{fig:unique-235}, take $T_1$ supplying $\alpha_5$ at $\alpha_2\alpha_5$. Then
	\[
	\alpha_{5,1}\cdots=\alpha_2\alpha_5 = \thick^{\alpha_4}\alpha_{5,1}^{\alpha_1} \thick^{\alpha_1}\alpha_{2,2}^{\alpha_3}\thick.
	\]
	This gives $T_2$. At the other end of $l_{5,1}$, $l_{1,1}$ must match $l_{3,3}$, giving $T_3$. Matching $l_{2,1}$ with $l_{4,4}$ gives $T_4$. The reversed match of $l_{3,2}$ with $l_{3,5}$ gives $T_5$. Matching $l_{4,2},l_{4,3},l_{1,5}$ with $l_{2,6},l_{2,7},l_{5,8}$ gives $T_6,T_7,T_8$.
	
	At $\alpha_{2,4}$ we have
	\[
	\alpha_{2,4}\cdots=\alpha_2\alpha_5
	=\thick^{\alpha_3}\alpha_{2,4}^{\alpha_1}
	\thick^{\alpha_1}\alpha_{5,6'}^{\alpha_4}\thick.
	\]
	Matching $l_{1,4}$ with $l_{5,6'}$ gives $T'_6$. At $\alpha_{5,5}$ the reversed match of $l_{5,5}$ with $l_{5,2''}$ gives $T''_2$. The same AADs determine the remaining tiles in each translate. The translations from $T_6$ to $T'_6$ and from $T_2$ to $T''_2$ are independent by Appendix~\ref{sec:mod-23}. Repetition in both directions gives the periodic tiling in Figure~\ref{fig:tilings} with $N=8$. Hence $\#\mathcal T(P)=1$.
	
	\subsection{Uniqueness in \texorpdfstring{$5_{2+3}^{6}$}{5(2+3), case 6}}\label{app:count-236}
	
	In Appendix~\ref{sec:mod-23}, $l_1=l_2=l_3=l_4=1$, $\theta=\alpha_2$ and $\beta=\alpha_5$. The formulas extend analytically across $\theta=\pi/2$, where $\beta''=-6/25$ and $l_5=4/\sqrt{10}$. Thus generically $1,l_5$ are linearly independent over $\mathbb Q$ and $\beta$ is not affine in $\theta$. By Table~\ref{tab:avc-index},
	\[
	\mathrm{AVC}=\{\,(0,2,1,0,0),\ (0,0,0,1,2),\ (2,0,1,1,0)\,\}.
	\]
	There are no half vertices. Each full type has frequency $\tfrac12$ by~\eqref{eq:vertex-balance}. As in Appendix~\ref{app:count-232}, $l_5$ matches itself by reflection. At $\alpha_4\alpha_5^2$, the two copies of $l_4$ in this mirror pair meet $l_3$ and $l_4$ of the tile supplying $\alpha_4$. We call the one whose $l_4$ meets $l_3$ the first tile of the pair.
	
	For the first tile, $\alpha_1^2\alpha_3\alpha_4$ at $S_4$ forces $l_3$ to meet $l_1$. Thus $S_3$ has type $\alpha_2^2\alpha_3$. Since $\alpha_1,\alpha_2$ cannot meet, across $l_2$ we get $\alpha_2$ at $S_3$ and $\alpha_3$ at $S_2$. Across $l_1$ this leaves $\alpha_2$ at $S_2$ and $\alpha_3$ at $S_1$, where both $\alpha_1$ are present.
	
	For the other tile, $l_4$ matches itself in reverse, giving $\alpha_4\alpha_5^2$ at $S_4$. $l_3$ meets $l_4$, giving $\alpha_4$ at $S_3$. Across $l_2$ we get $\alpha_1$ at $S_3$ and $\alpha_2$ at $S_2$. Thus across $l_1$ we have $\alpha_3$ at $S_2$ and the remaining $\alpha_4$ at $S_1$. The match on each unit side distinguishes the two tiles.
	
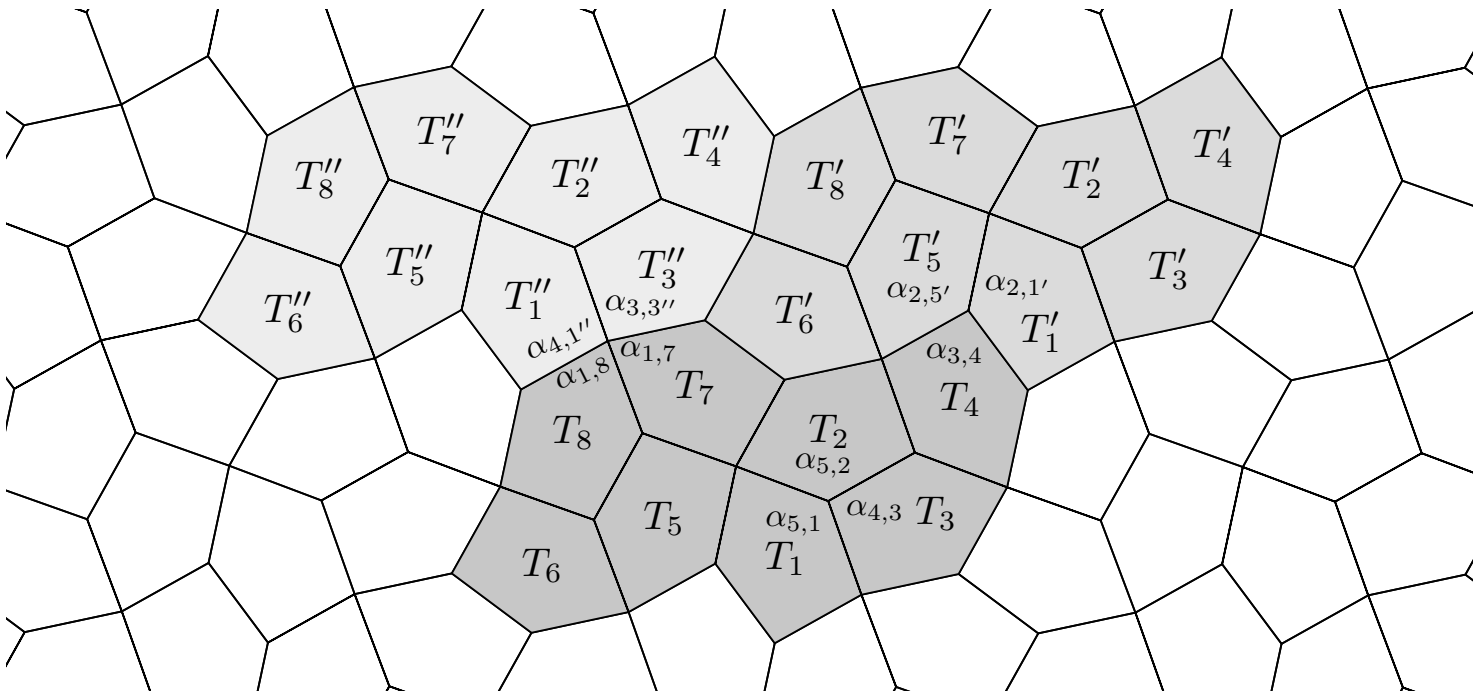
\begin{figure}[htbp]
		\centering
		\scalebox{0.89}{\begin{tikzpicture}[x=1pt,y=1pt,line width=.39pt,line join=round,line cap=round,every node/.style={inner sep=0pt,outer sep=0pt}]
				\clip (0,0) rectangle (310.00,144.00);
				\draw (-6.40,-6.00)--(3.85,12.34)--(24.39,16.72)--(31.42,-3.08)--(13.08,-13.33)--cycle
				(50.91,-10.41)--(55.29,10.13)--(42.73,26.97)--(24.39,16.72)--(31.42,-3.08)--cycle
				(-33.54,20.52)--(-12.99,24.90)--(3.85,12.34)--(-6.40,-6.00)--(-26.20,1.03)--cycle
				(-2.74,43.23)--(1.64,63.78)--(-10.92,80.62)--(-29.25,70.36)--(-22.23,50.57)--cycle
				(100.76,-6.13)--(111.01,12.21)--(131.55,16.59)--(138.58,-3.21)--(120.24,-13.46)--cycle;
				\draw (158.07,-10.55)--(162.45,10.00)--(149.89,26.84)--(131.55,16.59)--(138.58,-3.21)--cycle
				(78.04,-36.93)--(96.38,-26.67)--(100.76,-6.13)--(80.96,0.90)--(70.71,-17.44)--cycle
				(73.62,20.38)--(94.17,24.76)--(111.01,12.21)--(100.76,-6.13)--(80.96,0.90)--cycle
				(73.62,20.38)--(55.29,10.13)--(50.91,-10.41)--(70.71,-17.44)--(80.96,0.90)--cycle
				(47.11,47.52)--(42.73,26.97)--(55.29,10.13)--(73.62,20.38)--(66.60,40.18)--cycle;
				\draw (47.11,47.52)--(57.36,65.85)--(77.91,70.23)--(84.93,50.43)--(66.60,40.18)--cycle
				(104.42,43.10)--(94.17,24.76)--(73.62,20.38)--(66.60,40.18)--(84.93,50.43)--cycle
				(104.42,43.10)--(108.80,63.65)--(96.24,80.49)--(77.91,70.23)--(84.93,50.43)--cycle
				(24.39,16.72)--(42.73,26.97)--(47.11,47.52)--(27.31,54.54)--(17.06,36.21)--cycle
				(24.39,16.72)--(3.85,12.34)--(-12.99,24.90)--(-2.74,43.23)--(17.06,36.21)--cycle;
				\draw (19.98,74.03)--(40.52,78.41)--(57.36,65.85)--(47.11,47.52)--(27.31,54.54)--cycle
				(19.98,74.03)--(1.64,63.78)--(-2.74,43.23)--(17.06,36.21)--(27.31,54.54)--cycle
				(-6.54,101.16)--(-10.92,80.62)--(1.64,63.78)--(19.98,74.03)--(12.95,93.83)--cycle
				(-6.54,101.16)--(3.72,119.50)--(24.26,123.88)--(31.29,104.08)--(12.95,93.83)--cycle
				(50.78,96.75)--(40.52,78.41)--(19.98,74.03)--(12.95,93.83)--(31.29,104.08)--cycle;
				\draw (50.78,96.75)--(55.16,117.29)--(42.60,134.13)--(24.26,123.88)--(31.29,104.08)--cycle
				(-33.67,127.68)--(-13.12,132.06)--(3.72,119.50)--(-6.54,101.16)--(-26.33,108.19)--cycle
				(207.92,-6.26)--(218.17,12.08)--(238.71,16.46)--(245.74,-3.34)--(227.40,-13.59)--cycle
				(265.23,-10.68)--(269.61,9.87)--(257.05,26.71)--(238.71,16.46)--(245.74,-3.34)--cycle
				(185.20,-37.06)--(203.54,-26.81)--(207.92,-6.26)--(188.12,0.76)--(177.87,-17.57)--cycle;
				\draw (180.78,20.25)--(201.33,24.63)--(218.17,12.08)--(207.92,-6.26)--(188.12,0.76)--cycle
				(180.78,20.25)--(162.45,10.00)--(158.07,-10.55)--(177.87,-17.57)--(188.12,0.76)--cycle
				(46.98,154.68)--(42.60,134.13)--(55.16,117.29)--(73.49,127.54)--(66.47,147.34)--cycle
				(104.29,150.26)--(94.04,131.92)--(73.49,127.54)--(66.47,147.34)--(84.80,157.59)--cycle
				(24.26,123.88)--(42.60,134.13)--(46.98,154.68)--(27.18,161.70)--(16.93,143.37)--cycle;
				\draw (24.26,123.88)--(3.72,119.50)--(-13.12,132.06)--(-2.87,150.39)--(16.93,143.37)--cycle
				(19.85,181.19)--(1.51,170.94)--(-2.87,150.39)--(16.93,143.37)--(27.18,161.70)--cycle
				(292.36,-37.19)--(310.70,-26.94)--(315.08,-6.39)--(295.28,0.63)--(285.03,-17.70)--cycle
				(287.94,20.12)--(308.49,24.50)--(325.33,11.94)--(315.08,-6.39)--(295.28,0.63)--cycle
				(287.94,20.12)--(269.61,9.87)--(265.23,-10.68)--(285.03,-17.70)--(295.28,0.63)--cycle;
				\draw (261.43,47.25)--(257.05,26.71)--(269.61,9.87)--(287.94,20.12)--(280.92,39.92)--cycle
				(261.43,47.25)--(271.68,65.59)--(292.23,69.97)--(299.25,50.17)--(280.92,39.92)--cycle
				(318.74,42.84)--(308.49,24.50)--(287.94,20.12)--(280.92,39.92)--(299.25,50.17)--cycle
				(318.74,42.84)--(323.12,63.38)--(310.56,80.22)--(292.23,69.97)--(299.25,50.17)--cycle
				(238.71,16.46)--(257.05,26.71)--(261.43,47.25)--(241.63,54.28)--(231.38,35.94)--cycle;
				\draw (238.71,16.46)--(218.17,12.08)--(201.33,24.63)--(211.58,42.97)--(231.38,35.94)--cycle
				(234.30,73.77)--(254.84,78.15)--(271.68,65.59)--(261.43,47.25)--(241.63,54.28)--cycle
				(234.30,73.77)--(215.96,63.51)--(211.58,42.97)--(231.38,35.94)--(241.63,54.28)--cycle
				(154.14,154.55)--(149.76,134.00)--(162.32,117.16)--(180.65,127.41)--(173.63,147.21)--cycle
				(211.45,150.13)--(201.20,131.79)--(180.65,127.41)--(173.63,147.21)--(191.96,157.46)--cycle;
				\draw (131.42,123.75)--(149.76,134.00)--(154.14,154.55)--(134.34,161.57)--(124.09,143.24)--cycle
				(131.42,123.75)--(110.88,119.37)--(94.04,131.92)--(104.29,150.26)--(124.09,143.24)--cycle
				(127.01,181.06)--(108.67,170.81)--(104.29,150.26)--(124.09,143.24)--(134.34,161.57)--cycle
				(345.87,16.32)--(325.33,11.94)--(308.49,24.50)--(318.74,42.84)--(338.54,35.81)--cycle
				(292.23,69.97)--(310.56,80.22)--(314.94,100.77)--(295.15,107.79)--(284.89,89.46)--cycle;
				\draw (292.23,69.97)--(271.68,65.59)--(254.84,78.15)--(265.10,96.48)--(284.89,89.46)--cycle
				(287.81,127.28)--(308.36,131.66)--(325.20,119.10)--(314.94,100.77)--(295.15,107.79)--cycle
				(287.81,127.28)--(269.48,117.03)--(265.10,96.48)--(284.89,89.46)--(295.15,107.79)--cycle
				(261.30,154.41)--(256.92,133.87)--(269.48,117.03)--(287.81,127.28)--(280.79,147.08)--cycle
				(318.61,150.00)--(308.36,131.66)--(287.81,127.28)--(280.79,147.08)--(299.12,157.33)--cycle;
				\draw (238.58,123.62)--(256.92,133.87)--(261.30,154.41)--(241.50,161.44)--(231.25,143.10)--cycle
				(238.58,123.62)--(218.04,119.24)--(201.20,131.79)--(211.45,150.13)--(231.25,143.10)--cycle
				(234.17,180.93)--(215.83,170.67)--(211.45,150.13)--(231.25,143.10)--(241.50,161.44)--cycle
				(345.74,123.48)--(325.20,119.10)--(308.36,131.66)--(318.61,150.00)--(338.41,142.97)--cycle;
				\begin{scope}[shift={(0.00,0.00)}]
					\filldraw[fill=black!22] (154.27,47.39)--(149.89,26.84)--(162.45,10.00)--(180.78,20.25)--(173.76,40.05)--cycle
					(154.27,47.39)--(164.52,65.72)--(185.07,70.10)--(192.09,50.30)--(173.76,40.05)--cycle
					(211.58,42.97)--(201.33,24.63)--(180.78,20.25)--(173.76,40.05)--(192.09,50.30)--cycle
					(211.58,42.97)--(215.96,63.51)--(203.40,80.35)--(185.07,70.10)--(192.09,50.30)--cycle
					(131.55,16.59)--(149.89,26.84)--(154.27,47.39)--(134.47,54.41)--(124.22,36.08)--cycle
					(131.55,16.59)--(111.01,12.21)--(94.17,24.76)--(104.42,43.10)--(124.22,36.08)--cycle
					(127.14,73.90)--(147.68,78.28)--(164.52,65.72)--(154.27,47.39)--(134.47,54.41)--cycle
					(127.14,73.90)--(108.80,63.65)--(104.42,43.10)--(124.22,36.08)--(134.47,54.41)--cycle;
				\end{scope}
				\begin{scope}[shift={(53.51,53.51)}]
					\filldraw[fill=black!14] (154.27,47.39)--(149.89,26.84)--(162.45,10.00)--(180.78,20.25)--(173.76,40.05)--cycle
					(154.27,47.39)--(164.52,65.72)--(185.07,70.10)--(192.09,50.30)--(173.76,40.05)--cycle
					(211.58,42.97)--(201.33,24.63)--(180.78,20.25)--(173.76,40.05)--(192.09,50.30)--cycle
					(211.58,42.97)--(215.96,63.51)--(203.40,80.35)--(185.07,70.10)--(192.09,50.30)--cycle
					(131.55,16.59)--(149.89,26.84)--(154.27,47.39)--(134.47,54.41)--(124.22,36.08)--cycle
					(131.55,16.59)--(111.01,12.21)--(94.17,24.76)--(104.42,43.10)--(124.22,36.08)--cycle
					(127.14,73.90)--(147.68,78.28)--(164.52,65.72)--(154.27,47.39)--(134.47,54.41)--cycle
					(127.14,73.90)--(108.80,63.65)--(104.42,43.10)--(124.22,36.08)--(134.47,54.41)--cycle;
				\end{scope}
				\begin{scope}[shift={(-53.65,53.65)}]
					\filldraw[fill=black!7] (154.27,47.39)--(149.89,26.84)--(162.45,10.00)--(180.78,20.25)--(173.76,40.05)--cycle
					(154.27,47.39)--(164.52,65.72)--(185.07,70.10)--(192.09,50.30)--(173.76,40.05)--cycle
					(211.58,42.97)--(201.33,24.63)--(180.78,20.25)--(173.76,40.05)--(192.09,50.30)--cycle
					(211.58,42.97)--(215.96,63.51)--(203.40,80.35)--(185.07,70.10)--(192.09,50.30)--cycle
					(131.55,16.59)--(149.89,26.84)--(154.27,47.39)--(134.47,54.41)--(124.22,36.08)--cycle
					(131.55,16.59)--(111.01,12.21)--(94.17,24.76)--(104.42,43.10)--(124.22,36.08)--cycle
					(127.14,73.90)--(147.68,78.28)--(164.52,65.72)--(154.27,47.39)--(134.47,54.41)--cycle
					(127.14,73.90)--(108.80,63.65)--(104.42,43.10)--(124.22,36.08)--(134.47,54.41)--cycle;
				\end{scope}
				\node at (164.72,27.92) {\scalebox{0.848}{$T_{1}$}};
				\node at (166.58,35.34) {\scalebox{0.708}{$\alpha_{5,1}$}};
				\node at (174.05,54.88) {\scalebox{0.848}{$T_{2}$}};
				\node at (172.81,47.47) {\scalebox{0.708}{$\alpha_{5,2}$}};
				\node at (196.63,37.55) {\scalebox{0.848}{$T_{3}$}};
				\node at (183.65,37.55) {\scalebox{0.708}{$\alpha_{4,3}$}};
				\node at (201.76,61.51) {\scalebox{0.848}{$T_{4}$}};
				\node at (200.52,70.78) {\scalebox{0.708}{$\alpha_{3,4}$}};
				\node at (139.05,36.37) {\scalebox{0.848}{$T_{5}$}};
				\node at (113.33,26.42) {\scalebox{0.848}{$T_{6}$}};
				\node at (145.68,64.08) {\scalebox{0.848}{$T_{7}$}};
				\node at (135.82,71.30) {\scalebox{0.708}{$\alpha_{1,7}$}};
				\node at (119.87,54.62) {\scalebox{0.848}{$T_{8}$}};
				\node[rotate=27] at (122.14,66.74) {\scalebox{0.708}{$\alpha_{1,8}$}};
				\node at (218.85,75.87) {\scalebox{0.848}{$T'_{1}$}};
				\node at (213.91,85.14) {\scalebox{0.708}{$\alpha_{2,1'}$}};
				\node at (227.56,108.39) {\scalebox{0.848}{$T'_{2}$}};
				\node at (245.81,89.21) {\scalebox{0.848}{$T'_{3}$}};
				\node at (255.27,115.02) {\scalebox{0.848}{$T'_{4}$}};
				\node at (193.80,92.97) {\scalebox{0.848}{$T'_{5}$}};
				\node at (193.18,83.70) {\scalebox{0.708}{$\alpha_{2,5'}$}};
				\node at (166.84,79.93) {\scalebox{0.848}{$T'_{6}$}};
				\node at (199.19,117.59) {\scalebox{0.848}{$T'_{7}$}};
				\node at (173.38,108.13) {\scalebox{0.848}{$T'_{8}$}};
				\node at (110.45,82.81) {\scalebox{0.848}{$T''_{1}$}};
				\node[rotate=27] at (117.57,73.94) {\scalebox{0.708}{$\alpha_{4,1''}$}};
				\node at (120.40,108.53) {\scalebox{0.848}{$T''_{2}$}};
				\node at (138.65,89.35) {\scalebox{0.848}{$T''_{3}$}};
				\node at (134.37,80.90) {\scalebox{0.708}{$\alpha_{3,3''}$}};
				\node at (148.11,115.16) {\scalebox{0.848}{$T''_{4}$}};
				\node at (85.40,90.02) {\scalebox{0.848}{$T''_{5}$}};
				\node at (59.68,80.07) {\scalebox{0.848}{$T''_{6}$}};
				\node at (92.03,117.73) {\scalebox{0.848}{$T''_{7}$}};
				\node at (66.22,108.27) {\scalebox{0.848}{$T''_{8}$}};
		\end{tikzpicture}}
		\caption{A period of $8$ tiles and its two translates in $5_{2+3}^{6}$.}
		\label{fig:unique-236}
	\end{figure}

	In Figure~\ref{fig:unique-236}, take the first tile of any such pair as $T_1$. Matching $l_{5,1}$ with $l_{5,2}$ gives $T_2$. At $\alpha_{5,1}$ we have
	\[
	\alpha_{5,1}\cdots=\alpha_4\alpha_5^2 = \thick^{\alpha_4}\alpha_{5,1}^{\alpha_1} \thick^{\alpha_1}\alpha_{5,2}^{\alpha_4} \thick^{\alpha_5}\alpha_{4,3}^{\alpha_3}\thick.
	\]
	This determines $T_3$, and matching $l_{5,3}$ gives $T_4$. Matching $l_{1,1}$ with $l_{2,5}$ and $l_{1,2}$ with $l_{3,7}$ gives $T_5$ and $T_7$, respectively. Matching $l_{5,5}$ and $l_{5,7}$ gives $T_6$ and $T_8$, respectively. At $\alpha_{3,4}$ we obtain
	\[
	\alpha_{3,4}\cdots=\alpha_2^2\alpha_3 =\thick^{\alpha_2}\alpha_{3,4}^{\alpha_4} \thick^{\alpha_1}\alpha_{2,5'}^{\alpha_3} \thick^{\alpha_1}\alpha_{2,1'}^{\alpha_3}\thick.
	\]
	Matching $l_{2,4}$ with $l_{2,1'}$ gives $T'_1$. Since $l_{4,7}$ meets $l_{3,5}$, $l_{1,7}$ meets $l_{2,3''}$ at $\alpha_{1,7}\alpha_{1,8}\cdots=\alpha_1^2\alpha_3\alpha_4$. This gives $\alpha_{3,3''}$ next to $\alpha_{1,7}$, leaving $\alpha_{4,1''}$ next to $\alpha_{1,8}$. Matching $l_{1,8}$ with $l_{3,1''}$ gives $T''_1$. The same matches complete both translates along the independent periods of Appendix~\ref{sec:mod-23}. Repetition in both directions gives the periodic tiling in Figure~\ref{fig:tilings} with $N=8$. Hence $\#\mathcal T(P)=1$.
	
	\subsection{Uniqueness in \texorpdfstring{$5_{3+2}^{1}$}{5(3+2), case 1}}\label{app:count-321}
	
	In Appendix~\ref{sec:mod-32}, $(l_1,\ldots,l_5)=(t,l_2,1+t,1,1)$ with $t>3$. Thus $l_2>l_3$, since
	\[
	(2t^2+2t+5)(l_2^2-l_3^2)=2t^4+2t^3-11t^2-16t-4>0.
	\]
	As $l_2/t\to\sqrt2$ at infinity, $1,t,l_2$ are generically independent over $\mathbb Q$. The angle line in Table~\ref{tab:systems} gives generically
	\[
	\begin{aligned}
		\mathrm{AVC}=\{\,&(1,0,0,1,0),\ (0,0,2,1,0),\ (0,0,0,0,4),\ (1,2,0,0,2),\ (0,1,1,0,3),\ (2,4,0,0,0),\\
		&(1,3,1,0,1),\ (0,2,2,0,2),\ (1,4,2,0,0),\ (0,3,3,0,1),\ (0,4,4,0,0)\,\}.
	\end{aligned}
	\]
	
	At the reflex corner only $\alpha_1\alpha_4$ and $\alpha_3^2\alpha_4$ are possible. At the latter the two $\alpha_3$ meet along $l_2$, since pairing $l_3$ with $l_2$ or $l_3$ would put a reflex corner inside $l_2$ or against another reflex corner. Hence $l_3$ at $\alpha_4$ matches another $l_3$ in reverse, giving $\alpha_3^2\alpha_4$ also at the other end. Each of the two tiles paired along $l_3$ has a mirror image across $l_2$. The reflex corner of each mirror image occurs at $\alpha_1\alpha_4$, since its $l_3$ already faces $l_4$.
	
	At $\alpha_1\alpha_4$, let $S_1,\ldots,S_5$ be the vertices of the tile supplying $\alpha_1$. If its $l_5$ lay along $l_3$ of the other tile, the point on that $l_3$ at distance $t$ from $S_1$ would lie on the ray $S_2S_3$. Indeed, the two sides of length $t$ at $S_1$ make the angle $\alpha_1=\pi-2\alpha_2$, so the base angles are $\alpha_2$ and the base has length $2t\cos\alpha_2$. This gives an interior crossing, since $t<l_3$ and $2t\cos\alpha_2<l_2$ by Appendix~\ref{sec:mod-32}. Hence $l_5$ matches $l_4$, giving a quarter-turn about $S_5$.
	
	The neighbour's $l_5$ continues $S_4S_5$ by one unit. If $S_4$ had type $\alpha_3^2\alpha_4$, $l_3$ of another tile would run from $S_4$ along $S_4S_5$ to a reflex corner $t$ units beyond $S_5$. Since this $l_3$ already faces $l_4$, its reflex end has type $\alpha_1\alpha_4$ as above. The side $l_1$ at this $\alpha_1$ would run back to $S_5$, overlapping the neighbour's $l_5$ with both tiles on the same side of it, a contradiction. Thus $S_4$ also has type $\alpha_1\alpha_4$.
	
	Thus four successive quarter-turn copies meet at $\alpha_5^4$, each $l_1$ cutting the preceding $l_3$ one unit from $\alpha_3$. Every tile outside these groups mirrors a group member across $l_2$, so every $\alpha_2$ is at such a cut. On each such tile, $l_4$ covers the first unit of the group member's $l_3$, so $\alpha_5$ meets $\alpha_2$. This excludes the half vertex $\alpha_5^2$. All other half vertices contain $\alpha_2$, so cuts occur only on $l_3$ of tiles in these groups.
	
	At a cut, $l_1$ is outer and ends at $\alpha_2$. Only one unit remains on the other side of the cut. At $\alpha_2^2\alpha_3^2$, at least one $\alpha_3$ would therefore have $l_3$ internal. Meeting $l_1$ at $\alpha_2$ cuts $l_3$ at distance $t$ instead of one. Meeting $l_2$ or another $l_3$ is impossible as above. The two copies of $l_2$ are uncut and match each other. At $\alpha_1\alpha_2^2$ they match by reflection, with $l_5$ outer. At $\alpha_2\alpha_3\alpha_5$ they match in reverse, with $l_4$ outer since $l_5$ would put $\alpha_1$ with $\alpha_3$.
	
	In either case the outer unit side belongs to an uncut tile, since every cut tile has $\alpha_5$ at $\alpha_5^4$. In the first case the opposite end is $\alpha_3^2\alpha_4$, since all $\alpha_2$ are at cuts and no remaining half vertex contains two $\alpha_3$. Thus reflection pairs a cut and an uncut tile, while reversal pairs two cut tiles. The initial unit of a cut $l_3$ faces $l_4$ precisely when its $\alpha_3$ occurs at $\alpha_3^2\alpha_4$, and otherwise faces $l_5$. Since the outer $l_1$ belongs to the next quarter-turn copy, the two matches alternate around $\alpha_5^4$. Each group has two uncut mirror partners, so $\alpha_3^2\alpha_4$ has frequency $\tfrac13$.
	
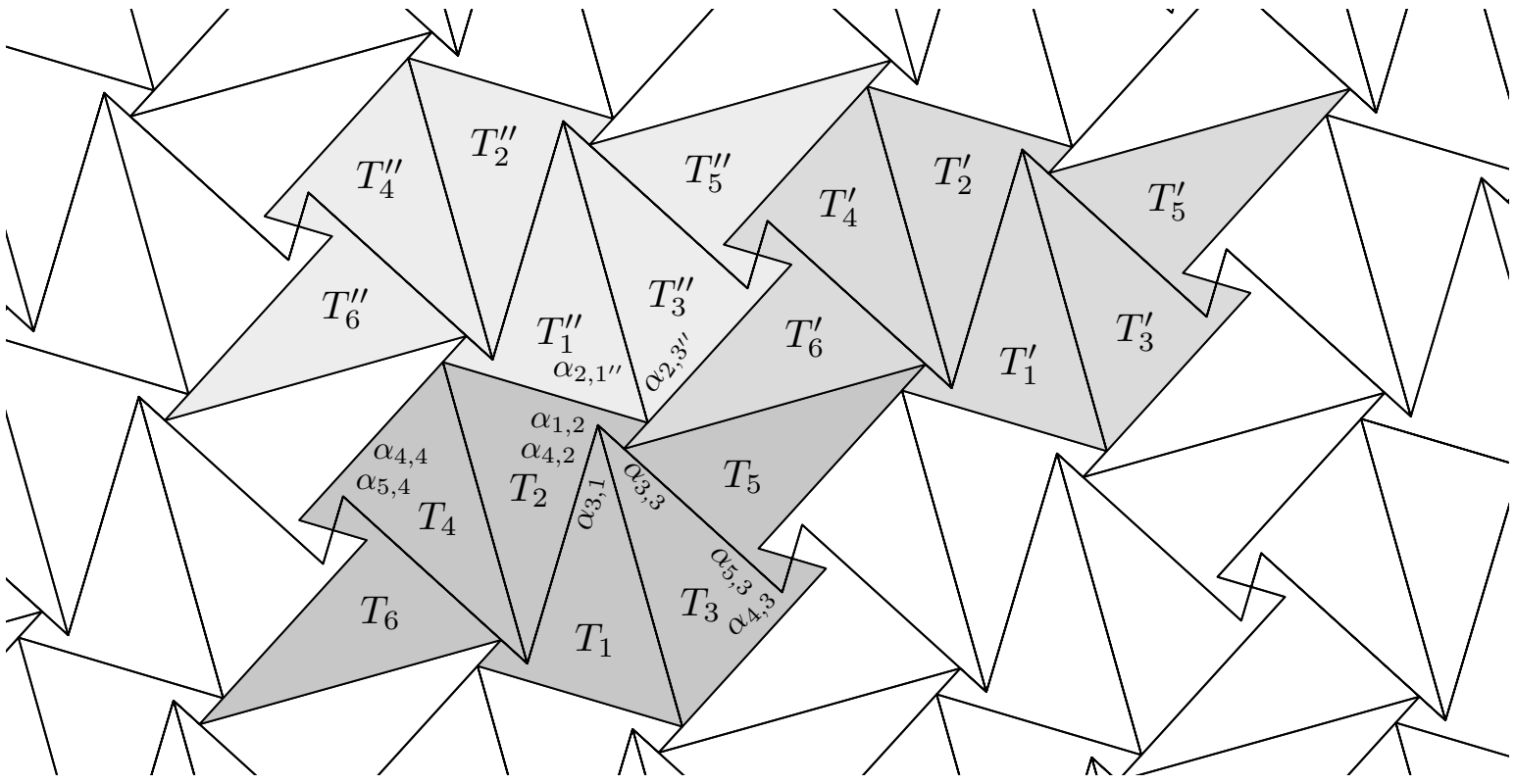
\begin{figure}[htbp]
		\centering
		\scalebox{0.93}{\begin{tikzpicture}[x=1pt,y=1pt,line width=.39pt,line join=round,line cap=round,every node/.style={inner sep=0pt,outer sep=0pt}]
				\clip (0,0) rectangle (310.00,158.00);
				\draw (-22.24,-13.29)--(-54.88,16.34)--(7.37,33.76)--(-27.15,-4.26)--(-20.18,-6.32)--cycle
				(-29.39,49.45)--(-62.03,79.08)--(0.22,96.50)--(-34.30,58.48)--(-27.33,56.42)--cycle
				(9.64,-34.36)--(51.90,-46.88)--(34.48,15.37)--(19.90,-33.87)--(14.52,-28.98)--cycle
				(44.75,15.86)--(2.48,28.38)--(19.90,-33.87)--(34.48,15.37)--(39.86,10.48)--cycle
				(81.53,-14.25)--(51.90,-46.88)--(34.48,15.37)--(72.50,-19.15)--(74.56,-12.18)--cycle;
				\draw (-27.15,-4.26)--(2.48,28.38)--(19.90,-33.87)--(-18.11,0.65)--(-20.18,-6.32)--cycle
				(72.50,-19.15)--(39.86,10.48)--(102.11,27.90)--(67.59,-10.12)--(74.56,-12.18)--cycle
				(2.48,28.38)--(44.75,15.86)--(27.33,78.11)--(12.75,28.87)--(7.37,33.76)--cycle
				(37.60,78.60)--(-4.67,91.12)--(12.75,28.87)--(27.33,78.11)--(32.71,73.22)--cycle
				(74.38,48.50)--(44.75,15.86)--(27.33,78.11)--(65.35,43.59)--(67.41,50.56)--cycle;
				\draw (-34.30,58.48)--(-4.67,91.12)--(12.75,28.87)--(-25.26,63.39)--(-27.33,56.42)--cycle
				(65.35,43.59)--(32.71,73.22)--(94.96,90.64)--(60.44,52.62)--(67.41,50.56)--cycle
				(-25.26,63.39)--(7.37,33.76)--(-54.88,16.34)--(-20.36,54.36)--(-27.33,56.42)--cycle
				(-4.67,91.12)--(37.60,78.60)--(20.18,140.85)--(5.60,91.61)--(0.22,96.50)--cycle
				(30.45,141.34)--(-11.82,153.86)--(5.60,91.61)--(20.18,140.85)--(25.56,135.96)--cycle;
				\draw (67.23,111.24)--(37.60,78.60)--(20.18,140.85)--(58.20,106.33)--(60.26,113.30)--cycle
				(-41.45,121.23)--(-11.82,153.86)--(5.60,91.61)--(-32.42,126.13)--(-34.48,119.16)--cycle
				(58.20,106.33)--(25.56,135.96)--(87.81,153.38)--(53.29,115.36)--(60.26,113.30)--cycle
				(-32.42,126.13)--(0.22,96.50)--(-62.03,79.08)--(-27.51,117.10)--(-34.48,119.16)--cycle
				(-11.82,153.86)--(30.45,141.34)--(13.03,203.59)--(-1.55,154.36)--(-6.93,159.24)--cycle;
				\draw (60.08,173.98)--(30.45,141.34)--(13.03,203.59)--(51.04,169.07)--(53.11,176.04)--cycle
				(104.38,-40.22)--(146.64,-52.74)--(129.22,9.50)--(114.64,-39.73)--(109.26,-34.84)--cycle
				(139.49,10.00)--(97.23,22.52)--(114.64,-39.73)--(129.22,9.50)--(134.60,4.62)--cycle
				(176.27,-20.11)--(146.64,-52.74)--(129.22,9.50)--(167.24,-25.01)--(169.30,-18.04)--cycle
				(67.59,-10.12)--(97.23,22.52)--(114.64,-39.73)--(76.63,-5.21)--(74.56,-12.18)--cycle;
				\draw (167.24,-25.01)--(134.60,4.62)--(196.85,22.04)--(162.33,-15.98)--(169.30,-18.04)--cycle
				(82.92,148.00)--(125.19,135.48)--(107.77,197.73)--(93.19,148.50)--(87.81,153.38)--cycle
				(118.03,198.22)--(75.77,210.74)--(93.19,148.50)--(107.77,197.73)--(113.15,192.84)--cycle
				(154.82,168.12)--(125.19,135.48)--(107.77,197.73)--(145.78,163.21)--(147.85,170.18)--cycle
				(46.14,178.11)--(75.77,210.74)--(93.19,148.50)--(55.17,183.01)--(53.11,176.04)--cycle;
				\draw (55.17,183.01)--(87.81,153.38)--(25.56,135.96)--(60.08,173.98)--(53.11,176.04)--cycle
				(199.12,-46.09)--(241.38,-58.60)--(223.96,3.64)--(209.38,-45.59)--(204.00,-40.70)--cycle
				(234.23,4.14)--(191.97,16.66)--(209.38,-45.59)--(223.96,3.64)--(229.34,-1.24)--cycle
				(271.01,-25.97)--(241.38,-58.60)--(223.96,3.64)--(261.98,-30.87)--(264.04,-23.90)--cycle
				(162.33,-15.98)--(191.97,16.66)--(209.38,-45.59)--(171.37,-11.07)--(169.30,-18.04)--cycle;
				\draw (261.98,-30.87)--(229.34,-1.24)--(291.59,16.18)--(257.08,-21.84)--(264.04,-23.90)--cycle
				(191.97,16.66)--(234.23,4.14)--(216.81,66.39)--(202.23,17.15)--(196.85,22.04)--cycle
				(227.08,66.88)--(184.81,79.40)--(202.23,17.15)--(216.81,66.39)--(222.19,61.50)--cycle
				(263.86,36.77)--(234.23,4.14)--(216.81,66.39)--(254.83,31.87)--(256.89,38.84)--cycle
				(155.18,46.76)--(184.81,79.40)--(202.23,17.15)--(164.22,51.67)--(162.15,44.70)--cycle;
				\draw (254.83,31.87)--(222.19,61.50)--(284.44,78.92)--(249.92,40.90)--(256.89,38.84)--cycle
				(164.22,51.67)--(196.85,22.04)--(134.60,4.62)--(169.12,42.64)--(162.15,44.70)--cycle
				(177.66,142.14)--(219.93,129.62)--(202.51,191.87)--(187.93,142.63)--(182.55,147.52)--cycle
				(212.77,192.36)--(170.51,204.88)--(187.93,142.63)--(202.51,191.87)--(207.89,186.98)--cycle
				(249.56,162.26)--(219.93,129.62)--(202.51,191.87)--(240.52,157.35)--(242.59,164.32)--cycle;
				\draw (140.88,172.25)--(170.51,204.88)--(187.93,142.63)--(149.91,177.15)--(147.85,170.18)--cycle
				(240.52,157.35)--(207.89,186.98)--(270.14,204.40)--(235.62,166.38)--(242.59,164.32)--cycle
				(149.91,177.15)--(182.55,147.52)--(120.30,130.10)--(154.82,168.12)--(147.85,170.18)--cycle
				(328.97,-1.72)--(286.71,10.80)--(304.12,-51.45)--(318.70,-2.22)--(324.09,-7.10)--cycle
				(257.08,-21.84)--(286.71,10.80)--(304.12,-51.45)--(266.11,-16.93)--(264.04,-23.90)--cycle;
				\draw (286.71,10.80)--(328.97,-1.72)--(311.55,60.52)--(296.97,11.29)--(291.59,16.18)--cycle
				(321.82,61.02)--(279.55,73.54)--(296.97,11.29)--(311.55,60.52)--(316.93,55.64)--cycle
				(249.92,40.90)--(279.55,73.54)--(296.97,11.29)--(258.96,45.81)--(256.89,38.84)--cycle
				(258.96,45.81)--(291.59,16.18)--(229.34,-1.24)--(263.86,36.77)--(256.89,38.84)--cycle
				(279.55,73.54)--(321.82,61.02)--(304.40,123.27)--(289.82,74.03)--(284.44,78.92)--cycle;
				\draw (314.67,123.76)--(272.40,136.28)--(289.82,74.03)--(304.40,123.27)--(309.78,118.38)--cycle
				(351.45,93.65)--(321.82,61.02)--(304.40,123.27)--(342.42,88.75)--(344.48,95.72)--cycle
				(242.77,103.64)--(272.40,136.28)--(289.82,74.03)--(251.80,108.55)--(249.74,101.58)--cycle
				(342.42,88.75)--(309.78,118.38)--(372.03,135.80)--(337.51,97.78)--(344.48,95.72)--cycle
				(251.80,108.55)--(284.44,78.92)--(222.19,61.50)--(256.71,99.52)--(249.74,101.58)--cycle;
				\draw (272.40,136.28)--(314.67,123.76)--(297.25,186.01)--(282.67,136.77)--(277.29,141.66)--cycle
				(307.52,186.50)--(265.25,199.02)--(282.67,136.77)--(297.25,186.01)--(302.63,181.12)--cycle
				(344.30,156.40)--(314.67,123.76)--(297.25,186.01)--(335.26,151.49)--(337.33,158.46)--cycle
				(235.62,166.38)--(265.25,199.02)--(282.67,136.77)--(244.65,171.29)--(242.59,164.32)--cycle
				(244.65,171.29)--(277.29,141.66)--(215.04,124.24)--(249.56,162.26)--(242.59,164.32)--cycle;
				\draw (339.39,165.43)--(372.03,135.80)--(309.78,118.38)--(344.30,156.40)--(337.33,158.46)--cycle;
				\begin{scope}[shift={(0.00,0.00)}]
					\filldraw[fill=black!22] (97.23,22.52)--(139.49,10.00)--(122.07,72.25)--(107.49,23.01)--(102.11,27.90)--cycle
					(132.34,72.74)--(90.07,85.26)--(107.49,23.01)--(122.07,72.25)--(127.45,67.36)--cycle
					(169.12,42.64)--(139.49,10.00)--(122.07,72.25)--(160.09,37.73)--(162.15,44.70)--cycle
					(60.44,52.62)--(90.07,85.26)--(107.49,23.01)--(69.48,57.53)--(67.41,50.56)--cycle
					(160.09,37.73)--(127.45,67.36)--(189.70,84.78)--(155.18,46.76)--(162.15,44.70)--cycle
					(69.48,57.53)--(102.11,27.90)--(39.86,10.48)--(74.38,48.50)--(67.41,50.56)--cycle;
				\end{scope}
				\begin{scope}[shift={(87.59,56.88)}]
					\filldraw[fill=black!14] (97.23,22.52)--(139.49,10.00)--(122.07,72.25)--(107.49,23.01)--(102.11,27.90)--cycle
					(132.34,72.74)--(90.07,85.26)--(107.49,23.01)--(122.07,72.25)--(127.45,67.36)--cycle
					(169.12,42.64)--(139.49,10.00)--(122.07,72.25)--(160.09,37.73)--(162.15,44.70)--cycle
					(60.44,52.62)--(90.07,85.26)--(107.49,23.01)--(69.48,57.53)--(67.41,50.56)--cycle
					(160.09,37.73)--(127.45,67.36)--(189.70,84.78)--(155.18,46.76)--(162.15,44.70)--cycle
					(69.48,57.53)--(102.11,27.90)--(39.86,10.48)--(74.38,48.50)--(67.41,50.56)--cycle;
				\end{scope}
				\begin{scope}[shift={(-7.15,62.74)}]
					\filldraw[fill=black!7] (97.23,22.52)--(139.49,10.00)--(122.07,72.25)--(107.49,23.01)--(102.11,27.90)--cycle
					(132.34,72.74)--(90.07,85.26)--(107.49,23.01)--(122.07,72.25)--(127.45,67.36)--cycle
					(169.12,42.64)--(139.49,10.00)--(122.07,72.25)--(160.09,37.73)--(162.15,44.70)--cycle
					(60.44,52.62)--(90.07,85.26)--(107.49,23.01)--(69.48,57.53)--(67.41,50.56)--cycle
					(160.09,37.73)--(127.45,67.36)--(189.70,84.78)--(155.18,46.76)--(162.15,44.70)--cycle
					(69.48,57.53)--(102.11,27.90)--(39.86,10.48)--(74.38,48.50)--(67.41,50.56)--cycle;
				\end{scope}
				\node at (121.50,27.90) {\scalebox{0.812}{$T_{1}$}};
				\node[rotate=80] at (121.10,56.15) {\scalebox{0.677}{$\alpha_{3,1}$}};
				\node at (107.97,58.82) {\scalebox{0.812}{$T_{2}$}};
				\node at (113.94,72.34) {\scalebox{0.677}{$\alpha_{1,2}$}};
				\node at (111.95,65.98) {\scalebox{0.677}{$\alpha_{4,2}$}};
				\node at (143.31,35.20) {\scalebox{0.820}{$T_{3}$}};
				\node[rotate=-45] at (131.43,59.32) {\scalebox{0.674}{$\alpha_{3,3}$}};
				\node[rotate=-45] at (149.43,41.68) {\scalebox{0.674}{$\alpha_{5,3}$}};
				\node[rotate=45] at (154.11,33.04) {\scalebox{0.674}{$\alpha_{4,3}$}};
				\node at (89.09,52.85) {\scalebox{0.812}{$T_{4}$}};
				\node at (77.95,59.61) {\scalebox{0.677}{$\alpha_{5,4}$}};
				\node at (81.52,65.73) {\scalebox{0.677}{$\alpha_{4,4}$}};
				\node at (152.12,61.60) {\scalebox{0.812}{$T_{5}$}};
				\node at (77.26,33.56) {\scalebox{0.812}{$T_{6}$}};
				\node at (209.09,84.78) {\scalebox{0.812}{$T'_{1}$}};
				\node at (195.56,124.05) {\scalebox{0.812}{$T'_{2}$}};
				\node at (233.13,91.55) {\scalebox{0.812}{$T'_{3}$}};
				\node at (171.90,117.29) {\scalebox{0.812}{$T'_{4}$}};
				\node at (239.71,118.48) {\scalebox{0.812}{$T'_{5}$}};
				\node at (164.85,90.44) {\scalebox{0.812}{$T'_{6}$}};
				\node at (114.33,91.07) {\scalebox{0.798}{$T''_{1}$}};
				\node at (120.24,82.79) {\scalebox{0.677}{$\alpha_{2,1''}$}};
				\node at (137.39,98.76) {\scalebox{0.798}{$T''_{3}$}};
				\node[rotate=56] at (137.39,85.16) {\scalebox{0.677}{$\alpha_{2,3''}$}};
				\node at (100.82,129.91) {\scalebox{0.812}{$T''_{2}$}};
				\node at (77.16,123.15) {\scalebox{0.812}{$T''_{4}$}};
				\node at (144.97,124.34) {\scalebox{0.812}{$T''_{5}$}};
				\node at (70.11,96.30) {\scalebox{0.812}{$T''_{6}$}};
		\end{tikzpicture}}
		\caption{A period of $6$ tiles and its two translates in $5_{3+2}^{1}$.}
		\label{fig:unique-321}
	\end{figure}

	In Figure~\ref{fig:unique-321}, take an uncut tile $T_1$ and start at $\alpha_{3,1}$. Then
	\[
	\alpha_{3,1}\cdots=\alpha_3^2\alpha_4 = \thick^{\alpha_2}\alpha_{3,1}^{\alpha_4} \thick^{\alpha_3}\alpha_{4,2}^{\alpha_5} \thick^{\alpha_4}\alpha_{3,3}^{\alpha_2}\thick.
	\]
	This gives $T_2,T_3$. At the other end of $l_{3,1}$, the same AAD gives $T_4$ along $l_{2,2}$. At $\alpha_{5,3}$ and $\alpha_{5,4}$ we have $\alpha_5^4$. Hence $\alpha_{4,3}\cdots=\alpha_1\alpha_4$ gives $T_5$ along $l_{4,3}$, and $\alpha_{4,4}\cdots=\alpha_1\alpha_4$ gives $T_6$ along $l_{4,4}$. Since $l_{2,3}$ matches $l_{2,1}$ by reflection, the next match around $\alpha_{5,3}$ is in reverse. Thus $l_{2,5}$ matches $l_{2,6'}$, giving $T'_6$. At $\alpha_{1,2}$ we have
	\[
	\alpha_{1,2}\cdots=\alpha_1\alpha_2^2
	=\thick^{\alpha_5}\alpha_{1,2}^{\alpha_2}
	\thick^{\alpha_1}\alpha_{2,1''}^{\alpha_3}
	\thick^{\alpha_3}\alpha_{2,3''}^{\alpha_1}\thick.
	\]
	Matching $l_{1,2}$ with $l_{1,1''}$ gives $T''_1$, and matching $l_{2,1''}$ with $l_{2,3''}$ gives $T''_3$. Starting from $T'_6$, the matches along $l_{5,6'},l_{2,4'},l_{3,2'}$ give $T'_4,T'_2,T'_1$ in turn. The initial AAD now applies to $T'_1$ and $T''_1$. The translations from $T_6$ to $T'_6$ and from $T_1$ to $T''_1$ are independent by Appendix~\ref{sec:mod-32}. Repetition in both directions gives the periodic tiling in Figure~\ref{fig:tilings} with $N=6$. Hence $\#\mathcal T(P)=1$.
	
	\subsection{Uniqueness in \texorpdfstring{$5_{3+2}^{2}$}{5(3+2), case 2}}\label{app:count-322}
	
	In Appendix~\ref{sec:mod-32}, $(l_1,\ldots,l_5)=(t,l_2,1-t,1,1)$ with $0<t,l_2<1$. Since $l_2$ is nonconstant and symmetric under $t\mapsto1-t$, the lengths $t,1-t,l_2$ are generically independent over $\mathbb Q$. The angle line in Table~\ref{tab:systems} gives generically
	\[
	\mathrm{AVC}=\{\,(1,2,0,0,0),\ (0,1,1,0,1),\ (0,0,2,1,0),\ (2,0,0,2,0),\ (1,0,0,1,2),\ (0,0,0,0,4)\,\}.
	\]
	
	Only $\alpha_1\alpha_4$ and $\alpha_5^2$ can be half vertices. At the former, neither $l_1$ nor $l_3$ can end first on the internal ray, since $\alpha_2,\alpha_3$ are full. Thus $l_5$ matches $l_4$. At $\alpha_5^2$ both outer sides would be unit sides. A shorter side containing this vertex would put $\alpha_2$ or $\alpha_3$ inside one of them. A unit side would put $\alpha_5$ there and continue through another $\alpha_5^2$ by one unit. The original outer endpoint $\alpha_1$ or $\alpha_4$ would lie inside this continuation, giving a unit outer side at $\alpha_1\alpha_4$, a contradiction.
	
	Both endpoints of $l_2$ are full, so independence forces a match with another $l_2$. Likewise the outer sides at $\alpha_1\alpha_4$ face a unit side or $l_1,l_3$. Equal orders would give a joint at the cut. Opposite orders would join $\alpha_2,\alpha_3$ along $l_1,l_3$ instead of $l_2$. Thus only $l_4,l_5$ admit cuts, each into $(1-t,t)$ in label order since $\alpha_4$ cannot meet $\alpha_2$ and $\alpha_1$ cannot meet $\alpha_3$. Either cut gives $\alpha_2\alpha_3\alpha_5$ at $\alpha_5$, forcing both cuts.
	
	Matching two copies of $l_2$ in reverse gives $\alpha_2\alpha_3\alpha_5$ at both ends. Reflection gives $\alpha_1\alpha_2^2$ and $\alpha_3^2\alpha_4$. At the former, one copy of $l_1$ matches $l_1$ at $\alpha_1$ and the other lies along $l_5$. At the latter, one copy of $l_3$ matches $l_3$ at $\alpha_4$ and the other lies along $l_4$. Following these sides shows that $\alpha_1,\alpha_4$ occur only at these respective full vertices or at cuts. Both are full precisely on tiles with cuts, since at a half vertex the unit sides match.
	
	Thus reflection pairs a cut and an uncut tile, and reversal pairs two uncut tiles. Four uncut tiles meet at $\alpha_5^4$, with successive $l_4,l_5$ matches. At each opposite half vertex $\alpha_1\alpha_4$ one outer side leads to $\alpha_2\alpha_3\alpha_5$, the other to $\alpha_1\alpha_2^2$ or $\alpha_3^2\alpha_4$. The matches therefore alternate. Each group of four has two cut mirror partners, giving $\alpha_2\alpha_3\alpha_5$ frequency $\tfrac13$.
	
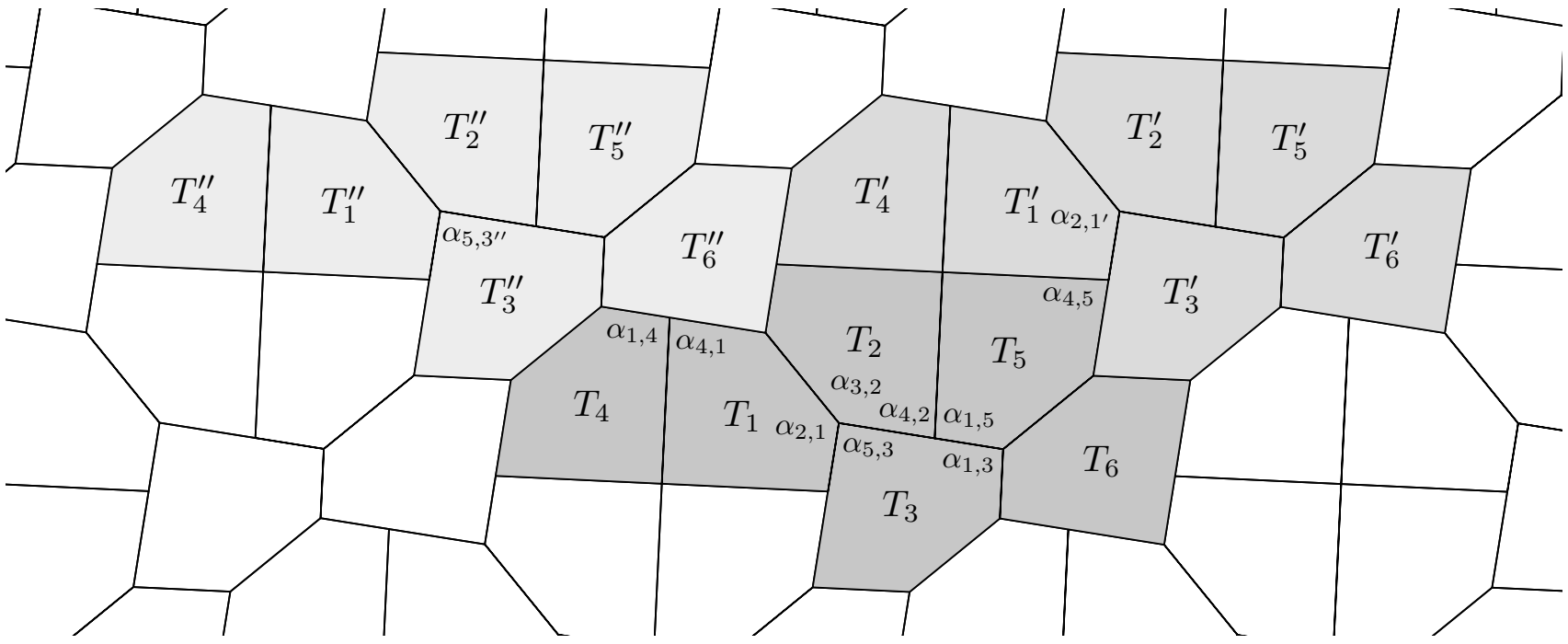
\begin{figure}[htbp]
		\centering
		\scalebox{0.89}{\begin{tikzpicture}[x=1pt,y=1pt,line width=.39pt,line join=round,line cap=round,every node/.style={inner sep=0pt,outer sep=0pt}]
				\clip (0,0) rectangle (357.90,144.00);
				\draw (-7.13,-3.25)--(8.61,-5.76)--(29.36,11.12)--(32.87,33.15)--(-5.33,34.95)--cycle
				(7.86,-21.68)--(8.61,-5.76)--(29.36,11.12)--(51.64,10.07)--(45.62,-27.69)--cycle
				(124.53,-15.55)--(127.04,0.18)--(110.16,20.94)--(88.13,24.44)--(86.33,-13.75)--cycle
				(112.66,36.67)--(110.16,20.94)--(127.04,0.18)--(149.07,-3.33)--(150.86,34.87)--cycle
				(164.80,-5.83)--(164.05,-21.75)--(143.30,-38.63)--(121.02,-37.58)--(127.04,0.18)--cycle;
				\draw (88.13,24.44)--(72.39,26.95)--(51.64,10.07)--(48.13,-11.96)--(86.33,-13.75)--cycle
				(149.07,-3.33)--(164.80,-5.83)--(185.55,11.05)--(189.06,33.08)--(150.86,34.87)--cycle
				(164.05,-21.75)--(164.80,-5.83)--(185.55,11.05)--(207.83,10.00)--(201.82,-27.77)--cycle
				(32.87,33.15)--(35.37,48.88)--(18.49,69.64)--(-3.54,73.15)--(-5.33,34.95)--cycle
				(21.00,85.37)--(18.49,69.64)--(35.37,48.88)--(57.40,45.38)--(59.20,83.57)--cycle;
				\draw (73.14,42.87)--(72.39,26.95)--(51.64,10.07)--(29.36,11.12)--(35.37,48.88)--cycle
				(57.40,45.38)--(73.14,42.87)--(93.89,59.75)--(97.40,81.78)--(59.20,83.57)--cycle
				(72.39,26.95)--(73.14,42.87)--(93.89,59.75)--(116.17,58.70)--(110.16,20.94)--cycle
				(-34.26,94.08)--(-18.52,91.57)--(2.23,108.45)--(5.74,130.48)--(-32.46,132.28)--cycle
				(-19.27,75.65)--(-18.52,91.57)--(2.23,108.45)--(24.51,107.40)--(18.49,69.64)--cycle;
				\draw (280.72,-15.62)--(283.23,0.11)--(266.35,20.86)--(244.32,24.37)--(242.52,-13.83)--cycle
				(268.86,36.60)--(266.35,20.86)--(283.23,0.11)--(305.26,-3.40)--(307.06,34.80)--cycle
				(321.00,-5.90)--(320.25,-21.82)--(299.50,-38.70)--(277.21,-37.65)--(283.23,0.11)--cycle
				(244.32,24.37)--(228.59,26.88)--(207.83,10.00)--(204.33,-12.03)--(242.52,-13.83)--cycle
				(305.26,-3.40)--(321.00,-5.90)--(341.75,10.98)--(345.26,33.01)--(307.06,34.80)--cycle;
				\draw (320.25,-21.82)--(321.00,-5.90)--(341.75,10.98)--(364.03,9.93)--(358.01,-27.84)--cycle
				(5.74,130.48)--(8.24,146.21)--(-8.64,166.96)--(-30.67,170.47)--(-32.46,132.28)--cycle
				(-6.13,182.70)--(-8.64,166.96)--(8.24,146.21)--(30.27,142.70)--(32.07,180.90)--cycle
				(46.01,140.20)--(45.26,124.28)--(24.51,107.40)--(2.23,108.45)--(8.24,146.21)--cycle
				(30.27,142.70)--(46.01,140.20)--(66.76,157.08)--(70.27,179.11)--(32.07,180.90)--cycle;
				\draw (45.26,124.28)--(46.01,140.20)--(66.76,157.08)--(89.04,156.03)--(83.03,118.26)--cycle
				(345.26,33.01)--(347.76,48.74)--(330.88,69.49)--(308.85,73.00)--(307.06,34.80)--cycle
				(333.39,85.23)--(330.88,69.49)--(347.76,48.74)--(369.79,45.23)--(371.59,83.43)--cycle
				(385.53,42.73)--(384.78,26.81)--(364.03,9.93)--(341.75,10.98)--(347.76,48.74)--cycle
				(308.85,73.00)--(293.12,75.51)--(272.37,58.63)--(268.86,36.60)--(307.06,34.80)--cycle;
				\draw (161.93,130.41)--(164.44,146.14)--(147.56,166.89)--(125.53,170.40)--(123.73,132.20)--cycle
				(150.07,182.63)--(147.56,166.89)--(164.44,146.14)--(186.47,142.63)--(188.26,180.83)--cycle
				(202.20,140.13)--(201.46,124.21)--(180.70,107.33)--(158.42,108.38)--(164.44,146.14)--cycle
				(125.53,170.40)--(109.79,172.91)--(89.04,156.03)--(85.53,134.00)--(123.73,132.20)--cycle
				(186.47,142.63)--(202.20,140.13)--(222.95,157.01)--(226.46,179.04)--(188.26,180.83)--cycle;
				\draw (201.46,124.21)--(202.20,140.13)--(222.95,157.01)--(245.24,155.96)--(239.22,118.19)--cycle
				(373.39,121.63)--(357.65,124.14)--(336.90,107.26)--(333.39,85.23)--(371.59,83.43)--cycle
				(318.13,130.34)--(320.63,146.07)--(303.75,166.82)--(281.72,170.33)--(279.93,132.13)--cycle
				(306.26,182.56)--(303.75,166.82)--(320.63,146.07)--(342.66,142.56)--(344.46,180.76)--cycle
				(358.40,140.05)--(357.65,124.14)--(336.90,107.26)--(314.62,108.31)--(320.63,146.07)--cycle;
				\draw (281.72,170.33)--(265.99,172.84)--(245.24,155.96)--(241.73,133.93)--(279.93,132.13)--cycle
				(342.66,142.56)--(358.40,140.05)--(379.15,156.93)--(382.66,178.96)--(344.46,180.76)--cycle
				(357.65,124.14)--(358.40,140.05)--(379.15,156.93)--(401.43,155.89)--(395.42,118.12)--cycle;
				\begin{scope}[shift={(0.00,0.00)}]
					\filldraw[fill=black!22] (189.06,33.08)--(191.57,48.81)--(174.69,69.56)--(152.66,73.07)--(150.86,34.87)--cycle
					(177.20,85.30)--(174.69,69.56)--(191.57,48.81)--(213.60,45.30)--(215.39,83.50)--cycle
					(229.33,42.80)--(228.59,26.88)--(207.83,10.00)--(185.55,11.05)--(191.57,48.81)--cycle
					(152.66,73.07)--(136.92,75.58)--(116.17,58.70)--(112.66,36.67)--(150.86,34.87)--cycle
					(213.60,45.30)--(229.33,42.80)--(250.08,59.68)--(253.59,81.71)--(215.39,83.50)--cycle
					(228.59,26.88)--(229.33,42.80)--(250.08,59.68)--(272.37,58.63)--(266.35,20.86)--cycle;
				\end{scope}
				\begin{scope}[shift={(64.53,48.63)}]
					\filldraw[fill=black!14] (189.06,33.08)--(191.57,48.81)--(174.69,69.56)--(152.66,73.07)--(150.86,34.87)--cycle
					(177.20,85.30)--(174.69,69.56)--(191.57,48.81)--(213.60,45.30)--(215.39,83.50)--cycle
					(229.33,42.80)--(228.59,26.88)--(207.83,10.00)--(185.55,11.05)--(191.57,48.81)--cycle
					(152.66,73.07)--(136.92,75.58)--(116.17,58.70)--(112.66,36.67)--(150.86,34.87)--cycle
					(213.60,45.30)--(229.33,42.80)--(250.08,59.68)--(253.59,81.71)--(215.39,83.50)--cycle
					(228.59,26.88)--(229.33,42.80)--(250.08,59.68)--(272.37,58.63)--(266.35,20.86)--cycle;
				\end{scope}
				\begin{scope}[shift={(-91.66,48.70)}]
					\filldraw[fill=black!7] (189.06,33.08)--(191.57,48.81)--(174.69,69.56)--(152.66,73.07)--(150.86,34.87)--cycle
					(177.20,85.30)--(174.69,69.56)--(191.57,48.81)--(213.60,45.30)--(215.39,83.50)--cycle
					(229.33,42.80)--(228.59,26.88)--(207.83,10.00)--(185.55,11.05)--(191.57,48.81)--cycle
					(152.66,73.07)--(136.92,75.58)--(116.17,58.70)--(112.66,36.67)--(150.86,34.87)--cycle
					(213.60,45.30)--(229.33,42.80)--(250.08,59.68)--(253.59,81.71)--(215.39,83.50)--cycle
					(228.59,26.88)--(229.33,42.80)--(250.08,59.68)--(272.37,58.63)--(266.35,20.86)--cycle;
				\end{scope}
				\node at (169.40,50.38) {\scalebox{0.848}{$T_{1}$}};
				\node at (182.99,46.68) {\scalebox{0.708}{$\alpha_{2,1}$}};
				\node at (160.13,66.45) {\scalebox{0.708}{$\alpha_{4,1}$}};
				\node at (197.56,67.55) {\scalebox{0.848}{$T_{2}$}};
				\node at (195.70,57.04) {\scalebox{0.708}{$\alpha_{3,2}$}};
				\node at (206.82,50.86) {\scalebox{0.708}{$\alpha_{4,2}$}};
				\node at (205.94,29.78) {\scalebox{0.848}{$T_{3}$}};
				\node at (221.39,39.04) {\scalebox{0.708}{$\alpha_{1,3}$}};
				\node at (198.53,42.75) {\scalebox{0.708}{$\alpha_{5,3}$}};
				\node at (134.91,52.79) {\scalebox{0.848}{$T_{4}$}};
				\node at (144.18,68.86) {\scalebox{0.708}{$\alpha_{1,4}$}};
				\node at (230.90,65.05) {\scalebox{0.848}{$T_{5}$}};
				\node at (221.63,49.60) {\scalebox{0.708}{$\alpha_{1,5}$}};
				\node at (244.50,77.41) {\scalebox{0.708}{$\alpha_{4,5}$}};
				\node at (252.07,40.02) {\scalebox{0.848}{$T_{6}$}};
				\node at (233.93,99.01) {\scalebox{0.848}{$T'_{1}$}};
				\node at (247.26,95.08) {\scalebox{0.708}{$\alpha_{2,1'}$}};
				\node at (262.09,116.18) {\scalebox{0.848}{$T'_{2}$}};
				\node at (270.47,78.41) {\scalebox{0.848}{$T'_{3}$}};
				\node at (199.44,101.42) {\scalebox{0.848}{$T'_{4}$}};
				\node at (295.43,113.68) {\scalebox{0.848}{$T'_{5}$}};
				\node at (316.60,88.65) {\scalebox{0.848}{$T'_{6}$}};
				\node at (77.74,99.08) {\scalebox{0.848}{$T''_{1}$}};
				\node at (105.90,116.25) {\scalebox{0.848}{$T''_{2}$}};
				\node at (114.28,78.48) {\scalebox{0.848}{$T''_{3}$}};
				\node at (108.11,91.07) {\scalebox{0.708}{$\alpha_{5,3''}$}};
				\node at (43.25,101.49) {\scalebox{0.848}{$T''_{4}$}};
				\node at (139.24,113.75) {\scalebox{0.848}{$T''_{5}$}};
				\node at (160.41,88.72) {\scalebox{0.848}{$T''_{6}$}};
		\end{tikzpicture}}
		\caption{A period of $6$ tiles and its two translates in $5_{3+2}^{2}$.}
		\label{fig:unique-322}
	\end{figure}

	In Figure~\ref{fig:unique-322}, take $T_1$ supplying $\alpha_2$ at $\alpha_2\alpha_3\alpha_5$. Here $l_{2,1}$ matches $l_{2,2}$ in reverse. Then
	\[
	\alpha_{2,1}\cdots=\alpha_2\alpha_3\alpha_5 = \thick^{\alpha_1}\alpha_{2,1}^{\alpha_3} \thick^{\alpha_2}\alpha_{3,2}^{\alpha_4} \thick^{\alpha_1}\alpha_{5,3}^{\alpha_4}\thick.
	\]
	This gives $T_2,T_3$. The unit sides determine $T_4,T_5$ by
	\[
	\alpha_{4,1}\alpha_{1,4}=\alpha_1\alpha_4 =\thick^{\alpha_3}\alpha_{4,1}^{\alpha_5} \thick^{\alpha_5}\alpha_{1,4}^{\alpha_2}\thick,\qquad \alpha_{4,2}\alpha_{1,5}=\alpha_1\alpha_4 =\thick^{\alpha_3}\alpha_{4,2}^{\alpha_5} \thick^{\alpha_5}\alpha_{1,5}^{\alpha_2}\thick.
	\]
	Since $l_{4,3}$ and $l_{5,3}$ are cut, $\alpha_{1,3}$ occurs at $\alpha_1\alpha_2^2$. Thus $l_{1,3}$ matches $l_{1,6}$ in reverse, giving $T_6$. The same AAD as at $\alpha_{4,1}$ applies at $\alpha_{4,5}$ and gives $T'_1$ along $l_{4,5}$. Around $\alpha_5^4$, the reversed match along $l_{2,1}$ is followed by a reflected match along $l_{2,4}$, giving $T''_3$. Likewise the reflected match along $l_{2,5}$ is followed by a reversed match along $l_{2,1'}$. Repeating the initial AAD at $\alpha_{2,1'}$ and $\alpha_{5,3''}$ determines both translates. The translation from $T_1$ to $T'_1$ is the first period of Appendix~\ref{sec:mod-32}, and that from $T_3$ to $T''_3$ is the sum of the two periods. Thus the two translations generate the same lattice. Repetition in both directions gives the periodic tiling in Figure~\ref{fig:tilings} with $N=6$. Hence $\#\mathcal T(P)=1$.
	
	\subsection{Uniqueness in \texorpdfstring{$5_{3+2}^{3}$}{5(3+2), case 3}}\label{app:count-323}
	
	In Appendix~\ref{sec:mod-32}, $(l_1,\ldots,l_5)=(2t,l_2,t,1,1)$. As $\theta=\alpha_5\to0$, $t\sim5\theta^2/2$ and $l_2\sim\theta$, so $1,t,l_2$ are generically independent over $\mathbb Q$. The angles vary along the line in Table~\ref{tab:systems}, giving generically
	\[
	\begin{aligned}
		\mathrm{AVC}=\{\,&(1,0,0,1,0),\ (0,2,0,1,0),\ (0,0,4,0,0),\ (1,0,2,0,2),\ (0,1,3,0,1),\ (2,0,0,0,4),\\
		&(1,1,1,0,3),\ (0,2,2,0,2),\ (1,2,0,0,4),\ (0,3,1,0,3),\ (0,4,0,0,4)\,\}.
	\end{aligned}
	\]
	The candidate half vertices are $\alpha_3^2$, $\alpha_1\alpha_5^2$, $\alpha_2\alpha_3\alpha_5$ and $\alpha_2^2\alpha_5^2$.
	
	At $\alpha_3$, an internal $l_3$ ends at the reflex corner $\alpha_4$. Independence forces another $l_3$ opposite it, giving either two reflex corners together or $\alpha_3$ with $\alpha_4$. Thus $l_3$ is outer. At $\alpha_2\alpha_3\alpha_5$, $l_4$ must also be outer, since it ends at $\alpha_4$ and neither other corner supplies a unit side. Opposite these two sides of total length $t+1$ are $l_3$ and a unit side. Their joint cannot coincide with the half vertex, so the reflex end of $l_3$ meets another reflex corner or lies inside a side.
	
	Thus every $\alpha_3$ belongs to $\alpha_3^2$, with the two copies of $l_2$ matched by reflection. The two outer copies of $l_3$ face a single $l_1$, since a chain of two copies of $l_3$ would have a joint at the half vertex. Its ends give $\alpha_1\alpha_4$ and $\alpha_2^2\alpha_4$.
	
	At $\alpha_5$, an internal $l_4$ requires a unit side ending at $\alpha_1$ or $\alpha_2$, hence $l_5$ of another $\alpha_5$. At a full vertex this would use all rays of the $\alpha_5$ corners, leaving no room for other labels. At a half vertex the two $\alpha_5$ cannot both have $l_4$ outer, since the opposite unit sides would have a joint there. Thus they are consecutive with one $l_4$ outer and both copies of $l_5$ internal.
	
	At $\alpha_1\alpha_5^2$, $l_1$ must be outer. Otherwise both outer sides are unit sides ending at $\alpha_4$ and $\alpha_5$ with the corresponding sides internal, again forcing two opposite unit sides. At $\alpha_2^2\alpha_5^2$, the two copies of $l_2$ match, so $l_1$ meets $l_5$. If $l_5$ ends first, it is outer at $\alpha_1$, a contradiction. If $l_1$ ends first, it continues through $\alpha_1\alpha_5^2$ along $l_4$ of length one, giving the same contradiction. The four remaining types each have frequency $\tfrac12$ by~\eqref{eq:vertex-balance}.
	
\begin{figure}[htbp]
		\centering
		\scalebox{0.89}{\begin{tikzpicture}[x=1pt,y=1pt,line width=.39pt,line join=round,line cap=round,every node/.style={inner sep=0pt,outer sep=0pt}]
				\clip (0,0) rectangle (361.72,153.00);
				\draw (18.20,139.55)--(-25.61,126.99)--(-17.76,152.66)--(4.03,146.00)--(22.01,166.69)--cycle
				(33.93,180.40)--(4.03,146.00)--(-3.37,171.81)--(18.53,178.10)--(22.35,205.23)--cycle
				(-39.55,159.33)--(4.03,146.00)--(-3.37,171.81)--(-25.27,165.53)--(-42.89,186.53)--cycle
				(98.83,160.55)--(128.12,125.64)--(135.97,151.32)--(114.18,157.99)--(110.84,185.19)--cycle
				(171.93,138.21)--(128.12,125.64)--(135.97,151.32)--(157.76,144.66)--(175.74,165.34)--cycle;
				\draw (22.01,166.69)--(51.91,201.08)--(59.31,175.27)--(37.41,168.99)--(33.59,141.85)--cycle
				(187.66,179.05)--(157.76,144.66)--(150.36,170.47)--(172.26,176.75)--(176.08,203.89)--cycle
				(114.18,157.99)--(157.76,144.66)--(150.36,170.47)--(128.46,164.19)--(110.84,185.19)--cycle
				(252.56,159.21)--(281.85,124.30)--(289.70,149.98)--(267.91,156.64)--(264.57,183.84)--cycle
				(325.66,136.86)--(281.85,124.30)--(289.70,149.98)--(311.49,143.32)--(329.47,164.00)--cycle;
				\draw (175.74,165.34)--(205.64,199.74)--(213.04,173.93)--(191.14,167.65)--(187.32,140.51)--cycle
				(341.39,177.71)--(311.49,143.32)--(304.09,169.13)--(326.00,175.41)--(329.81,202.55)--cycle
				(267.91,156.64)--(311.49,143.32)--(304.09,169.13)--(282.19,162.85)--(264.57,183.84)--cycle
				(329.47,164.00)--(359.37,198.40)--(366.77,172.58)--(344.87,166.30)--(341.06,139.17)--cycle
				(17.86,101.00)--(-25.95,88.44)--(-18.10,114.12)--(3.69,107.45)--(21.67,128.14)--cycle;
				\draw (33.59,141.85)--(3.69,107.45)--(-3.71,133.27)--(18.20,139.55)--(22.01,166.69)--cycle
				(-39.89,120.78)--(3.69,107.45)--(-3.71,133.27)--(-25.61,126.99)--(-43.23,147.98)--cycle
				(110.50,146.64)--(81.21,181.55)--(73.36,155.87)--(95.15,149.21)--(98.49,122.01)--cycle
				(37.41,168.99)--(81.21,181.55)--(73.36,155.87)--(51.57,162.53)--(33.59,141.85)--cycle
				(98.49,122.01)--(127.78,87.10)--(135.63,112.78)--(113.84,119.44)--(110.50,146.64)--cycle;
				\draw (171.59,99.66)--(127.78,87.10)--(135.63,112.78)--(157.43,106.11)--(175.40,126.80)--cycle
				(21.67,128.14)--(51.57,162.53)--(58.97,136.72)--(37.07,130.44)--(33.25,103.30)--cycle
				(95.15,149.21)--(51.57,162.53)--(58.97,136.72)--(80.88,143.00)--(98.49,122.01)--cycle
				(187.32,140.51)--(157.43,106.11)--(150.02,131.93)--(171.93,138.21)--(175.74,165.34)--cycle
				(113.84,119.44)--(157.43,106.11)--(150.02,131.93)--(128.12,125.64)--(110.50,146.64)--cycle;
				\draw (264.24,145.30)--(234.94,180.21)--(227.09,154.53)--(248.88,147.87)--(252.22,120.66)--cycle
				(191.14,167.65)--(234.94,180.21)--(227.09,154.53)--(205.30,161.19)--(187.32,140.51)--cycle
				(252.22,120.66)--(281.52,85.75)--(289.37,111.43)--(267.58,118.10)--(264.24,145.30)--cycle
				(325.32,98.32)--(281.52,85.75)--(289.37,111.43)--(311.16,104.77)--(329.14,125.45)--cycle
				(175.40,126.80)--(205.30,161.19)--(212.70,135.38)--(190.80,129.10)--(186.99,101.96)--cycle;
				\draw (248.88,147.87)--(205.30,161.19)--(212.70,135.38)--(234.61,141.66)--(252.22,120.66)--cycle
				(341.06,139.17)--(311.16,104.77)--(303.76,130.58)--(325.66,136.86)--(329.47,164.00)--cycle
				(267.58,118.10)--(311.16,104.77)--(303.76,130.58)--(281.85,124.30)--(264.24,145.30)--cycle
				(344.87,166.30)--(388.68,178.86)--(380.82,153.19)--(359.03,159.85)--(341.06,139.17)--cycle
				(329.14,125.45)--(359.03,159.85)--(366.44,134.04)--(344.53,127.76)--(340.72,100.62)--cycle;
				\draw (402.62,146.52)--(359.03,159.85)--(366.44,134.04)--(388.34,140.32)--(405.96,119.32)--cycle
				(17.52,62.45)--(-26.28,49.89)--(-18.43,75.57)--(3.36,68.91)--(21.34,89.59)--cycle
				(33.25,103.30)--(3.36,68.91)--(-4.04,94.72)--(17.86,101.00)--(21.67,128.14)--cycle
				(-40.22,82.23)--(3.36,68.91)--(-4.04,94.72)--(-25.95,88.44)--(-43.56,109.43)--cycle
				(344.53,127.76)--(388.34,140.32)--(380.49,114.64)--(358.70,121.30)--(340.72,100.62)--cycle;
				\draw (328.80,86.91)--(358.70,121.30)--(366.10,95.49)--(344.20,89.21)--(340.38,62.07)--cycle
				(402.28,107.98)--(358.70,121.30)--(366.10,95.49)--(388.00,101.77)--(405.62,80.78)--cycle
				(17.19,23.90)--(-26.62,11.34)--(-18.77,37.02)--(3.02,30.36)--(21.00,51.04)--cycle
				(32.92,64.75)--(3.02,30.36)--(-4.38,56.17)--(17.52,62.45)--(21.34,89.59)--cycle
				(-40.56,43.68)--(3.02,30.36)--(-4.38,56.17)--(-26.28,49.89)--(-43.90,70.88)--cycle;
				\draw (263.56,68.20)--(234.27,103.11)--(226.42,77.43)--(248.21,70.77)--(251.55,43.57)--cycle
				(190.46,90.55)--(234.27,103.11)--(226.42,77.43)--(204.63,84.09)--(186.65,63.41)--cycle
				(251.55,43.57)--(280.84,8.66)--(288.69,34.34)--(266.90,41.00)--(263.56,68.20)--cycle
				(324.65,21.22)--(280.84,8.66)--(288.69,34.34)--(310.48,27.68)--(328.46,48.36)--cycle
				(174.73,49.70)--(204.63,84.09)--(212.03,58.28)--(190.13,52.00)--(186.31,24.86)--cycle;
				\draw (248.21,70.77)--(204.63,84.09)--(212.03,58.28)--(233.93,64.56)--(251.55,43.57)--cycle
				(340.38,62.07)--(310.48,27.68)--(303.08,53.49)--(324.99,59.77)--(328.80,86.91)--cycle
				(266.90,41.00)--(310.48,27.68)--(303.08,53.49)--(281.18,47.21)--(263.56,68.20)--cycle
				(344.20,89.21)--(388.00,101.77)--(380.15,76.09)--(358.36,82.75)--(340.38,62.07)--cycle
				(328.46,48.36)--(358.36,82.75)--(365.76,56.94)--(343.86,50.66)--(340.05,23.52)--cycle;
				\draw (401.94,69.43)--(358.36,82.75)--(365.76,56.94)--(387.67,63.22)--(405.28,42.23)--cycle
				(16.85,-14.65)--(-26.96,-27.21)--(-19.11,-1.53)--(2.68,-8.19)--(20.66,12.49)--cycle
				(32.58,26.20)--(2.68,-8.19)--(-4.72,17.62)--(17.19,23.90)--(21.00,51.04)--cycle
				(-40.90,5.13)--(2.68,-8.19)--(-4.72,17.62)--(-26.62,11.34)--(-44.24,32.34)--cycle
				(109.50,30.99)--(80.20,65.90)--(72.35,40.22)--(94.14,33.56)--(97.48,6.36)--cycle;
				\draw (36.40,53.34)--(80.20,65.90)--(72.35,40.22)--(50.56,46.89)--(32.58,26.20)--cycle
				(97.48,6.36)--(126.77,-28.55)--(134.63,-2.87)--(112.84,3.79)--(109.50,30.99)--cycle
				(170.58,-15.99)--(126.77,-28.55)--(134.63,-2.87)--(156.42,-9.53)--(174.40,11.15)--cycle
				(20.66,12.49)--(50.56,46.89)--(57.96,21.07)--(36.06,14.79)--(32.25,-12.34)--cycle
				(94.14,33.56)--(50.56,46.89)--(57.96,21.07)--(79.87,27.36)--(97.48,6.36)--cycle;
				\draw (186.31,24.86)--(156.42,-9.53)--(149.01,16.28)--(170.92,22.56)--(174.73,49.70)--cycle
				(112.84,3.79)--(156.42,-9.53)--(149.01,16.28)--(127.11,10.00)--(109.50,30.99)--cycle
				(263.23,29.65)--(233.93,64.56)--(226.08,38.88)--(247.87,32.22)--(251.21,5.02)--cycle
				(190.13,52.00)--(233.93,64.56)--(226.08,38.88)--(204.29,45.55)--(186.31,24.86)--cycle
				(251.21,5.02)--(280.51,-29.89)--(288.36,-4.21)--(266.57,2.45)--(263.23,29.65)--cycle;
				\draw (324.31,-17.33)--(280.51,-29.89)--(288.36,-4.21)--(310.15,-10.87)--(328.13,9.81)--cycle
				(174.40,11.15)--(204.29,45.55)--(211.69,19.73)--(189.79,13.45)--(185.98,-13.69)--cycle
				(247.87,32.22)--(204.29,45.55)--(211.69,19.73)--(233.60,26.01)--(251.21,5.02)--cycle
				(340.05,23.52)--(310.15,-10.87)--(302.75,14.94)--(324.65,21.22)--(328.46,48.36)--cycle
				(266.57,2.45)--(310.15,-10.87)--(302.75,14.94)--(280.84,8.66)--(263.23,29.65)--cycle;
				\draw (343.86,50.66)--(387.67,63.22)--(379.82,37.54)--(358.03,44.20)--(340.05,23.52)--cycle
				(328.13,9.81)--(358.03,44.20)--(365.43,18.39)--(343.52,12.11)--(339.71,-15.03)--cycle
				(401.61,30.88)--(358.03,44.20)--(365.43,18.39)--(387.33,24.67)--(404.95,3.68)--cycle
				(32.25,-12.34)--(2.35,-46.74)--(-5.05,-20.93)--(16.85,-14.65)--(20.66,12.49)--cycle
				(109.16,-7.55)--(79.87,27.36)--(72.02,1.68)--(93.81,-4.99)--(97.15,-32.19)--cycle;
				\draw (36.06,14.79)--(79.87,27.36)--(72.02,1.68)--(50.23,8.34)--(32.25,-12.34)--cycle
				(20.33,-26.05)--(50.23,8.34)--(57.63,-17.47)--(35.72,-23.75)--(31.91,-50.89)--cycle
				(93.81,-4.99)--(50.23,8.34)--(57.63,-17.47)--(79.53,-11.19)--(97.15,-32.19)--cycle
				(185.98,-13.69)--(156.08,-48.08)--(148.68,-22.27)--(170.58,-15.99)--(174.40,11.15)--cycle
				(262.89,-8.90)--(233.60,26.01)--(225.75,0.34)--(247.54,-6.33)--(250.88,-33.53)--cycle;
				\draw (189.79,13.45)--(233.60,26.01)--(225.75,0.34)--(203.96,7.00)--(185.98,-13.69)--cycle
				(174.06,-27.40)--(203.96,7.00)--(211.36,-18.81)--(189.46,-25.10)--(185.64,-52.23)--cycle
				(247.54,-6.33)--(203.96,7.00)--(211.36,-18.81)--(233.26,-12.53)--(250.88,-33.53)--cycle
				(339.71,-15.03)--(309.81,-49.42)--(302.41,-23.61)--(324.31,-17.33)--(328.13,9.81)--cycle
				(343.52,12.11)--(387.33,24.67)--(379.48,-1.01)--(357.69,5.66)--(339.71,-15.03)--cycle;
				\draw (327.79,-28.74)--(357.69,5.66)--(365.09,-20.16)--(343.19,-26.44)--(339.37,-53.58)--cycle
				(401.27,-7.67)--(357.69,5.66)--(365.09,-20.16)--(386.99,-13.88)--(404.61,-34.87)--cycle;
				\begin{scope}[shift={(0.00,0.00)}]
					\filldraw[fill=black!22] (110.17,108.09)--(80.88,143.00)--(73.02,117.32)--(94.81,110.66)--(98.15,83.46)--cycle
					(37.07,130.44)--(80.88,143.00)--(73.02,117.32)--(51.23,123.98)--(33.25,103.30)--cycle
					(98.15,83.46)--(127.45,48.55)--(135.30,74.23)--(113.51,80.89)--(110.17,108.09)--cycle
					(171.25,61.11)--(127.45,48.55)--(135.30,74.23)--(157.09,67.56)--(175.07,88.25)--cycle
					(21.34,89.59)--(51.23,123.98)--(58.64,98.17)--(36.73,91.89)--(32.92,64.75)--cycle
					(94.81,110.66)--(51.23,123.98)--(58.64,98.17)--(80.54,104.45)--(98.15,83.46)--cycle
					(186.99,101.96)--(157.09,67.56)--(149.69,93.38)--(171.59,99.66)--(175.40,126.80)--cycle
					(113.51,80.89)--(157.09,67.56)--(149.69,93.38)--(127.78,87.10)--(110.17,108.09)--cycle;
				\end{scope}
				\begin{scope}[shift={(-0.34,-38.55)}]
					\filldraw[fill=black!14] (110.17,108.09)--(80.88,143.00)--(73.02,117.32)--(94.81,110.66)--(98.15,83.46)--cycle
					(37.07,130.44)--(80.88,143.00)--(73.02,117.32)--(51.23,123.98)--(33.25,103.30)--cycle
					(98.15,83.46)--(127.45,48.55)--(135.30,74.23)--(113.51,80.89)--(110.17,108.09)--cycle
					(171.25,61.11)--(127.45,48.55)--(135.30,74.23)--(157.09,67.56)--(175.07,88.25)--cycle
					(21.34,89.59)--(51.23,123.98)--(58.64,98.17)--(36.73,91.89)--(32.92,64.75)--cycle
					(94.81,110.66)--(51.23,123.98)--(58.64,98.17)--(80.54,104.45)--(98.15,83.46)--cycle
					(186.99,101.96)--(157.09,67.56)--(149.69,93.38)--(171.59,99.66)--(175.40,126.80)--cycle
					(113.51,80.89)--(157.09,67.56)--(149.69,93.38)--(127.78,87.10)--(110.17,108.09)--cycle;
				\end{scope}
				\begin{scope}[shift={(153.73,-1.34)}]
					\filldraw[fill=black!7] (110.17,108.09)--(80.88,143.00)--(73.02,117.32)--(94.81,110.66)--(98.15,83.46)--cycle
					(37.07,130.44)--(80.88,143.00)--(73.02,117.32)--(51.23,123.98)--(33.25,103.30)--cycle
					(98.15,83.46)--(127.45,48.55)--(135.30,74.23)--(113.51,80.89)--(110.17,108.09)--cycle
					(171.25,61.11)--(127.45,48.55)--(135.30,74.23)--(157.09,67.56)--(175.07,88.25)--cycle
					(21.34,89.59)--(51.23,123.98)--(58.64,98.17)--(36.73,91.89)--(32.92,64.75)--cycle
					(94.81,110.66)--(51.23,123.98)--(58.64,98.17)--(80.54,104.45)--(98.15,83.46)--cycle
					(186.99,101.96)--(157.09,67.56)--(149.69,93.38)--(171.59,99.66)--(175.40,126.80)--cycle
					(113.51,80.89)--(157.09,67.56)--(149.69,93.38)--(127.78,87.10)--(110.17,108.09)--cycle;
				\end{scope}
				\node at (84.14,127.95) {\scalebox{0.831}{$T_{1}$}};
				\node at (102.06,107.56) {\scalebox{0.613}{$\alpha_{1,1}$}};
				\node at (82.29,120.54) {\scalebox{0.674}{$\alpha_{3,1}$}};
				\node[rotate=-30] at (94.65,115.59) {\scalebox{0.674}{$\alpha_{4,1}$}};
				\node[rotate=-83] at (99.59,98.91) {\scalebox{0.613}{$\alpha_{5,1}$}};
				\node at (55.50,129.26) {\scalebox{0.831}{$T_{2}$}};
				\node at (67.24,125.55) {\scalebox{0.674}{$\alpha_{3,2}$}};
				\node at (122.87,68.33) {\scalebox{0.831}{$T_{3}$}};
				\node at (113.60,75.74) {\scalebox{0.674}{$\alpha_{4,3}$}};
				\node[rotate=-83] at (108.66,91.81) {\scalebox{0.674}{$\alpha_{5,3}$}};
				\node at (147.84,62.76) {\scalebox{0.831}{$T_{4}$}};
				\node at (45.44,103.68) {\scalebox{0.831}{$T_{5}$}};
				\node at (36.79,96.88) {\scalebox{0.674}{$\alpha_{4,5}$}};
				\node at (62.97,111.89) {\scalebox{0.831}{$T_{6}$}};
				\node at (88.31,106.33) {\scalebox{0.674}{$\alpha_{1,6}$}};
				\node at (75.33,108.80) {\scalebox{0.674}{$\alpha_{4,6}$}};
				\node[rotate=-56] at (91.40,97.06) {\scalebox{0.613}{$\alpha_{5,6}$}};
				\node at (162.05,87.34) {\scalebox{0.831}{$T_{7}$}};
				\node at (178.73,102.78) {\scalebox{0.669}{$\alpha_{1,7}$}};
				\node at (170.70,94.13) {\scalebox{0.669}{$\alpha_{4,7}$}};
				\node at (214.17,127.92) {\scalebox{0.834}{$T''_{2}$}};
				\node[rotate=56] at (195.63,118.65) {\scalebox{0.644}{$\alpha_{5,2''}$}};
				\node at (137.36,81.77) {\scalebox{0.831}{$T_{8}$}};
				\node at (120.68,84.25) {\scalebox{0.674}{$\alpha_{1,8}$}};
				\node[rotate=-56] at (116.97,94.75) {\scalebox{0.613}{$\alpha_{5,8}$}};
				\node at (89.98,81.37) {\scalebox{0.831}{$T'_{1}$}};
				\node at (60.10,90.71) {\scalebox{0.831}{$T'_{2}$}};
				\node at (118.82,32.25) {\scalebox{0.831}{$T'_{3}$}};
				\node at (147.50,24.21) {\scalebox{0.831}{$T'_{4}$}};
				\node at (41.39,62.66) {\scalebox{0.831}{$T'_{5}$}};
				\node at (71.28,70.87) {\scalebox{0.831}{$T'_{6}$}};
				\node at (166.65,51.88) {\scalebox{0.831}{$T'_{7}$}};
				\node at (137.02,43.22) {\scalebox{0.831}{$T'_{8}$}};
				\node at (242.20,119.82) {\scalebox{0.831}{$T''_{1}$}};
				\node at (274.75,68.22) {\scalebox{0.831}{$T''_{3}$}};
				\node at (301.57,61.42) {\scalebox{0.831}{$T''_{4}$}};
				\node at (197.32,101.11) {\scalebox{0.831}{$T''_{5}$}};
				\node at (225.35,108.08) {\scalebox{0.831}{$T''_{6}$}};
				\node at (317.63,87.23) {\scalebox{0.831}{$T''_{7}$}};
				\node at (291.09,80.43) {\scalebox{0.831}{$T''_{8}$}};
		\end{tikzpicture}}
		\caption{A period of $8$ tiles and its two translates in $5_{3+2}^{3}$.}
		\label{fig:unique-323}
	\end{figure}
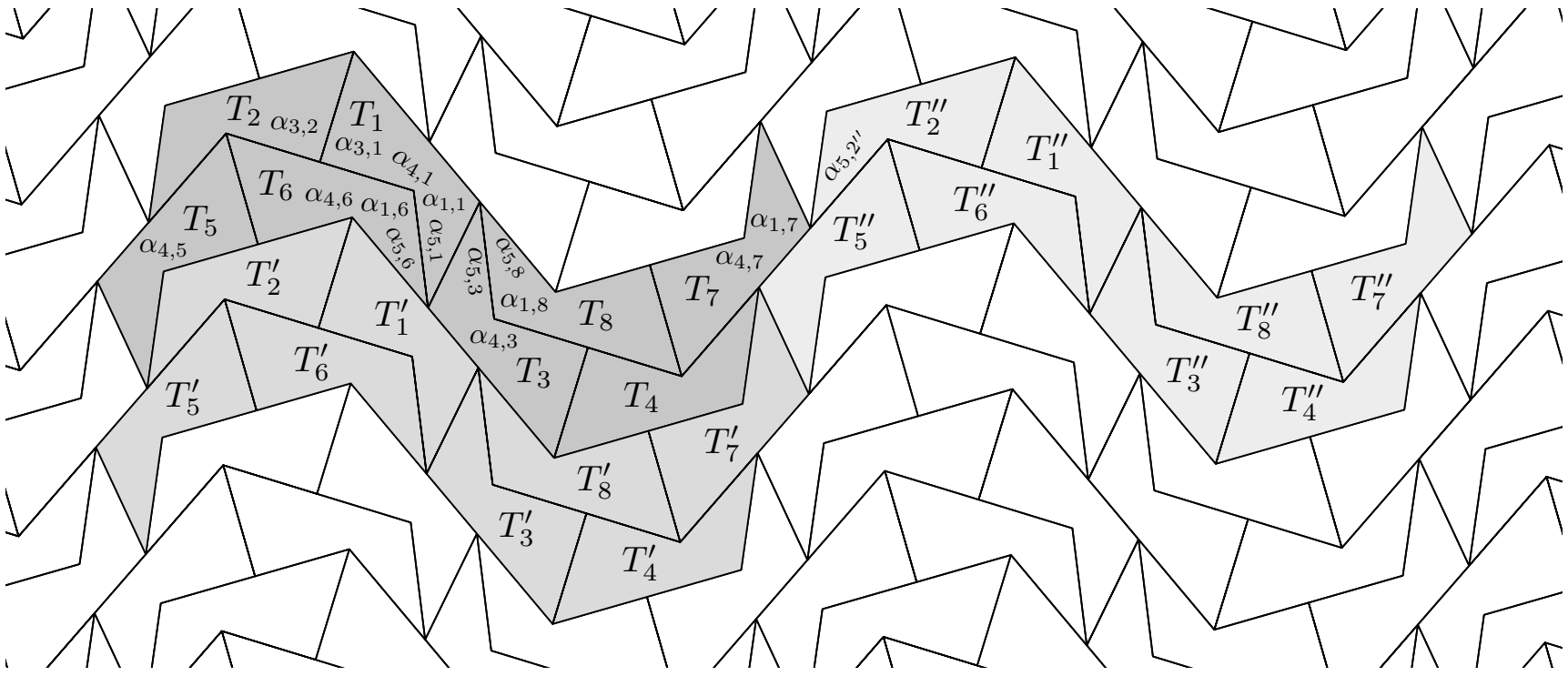

	In Figure~\ref{fig:unique-323}, take $T_1$ supplying $\alpha_4$ at $\alpha_1\alpha_4$. We have
	\[
	\alpha_{3,2}\alpha_{3,1} =\alpha_3^2 =\thick^{\alpha_4}\alpha_{3,2}^{\alpha_2} \thick^{\alpha_2}\alpha_{3,1}^{\alpha_4}\thick,\qquad \alpha_{4,1}\alpha_{1,6} =\alpha_1\alpha_4 =\thick^{\alpha_3}\alpha_{4,1}^{\alpha_5} \thick^{\alpha_5}\alpha_{1,6}^{\alpha_2}\thick.
	\]
	These AADs determine $T_2$ along $l_{2,1}$ and $T_6$ along $l_{4,1}$. The first AAD along $l_{2,6}$ gives $T_5$. Since $\alpha_{5,1}$ meets $\alpha_{5,6}$, repeating the second AAD at $\alpha_{4,6}$ or $\alpha_{1,1}$ would put three $\alpha_5$ together. Thus $\alpha_{4,6}\cdots=\alpha_2^2\alpha_4$ and $\alpha_{4,5}\cdots=\alpha_1\alpha_4$. At $\alpha_{1,1}$,
	\[
	\alpha_{5,8}\alpha_{5,3}\alpha_{1,1} =\alpha_1\alpha_5^2 =\thick^{\alpha_4}\alpha_{5,8}^{\alpha_1} \thick^{\alpha_4}\alpha_{5,3}^{\alpha_1} \thick^{\alpha_5}\alpha_{1,1}^{\alpha_2}\thick.
	\]
	Matching $l_{5,1}$ with $l_{5,3}$ and $l_{4,3}$ with $l_{5,8}$ gives $T_3,T_8$. Matching $l_{2,3}$ and $l_{2,8}$ by reflection gives $T_4$ and $T_7$, respectively.
	
	As at $\alpha_{4,1}$, matching $l_{4,5}$ with $l_{5,2'}$ determines $T'_2$. Since $\alpha_{4,3}$ meets $\alpha_{1,8}$, the argument at $\alpha_{4,1}\alpha_{1,6}$ gives $\alpha_{4,7}\cdots=\alpha_1\alpha_4$. At $\alpha_{1,7}$ the AAD at $\alpha_{1,1}$ in reverse order gives $\alpha_{5,2''}$ as the last corner, determining $T''_2$. Reflection across $l_{2,2'}$ and $l_{2,2''}$ gives $T'_1$ and $T''_1$. The same AADs complete both translates. The translations from $T_1$ to $T'_1$ and $T''_1$ are independent by Appendix~\ref{sec:mod-32}. Repetition in both directions gives the periodic tiling in Figure~\ref{fig:tilings} with $N=8$. Hence $\#\mathcal T(P)=1$.
	
	\subsection{Uniqueness in \texorpdfstring{$5_{3+2}^{4}$}{5(3+2), case 4}}\label{app:count-324}
	
	In Appendix~\ref{sec:mod-32}, $(l_1,\ldots,l_5)=(2-t,l_2,1,t,t)$. For $\pi/5<\theta=\alpha_5<\pi/3$ we have $2\cos^2\theta+2\cos\theta<3$, so $t<1/2<l_2=2\sin\theta(1-t\cos\theta)$. As $t\to0$, $l_2\to\sqrt3$, so $1,t,l_2$ are generically independent over $\mathbb Q$. The angles vary along the line in Table~\ref{tab:systems}, giving generically
	\[
	\begin{aligned}
		\mathrm{AVC}=\{\,&(1,0,0,1,0),\ (0,0,0,1,2),\ (0,0,4,0,0),\ (1,2,2,0,0),\ (0,1,3,0,1),\ (2,4,0,0,0),\\
		&(1,3,1,0,1),\ (0,2,2,0,2),\ (1,4,0,0,2),\ (0,3,1,0,3),\ (0,4,0,0,4)\,\}.
	\end{aligned}
	\]
	The candidate half vertices are $\alpha_3^2$, $\alpha_1\alpha_2^2$, $\alpha_2\alpha_3\alpha_5$ and $\alpha_2^2\alpha_5^2$.
	
	As in Appendix~\ref{app:count-323}, the reflex end forces $l_3$ of $\alpha_3$ to be outer. At $\alpha_2\alpha_3\alpha_5$, $l_4$ is likewise outer, since it ends at $\alpha_4$ and neither other corner supplies a side of length $t$. Since $1+t<2-t$, the opposite chain contains $l_3$ and a side of length $t$, again impossible at the reflex end of $l_3$. Thus every $\alpha_3$ belongs to $\alpha_3^2$ with the two copies of $l_2$ matched by reflection. The opposite chain has length $2$. Two copies of $l_3$ would have a joint at the half vertex, leaving only $l_1$ and a side of length $t$. $l_4$ would put its reflex corner inside $l_3$ or against another reflex corner, so the latter is $l_5$.
	
	At $\alpha_2^2\alpha_5^2$, an internal $l_4$ must match the other $l_5$ by its reflex end. Neither copy of $l_5$ can be outer, since then the two $\alpha_5$ would be consecutive and occupy both ends of the chain.
	
	At $\alpha_1\alpha_4$, $l_3$ cannot meet $l_5$, since $\alpha_5$ would lie inside $l_3$ with $l_5$ outer. Hence $l_3$ meets $l_1$ and $l_4$ matches $l_5$. At $\alpha_4\alpha_5^2$, $l_3$ must meet $l_5$ to avoid a reflex corner in its interior. At $\alpha_4$, $l_4$ then matches another $l_4$, since otherwise the two remaining copies of $l_4$ give coincident reflex corners.
	
	Thus every $l_4$ matches a side of length $t$, excluding $\alpha_2^2\alpha_5^2$, where one $l_4$ must be outer. At a full vertex without $\alpha_4$, each $\alpha_5$ must match its $l_4$ with another $\alpha_5$ along $l_5$. Matching $l_5$ of $\alpha_1$ would contradict the preceding AAD at the far end. Again this leaves no ray for a different label. The only remaining full type without $\alpha_4$ is $\alpha_1^2\alpha_2^4$. At such a vertex the two copies of $l_5$ must match since $t<l_1,l_2$ and $\alpha_5$ is full, contrary to the AAD at $\alpha_4\alpha_5^2$.
	
	The four remaining types each have frequency $\tfrac12$ by~\eqref{eq:vertex-balance}. At $\alpha_1\alpha_2^2$, the two copies of $l_2$ match and $l_5$ is outer since $t<l_1$. The sides $l_1$ and $l_5$ opposite the two copies of $l_3$ give $\alpha_1\alpha_4$ and $\alpha_4\alpha_5^2$, respectively.
	
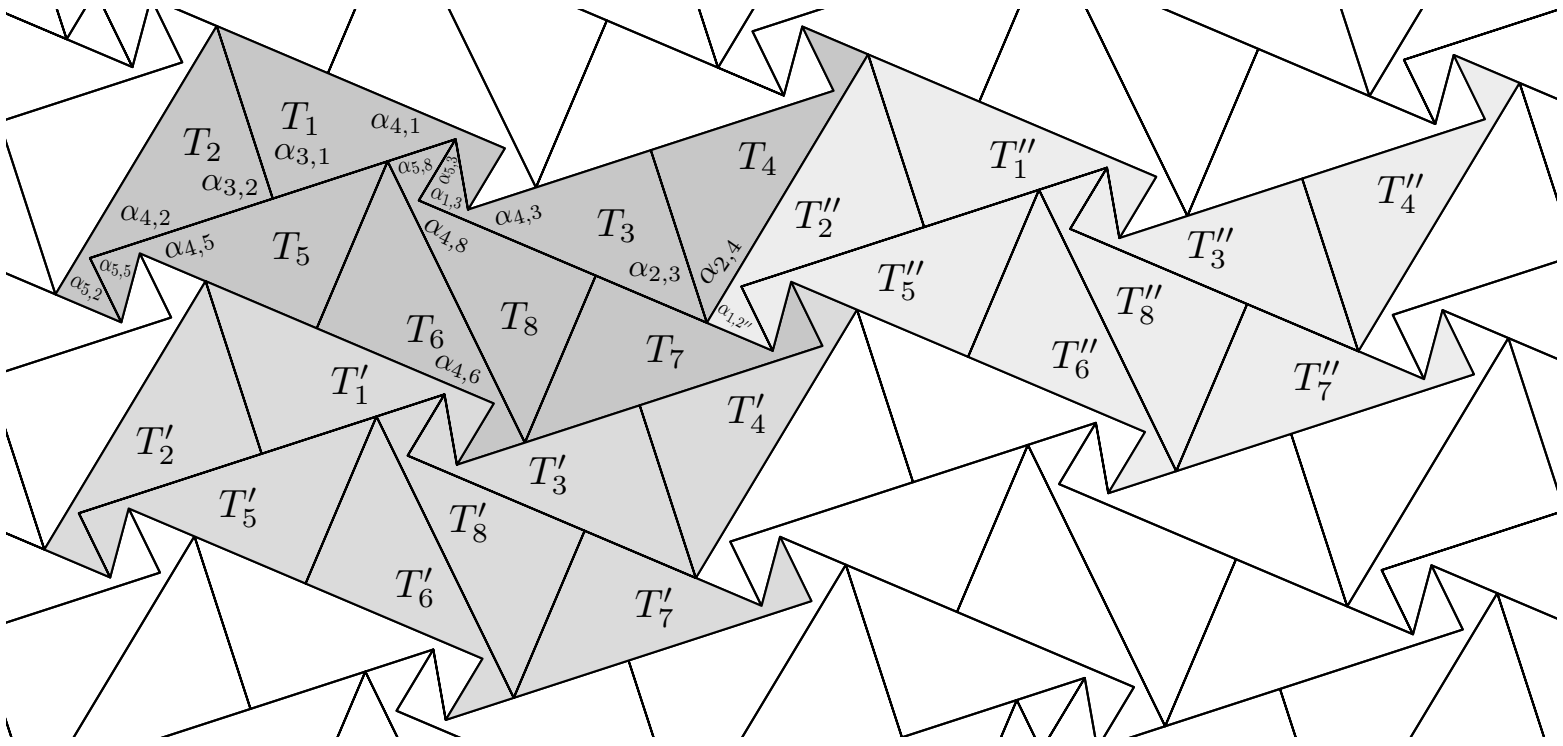
\begin{figure}[htbp]
		\centering
		\scalebox{1.02}{\begin{tikzpicture}[x=1pt,y=1pt,line width=.39pt,line join=round,line cap=round,every node/.style={inner sep=0pt,outer sep=0pt}]
				\clip (14,7) rectangle (300,141);
				\draw (233.94,150.03)--(208.63,201.93)--(195.55,171.11)--(228.19,157.26)--(221.40,145.95)--cycle
				(-28.05,158.13)--(25.11,135.57)--(14.76,167.41)--(-18.97,156.45)--(-21.26,169.43)--cycle
				(54.85,185.07)--(25.11,135.57)--(14.76,167.41)--(48.50,178.37)--(42.71,190.22)--cycle
				(46.44,131.30)--(-8.48,113.46)--(4.60,144.27)--(37.25,130.42)--(40.66,143.15)--cycle
				(-33.80,165.36)--(-8.48,113.46)--(4.60,144.27)--(-28.05,158.13)--(-21.26,169.43)--cycle;
				\draw (25.11,135.57)--(54.85,185.07)--(65.20,153.23)--(31.47,142.27)--(37.25,130.42)--cycle
				(92.14,152.88)--(145.29,130.32)--(134.95,162.16)--(101.22,151.20)--(98.93,164.19)--cycle
				(175.04,179.82)--(145.29,130.32)--(134.95,162.16)--(168.68,173.12)--(162.90,184.97)--cycle
				(31.47,142.27)--(86.39,160.11)--(73.31,129.29)--(40.66,143.15)--(37.25,130.42)--cycle
				(111.70,108.21)--(86.39,160.11)--(73.31,129.29)--(105.95,115.44)--(99.16,104.13)--cycle;
				\draw (166.62,126.05)--(111.70,108.21)--(124.78,139.03)--(157.43,125.17)--(160.84,137.90)--cycle
				(86.39,160.11)--(111.70,108.21)--(124.78,139.03)--(92.14,152.88)--(98.93,164.19)--cycle
				(228.19,157.26)--(175.04,179.82)--(185.38,147.98)--(219.11,158.94)--(221.40,145.95)--cycle
				(145.29,130.32)--(175.04,179.82)--(185.38,147.98)--(151.65,137.02)--(157.43,125.17)--cycle
				(212.32,147.64)--(265.48,125.07)--(255.13,156.91)--(221.40,145.95)--(219.11,158.94)--cycle;
				\draw (295.22,174.57)--(265.48,125.07)--(255.13,156.91)--(288.86,167.87)--(283.08,179.72)--cycle
				(151.65,137.02)--(206.57,154.86)--(193.49,124.05)--(160.84,137.90)--(157.43,125.17)--cycle
				(231.89,102.96)--(206.57,154.86)--(193.49,124.05)--(226.14,110.19)--(219.35,98.89)--cycle
				(286.81,120.81)--(231.89,102.96)--(244.97,133.78)--(277.62,119.92)--(281.03,132.66)--cycle
				(206.57,154.86)--(231.89,102.96)--(244.97,133.78)--(212.32,147.64)--(219.11,158.94)--cycle;
				\draw (348.38,152.01)--(295.22,174.57)--(305.57,142.73)--(339.30,153.69)--(341.59,140.71)--cycle
				(265.48,125.07)--(295.22,174.57)--(305.57,142.73)--(271.84,131.77)--(277.62,119.92)--cycle
				(271.84,131.77)--(326.76,149.62)--(313.68,118.80)--(281.03,132.66)--(277.62,119.92)--cycle
				(352.07,97.71)--(326.76,149.62)--(313.68,118.80)--(346.32,104.94)--(339.53,93.64)--cycle
				(-30.10,111.06)--(23.05,88.50)--(12.71,120.34)--(-21.02,109.38)--(-23.31,122.37)--cycle;
				\draw (52.80,138.00)--(23.05,88.50)--(12.71,120.34)--(46.44,131.30)--(40.66,143.15)--cycle
				(44.39,84.23)--(-10.54,66.39)--(2.55,97.21)--(35.19,83.35)--(38.60,96.08)--cycle
				(-35.85,118.29)--(-10.54,66.39)--(2.55,97.21)--(-30.10,111.06)--(-23.31,122.37)--cycle
				(346.32,104.94)--(293.17,127.51)--(303.51,95.66)--(337.24,106.62)--(339.53,93.64)--cycle
				(263.42,78.01)--(293.17,127.51)--(303.51,95.66)--(269.78,84.71)--(275.56,72.85)--cycle;
				\draw (269.78,84.71)--(324.70,102.55)--(311.62,71.73)--(278.97,85.59)--(275.56,72.85)--cycle
				(350.02,50.65)--(324.70,102.55)--(311.62,71.73)--(344.27,57.87)--(337.48,46.57)--cycle
				(-32.16,64.00)--(21.00,41.43)--(10.65,73.27)--(-23.08,62.31)--(-25.37,75.30)--cycle
				(50.74,90.93)--(21.00,41.43)--(10.65,73.27)--(44.39,84.23)--(38.60,96.08)--cycle
				(42.33,37.17)--(-12.59,19.32)--(0.49,50.14)--(33.14,36.28)--(36.55,49.02)--cycle;
				\draw (-37.91,71.23)--(-12.59,19.32)--(0.49,50.14)--(-32.16,64.00)--(-25.37,75.30)--cycle
				(224.08,63.12)--(170.93,85.69)--(181.27,53.85)--(215.00,64.80)--(217.29,51.82)--cycle
				(141.18,36.19)--(170.93,85.69)--(181.27,53.85)--(147.54,42.89)--(153.32,31.03)--cycle
				(208.21,53.50)--(261.37,30.94)--(251.02,62.78)--(217.29,51.82)--(215.00,64.80)--cycle
				(291.11,80.44)--(261.37,30.94)--(251.02,62.78)--(284.75,73.74)--(278.97,85.59)--cycle;
				\draw (147.54,42.89)--(202.46,60.73)--(189.38,29.91)--(156.73,43.77)--(153.32,31.03)--cycle
				(227.78,8.83)--(202.46,60.73)--(189.38,29.91)--(222.03,16.05)--(215.24,4.75)--cycle
				(282.70,26.67)--(227.78,8.83)--(240.86,39.64)--(273.51,25.79)--(276.92,38.52)--cycle
				(202.46,60.73)--(227.78,8.83)--(240.86,39.64)--(208.21,53.50)--(215.00,64.80)--cycle
				(344.27,57.87)--(291.11,80.44)--(301.46,48.60)--(335.19,59.56)--(337.48,46.57)--cycle;
				\draw (261.37,30.94)--(291.11,80.44)--(301.46,48.60)--(267.73,37.64)--(273.51,25.79)--cycle
				(267.73,37.64)--(322.65,55.48)--(309.57,24.67)--(276.92,38.52)--(273.51,25.79)--cycle
				(347.96,3.58)--(322.65,55.48)--(309.57,24.67)--(342.21,10.81)--(335.42,-0.49)--cycle
				(-34.21,16.93)--(18.95,-5.63)--(8.60,26.21)--(-25.13,15.25)--(-27.42,28.23)--cycle
				(48.69,43.87)--(18.95,-5.63)--(8.60,26.21)--(42.33,37.17)--(36.55,49.02)--cycle;
				\draw (40.28,-9.90)--(-14.65,-27.75)--(-1.56,3.07)--(31.08,-10.79)--(34.49,1.95)--cycle
				(101.84,21.30)--(48.69,43.87)--(59.03,12.03)--(92.76,22.99)--(95.05,10.00)--cycle
				(18.95,-5.63)--(48.69,43.87)--(59.03,12.03)--(25.30,1.07)--(31.08,-10.79)--cycle
				(85.97,11.68)--(139.13,-10.88)--(128.78,20.96)--(95.05,10.00)--(92.76,22.99)--cycle
				(168.87,38.62)--(139.13,-10.88)--(128.78,20.96)--(162.51,31.92)--(156.73,43.77)--cycle;
				\draw (25.30,1.07)--(80.22,18.91)--(67.14,-11.91)--(34.49,1.95)--(31.08,-10.79)--cycle
				(105.54,-32.99)--(80.22,18.91)--(67.14,-11.91)--(99.79,-25.76)--(93.00,-37.07)--cycle
				(80.22,18.91)--(105.54,-32.99)--(118.62,-2.17)--(85.97,11.68)--(92.76,22.99)--cycle
				(222.03,16.05)--(168.87,38.62)--(179.22,6.78)--(212.95,17.74)--(215.24,4.75)--cycle
				(139.13,-10.88)--(168.87,38.62)--(179.22,6.78)--(145.49,-4.18)--(151.27,-16.03)--cycle;
				\draw (206.16,6.44)--(259.31,-16.13)--(248.97,15.71)--(215.24,4.75)--(212.95,17.74)--cycle
				(289.06,33.37)--(259.31,-16.13)--(248.97,15.71)--(282.70,26.67)--(276.92,38.52)--cycle
				(145.49,-4.18)--(200.41,13.66)--(187.33,-17.15)--(154.68,-3.30)--(151.27,-16.03)--cycle
				(225.72,-38.24)--(200.41,13.66)--(187.33,-17.15)--(219.97,-31.01)--(213.18,-42.31)--cycle
				(200.41,13.66)--(225.72,-38.24)--(238.80,-7.42)--(206.16,6.44)--(212.95,17.74)--cycle;
				\draw (342.21,10.81)--(289.06,33.37)--(299.40,1.53)--(333.13,12.49)--(335.42,-0.49)--cycle
				(259.31,-16.13)--(289.06,33.37)--(299.40,1.53)--(265.67,-9.43)--(271.45,-21.28)--cycle
				(265.67,-9.43)--(320.59,8.42)--(307.51,-22.40)--(274.86,-8.54)--(271.45,-21.28)--cycle
				(46.63,-3.20)--(16.89,-52.70)--(6.54,-20.86)--(40.28,-9.90)--(34.49,1.95)--cycle;
				\begin{scope}[shift={(0.00,0.00)}]
					\filldraw[fill=black!22] (105.95,115.44)--(52.80,138.00)--(63.14,106.16)--(96.87,117.12)--(99.16,104.13)--cycle
					(23.05,88.50)--(52.80,138.00)--(63.14,106.16)--(29.41,95.20)--(35.19,83.35)--cycle
					(90.08,105.82)--(143.24,83.25)--(132.89,115.09)--(99.16,104.13)--(96.87,117.12)--cycle
					(172.98,132.75)--(143.24,83.25)--(132.89,115.09)--(166.62,126.05)--(160.84,137.90)--cycle
					(29.41,95.20)--(84.33,113.04)--(71.25,82.23)--(38.60,96.08)--(35.19,83.35)--cycle
					(109.65,61.14)--(84.33,113.04)--(71.25,82.23)--(103.90,68.37)--(97.11,57.07)--cycle
					(164.57,78.99)--(109.65,61.14)--(122.73,91.96)--(155.38,78.10)--(158.79,90.84)--cycle
					(84.33,113.04)--(109.65,61.14)--(122.73,91.96)--(90.08,105.82)--(96.87,117.12)--cycle;
				\end{scope}
				\begin{scope}[shift={(-2.05,-47.07)}]
					\filldraw[fill=black!14] (105.95,115.44)--(52.80,138.00)--(63.14,106.16)--(96.87,117.12)--(99.16,104.13)--cycle
					(23.05,88.50)--(52.80,138.00)--(63.14,106.16)--(29.41,95.20)--(35.19,83.35)--cycle
					(90.08,105.82)--(143.24,83.25)--(132.89,115.09)--(99.16,104.13)--(96.87,117.12)--cycle
					(172.98,132.75)--(143.24,83.25)--(132.89,115.09)--(166.62,126.05)--(160.84,137.90)--cycle
					(29.41,95.20)--(84.33,113.04)--(71.25,82.23)--(38.60,96.08)--(35.19,83.35)--cycle
					(109.65,61.14)--(84.33,113.04)--(71.25,82.23)--(103.90,68.37)--(97.11,57.07)--cycle
					(164.57,78.99)--(109.65,61.14)--(122.73,91.96)--(155.38,78.10)--(158.79,90.84)--cycle
					(84.33,113.04)--(109.65,61.14)--(122.73,91.96)--(90.08,105.82)--(96.87,117.12)--cycle;
				\end{scope}
				\begin{scope}[shift={(120.18,-5.25)}]
					\filldraw[fill=black!7] (105.95,115.44)--(52.80,138.00)--(63.14,106.16)--(96.87,117.12)--(99.16,104.13)--cycle
					(23.05,88.50)--(52.80,138.00)--(63.14,106.16)--(29.41,95.20)--(35.19,83.35)--cycle
					(90.08,105.82)--(143.24,83.25)--(132.89,115.09)--(99.16,104.13)--(96.87,117.12)--cycle
					(172.98,132.75)--(143.24,83.25)--(132.89,115.09)--(166.62,126.05)--(160.84,137.90)--cycle
					(29.41,95.20)--(84.33,113.04)--(71.25,82.23)--(38.60,96.08)--(35.19,83.35)--cycle
					(109.65,61.14)--(84.33,113.04)--(71.25,82.23)--(103.90,68.37)--(97.11,57.07)--cycle
					(164.57,78.99)--(109.65,61.14)--(122.73,91.96)--(155.38,78.10)--(158.79,90.84)--cycle
					(84.33,113.04)--(109.65,61.14)--(122.73,91.96)--(90.08,105.82)--(96.87,117.12)--cycle;
				\end{scope}
				\node at (68.38,120.88) {\scalebox{0.726}{$T_{1}$}};
				\node at (68.77,113.87) {\scalebox{0.632}{$\alpha_{3,1}$}};
				\node at (86,119.6) {\scalebox{0.557}[0.6]{$\alpha_{4,1}$}};
				\node at (50.31,116.07) {\scalebox{0.726}{$T_{2}$}};
				\node at (55.38,108.28) {\scalebox{0.632}{$\alpha_{3,2}$}};
				\node at (39.8,102.7) {\scalebox{0.557}[0.6]{$\alpha_{4,2}$}};
				\node[rotate=-22] at (28.7,89.32) {\scalebox{0.375}[0.47]{$\alpha_{5,2}$}};
				\node at (126.69,101.17) {\scalebox{0.726}{$T_{3}$}};
				\node[rotate=-16] at (95.2,105.94) {\scalebox{0.36}[0.446]{$\alpha_{1,3}$}};
				\node[rotate=16] at (108.65,102.75) {\scalebox{0.52}[0.54]{$\alpha_{4,3}$}};
				\node[rotate=78] at (95.81,111.4) {\scalebox{0.32}[0.41]{$\alpha_{5,3}$}};
				\node at (133.78,92.33) {\scalebox{0.580}{$\alpha_{2,3}$}};
				\node at (152.75,113.63) {\scalebox{0.726}{$T_{4}$}};
				\node[rotate=55] at (146.02,94.31) {\scalebox{0.580}{$\alpha_{2,4}$}};
				\node at (66.80,97.03) {\scalebox{0.726}{$T_{5}$}};
				\node[rotate=18] at (48,97) {\scalebox{0.557}[0.6]{$\alpha_{4,5}$}};
				\node[rotate=-6] at (34.16,93.0) {\scalebox{0.354}[0.46]{$\alpha_{5,5}$}};
				\node at (91.50,81.61) {\scalebox{0.726}{$T_{6}$}};
				\node[rotate=-17] at (97.32,74.39) {\scalebox{0.534}[0.557]{$\alpha_{4,6}$}};
				\node at (135.74,77.89) {\scalebox{0.726}{$T_{7}$}};
				\node at (108.87,84.12) {\scalebox{0.726}{$T_{8}$}};
				\node[rotate=-25] at (95.1,99) {\scalebox{0.53}[0.57]{$\alpha_{4,8}$}};
				\node[rotate=13] at (89.55,111.86) {\scalebox{0.38}[0.467]{$\alpha_{5,8}$}};
				\node at (77.62,71.86) {\scalebox{0.726}{$T'_{1}$}};
				\node at (41.64,60.82) {\scalebox{0.726}{$T'_{2}$}};
				\node at (114.12,55.26) {\scalebox{0.726}{$T'_{3}$}};
				\node at (150.70,66.56) {\scalebox{0.726}{$T'_{4}$}};
				\node at (56.96,49.18) {\scalebox{0.726}{$T'_{5}$}};
				\node at (89.45,34.54) {\scalebox{0.726}{$T'_{6}$}};
				\node at (133.69,30.82) {\scalebox{0.726}{$T'_{7}$}};
				\node at (99.42,46.40) {\scalebox{0.726}{$T'_{8}$}};
				\node at (199.85,113.68) {\scalebox{0.726}{$T''_{1}$}};
				\node at (163.87,102.64) {\scalebox{0.726}{$T''_{2}$}};
				\node[rotate=-30] at (148.35,83.87) {\scalebox{0.325}[0.406]{$\alpha_{1,2''}$}};
				\node at (236.35,97.08) {\scalebox{0.726}{$T''_{3}$}};
				\node at (271.38,107.21) {\scalebox{0.726}{$T''_{4}$}};
				\node at (179.19,91.00) {\scalebox{0.726}{$T''_{5}$}};
				\node at (211.29,76.75) {\scalebox{0.726}{$T''_{6}$}};
				\node at (255.92,72.64) {\scalebox{0.726}{$T''_{7}$}};
				\node at (223.20,86.66) {\scalebox{0.726}{$T''_{8}$}};
		\end{tikzpicture}}
		\caption{A period of $8$ tiles and its two translates in $5_{3+2}^{4}$.}
		\label{fig:unique-324}
	\end{figure}

	In Figure~\ref{fig:unique-324}, take $T_1$ supplying $\alpha_4$ at $\alpha_4\alpha_5^2$. At $\alpha_{3,1}$,
	\[
	\alpha_{3,2}\alpha_{3,1} =\alpha_3^2 =\thick^{\alpha_4}\alpha_{3,2}^{\alpha_2} \thick^{\alpha_2}\alpha_{3,1}^{\alpha_4}\thick,
	\]
	which determines $T_2$. At the opposite end of the chain $l_{3,1},l_{3,2}$ we have $\alpha_{4,2}\cdots=\alpha_1\alpha_4$. Matching $l_{4,2}$ with $l_{5,5}$ determines $T_5$. Since $\alpha_{5,2}$ and $\alpha_{5,5}$ coincide, repeating this match at $\alpha_{4,5}$ would put three $\alpha_5$ together. Hence $\alpha_{4,5}\cdots=\alpha_4\alpha_5^2$. At $\alpha_{4,1}$,
	\[
	\alpha_{4,1}\alpha_{5,3}\alpha_{5,8} =\alpha_4\alpha_5^2 =\thick^{\alpha_3}\alpha_{4,1}^{\alpha_5} \thick^{\alpha_4}\alpha_{5,3}^{\alpha_1} \thick^{\alpha_4}\alpha_{5,8}^{\alpha_1}\thick.
	\]
	Matching $l_{4,1}$ with $l_{4,3}$ and $l_{5,3}$ with $l_{4,8}$ gives $T_3,T_8$. Repeating the AAD of $\alpha_3^2$ along $l_{2,3},l_{2,5},l_{2,8}$ gives $T_4,T_6,T_7$, respectively.
	
	As at $\alpha_{4,2}$, we have $\alpha_{4,6}\cdots=\alpha_1\alpha_4$. Matching $l_{4,6}$ with $l_{5,1'}$ determines $T'_1$. Since $\alpha_{1,3}$ meets $\alpha_{4,8}$, $l_{1,3}$ cannot match another $l_1$ in reverse. Thus
	\[
	\alpha_{2,3}\alpha_{2,4}\cdots=\alpha_1\alpha_2^2
	=\thick^{\alpha_1}\alpha_{2,3}^{\alpha_3}
	\thick^{\alpha_3}\alpha_{2,4}^{\alpha_1}
	\thick^{\alpha_2}\alpha_{1,2''}^{\alpha_5}\thick.
	\]
	Matching $l_{1,4}$ with $l_{1,2''}$ in reverse determines $T''_2$, and matching $l_{2,2''}$ gives $T''_1$. The same AADs complete both translates. The translations from $T_1$ to $T'_1$ and $T''_1$ are independent by Appendix~\ref{sec:mod-32}. Repetition in both directions gives the periodic tiling in Figure~\ref{fig:tilings} with $N=8$. Hence $\#\mathcal T(P)=1$.
	
	\subsection{Uniqueness in \texorpdfstring{$5_{3+2}^{5}$}{5(3+2), case 5}}\label{app:count-325}
	
	Here $(l_1,\ldots,l_5)=(1,1,1-2t,l_4,t)$, $0<t<1/2$ (Appendix~\ref{sec:mod-32}). Since $l_4^2\to2\sqrt3-3$ as $t\to0$, analyticity gives generic independence of $l_3,t,l_4$ over $\mathbb Q$. Varying $\alpha_4$ in~\eqref{eq:shape-common-angles} gives generically
	\[
	\mathrm{AVC}=\{\,(1,2,0,0,0),\ (0,1,0,1,1),\ (0,0,1,2,0),\ (2,0,2,0,0),\ (1,0,1,0,2),\ (0,0,0,0,4)\,\}.
	\]
	The following AAD also applies to $5_{3+2}^{6},5_{3+3}$. Only $\alpha_1\alpha_3,\alpha_5^2$ can be half vertices. From $\alpha_5$, $l_4$ ends at a full $\alpha_4$, so independence forces another $l_4$ opposite it on an internal ray. Two outer copies of $l_4$ at $\alpha_5^2$ would likewise face two copies of $l_4$ meeting at the supposed half vertex. Hence copies of $l_4$ match in pairs.
	
	From $\alpha_3$, an internal $l_3$ also ends at a full $\alpha_4$. The lengths force another $l_3$, except possibly $l_5$ in $5_{3+3}$. But $\alpha_4$ cannot meet $\alpha_1$ and meets $\alpha_5$ only along $l_4$. Likewise two $\alpha_4$ meet only along $l_4$, so the two copies of $l_3$ match in reverse. Thus $\alpha_3$ occurs only at $\alpha_3\alpha_4^2$ or at $\alpha_1\alpha_3$ with $l_3$ outer. This excludes two $\alpha_1$ together, hence also $\alpha_5^4$ by following two matched copies of $l_5$.
	
	In $5_{3+2}^{5}$, at $\alpha_2\alpha_4\alpha_5$, $l_5$ followed by $l_3$ would put $\alpha_4$ inside a unit side since $t+l_3<1$. At $\alpha_3\alpha_1$, $l_2$ cannot face $l_5$, since two copies of $l_5$ and one of $l_3$ would put $\alpha_4$ with $\alpha_2$. Hence it matches $l_1$.
	
	Every $\alpha_2$ therefore occurs at $\alpha_1\alpha_2^2$, of frequency $\tfrac12$ by~\eqref{eq:vertex-balance}. $l_1$ at $\alpha_1$ matches $l_1$ at one $\alpha_2$, and the two $\alpha_2$ meet along $l_1$ and $l_2$, since $\alpha_3$ meets neither $\alpha_2$ nor $\alpha_3$. Thus for $\alpha_1$ full, $l_2$ faces $l_1$ and $\alpha_3$ is at a half vertex. If $\alpha_1$ is at a half vertex, $l_2$ faces $l_5,l_5,l_3$ from $\alpha_2$, ending at a full $\alpha_3$. The two copies of $l_5$ join a full $\alpha_1$ to a half vertex, so $l_4$ pairs one tile of each kind.
	
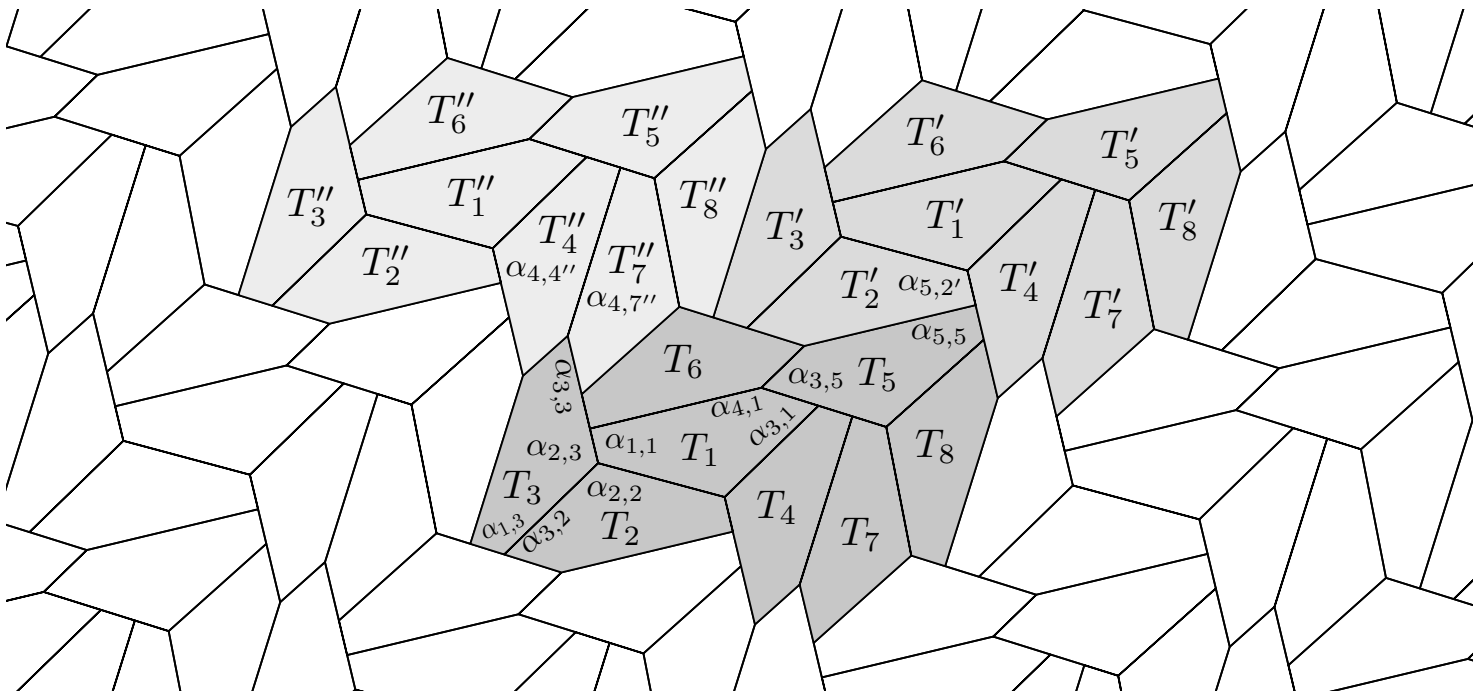
\begin{figure}[htbp]
		\centering
		\scalebox{0.89}{\begin{tikzpicture}[x=1pt,y=1pt,line width=.39pt,line join=round,line cap=round,every node/.style={inner sep=0pt,outer sep=0pt}]
				\clip (0,0) rectangle (310.00,144.00);
				\draw (-26.62,4.85)--(0.13,-2.33)--(19.99,16.98)--(7.88,20.77)--(-28.36,12.14)--cycle
				(19.99,16.98)--(0.13,-2.33)--(6.55,-29.27)--(16.01,-20.81)--(27.15,14.73)--cycle
				(54.95,30.95)--(34.30,12.49)--(7.88,20.77)--(16.98,29.62)--(53.21,38.25)--cycle
				(-30.09,19.44)--(-9.45,37.90)--(16.98,29.62)--(7.88,20.77)--(-28.36,12.14)--cycle
				(34.30,12.49)--(39.59,-14.69)--(18.95,-33.16)--(16.01,-20.81)--(27.15,14.73)--cycle;
				\draw (39.59,-14.69)--(34.30,12.49)--(54.95,30.95)--(57.89,18.61)--(46.75,-16.94)--cycle
				(5.90,83.55)--(-14.74,65.09)--(-41.17,73.37)--(-32.07,82.21)--(4.16,90.84)--cycle
				(-9.45,37.90)--(-14.74,65.09)--(5.90,83.55)--(8.84,71.20)--(-2.29,35.66)--cycle
				(73.77,0.13)--(100.52,-7.05)--(120.37,12.26)--(108.26,16.05)--(72.03,7.42)--cycle
				(100.52,-7.05)--(73.77,0.13)--(53.91,-19.18)--(66.02,-22.97)--(102.25,-14.34)--cycle;
				\draw (53.91,-19.18)--(73.77,0.13)--(67.35,27.07)--(57.89,18.61)--(46.75,-16.94)--cycle
				(120.37,12.26)--(100.52,-7.05)--(106.93,-33.99)--(116.40,-25.53)--(127.53,10.01)--cycle
				(155.33,26.23)--(134.69,7.77)--(108.26,16.05)--(117.36,24.90)--(153.59,33.53)--cycle
				(70.29,14.72)--(90.93,33.18)--(117.36,24.90)--(108.26,16.05)--(72.03,7.42)--cycle
				(134.69,7.77)--(139.98,-19.41)--(119.34,-37.88)--(116.40,-25.53)--(127.53,10.01)--cycle;
				\draw (139.98,-19.41)--(134.69,7.77)--(155.33,26.23)--(158.27,13.89)--(147.14,-21.66)--cycle
				(24.72,52.72)--(51.47,45.55)--(71.33,64.85)--(59.22,68.65)--(22.98,60.02)--cycle
				(51.47,45.55)--(24.72,52.72)--(4.86,33.42)--(16.98,29.62)--(53.21,38.25)--cycle
				(4.86,33.42)--(24.72,52.72)--(18.31,79.66)--(8.84,71.20)--(-2.29,35.66)--cycle
				(71.33,64.85)--(51.47,45.55)--(57.89,18.61)--(67.35,27.07)--(78.49,62.61)--cycle;
				\draw (106.29,78.83)--(85.64,60.37)--(59.22,68.65)--(68.32,77.49)--(104.55,86.12)--cycle
				(21.25,67.31)--(41.89,85.78)--(68.32,77.49)--(59.22,68.65)--(22.98,60.02)--cycle
				(85.64,60.37)--(90.93,33.18)--(70.29,14.72)--(67.35,27.07)--(78.49,62.61)--cycle
				(90.93,33.18)--(85.64,60.37)--(106.29,78.83)--(109.23,66.48)--(98.09,30.94)--cycle
				(-24.32,105.31)--(2.43,98.14)--(22.28,117.45)--(10.17,121.24)--(-26.06,112.61)--cycle;
				\draw (2.43,98.14)--(-24.32,105.31)--(-44.18,86.01)--(-32.07,82.21)--(4.16,90.84)--cycle
				(22.28,117.45)--(2.43,98.14)--(8.84,71.20)--(18.31,79.66)--(29.44,115.20)--cycle
				(57.24,131.42)--(36.60,112.96)--(10.17,121.24)--(19.27,130.09)--(55.50,138.72)--cycle
				(-27.80,119.91)--(-7.16,138.37)--(19.27,130.09)--(10.17,121.24)--(-26.06,112.61)--cycle
				(36.60,112.96)--(41.89,85.78)--(21.25,67.31)--(18.31,79.66)--(29.44,115.20)--cycle;
				\draw (41.89,85.78)--(36.60,112.96)--(57.24,131.42)--(60.18,119.07)--(49.05,83.53)--cycle
				(-7.16,138.37)--(-12.45,165.55)--(8.20,184.02)--(11.14,171.67)--(0.00,136.13)--cycle
				(174.15,-4.59)--(200.90,-11.77)--(220.76,7.54)--(208.65,11.33)--(172.41,2.70)--cycle
				(154.29,-23.90)--(174.15,-4.59)--(167.73,22.35)--(158.27,13.89)--(147.14,-21.66)--cycle
				(220.76,7.54)--(200.90,-11.77)--(207.32,-38.71)--(216.78,-30.25)--(227.92,5.30)--cycle;
				\draw (255.72,21.51)--(235.07,3.05)--(208.65,11.33)--(217.75,20.18)--(253.98,28.81)--cycle
				(170.68,10.00)--(191.32,28.46)--(217.75,20.18)--(208.65,11.33)--(172.41,2.70)--cycle
				(235.07,3.05)--(240.36,-24.13)--(219.72,-42.59)--(216.78,-30.25)--(227.92,5.30)--cycle
				(240.36,-24.13)--(235.07,3.05)--(255.72,21.51)--(258.66,9.17)--(247.52,-26.37)--cycle
				(53.77,146.02)--(27.02,153.19)--(7.16,133.88)--(19.27,130.09)--(55.50,138.72)--cycle;
				\draw (7.16,133.88)--(27.02,153.19)--(20.60,180.13)--(11.14,171.67)--(0.00,136.13)--cycle
				(73.62,165.32)--(53.77,146.02)--(60.18,119.07)--(69.64,127.54)--(80.78,163.08)--cycle
				(87.94,160.84)--(93.23,133.65)--(72.59,115.19)--(69.64,127.54)--(80.78,163.08)--cycle
				(93.23,133.65)--(87.94,160.84)--(108.58,179.30)--(111.52,166.95)--(100.39,131.41)--cycle
				(274.54,-9.31)--(301.29,-16.49)--(321.14,2.82)--(309.03,6.61)--(272.80,-2.02)--cycle;
				\draw (254.68,-28.62)--(274.54,-9.31)--(268.12,17.63)--(258.66,9.17)--(247.52,-26.37)--cycle
				(356.10,16.80)--(335.46,-1.67)--(309.03,6.61)--(318.13,15.46)--(354.36,24.09)--cycle
				(271.06,5.28)--(291.70,23.74)--(318.13,15.46)--(309.03,6.61)--(272.80,-2.02)--cycle
				(225.49,43.28)--(252.24,36.11)--(272.10,55.41)--(259.99,59.21)--(223.75,50.58)--cycle
				(252.24,36.11)--(225.49,43.28)--(205.63,23.98)--(217.75,20.18)--(253.98,28.81)--cycle;
				\draw (205.63,23.98)--(225.49,43.28)--(219.07,70.22)--(209.61,61.76)--(198.48,26.22)--cycle
				(272.10,55.41)--(252.24,36.11)--(258.66,9.17)--(268.12,17.63)--(279.26,53.17)--cycle
				(307.06,69.39)--(286.41,50.93)--(259.99,59.21)--(269.09,68.06)--(305.32,76.69)--cycle
				(222.02,57.88)--(242.66,76.34)--(269.09,68.06)--(259.99,59.21)--(223.75,50.58)--cycle
				(286.41,50.93)--(291.70,23.74)--(271.06,5.28)--(268.12,17.63)--(279.26,53.17)--cycle;
				\draw (291.70,23.74)--(286.41,50.93)--(307.06,69.39)--(310.00,57.04)--(298.86,21.50)--cycle
				(127.40,148.47)--(154.15,141.30)--(174.01,160.60)--(161.90,164.40)--(125.66,155.77)--cycle
				(154.15,141.30)--(127.40,148.47)--(107.54,129.17)--(119.66,125.37)--(155.89,134.00)--cycle
				(107.54,129.17)--(127.40,148.47)--(120.98,175.41)--(111.52,166.95)--(100.39,131.41)--cycle
				(174.01,160.60)--(154.15,141.30)--(160.57,114.36)--(170.03,122.82)--(181.17,158.36)--cycle;
				\draw (188.32,156.12)--(193.61,128.93)--(172.97,110.47)--(170.03,122.82)--(181.17,158.36)--cycle
				(193.61,128.93)--(188.32,156.12)--(208.97,174.58)--(211.91,162.23)--(200.77,126.69)--cycle
				(352.63,31.39)--(325.88,38.56)--(306.02,19.26)--(318.13,15.46)--(354.36,24.09)--cycle
				(306.02,19.26)--(325.88,38.56)--(319.46,65.50)--(310.00,57.04)--(298.86,21.50)--cycle
				(276.83,91.16)--(303.58,83.98)--(323.44,103.29)--(311.33,107.08)--(275.09,98.45)--cycle;
				\draw (303.58,83.98)--(276.83,91.16)--(256.97,71.85)--(269.09,68.06)--(305.32,76.69)--cycle
				(256.97,71.85)--(276.83,91.16)--(270.41,118.10)--(260.95,109.64)--(249.82,74.09)--cycle
				(323.44,103.29)--(303.58,83.98)--(310.00,57.04)--(319.46,65.50)--(330.60,101.05)--cycle
				(273.36,105.75)--(294.00,124.21)--(320.43,115.93)--(311.33,107.08)--(275.09,98.45)--cycle
				(227.79,143.75)--(254.54,136.58)--(274.39,155.88)--(262.28,159.68)--(226.05,151.05)--cycle;
				\draw (254.54,136.58)--(227.79,143.75)--(207.93,124.45)--(220.04,120.65)--(256.27,129.28)--cycle
				(207.93,124.45)--(227.79,143.75)--(221.37,170.69)--(211.91,162.23)--(200.77,126.69)--cycle
				(274.39,155.88)--(254.54,136.58)--(260.95,109.64)--(270.41,118.10)--(281.55,153.64)--cycle
				(288.71,151.40)--(294.00,124.21)--(273.36,105.75)--(270.41,118.10)--(281.55,153.64)--cycle
				(294.00,124.21)--(288.71,151.40)--(309.35,169.86)--(312.29,157.51)--(301.16,121.97)--cycle;
				\draw (354.92,131.86)--(328.17,139.03)--(308.31,119.73)--(320.43,115.93)--(356.66,124.56)--cycle
				(308.31,119.73)--(328.17,139.03)--(321.75,165.97)--(312.29,157.51)--(301.16,121.97)--cycle;
				\begin{scope}[shift={(0.00,0.00)}]
					\filldraw[fill=black!22] (125.11,48.00)--(151.86,40.83)--(171.71,60.13)--(159.60,63.93)--(123.37,55.30)--cycle
					(151.86,40.83)--(125.11,48.00)--(105.25,28.70)--(117.36,24.90)--(153.59,33.53)--cycle
					(105.25,28.70)--(125.11,48.00)--(118.69,74.94)--(109.23,66.48)--(98.09,30.94)--cycle
					(171.71,60.13)--(151.86,40.83)--(158.27,13.89)--(167.73,22.35)--(178.87,57.89)--cycle
					(206.67,74.11)--(186.03,55.65)--(159.60,63.93)--(168.70,72.78)--(204.93,81.41)--cycle
					(121.63,62.59)--(142.27,81.06)--(168.70,72.78)--(159.60,63.93)--(123.37,55.30)--cycle
					(186.03,55.65)--(191.32,28.46)--(170.68,10.00)--(167.73,22.35)--(178.87,57.89)--cycle
					(191.32,28.46)--(186.03,55.65)--(206.67,74.11)--(209.61,61.76)--(198.48,26.22)--cycle;
				\end{scope}
				\begin{scope}[shift={(51.34,47.88)}]
					\filldraw[fill=black!14] (125.11,48.00)--(151.86,40.83)--(171.71,60.13)--(159.60,63.93)--(123.37,55.30)--cycle
					(151.86,40.83)--(125.11,48.00)--(105.25,28.70)--(117.36,24.90)--(153.59,33.53)--cycle
					(105.25,28.70)--(125.11,48.00)--(118.69,74.94)--(109.23,66.48)--(98.09,30.94)--cycle
					(171.71,60.13)--(151.86,40.83)--(158.27,13.89)--(167.73,22.35)--(178.87,57.89)--cycle
					(206.67,74.11)--(186.03,55.65)--(159.60,63.93)--(168.70,72.78)--(204.93,81.41)--cycle
					(121.63,62.59)--(142.27,81.06)--(168.70,72.78)--(159.60,63.93)--(123.37,55.30)--cycle
					(186.03,55.65)--(191.32,28.46)--(170.68,10.00)--(167.73,22.35)--(178.87,57.89)--cycle
					(191.32,28.46)--(186.03,55.65)--(206.67,74.11)--(209.61,61.76)--(198.48,26.22)--cycle;
				\end{scope}
				\begin{scope}[shift={(-49.04,52.59)}]
					\filldraw[fill=black!7] (125.11,48.00)--(151.86,40.83)--(171.71,60.13)--(159.60,63.93)--(123.37,55.30)--cycle
					(151.86,40.83)--(125.11,48.00)--(105.25,28.70)--(117.36,24.90)--(153.59,33.53)--cycle
					(105.25,28.70)--(125.11,48.00)--(118.69,74.94)--(109.23,66.48)--(98.09,30.94)--cycle
					(171.71,60.13)--(151.86,40.83)--(158.27,13.89)--(167.73,22.35)--(178.87,57.89)--cycle
					(206.67,74.11)--(186.03,55.65)--(159.60,63.93)--(168.70,72.78)--(204.93,81.41)--cycle
					(121.63,62.59)--(142.27,81.06)--(168.70,72.78)--(159.60,63.93)--(123.37,55.30)--cycle
					(186.03,55.65)--(191.32,28.46)--(170.68,10.00)--(167.73,22.35)--(178.87,57.89)--cycle
					(191.32,28.46)--(186.03,55.65)--(206.67,74.11)--(209.61,61.76)--(198.48,26.22)--cycle;
				\end{scope}
				\node at (146.77,50.91) {\scalebox{0.820}{$T_{1}$}};
				\node at (132.37,51.63) {\scalebox{0.674}{$\alpha_{1,1}$}};
				\node[rotate=15] at (154.69,59.55) {\scalebox{0.674}{$\alpha_{4,1}$}};
				\node[rotate=45] at (162.25,55.59) {\scalebox{0.674}{$\alpha_{3,1}$}};
				\node at (129.97,34.17) {\scalebox{0.848}{$T_{2}$}};
				\node at (128.73,41.59) {\scalebox{0.708}{$\alpha_{2,2}$}};
				\node[rotate=45] at (114.41,33.30) {\scalebox{0.708}{$\alpha_{3,2}$}};
				\node at (109.21,42.91) {\scalebox{0.848}{$T_{3}$}};
				\node at (116.01,50.33) {\scalebox{0.708}{$\alpha_{2,3}$}};
				\node[rotate=-83] at (117.25,63.92) {\scalebox{0.708}{$\alpha_{3,3}$}};
				\node[rotate=27] at (105.29,34.26) {\scalebox{0.552}[0.623]{$\alpha_{1,3}$}};
				\node at (162.98,38.61) {\scalebox{0.848}{$T_{4}$}};
				\node at (184.32,66.77) {\scalebox{0.848}{$T_{5}$}};
				\node at (171.34,65.54) {\scalebox{0.708}{$\alpha_{3,5}$}};
				\node at (197.30,74.81) {\scalebox{0.708}{$\alpha_{5,5}$}};
				\node at (143.26,69.51) {\scalebox{0.848}{$T_{6}$}};
				\node at (180.71,32.87) {\scalebox{0.848}{$T_{7}$}};
				\node at (196.54,51.56) {\scalebox{0.848}{$T_{8}$}};
				\node at (198.81,99.83) {\scalebox{0.848}{$T'_{1}$}};
				\node at (180.69,85.14) {\scalebox{0.848}{$T'_{2}$}};
				\node at (195.52,85.14) {\scalebox{0.708}{$\alpha_{5,2'}$}};
				\node at (164.88,97.59) {\scalebox{0.848}{$T'_{3}$}};
				\node at (214.32,86.49) {\scalebox{0.848}{$T'_{4}$}};
				\node at (235.66,114.65) {\scalebox{0.848}{$T'_{5}$}};
				\node at (194.60,117.39) {\scalebox{0.848}{$T'_{6}$}};
				\node at (232.05,80.75) {\scalebox{0.848}{$T'_{7}$}};
				\node at (247.88,99.44) {\scalebox{0.848}{$T'_{8}$}};
				\node at (98.43,104.54) {\scalebox{0.848}{$T''_{1}$}};
				\node at (80.31,89.85) {\scalebox{0.848}{$T''_{2}$}};
				\node at (64.50,102.30) {\scalebox{0.848}{$T''_{3}$}};
				\node at (117.65,96.76) {\scalebox{0.848}{$T''_{4}$}};
				\node at (113.33,88.11) {\scalebox{0.708}{$\alpha_{4,4''}$}};
				\node at (135.28,119.36) {\scalebox{0.848}{$T''_{5}$}};
				\node at (94.22,122.10) {\scalebox{0.848}{$T''_{6}$}};
				\node at (132.29,90.40) {\scalebox{0.848}{$T''_{7}$}};
				\node at (130.43,81.75) {\scalebox{0.708}{$\alpha_{4,7''}$}};
				\node at (147.50,104.15) {\scalebox{0.848}{$T''_{8}$}};
		\end{tikzpicture}}
		\caption{A period of $8$ tiles and its two translates in $5_{3+2}^{5}$.}
		\label{fig:unique-325}
	\end{figure}

	In Figure~\ref{fig:unique-325}, take $T_1$ supplying $\alpha_1$ at $\alpha_1\alpha_2^2$. Then
	\[
	\alpha_{1,1}\cdots=\alpha_1\alpha_2^2 = \thick^{\alpha_5}\alpha_{1,1}^{\alpha_2} \thick^{\alpha_1}\alpha_{2,2}^{\alpha_3} \thick^{\alpha_1}\alpha_{2,3}^{\alpha_3}\thick.
	\]
	This gives $T_2,T_3$. Matching $l_{2,1}$ with $l_{1,4}$ gives $T_4$. Since $\alpha_{1,1}$ is full, $\alpha_{3,1}$ is at a half vertex. Thus $l_{3,1}$ is the last side of the chain $l_5,l_5,l_3$ opposite $l_{2,5}$, with $\alpha_{4,1}$ meeting $\alpha_{3,5}$. This gives $T_5$. Matching $l_{4,1},l_{4,4}$ with $l_{4,6},l_{4,7}$ gives $T_6,T_7$. Since $\alpha_{3,5}$ is full, $l_{1,5}$ matches $l_{2,8}$ at a half vertex, giving $T_8$. At the other end of $l_{2,2}$ matched with $l_{1,3}$ we have the half vertex $\alpha_{3,2}\alpha_{1,3}$. Hence $\alpha_{3,3}$ is full. Now
	\[
	\alpha_{5,5}\alpha_{5,2'}=\alpha_5^2 =\thick^{\alpha_1}\alpha_{5,5}^{\alpha_4} \thick^{\alpha_4}\alpha_{5,2'}^{\alpha_1}\thick,\qquad \alpha_{3,3}\cdots=\alpha_3\alpha_4^2 =\thick^{\alpha_2}\alpha_{3,3}^{\alpha_4} \thick^{\alpha_3}\alpha_{4,4''}^{\alpha_5} \thick^{\alpha_5}\alpha_{4,7''}^{\alpha_3}\thick.
	\]
	Thus $l_{4,5}$ matches $l_{4,2'}$ and $l_{3,3}$ matches $l_{3,4''}$ in reverse, giving $T'_2,T''_4$. Matching $l_{1,2'}$ with $l_{1,1'}$ and $l_{1,4''}$ with $l_{2,1''}$ gives $T'_1,T''_1$, to which the initial AAD applies. The translations from $T_2$ to $T'_2$ and from $T_4$ to $T''_4$ are independent by Appendix~\ref{sec:mod-32}. Repetition in both directions gives the periodic tiling in Figure~\ref{fig:tilings} with $N=8$. Hence $\#\mathcal T(P)=1$.
	
	\subsection{Uniqueness in \texorpdfstring{$5_{3+2}^{6}$}{5(3+2), case 6}}\label{app:count-326}
	
	Here $(l_1,\ldots,l_5)=(t,1,1-t,l_4,1/2)$, $0<t<1$ (Appendix~\ref{sec:mod-32}). Since $l_4/t\to3\sqrt{15}/8$ as $t\to0$, generically $1,t,l_4$ are independent over $\mathbb Q$ and~\eqref{eq:shape-common-angles} gives
	\[
	\mathrm{AVC}=\{\,(1,2,0,0,0),\ (0,1,0,1,1),\ (0,0,1,2,0),\ (2,0,2,0,0),\ (1,0,1,0,2),\ (0,0,0,0,4)\,\}.
	\]
	Apply the common AAD of Appendix~\ref{app:count-325}. At $\alpha_3\alpha_1$, $l_3$ is outer. $l_1$ cannot face $l_2$ since $\alpha_2$ is full and $t<1$. Hence $l_1$ is outer. In particular, neither outer copy of $l_5$ at $\alpha_5^2$ can continue at $\alpha_1$.
	
	At $\alpha_2\alpha_4\alpha_5$, $l_5$ would face $l_1$ or $l_2$. Even if $l_1$ ended first, it would continue by $l_3$ to distance one. Thus in either case $\alpha_1$ would occur at a half vertex with $l_5$ outer.
	
	Both chains at half vertices have length one. Equal orders opposite each other would align the joints. Reversing $t,1-t$ would put $\alpha_2$ with $\alpha_4$, and matching different chains would put $\alpha_4$ with $\alpha_1$. Hence each faces $l_2$.
	
	Again $\alpha_1\alpha_2^2$ has frequency $\tfrac12$ by~\eqref{eq:vertex-balance}. $l_1$ at $\alpha_1$ ends at a full $\alpha_2$, so matches another $l_1$ in reverse. The two $\alpha_2$ meet along $l_1$ and $l_2$, since two copies of $l_2$ would give two $\alpha_3$. Thus from $\alpha_2$, $l_2$ faces lengths $t,1-t$ if $\alpha_1$ is full, and two copies of $l_5$ otherwise. The former chain ends at a full $\alpha_3$. The two copies of $l_5$ join a full $\alpha_1$ to a half vertex, so $l_4$ pairs one tile of each kind.
	
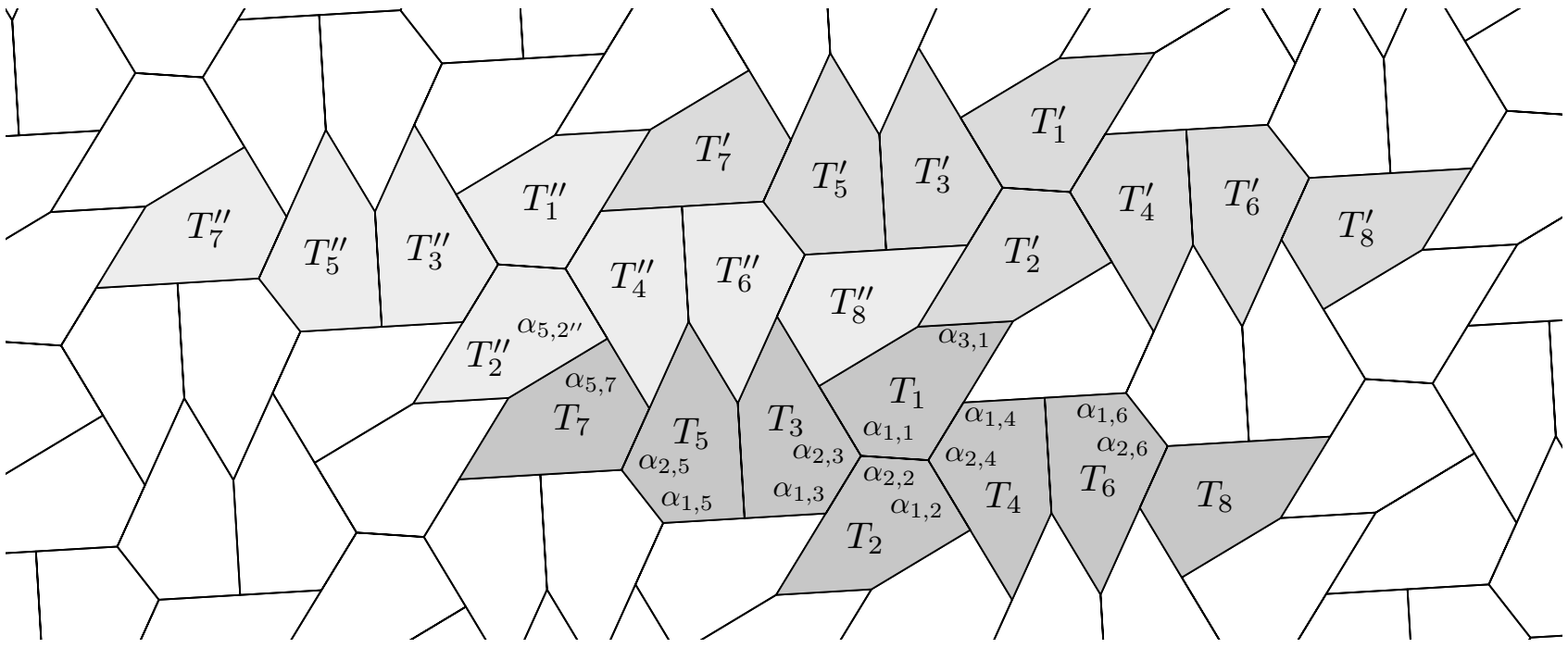
\begin{figure}[htbp]
		\centering
		\scalebox{0.89}{\begin{tikzpicture}[x=1pt,y=1pt,line width=.39pt,line join=round,line cap=round,every node/.style={inner sep=0pt,outer sep=0pt}]
				\clip (0,0) rectangle (355.21,144.00);
				\draw (-11.745,18.962)--(-19.761,5.806)--(-0.606,-26.071)--(8.356,-6.215)--(6.818,20.049)--cycle
				(25.381,21.137)--(34.877,9.008)--(19.577,-24.889)--(8.356,-6.215)--(6.818,20.049)--cycle
				(28.540,-5.033)--(34.877,9.008)--(72.003,11.183)--(60.668,-7.421)--(38.117,-20.972)--cycle
				(162.845,-19.375)--(178.217,-20.371)--(197.567,11.389)--(175.820,10.114)--(153.268,-3.436)--cycle
				(154.830,-32.530)--(162.845,-19.375)--(143.691,12.503)--(134.728,-7.353)--(136.267,-33.618)--cycle;
				\draw (117.704,-34.705)--(108.207,-22.576)--(123.508,11.320)--(134.728,-7.353)--(136.267,-33.618)--cycle
				(114.545,-8.536)--(108.207,-22.576)--(71.081,-24.751)--(82.416,-6.147)--(104.968,7.403)--cycle
				(80.018,24.338)--(95.391,23.342)--(114.741,55.101)--(92.993,53.827)--(70.441,40.277)--cycle
				(95.391,23.342)--(80.018,24.338)--(60.668,-7.421)--(82.416,-6.147)--(104.968,7.403)--cycle
				(72.003,11.183)--(80.018,24.338)--(60.864,56.216)--(51.901,36.360)--(53.440,10.095)--cycle;
				\draw (103.406,36.497)--(95.391,23.342)--(114.545,-8.536)--(123.508,11.320)--(121.969,37.585)--cycle
				(34.877,9.008)--(25.381,21.137)--(40.681,55.033)--(51.901,36.360)--(53.440,10.095)--cycle
				(140.532,38.672)--(150.028,26.543)--(134.728,-7.353)--(123.508,11.320)--(121.969,37.585)--cycle
				(31.718,35.177)--(25.381,21.137)--(-11.745,18.962)--(-0.410,37.566)--(22.141,51.116)--cycle
				(143.691,12.503)--(150.028,26.543)--(187.155,28.718)--(175.820,10.114)--(153.268,-3.436)--cycle;
				\draw (-2.808,68.051)--(12.564,67.055)--(31.914,98.814)--(10.166,97.540)--(-12.385,83.990)--cycle
				(12.564,67.055)--(-2.808,68.051)--(-22.158,36.291)--(-0.410,37.566)--(22.141,51.116)--cycle
				(20.579,80.210)--(12.564,67.055)--(31.718,35.177)--(40.681,55.033)--(39.142,81.298)--cycle
				(57.705,82.385)--(67.202,70.256)--(51.901,36.360)--(40.681,55.033)--(39.142,81.298)--cycle
				(60.864,56.216)--(67.202,70.256)--(104.328,72.431)--(92.993,53.827)--(70.441,40.277)--cycle;
				\draw (-21.962,99.929)--(-15.625,113.969)--(21.502,116.144)--(10.166,97.540)--(-12.385,83.990)--cycle
				(277.996,-1.839)--(293.369,-2.835)--(312.719,28.924)--(290.971,27.650)--(268.419,14.100)--cycle
				(269.981,-14.994)--(277.996,-1.839)--(258.842,30.039)--(249.879,10.183)--(251.418,-16.082)--cycle
				(301.384,10.320)--(293.369,-2.835)--(312.523,-34.713)--(321.486,-14.857)--(319.947,11.408)--cycle
				(232.855,-17.170)--(223.358,-5.040)--(238.659,28.856)--(249.879,10.183)--(251.418,-16.082)--cycle;
				\draw (338.510,12.495)--(348.006,0.366)--(332.706,-33.530)--(321.486,-14.857)--(319.947,11.408)--cycle
				(229.696,9.000)--(223.358,-5.040)--(186.232,-7.216)--(197.567,11.389)--(220.119,24.939)--cycle
				(341.669,-13.674)--(348.006,0.366)--(385.132,2.541)--(373.797,-16.063)--(351.246,-29.613)--cycle
				(29.517,129.299)--(44.889,128.304)--(64.239,160.063)--(42.491,158.789)--(19.940,145.238)--cycle
				(44.889,128.304)--(29.517,129.299)--(10.166,97.540)--(31.914,98.814)--(54.466,112.365)--cycle;
				\draw (21.502,116.144)--(29.517,129.299)--(10.363,161.177)--(1.400,141.321)--(2.939,115.057)--cycle
				(52.904,141.459)--(44.889,128.304)--(64.043,96.426)--(73.006,116.282)--(71.467,142.546)--cycle
				(-15.625,113.969)--(-25.121,126.098)--(-9.821,159.995)--(1.400,141.321)--(2.939,115.057)--cycle
				(90.030,143.634)--(99.527,131.505)--(84.226,97.608)--(73.006,116.282)--(71.467,142.546)--cycle
				(93.189,117.464)--(99.527,131.505)--(136.653,133.680)--(125.318,115.076)--(102.766,101.525)--cycle;
				\draw (7.204,187.347)--(16.700,175.218)--(1.400,141.321)--(-9.821,159.995)--(-11.359,186.259)--cycle
				(348.006,0.366)--(338.510,12.495)--(353.810,46.392)--(365.031,27.718)--(366.569,1.454)--cycle
				(344.847,26.536)--(338.510,12.495)--(301.384,10.320)--(312.719,28.924)--(335.270,42.475)--cycle
				(310.321,59.409)--(325.693,58.414)--(345.044,90.173)--(323.296,88.899)--(300.744,75.348)--cycle
				(325.693,58.414)--(310.321,59.409)--(290.971,27.650)--(312.719,28.924)--(335.270,42.475)--cycle;
				\draw (302.306,46.254)--(310.321,59.409)--(291.167,91.287)--(282.204,71.431)--(283.743,45.167)--cycle
				(333.708,71.569)--(325.693,58.414)--(344.847,26.536)--(353.810,46.392)--(352.271,72.656)--cycle
				(265.180,44.079)--(255.683,56.208)--(270.984,90.105)--(282.204,71.431)--(283.743,45.167)--cycle
				(370.835,73.744)--(380.331,61.615)--(365.031,27.718)--(353.810,46.392)--(352.271,72.656)--cycle
				(262.021,70.249)--(255.683,56.208)--(218.557,54.033)--(229.892,72.637)--(252.444,86.187)--cycle;
				\draw (160.040,145.839)--(144.668,146.835)--(125.318,115.076)--(147.066,116.350)--(169.617,129.900)--cycle
				(136.653,133.680)--(144.668,146.835)--(125.514,178.713)--(116.551,158.857)--(118.090,132.592)--cycle
				(168.055,158.994)--(160.040,145.839)--(179.194,113.961)--(188.157,133.817)--(186.618,160.082)--cycle
				(99.527,131.505)--(90.030,143.634)--(105.331,177.530)--(116.551,158.857)--(118.090,132.592)--cycle
				(205.182,161.170)--(214.678,149.040)--(199.378,115.144)--(188.157,133.817)--(186.618,160.082)--cycle;
				\draw (96.368,157.674)--(90.030,143.634)--(52.904,141.459)--(64.239,160.063)--(86.791,173.613)--cycle
				(208.340,135.000)--(214.678,149.040)--(251.804,151.216)--(240.469,132.611)--(217.917,119.061)--cycle
				(377.172,87.784)--(370.835,73.744)--(333.708,71.569)--(345.044,90.173)--(367.595,103.723)--cycle
				(342.646,120.658)--(358.018,119.662)--(377.368,151.421)--(355.620,150.147)--(333.069,136.597)--cycle
				(358.018,119.662)--(342.646,120.658)--(323.296,88.899)--(345.044,90.173)--(367.595,103.723)--cycle;
				\draw (334.631,107.503)--(342.646,120.658)--(323.492,152.536)--(314.529,132.680)--(316.068,106.415)--cycle
				(297.505,105.328)--(288.008,117.457)--(303.309,151.353)--(314.529,132.680)--(316.068,106.415)--cycle
				(294.346,131.497)--(288.008,117.457)--(250.882,115.282)--(262.217,133.886)--(284.769,147.436)--cycle
				(275.192,163.375)--(259.819,164.371)--(240.469,132.611)--(262.217,133.886)--(284.769,147.436)--cycle
				(283.207,176.530)--(275.192,163.375)--(294.346,131.497)--(303.309,151.353)--(301.770,177.618)--cycle;
				\draw (320.333,178.705)--(329.829,166.576)--(314.529,132.680)--(303.309,151.353)--(301.770,177.618)--cycle
				(323.492,152.536)--(329.829,166.576)--(366.955,168.751)--(355.620,150.147)--(333.069,136.597)--cycle;
				\begin{scope}[shift={(0.000,0.000)}]
					\filldraw[fill=black!22] (195.170,41.874)--(210.542,40.878)--(229.892,72.637)--(208.144,71.363)--(185.593,57.813)--cycle
					(210.542,40.878)--(195.170,41.874)--(175.820,10.114)--(197.567,11.389)--(220.119,24.939)--cycle
					(187.155,28.718)--(195.170,41.874)--(176.016,73.751)--(167.053,53.895)--(168.592,27.631)--cycle
					(218.557,54.033)--(210.542,40.878)--(229.696,9.000)--(238.659,28.856)--(237.120,55.121)--cycle
					(150.028,26.543)--(140.532,38.672)--(155.832,72.569)--(167.053,53.895)--(168.592,27.631)--cycle
					(255.683,56.208)--(265.180,44.079)--(249.879,10.183)--(238.659,28.856)--(237.120,55.121)--cycle
					(146.870,52.713)--(140.532,38.672)--(103.406,36.497)--(114.741,55.101)--(137.293,68.652)--cycle
					(258.842,30.039)--(265.180,44.079)--(302.306,46.254)--(290.971,27.650)--(268.419,14.100)--cycle;
				\end{scope}
				\begin{scope}[shift={(32.325,61.249)}]
					\filldraw[fill=black!14] (195.170,41.874)--(210.542,40.878)--(229.892,72.637)--(208.144,71.363)--(185.593,57.813)--cycle
					(210.542,40.878)--(195.170,41.874)--(175.820,10.114)--(197.567,11.389)--(220.119,24.939)--cycle
					(187.155,28.718)--(195.170,41.874)--(176.016,73.751)--(167.053,53.895)--(168.592,27.631)--cycle
					(218.557,54.033)--(210.542,40.878)--(229.696,9.000)--(238.659,28.856)--(237.120,55.121)--cycle
					(150.028,26.543)--(140.532,38.672)--(155.832,72.569)--(167.053,53.895)--(168.592,27.631)--cycle
					(255.683,56.208)--(265.180,44.079)--(249.879,10.183)--(238.659,28.856)--(237.120,55.121)--cycle
					(146.870,52.713)--(140.532,38.672)--(103.406,36.497)--(114.741,55.101)--(137.293,68.652)--cycle
					(258.842,30.039)--(265.180,44.079)--(302.306,46.254)--(290.971,27.650)--(268.419,14.100)--cycle;
				\end{scope}
				\begin{scope}[shift={(-82.827,43.713)}]
					\filldraw[fill=black!7] (195.170,41.874)--(210.542,40.878)--(229.892,72.637)--(208.144,71.363)--(185.593,57.813)--cycle
					(210.542,40.878)--(195.170,41.874)--(175.820,10.114)--(197.567,11.389)--(220.119,24.939)--cycle
					(187.155,28.718)--(195.170,41.874)--(176.016,73.751)--(167.053,53.895)--(168.592,27.631)--cycle
					(218.557,54.033)--(210.542,40.878)--(229.696,9.000)--(238.659,28.856)--(237.120,55.121)--cycle
					(150.028,26.543)--(140.532,38.672)--(155.832,72.569)--(167.053,53.895)--(168.592,27.631)--cycle
					(255.683,56.208)--(265.180,44.079)--(249.879,10.183)--(238.659,28.856)--(237.120,55.121)--cycle
					(146.870,52.713)--(140.532,38.672)--(103.406,36.497)--(114.741,55.101)--(137.293,68.652)--cycle
					(258.842,30.039)--(265.180,44.079)--(302.306,46.254)--(290.971,27.650)--(268.419,14.100)--cycle;
				\end{scope}
				\node at (205.99,56.33) {\scalebox{0.848}{$T_{1}$}};
				\node at (201.66,47.06) {\scalebox{0.708}{$\alpha_{1,1}$}};
				\node at (218.89,68.36) {\scalebox{0.708}{$\alpha_{3,1}$}};
				\node at (196.21,23.09) {\scalebox{0.848}{$T_{2}$}};
				\node at (207.95,29.27) {\scalebox{0.708}{$\alpha_{1,2}$}};
				\node at (201.77,36.69) {\scalebox{0.708}{$\alpha_{2,2}$}};
				\node at (178.18,49.88) {\scalebox{0.848}{$T_{3}$}};
				\node at (185.59,41.84) {\scalebox{0.708}{$\alpha_{2,3}$}};
				\node at (181.19,33.08) {\scalebox{0.708}{$\alpha_{1,3}$}};
				\node at (227.85,32.48) {\scalebox{0.848}{$T_{4}$}};
				\node at (220.43,41.13) {\scalebox{0.708}{$\alpha_{2,4}$}};
				\node at (224.84,50.23) {\scalebox{0.708}{$\alpha_{1,4}$}};
				\node at (156.60,46.94) {\scalebox{0.848}{$T_{5}$}};
				\node at (150.42,39.52) {\scalebox{0.708}{$\alpha_{2,5}$}};
				\node at (155.59,31.14) {\scalebox{0.708}{$\alpha_{1,5}$}};
				\node at (249.48,36.14) {\scalebox{0.848}{$T_{6}$}};
				\node at (255.04,43.55) {\scalebox{0.708}{$\alpha_{2,6}$}};
				\node at (250.44,51.21) {\scalebox{0.708}{$\alpha_{1,6}$}};
				\node at (129.36,50.09) {\scalebox{0.848}{$T_{7}$}};
				\node at (133.69,58.13) {\scalebox{0.708}{$\alpha_{5,7}$}};
				\node at (276.15,32.64) {\scalebox{0.848}{$T_{8}$}};
				\node at (238.31,117.58) {\scalebox{0.848}{$T'_{1}$}};
				\node at (232.25,88.05) {\scalebox{0.848}{$T'_{2}$}};
				\node at (211.74,106.18) {\scalebox{0.848}{$T'_{3}$}};
				\node at (258.32,99.91) {\scalebox{0.848}{$T'_{4}$}};
				\node at (188.31,105.10) {\scalebox{0.848}{$T'_{5}$}};
				\node at (282.42,101.09) {\scalebox{0.848}{$T'_{6}$}};
				\node at (161.69,111.34) {\scalebox{0.848}{$T'_{7}$}};
				\node at (308.47,93.89) {\scalebox{0.848}{$T'_{8}$}};
				\node at (123.16,100.04) {\scalebox{0.848}{$T''_{1}$}};
				\node at (110.30,64.33) {\scalebox{0.848}{$T''_{2}$}};
				\node at (124.51,70.51) {\scalebox{0.708}{$\alpha_{5,2''}$}};
				\node at (96.59,88.65) {\scalebox{0.848}{$T''_{3}$}};
				\node at (143.16,82.38) {\scalebox{0.848}{$T''_{4}$}};
				\node at (73.15,87.56) {\scalebox{0.848}{$T''_{5}$}};
				\node at (167.27,83.56) {\scalebox{0.848}{$T''_{6}$}};
				\node at (46.53,93.81) {\scalebox{0.848}{$T''_{7}$}};
				\node at (193.32,76.35) {\scalebox{0.848}{$T''_{8}$}};
		\end{tikzpicture}}
		\caption{A period of $8$ tiles and its two translates in $5_{3+2}^{6}$.}
		\label{fig:unique-326}
	\end{figure}

	In Figure~\ref{fig:unique-326}, take $T_1$ supplying $\alpha_1$ at $\alpha_1\alpha_2^2$. Then
	\[
	\alpha_{1,1}\cdots=\alpha_1\alpha_2^2 = \thick^{\alpha_5}\alpha_{1,1}^{\alpha_2} \thick^{\alpha_1}\alpha_{2,2}^{\alpha_3} \thick^{\alpha_1}\alpha_{2,3}^{\alpha_3}\thick.
	\]
	This gives $T_2,T_3$. At $\alpha_{1,2}$, the same AAD puts $l_{5,2}$ along $l_{2,4}$ from $\alpha_{2,4}$, giving $T_4$. Since $l_{2,3}$ and $l_{2,4}$ each face two copies of $l_5$, $\alpha_{1,3}$ and $\alpha_{1,4}$ are at half vertices. Matching $l_{4,3},l_{4,4}$ with $l_{4,5},l_{4,6}$ gives $T_5,T_6$ with $\alpha_{1,5},\alpha_{1,6}$ full. Thus $l_{2,5},l_{2,6}$ face chains beginning at $\alpha_{2,5},\alpha_{2,6}$ with $l_{1,7},l_{1,8}$, respectively. This determines $T_7,T_8$.
	
	Since $\alpha_{1,1}$ is full, so is $\alpha_{3,1}$. Thus $\alpha_{3,1}\cdots=\alpha_3\alpha_4^2$, and matching $l_{3,1}$ with $l_{3,2'}$ in reverse gives $T'_2$. Also
	\[
	\alpha_{5,7}\alpha_{5,2''}=\alpha_5^2 =\thick^{\alpha_1}\alpha_{5,7}^{\alpha_4} \thick^{\alpha_4}\alpha_{5,2''}^{\alpha_1}\thick.
	\]
	Thus $l_{4,7}$ matches $l_{4,2''}$, giving $T''_2$. Matching $l_{1,2'},l_{1,2''}$ with $l_{1,1'},l_{1,1''}$ in reverse gives $T'_1$ and $T''_1$, respectively, and the initial AAD applies again. The translations from $T_2$ to $T'_2$ and $T''_2$ are independent by Appendix~\ref{sec:mod-32}. Repetition in both directions gives the periodic tiling in Figure~\ref{fig:tilings} with $N=8$. Hence $\#\mathcal T(P)=1$.
	
	\subsection{Uniqueness in \texorpdfstring{$5_{3+2}^{7}$}{5(3+2), case 7}}\label{app:count-327}
	
	In Appendix~\ref{sec:mod-32}, $(l_1,\ldots,l_5)=(l_1,2,t,t,1)$ and $\pi/3<\alpha_4<2\pi/5$. Since $l_1>2\sin\alpha_4>1$ and $l_1\to\sqrt3$ as $t\to0$, $1,t,l_1$ are generically independent over $\mathbb Q$. The angles vary along the line in Table~\ref{tab:systems}, giving generically
	\[
	\begin{aligned}
		\mathrm{AVC}=\{\,&(0,0,1,0,1),\ (0,0,1,2,0),\ (4,0,0,0,0),\ (3,1,0,1,0),\ (2,2,0,0,1),\ (2,2,0,2,0),\\
		&(1,3,0,1,1),\ (0,4,0,0,2),\ (1,3,0,3,0),\ (0,4,0,2,1),\ (0,4,0,4,0)\,\}.
	\end{aligned}
	\]
	The candidate half vertices are $\alpha_1^2$, $\alpha_1\alpha_2\alpha_4$, $\alpha_2^2\alpha_5$ and $\alpha_2^2\alpha_4^2$.
	
	At $\alpha_4$, an internal $l_3$ ends at the reflex corner $\alpha_3$, so independence forces $l_3$ or $l_4$ opposite it. Likewise an internal $l_2$ of $\alpha_2$ faces another $l_2$ or two copies of $l_5$. Another $l_2$ gives two reflex corners together or $\alpha_2$ with $\alpha_3$. Of the two copies of $l_5$, the one at the reflex end supplies $\alpha_5$ there, hence $\alpha_1$ at the midpoint. Since $\alpha_1$ and $\alpha_5$ cannot share a half vertex, the other also supplies $\alpha_1$ there. Thus each such $\alpha_2$ requires an adjacent $\alpha_5$ along $l_2$ and $l_5$. No full type containing $\alpha_2$ has enough $\alpha_5$.
	
	At $\alpha_3\alpha_4^2$, $l_2$ meets $l_4$ by the first observation. If $l_3$ of $\alpha_3$ also met $l_4$, the remaining copies of $l_3$ would give coincident reflex corners. Hence the two copies of $l_3$ match in reverse across $\alpha_3$ and $\alpha_4$. Consequently, without $\alpha_3$ an internal $l_3$ of $\alpha_4$ must match $l_4$ of another $\alpha_4$. Matching $l_4$ of $\alpha_5$ would contradict this AAD at the far end.
	
	At $\alpha_2^2\alpha_4^2$, both copies of $l_2$ must be outer. Each $\alpha_4$ then needs $l_4$ of the other, impossible in a chain. At $\alpha_2^2\alpha_5$, two outer copies of $l_2$ would end at reflex corners. The opposite chain of length $4$ cannot contain $l_2$, whose reflex end would fall inside a side or against another reflex corner. Four copies of $l_5$ would have a joint at the half vertex. Thus one $l_2$ meets $l_5$ and the other is outer. In particular, $l_5$ of $\alpha_5$ is never outer.
	
	At $\alpha_1\alpha_2\alpha_4$, $l_2$ and $l_3$ are outer. $l_5$ of $\alpha_1$ cannot meet $l_1$ of $\alpha_2$, since $l_1>1$ would leave $\alpha_5$ inside it with $l_5$ outer. Meeting $l_4$ gives the same contradiction for $t>1$, and also for $t<1$ since $l_4$ continues through $\alpha_2^2\alpha_5$ along $l_2$. At $\alpha_1^4$ the copies of $l_5$ likewise cannot meet copies of $l_1$ or each other. Thus every $\alpha_1$ occurs at $\alpha_1^2$, where the two copies of $l_1$ match. At the other end of $l_1$, the two $\alpha_2$ are therefore adjacent at $\alpha_2^2\alpha_5$, and the two tiles are reflections of each other across $l_1$. Every $\alpha_4$ is now full, so at $\alpha_3\alpha_5$, $l_3$ matches $l_4$. The four remaining types each have frequency $\tfrac12$ by~\eqref{eq:vertex-balance}.
	
	Follow $l_2$ from $\alpha_3$. At $\alpha_3\alpha_5$, two copies of $l_5$ meeting at $\alpha_1^2$ fill it, making it internal at $\alpha_2$. At $\alpha_3\alpha_4^2$ the opposite $l_4$ either contains $\alpha_2$ in its interior or continues through $\alpha_2^2\alpha_5$ along $l_2$. Thus $l_2$ is outer at $\alpha_2$. Exactly one member of each mirror pair therefore supplies $\alpha_3$ at $\alpha_3\alpha_4^2$.
	
\begin{figure}[htbp]
		\centering
		\scalebox{0.93}{\begin{tikzpicture}[x=1pt,y=1pt,line width=.39pt,line join=round,line cap=round,every node/.style={inner sep=0pt,outer sep=0pt}]
				\clip (0,0) rectangle (310.00,158.00);
				\draw (-45.36,17.53)--(0.01,34.94)--(-29.30,4.59)--(-28.24,-5.46)--(-37.80,-2.17)--cycle
				(-45.36,17.53)--(0.01,34.94)--(-42.08,37.88)--(-48.02,46.05)--(-52.92,37.22)--cycle
				(86.92,-17.97)--(41.56,-35.38)--(70.87,-5.03)--(69.81,5.01)--(79.36,1.72)--cycle
				(42.81,-10.83)--(46.19,37.64)--(25.74,0.74)--(15.82,-1.19)--(21.76,-9.36)--cycle
				(42.81,-10.83)--(46.19,37.64)--(61.31,-1.75)--(70.87,-5.03)--(63.85,-12.30)--cycle;
				\draw (-1.24,10.39)--(-4.63,-38.08)--(15.82,-1.19)--(25.74,0.74)--(19.80,8.92)--cycle
				(53.75,17.95)--(99.12,35.36)--(69.81,5.01)--(70.87,-5.03)--(61.31,-1.75)--cycle
				(53.75,17.95)--(99.12,35.36)--(57.03,38.30)--(51.09,46.48)--(46.19,37.64)--cycle
				(23.08,29.27)--(-22.28,11.86)--(7.02,42.21)--(5.97,52.25)--(15.52,48.96)--cycle
				(23.08,29.27)--(-22.28,11.86)--(19.80,8.92)--(25.74,0.74)--(30.64,9.58)--cycle;
				\draw (-21.04,36.41)--(-17.65,84.88)--(-2.53,45.49)--(7.02,42.21)--(0.01,34.94)--cycle
				(-10.09,65.19)--(35.27,82.60)--(5.97,52.25)--(7.02,42.21)--(-2.53,45.49)--cycle
				(-10.09,65.19)--(35.27,82.60)--(-6.81,85.54)--(-12.75,93.72)--(-17.65,84.88)--cycle
				(186.03,-17.55)--(140.67,-34.96)--(169.98,-4.61)--(168.92,5.43)--(178.47,2.15)--cycle
				(141.92,-10.41)--(145.31,38.06)--(124.85,1.16)--(114.93,-0.76)--(120.87,-8.94)--cycle;
				\draw (141.92,-10.41)--(145.31,38.06)--(160.42,-1.32)--(169.98,-4.61)--(162.96,-11.88)--cycle
				(97.87,10.81)--(94.48,-37.66)--(114.93,-0.76)--(124.85,1.16)--(118.91,9.34)--cycle
				(97.87,10.81)--(94.48,-37.66)--(79.36,1.72)--(69.81,5.01)--(76.83,12.28)--cycle
				(152.86,18.37)--(198.23,35.78)--(168.92,5.43)--(169.98,-4.61)--(160.42,-1.32)--cycle
				(152.86,18.37)--(198.23,35.78)--(156.14,38.73)--(150.20,46.90)--(145.31,38.06)--cycle;
				\draw (122.19,29.69)--(76.83,12.28)--(106.13,42.63)--(105.08,52.68)--(114.63,49.39)--cycle
				(122.19,29.69)--(76.83,12.28)--(118.91,9.34)--(124.85,1.16)--(129.75,10.00)--cycle
				(78.07,36.83)--(81.46,85.30)--(61.01,48.40)--(51.09,46.48)--(57.03,38.30)--cycle
				(78.07,36.83)--(81.46,85.30)--(96.58,45.92)--(106.13,42.63)--(99.12,35.36)--cycle
				(34.03,58.05)--(30.64,9.58)--(51.09,46.48)--(61.01,48.40)--(55.07,56.58)--cycle;
				\draw (34.03,58.05)--(30.64,9.58)--(15.52,48.96)--(5.97,52.25)--(12.99,59.52)--cycle
				(89.02,65.61)--(134.38,83.02)--(105.08,52.68)--(106.13,42.63)--(96.58,45.92)--cycle
				(89.02,65.61)--(134.38,83.02)--(92.30,85.97)--(86.36,94.14)--(81.46,85.30)--cycle
				(58.35,76.93)--(12.99,59.52)--(42.29,89.87)--(41.24,99.92)--(50.79,96.63)--cycle
				(58.35,76.93)--(12.99,59.52)--(55.07,56.58)--(61.01,48.40)--(65.91,57.24)--cycle;
				\draw (14.23,84.07)--(17.62,132.54)--(-2.83,95.64)--(-12.75,93.72)--(-6.81,85.54)--cycle
				(14.23,84.07)--(17.62,132.54)--(32.74,93.16)--(42.29,89.87)--(35.27,82.60)--cycle
				(25.18,112.85)--(70.54,130.26)--(41.24,99.92)--(42.29,89.87)--(32.74,93.16)--cycle
				(25.18,112.85)--(70.54,130.26)--(28.46,133.21)--(22.52,141.38)--(17.62,132.54)--cycle
				(-5.49,124.17)--(-50.86,106.76)--(-8.77,103.82)--(-2.83,95.64)--(2.07,104.48)--cycle;
				\draw (285.14,-17.13)--(239.78,-34.54)--(269.09,-4.19)--(268.03,5.86)--(277.58,2.57)--cycle
				(241.03,-9.99)--(244.42,38.48)--(223.96,1.59)--(214.04,-0.34)--(219.98,-8.52)--cycle
				(241.03,-9.99)--(244.42,38.48)--(259.53,-0.90)--(269.09,-4.19)--(262.07,-11.46)--cycle
				(196.98,11.23)--(193.59,-37.24)--(214.04,-0.34)--(223.96,1.59)--(218.02,9.76)--cycle
				(196.98,11.23)--(193.59,-37.24)--(178.47,2.15)--(168.92,5.43)--(175.94,12.70)--cycle;
				\draw (251.97,18.79)--(297.34,36.20)--(268.03,5.86)--(269.09,-4.19)--(259.53,-0.90)--cycle
				(251.97,18.79)--(297.34,36.20)--(255.25,39.15)--(249.31,47.32)--(244.42,38.48)--cycle
				(221.30,30.11)--(175.94,12.70)--(205.24,43.05)--(204.19,53.10)--(213.74,49.81)--cycle
				(221.30,30.11)--(175.94,12.70)--(218.02,9.76)--(223.96,1.59)--(228.86,10.42)--cycle
				(49.50,131.73)--(52.89,180.21)--(32.44,143.31)--(22.52,141.38)--(28.46,133.21)--cycle;
				\draw (49.50,131.73)--(52.89,180.21)--(68.01,140.82)--(77.56,137.53)--(70.54,130.26)--cycle
				(5.46,152.95)--(2.07,104.48)--(22.52,141.38)--(32.44,143.31)--(26.50,151.48)--cycle
				(5.46,152.95)--(2.07,104.48)--(-13.05,143.87)--(-22.61,147.16)--(-15.59,154.42)--cycle
				(60.45,160.51)--(105.81,177.93)--(76.51,147.58)--(77.56,137.53)--(68.01,140.82)--cycle
				(29.78,171.84)--(-15.59,154.42)--(26.50,151.48)--(32.44,143.31)--(37.33,152.14)--cycle;
				\draw (296.09,11.65)--(292.70,-36.82)--(313.15,0.08)--(323.07,2.01)--(317.13,10.18)--cycle
				(296.09,11.65)--(292.70,-36.82)--(277.58,2.57)--(268.03,5.86)--(275.05,13.12)--cycle
				(320.41,30.54)--(275.05,13.12)--(304.35,43.47)--(303.30,53.52)--(312.85,50.23)--cycle
				(320.41,30.54)--(275.05,13.12)--(317.13,10.18)--(323.07,2.01)--(327.97,10.84)--cycle
				(276.29,37.68)--(279.68,86.15)--(259.23,49.25)--(249.31,47.32)--(255.25,39.15)--cycle;
				\draw (276.29,37.68)--(279.68,86.15)--(294.80,46.76)--(304.35,43.47)--(297.34,36.20)--cycle
				(232.25,58.89)--(228.86,10.42)--(249.31,47.32)--(259.23,49.25)--(253.29,57.42)--cycle
				(232.25,58.89)--(228.86,10.42)--(213.74,49.81)--(204.19,53.10)--(211.21,60.36)--cycle
				(287.24,66.45)--(332.61,83.87)--(303.30,53.52)--(304.35,43.47)--(294.80,46.76)--cycle
				(287.24,66.45)--(332.61,83.87)--(290.52,86.81)--(284.58,94.98)--(279.68,86.15)--cycle;
				\draw (256.57,77.78)--(211.21,60.36)--(240.51,90.71)--(239.46,100.76)--(249.01,97.47)--cycle
				(256.57,77.78)--(211.21,60.36)--(253.29,57.42)--(259.23,49.25)--(264.13,58.08)--cycle
				(148.61,132.16)--(152.00,180.63)--(131.55,143.73)--(121.63,141.80)--(127.57,133.63)--cycle
				(148.61,132.16)--(152.00,180.63)--(167.12,141.24)--(176.67,137.95)--(169.65,130.69)--cycle
				(104.57,153.37)--(101.18,104.90)--(121.63,141.80)--(131.55,143.73)--(125.61,151.90)--cycle;
				\draw (104.57,153.37)--(101.18,104.90)--(86.06,144.29)--(76.51,147.58)--(83.52,154.85)--cycle
				(159.56,160.93)--(204.92,178.35)--(175.62,148.00)--(176.67,137.95)--(167.12,141.24)--cycle
				(128.89,172.26)--(83.52,154.85)--(112.83,185.19)--(111.77,195.24)--(121.33,191.95)--cycle
				(128.89,172.26)--(83.52,154.85)--(125.61,151.90)--(131.55,143.73)--(136.44,152.57)--cycle
				(40.72,200.61)--(37.33,152.14)--(57.79,189.04)--(67.70,190.97)--(61.77,199.14)--cycle;
				\draw (40.72,200.61)--(37.33,152.14)--(22.22,191.53)--(12.66,194.82)--(19.68,202.09)--cycle
				(331.36,59.32)--(327.97,10.84)--(312.85,50.23)--(303.30,53.52)--(310.32,60.79)--cycle
				(311.56,85.34)--(314.95,133.81)--(294.50,96.91)--(284.58,94.98)--(290.52,86.81)--cycle
				(267.52,106.56)--(264.13,58.08)--(284.58,94.98)--(294.50,96.91)--(288.56,105.08)--cycle
				(267.52,106.56)--(264.13,58.08)--(249.01,97.47)--(239.46,100.76)--(246.47,108.03)--cycle;
				\draw (291.84,125.44)--(246.47,108.03)--(275.78,138.37)--(274.73,148.42)--(284.28,145.13)--cycle
				(291.84,125.44)--(246.47,108.03)--(288.56,105.08)--(294.50,96.91)--(299.40,105.75)--cycle
				(247.72,132.58)--(251.11,181.05)--(230.66,144.15)--(220.74,142.22)--(226.68,134.05)--cycle
				(247.72,132.58)--(251.11,181.05)--(266.23,141.66)--(275.78,138.37)--(268.76,131.11)--cycle
				(203.68,153.80)--(200.29,105.32)--(220.74,142.22)--(230.66,144.15)--(224.72,152.32)--cycle;
				\draw (203.68,153.80)--(200.29,105.32)--(185.17,144.71)--(175.62,148.00)--(182.63,155.27)--cycle
				(258.67,161.36)--(304.03,178.77)--(274.73,148.42)--(275.78,138.37)--(266.23,141.66)--cycle
				(228.00,172.68)--(182.63,155.27)--(211.94,185.61)--(210.88,195.66)--(220.44,192.37)--cycle
				(228.00,172.68)--(182.63,155.27)--(224.72,152.32)--(230.66,144.15)--(235.55,152.99)--cycle
				(139.83,201.04)--(136.44,152.57)--(156.90,189.46)--(166.81,191.39)--(160.88,199.56)--cycle;
				\draw (139.83,201.04)--(136.44,152.57)--(121.33,191.95)--(111.77,195.24)--(118.79,202.51)--cycle
				(302.79,154.22)--(299.40,105.75)--(319.85,142.65)--(329.77,144.57)--(323.83,152.75)--cycle
				(302.79,154.22)--(299.40,105.75)--(284.28,145.13)--(274.73,148.42)--(281.74,155.69)--cycle
				(327.11,173.10)--(281.74,155.69)--(311.05,186.04)--(309.99,196.08)--(319.55,192.80)--cycle
				(327.11,173.10)--(281.74,155.69)--(323.83,152.75)--(329.77,144.57)--(334.66,153.41)--cycle;
				\draw (238.94,201.46)--(235.55,152.99)--(256.01,189.89)--(265.93,191.81)--(259.99,199.99)--cycle
				(238.94,201.46)--(235.55,152.99)--(220.44,192.37)--(210.88,195.66)--(217.90,202.93)--cycle;
				\begin{scope}[shift={(0.00,0.00)}]
					\filldraw[fill=black!22] (177.18,37.25)--(180.57,85.72)--(160.12,48.83)--(150.20,46.90)--(156.14,38.73)--cycle
					(177.18,37.25)--(180.57,85.72)--(195.69,46.34)--(205.24,43.05)--(198.23,35.78)--cycle
					(133.14,58.47)--(129.75,10.00)--(150.20,46.90)--(160.12,48.83)--(154.18,57.00)--cycle
					(133.14,58.47)--(129.75,10.00)--(114.63,49.39)--(105.08,52.68)--(112.10,59.94)--cycle
					(188.13,66.03)--(233.49,83.44)--(204.19,53.10)--(205.24,43.05)--(195.69,46.34)--cycle
					(188.13,66.03)--(233.49,83.44)--(191.41,86.39)--(185.47,94.56)--(180.57,85.72)--cycle
					(157.46,77.36)--(112.10,59.94)--(141.40,90.29)--(140.35,100.34)--(149.90,97.05)--cycle
					(157.46,77.36)--(112.10,59.94)--(154.18,57.00)--(160.12,48.83)--(165.02,57.66)--cycle;
				\end{scope}
				\begin{scope}[shift={(35.27,47.66)}]
					\filldraw[fill=black!14] (177.18,37.25)--(180.57,85.72)--(160.12,48.83)--(150.20,46.90)--(156.14,38.73)--cycle
					(177.18,37.25)--(180.57,85.72)--(195.69,46.34)--(205.24,43.05)--(198.23,35.78)--cycle
					(133.14,58.47)--(129.75,10.00)--(150.20,46.90)--(160.12,48.83)--(154.18,57.00)--cycle
					(133.14,58.47)--(129.75,10.00)--(114.63,49.39)--(105.08,52.68)--(112.10,59.94)--cycle
					(188.13,66.03)--(233.49,83.44)--(204.19,53.10)--(205.24,43.05)--(195.69,46.34)--cycle
					(188.13,66.03)--(233.49,83.44)--(191.41,86.39)--(185.47,94.56)--(180.57,85.72)--cycle
					(157.46,77.36)--(112.10,59.94)--(141.40,90.29)--(140.35,100.34)--(149.90,97.05)--cycle
					(157.46,77.36)--(112.10,59.94)--(154.18,57.00)--(160.12,48.83)--(165.02,57.66)--cycle;
				\end{scope}
				\begin{scope}[shift={(-63.84,47.24)}]
					\filldraw[fill=black!7] (177.18,37.25)--(180.57,85.72)--(160.12,48.83)--(150.20,46.90)--(156.14,38.73)--cycle
					(177.18,37.25)--(180.57,85.72)--(195.69,46.34)--(205.24,43.05)--(198.23,35.78)--cycle
					(133.14,58.47)--(129.75,10.00)--(150.20,46.90)--(160.12,48.83)--(154.18,57.00)--cycle
					(133.14,58.47)--(129.75,10.00)--(114.63,49.39)--(105.08,52.68)--(112.10,59.94)--cycle
					(188.13,66.03)--(233.49,83.44)--(204.19,53.10)--(205.24,43.05)--(195.69,46.34)--cycle
					(188.13,66.03)--(233.49,83.44)--(191.41,86.39)--(185.47,94.56)--(180.57,85.72)--cycle
					(157.46,77.36)--(112.10,59.94)--(141.40,90.29)--(140.35,100.34)--(149.90,97.05)--cycle
					(157.46,77.36)--(112.10,59.94)--(154.18,57.00)--(160.12,48.83)--(165.02,57.66)--cycle;
				\end{scope}
				\node at (172.08,56.74) {\scalebox{0.796}{$T_{1}$}};
				\node at (169.30,49.58) {\scalebox{0.645}{$\alpha_{3,1}$}};
				\node at (161.34,44.01) {\scalebox{0.645}{$\alpha_{4,1}$}};
				\node at (185.46,54.11) {\scalebox{0.796}{$T_{2}$}};
				\node at (187.23,47.61) {\scalebox{0.640}{$\alpha_{3,2}$}};
				\node at (195.51,41.69) {\scalebox{0.640}{$\alpha_{4,2}$}};
				\node at (138.10,39.04) {\scalebox{0.796}{$T_{3}$}};
				\node[rotate=-20] at (141.29,46.20) {\scalebox{0.645}{$\alpha_{3,3}$}};
				\node[rotate=40] at (150.84,51.38) {\scalebox{0.587}{$\alpha_{4,3}$}};
				\node at (140.09,53.76) {\scalebox{0.645}{$\alpha_{5,3}$}};
				\node at (123.78,49.78) {\scalebox{0.796}{$T_{4}$}};
				\node at (206.43,65.33) {\scalebox{0.796}{$T_{5}$}};
				\node at (199.27,58.57) {\scalebox{0.645}{$\alpha_{3,5}$}};
				\node at (200.10,48.53) {\scalebox{0.464}[0.542]{$\alpha_{4,5}$}};
				\node at (201.86,79.04) {\scalebox{0.796}{$T_{6}$}};
				\node at (191.22,82.00) {\scalebox{0.640}{$\alpha_{3,6}$}};
				\node at (138.12,77.09) {\scalebox{0.798}{$T_{7}$}};
				\node at (145.81,84.19) {\scalebox{0.677}{$\alpha_{3,7}$}};
				\node at (122.21,97.80) {\scalebox{0.798}{$T''_{2}$}};
				\node at (127.53,88.34) {\scalebox{0.677}{$\alpha_{4,2''}$}};
				\node at (142.62,113.35) {\scalebox{0.798}{$T''_{5}$}};
				\node[rotate=83] at (136.71,100.94) {\scalebox{0.677}{$\alpha_{4,5''}$}};
				\node at (141.54,64.35) {\scalebox{0.796}{$T_{8}$}};
				\node at (153.08,66.73) {\scalebox{0.645}{$\alpha_{3,8}$}};
				\node at (155.47,61.16) {\scalebox{0.645}{$\alpha_{4,8}$}};
				\node at (206.17,100.29) {\scalebox{0.796}{$T'_{1}$}};
				\node at (198.48,91.42) {\scalebox{0.640}{$\alpha_{3,1'}$}};
				\node at (222.00,92.99) {\scalebox{0.796}{$T'_{2}$}};
				\node at (176.56,96.65) {\scalebox{0.796}{$T'_{3}$}};
				\node at (159.05,97.44) {\scalebox{0.796}{$T'_{4}$}};
				\node at (235.34,109.01) {\scalebox{0.796}{$T'_{5}$}};
				\node at (229.37,125.23) {\scalebox{0.796}{$T'_{6}$}};
				\node at (180.39,129.48) {\scalebox{0.796}{$T'_{7}$}};
				\node at (187.55,113.60) {\scalebox{0.796}{$T'_{8}$}};
				\node at (107.06,99.27) {\scalebox{0.796}{$T''_{1}$}};
				\node at (99.96,91.00) {\scalebox{0.640}{$\alpha_{3,1''}$}};
				\node at (77.45,96.23) {\scalebox{0.796}{$T''_{3}$}};
				\node at (59.94,97.02) {\scalebox{0.796}{$T''_{4}$}};
				\node at (130.26,124.81) {\scalebox{0.796}{$T''_{6}$}};
				\node at (81.28,129.06) {\scalebox{0.796}{$T''_{7}$}};
				\node at (88.44,113.18) {\scalebox{0.796}{$T''_{8}$}};
		\end{tikzpicture}}
		\caption{A period of $8$ tiles and its two translates in $5_{3+2}^{7}$.}
		\label{fig:unique-327}
	\end{figure}
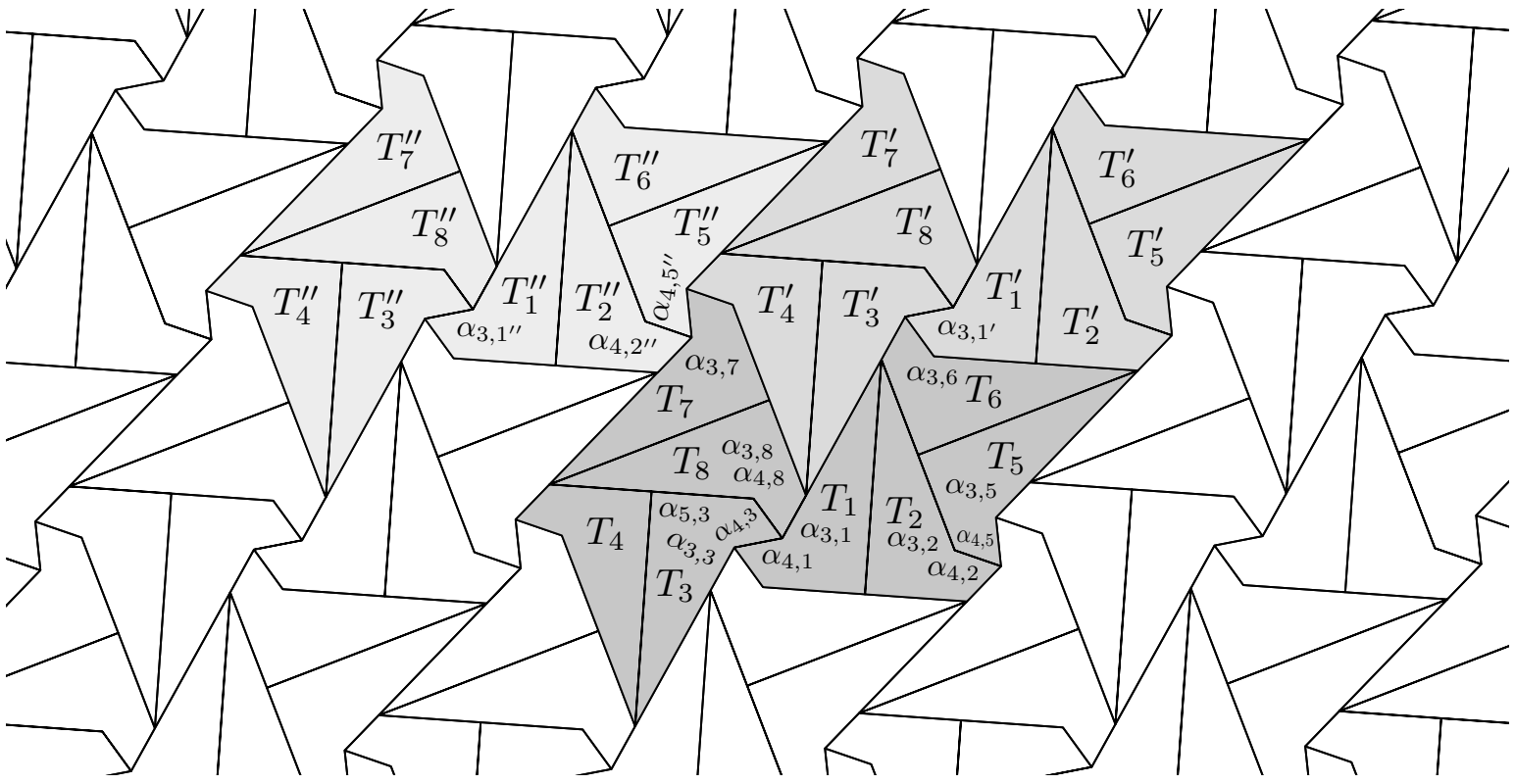

	In Figure~\ref{fig:unique-327}, take $T_1$ supplying $\alpha_3$ at $\alpha_3\alpha_4^2$. We have
	\[
	\alpha_{3,1}\alpha_{4,3}\alpha_{4,8} =\alpha_3\alpha_4^2 =\thick^{\alpha_2}\alpha_{3,1}^{\alpha_4} \thick^{\alpha_3}\alpha_{4,3}^{\alpha_5} \thick^{\alpha_3}\alpha_{4,8}^{\alpha_5}\thick.
	\]
	Matching $l_{3,1}$ with $l_{3,3}$ and $l_{4,3}$ with $l_{3,8}$ gives $T_3,T_8$. Reflection across $l_{1,1},l_{1,3},l_{1,8}$ gives $T_2,T_4,T_7$, respectively. Since $\alpha_{3,8}\alpha_{5,3}=\alpha_3\alpha_5$, we have $\alpha_{3,7}\cdots=\alpha_3\alpha_4^2$.
	
	At $\alpha_{3,2}\cdots=\alpha_3\alpha_5$, matching $l_{3,2}$ with $l_{4,5}$ determines $T_5$. At the other end, $\alpha_{4,2}\alpha_{4,5}\cdots=\alpha_3\alpha_4^2$ forces the reversed match along $l_{3,5}$. Thus $\alpha_{3,5}\cdots=\alpha_3\alpha_4^2$. Reflection across $l_{1,5}$ gives $T_6$.
	
	Hence $\alpha_{3,6}\cdots=\alpha_3\alpha_5$. As at $\alpha_{3,2}$, matching $l_{3,6}$ with $l_{4,1'}$ determines $T'_1$. At $\alpha_{3,7}$ we have
	\[
	\alpha_{3,7}\cdots=\alpha_3\alpha_4^2
	=\thick^{\alpha_2}\alpha_{3,7}^{\alpha_4}
	\thick^{\alpha_3}\alpha_{4,5''}^{\alpha_5}
	\thick^{\alpha_3}\alpha_{4,2''}^{\alpha_5}\thick.
	\]
	Matching $l_{3,7}$ with $l_{3,5''}$ in reverse gives $T''_5$. Matching $l_{4,5''}$ with $l_{3,2''}$ gives $T''_2$, and reflection across $l_{1,2''}$ gives $T''_1$. The argument at $\alpha_{3,1}$ can now be repeated at $\alpha_{3,1'}$ and $\alpha_{3,1''}$ to complete both translates. The translations from $T_1$ to $T'_1$ and $T''_1$ are independent by Appendix~\ref{sec:mod-32}. Repetition in both directions gives the periodic tiling in Figure~\ref{fig:tilings} with $N=8$. Hence $\#\mathcal T(P)=1$.
	
	\subsection{Uniqueness in \texorpdfstring{$5_{3+2}^{8}$}{5(3+2), case 8}}\label{app:count-328}
	
	In Appendix~\ref{sec:mod-32}, $l_1=2$, $l_2=l_3=1$, $l_4=\cos\theta+3\sin\theta$ and $l_5=\cos\theta+\sin\theta$. Thus $1,l_4,l_5$ are generically independent over $\mathbb Q$. Since $\alpha_1=\alpha_4=\theta$, $\alpha_2=2\pi-2\theta$ and $\alpha_3=\alpha_5=\pi/2$, generically
	\[
	\mathrm{AVC}=\{\,(2{,}1{,}0{,}0{,}0),\,(1{,}1{,}0{,}1{,}0),\,(0{,}1{,}0{,}2{,}0),\,(0{,}0{,}4{,}0{,}0),\,(0{,}0{,}3{,}0{,}1),\,(0{,}0{,}2{,}0{,}2),\,(0{,}0{,}1{,}0{,}3),\,(0{,}0{,}0{,}0{,}4)\,\}.
	\]
	Only $\alpha_3,\alpha_5$ can occur at half vertices. Their incident sides end at full vertices, so consecutive right angles must match equal lengths. This excludes mixed pairs. At $\alpha_5^2$, independence would force the two equal outer sides to face two identical lengths meeting at the supposed half vertex. Hence every $\alpha_5$ occurs at $\alpha_5^4$, with reflections across $l_4$ and $l_5$.
	
	Thus $\alpha_1,\alpha_4$ occur only at $\alpha_1^2\alpha_2,\alpha_2\alpha_4^2$, respectively. At the former, the two copies of $l_1$ face $l_1$ and $l_2$ at $\alpha_2$, so one matches in reverse and the other is cut at its midpoint. At the latter, the two copies of $l_3$ likewise face $l_1$ and $l_2$. The one ending halfway along $l_1$ gives $\alpha_3^2$. Here $l_2$ matches $l_3$, since two $\alpha_2$ cannot meet and two $\alpha_4$ meet along $l_4$. Hence the tile supplying this outer $l_3$ has $\alpha_2$ at $\alpha_2\alpha_4^2$ and $l_1$ cut.
	
	Thus each pair across $l_4$ has at least one $l_1$ cut. If both were cut, reflecting across the two copies of $l_5$ at $\alpha_5^4$ would give a pair with neither cut. Hence exactly one is cut. Its $l_3$ and the other tile's $l_2$ end at half vertices. Thus every $\alpha_3$ occurs at $\alpha_3^2$, of frequency $\tfrac12$ by~\eqref{eq:vertex-balance}.
	
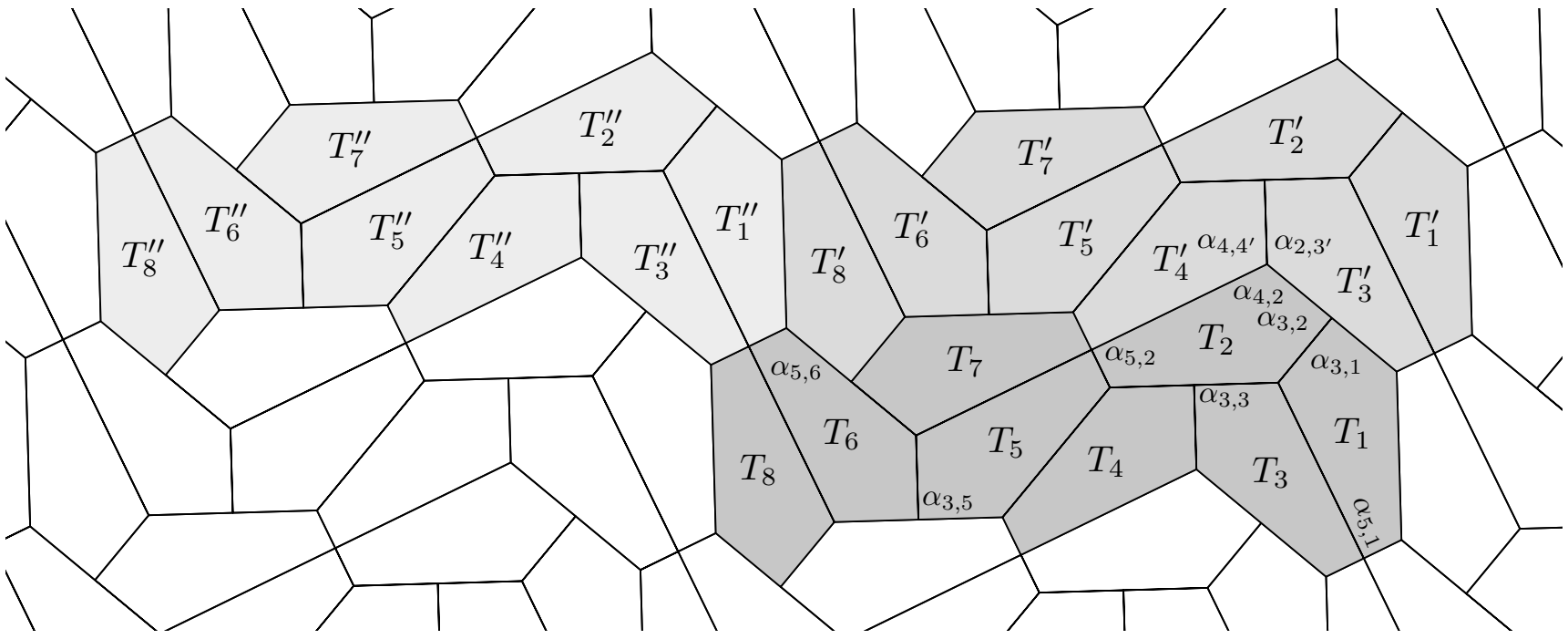
\begin{figure}[htbp]
		\centering
		\scalebox{0.89}{\begin{tikzpicture}[x=1pt,y=1pt,line width=.39pt,line join=round,line cap=round,every node/.style={inner sep=0pt,outer sep=0pt}]
				\clip (0,0) rectangle (361.35,144.00);
				\draw (148.46,-25.12)--(147.36,13.93)--(132.31,26.38)--(119.86,11.34)--(139.72,-29.39)--cycle
				(80.81,10.23)--(119.86,11.34)--(132.31,26.38)--(117.27,38.84)--(76.54,18.98)--cycle
				(130.97,-33.65)--(100.88,-8.74)--(100.33,10.78)--(119.86,11.34)--(139.72,-29.39)--cycle
				(55.89,-19.86)--(80.81,10.23)--(100.33,10.78)--(100.88,-8.74)--(60.16,-28.60)--cycle
				(80.81,10.23)--(55.89,-19.86)--(36.37,-20.41)--(35.81,-0.89)--(76.54,18.98)--cycle;
				\draw (5.72,24.03)--(35.81,-0.89)--(36.37,-20.41)--(16.84,-20.97)--(-3.02,19.76)--cycle
				(72.28,27.72)--(33.23,26.61)--(20.77,11.57)--(35.81,-0.89)--(76.54,18.98)--cycle
				(-11.77,15.50)--(-10.66,-23.55)--(4.39,-36.01)--(16.84,-20.97)--(-3.02,19.76)--cycle
				(5.72,24.03)--(4.62,63.08)--(-10.43,75.53)--(-22.88,60.49)--(-3.02,19.76)--cycle
				(307.59,-26.69)--(306.48,12.36)--(291.44,24.81)--(278.98,9.77)--(298.84,-30.96)--cycle;
				\draw (239.93,8.66)--(278.98,9.77)--(291.44,24.81)--(276.39,37.27)--(235.66,17.41)--cycle
				(290.10,-35.22)--(260.01,-10.31)--(259.45,9.22)--(278.98,9.77)--(298.84,-30.96)--cycle
				(215.02,-21.43)--(239.93,8.66)--(259.45,9.22)--(260.01,-10.31)--(219.28,-30.17)--cycle
				(239.93,8.66)--(215.02,-21.43)--(195.49,-21.98)--(194.94,-2.46)--(235.66,17.41)--cycle
				(164.85,22.46)--(194.94,-2.46)--(195.49,-21.98)--(175.97,-22.54)--(156.10,18.19)--cycle;
				\draw (231.40,26.15)--(192.35,25.04)--(179.89,10.00)--(194.94,-2.46)--(235.66,17.41)--cycle
				(147.36,13.93)--(148.46,-25.12)--(163.51,-37.58)--(175.97,-22.54)--(156.10,18.19)--cycle
				(164.85,22.46)--(163.74,61.51)--(148.70,73.96)--(136.24,58.92)--(156.10,18.19)--cycle
				(97.19,57.81)--(136.24,58.92)--(148.70,73.96)--(133.65,86.42)--(92.92,66.56)--cycle
				(147.36,13.93)--(117.27,38.84)--(116.71,58.36)--(136.24,58.92)--(156.10,18.19)--cycle;
				\draw (72.28,27.72)--(97.19,57.81)--(116.71,58.36)--(117.27,38.84)--(76.54,18.98)--cycle
				(97.19,57.81)--(72.28,27.72)--(52.75,27.17)--(52.20,46.69)--(92.92,66.56)--cycle
				(22.11,71.61)--(52.20,46.69)--(52.75,27.17)--(33.23,26.61)--(13.36,67.34)--cycle
				(88.66,75.30)--(49.61,74.19)--(37.15,59.15)--(52.20,46.69)--(92.92,66.56)--cycle
				(4.62,63.08)--(5.72,24.03)--(20.77,11.57)--(33.23,26.61)--(13.36,67.34)--cycle;
				\draw (22.11,71.61)--(21.00,110.66)--(5.96,123.11)--(-6.50,108.07)--(13.36,67.34)--cycle
				(-45.55,106.96)--(-6.50,108.07)--(5.96,123.11)--(-9.09,135.57)--(-49.82,115.71)--cycle
				(4.62,63.08)--(-25.47,87.99)--(-26.03,107.51)--(-6.50,108.07)--(13.36,67.34)--cycle
				(323.97,20.89)--(354.06,-4.03)--(354.61,-23.55)--(335.09,-24.10)--(315.23,16.62)--cycle
				(390.52,24.58)--(351.47,23.48)--(339.02,8.43)--(354.06,-4.03)--(394.79,15.84)--cycle;
				\draw (306.48,12.36)--(307.59,-26.69)--(322.63,-39.15)--(335.09,-24.10)--(315.23,16.62)--cycle
				(38.49,119.19)--(37.38,158.24)--(22.34,170.69)--(9.88,155.65)--(29.75,114.92)--cycle
				(21.00,110.66)--(-9.09,135.57)--(-9.64,155.09)--(9.88,155.65)--(29.75,114.92)--cycle
				(340.35,68.47)--(370.44,43.55)--(371.00,24.03)--(351.47,23.48)--(331.61,64.20)--cycle
				(406.90,72.16)--(367.86,71.06)--(355.40,56.01)--(370.44,43.55)--(411.17,63.42)--cycle;
				\draw (322.86,59.94)--(323.97,20.89)--(339.02,8.43)--(351.47,23.48)--(331.61,64.20)--cycle
				(197.61,117.62)--(196.51,156.67)--(181.46,169.12)--(169.00,154.08)--(188.87,113.35)--cycle
				(180.12,109.09)--(150.03,134.00)--(149.48,153.52)--(169.00,154.08)--(188.87,113.35)--cycle
				(105.04,122.88)--(129.96,152.97)--(149.48,153.52)--(150.03,134.00)--(109.31,114.14)--cycle
				(129.96,152.97)--(105.04,122.88)--(85.52,122.33)--(84.96,141.85)--(125.69,161.72)--cycle;
				\draw (54.87,166.77)--(84.96,141.85)--(85.52,122.33)--(65.99,121.77)--(46.13,162.50)--cycle
				(121.42,170.46)--(82.38,169.35)--(69.92,154.31)--(84.96,141.85)--(125.69,161.72)--cycle
				(37.38,158.24)--(38.49,119.19)--(53.54,106.73)--(65.99,121.77)--(46.13,162.50)--cycle
				(356.74,116.05)--(386.83,91.13)--(387.38,71.61)--(367.86,71.06)--(347.99,111.78)--cycle
				(339.25,107.52)--(340.35,68.47)--(355.40,56.01)--(367.86,71.06)--(347.99,111.78)--cycle;
				\draw (356.74,116.05)--(355.63,155.10)--(340.58,167.55)--(328.13,152.51)--(347.99,111.78)--cycle
				(339.25,107.52)--(309.16,132.43)--(308.60,151.96)--(328.13,152.51)--(347.99,111.78)--cycle
				(264.16,121.31)--(289.08,151.40)--(308.60,151.96)--(309.16,132.43)--(268.43,112.57)--cycle
				(289.08,151.40)--(264.16,121.31)--(244.64,120.76)--(244.09,140.28)--(284.81,160.15)--cycle
				(214.00,165.20)--(244.09,140.28)--(244.64,120.76)--(225.12,120.20)--(205.25,160.93)--cycle;
				\draw (280.55,168.89)--(241.50,167.78)--(229.04,152.74)--(244.09,140.28)--(284.81,160.15)--cycle
				(196.51,156.67)--(197.61,117.62)--(212.66,105.16)--(225.12,120.20)--(205.25,160.93)--cycle
				(355.63,155.10)--(356.74,116.05)--(371.78,103.59)--(384.24,118.64)--(364.37,159.36)--cycle;
				\begin{scope}[shift={(0.00,0.00)}]
					\filldraw[fill=black!22] (323.97,20.89)--(322.86,59.94)--(307.82,72.39)--(295.36,57.35)--(315.23,16.62)--cycle
					(256.31,56.24)--(295.36,57.35)--(307.82,72.39)--(292.77,84.85)--(252.05,64.99)--cycle
					(306.48,12.36)--(276.39,37.27)--(275.84,56.80)--(295.36,57.35)--(315.23,16.62)--cycle
					(231.40,26.15)--(256.31,56.24)--(275.84,56.80)--(276.39,37.27)--(235.66,17.41)--cycle
					(256.31,56.24)--(231.40,26.15)--(211.87,25.60)--(211.32,45.12)--(252.05,64.99)--cycle
					(181.23,70.04)--(211.32,45.12)--(211.87,25.60)--(192.35,25.04)--(172.49,65.77)--cycle
					(247.78,73.73)--(208.73,72.62)--(196.28,57.58)--(211.32,45.12)--(252.05,64.99)--cycle
					(163.74,61.51)--(164.85,22.46)--(179.89,10.00)--(192.35,25.04)--(172.49,65.77)--cycle;
				\end{scope}
				\begin{scope}[shift={(16.38,47.58)}]
					\filldraw[fill=black!14] (323.97,20.89)--(322.86,59.94)--(307.82,72.39)--(295.36,57.35)--(315.23,16.62)--cycle
					(256.31,56.24)--(295.36,57.35)--(307.82,72.39)--(292.77,84.85)--(252.05,64.99)--cycle
					(306.48,12.36)--(276.39,37.27)--(275.84,56.80)--(295.36,57.35)--(315.23,16.62)--cycle
					(231.40,26.15)--(256.31,56.24)--(275.84,56.80)--(276.39,37.27)--(235.66,17.41)--cycle
					(256.31,56.24)--(231.40,26.15)--(211.87,25.60)--(211.32,45.12)--(252.05,64.99)--cycle
					(181.23,70.04)--(211.32,45.12)--(211.87,25.60)--(192.35,25.04)--(172.49,65.77)--cycle
					(247.78,73.73)--(208.73,72.62)--(196.28,57.58)--(211.32,45.12)--(252.05,64.99)--cycle
					(163.74,61.51)--(164.85,22.46)--(179.89,10.00)--(192.35,25.04)--(172.49,65.77)--cycle;
				\end{scope}
				\begin{scope}[shift={(-142.74,49.15)}]
					\filldraw[fill=black!7] (323.97,20.89)--(322.86,59.94)--(307.82,72.39)--(295.36,57.35)--(315.23,16.62)--cycle
					(256.31,56.24)--(295.36,57.35)--(307.82,72.39)--(292.77,84.85)--(252.05,64.99)--cycle
					(306.48,12.36)--(276.39,37.27)--(275.84,56.80)--(295.36,57.35)--(315.23,16.62)--cycle
					(231.40,26.15)--(256.31,56.24)--(275.84,56.80)--(276.39,37.27)--(235.66,17.41)--cycle
					(256.31,56.24)--(231.40,26.15)--(211.87,25.60)--(211.32,45.12)--(252.05,64.99)--cycle
					(181.23,70.04)--(211.32,45.12)--(211.87,25.60)--(192.35,25.04)--(172.49,65.77)--cycle
					(247.78,73.73)--(208.73,72.62)--(196.28,57.58)--(211.32,45.12)--(252.05,64.99)--cycle
					(163.74,61.51)--(164.85,22.46)--(179.89,10.00)--(192.35,25.04)--(172.49,65.77)--cycle;
				\end{scope}
				\node at (312.66,45.66) {\scalebox{0.848}{$T_{1}$}};
				\node at (308.96,61.11) {\scalebox{0.708}{$\alpha_{3,1}$}};
				\node[rotate=-66] at (315.51,24.58) {\scalebox{0.708}{$\alpha_{5,1}$}};
				\node at (281.09,67.36) {\scalebox{0.848}{$T_{2}$}};
				\node at (296.54,71.07) {\scalebox{0.708}{$\alpha_{3,2}$}};
				\node at (290.98,77.25) {\scalebox{0.708}{$\alpha_{4,2}$}};
				\node at (261.21,63.11) {\scalebox{0.708}{$\alpha_{5,2}$}};
				\node at (293.76,36.46) {\scalebox{0.848}{$T_{3}$}};
				\node at (283.08,53.48) {\scalebox{0.708}{$\alpha_{3,3}$}};
				\node at (255.50,39.04) {\scalebox{0.848}{$T_{4}$}};
				\node at (232.33,43.52) {\scalebox{0.848}{$T_{5}$}};
				\node at (218.87,29.48) {\scalebox{0.708}{$\alpha_{3,5}$}};
				\node at (194.12,45.43) {\scalebox{0.848}{$T_{6}$}};
				\node at (183.61,59.65) {\scalebox{0.708}{$\alpha_{5,6}$}};
				\node at (222.85,62.42) {\scalebox{0.848}{$T_{7}$}};
				\node at (174.86,37.19) {\scalebox{0.848}{$T_{8}$}};
				\node at (329.04,93.24) {\scalebox{0.848}{$T'_{1}$}};
				\node at (297.47,114.94) {\scalebox{0.848}{$T'_{2}$}};
				\node at (313.23,80.33) {\scalebox{0.848}{$T'_{3}$}};
				\node at (301.49,88.98) {\scalebox{0.708}{$\alpha_{2,3'}$}};
				\node at (270.65,85.38) {\scalebox{0.848}{$T'_{4}$}};
				\node at (283.62,89.09) {\scalebox{0.708}{$\alpha_{4,4'}$}};
				\node at (248.71,91.10) {\scalebox{0.848}{$T'_{5}$}};
				\node at (210.50,93.01) {\scalebox{0.848}{$T'_{6}$}};
				\node at (239.23,110.00) {\scalebox{0.848}{$T'_{7}$}};
				\node at (191.24,84.77) {\scalebox{0.848}{$T'_{8}$}};
				\node at (169.92,94.81) {\scalebox{0.848}{$T''_{1}$}};
				\node at (138.35,116.51) {\scalebox{0.848}{$T''_{2}$}};
				\node at (151.02,85.61) {\scalebox{0.848}{$T''_{3}$}};
				\node at (112.76,88.19) {\scalebox{0.848}{$T''_{4}$}};
				\node at (89.59,92.67) {\scalebox{0.848}{$T''_{5}$}};
				\node at (51.38,94.58) {\scalebox{0.848}{$T''_{6}$}};
				\node at (80.11,111.57) {\scalebox{0.848}{$T''_{7}$}};
				\node at (32.12,86.34) {\scalebox{0.848}{$T''_{8}$}};
		\end{tikzpicture}}
		\caption{A period of $8$ tiles and its two translates in $5_{3+2}^{8}$.}
		\label{fig:unique-328}
	\end{figure}

	In Figure~\ref{fig:unique-328}, take $T_1$ with $l_{1,1}$ uncut and start at the half vertex $\alpha_{3,1}$. Then
	\[
	\alpha_{3,1}\cdots=\alpha_3^2 = \thick^{\alpha_2}\alpha_{3,1}^{\alpha_4} \thick^{\alpha_2}\alpha_{3,2}^{\alpha_4}\thick.
	\]
	Matching $l_{3,1}$ with $l_{2,2}$ gives $T_2$. At $\alpha_{5,1}$ and $\alpha_{5,2}$ we have $\alpha_5^4$. Matching $l_{4,1},l_{5,2}$ with $l_{4,3},l_{5,5}$ gives $T_3,T_5$. Here $l_{1,3}$ is cut and $l_{1,5}$ is uncut. The AAD for $\alpha_3^2$ at $\alpha_{3,3}$ and $\alpha_{3,5}$ therefore gives $T_4$ along $l_{2,3}$ and $T_6$ along $l_{3,5}$. Matching $l_{4,5},l_{4,6}$ with $l_{4,7},l_{4,8}$ gives $T_7,T_8$. Now
	\[
	\alpha_{4,2}\cdots=\alpha_2\alpha_4^2 =\thick^{\alpha_3}\alpha_{4,2}^{\alpha_5} \thick^{\alpha_5}\alpha_{4,4'}^{\alpha_3} \thick^{\alpha_3}\alpha_{2,3'}^{\alpha_1}\thick.
	\]
	This gives $T'_4,T'_3$, and matching $l_{4,3'}$ with $l_{4,1'}$ gives $T'_1$. At $\alpha_{5,6}$ we have $\alpha_5^4$, so $l_{5,6}$ matches $l_{5,1''}$, giving $T''_1$. The initial AAD now applies to $T'_1$ and $T''_1$. The translations from $T_4$ to $T'_4$ and from $T_1$ to $T''_1$ are independent by Appendix~\ref{sec:mod-32}. Repetition in both directions gives the periodic tiling in Figure~\ref{fig:tilings} with $N=8$. Hence $\#\mathcal T(P)=1$.
	
	\subsection{Uniqueness in \texorpdfstring{$5_{3+2}^{9}$}{5(3+2), case 9}}\label{app:count-329}
	
	In Appendix~\ref{sec:mod-32}, $(l_1,\ldots,l_5)=(l_1,1,t,t,1-2t)$ and $\pi/8<\alpha_2<\pi/4$. Since $t<1/5$, $l_1=(1-t)(\cos\alpha_2+\sin\alpha_2)>1$. As $t\to0$, $l_1\to\sqrt2$, so $1,t,l_1$ are generically independent over $\mathbb Q$. The angles vary along the line in Table~\ref{tab:systems}, giving generically
	\[
	\begin{aligned}
		\mathrm{AVC}=\{\,&(0,0,1,0,1),\ (0,2,1,0,0),\ (0,0,0,4,0),\ (2,0,0,2,1),\ (1,1,0,3,0),\ (4,0,0,0,2),\\
		&(3,1,0,1,1),\ (2,2,0,2,0),\ (4,2,0,0,1),\ (3,3,0,1,0),\ (4,4,0,0,0)\,\}.
	\end{aligned}
	\]
	The candidate half vertices are $\alpha_4^2$, $\alpha_1^2\alpha_5$, $\alpha_1\alpha_2\alpha_4$ and $\alpha_1^2\alpha_2^2$.
	
	At $\alpha_4$, an internal $l_3$ ends at the reflex corner $\alpha_3$, so independence forces $l_3$ or $l_4$ opposite it. Since $\alpha_3$ cannot meet $\alpha_3$ or $\alpha_4$, only $l_4$ of another $\alpha_4$ is possible. At a full vertex this uses all rays of the $\alpha_4$ corners, leaving only $\alpha_4^4$. At $\alpha_4^2$, two outer copies of $l_3$ would require two opposite sides of length $t$ with a joint at the half vertex. Thus $l_3$ and $l_4$ match.
	
	In any straight chain with all joints at half vertices, two copies of $l_4$ cannot be consecutive. Their joint could have neither two $\alpha_5$ nor $\alpha_4$ and $\alpha_5$, and at $\alpha_4^2$, one outer side is $l_3$.
	
	At $\alpha_2$, an internal $l_2$ ends at $\alpha_3$. The opposite chain of length $1$ is another $l_2$ or one $l_5$ and two sides of length $t$. A single $l_2$ must start at $\alpha_3$ to avoid coincident reflex ends. $l_3$ likewise must start at $\alpha_3$, since its reflex end cannot be a joint or the far end. With no $l_3$ in the three-side chain the only possible order is $l_4,l_5,l_4$. Both joints require $\alpha_5$ from $l_4$, since an outer $l_4$ at $\alpha_4$ requires $l_3$ continuing the chain. Thus both ends of $l_5$ would be $\alpha_1$, impossible. Hence each internal $l_2$ at $\alpha_2$ meets $\alpha_3$ along $l_2$ or $l_3$.
	
	At $\alpha_1\alpha_2\alpha_4$, the outer sides are therefore $l_2$ and $l_3$, both with reflex ends. The opposite chain of length $1+t$ cannot contain $l_2$ or $l_3$, whose reflex end would lie inside a side or against another reflex corner. This leaves $l_5$ and three copies of $l_4$, forcing consecutive copies of $l_4$. Similarly at $\alpha_1^2\alpha_2^2$, both copies of $l_2$ would be outer, requiring two copies of $l_5$ and four of $l_4$. Thus every $\alpha_2$ belongs to $\alpha_2^2\alpha_3$, of frequency $\tfrac12$ by~\eqref{eq:vertex-balance}. Each $\alpha_2$ meets $\alpha_3$ along $l_2$, so the two copies of $l_1$ match by reflection.
	
	On an internal ray, $l_4$ of $\alpha_5$ cannot meet $l_5$. It would continue through $\alpha_4^2$ along $l_3$ to a reflex corner still inside $l_5$, since $2t<l_5$. At $\alpha_1^4\alpha_5^2$, all four copies of $l_1$ already match in pairs, so the two copies of $l_4$ would have to match each other. This would give two $\alpha_4$ meeting along $l_4$, contrary to the AAD at $\alpha_4$. Thus the two $\alpha_1$ of each mirror pair occur at $\alpha_1^2\alpha_5$, where $l_4$ is outer and the internal copies of $l_5$ match in reverse.
	
	At $\alpha_2^2\alpha_3$, exactly one tile of the mirror pair matches its $l_2$ with $l_2$ at $\alpha_3$. The far end of this match is again $\alpha_2^2\alpha_3$. Conversely, a tile supplying $\alpha_3$ at such a vertex must have this reversed match on its $l_2$. Thus exactly one member of each mirror pair supplies $\alpha_3$ at $\alpha_2^2\alpha_3$.
	
	On this tile, $l_3$ lies along $l_2$, so its $\alpha_4$ occurs at $\alpha_4^2$ since $l_3<l_2$. Its $l_4$ therefore matches $l_3$, giving $\alpha_3$ at its $\alpha_5$. Hence the reversed match along $l_5$ at $\alpha_1^2\alpha_5$ involves the other member of the pair, whose $\alpha_5$ thus meets $\alpha_1$. Its $\alpha_4$ cannot occur at $\alpha_4^4$, since then its $l_4$ would also match $l_3$. This excludes $\alpha_4^4$.
	
\begin{figure}[htbp]
		\centering
		\scalebox{1.065}{\begin{tikzpicture}[x=1pt,y=1pt,line width=.39pt,line join=round,line cap=round,every node/.style={inner sep=0pt,outer sep=0pt}]
				\clip (36,6.2) rectangle (274,137.8);
				\draw (49.61,154.99)--(-1.27,156.76)--(35.44,134.71)--(30.65,132.27)--(33.09,127.49)--cycle
				(-15.44,136.49)--(35.44,134.71)--(-1.27,156.76)--(3.52,159.20)--(1.08,163.98)--cycle
				(-15.44,136.49)--(35.44,134.71)--(-2.72,115.27)--(1.89,112.50)--(-0.88,107.90)--cycle
				(53.37,113.31)--(55.15,164.19)--(74.59,126.04)--(77.35,130.64)--(81.95,127.87)--cycle
				(53.37,113.31)--(55.15,164.19)--(33.09,127.49)--(30.65,132.27)--(25.87,129.83)--cycle;
				\draw (2.87,66.22)--(4.65,117.11)--(24.09,78.95)--(26.86,83.55)--(31.46,80.79)--cycle
				(2.87,66.22)--(4.65,117.11)--(-17.40,80.40)--(-19.84,85.18)--(-24.62,82.75)--cycle
				(145.18,153.74)--(94.29,155.52)--(131.00,133.47)--(126.21,131.03)--(128.65,126.24)--cycle
				(80.12,135.24)--(131.00,133.47)--(94.29,155.52)--(99.08,157.96)--(96.64,162.74)--cycle
				(80.12,135.24)--(131.00,133.47)--(92.84,114.03)--(97.45,111.26)--(94.68,106.66)--cycle;
				\draw (148.93,112.07)--(150.71,162.95)--(170.15,124.79)--(172.91,129.40)--(177.51,126.63)--cycle
				(148.93,112.07)--(150.71,162.95)--(128.65,126.24)--(126.21,131.03)--(121.43,128.59)--cycle
				(76.36,176.92)--(74.59,126.04)--(55.15,164.19)--(52.38,159.59)--(47.78,162.35)--cycle
				(76.36,176.92)--(74.59,126.04)--(96.64,162.74)--(99.08,157.96)--(103.86,160.40)--cycle
				(94.68,106.66)--(43.80,108.43)--(80.50,86.38)--(75.72,83.94)--(78.16,79.16)--cycle;
				\draw (94.68,106.66)--(43.80,108.43)--(81.95,127.87)--(77.35,130.64)--(80.12,135.24)--cycle
				(29.62,88.16)--(80.50,86.38)--(43.80,108.43)--(48.58,110.87)--(46.15,115.66)--cycle
				(29.62,88.16)--(80.50,86.38)--(42.35,66.94)--(46.95,64.17)--(44.19,59.57)--cycle
				(98.44,64.98)--(100.21,115.86)--(119.65,77.71)--(122.42,82.31)--(127.02,79.55)--cycle
				(98.44,64.98)--(100.21,115.86)--(78.16,79.16)--(75.72,83.94)--(70.94,81.50)--cycle;
				\draw (25.87,129.83)--(24.09,78.95)--(4.65,117.11)--(1.89,112.50)--(-2.72,115.27)--cycle
				(25.87,129.83)--(24.09,78.95)--(46.15,115.66)--(48.58,110.87)--(53.37,113.31)--cycle
				(44.19,59.57)--(-6.69,61.35)--(30.01,39.29)--(25.23,36.86)--(27.66,32.07)--cycle
				(44.19,59.57)--(-6.69,61.35)--(31.46,80.79)--(26.86,83.55)--(29.62,88.16)--cycle
				(-20.87,41.07)--(30.01,39.29)--(-6.69,61.35)--(-1.91,63.79)--(-4.35,68.57)--cycle;
				\draw (-20.87,41.07)--(30.01,39.29)--(-8.14,19.85)--(-3.54,17.09)--(-6.31,12.49)--cycle
				(47.94,17.89)--(49.72,68.78)--(69.16,30.62)--(71.92,35.23)--(76.53,32.46)--cycle
				(47.94,17.89)--(49.72,68.78)--(27.66,32.07)--(25.23,36.86)--(20.44,34.42)--cycle
				(-24.62,82.75)--(-26.40,31.87)--(-4.35,68.57)--(-1.91,63.79)--(2.87,66.22)--cycle
				(-2.55,-29.19)--(-0.77,21.69)--(18.67,-16.46)--(21.43,-11.86)--(26.03,-14.63)--cycle;
				\draw (240.74,152.50)--(189.85,154.28)--(226.56,132.22)--(221.77,129.79)--(224.21,125.00)--cycle
				(175.68,134.00)--(226.56,132.22)--(189.85,154.28)--(194.64,156.72)--(192.20,161.50)--cycle
				(175.68,134.00)--(226.56,132.22)--(188.41,112.78)--(193.01,110.02)--(190.24,105.41)--cycle
				(244.49,110.82)--(246.27,161.71)--(265.71,123.55)--(268.47,128.15)--(273.08,125.39)--cycle
				(244.49,110.82)--(246.27,161.71)--(224.21,125.00)--(221.77,129.79)--(216.99,127.35)--cycle;
				\draw (171.92,175.68)--(170.15,124.79)--(150.71,162.95)--(147.94,158.35)--(143.34,161.11)--cycle
				(171.92,175.68)--(170.15,124.79)--(192.20,161.50)--(194.64,156.72)--(199.42,159.15)--cycle
				(89.26,11.24)--(38.37,13.02)--(75.08,-9.03)--(70.29,-11.47)--(72.73,-16.26)--cycle
				(89.26,11.24)--(38.37,13.02)--(76.53,32.46)--(71.92,35.23)--(74.69,39.83)--cycle
				(24.20,-7.26)--(75.08,-9.03)--(38.37,13.02)--(43.16,15.46)--(40.72,20.24)--cycle;
				\draw (93.01,-30.43)--(94.79,20.45)--(114.23,-17.71)--(116.99,-13.10)--(121.59,-15.87)--cycle
				(93.01,-30.43)--(94.79,20.45)--(72.73,-16.26)--(70.29,-11.47)--(65.51,-13.91)--cycle
				(20.44,34.42)--(18.67,-16.46)--(-0.77,21.69)--(-3.54,17.09)--(-8.14,19.85)--cycle
				(20.44,34.42)--(18.67,-16.46)--(40.72,20.24)--(43.16,15.46)--(47.94,17.89)--cycle
				(336.30,151.26)--(285.42,153.03)--(322.12,130.98)--(317.34,128.54)--(319.77,123.76)--cycle;
				\draw (271.24,132.76)--(322.12,130.98)--(285.42,153.03)--(290.20,155.47)--(287.76,160.26)--cycle
				(271.24,132.76)--(322.12,130.98)--(283.97,111.54)--(288.57,108.77)--(285.80,104.17)--cycle
				(267.48,174.43)--(265.71,123.55)--(246.27,161.71)--(243.50,157.10)--(238.90,159.87)--cycle
				(267.48,174.43)--(265.71,123.55)--(287.76,160.26)--(290.20,155.47)--(294.98,157.91)--cycle
				(285.80,104.17)--(234.92,105.95)--(271.63,83.89)--(266.84,81.46)--(269.28,76.67)--cycle;
				\draw (285.80,104.17)--(234.92,105.95)--(273.08,125.39)--(268.47,128.15)--(271.24,132.76)--cycle
				(220.74,85.67)--(271.63,83.89)--(234.92,105.95)--(239.71,108.39)--(237.27,113.17)--cycle
				(220.74,85.67)--(271.63,83.89)--(233.47,64.45)--(238.08,61.69)--(235.31,57.09)--cycle
				(289.56,62.50)--(291.33,113.38)--(310.77,75.22)--(313.54,79.83)--(318.14,77.06)--cycle
				(289.56,62.50)--(291.33,113.38)--(269.28,76.67)--(266.84,81.46)--(262.06,79.02)--cycle;
				\draw (216.99,127.35)--(215.21,76.47)--(195.77,114.62)--(193.01,110.02)--(188.41,112.78)--cycle
				(216.99,127.35)--(215.21,76.47)--(237.27,113.17)--(239.71,108.39)--(244.49,110.82)--cycle
				(184.82,10.00)--(133.93,11.78)--(170.64,-10.28)--(165.85,-12.72)--(168.29,-17.50)--cycle
				(184.82,10.00)--(133.93,11.78)--(172.09,31.22)--(167.49,33.98)--(170.25,38.59)--cycle
				(119.76,-8.50)--(170.64,-10.28)--(133.93,11.78)--(138.72,14.21)--(136.28,19.00)--cycle;
				\draw (188.57,-31.68)--(190.35,19.21)--(209.79,-18.95)--(212.55,-14.35)--(217.16,-17.11)--cycle
				(188.57,-31.68)--(190.35,19.21)--(168.29,-17.50)--(165.85,-12.72)--(161.07,-15.15)--cycle
				(116.00,33.18)--(114.23,-17.71)--(94.79,20.45)--(92.02,15.85)--(87.42,18.61)--cycle
				(116.00,33.18)--(114.23,-17.71)--(136.28,19.00)--(138.72,14.21)--(143.50,16.65)--cycle
				(312.55,126.11)--(310.77,75.22)--(291.33,113.38)--(288.57,108.77)--(283.97,111.54)--cycle;
				\draw (330.87,55.84)--(279.99,57.62)--(316.69,35.57)--(311.91,33.13)--(314.35,28.34)--cycle
				(330.87,55.84)--(279.99,57.62)--(318.14,77.06)--(313.54,79.83)--(316.31,84.43)--cycle
				(265.81,37.34)--(316.69,35.57)--(279.99,57.62)--(284.77,60.06)--(282.34,64.84)--cycle
				(265.81,37.34)--(316.69,35.57)--(278.54,16.13)--(283.14,13.36)--(280.38,8.76)--cycle
				(334.62,14.17)--(336.40,65.05)--(314.35,28.34)--(311.91,33.13)--(307.13,30.69)--cycle;
				\draw (262.06,79.02)--(260.28,28.14)--(240.84,66.29)--(238.08,61.69)--(233.47,64.45)--cycle
				(262.06,79.02)--(260.28,28.14)--(282.34,64.84)--(284.77,60.06)--(289.56,62.50)--cycle
				(280.38,8.76)--(229.50,10.53)--(266.20,-11.52)--(261.42,-13.96)--(263.85,-18.74)--cycle
				(280.38,8.76)--(229.50,10.53)--(267.65,29.97)--(263.05,32.74)--(265.81,37.34)--cycle
				(215.32,-9.74)--(266.20,-11.52)--(229.50,10.53)--(234.28,12.97)--(231.84,17.76)--cycle;
				\draw (284.13,-32.92)--(285.91,17.96)--(305.35,-20.19)--(308.11,-15.59)--(312.72,-18.35)--cycle
				(284.13,-32.92)--(285.91,17.96)--(263.85,-18.74)--(261.42,-13.96)--(256.63,-16.40)--cycle
				(211.56,31.93)--(209.79,-18.95)--(190.35,19.21)--(187.58,14.60)--(182.98,17.37)--cycle
				(211.56,31.93)--(209.79,-18.95)--(231.84,17.76)--(234.28,12.97)--(239.06,15.41)--cycle
				(307.13,30.69)--(305.35,-20.19)--(285.91,17.96)--(283.14,13.36)--(278.54,16.13)--cycle;
				\draw (307.13,30.69)--(305.35,-20.19)--(327.40,16.51)--(329.84,11.73)--(334.62,14.17)--cycle;
				\begin{scope}[shift={(0.00,0.00)}]
					\filldraw[fill=black!22] (190.24,105.41)--(139.36,107.19)--(176.07,85.14)--(171.28,82.70)--(173.72,77.92)--cycle
					(190.24,105.41)--(139.36,107.19)--(177.51,126.63)--(172.91,129.40)--(175.68,134.00)--cycle
					(125.18,86.91)--(176.07,85.14)--(139.36,107.19)--(144.15,109.63)--(141.71,114.41)--cycle
					(125.18,86.91)--(176.07,85.14)--(137.91,65.70)--(142.51,62.93)--(139.75,58.33)--cycle
					(194.00,63.74)--(195.77,114.62)--(215.21,76.47)--(217.98,81.07)--(222.58,78.30)--cycle
					(194.00,63.74)--(195.77,114.62)--(173.72,77.92)--(171.28,82.70)--(166.50,80.26)--cycle
					(121.43,128.59)--(119.65,77.71)--(100.21,115.86)--(97.45,111.26)--(92.84,114.03)--cycle
					(121.43,128.59)--(119.65,77.71)--(141.71,114.41)--(144.15,109.63)--(148.93,112.07)--cycle;
				\end{scope}
				\begin{scope}[shift={(45.07,-48.33)}]
					\filldraw[fill=black!14] (190.24,105.41)--(139.36,107.19)--(176.07,85.14)--(171.28,82.70)--(173.72,77.92)--cycle
					(190.24,105.41)--(139.36,107.19)--(177.51,126.63)--(172.91,129.40)--(175.68,134.00)--cycle
					(125.18,86.91)--(176.07,85.14)--(139.36,107.19)--(144.15,109.63)--(141.71,114.41)--cycle
					(125.18,86.91)--(176.07,85.14)--(137.91,65.70)--(142.51,62.93)--(139.75,58.33)--cycle
					(194.00,63.74)--(195.77,114.62)--(215.21,76.47)--(217.98,81.07)--(222.58,78.30)--cycle
					(194.00,63.74)--(195.77,114.62)--(173.72,77.92)--(171.28,82.70)--(166.50,80.26)--cycle
					(121.43,128.59)--(119.65,77.71)--(100.21,115.86)--(97.45,111.26)--(92.84,114.03)--cycle
					(121.43,128.59)--(119.65,77.71)--(141.71,114.41)--(144.15,109.63)--(148.93,112.07)--cycle;
				\end{scope}
				\begin{scope}[shift={(-50.49,-47.09)}]
					\filldraw[fill=black!7] (190.24,105.41)--(139.36,107.19)--(176.07,85.14)--(171.28,82.70)--(173.72,77.92)--cycle
					(190.24,105.41)--(139.36,107.19)--(177.51,126.63)--(172.91,129.40)--(175.68,134.00)--cycle
					(125.18,86.91)--(176.07,85.14)--(139.36,107.19)--(144.15,109.63)--(141.71,114.41)--cycle
					(125.18,86.91)--(176.07,85.14)--(137.91,65.70)--(142.51,62.93)--(139.75,58.33)--cycle
					(194.00,63.74)--(195.77,114.62)--(215.21,76.47)--(217.98,81.07)--(222.58,78.30)--cycle
					(194.00,63.74)--(195.77,114.62)--(173.72,77.92)--(171.28,82.70)--(166.50,80.26)--cycle
					(121.43,128.59)--(119.65,77.71)--(100.21,115.86)--(97.45,111.26)--(92.84,114.03)--cycle
					(121.43,128.59)--(119.65,77.71)--(141.71,114.41)--(144.15,109.63)--(148.93,112.07)--cycle;
				\end{scope}
				\node at (168.22,98.89) {\scalebox{0.657}{$T_{1}$}};
				\node at (153.25,104.06) {\scalebox{0.526}{$\alpha_{2,1}$}};
				\node[rotate=-22] at (171.8,92.85) {\scalebox{0.49}[0.54]{$\alpha_{3,1}$}};
				\node[rotate=34] at (174.195,82.21) {\scalebox{0.233}[0.331]{$\alpha_{4,1}$}};
				\node[rotate=60] at (177.79,89.12) {\scalebox{0.436}[0.495]{$\alpha_{5,1}$}};
				\node at (173.13,114.67) {\scalebox{0.657}{$T_{2}$}};
				\node at (175.85,120.11) {\scalebox{0.526}{$\alpha_{3,2}$}};
				\node at (144.79,94.40) {\scalebox{0.657}{$T_{3}$}};
				\node at (161.67,88.41) {\scalebox{0.526}{$\alpha_{2,3}$}};
				\node at (140.43,100.12) {\scalebox{0.526}{$\alpha_{3,3}$}};
				\node at (133.36,89.51) {\scalebox{0.526}{$\alpha_{1,3}$}};
				\node[rotate=34] at (141.235,110.12) {\scalebox{0.233}[0.331]{$\alpha_{4,3}$}};
				\node at (140.43,77.12) {\scalebox{0.657}{$T_{4}$}};
				\node at (161.94,82.84) {\scalebox{0.526}{$\alpha_{2,4}$}};
				\node at (133.18,83.75) {\scalebox{0.526}{$\alpha_{1,4}$}};
				\node at (203.80,78.99) {\scalebox{0.657}{$T_{5}$}};
				\node[rotate=30] at (210.25,74.93) {\scalebox{0.526}{$\alpha_{3,5}$}};
				\node at (187.19,85.80) {\scalebox{0.657}{$T_{6}$}};
				\node at (184.74,75.45) {\scalebox{0.526}{$\alpha_{3,6}$}};
				\node at (182.29,80.08) {\scalebox{0.526}{$\alpha_{4,6}$}};
				\node at (111.63,113.38) {\scalebox{0.657}{$T_{7}$}};
				\node at (127.08,106.53) {\scalebox{0.657}{$T_{8}$}};
				\node at (133.14,112.25) {\scalebox{0.526}{$\alpha_{4,8}$}};
				\node at (219.01,48.65) {\scalebox{0.657}{$T'_{1}$}};
				\node at (220.10,66.88) {\scalebox{0.657}{$T'_{2}$}};
				\node at (186.32,47.16) {\scalebox{0.657}{$T'_{3}$}};
				\node at (185.50,28.79) {\scalebox{0.657}{$T'_{4}$}};
				\node at (248.87,30.66) {\scalebox{0.657}{$T'_{5}$}};
				\node at (230.36,31.20) {\scalebox{0.657}{$T'_{6}$}};
				\node at (156.70,65.05) {\scalebox{0.657}{$T'_{7}$}};
				\node at (175.07,64.23) {\scalebox{0.657}{$T'_{8}$}};
				\node at (123.45,49.89) {\scalebox{0.657}{$T''_{1}$}};
				\node at (124.54,68.12) {\scalebox{0.657}{$T''_{2}$}};
				\node at (125.81,74.21) {\scalebox{0.379}[0.442]{$\alpha_{5,2''}$}};
				\node at (90.76,48.40) {\scalebox{0.657}{$T''_{3}$}};
				\node at (89.94,30.03) {\scalebox{0.657}{$T''_{4}$}};
				\node at (153.31,31.90) {\scalebox{0.657}{$T''_{5}$}};
				\node at (134.80,32.44) {\scalebox{0.657}{$T''_{6}$}};
				\node at (61.14,66.29) {\scalebox{0.657}{$T''_{7}$}};
				\node at (79.51,65.47) {\scalebox{0.657}{$T''_{8}$}};
		\end{tikzpicture}}
		\caption{A period of $8$ tiles and its two translates in $5_{3+2}^{9}$.}
		\label{fig:unique-329}
	\end{figure}
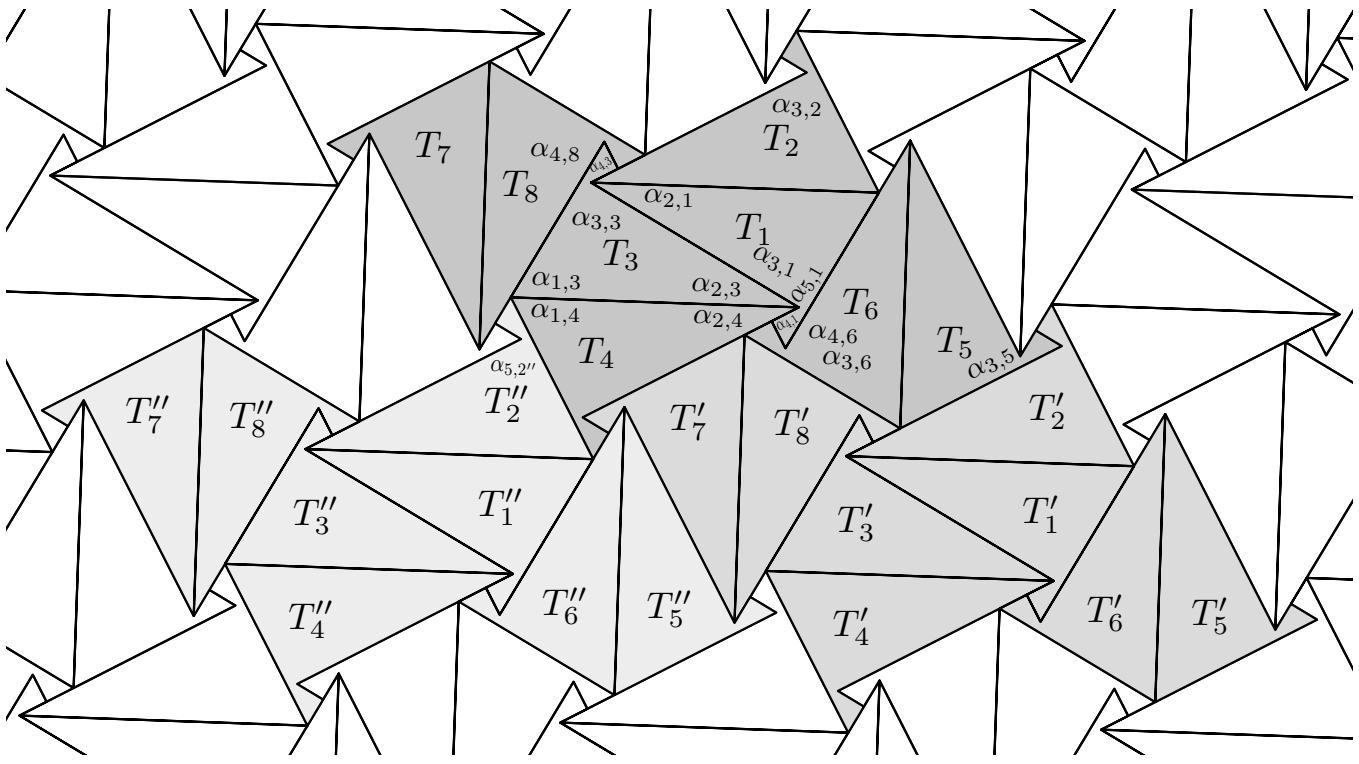

	In Figure~\ref{fig:unique-329}, take $T_1$ supplying $\alpha_3$ at $\alpha_2^2\alpha_3$. We have
	\[
	\alpha_{3,1}\alpha_{2,4}\alpha_{2,3} =\alpha_2^2\alpha_3 =\thick^{\alpha_2}\alpha_{3,1}^{\alpha_4} \thick^{\alpha_3}\alpha_{2,4}^{\alpha_1} \thick^{\alpha_1}\alpha_{2,3}^{\alpha_3}\thick.
	\]
	Matching $l_{2,1}$ with $l_{2,3}$ in reverse determines $T_3$, and matching $l_{1,3}$ gives $T_4$. At the other end, $\alpha_{2,1}\alpha_{3,3}\cdots=\alpha_2^2\alpha_3$ determines $T_2$ along $l_{1,1}$.
	
	Since $l_3<l_2$, $\alpha_{4,1}$ and $\alpha_{4,3}$ lie in the interiors of $l_{2,4}$ and $l_{2,2}$, respectively. Hence
	\[
	\alpha_{4,1}\cdots=\alpha_4^2=\thick^{\alpha_3}\alpha_{4,1}^{\alpha_5}\thick^{\alpha_3}\alpha_{4,6}^{\alpha_5}\thick,\qquad \alpha_{4,3}\cdots=\alpha_4^2=\thick^{\alpha_3}\alpha_{4,3}^{\alpha_5}\thick^{\alpha_3}\alpha_{4,8}^{\alpha_5}\thick.
	\]
	Matching $l_{4,1}$ with $l_{3,6}$ determines $T_6$, and matching $l_{1,6}$ gives $T_5$. Similarly, $l_{4,3}$ matches $l_{3,8}$, determining $T_8$, and matching $l_{1,8}$ gives $T_7$.
	
	Since $\alpha_{3,6}$ meets $\alpha_{5,1}$, we have $\alpha_{3,5}\cdots=\alpha_2^2\alpha_3$. As at $\alpha_{4,1}$, matching $l_{4,5}$ with $l_{3,2'}$ determines $T'_2$. Since $\alpha_{3,3}$ occurs at $\alpha_2^2\alpha_3$, the reversed match at $\alpha_1^2\alpha_5$ is along $l_{5,4}$. Thus
	\[
	\alpha_{1,3}\alpha_{1,4}\cdots=\alpha_1^2\alpha_5
	=\thick^{\alpha_5}\alpha_{1,3}^{\alpha_2}
	\thick^{\alpha_2}\alpha_{1,4}^{\alpha_5}
	\thick^{\alpha_1}\alpha_{5,2''}^{\alpha_4}\thick.
	\]
	Matching $l_{5,4}$ with $l_{5,2''}$ determines $T''_2$. Reflection across $l_{1,2'}$ and $l_{1,2''}$ gives $T'_1$ and $T''_1$, respectively. The same AADs complete both translates. The translations from $T_1$ to $T'_1$ and $T''_1$ are independent by Appendix~\ref{sec:mod-32}. Repetition in both directions gives the periodic tiling in Figure~\ref{fig:tilings} with $N=8$. Hence $\#\mathcal T(P)=1$.
	
	\subsection{Three tiles in a regular hexagon in \texorpdfstring{$5_{3+2}^{10}$}{5(3+2), case 10}}\label{app:count-3210}
	
	Here $\alpha_2=\alpha_4=\alpha_5=2\pi/3$, $\alpha_1+\alpha_3=\pi$, $l_1=l_2$ and $l_3+l_5=l_4$. In the scale $l_4=1$ put $t=l_3$. Since $l_1=\sqrt{1-t+t^2}$ is strictly convex in $t$, the lengths $1,t,l_1$ are generically linearly independent over $\mathbb Q$. Since $\alpha_3$ varies with $l_3/l_4$ by Appendix~\ref{sec:mod-32}, generically
	\[
	\begin{aligned}
		\mathrm{AVC}=\{\,&(2,0,2,0,0),\ (0,3,0,0,0),\ (0,2,0,1,0),\ (0,2,0,0,1),\ (0,1,0,2,0),\ (0,1,0,1,1),\\
		&(0,1,0,0,2),\ (0,0,0,3,0),\ (0,0,0,2,1),\ (0,0,0,1,2),\ (0,0,0,0,3)\,\}.
	\end{aligned}
	\]
	Every vertex containing $\alpha_4$ consists of three angles of $2\pi/3$. Suppose that the sides on all three rays match completely. Of $\alpha_2,\alpha_4,\alpha_5$, only $\alpha_4$ is incident with a side of length $l_3$. Two copies of $\alpha_4$ would therefore meet along $l_3$, leaving a corner with two incident sides of length $l_4$, which is impossible.
	
	Thus each vertex containing $\alpha_4$ has a ray leading to a half vertex, necessarily $\alpha_1\alpha_3$. Each full vertex contains at most three $\alpha_4$ and each half vertex can be reached along at most two outer rays. Hence $\alpha_1\alpha_3$ has frequency at least $\tfrac16$.
	
\begin{figure}[htbp]
		\centering
		\scalebox{0.89}{\begin{tikzpicture}[x=1pt,y=1pt,line width=.41pt,line join=round,line cap=round,
				every node/.style={inner sep=0pt,outer sep=0pt}]
				\def\region{
					\draw (0:1)--(60:1)--(120:1)--(180:1)--(240:1)--(300:1)--cycle;
					\foreach \ang in {0,120,240}{
						\begin{scope}[rotate=\ang]
							\draw (0,0)--(.25,-.866025);
						\end{scope}
					}
				}
				\foreach \dx/\sg in {0/1,112/-1}{
					\begin{scope}[shift={(\dx,0)},xscale=\sg,x=50pt,y=50pt]
						\fill[black!18] (0.625,0.649519)--(0,0)--(0.25,-0.866025)--(0.5,-0.866025)--(1,0)--cycle;
						\region
					\end{scope}
				}
				\node at (22.87,-6.84) {\scalebox{0.848}{$T_{1}$}};
				\node at (29.66,19.11) {\scalebox{0.708}{$\alpha_{1,1}$}};
				\node at (9.27,-1.90) {\scalebox{0.708}{$\alpha_{2,1}$}};
				\node at (-4.82,23.48) {\scalebox{0.848}{$T_{2}$}};
				\node at (-4.20,6.80) {\scalebox{0.708}{$\alpha_{2,2}$}};
				\node at (21.14,33.37) {\scalebox{0.708}{$\alpha_{3,2}$}};
				\node at (-17.87,-16.11) {\scalebox{0.848}{$T_{3}$}};
				\begin{scope}[shift={(264,0)}]
					\clip (-80,-43.3) rectangle (80,43.3);
					\foreach \i in {-3,...,3}{
						\foreach \j in {-2,-1,0,1}{
							\pgfmathtruncatemacro{\sg}{mod(abs(\i+2*\j),3)==0?1:-1}
							\begin{scope}[shift={({30*\i},{34.641*(\j+.5*mod(abs(\i),2))})},xscale=\sg,x=20pt,y=20pt]
								\ifnum\i=0\fill[black!13] (0:1)--(60:1)--(120:1)--(180:1)--(240:1)--(300:1)--cycle;\fi
								\region
							\end{scope}
						}
					}
				\end{scope}
		\end{tikzpicture}}
		\caption{Two three-tile subdivisions of a regular hexagon and a tiling in $5_{3+2}^{10}$.}
		\label{fig:unique-3210}
	\end{figure}
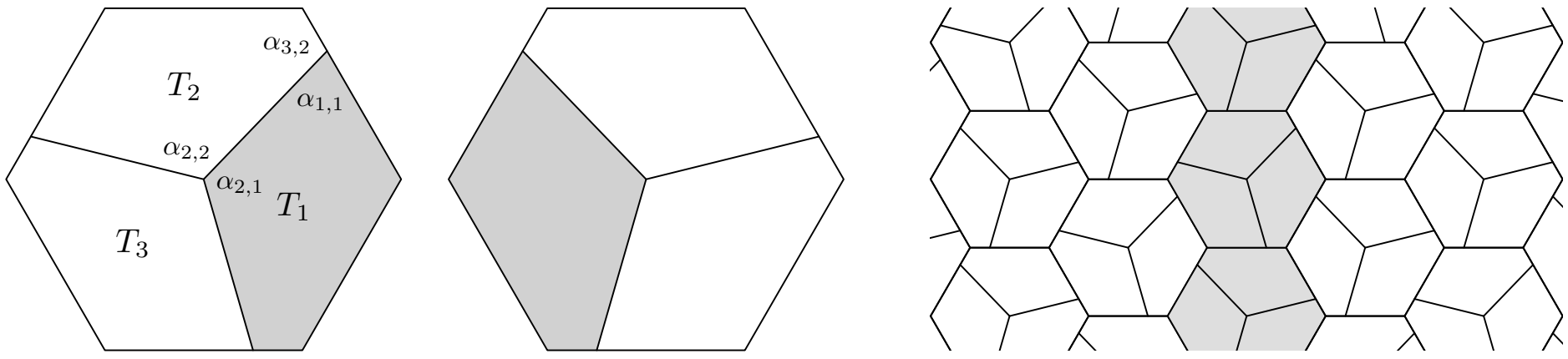

	In Figure~\ref{fig:unique-3210}, start at $\alpha_{1,1}$ of $T_1$ and match $l_{1,1}$ with $l_{2,2}$ to form this half vertex. Then
	\[
	\alpha_{1,1}\alpha_{3,2}=\alpha_1\alpha_3 =\thick^{\alpha_5}\alpha_{1,1}^{\alpha_2} \thick^{\alpha_2}\alpha_{3,2}^{\alpha_4}\thick.
	\]
	This gives $T_2$. Matching $l_{1,2}$ with $l_{2,3}$ gives $T_3$ and completes $\alpha_2^3$. The straight segment formed by $l_{5,1},l_{3,2}$ has length $l_4$. Three such segments alternate with $l_{4,1},l_{4,2},l_{4,3}$ at angles $2\pi/3$, forming a regular hexagon. Translating the hexagon across two adjacent sides gives $T'_1,T'_2,T'_3$ and $T''_1,T''_2,T''_3$. Repetition in both directions gives the periodic tiling in Figure~\ref{fig:tilings} with $N=3$.
	
	The zigzag boundary between adjacent rows of hexagons prevents continuous sliding. Reflection in the perpendicular bisector of the first segment preserves the hexagon but moves the subdivision point since $l_3\ne l_5$. The choices are independent, so $\#\mathcal T(P)=2^{\aleph_0}$ by Lemma~\ref{lem:independent-choices}.
	
	\subsection{Uniqueness in \texorpdfstring{$5_{3+3}$}{5(3+3)}}\label{app:count-33}
	
	In Appendix~\ref{sec:mod-rigid}, $(l_1,\ldots,l_5)=(2,2,1,l_4,1)$ and $l_4^2=1+11\sin\alpha_4$. Since $2\sin\alpha_4=(\sqrt{57}-3)/4$, $l_4$ is irrational. If $\alpha_4/\pi$ were rational, $2\sin\alpha_4$ would be a sum of roots of unity, contrary to its nonintegral trace $-3/2$. Hence~\eqref{eq:shape-common-angles} gives
	\[
	\mathrm{AVC}=\{\,(1,2,0,0,0),\ (0,1,0,1,1),\ (0,0,1,2,0),\ (2,0,2,0,0),\ (1,0,1,0,2),\ (0,0,0,0,4)\,\}.
	\]
	Apply the common AAD of Appendix~\ref{app:count-325}. At $\alpha_1\alpha_2^2$, $l_1$ at $\alpha_1$ again matches $l_1$ at one $\alpha_2$ in reverse. The two $\alpha_2$ meet along $l_1$ and $l_2$. Both copies of $l_2$ end at $\alpha_1\alpha_3$. For the tile with $\alpha_1$ full, $l_2$ faces $l_1$. For the other, it faces two copies of $l_5$ meeting at $\alpha_5^2$.
	
	At $\alpha_2\alpha_4\alpha_5$, $l_5$ continues by $l_3$ to $\alpha_4$. It therefore faces $l_2$, since $\alpha_4$ cannot meet $\alpha_1$. Thus $\alpha_2\alpha_4\alpha_5$ and $\alpha_3\alpha_4^2$ contain $\alpha_2$ and $\alpha_3$ of exactly the same tiles. Counting $\alpha_4$ gives each frequency $\tfrac13$. Along $l_1$ from this $\alpha_2$, $l_3$ reaches $\alpha_3$ at the midpoint. It continues by $l_1$, since $l_5$ would put $\alpha_5$ with $\alpha_1$. Thus the original $l_1$ ends at a half vertex with $l_5$ internal.
	
	For the tile supplying $\alpha_2$ at $\alpha_2\alpha_4\alpha_5$, the internal sides at the midpoint of $l_1$ are $l_2$ and $l_5$, and those at the midpoint of $l_2$ are $l_1$ and $l_2$. Hence $\alpha_4$ and $\alpha_5$ at $\alpha_2\alpha_4\alpha_5$ come from tiles with neither $\alpha_1$ nor $\alpha_3$ full. At $\alpha_3\alpha_4^2$, two copies of $l_3$ match in reverse and the remaining $l_3$ ends halfway along $l_2$. Thus $l_4$ here pairs a tile with $\alpha_3$ full and one with $\alpha_1$ full.
	
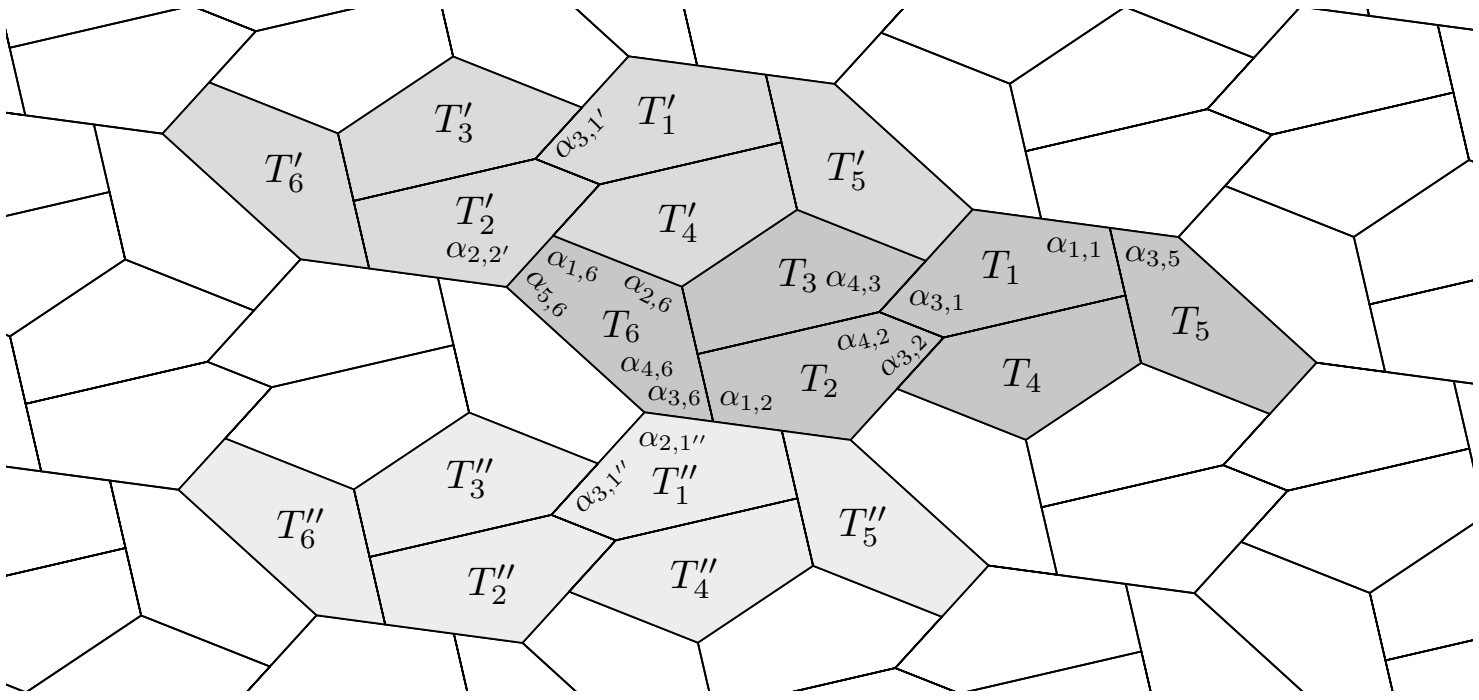
\begin{figure}[htbp]
		\centering
		\scalebox{0.89}{\begin{tikzpicture}[x=1pt,y=1pt,line width=.39pt,line join=round,line cap=round,every node/.style={inner sep=0pt,outer sep=0pt}]
				\clip (0,0) rectangle (310.00,144.00);
				\draw (294.88,-7.98)--(323.91,-11.87)--(343.62,9.80)--(330.01,15.19)--(291.58,6.29)--cycle
				(288.27,20.56)--(312.63,36.82)--(339.86,26.03)--(330.01,15.19)--(291.58,6.29)--cycle
				(261.04,31.35)--(288.27,20.56)--(294.88,-7.98)--(280.37,-6.03)--(251.19,20.51)--cycle
				(291.51,67.30)--(320.54,63.41)--(340.25,85.07)--(326.63,90.47)--(288.20,81.56)--cycle
				(284.90,95.83)--(309.26,112.09)--(336.49,101.30)--(326.63,90.47)--(288.20,81.56)--cycle;
				\draw (257.67,106.62)--(284.90,95.83)--(291.51,67.30)--(276.99,69.24)--(247.81,95.79)--cycle
				(306.02,65.35)--(276.99,69.24)--(257.28,47.57)--(270.90,42.18)--(309.33,51.08)--cycle
				(222.16,24.40)--(251.19,20.51)--(270.90,42.18)--(257.28,47.57)--(218.85,38.67)--cycle
				(215.55,52.94)--(239.91,69.20)--(267.14,58.41)--(257.28,47.57)--(218.85,38.67)--cycle
				(312.63,36.82)--(288.27,20.56)--(261.04,31.35)--(270.90,42.18)--(309.33,51.08)--cycle;
				\draw (339.86,26.03)--(312.63,36.82)--(306.02,65.35)--(320.54,63.41)--(349.72,36.86)--cycle
				(188.32,63.73)--(215.55,52.94)--(222.16,24.40)--(207.64,26.35)--(178.46,52.89)--cycle
				(236.67,22.46)--(207.64,26.35)--(187.93,4.68)--(201.55,-0.71)--(239.98,8.19)--cycle
				(152.81,-18.49)--(181.84,-22.38)--(201.55,-0.71)--(187.93,4.68)--(149.50,-4.22)--cycle
				(146.20,10.04)--(170.56,26.30)--(197.79,15.51)--(187.93,4.68)--(149.50,-4.22)--cycle;
				\draw (243.28,-6.08)--(218.92,-22.34)--(191.69,-11.55)--(201.55,-0.71)--(239.98,8.19)--cycle
				(270.51,-16.87)--(243.28,-6.08)--(236.67,22.46)--(251.19,20.51)--(280.37,-6.03)--cycle
				(118.97,20.83)--(146.20,10.04)--(152.81,-18.49)--(138.29,-16.55)--(109.11,10.00)--cycle
				(288.13,142.57)--(317.16,138.68)--(336.87,160.35)--(323.25,165.74)--(284.82,156.84)--cycle
				(254.29,181.89)--(281.52,171.10)--(288.13,142.57)--(273.61,144.51)--(244.43,171.06)--cycle;
				\draw (302.65,140.62)--(273.61,144.51)--(253.91,122.85)--(267.52,117.45)--(305.95,126.36)--cycle
				(218.78,99.68)--(247.81,95.79)--(267.52,117.45)--(253.91,122.85)--(215.47,113.94)--cycle
				(212.17,128.21)--(236.53,144.47)--(263.76,133.68)--(253.91,122.85)--(215.47,113.94)--cycle
				(309.26,112.09)--(284.90,95.83)--(257.67,106.62)--(267.52,117.45)--(305.95,126.36)--cycle
				(336.49,101.30)--(309.26,112.09)--(302.65,140.62)--(317.16,138.68)--(346.34,112.13)--cycle;
				\draw (184.94,139.00)--(212.17,128.21)--(218.78,99.68)--(204.27,101.62)--(175.08,128.17)--cycle
				(94.60,11.94)--(65.57,15.83)--(45.86,-5.83)--(59.47,-11.23)--(97.90,-2.32)--cycle
				(4.12,-0.47)--(28.48,15.79)--(55.71,5.00)--(45.86,-5.83)--(7.43,-14.74)--cycle
				(128.44,-27.38)--(101.21,-16.59)--(94.60,11.94)--(109.11,10.00)--(138.29,-16.55)--cycle
				(-23.11,10.32)--(4.12,-0.47)--(10.73,-29.00)--(-3.78,-27.06)--(-32.96,-0.51)--cycle;
				\draw (146.05,132.06)--(175.08,128.17)--(194.79,149.83)--(181.18,155.23)--(142.75,146.32)--cycle
				(236.53,144.47)--(212.17,128.21)--(184.94,139.00)--(194.79,149.83)--(233.22,158.74)--cycle
				(263.76,133.68)--(236.53,144.47)--(229.92,173.00)--(244.43,171.06)--(273.61,144.51)--cycle
				(112.21,171.38)--(139.44,160.59)--(146.05,132.06)--(131.54,134.00)--(102.36,160.55)--cycle
				(91.22,87.22)--(62.19,91.11)--(42.48,69.44)--(56.09,64.05)--(94.53,72.95)--cycle;
				\draw (7.35,46.27)--(36.39,42.38)--(56.09,64.05)--(42.48,69.44)--(4.05,60.54)--cycle
				(0.74,74.80)--(25.10,91.06)--(52.33,80.27)--(42.48,69.44)--(4.05,60.54)--cycle
				(97.83,58.68)--(73.47,42.42)--(46.24,53.21)--(56.09,64.05)--(94.53,72.95)--cycle
				(125.06,47.89)--(97.83,58.68)--(91.22,87.22)--(105.73,85.27)--(134.92,58.73)--cycle
				(-26.49,85.59)--(0.74,74.80)--(7.35,46.27)--(-7.16,48.21)--(-36.34,74.76)--cycle;
				\draw (21.87,44.32)--(-7.16,48.21)--(-26.87,26.55)--(-13.25,21.15)--(25.18,30.06)--cycle
				(28.48,15.79)--(4.12,-0.47)--(-23.11,10.32)--(-13.25,21.15)--(25.18,30.06)--cycle
				(55.71,5.00)--(28.48,15.79)--(21.87,44.32)--(36.39,42.38)--(65.57,15.83)--cycle
				(87.84,162.49)--(58.81,166.38)--(39.10,144.71)--(52.72,139.32)--(91.15,148.22)--cycle
				(3.98,121.54)--(33.01,117.65)--(52.72,139.32)--(39.10,144.71)--(0.67,135.81)--cycle;
				\draw (-2.63,150.08)--(21.73,166.34)--(48.96,155.55)--(39.10,144.71)--(0.67,135.81)--cycle
				(94.45,133.96)--(70.09,117.70)--(42.86,128.49)--(52.72,139.32)--(91.15,148.22)--cycle
				(121.68,123.17)--(94.45,133.96)--(87.84,162.49)--(102.36,160.55)--(131.54,134.00)--cycle
				(-29.86,160.87)--(-2.63,150.08)--(3.98,121.54)--(-10.54,123.49)--(-39.72,150.03)--cycle
				(18.49,119.60)--(-10.54,123.49)--(-30.25,101.82)--(-16.63,96.43)--(21.80,105.33)--cycle;
				\draw (25.10,91.06)--(0.74,74.80)--(-26.49,85.59)--(-16.63,96.43)--(21.80,105.33)--cycle
				(52.33,80.27)--(25.10,91.06)--(18.49,119.60)--(33.01,117.65)--(62.19,91.11)--cycle;
				\begin{scope}[shift={(0.00,0.00)}]
					\filldraw[fill=black!22] (233.30,97.73)--(204.27,101.62)--(184.56,79.95)--(198.17,74.56)--(236.60,83.46)--cycle
					(149.43,56.78)--(178.46,52.89)--(198.17,74.56)--(184.56,79.95)--(146.13,71.05)--cycle
					(142.82,85.32)--(167.18,101.58)--(194.41,90.79)--(184.56,79.95)--(146.13,71.05)--cycle
					(239.91,69.20)--(215.55,52.94)--(188.32,63.73)--(198.17,74.56)--(236.60,83.46)--cycle
					(267.14,58.41)--(239.91,69.20)--(233.30,97.73)--(247.81,95.79)--(276.99,69.24)--cycle
					(115.59,96.11)--(142.82,85.32)--(149.43,56.78)--(134.92,58.73)--(105.73,85.27)--cycle;
				\end{scope}
				\begin{scope}[shift={(-72.73,32.38)}]
					\filldraw[fill=black!14] (233.30,97.73)--(204.27,101.62)--(184.56,79.95)--(198.17,74.56)--(236.60,83.46)--cycle
					(149.43,56.78)--(178.46,52.89)--(198.17,74.56)--(184.56,79.95)--(146.13,71.05)--cycle
					(142.82,85.32)--(167.18,101.58)--(194.41,90.79)--(184.56,79.95)--(146.13,71.05)--cycle
					(239.91,69.20)--(215.55,52.94)--(188.32,63.73)--(198.17,74.56)--(236.60,83.46)--cycle
					(267.14,58.41)--(239.91,69.20)--(233.30,97.73)--(247.81,95.79)--(276.99,69.24)--cycle
					(115.59,96.11)--(142.82,85.32)--(149.43,56.78)--(134.92,58.73)--(105.73,85.27)--cycle;
				\end{scope}
				\begin{scope}[shift={(-69.35,-42.89)}]
					\filldraw[fill=black!7] (233.30,97.73)--(204.27,101.62)--(184.56,79.95)--(198.17,74.56)--(236.60,83.46)--cycle
					(149.43,56.78)--(178.46,52.89)--(198.17,74.56)--(184.56,79.95)--(146.13,71.05)--cycle
					(142.82,85.32)--(167.18,101.58)--(194.41,90.79)--(184.56,79.95)--(146.13,71.05)--cycle
					(239.91,69.20)--(215.55,52.94)--(188.32,63.73)--(198.17,74.56)--(236.60,83.46)--cycle
					(267.14,58.41)--(239.91,69.20)--(233.30,97.73)--(247.81,95.79)--(276.99,69.24)--cycle
					(115.59,96.11)--(142.82,85.32)--(149.43,56.78)--(134.92,58.73)--(105.73,85.27)--cycle;
				\end{scope}
				\node at (210.52,89.39) {\scalebox{0.848}{$T_{1}$}};
				\node at (225.96,93.10) {\scalebox{0.708}{$\alpha_{1,1}$}};
				\node at (196.92,81.98) {\scalebox{0.708}{$\alpha_{3,1}$}};
				\node at (172.05,65.49) {\scalebox{0.820}{$T_{2}$}};
				\node at (156.57,60.81) {\scalebox{0.674}{$\alpha_{1,2}$}};
				\node[rotate=15] at (181.41,73.77) {\scalebox{0.674}{$\alpha_{4,2}$}};
				\node[rotate=45] at (190.05,70.53) {\scalebox{0.674}{$\alpha_{3,2}$}};
				\node at (167.54,87.74) {\scalebox{0.848}{$T_{3}$}};
				\node at (179.28,85.88) {\scalebox{0.708}{$\alpha_{4,3}$}};
				\node at (214.89,66.54) {\scalebox{0.848}{$T_{4}$}};
				\node at (250.60,77.57) {\scalebox{0.848}{$T_{5}$}};
				\node at (242.57,91.16) {\scalebox{0.708}{$\alpha_{3,5}$}};
				\node at (130.21,76.94) {\scalebox{0.820}{$T_{6}$}};
				\node at (141.37,61.82) {\scalebox{0.674}{$\alpha_{3,6}$}};
				\node at (135.61,67.94) {\scalebox{0.674}{$\alpha_{4,6}$}};
				\node[rotate=-45] at (114.01,83.42) {\scalebox{0.674}{$\alpha_{5,6}$}};
				\node[rotate=-15] at (119.77,89.18) {\scalebox{0.674}{$\alpha_{1,6}$}};
				\node[rotate=-27] at (135.61,83.42) {\scalebox{0.674}{$\alpha_{2,6}$}};
				\node at (137.79,121.77) {\scalebox{0.848}{$T'_{1}$}};
				\node[rotate=45] at (122.19,117.41) {\scalebox{0.708}{$\alpha_{3,1'}$}};
				\node at (99.36,100.72) {\scalebox{0.848}{$T'_{2}$}};
				\node at (99.97,92.07) {\scalebox{0.708}{$\alpha_{2,2'}$}};
				\node at (94.81,120.12) {\scalebox{0.848}{$T'_{3}$}};
				\node at (142.16,98.92) {\scalebox{0.848}{$T'_{4}$}};
				\node at (177.87,109.95) {\scalebox{0.848}{$T'_{5}$}};
				\node at (58.96,109.55) {\scalebox{0.848}{$T'_{6}$}};
				\node at (141.49,43.55) {\scalebox{0.820}{$T''_{1}$}};
				\node at (141.13,52.19) {\scalebox{0.674}{$\alpha_{2,1''}$}};
				\node[rotate=45] at (126.73,42.83) {\scalebox{0.674}{$\alpha_{3,1''}$}};
				\node at (102.74,22.36) {\scalebox{0.848}{$T''_{2}$}};
				\node at (98.19,44.85) {\scalebox{0.848}{$T''_{3}$}};
				\node at (145.54,23.65) {\scalebox{0.848}{$T''_{4}$}};
				\node at (181.25,34.68) {\scalebox{0.848}{$T''_{5}$}};
				\node at (62.34,34.28) {\scalebox{0.848}{$T''_{6}$}};
		\end{tikzpicture}}
		\caption{A period of $6$ tiles and its two translates in $5_{3+3}$.}
		\label{fig:unique-33}
	\end{figure}

	In Figure~\ref{fig:unique-33}, take $T_1$ supplying $\alpha_3$ at $\alpha_3\alpha_4^2$. Then
	\[
	\alpha_{3,1}\cdots=\alpha_3\alpha_4^2 = \thick^{\alpha_2}\alpha_{3,1}^{\alpha_4} \thick^{\alpha_3}\alpha_{4,2}^{\alpha_5} \thick^{\alpha_5}\alpha_{4,3}^{\alpha_3}\thick.
	\]
	This gives $T_2,T_3$. Matching $l_{4,1}$ with $l_{4,4}$ gives $T_4$. At the half vertices $\alpha_{1,1}$ and $\alpha_{1,2}$ we have
	\[
	\alpha_{3,5}\alpha_{1,1}=\alpha_1\alpha_3 =\thick^{\alpha_4}\alpha_{3,5}^{\alpha_2} \thick^{\alpha_5}\alpha_{1,1}^{\alpha_2}\thick,\qquad \alpha_{3,6}\alpha_{1,2}=\alpha_1\alpha_3 =\thick^{\alpha_4}\alpha_{3,6}^{\alpha_2} \thick^{\alpha_5}\alpha_{1,2}^{\alpha_2}\thick.
	\]
	Thus $l_{5,1},l_{5,2}$ lie along $l_{2,5},l_{2,6}$, giving $T_5,T_6$.
	
	Since $\alpha_{3,6}$ is at a half vertex, $\alpha_{2,6}$ occurs at $\alpha_1\alpha_2^2$. Here $l_{2,6}$ faces $l_{5,3}$ followed by $l_{5,2}$, so $\alpha_{1,6}$ is also at a half vertex. Hence $\alpha_{4,6}$ cannot occur at $\alpha_3\alpha_4^2$. Both ends of $l_{4,6}$ are therefore of type $\alpha_2\alpha_4\alpha_5$.
	
	At $\alpha_{5,6}$, $l_{5,6}$ lies along $l_{2,2'}$ from $\alpha_{2,2'}$, giving $T'_2$. Matching $l_{3,2'}$ in reverse gives $T'_1$. At $\alpha_{4,6}$, $l_{3,6}$ lies along $l_{1,1''}$ from $\alpha_{2,1''}$, giving $T''_1$. Repeating the first AAD at $\alpha_{3,1'}$ and $\alpha_{3,1''}$ determines the two translates in the same way. The translation from $T_2$ to $T'_2$ is the first period of Appendix~\ref{sec:mod-rigid}, and that from $T_1$ to $T''_1$ is the second period plus twice the first. Thus the two translations generate the same lattice. Since $l_{3,1}$ matches $l_{3,2}$ in reverse, starting at $\alpha_{3,2}$ gives the opposite directions. Repetition gives the periodic tiling in Figure~\ref{fig:tilings} with $N=6$. Hence $\#\mathcal T(P)=1$.
	
	\subsection{Uniqueness in \texorpdfstring{$5_{4+3}$}{5(4+3)}}\label{app:count-43}
	
	By Appendix~\ref{sec:mod-rigid}, $(l_1,\ldots,l_5)=(\sqrt{2+\sqrt3},1,2,1,1)$ and the angles in units of $\pi/12$ are $7,9,4,10,6$. Since $l_1$ is irrational, $l_1,l_2$ are linearly independent over $\mathbb Q$. The angles give
	\[
	\begin{aligned}
		\mathrm{AVC}=\{\,&(2,0,0,1,0),\ (0,2,0,0,1),\ (0,0,1,2,0),\ (2,0,1,0,1),\ (1,1,2,0,0),\\
		&(0,0,2,1,1),\ (0,0,0,0,4),\ (0,0,3,0,2),\ (0,0,6,0,0)\,\}.
	\end{aligned}
	\]
	Only $\alpha_3^3,\alpha_5^2$ can be half vertices. Both ends of $l_1$ are full, so irrationality forces another $l_1$ opposite. Consecutive $\alpha_3$ meet along $l_3$, since $l_2$ cannot end inside $l_3$ and two $\alpha_2$ meet only along $l_1$. Thus three consecutive $\alpha_3$ are impossible. Nor can $\alpha_3$ adjoin $\alpha_5$. A unit side from $\alpha_5$ cannot end inside $l_3$, and matching $l_2$ would put $\alpha_2$ with $\alpha_4$ or with $\alpha_1$ away from $l_1$. Since two $\alpha_1$ must be consecutive, only $\alpha_1\alpha_2\alpha_3^2,\alpha_3\alpha_4^2$ remain for $\alpha_3$.
	
	At $\alpha_3\alpha_4^2$, $l_2$ faces $l_4$. Two outer copies of $l_4$ at $\alpha_5^2$ are impossible, since matching copies of $l_5$ would put two $\alpha_1$ together along $l_5$. Thus if the two $\alpha_4$ met along $l_3$ and $l_4$, $l_4$ would continue by $l_5$ to $\alpha_1$, which meets $\alpha_3$ only along $l_2$. Hence the $\alpha_4$ meet along $l_3$. $l_3$ at $\alpha_3$ faces $l_4$ followed by $l_5$, ending at $\alpha_1^2\alpha_4$.
	
	$l_1$ matches in reverse at $\alpha_1\alpha_2\alpha_3^2$ and by reflection at $\alpha_2^2\alpha_5$. Following $l_5$ from $\alpha_1$ pairs these vertices bijectively, since it meets $l_2$ in both directions. Counting $\alpha_2$ gives each frequency $\tfrac13$. At $\alpha_2^2\alpha_5$, the two copies of $l_2$ face $l_4$ and $l_5$, so their $\alpha_3$ meet $\alpha_4$ and $\alpha_1$, respectively. Thus only the tile whose $\alpha_3$ meets $\alpha_4$ has $l_3$ cut.
	
	The reflected tile with $l_3$ whole has $\alpha_4$ at $\alpha_3\alpha_4^2$. Its $l_4$ cannot face $l_2$, which would put its $\alpha_5$ at $\alpha_2^2\alpha_5$, forcing $l_1$ to match in reverse. Hence it faces a cut $l_3$. Its $l_5$ then matches $l_4$ internally at $\alpha_5^2$, leaving the other $l_5$ at $\alpha_1^2\alpha_4$ along $l_3$. This excludes $\alpha_5^4$. At $\alpha_1\alpha_2\alpha_3^2$ the $\alpha_3$ next to $\alpha_2$ meets it along two copies of $l_2$, again giving $\alpha_2,\alpha_3$ at the far end. Thus this tile matches in reverse along $l_1$, while the other $\alpha_3$ belongs to a reflected pair.
	
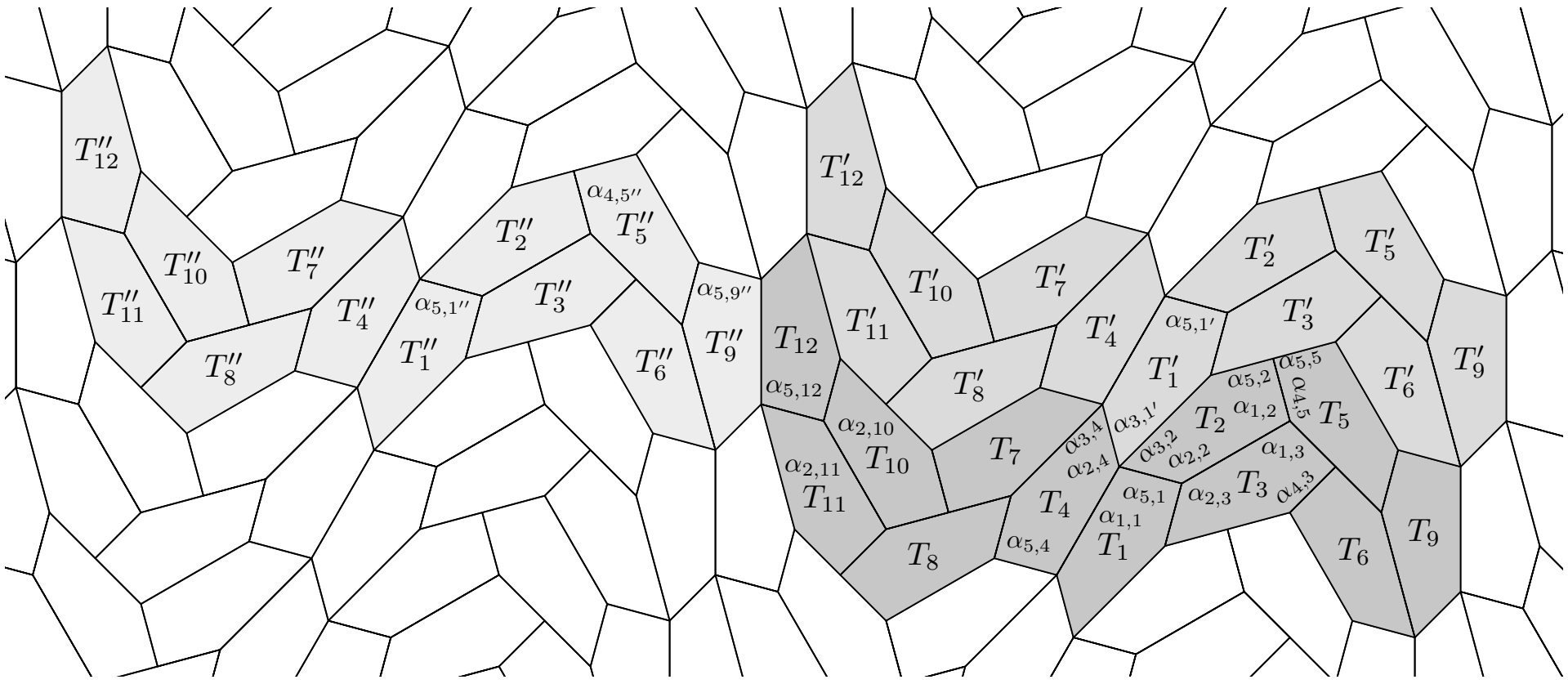
\begin{figure}[htbp]
		\centering
		\scalebox{0.89}{\begin{tikzpicture}[x=1pt,y=1pt,line width=.39pt,line join=round,line cap=round,every node/.style={inner sep=0pt,outer sep=0pt}]
				\clip (0,0) rectangle (403.00,173.00);
				\draw (127.75,2.50)--(143.91,-25.50)--(139.58,-41.67)--(115.91,-18.00)--(111.58,-1.83)--cycle
				(171.91,-18.00)--(171.91,14.33)--(183.75,26.17)--(192.41,-6.17)--(188.08,-22.33)--cycle
				(83.58,14.33)--(67.41,-13.67)--(71.74,-29.84)--(95.41,-6.17)--(99.75,10.00)--cycle
				(127.75,26.17)--(99.75,10.00)--(83.58,14.33)--(107.25,38.00)--(123.41,42.33)--cycle
				(127.75,26.17)--(99.75,10.00)--(95.41,-6.17)--(127.75,2.50)--(139.58,14.33)--cycle;
				\draw (67.41,-13.67)--(83.58,14.33)--(79.25,30.50)--(55.58,6.83)--(51.25,-9.34)--cycle
				(139.58,46.66)--(155.75,18.66)--(151.42,2.50)--(127.75,26.17)--(123.41,42.33)--cycle
				(127.75,2.50)--(143.91,-25.50)--(160.08,-29.84)--(151.42,2.50)--(139.58,14.33)--cycle
				(35.08,18.66)--(63.08,34.83)--(79.25,30.50)--(55.58,6.83)--(39.41,2.50)--cycle
				(23.25,-25.50)--(51.25,-9.34)--(55.58,6.83)--(23.25,-1.83)--(11.41,-13.67)--cycle;
				\draw (171.91,14.33)--(171.91,-18.00)--(160.08,-29.84)--(151.42,2.50)--(155.75,18.66)--cycle
				(23.25,-1.83)--(7.08,26.17)--(11.41,42.33)--(35.08,18.66)--(39.41,2.50)--cycle
				(23.25,-1.83)--(7.08,26.17)--(-9.09,30.50)--(-0.42,-1.83)--(11.41,-13.67)--cycle
				(-9.09,30.50)--(-9.09,62.83)--(2.75,74.67)--(11.41,42.33)--(7.08,26.17)--cycle
				(364.75,-22.33)--(364.75,10.00)--(376.58,21.83)--(385.25,-10.50)--(380.92,-26.66)--cycle;
				\draw (276.41,10.00)--(260.25,-18.00)--(264.58,-34.17)--(288.25,-10.50)--(292.58,5.67)--cycle
				(320.58,21.83)--(292.58,5.67)--(276.41,10.00)--(300.08,33.67)--(316.25,38.00)--cycle
				(320.58,21.83)--(292.58,5.67)--(288.25,-10.50)--(320.58,-1.83)--(332.42,10.00)--cycle
				(260.25,-18.00)--(276.41,10.00)--(272.08,26.17)--(248.41,2.50)--(244.08,-13.67)--cycle
				(332.42,42.33)--(348.58,14.33)--(344.25,-1.83)--(320.58,21.83)--(316.25,38.00)--cycle;
				\draw (320.58,-1.83)--(336.75,-29.84)--(352.91,-34.17)--(344.25,-1.83)--(332.42,10.00)--cycle
				(227.92,14.33)--(255.92,30.50)--(272.08,26.17)--(248.41,2.50)--(232.25,-1.83)--cycle
				(216.08,-29.84)--(244.08,-13.67)--(248.41,2.50)--(216.08,-6.17)--(204.25,-18.00)--cycle
				(364.75,10.00)--(364.75,-22.33)--(352.91,-34.17)--(344.25,-1.83)--(348.58,14.33)--cycle
				(216.08,-6.17)--(199.91,21.83)--(204.25,38.00)--(227.92,14.33)--(232.25,-1.83)--cycle;
				\draw (216.08,-6.17)--(199.91,21.83)--(183.75,26.17)--(192.41,-6.17)--(204.25,-18.00)--cycle
				(183.75,26.17)--(183.75,58.50)--(195.58,70.33)--(204.25,38.00)--(199.91,21.83)--cycle
				(95.41,58.50)--(79.25,30.50)--(83.58,14.33)--(107.25,38.00)--(111.58,54.17)--cycle
				(139.58,70.33)--(111.58,54.17)--(95.41,58.50)--(119.08,82.17)--(135.25,86.50)--cycle
				(139.58,70.33)--(111.58,54.17)--(107.25,38.00)--(139.58,46.66)--(151.42,58.50)--cycle;
				\draw (79.25,30.50)--(95.41,58.50)--(91.08,74.67)--(67.41,51.00)--(63.08,34.83)--cycle
				(151.42,90.83)--(167.58,62.83)--(163.25,46.66)--(139.58,70.33)--(135.25,86.50)--cycle
				(139.58,46.66)--(155.75,18.66)--(171.91,14.33)--(163.25,46.66)--(151.42,58.50)--cycle
				(46.91,62.83)--(74.92,79.00)--(91.08,74.67)--(67.41,51.00)--(51.25,46.66)--cycle
				(35.08,18.66)--(63.08,34.83)--(67.41,51.00)--(35.08,42.33)--(23.25,30.50)--cycle;
				\draw (183.75,58.50)--(183.75,26.17)--(171.91,14.33)--(163.25,46.66)--(167.58,62.83)--cycle
				(35.08,42.33)--(18.91,70.33)--(23.25,86.50)--(46.91,62.83)--(51.25,46.66)--cycle
				(35.08,42.33)--(18.91,70.33)--(2.75,74.67)--(11.41,42.33)--(23.25,30.50)--cycle
				(2.75,74.67)--(2.75,107.00)--(14.58,118.83)--(23.25,86.50)--(18.91,70.33)--cycle
				(2.75,107.00)--(2.75,74.67)--(-9.09,62.83)--(-17.75,95.16)--(-13.42,111.33)--cycle;
				\draw (408.92,-10.50)--(392.75,17.50)--(397.08,33.67)--(420.75,10.00)--(425.08,-6.17)--cycle
				(408.92,-10.50)--(392.75,17.50)--(376.58,21.83)--(385.25,-10.50)--(397.08,-22.33)--cycle
				(376.58,21.83)--(376.58,54.17)--(388.42,66.00)--(397.08,33.67)--(392.75,17.50)--cycle
				(-29.59,139.33)--(-13.42,111.33)--(2.75,107.00)--(-5.92,139.33)--(-17.75,151.17)--cycle
				(14.58,151.17)--(14.58,118.83)--(2.75,107.00)--(-5.92,139.33)--(-1.58,155.50)--cycle;
				\draw (420.75,33.67)--(404.58,61.67)--(388.42,66.00)--(397.08,33.67)--(408.92,21.83)--cycle
				(388.42,66.00)--(388.42,98.33)--(400.25,110.17)--(408.92,77.84)--(404.58,61.67)--cycle
				(119.08,146.83)--(102.92,118.83)--(107.25,102.67)--(130.92,126.34)--(135.25,142.50)--cycle
				(163.25,158.67)--(135.25,142.50)--(119.08,146.83)--(142.75,170.50)--(158.92,174.83)--cycle
				(163.25,158.67)--(135.25,142.50)--(130.92,126.34)--(163.25,135.00)--(175.08,146.83)--cycle;
				\draw (102.92,118.83)--(119.08,146.83)--(114.75,163.00)--(91.08,139.33)--(86.75,123.16)--cycle
				(175.08,179.17)--(191.25,151.17)--(186.92,135.00)--(163.25,158.67)--(158.92,174.83)--cycle
				(163.25,135.00)--(179.42,107.00)--(195.58,102.67)--(186.92,135.00)--(175.08,146.83)--cycle
				(70.58,151.17)--(98.58,167.33)--(114.75,163.00)--(91.08,139.33)--(74.92,135.00)--cycle
				(58.75,107.00)--(86.75,123.16)--(91.08,139.33)--(58.75,130.67)--(46.91,118.83)--cycle;
				\draw (207.42,146.83)--(207.42,114.50)--(195.58,102.67)--(186.92,135.00)--(191.25,151.17)--cycle
				(58.75,130.67)--(42.58,158.67)--(46.91,174.83)--(70.58,151.17)--(74.92,135.00)--cycle
				(58.75,130.67)--(42.58,158.67)--(26.42,163.00)--(35.08,130.67)--(46.91,118.83)--cycle
				(26.42,163.00)--(26.42,195.33)--(38.25,207.17)--(46.91,174.83)--(42.58,158.67)--cycle
				(-17.75,183.50)--(-1.58,155.50)--(14.58,151.17)--(5.92,183.50)--(-5.92,195.33)--cycle;
				\draw (26.42,195.33)--(26.42,163.00)--(14.58,151.17)--(5.92,183.50)--(10.25,199.66)--cycle
				(432.59,77.84)--(416.42,105.84)--(400.25,110.17)--(408.92,77.84)--(420.75,66.00)--cycle
				(400.25,110.17)--(400.25,142.50)--(412.09,154.34)--(420.75,122.00)--(416.42,105.84)--cycle
				(311.92,142.50)--(295.75,114.50)--(300.08,98.33)--(323.75,122.00)--(328.08,138.17)--cycle
				(356.09,154.34)--(328.08,138.17)--(311.92,142.50)--(335.59,166.17)--(351.75,170.50)--cycle;
				\draw (356.09,154.34)--(328.08,138.17)--(323.75,122.00)--(356.09,130.67)--(367.92,142.50)--cycle
				(295.75,114.50)--(311.92,142.50)--(307.59,158.67)--(283.92,135.00)--(279.59,118.83)--cycle
				(367.92,174.83)--(384.09,146.83)--(379.75,130.67)--(356.09,154.34)--(351.75,170.50)--cycle
				(356.09,130.67)--(372.25,102.67)--(388.42,98.33)--(379.75,130.67)--(367.92,142.50)--cycle
				(263.42,146.83)--(291.42,163.00)--(307.59,158.67)--(283.92,135.00)--(267.75,130.67)--cycle;
				\draw (251.58,102.67)--(279.59,118.83)--(283.92,135.00)--(251.58,126.34)--(239.75,114.50)--cycle
				(400.25,142.50)--(400.25,110.17)--(388.42,98.33)--(379.75,130.67)--(384.09,146.83)--cycle
				(251.58,126.34)--(235.42,154.34)--(239.75,170.50)--(263.42,146.83)--(267.75,130.67)--cycle
				(251.58,126.34)--(235.42,154.34)--(219.25,158.67)--(227.92,126.34)--(239.75,114.50)--cycle
				(219.25,158.67)--(219.25,191.00)--(231.09,202.84)--(239.75,170.50)--(235.42,154.34)--cycle;
				\draw (130.92,191.00)--(114.75,163.00)--(119.08,146.83)--(142.75,170.50)--(147.08,186.67)--cycle
				(175.08,202.84)--(147.08,186.67)--(142.75,170.50)--(175.08,179.17)--(186.92,191.00)--cycle
				(114.75,163.00)--(130.92,191.00)--(126.59,207.17)--(102.92,183.50)--(98.58,167.33)--cycle
				(175.08,179.17)--(191.25,151.17)--(207.42,146.83)--(198.75,179.17)--(186.92,191.00)--cycle
				(70.58,151.17)--(98.58,167.33)--(102.92,183.50)--(70.58,174.83)--(58.75,163.00)--cycle;
				\draw (219.25,191.00)--(219.25,158.67)--(207.42,146.83)--(198.75,179.17)--(203.09,195.33)--cycle
				(70.58,174.83)--(54.42,202.84)--(38.25,207.17)--(46.91,174.83)--(58.75,163.00)--cycle
				(323.75,186.67)--(307.59,158.67)--(311.92,142.50)--(335.59,166.17)--(339.92,182.34)--cycle
				(367.92,198.50)--(339.92,182.34)--(335.59,166.17)--(367.92,174.83)--(379.75,186.67)--cycle
				(307.59,158.67)--(323.75,186.67)--(319.42,202.84)--(295.75,179.17)--(291.42,163.00)--cycle;
				\draw (367.92,174.83)--(384.09,146.83)--(400.25,142.50)--(391.59,174.83)--(379.75,186.67)--cycle
				(263.42,146.83)--(291.42,163.00)--(295.75,179.17)--(263.42,170.50)--(251.58,158.67)--cycle
				(412.09,186.67)--(412.09,154.34)--(400.25,142.50)--(391.59,174.83)--(395.92,191.00)--cycle
				(263.42,170.50)--(247.25,198.50)--(251.58,214.67)--(275.25,191.00)--(279.59,174.83)--cycle
				(263.42,170.50)--(247.25,198.50)--(231.09,202.84)--(239.75,170.50)--(251.58,158.67)--cycle;
				\begin{scope}[shift={(0.00,0.00)}]
					\filldraw[fill=black!22] (288.25,54.17)--(272.08,26.17)--(276.41,10.00)--(300.08,33.67)--(304.42,49.84)--cycle
					(332.42,66.00)--(304.42,49.84)--(288.25,54.17)--(311.92,77.84)--(328.08,82.17)--cycle
					(332.42,66.00)--(304.42,49.84)--(300.08,33.67)--(332.42,42.33)--(344.25,54.17)--cycle
					(272.08,26.17)--(288.25,54.17)--(283.92,70.33)--(260.25,46.66)--(255.92,30.50)--cycle
					(344.25,86.50)--(360.42,58.50)--(356.09,42.33)--(332.42,66.00)--(328.08,82.17)--cycle
					(332.42,42.33)--(348.58,14.33)--(364.75,10.00)--(356.09,42.33)--(344.25,54.17)--cycle
					(239.75,58.50)--(267.75,74.67)--(283.92,70.33)--(260.25,46.66)--(244.08,42.33)--cycle
					(227.92,14.33)--(255.92,30.50)--(260.25,46.66)--(227.92,38.00)--(216.08,26.17)--cycle
					(376.58,54.17)--(376.58,21.83)--(364.75,10.00)--(356.09,42.33)--(360.42,58.50)--cycle
					(227.92,38.00)--(211.75,66.00)--(216.08,82.17)--(239.75,58.50)--(244.08,42.33)--cycle
					(227.92,38.00)--(211.75,66.00)--(195.58,70.33)--(204.25,38.00)--(216.08,26.17)--cycle
					(195.58,70.33)--(195.58,102.67)--(207.42,114.50)--(216.08,82.17)--(211.75,66.00)--cycle;
				\end{scope}
				\begin{scope}[shift={(11.83,44.17)}]
					\filldraw[fill=black!14] (288.25,54.17)--(272.08,26.17)--(276.41,10.00)--(300.08,33.67)--(304.42,49.84)--cycle
					(332.42,66.00)--(304.42,49.84)--(288.25,54.17)--(311.92,77.84)--(328.08,82.17)--cycle
					(332.42,66.00)--(304.42,49.84)--(300.08,33.67)--(332.42,42.33)--(344.25,54.17)--cycle
					(272.08,26.17)--(288.25,54.17)--(283.92,70.33)--(260.25,46.66)--(255.92,30.50)--cycle
					(344.25,86.50)--(360.42,58.50)--(356.09,42.33)--(332.42,66.00)--(328.08,82.17)--cycle
					(332.42,42.33)--(348.58,14.33)--(364.75,10.00)--(356.09,42.33)--(344.25,54.17)--cycle
					(239.75,58.50)--(267.75,74.67)--(283.92,70.33)--(260.25,46.66)--(244.08,42.33)--cycle
					(227.92,14.33)--(255.92,30.50)--(260.25,46.66)--(227.92,38.00)--(216.08,26.17)--cycle
					(376.58,54.17)--(376.58,21.83)--(364.75,10.00)--(356.09,42.33)--(360.42,58.50)--cycle
					(227.92,38.00)--(211.75,66.00)--(216.08,82.17)--(239.75,58.50)--(244.08,42.33)--cycle
					(227.92,38.00)--(211.75,66.00)--(195.58,70.33)--(204.25,38.00)--(216.08,26.17)--cycle
					(195.58,70.33)--(195.58,102.67)--(207.42,114.50)--(216.08,82.17)--(211.75,66.00)--cycle;
				\end{scope}
				\begin{scope}[shift={(-181.00,48.50)}]
					\filldraw[fill=black!7] (288.25,54.17)--(272.08,26.17)--(276.41,10.00)--(300.08,33.67)--(304.42,49.84)--cycle
					(332.42,66.00)--(304.42,49.84)--(288.25,54.17)--(311.92,77.84)--(328.08,82.17)--cycle
					(332.42,66.00)--(304.42,49.84)--(300.08,33.67)--(332.42,42.33)--(344.25,54.17)--cycle
					(272.08,26.17)--(288.25,54.17)--(283.92,70.33)--(260.25,46.66)--(255.92,30.50)--cycle
					(344.25,86.50)--(360.42,58.50)--(356.09,42.33)--(332.42,66.00)--(328.08,82.17)--cycle
					(332.42,42.33)--(348.58,14.33)--(364.75,10.00)--(356.09,42.33)--(344.25,54.17)--cycle
					(239.75,58.50)--(267.75,74.67)--(283.92,70.33)--(260.25,46.66)--(244.08,42.33)--cycle
					(227.92,14.33)--(255.92,30.50)--(260.25,46.66)--(227.92,38.00)--(216.08,26.17)--cycle
					(376.58,54.17)--(376.58,21.83)--(364.75,10.00)--(356.09,42.33)--(360.42,58.50)--cycle
					(227.92,38.00)--(211.75,66.00)--(216.08,82.17)--(239.75,58.50)--(244.08,42.33)--cycle
					(227.92,38.00)--(211.75,66.00)--(195.58,70.33)--(204.25,38.00)--(216.08,26.17)--cycle
					(195.58,70.33)--(195.58,102.67)--(207.42,114.50)--(216.08,82.17)--(211.75,66.00)--cycle;
				\end{scope}
				\node at (286.91,33.48) {\scalebox{0.831}{$T_{1}$}};
				\node at (288.77,40.28) {\scalebox{0.674}{$\alpha_{1,1}$}};
				\node at (294.95,46.46) {\scalebox{0.674}{$\alpha_{5,1}$}};
				\node at (312.01,66.40) {\scalebox{0.820}{$T_{2}$}};
				\node[rotate=27] at (306.61,56.68) {\scalebox{0.674}{$\alpha_{2,2}$}};
				\node[rotate=45] at (298.69,59.20) {\scalebox{0.674}{$\alpha_{3,2}$}};
				\node at (323.53,68.56) {\scalebox{0.674}{$\alpha_{1,2}$}};
				\node[rotate=15] at (322.09,76.48) {\scalebox{0.674}{$\alpha_{5,2}$}};
				\node at (322.95,49.74) {\scalebox{0.831}{$T_{3}$}};
				\node at (311.82,46.03) {\scalebox{0.674}{$\alpha_{2,3}$}};
				\node at (330.78,58.12) {\scalebox{0.674}{$\alpha_{1,3}$}};
				\node[rotate=45] at (334.14,48.61) {\scalebox{0.674}{$\alpha_{4,3}$}};
				\node at (271.76,44.53) {\scalebox{0.820}{$T_{4}$}};
				\node[rotate=27] at (280.40,53.89) {\scalebox{0.674}{$\alpha_{2,4}$}};
				\node[rotate=45] at (279.32,61.45) {\scalebox{0.674}{$\alpha_{3,4}$}};
				\node at (264.92,33.73) {\scalebox{0.674}{$\alpha_{5,4}$}};
				\node at (344.15,67.67) {\scalebox{0.831}{$T_{5}$}};
				\node[rotate=-75] at (334.86,71.80) {\scalebox{0.674}{$\alpha_{4,5}$}};
				\node[rotate=15] at (335.32,81.25) {\scalebox{0.674}{$\alpha_{5,5}$}};
				\node at (349.11,32.25) {\scalebox{0.831}{$T_{6}$}};
				\node at (258.91,58.40) {\scalebox{0.831}{$T_{7}$}};
				\node at (237.71,31.02) {\scalebox{0.831}{$T_{8}$}};
				\node at (367.21,37.19) {\scalebox{0.831}{$T_{9}$}};
				\node at (228.44,55.92) {\scalebox{0.834}{$T_{10}$}};
				\node at (222.87,63.96) {\scalebox{0.708}{$\alpha_{2,10}$}};
				\node at (212.27,45.95) {\scalebox{0.834}{$T_{11}$}};
				\node at (209.18,53.36) {\scalebox{0.708}{$\alpha_{2,11}$}};
				\node at (204.85,87.01) {\scalebox{0.834}{$T_{12}$}};
				\node at (204.23,74.03) {\scalebox{0.708}{$\alpha_{5,12}$}};
				\node at (299.98,78.89) {\scalebox{0.831}{$T'_{1}$}};
				\node[rotate=30] at (293.18,66.53) {\scalebox{0.674}{$\alpha_{3,1'}$}};
				\node at (306.93,90.93) {\scalebox{0.674}{$\alpha_{5,1'}$}};
				\node at (324.80,110.08) {\scalebox{0.831}{$T'_{2}$}};
				\node at (334.78,93.91) {\scalebox{0.831}{$T'_{3}$}};
				\node at (283.82,89.50) {\scalebox{0.831}{$T'_{4}$}};
				\node at (355.98,111.84) {\scalebox{0.831}{$T'_{5}$}};
				\node at (360.94,76.42) {\scalebox{0.831}{$T'_{6}$}};
				\node at (270.74,102.57) {\scalebox{0.831}{$T'_{7}$}};
				\node at (249.54,75.19) {\scalebox{0.831}{$T'_{8}$}};
				\node at (379.04,81.36) {\scalebox{0.831}{$T'_{9}$}};
				\node at (239.65,101.33) {\scalebox{0.831}{$T'_{10}$}};
				\node at (223.48,91.35) {\scalebox{0.831}{$T'_{11}$}};
				\node at (216.68,131.18) {\scalebox{0.831}{$T'_{12}$}};
				\node at (107.15,83.22) {\scalebox{0.831}{$T''_{1}$}};
				\node at (113.38,95.26) {\scalebox{0.674}{$\alpha_{5,1''}$}};
				\node at (131.97,114.41) {\scalebox{0.831}{$T''_{2}$}};
				\node at (141.95,98.24) {\scalebox{0.831}{$T''_{3}$}};
				\node at (90.99,93.83) {\scalebox{0.831}{$T''_{4}$}};
				\node at (163.15,116.17) {\scalebox{0.831}{$T''_{5}$}};
				\node at (157.94,124.38) {\scalebox{0.674}{$\alpha_{4,5''}$}};
				\node at (168.11,80.75) {\scalebox{0.831}{$T''_{6}$}};
				\node at (77.91,106.90) {\scalebox{0.831}{$T''_{7}$}};
				\node at (56.71,79.52) {\scalebox{0.831}{$T''_{8}$}};
				\node at (186.21,85.69) {\scalebox{0.831}{$T''_{9}$}};
				\node at (186.42,99.12) {\scalebox{0.674}{$\alpha_{5,9''}$}};
				\node at (46.82,105.66) {\scalebox{0.831}{$T''_{10}$}};
				\node at (30.65,95.68) {\scalebox{0.831}{$T''_{11}$}};
				\node at (23.85,135.51) {\scalebox{0.831}{$T''_{12}$}};
		\end{tikzpicture}}
		\caption{A period of $12$ tiles and its two translates in $5_{4+3}$.}
		\label{fig:unique-43}
	\end{figure}

	In Figure~\ref{fig:unique-43}, take $T_1$ supplying $\alpha_5$ at $\alpha_2^2\alpha_5$. Then
	\[
	\alpha_{5,1}\cdots=\alpha_2^2\alpha_5 = \thick^{\alpha_4}\alpha_{5,1}^{\alpha_1} \thick^{\alpha_3}\alpha_{2,2}^{\alpha_1} \thick^{\alpha_1}\alpha_{2,3}^{\alpha_3}\thick.
	\]
	This gives $T_2,T_3$ with $l_{3,2}$ whole and $l_{3,3}$ cut. Matching $l_{1,1}$ in reverse gives $T_4$. At $\alpha_{5,2}$ we have $\alpha_{5,2}\alpha_{5,5}=\alpha_5^2$, so $l_{5,2}$ matches $l_{4,5}$, giving $T_5$. At $\alpha_{4,3}$ we have $\alpha_1^2\alpha_4$, so $l_{4,3}$ matches $l_{5,6}$, giving $T_6$.
	
	At $\alpha_{2,4}$, $l_{2,4}$ matches another $l_2$ in reverse. Thus $\alpha_{3,4}$ is next to $\alpha_2$ at $\alpha_1\alpha_2\alpha_3^2$. The two copies of $\alpha_3$ meet along $l_{3,4}$ and $l_{3,7}$, giving $T_7$. At $\alpha_{5,4}$ we have $\alpha_2^2\alpha_5$, so $l_{4,4}$ matches $l_{2,8}$, giving $T_8$. Since $\alpha_{4,5}$ meets $\alpha_{1,2},\alpha_{1,3}$, $l_{3,5}$ is cut. Thus $l_{2,5}$ matches $l_{4,9}$, giving $T_9$.
	
	As at $\alpha_{5,2}$, matching $l_{5,7}$ with $l_{4,10}$ gives $T_{10}$. At $\alpha_{2,10}$ we have
	\[
	\alpha_{2,10}\cdots=\alpha_2^2\alpha_5
	=\thick^{\alpha_3}\alpha_{2,10}^{\alpha_1}
	\thick^{\alpha_1}\alpha_{2,11}^{\alpha_3}
	\thick^{\alpha_1}\alpha_{5,12}^{\alpha_4}\thick.
	\]
	Matching $l_{1,10}$ with $l_{1,11}$ gives $T_{11}$, with $l_{5,11}$ matching $l_{4,8}$. Matching $l_{2,10}$ with $l_{4,12}$ gives $T_{12}$. At $\alpha_{1,1}$ we now have
	\[
	\alpha_{1,1}\alpha_{2,4}\cdots =\alpha_1\alpha_2\alpha_3^2=\thick^{\alpha_5}\alpha_{1,1}^{\alpha_2} \thick^{\alpha_1}\alpha_{2,4}^{\alpha_3} \thick^{\alpha_2}\alpha_{3,1'}^{\alpha_4} \thick^{\alpha_4}\alpha_{3,2}^{\alpha_2}\thick.
	\]
	Matching $l_{2,4}$ with $l_{2,1'}$ in reverse gives $T'_1$. Since $\alpha_{5,12}$ occurs at $\alpha_2^2\alpha_5$, $l_{1,12}$ matches $l_{1,9''}$ in reverse, giving $T''_9$. At $\alpha_{5,9''}$ we have $\alpha_2^2\alpha_5$. Matching $l_{4,9''}$ with $l_{2,5''}$ gives $T''_5$. Thus $l_{3,5''}$ is cut and $\alpha_{4,5''}\cdots=\alpha_1^2\alpha_4$. Hence $l_{4,5''}$ matches $l_{5,2''}$, giving $T''_2$. Here $l_{5,2''}$ is internal at $\alpha_5^2$, so $l_{3,2''}$ is whole. Thus $l_{2,2''}$ matches $l_{5,1''}$, giving $T''_1$.
	
	Repeating the first AAD at $\alpha_{5,1'}$ and $\alpha_{5,1''}$ determines the two translates in the same way. The translations from $T_1$ to $T'_1$ and $T''_1$ are independent by Appendix~\ref{sec:mod-rigid}. Since $l_{1,1}$ matches $l_{1,4}$ in reverse, starting at $\alpha_{5,4}$ gives the opposite directions. Repetition gives the periodic tiling in Figure~\ref{fig:tilings} with $N=12$. Hence $\#\mathcal T(P)=1$.
	
\begin{thebibliography}{99}
		\fontsize{8.8pt}{10.25pt}\selectfont
		\raggedright
		\setlength{\itemsep}{2.4pt plus .3pt minus .2pt}
		
		\bibitem{adams}
		C.~Adams, \href{https://doi.org/10.1090/mbk/142}{\emph{The Tiling Book: An Introduction to the Mathematical Theory of Tilings}}, American Mathematical Society, Providence, RI, 2022.
		
		\bibitem{r10}
		O.~Bagina, \href{https://doi.org/10.1016/j.jcta.2003.11.002}{Tiling the plane with congruent equilateral convex pentagons}, \emph{J. Combin. Theory Ser.~A} \textbf{105} (2004), no.~2, 221--232.
		
		\bibitem{bagina2011}
		O.~G.~Bagina, \href{https://www.sibscript.ru/jour/article/view/3983?locale=en_US}{Tiling the plane with convex pentagons}, \emph{Vestnik KemGU}, no.~4 (48) (2011), 63--73 (in Russian).
		
		\bibitem{bagina2012}
		O.~G.~Bagina, \href{https://www.mathnet.ru/eng/semr381}{Convex pentagons which tile the plane (types: 11112, 11122)}, \emph{Sib. Elektron. Mat. Izv.} \textbf{9} (2012), 478--530 (in Russian).
		
		\bibitem{cartwright-gonzalez}
		J.~H.~E.~Cartwright and D.~L.~Gonz\'alez, \href{https://doi.org/10.1007/s11224-025-02652-x}{De tessere quinquangula: five hundred years of pentagonal tilings from D\"urer to Mackay via Kepler, Escher, and Penrose}, \emph{Struct. Chem.} \textbf{36} (2025), 1953--1958.
		
		\bibitem{crans-whitney}
		A.~S.~Crans and G.~T.~Whitney, \href{https://doi.org/10.1080/0025570X.2023.2176101}{Integral tiling pentagons}, \emph{Math. Mag.} \textbf{96} (2023), no.~2, 130--140.
		
		\bibitem{devadas-lieblich}
		S.~Devadas and M.~Lieblich, Higher-weight Jacobians, preprint, \href{https://arxiv.org/abs/2408.12576v6}{arXiv:2408.12576v6} (2026).
		
		\bibitem{elmv}
		M.~Einsiedler, E.~Lindenstrauss, Ph.~Michel and A.~Venkatesh, \href{https://doi.org/10.4171/LEM/58-3-2}{The distribution of closed geodesics on the modular surface, and Duke's theorem}, \emph{Enseign. Math.} (2) \textbf{58} (2012), no.~3--4, 249--313.
		
		\bibitem{fgk-sparse}
		L.~Fukshansky, P.~Guerzhoy and S.~K\"uhnlein, \href{https://doi.org/10.1007/s40687-020-00238-z}{On sparse geometry of numbers}, \emph{Res. Math. Sci.} \textbf{8} (2021), no.~1, Paper No.~2.
		
		\bibitem{gardner-tilings}
		M.~Gardner, \href{https://doi.org/10.1038/scientificamerican0775-112}{Mathematical games: On tessellating the plane with convex polygon tiles}, \emph{Sci. Amer.} \textbf{233} (1975), no.~1, 112--117.
		
		\bibitem{gs-isohedral}
		B.~Gr\"unbaum and G.~C.~Shephard, \href{https://doi.org/10.1007/BF02566098}{Isohedral tilings of the plane by polygons}, \emph{Comment. Math. Helv.} \textbf{53} (1978), 542--571.
		
		\bibitem{r9}
		B.~Gr\"unbaum and G.~C.~Shephard, \emph{Tilings and Patterns}, W.~H. Freeman, New York, 1987.
		
		\bibitem{heesch-kienzle}
		H.~Heesch and O.~Kienzle, \href{https://doi.org/10.1007/978-3-642-94883-1}{\emph{Fl\"achenschlu\ss{}: System der Formen l\"uckenlos aneinanderschlie\ss{}ender Flachteile}}, Wissenschaftliche Normung, vol.~6, Springer-Verlag, Berlin, G\"ottingen and Heidelberg, 1963.
		
		\bibitem{hirschhorn-hunt}
		M.~D.~Hirschhorn and D.~C.~Hunt, \href{https://doi.org/10.1016/0097-3165(85)90078-0}{Equilateral convex pentagons which tile the plane}, \emph{J. Combin. Theory Ser.~A} \textbf{39} (1985), no.~1, 1--18.
		
		\bibitem{kaplan-isohedral}
		C.~S.~Kaplan, \href{https://archive.bridgesmathart.org/2019/bridges2019-99.pdf}{Animated isohedral tilings}, in \emph{Proceedings of Bridges 2019}, 99--106.
		
		\bibitem{r7}
		R.~B.~Kershner, \href{https://doi.org/10.1080/00029890.1968.11971075}{On paving the plane}, \emph{Amer. Math. Monthly} \textbf{75} (1968), no.~8, 839--844.
		
		\bibitem{klaassen-rotations}
		B.~Klaassen, \href{https://doi.org/10.4171/EM/310}{Rotationally symmetric tilings with convex pentagons and hexagons}, \emph{Elem. Math.} \textbf{71} (2016), no.~4, 137--144.
		
		\bibitem{liang-chen-wang}
		J.~Liang, W.~Chen and E.~Wang, \href{https://doi.org/10.1016/j.jalgebra.2026.01.003}{Non-side-to-side tilings of the sphere by congruent triangles with an irrational angle}, \emph{J. Algebra} \textbf{693} (2026), 587--610.
		
		\bibitem{liang-wang-yan-moduli}
		J.~Liang, E.~Wang and M.~Yan, \href{https://doi.org/10.1016/j.geomphys.2026.105773}{Moduli spaces of pentagonal subdivision tilings}, \emph{J. Geom. Phys.} \textbf{222} (2026), 105773.
		
		\bibitem{pentagon-data}
		Y.~Liao, Z.~Lin, Y.~Sun and E.~Wang, \emph{Tilings of the Plane by Congruent Pentagons}, accompanying data, source code and interactive visualisations, GitHub repository, \url{https://github.com/PlaneTilings/Pentagon-Tilings}.
		
		\bibitem{liao-qian-wang-xu}
		Y.~Liao, P.~Qian, E.~Wang and Y.~Xu, \href{https://doi.org/10.1007/s11401-024-0037-1}{Tilings of the sphere by congruent quadrilaterals I: Edge combination $a^2bc$}, \emph{Chin. Ann. Math. Ser. B} \textbf{45} (2024), no.~5, 733--766.
		
		\bibitem{r3}
		C.~Mann, J.~McLoud-Mann and D.~Von~Derau, \href{https://doi.org/10.1007/s10711-017-0270-9}{Convex pentagons that admit $i$-block transitive tilings}, \emph{Geom. Dedicata} \textbf{194} (2018), no.~1, 141--167.
		
		\bibitem{pinkall-hopf}
		U.~Pinkall, \href{https://doi.org/10.1007/BF01389060}{Hopf tori in $S^3$}, \emph{Invent. Math.} \textbf{81} (1985), 379--386.
		
		\bibitem{r1}
		M.~Rao, Exhaustive search of convex pentagons which tile the plane, preprint, \href{https://arxiv.org/abs/1708.00274}{arXiv:1708.00274} (2017). Numbering follows the \href{https://perso.ens-lyon.fr/michael.rao/publi/penta.pdf}{28 July 2017 draft}.
		
		\bibitem{r6}
		K.~Reinhardt, \emph{\"Uber die Zerlegung der Ebene in Polygone}, doctoral dissertation, Universit\"at Frankfurt am Main, 1918.
		
		\bibitem{r8}
		D.~Schattschneider, \href{https://doi.org/10.1080/0025570X.1978.11976672}{Tiling the plane with congruent pentagons}, \emph{Math. Mag.} \textbf{51} (1978), no.~1, 29--44.
		
		\bibitem{r4}
		D.~Schattschneider, Tiling the plane with congruent pentagons---the non-convex case (abstract), in \href{https://doi.org/10.14760/TB-1981-31}{\emph{Discrete Geometry}}, Oberwolfach Tagungsbericht 31/1981 (1981), p.~23.
		
		\bibitem{r16}
		J.~Scherphuis, \href{https://www.gathering4gardner.org/g4g10gift/math/Scherphuis_Jaap-Pentagon_Tilings.pdf}{Pentagon tilings}, in \emph{G4G10 Exchange Book}, vol.~2, \emph{Math, Puzzles, \& Science}, Gathering 4 Gardner, Atlanta, GA, 2012, pp.~79--85.
		
		\bibitem{jaap-nonconvex}
		J.~Scherphuis, \href{https://www.jaapsch.net/tilings/nonconvex.htm\#ncpentagon}{Non-convex pentagon types}, \emph{Jaap's Tilings}, online catalogue, entries~1--17.
		
		\bibitem{schneider}
		T.~Schneider, \href{https://doi.org/10.1007/BF01571618}{Arithmetische Untersuchungen elliptischer Integrale}, \emph{Math. Ann.} \textbf{113} (1937), 1--13.
		
		\bibitem{r14}
		D.~Smith, J.~S.~Myers, C.~S.~Kaplan and C.~Goodman-Strauss, \href{https://doi.org/10.5070/C64163843}{An aperiodic monotile}, \emph{Combin. Theory} \textbf{4} (2024), no.~1, article~6.
		
		\bibitem{r15}
		D.~Smith, J.~S.~Myers, C.~S.~Kaplan and C.~Goodman-Strauss, \href{https://doi.org/10.5070/C64264241}{A chiral aperiodic monotile}, \emph{Combin. Theory} \textbf{4} (2024), no.~2, article~13.
		
		\bibitem{sugimoto-edge-iii}
		T.~Sugimoto, \href{https://doi.org/10.1007/s00373-015-1599-1}{Convex pentagons for edge-to-edge tiling, III}, \emph{Graphs Combin.} \textbf{32} (2016), no.~2, 785--799.
		\color{black}
		
		\bibitem{r12}
		T.~Sugimoto, Pentagons and rhombuses that can form rotationally symmetric tilings, preprint, \href{https://arxiv.org/abs/2005.12709}{arXiv:2005.12709} (2020).
		
		\bibitem{r13}
		T.~Sugimoto, Converting tilings with multiple types of rhombuses to pentagonal tilings, preprint, \href{https://arxiv.org/abs/2203.04457}{arXiv:2203.04457} (2022).
		
		\bibitem{sugimoto-fifteen}
		T.~Sugimoto, Convex pentagonal monotiles in the 15 Type families, preprint, \href{https://arxiv.org/abs/2501.07090v3}{arXiv:2501.07090v3} (2026).
		
		\bibitem{sugimoto-ogawa-2000}
		T.~Sugimoto and T.~Ogawa, \href{https://forma.katachi-jp.com/pdf/1501/15010075.pdf}{Tiling problem of convex pentagon}, \emph{Forma} \textbf{15} (2000), no.~1, 75--79.
		
		\bibitem{tamiozzo}
		M.~Tamiozzo, \href{https://doi.org/10.4153/S0008439521000941}{Special curves in modular surfaces}, \emph{Canad. Math. Bull.} \textbf{66} (2023), no.~1, 1--18.
		
		\bibitem{wang-yan-pent}
		E.~Wang and M.~Yan, \href{https://doi.org/10.1016/j.aim.2021.107866}{Tilings of the sphere by congruent pentagons I: Edge combinations $a^2b^2c$ and $a^3bc$}, \emph{Adv. Math.} \textbf{394} (2022), 107866.
		
		\bibitem{yu-wang-yan-tori}
		X.~Yu, E.~Wang and M.~Yan, \href{https://doi.org/10.1007/s10473-027-0104-2}{Tilings of flat tori by congruent hexagons}, \emph{Acta Math. Sci. Ser.~B} \textbf{47} (2027), no.~1, 48--67.
		
		\bibitem{r5}
		Z.~Zhu, E.~Wang and M.~Yan, Hexagonal tiling of the plane, preprint, \href{https://arxiv.org/abs/2508.01404v2}{arXiv:2508.01404v2} (2026).
		
		\bibitem{r2}
		C.~Zong, \href{https://doi.org/10.1090/noti2075}{Can you pave the plane with identical tiles?} \emph{Notices Amer. Math. Soc.} \textbf{67} (2020), no.~5, 635--646.
		
	\end{thebibliography}
\end{document}